\documentclass[11pt,letterpaper]{article}
\usepackage[OT1]{fontenc}
\usepackage{amsmath,amsthm,amssymb,mathrsfs}
\usepackage[margin=1.05in]{geometry}
\usepackage{microtype,xcolor,hyperref,fancyhdr,booktabs,array,longtable}
\definecolor{paperlink}{RGB}{0,0,114}
\hypersetup{colorlinks=true,linktoc=all,linkcolor=paperlink,citecolor=paperlink,urlcolor=paperlink,pdfstartview=Fit}
\numberwithin{equation}{section}
\newtheorem{theorem}{Theorem}[section]
\newtheorem{proposition}[theorem]{Proposition}
\newtheorem{lemma}[theorem]{Lemma}
\newtheorem{corollary}[theorem]{Corollary}
\theoremstyle{definition}\newtheorem{definition}[theorem]{Definition}
\theoremstyle{remark}\newtheorem{remark}[theorem]{Remark}
\newcommand{\R}{\mathbb R}
\newcommand{\Id}{\mathrm{Id}}
\newcommand{\Div}{\operatorname{Div}}
\newcommand{\dev}{\operatorname{dev}}
\newcommand{\Tr}{\operatorname{Tr}}
\newcommand{\Npot}{\mathcal N}

\title{Strong unstable manifolds and nonlinear instability\\of rigidly rotating viscous stars}
\author{Ming Cheng\textsuperscript{1}\qquad Zhiwu Lin\textsuperscript{2}\qquad Yucong Wang\textsuperscript{3,4}\\[0.55em]
  \small\textsuperscript{1}College of Mathematics, Jilin University, Changchun 130012, China\\
  \small\href{mailto:mcheng314@jlu.edu.cn}{\texttt{mcheng314@jlu.edu.cn}}\\[0.25em]
  \small\textsuperscript{2}School of Mathematical Sciences, Fudan University, Shanghai 200433, China\\
  \small\href{mailto:zwlin@fudan.edu.cn}{\texttt{zwlin@fudan.edu.cn}}\\[0.25em]
  \small\textsuperscript{3}School of Mathematics and Computational Science, Xiangtan University,\\
  \small Xiangtan, Hunan 411105, China\\[0.35em]
  \small\textsuperscript{4}Hunan Research Center of the Basic Discipline, Fundamental Algorithmic\\
  \small Theory and Novel Computational Methods, Xiangtan University,\\
  \small Xiangtan, Hunan 411105, China\\[0.5em]
  \small\textit{Corresponding author}\enspace Yucong Wang\quad
  \href{mailto:yucongwang666@163.com}{\texttt{yucongwang666@163.com}}}
\date{}
\hypersetup{
  pdftitle={Strong unstable manifolds and nonlinear instability of rigidly rotating viscous stars},
  pdfauthor={Ming Cheng, Zhiwu Lin, Yucong Wang},
  pdfsubject={Nonlinear instability and unstable manifolds for the free-boundary Navier-Stokes-Poisson system},
  pdfkeywords={Navier-Stokes-Poisson system, rotating stars, physical vacuum, unstable manifolds, nonlinear instability, turning point}
}
\ifdefined\pdfinfoomitdate\pdfinfoomitdate=1\relax\fi
\ifdefined\pdftrailerid\pdftrailerid{}\fi
\ifdefined\pdfsuppressptexinfo\pdfsuppressptexinfo=15\relax\fi
\begin{document}
\maketitle
%============================================================================
\begin{abstract}
We study axisymmetric motions of rigidly rotating viscous stars with a physical vacuum boundary. For a fixed star, the growing modes have positive semisimple eigenvalues. Their total multiplicity equals the negative index of the energy at fixed mass and angular momentum. When this index is positive, we construct a local strong unstable manifold of that dimension. Velocity observables give coordinates on its physical image. This image contains every strong solution that stays in a fixed physical neighborhood for all past times and converges exponentially to the star in backward time. For every sufficiently small, nonzero graph parameter of norm $\delta$, the kinetic energy relative to the best rigid rotation reaches a fixed positive level in time comparable to $\log(1/\delta)$, uniformly in the initial direction.

At small fixed angular momentum we follow the continuation of a nondegenerate first spherical mass maximum. The growing eigenvalue vanishes linearly at the maximum from the decreasing side of the mass curve. We express its one-sided slope in terms of the mass curvature, the derivative of the equilibrium constant and the minimum effective dissipation. At the maximum there is no growing mode, yet a cubic decrease of the constrained energy yields nonlinear instability. For a fixed star on the decreasing branch with positive inviscid form modulo axial translations, we determine the limiting ratio of the growth rate to the shear viscosity as the latter tends to zero and its product with the bulk viscosity tends to any finite limit.
\end{abstract}
\begin{quote}
\end{quote}
\clearpage
{\small\tableofcontents\par}
\clearpage

%============================================================================
\section{Introduction}\label{sec:introduction}
Consider the Navier--Stokes--Poisson (NSP) system for a viscous star occupying a moving domain~$\Omega(t)\subset\R^3$. In an inertial frame the density~$\rho$, velocity~$v$, and Newtonian potential~$\phi$ satisfy
\begin{equation}\label{eq:inertial}
 \begin{cases}
 \rho_t+\operatorname{div}(\rho v)=0 &\text{in }\Omega(t),\\
 \rho(v_t+v\cdot\nabla v)+\nabla P(\rho)
       =\Div\mathbb T(Dv)+\rho\nabla\phi &\text{in }\Omega(t),\\
 -\Delta\phi=4\pi\rho,\quad \phi(x)\to0\ \text{as }|x|\to\infty
       &\text{in }\R^3,\\
 \rho=0,\quad (\mathbb T(Dv)-P(\rho)I)n=0,\quad V_n=v\cdot n
       &\text{on }\partial\Omega(t).
 \end{cases}
\end{equation}
We extend the density by zero outside the star. Here~$n$ is the outward unit normal and~$V_n$ is the normal speed of the boundary. The stress~\eqref{eq:stress} has constant positive shear and bulk viscosities. The initial domain, density, and velocity are prescribed by the compatible data defined below.

Viscosity dissipates energy while preserving mass and angular momentum.
For a rigidly rotating star, we ask how many independent axisymmetric motions
can carry the fluid away from equilibrium and how quickly their kinetic
energy relative to rigid rotation grows. Along the slowly rotating
family considered below, the linearized problem has no growing mode
at the continuation of the first spherical mass maximum. Can arbitrarily small perturbations still
drive the star out of a fixed neighborhood?

\subsection{Equilibria and material coordinates}\label{sec:setup}

\subsubsection{Fixed-star hypotheses}\label{sec:intro-fixed}

We consider a single axisymmetric equilibrium in rigid rotation.
The shear and bulk viscosities $\nu_s,\nu_b$ are positive constants.
The equation of state (EOS) satisfies~$P(0)=0$, $P'>0$ on~$(0,\infty)$,
$P\in C^4((0,\infty))\cap C^1([0,\infty))$, and
\begin{equation}\label{eq:eos}
 \left|\frac{d^j}{ds^j}\big(P(s)-Ks^\gamma\big)\right|\le Cs^{\gamma+a_0-j},
 \qquad j=0,1,2,3,\qquad 6/5<\gamma<2,\quad a_0,K>0
\end{equation}
near zero. Put $\alpha=(\gamma-1)^{-1}\in(1,5)$ and
\[
 h(s)=\int_0^s P'(\tau)/\tau\,d\tau,\quad G=h^{-1},
 \quad \Phi(s)=\int_0^s h(\tau)\,d\tau,\quad
 \Npot f(x)=\int_{\R^3}\frac{f(y)}{|x-y|}\,dy.
\]
We use $G$ only on the range of $h$, with the extension $G(t)=0$ for $t<0$ when needed. Eulerian densities are integrated over $\R^3$ after extension by zero. Unmarked material integrals and integrals weighted by $h'(R)$ are taken over the equilibrium domain $\Omega$.
In~\eqref{eq:inertial}, $\phi=\Npot\rho$. The gravitational force per unit mass is $\nabla\phi$, and the self-gravitational energy is $-\frac12\int\rho\phi$, with the factor $1/2$ accounting for the two orders of each pair.

Let $R$ denote the equilibrium density, extended by zero outside
$\Omega=\{R>0\}$, and let $d(x)=\operatorname{dist}(x,\partial\Omega)$.
We assume that $\Omega$ is nonempty, bounded, connected, and of class
$C^{3,\beta}$, where $0<\beta<\min(1,\alpha-1)$. The enthalpy
$w=h(R)$ belongs to $C^{3,\beta}(\overline\Omega)$, is positive in
$\Omega$, and satisfies $w=0$ and $-\partial_nw>0$ on $\partial\Omega$.

Let $e_z$ be the unit vector along the rotation axis.
The angular velocity is $\omega e_z$. Write $z=x\cdot e_z$ and $x_\perp=x-ze_z$. Set $Qx=e_z\times x$,
$B=B_\omega=\omega Q$, and $r=|x_\perp|$ for the distance to the
rotation axis. The mass, moment of inertia, and angular momentum are
$M=\int R$, $I_0=I(R)$, and $J=\omega I_0$, respectively, where $I(\rho)=\int r^2\rho$.
We choose the origin so that $\int zR=0$. In $\Omega$ the density satisfies the following equation for some constant $\bar k$.
\begin{equation}\label{eq:equilibrium}
 h(R)-\Npot R-\tfrac12\omega^2r^2=\bar k.
\end{equation}

We refer to the assumptions just stated as the
\emph{fixed-star hypotheses}. We work in the full axisymmetric
class at any rotation rate consistent with these hypotheses.

The density satisfies $R\asymp d^\alpha$ near the boundary, and its
zero extension belongs to $W^{1,\infty}(\R^3)$. At $\gamma=5/3$,
$R\notin H^2(\Omega)$ (Sect.~\ref{sec:pressure}). We therefore use
the enthalpy to describe the boundary.

\subsubsection{Material coordinates and compatible states}

We call an orientation-preserving $C^1$ diffeomorphism $Y=\Id+\xi$ of $\overline\Omega$ onto its image a material map. Write $F=DY$, $j=\det F$, and, along a motion, $U=Y_t$.
In the frame rotating with angular velocity~$\omega$ the density and inertial velocity satisfy
\begin{equation}\label{eq:reconstruct}
 \rho(Y(y))j(y)=R(y),\qquad v(Y(y))=U(y)+BY(y).
\end{equation}
In inertial coordinates the position is~$e^{tB}Y(y)$ and the velocity is~$e^{tB}(U(y)+BY(y))$. This simultaneous rotation of points and components leaves axisymmetric Eulerian fields unchanged.
Axisymmetric maps and vector fields are equivariant under rotations
about the axis. Reflection symmetry, when imposed, means
$Y(Sy)=SY(y)$ and $U(Sy)=SU(y)$ for $S=\operatorname{diag}(1,1,-1)$.
For a reflection-symmetric reference domain the axial components are then odd and the transverse components even in $z$.
Set
\begin{align}
 \mathbb T(M)&=\nu_s(M+M^T-\tfrac23\Tr(M)I)+\nu_b\Tr(M)I,\notag\\
 S_v(Y,U)&=j\mathbb T(DUF^{-1})F^{-T}=A(F)DU,\label{eq:stress}\\
 S_p(Y)&=jP(R/j)F^{-T},\qquad
 g[Y](y)=-\int_\Omega R(z)\frac{Y(y)-Y(z)}{|Y(y)-Y(z)|^3}\,dz.\notag
\end{align}
Our conventions are $(Du)_{ij}=\partial_j u_i$, $(a\otimes b)_{ij}=a_i b_j$ and $(\Div M)_i=\sum_j\partial_j M_{ij}$. For real matrices, $M:N=\Tr(M^TN)$. We write $e(v)=(Dv+Dv^T)/2$ and $\dev M=M-\tfrac13\Tr(M)I$. Let $H=L^2(\Omega,R\,dy;\R^3)$.
Unweighted Sobolev norms are taken over $\Omega$ unless stated otherwise.
The material NSP system with its natural traction condition takes the form
\begin{equation}\label{eq:weak}
 (U_t+2BU+B^2Y-g[Y],\varphi)_H
 +\int A(DY)DU:D\varphi-\int S_p(Y):D\varphi=0,\qquad Y_t=U,
\end{equation}
for every $\varphi\in H^1$.

The pressure stress has zero trace at the vacuum boundary.
Testing against all $H^1$ fields imposes the natural traction condition
on the full stress, including any prescribed additional stress.
We derive~\eqref{eq:weak} in Sect.~\ref{sec:physical}.
\begin{definition}\label{def:phase}
A compatible state is a triple $(Y,U,V)$ with
$Y$ a material map as above, $Y-\Id\in H^3$, $U\in H^2$, $V\in H$, satisfying
the momentum identity in~\eqref{eq:weak} with $U_t$ replaced by $V$. Its graph topology is
that of $H^3\times H^2\times H$.
\end{definition}

Fix $c>0$. By Proposition~\ref{prop:chart}, the free coordinates near
equilibrium are $x=(Y-\Id,W)$, where $W=cU-V$. They range over an
open neighborhood of zero in $H^3(\Omega;\R^3)\times H$.
On the tangent space $\mathcal X_g$ of the compatible graph at equilibrium,
the differential of the coordinate map is the isomorphism
$(\xi,u,v)\mapsto(\xi,cu-v)$ (Proposition~\ref{B1:chart}).
We use its inverse to transport the graph norm to the free coordinates.
The bounded map from the tangent space to the linearized density and velocity is
\[
 T(\xi,u,v)=(C\xi,u),\qquad
 C\xi=-\operatorname{div}(R\xi),\qquad X=L^2(\Omega,h'(R)\,dx).
\]
Here $X$ consists of axisymmetric scalars, and $C$ extends to a bounded map
from $H^1_{\rm ax}(\Omega;\R^3)$ to $X$ (Sect.~\ref{sec:displacement-pencil}).
The distributional first variation of the pushforward is $C\xi$.
The nonlinear density difference restricted to $\Omega$ can have
infinite $X$ norm even for arbitrarily small compatible displacements
(Sect.~\ref{sec:energy-index}).
In the spectral and manifold statements we likewise restrict $H$ and the vector Sobolev spaces to axisymmetric fields. We use the same notation for real operators and their complexifications. Real dimensions of spectral subspaces refer to the ranges of the projections restricted to the real space. We denote by $A_E$ and $A_g$
the generators of the linearized evolutions on $X\times H$ and
$\mathcal X_g$, respectively, and write~$S_g(t)$ for the semigroup on~$\mathcal X_g$. Let~$P_g$ be the Riesz projection of~$A_g$ for the spectrum
in the open right half-plane, with $P_g=0$ if that spectrum is empty.

\subsubsection{Constraints and physical states}

Reconstruction fixes the mass. The angular momentum is
$\int_\Omega R(U+BY)\cdot QY$. We prescribe its value $J$ and
set the axial momentum and the axial first moment to zero,
\begin{equation}\label{eq:setup-constraints}
 (U,QY)_H+\omega\|QY\|_H^2=J,\qquad
 \int_\Omega R U_z=0,\qquad \int_\Omega R Y_z=0.
\end{equation}
The local flow is defined on the open chart of compatible states.
The constraints~\eqref{eq:setup-constraints} select an invariant
subset of this chart with the same natural traction condition.

Two axisymmetric compatible triples give the same physical state if and only if they
differ by a relabeling. The group $\mathcal G_{R,\mathrm{ax}}$
consists of orientation-preserving, axisymmetric $C^1$
diffeomorphisms $\psi$ of $\overline\Omega$ onto itself with
$\psi,\psi^{-1}\in H^3$ and $R(\psi)\det D\psi=R$.
It acts by composition on all three components of $(Y,U,V)$.
For $0<\eta\le r$ with $r$ small, let $\mathcal C_\eta$ be the
set of axisymmetric compatible triples in the coordinate ball
$\|Y-\Id\|_{H^3}+\|W\|_H<\eta$. As in Sect.~\ref{sec:physical}, set
\[
 \mathfrak C=\bigcup_{\psi\in\mathcal G_{R,\mathrm{ax}}}
                 \mathcal C_r\cdot\psi,\quad
 \mathfrak P=\mathfrak C/\mathcal G_{R,\mathrm{ax}},\quad
 \pi:\mathfrak C\longrightarrow\mathfrak P,\quad
 \mathcal U_\eta=\pi(\mathcal C_\eta)\quad(0<\eta<r).
\]
We give $\mathfrak C$ the relative graph topology and $\mathfrak P$
the quotient topology. A physical strong solution is a path in
$\mathfrak P$ that locally in time lifts to a material solution of
\eqref{eq:weak} in the class~\eqref{eq:physical-class}. The velocity observables used below are
$\mathcal O_{0,\varphi}(Y,U)=\int_\Omega RU\cdot\varphi(Y)$ for smooth
compactly supported test fields $\varphi$ on $\R^3$, as in~\eqref{B2:observables}.

For the constrained energy, put
$X_0=\{\sigma\in X:\int\sigma=0\}$ and
$X_{0,c}=\{\sigma\in X_0:\int z\sigma=0\}$.
For smooth, compactly supported axisymmetric zero-mass perturbations in $\Omega$,
the second variation of the energy minimized over velocities at fixed
angular momentum extends continuously to the following form on $X_0$.
\begin{equation}\label{eq:QJ}
 Q_J[\sigma]=\int h'(R)\sigma^2-\int\sigma\Npot\sigma
          +\frac{\omega^2}{I_0}\left(\int r^2\sigma\right)^2.
\end{equation}
We use the associated Hermitian form on complexification. A kernel on a constrained space denotes the null space of the polarized form tested against every member of that space.
We write $m=n^-(Q_J|_{X_0})$ for its negative index on the
zero-mass space. For a moving support we expand the energy in
material coordinates, with linear density variation $C\xi$,
as in~\eqref{eq:physical-material-Taylor}. Section~\ref{sec:energy-index}
also explains why centering preserves the negative index.

To verify isolation in Proposition~\ref{prop:physical-isolation}, we
also use a bounded axisymmetric neighborhood $\mathcal B$ of
$\overline\Omega$ on which $\bar q=\bar k+\Npot R+\omega^2r^2/2$
is positive exactly on $\Omega$ and uniformly negative outside the
star away from a surface collar. Transversality allows a sufficiently
thin neighborhood. For the slowly rotating stars below, we may take
an enclosing ball. We measure closeness of extended enthalpies in
$C^0(\overline{\mathcal B})$.

\subsubsection{A slowly rotating family}\label{sec:intro-family}

To continue the first spherical mass maximum we impose
\cite[Hypothesis 1.1 and (1.13)]{source}. Under our pressure assumptions,
Hypothesis~1.1 amounts to restricting the vacuum exponent to
$4/3<\gamma<2$, since $P'(s)/s=O(s^{\gamma-2})$ is integrable at zero.
To state the mass-curve condition, write $\mu$ for the central density, $M_0(\mu)$ for
the mass of the spherical star, and $R_0(\mu)$ for its radius. We
assume that the first critical point $\mu_*$ of $M_0$ is a
nondegenerate maximum, with
\[
 M_0'(\mu)>0\quad(0<\mu<\mu_*),\quad
 M_0'(\mu_*)=0,\quad M_0''(\mu_*)<0.
\]
Let $\mu_e=\inf\{\mu>0:\partial_\mu(M_0/R_0)=0\}$, with
$\inf\varnothing=\infty$. By~\cite[Lemma 5.2]{source}, $\mu_*<\mu_e$. Fix $[\mu_-,\mu_+]\Subset(0,\mu_e)$
with $\mu_*$ in its interior and no other critical point of $M_0$.

For sufficiently small $|\kappa|$, Cheng, Lin, and Wang
\cite[Theorem 1.2]{source} constructed a family of equilibria at fixed
angular momentum $J=\kappa$. The mass $M_\kappa(\mu)$ has a unique
maximum on this interval at $\mu_*^\kappa=\mu_*+O(\kappa^2)$.
We call it the continued mass maximum. All assertions about the
ordering of rotating equilibria refer to this compact interval.
The one-mode regime on the decreasing side is
\begin{equation}\label{eq:parameter-regime}
 |\kappa|<\kappa_0,\qquad \mu_*^\kappa<\mu\le\mu_+,
 \qquad J=\kappa.
\end{equation}
The equilibria in this family are centered, axisymmetric, and reflection symmetric.
Their strictly convex support and transverse $C^{3,\beta}$ enthalpy
satisfy the geometric hypotheses by~\cite[Proposition 5.4]{source}.
Constants for a fixed star may depend on its distance to the maximum.

Let $X_{0,\mathrm{ev}}$ be the subspace of $X_0$ even in $z$.
In~\eqref{eq:parameter-regime}, the index and kernel relations of
Cheng, Lin, and Wang~\cite[Lemma 5.11, Theorems 1.1--1.2]{source}
take the form
\begin{equation}\label{eq:index-full}
 n^-(Q_J|_{X_{0,\mathrm{ev}}})=1,\quad
 \ker(Q_J|_{X_{0,\mathrm{ev}}})=0,\quad
 \ker(Q_J|_{X_0})=\operatorname{span}\{-\partial_zR\}.
\end{equation}

They also proved nonnegativity on odd densities~\cite[Proposition 6.1]{source}.
The full axisymmetric index in~\eqref{eq:parameter-regime} is one
(Sect.~\ref{sec:displacement-pencil}).

\subsection{Previous work}

Jang~\cite[preprint, Theorem 1.2]{jang} proved local existence and uniqueness for spherically symmetric viscous gaseous stars with finite initial weighted energy. Her solution class accommodated the physical vacuum behavior of Lane--Emden densities for $\gamma>6/5$. Wang, Zhang, and Zhu~\cite[Theorems 1.1 and 1.2]{wzz} proved local existence and uniqueness for radial flows with density-dependent viscosities that vanish at vacuum. Their solutions were classical up to the moving boundary for positive times, and their hypotheses allowed Lane--Emden vacuum behavior for $\gamma>4/3$. In three dimensions, Gui, Wang, and Wang~\cite[preprint, Sect.~1]{gww}
used conormal derivatives in a horizontally periodic layer with
a fixed bottom and $\gamma=2$.

For $6/5<\gamma<4/3$, Jang and Tice~\cite[Theorems 1.3 and 5.4]{jt}
proved nonlinear instability of Lane--Emden stars under radial
perturbations. Cheng, Lin, and Wang~\cite[preprint, Theorem 5.5]{clw}
assumed their pressure conditions (P1)--(P3), $n^-(L)>0$ and a nonzero mass derivative. They constructed radial data with initial energy of order at most $\iota^2$ whose evolution reaches a fixed positive energy threshold by a time of order $\log(1/\iota)$.

For rigidly rotating stars, Cheng, Lin, and Wang~\cite[Theorem 1.1]{source}
identified the total algebraic multiplicity of the growing axisymmetric
modes with the negative index of~\eqref{eq:QJ}. The range
$4/3<\gamma<2$ in~\cite[Hypothesis 1.1]{source} excluded the unstable
pure polytropes of Jang and Tice~\cite{jt}. The definition of a
regular equilibrium in~\cite{source} requires a connected Lipschitz
support. Here we allow
$6/5<\gamma<2$ and require a transverse enthalpy on a $C^{3,\beta}$
domain for the strong evolution. The index formula and the transfer
to the strong generator are proved under these hypotheses.
For sufficiently small
nonzero angular momentum, Cheng, Lin, and Wang also found an interval of central
densities on which the viscous star had a growing mode while the same
Euler--Poisson equilibrium was spectrally stable under axisymmetric
perturbations~\cite[Theorem 1.3]{source}.

Latushkin, Pr\"uss, and Schnaubelt~\cite[author version, Hypotheses 2.4 and 2.7, Theorem 5.2]{lps}
constructed stable and unstable manifolds for quasilinear parabolic systems with fully nonlinear boundary conditions under an exponential dichotomy.
For a viscous star, the entire vacuum boundary moves, and different
material maps can describe the same density and velocity. This raises
two questions. How many independent physical motions correspond to
the growing modes? Which solutions that converge to the equilibrium as~$t\to-\infty$ lie on the unstable manifold?

\subsection{Main results}

\subsubsection{Results for a fixed star}

Assume the fixed-star hypotheses of Sect.~\ref{sec:intro-fixed}. We take $q=1$ under the base pressure
law or any integer $q\ge2$ under $\mathsf E_{q+2}$ of
Definition~\ref{def:B0-family}.

\paragraph{Local evolution.}
All sufficiently small compatible data give unique strong solutions
of~\eqref{eq:weak} on a common interval $[0,T_*]$ in the
class~\eqref{eq:strongclass}. These solutions preserve the physical
vacuum and the imposed symmetries. From any state in a smaller chart, the solution can be continued for a uniform positive time. The map from free initial coordinates to the solution paths is $C^q$ in the topology of~\eqref{eq:localbound}. The linearized semigroup $S_g(t)$ is analytic
on $\mathcal X_g$. These results hold also when $m=0$
(Theorems~\ref{thm:local} and~\ref{B1a:analytic}).

The same geometric assumptions allow us to count growing modes over
the full pressure range $6/5<\gamma<2$ in~\eqref{eq:eos}.

\begin{theorem}[Index and unstable spectrum]\label{thm:intro-index}
The generators $A_E$ and $A_g$ have the same spectrum $\Lambda_+$
in the open right half-plane. It consists of finitely many isolated,
positive real, semisimple eigenvalues. Their total algebraic
multiplicity for either generator is
\begin{equation}\label{eq:intro-index}
 \dim_{\R}\operatorname{Ran}P_g
 =\sum_{s\in\Lambda_+}\dim_{\mathbb C}\ker(s-A_E)
 =n^-(Q_J|_{X_0})=m .
\end{equation}
In particular, $\Lambda_+$ is empty exactly when $m=0$.
\end{theorem}

Theorem~\ref{thm:direct-index} gives the energy-space count, including semisimplicity by Lemma~\ref{lem:signature}.
Propositions~\ref{B1:RHP} and~\ref{B2:projection} identify the unstable spectrum and the corresponding spectral subspace in~$\mathcal X_g$.

\begin{theorem}[Local strong unstable manifold]\label{thm:principal}
Under the fixed-star hypotheses, suppose that $m>0$.
There is a locally invariant $C^q$ manifold of real dimension $m$ in the compatible chart,
tangent to $\mathcal U=\operatorname{Ran}P_g$ at equilibrium.
In free coordinates it is a graph
\[
 W^u_{\rm loc}=\{g(a)=a+H_u(a):a\in\mathcal U,\ |a|<r_+\},
 \quad H_u(a)\in(I-P_g)\mathcal X_g,\quad H_u(0)=DH_u(0)=0.
\]
Its compatible lift $\widehat g$ is $C^q$ into $H^3\times H^2\times H$.
The map $\pi\widehat g$ is a homeomorphism onto its image. On that image, $m$ relabeling-invariant velocity observables give coordinates whose transition maps to and from $a$ are $C^q$.
Every point has mass $M$, angular momentum $J$, zero axial momentum,
and zero axial first moment.
\end{theorem}

In particular, $\mathsf E_4$ gives a $C^2$ graph and lift with locally
Lipschitz first derivatives (Corollary~\ref{B2:NSP-index}).
For the characterization of the local unstable manifold and the escape estimates
below, assume $m>0$ and write $\lambda_*=\min\Lambda_+$.

\begin{proposition}\label{thm:intro-ancient}
Fix~$0<\beta<\lambda_*$. Each point on the graph near the equilibrium is the value at time zero of a unique strong solution~$x(t)$ on~$(-\infty,0]$ that stays in a small compatible neighborhood and satisfies
\[
 \sup_{t\le0}e^{-\beta t}\|x(t)\|_{\mathcal X_g}<\infty .
\]
The neighborhood may depend on~$\beta$. Conversely, every strong solution on~$(-\infty,0]$ that remains in this neighborhood and satisfies this bound lies on the graph. For any two such rates, the corresponding graphs coincide near the origin.

Fix one such graph. There is a physical neighborhood $\mathcal U_\rho$
such that every physical strong solution $p(t)$ remaining in
$\mathcal U_\rho$ for all $t\le0$ and satisfying
\[
 p(t)\in\mathcal U_{Ce^{\beta_0t}}\quad(t\le t_0)
 \quad\text{for some } C>0,\ \beta_0>0,\ t_0<0,\quad Ce^{\beta_0 t_0}<r,
\]
has $p(t)=\pi\widehat g(a(t))$ throughout $t\le0$. Its material
lift normalized by $Y(t)\to\Id$ in $H^3$ as $t\to-\infty$ is unique.
The radius $\rho$ is independent of $C$ and $\beta_0$. Conversely,
each point in a sufficiently small open neighborhood of the equilibrium on the graph has a backward orbit whose physical projection remains in~$\mathcal U_\rho$ for all~$t\le0$.
For each such nonstationary orbit, let $x(t)$ denote the free coordinates of its
normalized lift, viewed in $\mathcal X_g$ via the inverse coordinate isomorphism. Then
\[
 x(t)=e^{\lambda_j t}\big(v+o(1)\big)\quad(t\to-\infty),
 \qquad \lambda_j\in\Lambda_+,\quad 0\ne v\in\ker(A_g-\lambda_j).
\]
Both the rate and the vector are unique.
\end{proposition}

See Theorem~\ref{B2:manifold} for the graph, Proposition~\ref{B2:physical}
for the observables, and Theorem~\ref{B2:physical-noexit} for the
fixed neighborhood. The leading term is given by~\eqref{eq:leading-past}.

\begin{corollary}\label{thm:intro-exit}
Use the lifted eigenbasis of Sect.~\ref{sec:B2} and its Euclidean
coordinate norm. Put $\Lambda=\max\Lambda_+$ and let $K$ be either
of the kinetic energies
\[
 K_{\rm rel}=\tfrac12\|U\|_H^2,\qquad
 K_{\rm opt}=\tfrac12\min_{\zeta\in\R}\int_{\Omega(t)}
                         \rho\,|v-\zeta Qx|^2\,dx .
\]
There are constants $0<r_0<r_+$, $0<c_1\le C_2$ and $C>0$ for the
fixed star such that $c_1|a|^2\le K\le C_2|a|^2$ on $|a|\le r_0$.
For every graph orbit with $0<|a(0)|=\delta<r\le r_0$ the first
contact $T$ with $|a(T)|=r$ satisfies
\begin{equation}\label{eq:intro-exit}
 \frac{\log(r/\delta)-Cr}{\Lambda}\le T\le
 \frac{\log(r/\delta)+Cr}{\lambda_*},\qquad K(T)\ge c_1 r^2 .
\end{equation}
For $0<K_0<c_1r^2$ and $0<\delta<\sqrt{K_0/C_2}$ the first time
$T_K$ at which $K=K_0$ satisfies
\[
 \frac{\log(\sqrt{K_0/C_2}/\delta)-Cr}{\Lambda}
 \le T_K\le
 \min\left\{T,\frac{\log(\sqrt{K_0/c_1}/\delta)+Cr}{\lambda_*}\right\}.
\]
The constants are independent of the initial direction.
\end{corollary}

See~\eqref{eq:sharp-graph-exit} and~\eqref{eq:sharp-kinetic-exit}.
On the submanifold associated with any upper band of eigenvalues
$[\lambda_f,\Lambda]$ with $\lambda_f\in\Lambda_+$ and $2\lambda_f>\Lambda$,
Theorem~\ref{thm:fast-band} gives coordinates with exact linear
evolution. In particular, for $0<\delta<\theta\ll1$,
Corollary~\ref{cor:fastest} gives graph data of size $O(\delta)$
tangent at zero to a fastest growing eigenvector, with
$\|U(T)\|_H\ge c\theta$ at $T=\Lambda^{-1}\log(\theta/\delta)$.

\begin{corollary}\label{cor:intro-amplitude}
Suppose $m=1$, put $\lambda=\lambda_*$, and choose a real unstable
eigenvector $e$ in free coordinates whose compatible lift is
$(\xi_1,u_1,\lambda u_1)$, with $u_1=\lambda\xi_1$ and $\|u_1\|_H=1$. The unstable curve has a $C^q$ parametrization
$\Gamma(b)=be+o(b)$ in which $b'=\lambda b$.
The initial amplitude is characterized by
$\lim_{t\to-\infty}e^{-\lambda t}x(t)=b(0)e$.

For either sign $b(0)=\pm\delta$, $0<\delta<\theta$ with $\theta$
sufficiently small, the first time $T$ at which $|b|=\theta$ satisfies
\[
 T=\lambda^{-1}\log(\theta/\delta),\quad \|U(T)\|_H\ge\theta/2.
\]
Let $E_\Gamma(b)$ be the inertial energy~\eqref{eq:physical-energy-definition}
of the compatible lift and $E_0=E_\Gamma(0)$. With
$d_0(u,v)=\int_\Omega\mathbb T(Du):Dv$, we have
\begin{equation}\label{eq:intro-energy}
 E_\Gamma(b)-E_0=-\frac{d_0(u_1,u_1)}{2\lambda}b^2+o(b^2),
 \quad d_0(u_1,u_1)>0 .
\end{equation}
Under $\mathsf E_4$, the energy remainder is $O(|b|^3)$.
\end{corollary}

Corollaries~\ref{cor:base-amplitude} and~\ref{cor:base-energy} cover
the base pressure law. Theorem~\ref{B1i:normalized-curve} and
Proposition~\ref{prop:curve-energy} give the higher-order estimates.

\paragraph{Energy criterion.}\label{thm:intro-qual}
Theorem~\ref{thm:principal} determines the dimension of the unstable
manifold from the index. For qualitative instability,
Theorem~\ref{thm:qual} combines lower-energy data with isolation among
centered equilibria. The common existence time in Theorem~\ref{thm:local}
allows us to restart any solution that stays in a sufficiently small
physical neighborhood. Under the isolation hypothesis below, every
solution there with the prescribed constraints and energy strictly
below the equilibrium energy must leave in finite time
(Proposition~\ref{prop:physical-limit}).

Suppose $Q_J[\sigma]<0$ for some $\sigma\in X_{0,c}$ and the
reference star is isolated among centered axisymmetric rigid
equilibria with the same $M,J$ in the uniform topology of extended
enthalpies. There is a sequence of compatible axisymmetric data
with mass $M$ satisfying~\eqref{eq:setup-constraints} and converging
to the reference state in $\mathfrak P$. The corresponding solutions
leave a fixed physical neighborhood in finite time within their
strong existence intervals. If the star is reflection symmetric
and $\sigma$ is even, the data may be chosen reflection
symmetric.

\subsubsection{Dependence on central density and viscosity}

We now consider the slowly rotating equilibria of
Sect.~\ref{sec:intro-family}. We first vary the central density
at fixed angular momentum $J=\kappa$ and fixed positive viscosities.
In the range~\eqref{eq:parameter-regime}, there is a single positive eigenvalue
$\lambda$ of algebraic multiplicity one. Its mode is reflection
equivariant by Lemma~\ref{lem:mode-lift}. Cheng, Lin, and
Wang~\cite[Proposition 3.2 and Corollary 4.4]{source} showed that
modes with nonzero eigenvalue satisfy the linearized constraints.
Choose a real eigenvector $(\sigma_1,u_1)$. For $\xi_1=u_1/\lambda$ and $\sigma_1=-\operatorname{div}(R\xi_1)$,
these include $\int\sigma_1=0$ and
\[
 \int Ru_{1z}=0,\qquad
 \int R\xi_{1z}=0,\qquad
 (u_1,Qy)_H+\omega\int r^2\sigma_1=0.
\]
We verify these identities directly in Sect.~\ref{sec:B1-strong}.
Write $\delta=\mu-\mu_*^\kappa$, let $R_\delta$ be the corresponding
density, and let $c_\delta$ be the negative of the equilibrium constant
in~\eqref{eq:equilibrium}. In the next two theorems, primes denote
derivatives in $\mu$ at fixed $J$, evaluated at $\delta=0$ when
the subscript is zero. In this notation $R_0$ is the critical density, distinct from the spherical radius $R_0(\mu)$, and $M''_0=M_\kappa''(\mu_*^\kappa)$.
Let $d_{\min}>0$ be the minimum effective damping in~\eqref{eq:min-damping}
among reflection-even meridional $H^1$ displacements whose density
variation is $\partial_\mu R_\delta|_{\delta=0}$.

\begin{theorem}[Right derivative of the growth rate]\label{thm:intro-slope}
For each fixed $\kappa$ with $|\kappa|$ sufficiently small, set $\lambda_0=0$. The growing eigenvalue
at central density $\mu_*^\kappa+\delta$ satisfies
\begin{equation}\label{eq:intro-slope}
 \lambda_\delta=-\frac{c'_0 M''_0}{d_{\min}}\,\delta+o(\delta)
 \qquad(\delta\downarrow0)\,.
\end{equation}
The coefficient $-c'_0 M''_0/d_{\min}$ is strictly positive.
\end{theorem}

We prove this one-sided expansion in Theorem~\ref{thm:right-slope},
formula~\eqref{eq:right-slope}. At the maximum itself, Cheng, Lin, and
Wang~\cite[Theorems 1.1 and 1.2]{source} excluded spectrum in
the open right half-plane. The same product $c'_0M''_0$ determines
the leading energy deficit of the perturbations below.
We write $\mathcal F_J$ for the energy at rigid velocity
defined in~\eqref{eq:physical-fixedJ-energy}.

\begin{theorem}[Instability at the continued mass maximum]\label{thm:intro-critical}
Fix $J=\kappa$ sufficiently small, including $J=0$, and take
$\mu=\mu_*^\kappa$. The critical star is nonlinearly unstable in
the full axisymmetric strong physical topology. There are
reflection-symmetric compatible data converging to this star with
its mass and angular momentum and zero axial momentum and first
moment. Their velocities are rigid, and their densities $\rho_s$
satisfy, as $s\downarrow0$,
\begin{equation}\label{eq:intro-cubic}
 \mathcal F_J(\rho_s)-\mathcal F_J(R)=\tfrac16 c'_0M''_0s^3+o(s^3),\qquad c'_0M''_0<0 .
\end{equation}
Here $R$ is the critical density, and $s$ is the increment in central
density along the comparison family of equilibria. The perturbed density $\rho_s$ retains the critical mass, even though the comparison equilibrium generally has a different mass. Each solution leaves a fixed
physical neighborhood in finite time within its strong existence
interval. For $J=0$, the data may be chosen radial.
\end{theorem}

Theorem~\ref{crit:main} gives this instability at the endpoint excluded from~\eqref{eq:parameter-regime}. At that endpoint the mass-preserving form has an additional null direction, so the kernel hypothesis of Proposition~\ref{prop:physical-isolation} fails. Lemma~\ref{crit:iso} instead uses the Bernoulli constant as a local parameter.
With the same central-density parameter in~\eqref{eq:intro-slope}
and~\eqref{eq:intro-cubic}, we obtain
\[
 \lambda'_+(0)=-\frac{6}{d_{\min}}
   \lim_{s\downarrow0}\frac{\mathcal F_J(\rho_s)-\mathcal F_J(R)}{s^3}.
\]

We next fix a star and vary the viscosities. For sufficiently small
nonzero $\kappa$, choose $\delta_\kappa>0$ so that the interval below
lies in the range of~\cite[Theorem 1.3]{source}. For
\[
 \mu_*^\kappa<\mu\le\mu_*^\kappa+\delta_\kappa<\mu_+,
\]
the viscous star is nonlinearly unstable, while the same inviscid
star is axisymmetrically spectrally stable
(Corollary~\ref{cor:viscous-inviscid}). For the viscosity limit,
we shorten this interval if necessary, as in~\cite[proof of Theorem 1.3 and Remark 7.6]{source}, so that the inviscid
form $Q_{\rm EP}$ in~\eqref{eq:sec-ep} is nonnegative on $X_0$
with kernel $\R\partial_zR$.

\begin{theorem}[Vanishing shear viscosity]\label{thm:intro-shear}
Fix one such star satisfying~\eqref{eq:sec-ep}. For $0\le b<\infty$
let $A(b)$ be the variational threshold in~\eqref{eq:sec-threshold}.
It is continuous and nonincreasing, with $0<A(b)\le A(0)=a_*<\infty$.
The unique positive eigenvalue satisfies
\begin{equation}\label{eq:intro-shear}
 \frac{\lambda(\nu_s,\nu_b)}{\nu_s}\longrightarrow A(b)
 \qquad(\nu_s\downarrow0,\ \nu_b>0,\ \nu_s\nu_b\to b).
\end{equation}
The ratio $\lambda/\nu_s$ increases strictly whenever $\nu_s$
decreases strictly and $\nu_s\nu_b$ does not increase.
\end{theorem}

The limit~\eqref{eq:sec-result} in Theorem~\ref{thm:sec-limit}
includes fixed positive bulk viscosity and simultaneous vanishing
of the two viscosities at arbitrary relative rates.

\subsubsection{Applications and further results}

\paragraph{Radial instability in the Jang--Tice energy.}\label{thm:intro-jt}
At a static spherical star, every growing axisymmetric mode is radial. When $m>0$,
the entire normalized material graph and its physical image are radial
(Proposition~\ref{prop:radiality}). For the unstable Lane--Emden
stars, we estimate the weighted energy $\mathcal E_{\rm JT}$
of Jang and Tice~\cite[(4-19)]{jt} along this graph. In the
unweighted auxiliary sums of orders five and seven we use the
velocity terms $E_a^{5,v}$ and $E_a^{7,v}$. The density terms with
weight $-1$ are retained. Section~\ref{sec:radial} specifies the
convention and the individual integrals.

Let~$P(\rho)=K\rho^\gamma$, $K>0$, with~\mbox{$6/5<\gamma<4/3$}. Cheng, Lin, and Wang~\cite[Remark 1.3]{clw} found exactly one growing mode under radial perturbations. We show that every spherical Lane--Emden star of finite positive central density has~$m=1$ in the full axisymmetric space and that its growing eigenvalue~$\lambda$ equals the rate of Jang and Tice~\cite[Theorems 1.1 and 2.1]{jt}.
There are $C>0$ and $0<\iota_0<\theta_0$ such that for each
$0<\iota\le\iota_0$, the initial amplitudes $b(0)=\pm4\iota$ on
the normalized curve of Corollary~\ref{cor:radial-curve} give radial solutions through and beyond
$T^\iota=\lambda^{-1}\log(\theta_0/\iota)$ with
\begin{equation}\label{eq:intro-jt}
 \mathcal E_{\rm JT}(0)^{1/2}\le C\iota,\qquad
 \left(\frac12\int_0^M |v(x,T^\iota)|^2\,dx\right)^{1/2}\ge\theta_0 .
\end{equation}
Here $x$ is enclosed mass and $v$ is the signed radial velocity.

Proposition~\ref{prop:poly-index} and Theorem~\ref{thm:jt} give
these bounds at the time specified in~\cite[Theorem 5.4]{jt}.
In this radial problem, $\lambda$ tends to the positive
inviscid growth rate as both viscosities vanish
(Proposition~\ref{prop:jt-visc}).

\paragraph{Unstable manifolds of arbitrarily large dimension.}\label{thm:intro-many}
The next example places local mass maxima in a region of high
unstable dimension (Theorem~\ref{thm:many}).

For $K,\rho_c>0$, consider the second pressure law
in~\cite[Example 5.7, (5.30)]{source},
\[
 P_2(\rho)=K\rho^{5/3}(1+\rho/\rho_c)^{-1/2}.
\]
For every pair of positive integers $N,p$ there are a compact interval
of positive central densities and $J_{N,p}>0$ such that, for each
$|J|<J_{N,p}$, the strong unstable manifold has dimension at least
$N$ throughout the interval. There are at least $p$ local mass maxima
in the interval, separated by local minima. The interval and the
angular momentum bound may depend on both integers.

\paragraph{Higher-order expansions and compatible initial data.}
For $m=1$, $N\ge2$, and $\mathsf E_{N+3}$, the compatible lift of
the normalized curve admits a Taylor expansion through order $N$
(Theorem~\ref{thm:jet-asymptotic}). For the prescribed polynomial initial deformation, we construct compatible data satisfying the constraints. The corresponding solutions differ from the polynomial path by at most a constant times~$(\delta e^{\lambda t})^{N+1}$ in~$H^3\times H^2\times H$
up to $T_\delta=\lambda^{-1}\log(\theta/\delta)$, with
$\|U(T_\delta)\|_H\ge\theta/2$ for the parameters of
Proposition~\ref{prop:finite-jet-comparison} and
Corollary~\ref{thm:kinetic}.

\paragraph{A softened pressure law.}
For $P(\rho)=K\rho^{5/3}(1+\rho/\rho_c)^{-5/12}$ in~\eqref{eq:softened-EOS},
Theorem~\ref{soft:thm:first} verifies the nondegenerate first maximum
of the spherical mass for every $K,\rho_c>0$. The local solution map
and, at positive index, the unstable graph are real analytic under
the fixed-star hypotheses (Proposition~\ref{prop:soft-analytic}).

\subsection{Outline of the proofs}

The map $\xi\mapsto C\xi=-\operatorname{div}(R\xi)$ connects the
energy of a density perturbation to the motion of the fluid.
Two displacements with the same $C\xi$ have the same second
variation of the energy minimized over velocities at fixed $J$.
Their viscous dissipation can differ. These two facts enter the
proofs in complementary ways.

At a fixed star we recover the constrained energy form by eliminating
the azimuthal velocity from the mode equations. We then show that
all $m=n^-(Q_J|_{X_0})$ growing directions in the energy space
give independent physical motions in the strong topology. Near the mass
maximum the first correction to the same form selects the displacement
of least effective dissipation for a prescribed density variation.
At the maximum itself the quadratic energy vanishes along the new
neutral direction. A comparison of two paths tangent to that direction
relates the cubic energy loss to the slope of the growth rate.

\hypersetup{bookmarksdepth=3}
\subsubsection{Energy at fixed angular momentum}\label{outline:energy}

At fixed $J$, completing the square in the inertial velocity gives
\[
 E=\mathcal F_J(\rho)+K_{\rm opt},\qquad
 \mathcal F_J(\rho)=\int\Phi(\rho)-\tfrac12\int\rho\Npot\rho
                       +\frac{J^2}{2I(\rho)} .
\]
The minimizing velocity is $(J/I(\rho))Qx$. The change of its angular
speed with $\rho$ accounts for the last term of the Hessian
$Q_J$ in~\eqref{eq:QJ}. Write $Q_0$ for the first two terms of
that form, evaluated at the same star.

The surface moves, and even a small deformation can give
$\rho-R$ infinite norm in $X=L^2(\Omega,h'(R)\,dx)$.
We differentiate the identity
$\int\rho\varphi=\int R\,\varphi(Y)$ on the fixed domain instead.
At $Y=\Id$ the variation in direction $\xi$ is $C\xi$,
with no surface measure since $R$ vanishes at the boundary.
Let $\Pi$ be the $H$-orthogonal projection onto $\operatorname{span}\{Qy\}$.
The linearized angular momentum constraint determines the rigid
part of the velocity by $(U,Qy)_H=-\omega\int r^2 C\xi$. Consequently, with
$E_0=\mathcal F_J(R)$, the material expansion
\eqref{eq:physical-material-Taylor} reads
\[
 E-E_0=\tfrac12 Q_J[C\xi]+\tfrac12\|(I-\Pi)U\|_H^2
            +O\big((\|\xi\|_{H^3}+\|U\|_H)^3\big).
\]
Only the linear variation enters the singular weighted norm.
In fact, $R\asymp d^\alpha$ at distance $d$ from the surface and
$\alpha=1/(\gamma-1)>1$. The estimate
\[
 h'(R)|C\xi|^2\le C\big(d^{\alpha+1}|D\xi|^2+d^{\alpha-1}|\xi|^2\big)
\]
from~\eqref{eq:lift-density-bound} gives a bounded map $C:H^1\to X$
throughout the range $6/5<\gamma<2$. In the linearized momentum
equation the identity $D^2w-D^2\Npot R+B^2=0$ cancels the terms
containing the Hessians of the equilibrium fields. The resulting
mechanical form tested against a displacement $\zeta$ is
$Q_0(C\xi,C\zeta)$ by~\eqref{eq:material-eulerian-form}. The
inertia term in $Q_J$ will reappear in the zero-frequency limit
of the azimuthal equation.

\subsubsection{A strong flow at the vacuum boundary}\label{outline:local}

Two features of the local problem dictate the choice of variables.
First, $R$ itself may fail to belong to $H^2$, as happens for
$\gamma=5/3$ because the second normal derivative is then of
order $d^{-1/2}$. We keep the enthalpy $w=h(R)$ fixed and write the scalar
factor in the pressure stress as $p(w,j)=jP(G(w)/j)$,
where $G=h^{-1}$ and $j=\det DY$. In the second $w$ derivative
the possibly singular $G''(w)=O(w^{\alpha-2})$ is multiplied by
$P'(G(w)/j)=O(w)$. Both terms in $p_{ww}$ are thus
$O(w^{\alpha-1})$.
The resulting estimates give $q$ derivatives of the stress into
$H^2$ and one more into $L^2$, with one direction allowed in $H^1$
in the latter estimate~\eqref{eq:two-norms}. Here $q=1$ under
\eqref{eq:eos} and $q\ge2$ under $\mathsf E_{q+2}$ of
Definition~\ref{def:B0-family}.
For gravity, pulling back the Poisson equation gives the $H^2$
bound. In the weaker estimate a variation $Z$ contributes
$Z(y)-Z(z)$ against a kernel of order $|y-z|^{-3}$. The $L^2$
translation estimate for $Z\in H^1$ gains one power of $|y-z|$,
leaving an integrable singularity (Lemma~\ref{packet:gravity}).

Second, the velocity must satisfy the traction condition on the
unknown surface. Write the momentum equation as
$\iota_R U_t+\mathcal A_Y U=\mathcal F(Y)$, where $\iota_R$ denotes
pairing in $H$, $\mathcal A_Y$ contains viscosity and Coriolis
acceleration, and $\mathcal F$ collects the remaining forces.
The free coordinate $W=cU-V$ of Sect.~\ref{sec:setup} separates
elliptic recovery from evolution. Substitution and differentiation give
\begin{align*}
 (c\iota_R+\mathcal A_Y)U&=\iota_R W+\mathcal F(Y),\qquad Y_t=U,\\
 (\iota_R W)_t+\mathcal A_Y W
   &=c\mathcal F(Y)-\mathcal F'(Y)U+\mathcal A'_Y[U]U .
\end{align*}
The shift $c>0$ controls rigid motions by Korn's inequality. The first equation imposes
traction at every time and recovers $U\in C H^2\cap L^2H^3$ from
$W\in C H\cap L^2H^1$ by~\eqref{eq:deformed-recovery}.
Here $C$ and $L^2$ preceding a space refer to time on $[0,T]$.
Freezing $\mathcal A_Y$ at $Y=\Id$ in the second equation leaves
a perturbation of size $O(\epsilon)$ on a path ball of radius
$\epsilon$. In $\mathcal F'(Y)U$ the weak estimate lets us use
the time supremum of the $H^2$ velocity norm, gaining $\sqrt T$
in $L^2$ in time. Integrating $Y_t=U$ gains the same factor from
$L^2H^3$. The bound $C(\epsilon+\sqrt T)$ yields a contraction
with $C^q$ dependence on the data. Differentiating the recovery
equation now gives $(c\iota_R+\mathcal A_Y)(U_t-cU+W)=0$,
so coercivity recovers the prescribed acceleration
(Theorem~\ref{thm:local}). By~\eqref{packet:trace} the normal
derivative of enthalpy at the moving boundary equals
$j^{1-\gamma}|(DY)^{-T}n|\partial_n w<0$, preserving the physical
vacuum.

\subsubsection{A single meridional equation for the growing modes}\label{outline:count}

We first count modes in the energy space $X\times H$. Let
$d[u]=\int\mathbb T(Du):D\overline u$ be the viscous form and
$D$ its nonnegative self-adjoint operator in $H$.
For $\operatorname{Re}s>0$, eliminating the density in the
resolvent gives a coercive velocity form up to the compact Newton
term. The gravitational bound~\eqref{eq:newton-displacement-bound}
gives invertibility for large real $s$, so analytic Fredholm theory
reduces the problem to isolated eigenvalues of finite multiplicity.

Split $u=p+b$ into its meridional part $p=p_r e_r+p_z e_z$
and its toroidal part $b=b_\theta e_\theta$ in cylindrical coordinates.
These parts are orthogonal for both $H$ and $d$, and $Cb=0$.
The opposite signs of the Coriolis couplings suggest reversing
the sign of the toroidal kinetic energy. For $x=(\sigma,p+b)$
the Hermitian form
\[
 [x,x]=-Q_0[\sigma]+\|p\|_H^2-\|b\|_H^2
\]
makes $A_E$ symmetric. For $A_E x=sx$, testing against the full
velocity cancels the Coriolis term upon taking real parts, giving
$(\operatorname{Re}s)(Q_0[\sigma]+\|u\|_H^2)=-d[u]$. Thus
\[
 [x,x]=2\|p\|_H^2+\frac{d[p]+d[b]}{\operatorname{Re}s}>0 .
\]
Indeed $p=0$ would force $\sigma=0$ by $s\sigma=Cp$ and then $b=0$.
Symmetry now gives $(s-\bar s)[x,x]=0$. A Jordan predecessor
would make $x$ orthogonal to itself. This proves reality and
semisimplicity (Lemma~\ref{lem:signature}).

For $s>0$ put $p=s\eta$, $J_{\rm t}\eta=\eta_r e_\theta$ and let
$D_{\rm t}$ be the toroidal restriction of $D$. The other two unknowns
are $\sigma=C\eta$ and $b=-2\omega s(s+D_{\rm t})^{-1}J_{\rm t}\eta$.
Substitution identifies the eigenspace with the kernel of the form
\begin{align*}
 \mathcal K_s[\eta]
   &=Q_0[C\eta]+s\,d[\eta]+s^2\|\eta\|_H^2\\
   &\quad+4\omega^2\big(s(s+D_{\rm t})^{-1}J_{\rm t}\eta,J_{\rm t}\eta\big)_H
\end{align*}
on axisymmetric meridional $H^1$ fields~\eqref{eq:index-K}.
As $s\downarrow0$, the multiplier $s/(s+t)$ at spectral value $t$
retains only $\ker D_{\rm t}=\operatorname{span}\{Qy\}$. Since
$\int r^2 C\eta=2(J_{\rm t}\eta,Qy)_H$, we recover precisely
\[
 4\omega^2\|\Pi J_{\rm t}\eta\|_H^2
   =\frac{\omega^2}{I_0}\left|\int r^2 C\eta\right|^2,\qquad
 \mathcal K_s[\eta]\downarrow Q_J[C\eta].
\]
Thus $n^-(\mathcal K_s)\le m$. Conversely, the variations $C\eta$
are dense in $X_0$. Indeed, if $f\in X$ annihilates the variations
supported in the interior, then $\nabla(h'(R)f)=0$ in $\Omega$.
Connectedness makes $f$ a multiple of the representative of the
mass functional (Lemma~\ref{lem:physical-dense-range}).
Approximating a basis of a maximal negative subspace gives $m$
negative directions for all small $s>0$. As $s$ increases, the
multiplier is nondecreasing and $s^2\|\eta\|_H^2$ increases strictly
for $\eta\ne0$. At each positive root the Fredholm gap off the
kernel preserves the other signs, so the index drops by the kernel
dimension. It ends at zero, giving the count in
Theorem~\ref{thm:direct-index}. The same form will yield the
growth rate in two different limits.

\subsubsection{From the energy spectrum to the strong unstable manifold}\label{outline:graph}

The map $T(\xi,u,v)=(C\xi,u)$ forgets stationary relabelings and
loses derivatives. Even on the quotient, the energy norm cannot
control the strong norm (Proposition~\ref{prop:no-inverse}).
We transfer the unstable projection by elliptic regularity and
estimate the complementary evolution directly in $\mathcal X_g$.

For strong resolvent data $(f_1,f_2,f_3)$, solve first in energy
variables with data $(Cf_1,f_2)$. At a regular point $s$ in the
right half-plane the principal stress in the velocity equation is
$s\mathbb T(Du)+RP'(R)\operatorname{div}u\,I$.
The first traction estimate gives $u\in H^2$, improving the body
force to $H^1$. The second gives $u\in H^3$, so
$\xi=(u+f_1)/s$ and $v=su-f_2$ recover the strong resolvent
\eqref{B1:resolvent-pencil}. Compatibility of the data ensures that
the derivative triple $(u,v,sv-f_3)$ also satisfies the linear
compatibility condition. Each growing eigenvector $(\sigma,u)$
at $s$ lifts to $(u/s,u,su)$. Denote this lift by $\mathscr L$ and
the energy projection by $P_E$. Contour integration gives
$TP_g=P_ET$. Since $\ker T$ consists of stationary vectors, the
lift is unique on the growing space and $P_g=\mathscr L P_E T$
(Proposition~\ref{B2:projection}).

In the linear coordinates $(\xi,W)$ put $L=(c+D+2B)^{-1}$.
The displacement equation contains $LW$. For $W\in H$, elliptic
recovery gives $LW\in H^2$, one derivative short of the displacement
norm. A second application of $L$ gives
$L^2W\in H^3$. Replacing $\xi$ by $\xi+L^2W$ cancels $LW$ upon
differentiation, since $L^2(D+2B)=L-cL^2$ on the operator domain.
The resulting generator is a bounded perturbation of
$\operatorname{diag}(0,-D)$ by~\eqref{eq:shear}. Analyticity and
the spectral bound on the complement give
\[
 \|S_g(t)(I-P_g)\|_{\mathcal X_g\to\mathcal X_g}
          \le C_\varepsilon e^{\varepsilon t}
          \qquad(t\ge0,\ \varepsilon>0).
\]
This estimate suffices even when the complementary spectrum
reaches zero.

Suppose $m>0$ and let $\lambda_*$ and $\Lambda$ be the smallest
and largest growing rates. Identify the free coordinates with
$\mathcal X_g$ by the linear chart of Sect.~\ref{sec:setup}.
Sample the flow at a short time step $\tau$, writing $x_k=x(k\tau)$.
The time map $F_\tau$ satisfies $DF_\tau(0)=S_g(\tau)$.
For $0<\varepsilon<\beta<\lambda_*$ solve
\[
 x_{k+1}=F_\tau(x_k)\quad(k<0),\qquad P_g x_0=a,\qquad
 \sup_{k\le0}e^{-\beta k\tau}\|x_k\|_{\mathcal X_g}<\infty .
\]
In the linearized recurrence we propagate the unstable component
backwards from $a$ and the complement forwards from the infinite
past. For instance, the contribution at time zero of complementary
data at $-n\tau$ is $O(e^{-(\beta-\varepsilon)n\tau})$, hence
vanishes as $n\to\infty$. The gaps $\lambda_*-\beta$ and $\beta-\varepsilon$ make
both sums converge. The inverse function theorem on this weighted
sequence space gives the $C^q$ graph $x_0=g(a)$.
For any small orbit of finite weighted norm, the nonlinear remainder
can be absorbed in the same estimate, bounding that norm by $C|a|$
as in~\eqref{eq:weighted-capture}. Uniqueness then identifies the
orbit and shows that different admissible weights give the same
local graph (Theorem~\ref{B2:manifold}).

\subsubsection{Physical coordinates, escape and exact amplitudes}\label{outline:rates}

Passing to physical motions requires a consistent choice of labels
along each past orbit and a way to distinguish graph points by
quantities independent of those labels.

For a physical orbit converging to the star at rate $\beta_0>0$
as $t\to-\infty$, choose representatives of size $O(e^{\beta_0 k\tau})$ at the sample
times. Evolving one representative to the next time and comparing
with the next choice gives a relabeling at $H^3$ distance
$O(e^{\beta_0 k\tau})$ from $\Id$. These distances are summable.
The composition estimate~\eqref{B1i:composition-bound} gives a
limiting relabeling whose inverse normalizes the lift by
$Y(t)\to\Id$ in $H^3$ as $t\to-\infty$. This fixes the labels
uniquely and retains the exponential rate. Using any
$0<\beta<\min(\beta_0,\lambda_*)$ puts the lift on the
graph in the distant past. Conservation and convergence there give
the constraints~\eqref{eq:setup-constraints}.

To distinguish graph points we use velocity alone. For any
$(\sigma,u)\in\operatorname{Ran}P_E$ the linear energy identity
integrated along its past orbit gives
\[
 Q_0[\sigma]+\|u\|_H^2=-2\int_{-\infty}^0 d[u(t)]\,dt .
\]
Thus $\sigma=0$ implies $u=0$. If $Cu=0$, apply this implication
to $A_E(\sigma,u)$ and use invertibility on the growing space.
Hence $Cu=0$ forces the entire state to vanish. In particular the
velocities $u_i$ of a real growing eigenbasis remain independent
modulo rigid rotation, since $C(Qy)=0$. Choose smooth compactly
supported tests $\psi_j$ with $(u_i,\psi_j)_H=\delta_{ij}$.
The observables $\int RU\cdot\psi_j(Y)$ are invariant under
relabeling and their derivative with respect to $a$ at $a=0$
is the identity in the lifted basis.
They give physical coordinates and have joint norm bounded away
from zero on a small parameter sphere. In a physical neighborhood
where their norm is smaller, the orbit cannot cross this sphere.
This gives a single neighborhood valid for all $\beta_0>0$
(Theorem~\ref{B2:physical-noexit}).

Quantitative estimates require a quadratic error even when the graph
is only $C^1$. On the normalized lift project $(C\xi,U)$ onto a
real growing eigenbasis $e_i^E=(\sigma_i,u_i)$ orthogonal for
the bracket of Sect.~\ref{outline:count}. Let $u_{\rm lin}$ be
the velocity from linear recovery at the same $(\xi,W)$. Writing
$u_i=p_i+b_i$ and $h_i=[e_i^E,e_i^E]>0$, the projection identity
$TP_g=P_E T$ gives
\[
 \mathbf y_i=\frac{[(C\xi,U),e_i^E]}{h_i},\qquad
 \mathbf y_i-a_i=\frac{(U-u_{\rm lin},p_i-b_i)_H}{h_i}.
\]
Subtracting the two traction equations and using the extra
derivative in the weak force norm gives
$\mathbf y=a+O(|a|^2)$ and $D_a\mathbf y=I+O(|a|)$.
Testing momentum against $p_i-b_i$ recovers
the bracket symmetry in the linear terms. With
$D_+=\operatorname{diag}(\lambda_1,\ldots,\lambda_m)$ the matrix
of growing rates, \eqref{eq:projected-dynamics} gives
\[
 \dot{\mathbf y}=D_+\mathbf y+N(\mathbf y),\qquad
 |N(\mathbf y)|\le C|\mathbf y|^2,\qquad
 \|DN(\mathbf y)\|\le C|\mathbf y|.
\]
Only one derivative of the coordinate change is needed to obtain
$\dot a=D_+a+O(|a|^2)$. In the Euclidean norm of the lifted
eigenbasis this gives
\[
 \lambda_*-C|a|\le\frac{d}{dt}\log|a|\le\Lambda+C|a| .
\]
If $T$ is the first contact time with a small sphere $|a|=r$,
the lower bound gives $\int_0^T |a(t)|\,dt\le 2r/\lambda_*$. Thus the integrated error
is $O(r)$ uniformly in the initial direction. Velocity independence
modulo rotation gives $K_{\rm opt}\asymp K_{\rm rel}\asymp |a|^2$
by~\eqref{eq:graph-optimized-kinetic}, proving the logarithmic
escape bounds of Corollary~\ref{thm:intro-exit}.

The same bounds identify the leading mode of every nonstationary
orbit in the past. Initially $\mathbf y(t)=O(e^{\nu t})$ with
$\nu=\lambda_*$. Since the nonlinear term is $O(e^{2\nu t})$,
each $e^{-\lambda_i t}\mathbf y_i(t)$ with $\lambda_i<2\nu$
has a limit. For $\lambda_i\ge2\nu$ integration from zero gives
$\mathbf y_i(t)=O((1+|t|)e^{2\nu t})$. If all the limits vanish,
we can replace $\nu$ by $3\nu/2$ and repeat. The lower bound
$|\mathbf y(t)|\ge c|a(0)|e^{\Lambda t}$ forces this process to
stop. The smallest rate with a nonzero limiting coefficient gives
the unique leading vector in~\eqref{eq:leading-past}.

On a band of fast modes we can recover all the amplitudes at once.
Choose $\lambda_f\in\Lambda_+$ with $2\lambda_f>\Lambda$.
Placing the sequence weight below $\lambda_f$ and above all omitted
rates gives an invariant graph tangent to the retained modes.
Its coordinates $Z=(\mathbf y_i)_{\lambda_i\ge\lambda_f}$ satisfy
$\dot Z=D_f Z+N_f(Z)$, where $D_f$ is the corresponding diagonal
block of $D_+$ and $N_f$ is the restricted nonlinear term. For
$\Lambda/2<\gamma_1<\lambda_f$, the orbit and its variations through
order $q$ are $O(e^{\gamma_1t})$ in the past. Consequently
\[
 \lim_{t\to-\infty}e^{-tD_f}Z(t)
       = Z(0)-\int_{-\infty}^0 e^{-tD_f}N_f(Z(t))\,dt
\]
defines $C^q$ coordinates tangent to the identity. Indeed a single
variation is multiplied by $DN_f(Z)=O(|Z|)$, and all other
differentiated terms contain at least two variations. The common
bound $Ce^{(2\gamma_1-\Lambda)t}$ is integrable. Time translation
gives exact linear evolution in these coordinates
(Theorem~\ref{thm:fast-band}). For $m=1$ the whole curve therefore
has amplitude $b(t)=b(0)e^{\lambda t}$. Integrating the leading
dissipation $d[u_1]b(t)^2$ from $-\infty$ yields~\eqref{eq:intro-energy}.

Under $\mathsf E_{N+3}$, the coefficients through order $N\ge2$
are obtained successively at the resolvent points $n\lambda$,
$2\le n\le N$. To use the polynomial approximation as initial data,
we keep its deformation, solve the traction problem for velocity
and restore angular momentum by adding a rigid rotation. For initial
amplitude $\delta$ both corrections are $O(\delta^{N+1})$.
The comparison in Appendix~\ref{sec:quant} bounds the error by
$C(\delta e^{\lambda t})^{N+1}$ up to a fixed small amplitude.

\subsubsection{The growth rate near the mass maximum}\label{outline:slope}

Fix the positive viscosities and a sufficiently small $J=\kappa$.
As the central density approaches the continued maximum from above,
the growing eigenvalue tends to zero, an endpoint of the essential
spectrum of the reduced energy generator.
To see the origin of this spectrum, remove the rigid motions by
the linearized constraints. In the weighted density variable
$\sqrt{h'(R)}\sigma$, the principal part of the continuity operator is
$-\sqrt{RP'(R)}\,\operatorname{div}$. For the viscous problem
$d(u,\varphi)=\int f\,\overline{\operatorname{div}\varphi}$,
where $d(\cdot,\cdot)$ denotes polarization and $f\in L^2$ is
axisymmetric, the interior equation gives
\[
 \Delta(\ell\operatorname{div}u-f)=0,\qquad \ell=\nu_b+4\nu_s/3 .
\]
The map from $f$ to this harmonic remainder is compact on
interior subdomains, and
$\sqrt{RP'(R)}$ makes its contribution uniformly small near the
surface. Eliminating the velocity thus reduces the density equation,
modulo compact terms, to multiplication by $s+RP'(R)/\ell$
(Proposition~\ref{prop:B3-essential-energy}). Since $RP'(R)$
vanishes at the surface, the neutral eigenvalue is not isolated.
To find the slope we follow the loss of
the negative direction of $\mathcal K_s$ for $s>0$.

Write $\delta=\mu-\mu_*^\kappa$, use a subscript $\delta$ for the
corresponding star, and let primes denote derivatives in the central
density at fixed $J$. The critical star has $\delta=0$.
Let $f_\delta=\partial_\mu R_\delta$ and let $-c_\delta$ be the
constant in~\eqref{eq:equilibrium}. Differentiating that equation,
including $\omega_\delta=J/I(R_\delta)$, gives
\[
 Q_{J,\delta}(f_\delta,\sigma)=-c'_\delta\int\sigma,\qquad
 \int f_\delta=M'_\delta .
\]
Here $\sigma$ is any real density variation, with no mass constraint.
At the maximum $M'_0=0$, so $f_*=f_0$ lies in the constrained
kernel. Centering removes the axial translation, leaving exactly
this direction (Proposition~\ref{prop:B3-neutral}). On the decreasing side,
the tangent must first be corrected to have zero mass. Put
$\widehat f_\delta=f_\delta-M'_\delta R_\delta/M_\delta$.
The cross term reverses the sign of the leading contribution.
\begin{align*}
 Q_{J,\delta}[\widehat f_\delta]
 &=-c'_\delta M'_\delta+2c'_\delta M'_\delta+O((M'_\delta)^2)\\
 &=k_{\rm turn}\delta+o(\delta),\qquad k_{\rm turn}=c'_0M''_0<0 .
\end{align*}

The second ingredient is the cost of producing this density change.
On the critical star let $D_{{\rm t},\perp}$ be the restriction of
$D_{\rm t}$ to the orthogonal complement of $Qy$, and put
$h_\eta=(I-\Pi)J_{\rm t}\eta$. The positive gap on this complement
allows us to expand the toroidal resolvent at zero. This gives
\[
 \begin{aligned}
 \mathcal K_s[\eta]&=Q_J[C\eta]+s D_*[\eta]+O(s^2)\|\eta\|_H^2,\\
 D_*[\eta]&=d[\eta]+4\omega^2(D_{{\rm t},\perp}^{-1}h_\eta,h_\eta)_H .
 \end{aligned}
\]
The first term is unchanged by adding any element of $\ker C$.
On reflection-equivariant meridional $H^1$ fields, Korn's inequality
makes $D_*$ coercive since reflection excludes axial translation.
Projecting a lift of $f_*$ orthogonally off $\ker C_0$ in this
inner product gives the unique minimizer $\eta_*$ of $D_*$ subject
to $C_0\eta_*=f_*$. Its cost is $d_{\min}$ in~\eqref{eq:min-damping}.
A lift is constructed in Sect.~\ref{outline:critical} below.

To see why this minimum enters the eigenvalue, identify nearby
stars by matching enthalpy levels in a surface collar. The density
weights then agree there, precisely where they are singular.
After transport, the coefficient of $s$ tends uniformly to $D_*$
on bounded $H^1$ sets by~\eqref{eq:damping-limit}. The density
form retains a positive gap on even zero-mass variations orthogonal
to $\widehat f_\delta$ by~\eqref{eq:gap-density}.

For small $\delta>0$ the transported meridional form~\eqref{eq:K-trans}
is nonnegative at its unique positive root $\lambda_\delta$.
Transporting $\eta_*$ gives density $\widehat f_\delta+O(\delta)$
in $X_\delta=L^2(\Omega_\delta,h'(R_\delta)\,dx)$ on the moving star.
Its energy
differs from that of $\widehat f_\delta$ by $O(\delta^2)$ since
the mixed term on zero-mass variations is $O(\delta)$ in operator
norm. For the reverse test take a real reflection-equivariant kernel
vector, normalized after pullback by $D_*[\eta_\delta]=1$. Write its density as
$a_\delta\widehat f_\delta+z_\delta$ with
$z_\delta\perp_{X_\delta}\widehat f_\delta$. The transport bounds
give $a_\delta=O(1)$. The gap and the lower bound on damping
give $\|z_\delta\|_{X_\delta}^2+\lambda_\delta
\le C\delta$. Testing on the minimizer and the kernel vector,
respectively, now gives
\[
 -\frac{k_{\rm turn}}{d_{\min}}+o(1)
       \le\frac{\lambda_\delta}{\delta}
       \le-k_{\rm turn}a_\delta^2+o(1).
\]
Along any subsequence with $a_\delta\to a$, a weak limit $\eta$
of the pulled-back vectors satisfies $C_0\eta=a f_*$ by~\eqref{eq:transport}.
Hence $a^2d_{\min}\le D_*[\eta]\le1$. The two bounds coincide in
the limit, proving~\eqref{eq:intro-slope}.

\subsubsection{Cubic energy loss and instability at the maximum}\label{outline:critical}

At the critical star $R=R_0$ the constrained quadratic form is
nonnegative. We exploit the same coefficient $k_{\rm turn}$ by
comparing two paths tangent to $f_*$. Let $t>0$ now denote an
increment in central density. The equilibrium path $R_t$ has mass
$M_t=M_0+\tfrac12 M''_0 t^2+o(t^2)$, whereas the admissible path
$\rho_t$ must have mass $M_0$ exactly. The difference in masses
determines the first nonzero energy change.

The minimization above provides an $H^1$ displacement. To control
the moving surface we construct a Lipschitz lift of the same
density tangent directly from the signed enthalpy
$q_t=-c_t+\Npot R_t+\tfrac12\omega_t^2r^2$ on the enclosing ball,
so $R_t=G(q_t)$ with $G$ extended by zero. Write
$g=\partial_t q_t|_{t=0}$. In a boundary collar use $w=q_0$ as
inward coordinate and integrate $-\operatorname{div}(R\eta)
=G'(w)g=f_*$ along the coordinate lines. The resulting quotient has denominator
equal to $G(w)$ times the coordinate Jacobian. Its numerator is
$O(G(w))$ since the remaining factors are bounded and
$\int_0^wG'(u)\,du=G(w)$. Integration by parts bounds the
normal derivative. The remaining
interior divergence problem is solvable because $\int f_*=0$
(Lemma~\ref{lem:critical-lift}).

Smooth the extended displacement at scale $\varepsilon$ with a
radial mollifier to preserve the symmetries, and set
\[
 Y=\Id+t\eta_\varepsilon,\qquad \rho_t(Y)\det DY=R .
\]
The commutator estimate~\eqref{crit:comm} gives
$\|h(\rho_t)-q_t\|_{L^\infty(Y\Omega)}=O(t\varepsilon+t^2)$.
Its square must be $o(t^3)$, requiring $\varepsilon=o(\sqrt t)$.
At this scale the elementary estimate
$t\|D^3\eta_\varepsilon\|_2\le Ct\varepsilon^{-2}$ does not give
convergence of $Y$ in $H^3$. Cancellation in the differentiated
mollifier supplies the missing factor,
\[
 t\|D^3\eta_\varepsilon\|_2\le
 Ct\varepsilon^{-2}\sup_{|h_1|\le\varepsilon}
        \|D\eta(\cdot-h_1)-D\eta\|_2 .
\]
Translation continuity permits $\varepsilon/\sqrt t$ to tend to
zero slowly enough that the right side and $t/\varepsilon$ both
tend to zero (Lemma~\ref{crit:smooth}).

Since $G'$ is bounded, the squared enthalpy error controls both
$|\rho_t-R_t|^2$ and $\Phi(\rho_t)-\Phi(R_t)-q_t(\rho_t-R_t)$
on $Y\Omega$, even where $q_t<0$. The part of the comparison
star outside $Y\Omega$ lies in a shell of thickness $O(t)$ where
$R_t=O(t^\alpha)$. There the integrated internal energy remainder
and the squared $L^2$ density error are $O(t^{\alpha+2})$ and
$O(t^{2\alpha+1})$, both $o(t^3)$ since $\alpha>1$.
The Newton and inertia remainders are quadratic in the $L^2$
density error. The linear term is $-c_t\int(\rho_t-R_t)$.
Since the energy derivative along the equilibrium family is
$-c_tM'_t$, integration by parts cancels the endpoint term.
\begin{align*}
 \mathcal F_J(\rho_t)-\mathcal F_J(R)
  &=-\int_0^t c_u M'_u\,du+c_t(M_t-M_0)+o(t^3)\\
  &=\int_0^t c'_u(M_u-M_0)\,du+o(t^3)
    =\tfrac16 k_{\rm turn}t^3+o(t^3).
\end{align*}
The rigid velocity $(J/I(\rho_t))Qx$ realizes this energy with zero
strain. The bound $\|\nabla\log\det DY\|_\infty=O(t/\varepsilon)$
ensures convergence of the compatible acceleration.

To turn the energy deficit into escape, we need isolation at the
critical mass. We allow mass to vary and prescribe the Bernoulli
constant. In the centered equilibrium problem, testing the
linearization against $f_*$ forces the mass variation to vanish
because $c'_0>0$. Fixing the constant then excludes $f_*$ itself,
and centering excludes translation. The implicit function theorem
places nearby centered equilibria on the known family, where the
strict mass maximum singles out $R$ (Lemma~\ref{crit:iso}).

If a solution stayed nearby, uniform local existence would allow
indefinite continuation. Dissipation on late unit intervals would
tend to zero. Korn's inequality controls velocity relative to rigid
rotation, and only this relative velocity transports an axisymmetric
density. Compactness then gives a time-independent limiting density
on a subsequence of translated intervals. Strong space-time $L^2$
convergence of $\sqrt{\rho}(1,v)$ passes both momentum flux and
kinetic energy to the limit. The limiting momentum equation identifies a rigid equilibrium,
whose density must be $R$ by isolation. The mean energy would approach $E_0$,
contradicting its strict initial deficit and monotonicity
(Proposition~\ref{prop:physical-limit}). This argument also applies
to the quadratic deficit at an isolated star of positive index.

\subsubsection{The growth rate as shear viscosity vanishes}\label{outline:shear}

Now fix a rotating star of index one on the decreasing branch,
with $J\ne0$ and the inviscid form $Q_{\rm EP}$ nonnegative on
$X_0$ with kernel $\R\partial_zR$ as in~\eqref{eq:sec-ep}.
The small-frequency expansion used at the mass maximum depends
on a gap in the toroidal operator. This gap shrinks with $\nu_s$,
since toroidal fields are divergence free and
$D_{\rm t}=\nu_sD_1$, where $D_1$ is the unit-shear operator.
The scale $s=a\nu_s$ keeps the entire toroidal resolvent in the
limit. Splitting $d=\nu_s d_s+\nu_b d_b$ into the unit shear and
bulk forms, with $d_b[\eta]=\int|\operatorname{div}\eta|^2$, gives
\begin{align*}
 \mathcal K_{a\nu_s}[\eta]
   &=B_a[\eta]+a\nu_s\nu_b\,d_b[\eta]
           +\nu_s^2\big(a\,d_s[\eta]+a^2\|\eta\|_H^2\big),\\
 B_a[\eta]&=Q_0[C\eta]+4\omega^2
      \big(a(a+D_1)^{-1}J_{\rm t}\eta,J_{\rm t}\eta\big)_H .
\end{align*}
As $\nu_s\downarrow0$, suppose $\nu_s\nu_b\to b\in[0,\infty)$.
Let $A(b)$ be the supremum of the $a>0$ for which $B_a+ab\,d_b$ has a negative direction among
centered meridional fields, i.e., $(\eta,e_z)_H=0$. A fixed
negative test for $Q_J[C\eta]$ remains negative for small $a$,
so $A(b)>0$.

The difficulty in proving finiteness is that the negative tests
may vary with $a$. If $B_{a_n}[\eta_n]<0$ for $a_n\to\infty$,
normalize $\sigma_n=C\eta_n$ in $X$ to have norm one and take a
weak limit $\sigma$. This gives no uniform control of
$u_n=J_{\rm t}\eta_n$. For a fixed test $v_g=g(r)e_\theta$,
with $g$ smooth and compactly supported between the axis and
the equatorial radius $L$, completing the square gives
\[
 \big((I+D_1/a_n)^{-1}u_n,u_n\big)_H
 \ge 2(u_n,v_g)_H-\|v_g\|_H^2-a_n^{-1}d_s[v_g].
\]
Write $2\pi m_f(r)$ for the mass of $f$ inside the cylinder of
radius $r$. Testing $C\eta_n$ against a primitive of $g$ gives
$(u_n,v_g)_H=-2\pi\int_0^L m_{\sigma_n}g\,dr$, while
$\|v_g\|_H^2=2\pi\int_0^L m_R'g^2\,dr$.
For fixed $g$, the linear term thus passes to the weak density
limit and $a_n^{-1}d_s[v_g]\to0$. Only after taking the lower
limit do we optimize in $g$. Approximating $-m_\sigma/m_R'$
by these tests in $L^2((0,L),m_R'\,dr)$ gives the inviscid
column term $8\pi\omega^2\int_0^L m_\sigma^2/m_R'\,dr$ as a lower
bound for the limiting rotational contribution.
Compactness of the Newton term now gives
\[
 0\ge 1-\|\sigma\|_X^2+Q_{\rm EP}[\sigma].
\]
Both $1-\|\sigma\|_X^2$ and $Q_{\rm EP}[\sigma]$ are nonnegative. Hence $\sigma$ is a
unit translation mode, which contradicts centering since
$\int z\partial_zR=-M$ (Lemma~\ref{lem:sec-finite}).

The scaled form loses its last negative direction at $a=\lambda/\nu_s$.
For $a<A(b)$ a fixed negative test persists for small $\nu_s$.
For $a>A(b)$ choose $A(b)<a'<a$. Eventually
$a\nu_s\nu_b\ge a'b$, even if the product tends to a positive $b$
from below. Monotonicity bounds the scaled form below by
$B_{a'}+a'b\,d_b\ge0$. This proves~\eqref{eq:intro-shear}.
The same comparisons give continuity of $A$. Decreasing $\nu_s$
strictly while keeping $\nu_s\nu_b$ nonincreasing makes the scaled
form strictly negative on the old kernel vector, so the ratio
$\lambda/\nu_s$ increases strictly.

\subsubsection{Spherical stars and the choice of pressure law}\label{outline:examples}

For the spherical problem let $r$ denote distance from the center.
For central enthalpy
$a=h(\mu)$ let $w(r,a)$ solve
\[
 w_{rr}+2r^{-1}w_r+4\pi G(w)=0,\qquad w(0,a)=a,\quad w_r(0,a)=0 .
\]
If $L(a)$ is its first zero, the mass is
$M_0(G(a))=-L(a)^2 w_r(L(a),a)$.

At a static spherical star, the degree-one translation mode
provides a positive radial weight $-R'$ for estimating the Newton
kernel in every spherical harmonic of degree at least one.
This gives $Q_0\ge0$ on densities of zero spherical average.
Testing a growing mode after subtracting its rotation average
forces the remainder to vanish. Uniqueness in the sequence
construction then makes the entire unstable graph radial
(Proposition~\ref{prop:radiality}).

For $P(\rho)=K\rho^\gamma$, $6/5<\gamma<4/3$, the infinitesimal
dilation of the Lane--Emden enthalpy has one interior zero.
Requiring the Newton potential of a radial zero-mass variation
to vanish there gives a ground state identity on each side of
the zero, so $Q_0$ is nonnegative under this one additional
condition. The displacement $\xi(y)=y$ gives
$Q_0[C\xi]=3(3\gamma-4)\int P(R)<0$. Thus $m=1$ even in the full
axisymmetric class. On the resulting curve, comparison at equal
enclosed mass gives the relative density change $j^{-1}-1$.
Hydrostatic balance in~\eqref{eq:jt-key} controls
$R^{-1}\nabla\partial_t\log j$ in $H^1$ by $C|b(t)|$.
Integration from the infinite past using the exact amplitude law
gives the singularly weighted bounds needed for the Jang--Tice
energy in~\eqref{eq:intro-jt}.

For the softened law~\eqref{eq:softened-EOS} with exponent
$-5/12$ on $1+\rho/\rho_c$, the mass increases
at small central density and tends to zero at high density.
At the first stationary point the derivative $\partial_a w$
changes sign, which obscures the sign of the curvature in
\eqref{eq:softened-curvature-test}. Instead we vary the volume of
each shell at fixed enclosed mass. Its first variation is negative
in the interior up to this point. The flux identity~\eqref{soft:eq:flux}
eliminates the second volume variation from the interior and
retains the second mass derivative at the surface. Two integrations
by parts in~\eqref{soft:eq:cubic} use the strict decrease of
$\rho P'(\rho)/P(\rho)$ and the bounds of Lemma~\ref{soft:lem:control}
to give $M_0''(\mu_*)<0$. This verifies the hypothesis needed to
continue the maximum to small angular momentum.

Changing this exponent to $-1/2$ gives~\eqref{eq:many-eos}.
Now $G(a)$ grows like a positive
multiple of $a^6$. With $L_a^2=a/(4\pi G(a))$, the profiles
$w(L_at,a)/a$ converge on compact intervals to the regular solution
$u$ of $u''+2u'/t+u^6=0$, $u(0)=1$, $u'(0)=0$.
In logarithmic radius $\tau=\log t$, the damped equation for
$t^{2/5}u$ gives $6t^2u^5\to36/25$. The significance of this
constant is seen by taking $\phi(t)=t^{-1/2}\eta(\log t)$,
where $\eta$ is smooth and compactly supported. Then
\[
 \int_0^\infty (|\phi'|^2-6u^5\phi^2)t^2\,dt
   =\int_{\R}\big(|\partial_\tau\eta|^2+
                (\tfrac14-6t^2u^5)\eta^2\big)\,d\tau .
\]
Since $36/25>1/4$, we can fix $N+1$ disjoint long intervals with
negative tests before taking $a$ large. For every nonzero combination
$\varphi$ of the rescaled tests on the star we then have
$\int G'(w)\varphi^2>(4\pi)^{-1}\int|\nabla\varphi|^2$.
With $\sigma=G'(w)\varphi$, testing the Poisson equation against
$\varphi$ gives
\[
 \|\sigma\|_X^4=\left(\int \sigma\varphi\right)^2
 \le \frac{1}{4\pi}\int|\nabla\varphi|^2\int\sigma\Npot\sigma .
\]
Thus $Q_0[\sigma]<0$. Imposing zero mass leaves at least $N$
negative directions.

Finally put $z(r,a)=\partial_a w(r,a)$, differentiating at fixed
radius. In logarithmic radius the equation for $t^{1/2}z(L_at,a)$
has coefficient converging on compact intervals to $6t^2u^5-1/4$.
This limit is bounded below by a positive constant for all large
$t$. Sturm comparison therefore forces arbitrarily many zeros as
$a$ increases. The angle of $(z,-r^2z_r)$ increases with $r$ and
becomes unbounded at the surface as $a$ grows. There the second
component is the mass derivative in $a$, so continuity gives
alternating signs. A finite selection of these signs and the lower index
bound on the chosen compact interval persist for small $|J|$.
This yields the repeated mass maxima of Theorem~\ref{thm:many}
in a region of arbitrarily large unstable dimension.
\hypersetup{bookmarksdepth=2}

\subsection{Organization and notation}

The paper is organized as follows. In Sect.~\ref{sec:maps}, we
estimate pressure and gravity in material coordinates. In Sect.~\ref{sec:local-foundation}, we prove the traction estimates and
construct the local flow. In Sect.~\ref{sec:physical}, we define
the physical phase space and prove the energy criterion. In Sect.~\ref{sec:strong-foundation}, we count the growing modes and
establish analyticity in the strong space.
In Sect.~\ref{sec:B2}, we construct the unstable manifold and
characterize the solutions on its physical image by their exponential convergence to the equilibrium as~$t\to-\infty$. In Sect.~\ref{sec:B1-intrinsic},
we normalize the one-dimensional curve.

In Sect.~\ref{sec:B3}, we analyze the spectrum near zero and compute
the right derivative of the growth rate. In Sect.~\ref{sec:critical},
we prove instability at the continued mass maximum. Section~\ref{sec:secular}
treats the small-shear limit. Section~\ref{sec:eos-application} applies
the results to a softened pressure law. In Sect.~\ref{sec:radial},
we analyze radial instability and construct examples of arbitrarily
large index. Appendix~\ref{sec:differential} records the path norm
and the differential of the local flow. Supplement~\ref{sec:supplement}
treats comparison with forced paths on general compact time intervals.
In Appendix~\ref{sec:quant}, we derive finite expansions and
construct compatible initial data. In Appendix~\ref{sec:curvature}, we verify
the nondegenerate first mass maximum for~\eqref{eq:softened-EOS}.

\paragraph{Notation.}
We use $C H^k=C(I;H^k(\Omega))$ and $L^pH^k=L^p(I;H^k(\Omega))$ on the time interval in question. In inequalities, $C$ and~$c$ denote positive constants whose values may change from line to line. The shift $c$ in the compatibility chart is fixed. Complex inner products are linear in their first argument. The index $n^-$ counts the maximal dimension of a subspace on which the quadratic form is strictly negative away from zero. We use $\beta$ for a spatial H\"older exponent in the geometric hypotheses and, independently, for a temporal decay rate in the manifold estimates.

%============================================================================
\section{Pressure and gravity in material coordinates}\label{sec:maps}
\subsection{Pressure and the vacuum boundary}\label{sec:pressure}
Throughout this section we assume~\eqref{eq:eos} and the geometric hypotheses of Sect.~\ref{sec:setup}. In particular, $\alpha=(\gamma-1)^{-1}>1$, the enthalpy~$w=h(R)$ vanishes transversely at the boundary, and~$R=G(w)$. The reference density ranges over $[0,\|R\|_\infty]$, and the Jacobian~$j$ ranges over a fixed compact interval~$\mathcal J\Subset(0,\infty)$ containing $1$ in its interior.

Put $A_0=K\gamma/(\gamma-1)$. Integrating $P'(s)/s$ gives the first expansion below.
For $t=h(s)$ this first yields $s\asymp t^\alpha$, so
$s^{a_0}=O(t^{\alpha a_0})$ in the inverse relation. Differentiating
$h(G(t))=t$ at positive $t$ in the range of $h$, we obtain, as $s,t\downarrow0$,
\begin{align*}
 h(s)&=A_0s^{\gamma-1}(1+O(s^{a_0})),\qquad
 G(t)=A_0^{-\alpha}t^\alpha(1+O(t^{\alpha a_0})),\\
 G'(t)&=\frac{G(t)}{P'(G(t))}
       =\alpha A_0^{-\alpha}t^{\alpha-1}(1+o(1)),\\
 G''(t)&=\frac{G(t)\{P'(G(t))-G(t)P''(G(t))\}}{P'(G(t))^3}
       =\alpha(\alpha-1)A_0^{-\alpha}t^{\alpha-2}(1+o(1)).
\end{align*}
For $p\in\partial\Omega$ and $x=p-s n(p)$ in a normal collar, set
$\kappa(p)=-\partial_nw(p)$. Compactness gives $\inf_p\kappa(p)>0$.
Since $w(x)=\kappa(p)s+O(s^2)$ and $s=d(x)$,
\begin{align*}
 R(x)&\asymp s^\alpha,\qquad |DR(x)|\le C s^{\alpha-1},\\
 \partial_s^2 R(x)&=G''(w)(\partial_sw)^2+G'(w)\partial_s^2 w
 \sim\alpha(\alpha-1)\left(\frac{\kappa(p)}{A_0}\right)^\alpha s^{\alpha-2}.
\end{align*}
The bound on $DR$, together with $R=O(d^\alpha)$ and $\alpha>1$,
shows that the zero extension $R_{\mathrm{ext}}$ belongs to
$C^1_c(\R^3)\subset W^{1,\infty}(\R^3)$ and has zero gradient on the surface.
In fact $R\in H^2(\Omega)$ exactly when $\alpha>3/2$. The chain rule
gives $|D^2R|\le Cs^{\alpha-2}$, while the normal asymptotic gives
a matching lower bound in the collar. The volume factor in normal
coordinates is bounded above and away from zero. Hence the relevant
integral is $\int_0^{s_0}s^{2\alpha-4}\,ds$, which diverges
logarithmically at $\gamma=5/3$ and as a power for $\gamma>5/3$.

\begin{lemma}\label{packet:pressure}
In the pressure formulas $r$ denotes the scalar density $G(w)$. Set $s=r/j$ and $p(w,j)=jP(s)$. For nonnegative integers $m,k$ with $m\le2$
and $m+k\le3$,
\begin{equation}\label{packet:weightedp}
 |\partial_w^m\partial_j^k p(w,j)|\le Cw^{\alpha+1-m}.
\end{equation}
These derivatives extend continuously to $w=0$. For $Y=\Id+\xi$ in
a sufficiently small $H^3$ ball about $\Id$, the map
$Y\mapsto p(w,\det DY)(DY)^{-T}$ is $C^1$ into $H^2$.
For pairs of maps in this ball, it is locally Lipschitz from the
$H^2$ deformation norm into $H^1$. Its derivative satisfies
\begin{align}
 \|DS_p(Y)Z\|_{L^2}&\le C\|Z\|_{H^1},\label{packet:weakp}\\
 \|(DS_p(Y_1)-DS_p(Y_2))Z\|_{L^2}
 &\le C\|Y_1-Y_2\|_{H^3}\|Z\|_{H^1}.\notag
\end{align}
In the weaker target $L^2$, the second derivative satisfies
\begin{equation}\label{packet:weakp2}
 \|D^2S_p(Y)[\eta,Z]\|_{L^2}
 \le C\|\eta\|_{H^3}\|Z\|_{H^1}.
\end{equation}
This mixed operator is continuous in $Y$ in the $H^3$ topology.
Here~\eqref{packet:weakp2} concerns differentiability of
$Y\mapsto DS_p(Y)$ with values in $\mathcal L(H^1,L^2)$.
Furthermore $p_0=P(R)$ and $q_0=RP'(R)$ are nonnegative and belong
to $C^2(\overline\Omega)\subset W^{2,\infty}(\Omega)$. Both coefficients
and all their derivatives through order two vanish on $\partial\Omega$.
\end{lemma}

\begin{proof}
Use the bounds for $G,G',G''$ above and let $N\ge3$ be an integer.
We count the derivatives in a form that also applies to higher orders. If~$s^\ell |P^{(\ell)}(s)|\le C_\ell s^\gamma$ near zero for~$0\le\ell\le N$, then for~$0\le k\le N$ the derivative~$\partial_j^k p$ is a linear combination of~$j^{1-k}s^\ell P^{(\ell)}(s)$, $\ell\le k$. Indeed~$j\partial_j$ acts on functions of~$s=r/j$ as~$-s\partial_s$ at fixed~$r$. Taking~$i$ derivatives in~$r$ gives terms proportional to
\begin{equation*}
 j^{1-k-i}s^{\ell-a}P^{(\ell+i-a)}(s)=O(r^{\gamma-i}),
 \qquad 0\le a\le\min(i,\ell),\quad k+i\le N\,,
\end{equation*}
uniformly on the fixed positive~$j$ interval. For~$m=1,2$ with~$k+m\le N$, the respective bounds for~$\partial_w^m\partial_j^k p$ follow from
\begin{equation*}
 r^{\gamma-1}|G'|=O(w^\alpha),\qquad
 r^{\gamma-2}|G'|^2+r^{\gamma-1}|G''|=O(w^{\alpha-1})\,.
\end{equation*}
Thus \eqref{packet:weightedp} holds for $m\le2$ and $m+k\le N$
under the indicated weighted bounds and $C^N$ regularity at positive
densities. For $N=3$ these follow from \eqref{eq:eos} and the
interior hypotheses. All exponents are positive. In particular,
for $k\le N-2$, $b=\partial_j^kp$ has a $C^2$ extension by zero
to $w<0$, since every coefficient of order at most two tends to
zero uniformly in $j$. Integration in $w$ identifies the derivative
values at $w=0$.

For each such $b$, the second weak spatial derivative of $b(w,j)$ is the sum of
\begin{equation}\label{packet:composition}
 b_{ww}Dw\otimes Dw+b_{wj}(Dw\otimes Dj+Dj\otimes Dw)
 +b_{jj}Dj\otimes Dj+b_wD^2w+b_jD^2j.
\end{equation}
Indeed, for $j_n\to j$ in $H^2$ the Jacobians converge uniformly
and lie in a slightly larger compact positive interval for large $n$.
All coefficients converge uniformly. Since $Dj_n\to Dj$ in $L^4$
and $D^2j_n\to D^2j$ in $L^2$, the products in
\eqref{packet:composition} converge in $L^2$. Smooth approximation
therefore proves the formula, continuity into $H^2$ and boundedness
on the fixed ball. Apply this first with $b=p$ and $b=p_j$.
The identity
\begin{equation}
 p(w,j+k)-p(w,j)-p_j(w,j)k
 =\int_0^1[p_j(w,j+\tau k)-p_j(w,j)]k\,d\tau
\end{equation}
and the $H^2$ algebra property show Fr\'echet differentiability.
The determinant and inverse matrix maps are smooth in the $H^2$
algebra, proving the asserted $C^1$ pressure map.
For a matrix increment $E$, write $N_F=F^{-T}$ and
$\tau_E=\Tr(F^{-1}E)$. Differentiation gives
\[
 \begin{gathered}
 D_FN_F[E]=-N_FE^TN_F,\qquad D_Fj[E]=j\tau_E,\\
 DS_p(Y)Z=jp_j(w,j)\tau_{DZ}N_F-p(w,j)N_F(DZ)^TN_F.
 \end{gathered}
\]
In particular, at $Y=\Id$ they give
\[
 DS_p(\Id)Z=P(R)\big((\operatorname{div} Z)I-(DZ)^T\big)
                -RP'(R)(\operatorname{div} Z)I.
\]

The~$H^2$ coefficients in this derivative act boundedly on~$H^1$ by the product rule and~$\|Da\,b\|_2\le\|Da\|_3\|b\|_6$ for~$a\in H^2$, $b\in H^1$. Integration along the segment between maps therefore gives the~$H^1$ Lipschitz estimate.

For the weaker target, put~$\mathscr S(r,F)=p(w,\det F)F^{-T}$, $r=G(w)$. Its first two matrix derivatives are continuous on the compact coefficient range, including vacuum, since differentiating the formula for~$DS_p$ uses only smooth matrix factors and~$p,p_j,p_{jj}$. Their uniform bounds applied to~$DZ\in L^2$ and, in the second derivative,~$D\eta\in L^\infty$ give~\eqref{packet:weakp} by integration along a segment and~\eqref{packet:weakp2} directly. If~$\omega$ is a modulus of continuity of~$D_F^2\mathscr S$, the remainder after linearizing~$DS_p(Y+\eta)Z$ at~$Y$ has~$L^2$ norm at most~$\omega(\|D\eta\|_\infty)\|D\eta\|_\infty\|DZ\|_2$. This proves differentiability and continuity in the mixed operator norm.
In particular, $S_p(Y)$ and $DS_p(Y)\eta$ for $\eta\in H^3$ have zero Sobolev trace. They are continuous $H^2$ fields whose coefficients vanish at $R=0$.

Finally $p_0=p(w,1)$ and $q_0=p(w,1)-p_j(w,1)$.
For $i=0,1,2$ the $i$th derivatives of both functions of $w$
are $O(w^{\alpha+1-i})$ by \eqref{packet:weightedp}. Composition
with $w\in C^2(\overline\Omega)$ gives the stated vanishing at the
boundary. Positivity in the interior follows from $P(0)=0$ and $P'>0$.
\end{proof}

\begin{definition}
For a vector field of the form $A+B$ on $\Omega$, where
$A\in C(\overline\Omega;\mathbb R^3)$ and $B\in H^1_0(\Omega;\mathbb R^3)$,
define its boundary trace to be $A|_{\partial\Omega}$.
The trace is independent of the decomposition, since a continuous function in
$H^1_0$ has zero boundary value. This definition agrees with the
Sobolev trace whenever the vector field itself belongs to $H^1$.
\end{definition}

\begin{lemma}\label{packet:vacuum}
Let $Y=\Id+\xi$, where $\|\xi\|_{H^3}$ is sufficiently small. Put
$F=DY$, $j=\det F$, and $\rho\circ Y=R/j$. Then $Y$ is an orientation-preserving
$C^1$ diffeomorphism, $j$ is bounded above and away from zero, and
$\rho(x)\asymp\operatorname{dist}(x,\partial Y(\Omega))^\alpha$
for $x\in Y(\Omega)$.
The pulled-back physical enthalpy gradient belongs to
$C(\overline\Omega)+H^1_0(\Omega)$, in the sense of the preceding
definition, and
\begin{align}
 \operatorname{Tr}_{\partial\Omega}[(\nabla_xh(\rho))\circ Y]
 &=j^{1-\gamma}F^{-T}Dw,\label{packet:trace}\\
 n_Y\circ Y&=F^{-T}n/|F^{-T}n|,\notag\\
 (\partial_{n_Y}h(\rho))\circ Y
 &=j^{1-\gamma}|F^{-T}n|\partial_nw<0.\notag
\end{align}
The last identity also gives the classical one-sided normal derivative
of the continuous enthalpy at each boundary point. We interpret the
gradient trace in~\eqref{packet:trace} as in the preceding definition.
All distance and sign bounds are uniform on a fixed small $H^3$ ball.
\end{lemma}

\begin{proof}
The extension of a small $H^3$ displacement has small $C^1$ norm.
Choose a compactly supported extension with
$\|D\widetilde\xi\|_\infty<1/2$. The global map $\Id+\widetilde\xi$
is bi-Lipschitz. Indeed, inversion at $x$ amounts to the contraction
$y\mapsto x-\widetilde\xi(y)$ on $\R^3$. The determinants of
$I+tD\widetilde\xi$ are positive by continuity for $0\le t\le1$.
The inverse function theorem gives the asserted $C^1$ diffeomorphism.
Bi-Lipschitz comparison of boundary distance and $R\asymp d^\alpha$
give the density rate.
Indeed, writing $d_Y(x)=\operatorname{dist}(x,\partial Y(\Omega))$
and taking infima over $z\in\partial\Omega$ in the two Lipschitz
inequalities for $Y(y)-Y(z)$ gives
\[
 \tfrac12d(y)\le d_Y(Y(y))\le\tfrac32 d(y),\qquad
 2^{-3}\le j(y)\le(3/2)^3,\qquad
 \rho(Y(y))=G(w(y))/j(y).
\]
The determinant bounds follow by applying the same inequalities to
the singular values of $F$.

Set $r=G(w)$, $e(w,j)=h(r/j)$ and $\varepsilon_0=\alpha a_0>0$.
For $w>0$ the exact identities
\begin{align}
 e_w&=\frac{P'(r/j)}{P'(r)},&
 e_j&=-\frac{P'(r/j)}j,\label{packet:e-derivs}\\
 e_{jw}&=-\frac{rP''(r/j)}{j^2P'(r)},&
 e_{jj}&=\frac{P'(r/j)+(r/j)P''(r/j)}{j^2}\notag
\end{align}
imply uniformly for $j\in\mathcal J$ that
\begin{align}
 e_w&=j^{1-\gamma}+O(w^{\varepsilon_0}),\label{packet:e-est}\\
 e_j&=(1-\gamma)j^{-\gamma}w+O(w^{1+\varepsilon_0}),\notag\\
 |e_{jw}|&\le C,\qquad |e_{jj}|\le Cw,\qquad |e_j|\le Cw.\notag
\end{align}
In the first quotient of \eqref{packet:e-derivs} the leading powers
give $j^{1-\gamma}$ and the relative error is $O(r^{a_0})$.
The leading term of $-P'(r/j)/j$ is $-j^{-\gamma}K\gamma r^{\gamma-1}$.
Using $r^{a_0}=O(w^{\varepsilon_0})$ and the expansion for $h(r)$
above gives the first two estimates. The last bounds follow from
$sP''(s)=O(s^{\gamma-1})$ for $s=r/j$.

Since $e(0,j)=0$ and both first derivatives extend continuously by~\eqref{packet:e-est}, $e$ is $C^1$ on the closed coefficient range. The Sobolev chain rule gives
\begin{equation}\label{packet:grad-e}
 D[e(w,j)]=e_w(w,j)Dw+e_j(w,j)Dj.
\end{equation}
The first summand is continuous up to the boundary, with value
$j^{1-\gamma}Dw$. Let $b=e_j(w,j)$. By \eqref{packet:e-est},
$|b|\le Cd$. On every compact interior subset the chain rule gives $Db=e_{jw}Dw+e_{jj}Dj$. The bounds in~\eqref{packet:e-est} place this distributional derivative in $L^6(\Omega)$.
Since $Dj\in L^6$ on a bounded domain, the matrix with entries
$\partial_l(b\partial_i j)=(\partial_i j)(\partial_l b)+b\partial_{li}j$
belongs to $L^2$. Thus $D(bDj)=Dj\otimes Db+bD^2j$ and $bDj\in H^1$.
To prove that $bDj$ has zero trace, choose a cutoff
$\chi_\epsilon$ that vanishes
for $d<\epsilon$, equals one for $d>2\epsilon$, and has
$|D\chi_\epsilon|\le C/\epsilon$. Then
\begin{equation}
 \|(D\chi_\epsilon)bDj\|_2
 \le C\|Dj\|_{L^2(\{d<2\epsilon\})}\longrightarrow0.
\end{equation}
All other errors tend to zero by absolute continuity of the integrals
of $bDj$ and its weak derivative. Thus $bDj\in H^1_0$.
Multiplication by $F^{-T}\in H^2$ preserves $H^1_0$ and continuity
of the other summand, proving \eqref{packet:trace}.

If $\tau\cdot n=0$, then $(F\tau)\cdot F^{-T}n=\tau\cdot n=0$.
The vector $F^{-T}n$ points outward since its scalar product with
the inward direction $-Fn$ equals $-1$. Normalizing it gives $n_Y$.
Pairing the trace in~\eqref{packet:trace} with $n_Y\circ Y$ and
using $Dw=(\partial_nw)n$ yields the displayed normal derivative.
For a pointwise verification, let $x_0=Y(y_0)$ and move inward along
$x(s)=x_0-sn_Y(x_0)$. The inverse is $C^1$, hence
\begin{equation}
 w(Y^{-1}(x(s)))=-s\partial_nw(y_0)|F^{-T}(y_0)n(y_0)|+o(s).
\end{equation}
Integration of the first line of \eqref{packet:e-est} gives
$e(w,j)=j^{1-\gamma}w+O(w^{1+\varepsilon_0})$.
Continuity of $j$ now gives the same one-sided derivative. Compactness
of the boundary and the fixed coefficient bounds give uniform negativity.
\end{proof}

\begin{remark}
For the general EOS, the full enthalpy gradient can fail to belong
to $H^1$. Indeed, $e_{ww}$
can be of order $w^{\alpha a_0-1}$. For example, if
$P(r)=Kr^\gamma+Lr^{\gamma+a_0}$ with $L>0$ and $j$ is constant
and different from one, then
\[
 e(w,j)-j^{1-\gamma}w
 =\frac{L(\gamma+a_0)}{\gamma+a_0-1}
   (j^{1-\gamma-a_0}-j^{1-\gamma})G(w)^{\gamma+a_0-1}.
\]
For $\ell=\gamma+a_0-1$ and $r=G(w)$,
\[
 \frac{d^2}{dw^2}G(w)^\ell
 =\frac{\ell r^\ell}{P'(r)^2}
       \left(\ell-\frac{rP''(r)}{P'(r)}\right).
\]
The bracket tends to $a_0>0$. Since the coefficient of $G(w)^\ell$
is nonzero for $j\ne1$, we get $|e_{ww}|\asymp w^{\alpha a_0-1}$
near zero. For $\alpha a_0\le1/2$
this term is not square integrable in a boundary collar. In fact,
for the dilation $Y(y)=j^{1/3}y$ the tensor
$e_{ww}Dw\otimes Dw$ is the only possibly singular term in
$D^2[e(w,j)]$, and $|Dw|$ is bounded below there.
In the coordinates $y=y_b-tn(y_b)$ the volume density is
$1+O(t)$ relative to $dS(y_b)\,dt$, and $w(y)\asymp t$ uniformly.
For sufficiently small $t_0$ the squared norm of the singular term
is thus comparable to
\[
 |\partial\Omega|\int_0^{t_0}t^{2\alpha a_0-2}\,dt,
\]
which diverges logarithmically at $\alpha a_0=1/2$ and as a power
below it. The term $e_wD^2w$ is bounded and cannot remove this divergence.
For an equilibrium realizing the borderline case take
$\gamma=3/2$, $a_0=1/4$ and $\omega=0$ in this example. Solve
\[
 u'(s)=-4\pi s^{-2}\int_0^s t^2G(u(t))\,dt,\qquad u(0)=1 .
\]
The integrated equation is a contraction on a small interval in the
supremum norm near $1$, and the solution continues while positive.
Since $G(t)\asymp t^2$ on $(0,1]$, monotonicity gives
$-u'(s)\ge c s u(s)^2$ there. If $u$ stayed positive for all $s$,
this would give $u(s)=O(s^{-2})$, whereas the mass in any fixed
interior ball gives $u(s)\ge c/s$ by integration to infinity.
Hence $u$ has a finite first zero with strictly negative derivative.
On this ball the density $R=G(u)$ satisfies \eqref{eq:equilibrium},
since $u-\Npot R$ is regular, radial and harmonic. The integral formula
gives a $C^2$ radial function at the center with $u'(0)=0$.
Interior elliptic regularity gives smoothness there, and
$G''=O(1)$ near zero gives $u\in C^{3,\beta}$ up to the surface
for $0<\beta<1$ by the radial equation. This star satisfies the
fixed-star hypotheses.

For every $a_0>0$ Lemma~\ref{packet:vacuum} gives the boundary trace.
If the pressure is exactly polytropic near vacuum, then
$e(w,j)=wj^{1-\gamma}$ in a sufficiently thin collar. The gradient
belongs to $H^1$ there and has the usual Sobolev trace.
\end{remark}
\subsection{Weighted bounds on pressure derivatives}\label{sec:B0}

Two spatial derivatives of the pressure stress cost two derivatives
of the scalar pressure law. In the weak equation the stress is
paired with a test gradient, so an $L^2$ estimate suffices.
We retain the notation
\begin{equation}\label{eq:B0-pressure}
 r=G(w),\qquad p(w,j)=jP(r/j),\qquad S_p(Y)=p(w,j)F^{-T}.
\end{equation}
Fix a convex $H^3$ ball about $\Id$ small enough that $F=DY$ stays
in a compact matrix ball about $I$ with $0<j_-\le\det F\le j_+$.
Constants may depend on this ball, the star and the pressure bounds.

\begin{definition}\label{def:B0-family}
For an integer $L\ge4$, condition $\mathsf E_L$ means
$P\in C^L((0,\infty))\cap C^1([0,\infty))$, $P(0)=0$, $P'>0$
on $(0,\infty)$, and that there are $K,a_0,r_c>0$ and finite
constants $M_0,\ldots,M_L$ such that
\begin{equation}\label{eq:B0-EOS}
 \left|\frac{d^\ell}{dr^\ell}(P(r)-Kr^\gamma)\right|
       \le M_\ell r^{\gamma+a_0-\ell},
 \qquad 0<r\le r_c,\quad 0\le\ell\le L.
\end{equation}
In the estimates it suffices to impose the positive-density
regularity up to an upper bound strictly larger than the densities
attained in the fixed map ball.
\end{definition}

\begin{proposition}\label{prop:B0-pressure}
Take $q=1$ under \eqref{eq:eos} or an integer $q\ge2$ under
$\mathsf E_{q+2}$.
On the fixed small map ball, $S_p:H^3\to H^2$ is $C^q$ and
\begin{equation}\label{eq:B0-strong}
 \|D^mS_p(Y)[\eta_1,\ldots,\eta_m]\|_{H^2}
 \le C_m\prod_{i=1}^m\|\eta_i\|_{H^3},\qquad 0\le m\le q.
\end{equation}
The empty product is one. All derivatives through order $q$ are
continuous in their multilinear operator norms. Those of orders
$0\le m\le q-1$ are locally Lipschitz. Every stress
in~\eqref{eq:B0-strong} has zero boundary trace.

With one direction in $H^1$, the pointwise matrix derivatives satisfy
the first estimate for $1\le m\le q+1$ and the second for
$1\le m\le q$.
\begin{align}
 \|D^mS_p(Y)[\eta_1,\ldots,\eta_{m-1},z]\|_2
 &\le C_m\prod_{i<m}\|\eta_i\|_{H^3}\|z\|_{H^1},
 \label{eq:B0-mixed}\\
 \|(D^mS_p(Y_1)-D^mS_p(Y_2))
                [\eta_1,\ldots,\eta_{m-1},z]\|_2
 &\le C_m\|Y_1-Y_2\|_{H^3}
              \prod_{i<m}\|\eta_i\|_{H^3}\|z\|_{H^1}.
 \label{eq:B0-mixed-difference}
\end{align}
The mixed maps are continuous in operator norm. They agree with
the strong derivatives on strong directions for $m\le q$.
Differentiating the mixed map of order $m$ along an $H^3$
direction gives the next mixed map for $1\le m\le q$.
In particular $\mathsf E_4$ gives two derivatives into $H^2$
and three into $L^2$ with one weak direction. The interior $C^4$
assumption in \eqref{eq:eos} alone supplies no fourth-order weighted
bound at vacuum.
\end{proposition}

\begin{proof}
Put $N=q+2$. In both cases the bounds near zero are
\begin{equation}\label{eq:B0-Pbound}
 |P^{(\ell)}(r)|\le C_\ell r^{\gamma-\ell}\quad(0\le\ell\le N),
 \qquad P'(r)\asymp r^{\gamma-1}.
\end{equation}
Use the inverse estimates from Sect.~\ref{sec:pressure},
\begin{equation}\label{eq:B0-Gtwo}
 r=G(w)\asymp w^\alpha,\qquad G'=O(w^{\alpha-1}),\qquad
 G''=O(w^{\alpha-2}).
\end{equation}
Write $p_k(w,j)=\partial_j^kp(w,j)$, $s=r/j$ and
$\mathscr D=s\partial_s$. Thus $p_0(w,1)$ equals the equilibrium
coefficient $p_0=P(R)$. Differentiating at fixed $r$ gives
\begin{equation}\label{eq:B0-jformula}
 p_k(w,j)=j^{1-k}L_k(\mathscr D)P(s),\qquad
 L_0=1,\quad L_{k+1}=(1-k-\mathscr D)L_k .
\end{equation}
For $r>0$, $0\le i\le2$ and $i+k\le N$, the calculation in
Lemma~\ref{packet:pressure} gives
\begin{align}
 |\partial_r^i\{j^{1-k}L_k(\mathscr D)P(r/j)\}|&\le C_{k,i}r^{\gamma-i},
 \label{eq:B0-rcoeff}\\
 |\partial_w^i p_k(w,j)|&\le C_{k,i}w^{\alpha+1-i}.
 \label{eq:B0-wcoeff}
\end{align}
For example, when $q=2$ the coefficient of $Dw\otimes Dw$ in
$D^2[p_{jj}(w,j)]$ is
\begin{align}
 p_{wwjj}
 &=j^{-3}(2P''(s)+4sP^{(3)}(s)+s^2P^{(4)}(s))(G')^2\notag\\
 &\quad+j^{-2}(2sP''(s)+s^2P^{(3)}(s))G''=O(w^{\alpha-1}).
 \label{eq:E4-critical-coefficients}
\end{align}
The remaining second derivatives of $p_{jj}$ involve $p_{wjjj}$
and $p_{jjjj}$ with orders $O(w^\alpha)$ and $O(w^{\alpha+1})$.
For general $k\le q$, \eqref{packet:composition} with $b=p_k$
and $H^2\hookrightarrow W^{1,4}$ give
\begin{equation}\label{eq:B0-spatial-two}
 \|p_k(w,j)\|_{H^2}\le C_k(1+\|j\|_{H^2}+\|Dj\|_4^2).
\end{equation}
The same formula gives continuity under $H^2$ convergence of $j$.

In the three-dimensional $H^2$ algebra, the proposed $k$th derivative
of $j\mapsto p(w,j)$ is
\begin{equation}\label{eq:B0-Nemytskii}
 (h_1,\ldots,h_k)\longmapsto p_k(w,j)\prod_{i=1}^kh_i.
\end{equation}
It is bounded and operator-continuous by the preceding paragraph.
For $k<q$, the pointwise identity
\begin{equation}
 p_k(w,j+h)-p_k(w,j)
       =\int_0^1p_{k+1}(w,j+th)h\,dt
\end{equation}
holds also in $H^2$, because its integrand is continuous there.
Subtracting $p_{k+1}(w,j)h$ and using the algebra bound proves
Fr\'echet differentiability of the coefficient map.
Induction proves \eqref{eq:B0-Nemytskii} through order $q$.
The determinant and inverse matrix maps are analytic in the
$H^2$ algebra near $I$. Composition with these maps proves
\eqref{eq:B0-strong}. Integrating $D^{m+1}S_p$ along a segment
gives the claimed Lipschitz bounds for $m\le q-1$.
At order $q$, continuity of the coefficients follows from the bounds
above and the assumed regularity of $P$ through order $q+2$.

\emph{Mixed weak directions.}
Regard $\mathscr S(r,F)=\det F\,P(r/\det F)F^{-T}$ as a
finite-dimensional matrix function. Its $m$th matrix derivative is
a finite sum of smooth bounded matrix factors times
$s^\ell P^{(\ell)}(s)$, $0\le\ell\le m$, where
$s=r/\det F$. Consequently
\begin{equation}\label{eq:B0-matrix}
 |D_F^m\mathscr S(r,F)|\le C_m r^\gamma,\qquad 0\le m\le q+2,
\end{equation}
near vacuum, with bounded coefficients away from it. These derivatives
are continuous up to $r=0$. For $m\le q$, the fundamental theorem
of calculus in $F$ and the $(m+1)$st bound give
\begin{equation}\label{eq:B0-matrix-diff}
 |D_F^m\mathscr S(r,F_1)-D_F^m\mathscr S(r,F_2)|
                         \le C_m|F_1-F_2|
\end{equation}
on the fixed matrix ball. Each high direction contributes
$D\eta_i\in L^\infty$ and the weak direction contributes
$Dz\in L^2$. Equations \eqref{eq:B0-matrix}--\eqref{eq:B0-matrix-diff}
give \eqref{eq:B0-mixed}--\eqref{eq:B0-mixed-difference} by
integration. For $1\le m\le q+1$, uniform continuity of
$D_F^m\mathscr S$ on the compact coefficient range gives
\begin{align}
 &\|(D^m S_p(Y_1)-D^m S_p(Y_2))[\eta_1,\ldots,\eta_{m-1},z]\|_2
 \notag\\
 &\qquad\le \omega_m(C\|Y_1-Y_2\|_{H^3})
         \prod_{i<m}\|\eta_i\|_{H^3}\|z\|_{H^1},
 \qquad \omega_m(t)\to0\quad(t\downarrow0).
 \label{eq:E4-mixed-continuity}
\end{align}
For $m\ge2$, integrate this difference along the segment
$Y_1=Y+t\eta$, $Y_2=Y$, with $\eta$ in one strong slot.
The remainder upon linearizing the mixed map of order $m-1$
is bounded in operator norm by
$C\|\eta\|_{H^3}\omega_m(C\|\eta\|_{H^3})$. For $m=1$ use
$z=\eta$ to obtain the first derivative into $L^2$. The pointwise
chain rule identifies the mixed and strong derivatives on strong
directions wherever both exist. The extension is unique by density.
Finally, for $m\le q$ the factors $D\eta_i$ are continuous and
the matrix coefficients vanish at $R=0$ by \eqref{eq:B0-matrix}.
The recovered $H^2$ stresses thus have zero Sobolev trace.

The oscillatory perturbation in Remark~\ref{rem:B0-scope} satisfies
\eqref{eq:eos} while its fourth derivative times $r^{4-\gamma}$
is unbounded at zero.
\end{proof}

\begin{corollary}\label{cor:two-norms}
Take $q=1$ under the base EOS or an integer $q\ge2$ under $\mathsf E_{q+2}$. On the deformation ball,
\begin{equation}\label{eq:two-norms}
 S_p\in C^q(H^3,H^2)\cap C^{q+1}(H^3,L^2)\,.
\end{equation}
The last derivative into~$L^2$ extends continuously in operator norm to one direction in~$H^1$.
\end{corollary}
\begin{proof}
Restrict the mixed estimates of Proposition~\ref{prop:B0-pressure}
to strong directions, using $H^3\hookrightarrow H^1$ in the last
slot. The operator norm remainder proved there gives each derivative
through order $q+1$ in $L^2$.
\end{proof}
\subsection{The Newton field in material coordinates}\label{sec:gravity}
Let~$R_{\mathrm{ext}}$ be the extension of~$R$ by zero outside the fixed bounded~$C^{3,\beta}$ domain~$\Omega$. We use the fact that~$R_{\mathrm{ext}}\in W^{1,\infty}(\mathbb R^3)$ has compact support. For~$Y=\Id+\xi$, define
\begin{equation}
 g[Y](y)=-\int_\Omega R(z)
                \frac{Y(y)-Y(z)}{|Y(y)-Y(z)|^3}\,dz.
\end{equation}

For self-gravitating elastic bodies, Andersson, Oliynyk, and
Schmidt~\cite[Theorem 3.7 and Corollary 3.8]{aos} proved analyticity
of the material potential and field, including analytic dependence
of the extended field derivative in lower Sobolev norms.
We give a whole-space argument for the present density, whose zero
extension is in $W^{1,\infty}$.

\begin{lemma}\label{packet:gravity}
The map $\xi\mapsto g[\Id+\xi]$ is real analytic from a sufficiently
small $H^3(\Omega)$ ball into $H^2(\Omega)$. For $m\ge1$,
its differentiated kernel extends to one $H^1$ argument and satisfies
\begin{equation}\label{packet:weakgravity}
 \|D^mg[Y][\eta_1,\ldots,\eta_{m-1},Z]\|_{L^2}
 \le C_m\prod_{i<m}\|\eta_i\|_{H^3}\|Z\|_{H^1}.
\end{equation}
In particular, $g[Y_1]-g[Y_2]$ is bounded in $L^2$ by
$C\|Y_1-Y_2\|_{H^1}$, and
\begin{equation}
 \|(Dg[Y_1]-Dg[Y_2])Z\|_{L^2}
 \le C\|Y_1-Y_2\|_{H^3}\|Z\|_{H^1}.
\end{equation}
\end{lemma}

\begin{proof}
Choose a single linear extension bounded on both~$H^1$ and~$H^3$ (in flattened coordinates extend across the boundary by a sum of reflections at scales~$j=1,2,3$ with coefficients satisfying~$\sum a_j(-j)^k=1$ for~$0\le k\le2$, then use a partition of unity). Use this extension of $\xi$, multiplied by
a fixed compactly supported cutoff equal to one near $\overline\Omega$.
Write $\widetilde Y=\Id+\widetilde\xi$ and
\begin{equation}
 \mathscr A_Y=\det D\widetilde Y\,(D\widetilde Y)^{-1}
                                  (D\widetilde Y)^{-T}.
\end{equation}
The matrix $\mathscr A_Y-I$ is compactly supported, small in $H^2$,
and analytic in $\xi$. Put $E_0=\nabla\Delta^{-1}(4\pi R_{\mathrm{ext}})$.
The Fourier multiplier has size $|k|^{-1}$ at low frequency.
Since $\widehat R_{\mathrm{ext}}$ is bounded by $\|R_{\mathrm{ext}}\|_1$ and
$\int_{|k|<1}|k|^{-2}\,dk<\infty$ in dimension three, this part
belongs to $L^2$. At high frequency $R_{\mathrm{ext}}\in H^1$ gives $E_0\in H^2$.
In a Fourier convention with symbol $ik$ for the gradient,
\[
 \|E_0\|_{H^2(\R^3)}^2
 \le C\|R_{\rm ext}\|_1^2\int_0^1 r^{-2}r^2\,dr
   +C\int_{|k|\ge1}(1+|k|^2)|\widehat R_{\rm ext}(k)|^2\,dk.
\]
Here $(1+|k|^2)^2/|k|^2\le2(1+|k|^2)$ on the second region.
The multiplier $\mathscr R=\nabla\Delta^{-1}\operatorname{div}$
is bounded on $H^2$. The equation
\begin{equation}\label{packet:poissonpull}
 E=E_0-\mathscr R((\mathscr A_Y-I)E)
\end{equation}
has a unique $H^2$ solution by a Neumann series, because $H^2$ is
an algebra and the coefficient is small. The series and matrix
operations show analytic dependence.

Every term on the right of \eqref{packet:poissonpull} is a gradient.
Thus $E=\nabla\Psi$ in the homogeneous $\dot H^1$ potential class,
and $\operatorname{div}(\mathscr A_Y\nabla\Psi)=4\pi R_{\mathrm{ext}}$.
Here $\rho$ denotes the zero extension of the density determined by $\rho\circ Y=R/j$. It belongs to $L^1\cap L^\infty$ and has bounded support.
With the sign convention in~\eqref{eq:inertial}, the function
$-\mathcal N\rho$ solves $\Delta(-\mathcal N\rho)=4\pi\rho$.
For a compactly supported smooth $\varphi$, testing against
$\varphi\circ\widetilde Y^{-1}$ and changing variables gives
\[
 \int_{\R^3}\mathscr A_Y\nabla[(-\mathcal N\rho)\circ\widetilde Y]
                 \cdot\nabla\varphi
 =-4\pi\int_{\R^3}R_{\mathrm{ext}}\varphi,
\]
because $\rho(\widetilde Y)\det D\widetilde Y=R_{\mathrm{ext}}$.
The transformed test is admissible by compact support and $C^1$ regularity.
For completeness, local integrability of $|x|^{-2}$ and boundedness of $\rho$ give a locally bounded gradient of $\mathcal N\rho$. At large distances the potential and its gradient are $O(|x|^{-1})$ and $O(|x|^{-2})$, respectively, since $\rho$ has bounded support. These bounds also hold for the pullback, which agrees with the potential outside a compact set. Write $\Psi_Y=(-\mathcal N\rho)\circ\widetilde Y$ and choose
$\chi_L=1$ on $|y|\le L$ and zero on $|y|\ge2L$, with
$|\nabla\chi_L|\le C/L$. For large $L$,
\[
 \|\nabla[(1-\chi_L)\Psi_Y]\|_2^2
 \le C\int_L^\infty r^{-4}r^2\,dr
    +\frac C{L^2}\int_L^{2L}r^{-2}r^2\,dr
 \le\frac{C'}L.
\]
The cutoff error is $O(L^{-1/2})$ in the $L^2$ gradient norm.
Mollification then gives approximation in $\dot H^1$. Testing the
difference equation by $\Psi-\Psi_Y$ and using uniform ellipticity gives
\[
 c\|\nabla(\Psi-\Psi_Y)\|_2^2
 \le\int_{\R^3}\mathscr A_Y\nabla(\Psi-\Psi_Y)\cdot\nabla(\Psi-\Psi_Y)=0 .
\]
Hence
$g[Y]=-(D\widetilde Y)^{-T}E|_\Omega$. This both identifies the
analytic map with the Newton integral and removes extension dependence.

For the direction in $H^1$, put~$M_a v=av$ and~$N_Y=I+\mathscr R M_{\mathscr A_Y-I}$. On~$L^2$ the multiplier has norm at most one, and
\begin{equation*}
 \|\mathscr R M_{\mathscr A_Y-I}\|_{\mathcal L(L^2)}
 \le\|\mathscr A_Y-I\|_\infty<1/2
\end{equation*}
on a smaller ball. Both inverses agree on~$H^2$ since the partial sums coincide. Differentiate first for~$Z\in H^3$, writing~$M=D\widetilde Y$. Then
\begin{align*}
 DE[Y]Z&=-N_Y^{-1}\mathscr R\big((D\mathscr A_Y[Z])E\big)\,,\\
 Dg[Y]Z&=\big(M^{-T}(D\widetilde Z)^TM^{-T}E-M^{-T}DE[Y]Z\big)|_\Omega\,.
\end{align*}
For $J_M=\det M$, $N=M^{-1}$ and $H_Z=D\widetilde Z$ the coefficient
variation is
\[
 D\mathscr A_Y[Z]
 =J_M\big(\Tr(NH_Z)NN^T-NH_ZNN^T-NN^TH_Z^TN^T\big).
\]
Every term in~$D\mathscr A_Y[Z]$ contains one factor~$D\widetilde Z$ and bounded matrix factors analytic in~$\xi$ in the unitized~$H^2$ algebra. Hence
\begin{equation*}
 \|DE[Y]Z\|_2+\|Dg[Y]Z\|_2
 \le C\|E\|_\infty\|D\widetilde Z\|_2\le C\|Z\|_{H^1}\,.
\end{equation*}
These products and the inverse series converge analytically in~$\mathcal L(H^1,L^2)$. Indeed multiplication maps~$L^\infty\times L^2$ boundedly into~$L^2$, and the inverse is the geometric series in~$\mathcal L(L^2)$. On a ball strictly inside the radius of convergence, termwise differentiation of the series gives~\eqref{packet:weakgravity} for each fixed order. For comparison with the differentiated integral put
$K(a)=-a/|a|^3$ and $[v]=v(y)-v(z)$. A first variation gives
\[
 Dg[Y]Z(y)=\int_\Omega R(z)
 \left(-\frac{[Z]}{|[Y]|^3}
 +3\frac{[Y]([Y]\cdot[Z])}{|[Y]|^5}\right)dz .
\]
At order $m$, the integrand is
$R(z)D^mK([Y])\big([\eta_1],\ldots,[\eta_{m-1}],[Z]\big)$.
Homogeneity gives
$|D^mK(a)|\le |a|^{-2-m}\sup_{|\zeta|=1}|D^mK(\zeta)|$.
The uniform lower Lipschitz bound for $Y$ and the Lipschitz bounds
for the strong directions therefore give the integrable majorant
$C_m|y-z|^{-2-m}|y-z|^m$ times the product of the direction norms.
This justifies differentiation under the integral for strong directions. The integral with one weak direction also converges absolutely almost everywhere. After bounding the other directions by their Lipschitz norms, it suffices to estimate, with $D_0=\operatorname{diam}\Omega$,
\begin{align*}
 \left\|\int_\Omega \frac{|Z(\cdot)-Z(z)|}{|\cdot-z|^3}\,dz\right\|_{L^2(\Omega)}
 &\le\int_{|a|\le D_0}\frac{\|\widetilde Z(\cdot)-\widetilde Z(\cdot-a)\|_{L^2(\R^3)}}{|a|^3}\,da\\
 &\le 4\pi D_0\|D\widetilde Z\|_{L^2(\R^3)}.
\end{align*}
Here Minkowski's inequality and the identity
$\widetilde Z(y)-\widetilde Z(y-a)=\int_0^1 D\widetilde Z(y-ta)a\,dt$
in $L^2(\R^3)$ give the translation estimate. In particular,
$\int_{|a|\le D_0}|a|^{-2}\,da=4\pi D_0$. Density identifies this integral with the operator just computed. Integrate the first and second derivatives on the segment joining the two deformations to obtain the two difference bounds.
\end{proof}
%============================================================================
\section{Traction, compatibility, and local evolution}\label{sec:local-foundation}
\subsection{Traction estimates}\label{sec:traction}
The nonlinear evolution and the spectral problem lead to two elliptic operators with the same type of boundary condition. The first is a small perturbation of the Lam\'e operator. The displacement pencil contains an additional nonnegative bulk coefficient that can be large compared with the viscosities. We first derive a boundary estimate that retains the prescribed stress and then apply it to each operator.

For Cartesian components set $(Du)_{ij}=\partial_j u_i$ and
$(\Div S)_i=\partial_jS_{ij}$. Fix $\nu_s,\nu_b>0$, and define
\begin{equation}
 \mathbb T(M)=\nu_s(M+M^T-\tfrac23\operatorname{tr}M\,I)
                    +\nu_b\operatorname{tr}M\,I,
 \qquad a_0(u,v)=\int_\Omega\mathbb T(Du):Dv.
\end{equation}
We use real coefficients and real fields in the variational arguments
below. For complex fields with the same coefficients, conjugate the
test field and take real parts in the energy estimates. Complex
spectral coefficients are treated in Sect.~\ref{sec:strong-foundation}.
Throughout this section $\Omega$ is bounded, connected and $C^{3,\beta}$.
The weight $R\in W^{1,\infty}(\Omega)$ is nonnegative and is bounded
below by a positive constant on an interior ball. Write $H=L^2_R(\Omega)$.

\begin{lemma}\label{lem:weighted-korn}
There is a constant depending only on $\Omega,R,\nu_s,\nu_b$ such that
\begin{equation}\label{eq:weighted-korn}
 \|u\|_{H^1}^2\le C\{a_0(u,u)+\|u\|_H^2\},\qquad u\in H^1.
\end{equation}
\end{lemma}
\begin{proof}
With $e(u)=(Du+Du^T)/2$,
\begin{equation}
 a_0(u,u)=\int(2\nu_s|\dev e(u)|^2+\nu_b|\operatorname{div}u|^2)
 \ge\min(2\nu_s,3\nu_b)\|e(u)\|_2^2.
\end{equation}
Let~$\Pi$ be the unweighted~$L^2$ projection onto the rigid fields~$\mathcal R=\{b+Kx:K^T=-K\}$. Since all norms on~$\mathcal R$ are equivalent, $\|\Pi u\|_{H^1}\le C\|\Pi u\|_2\le C\|u\|_2$. Thus~$\Pi$ is bounded on~$H^1$ and fixes every rigid field. Korn's inequality~\cite[preprint, Theorem 5.2]{amr} on the connected Lipschitz domain~$\Omega$ gives~$\|u-\Pi u\|_{H^1}\le C\|e(u)\|_2$.
For this projection the estimate also follows directly from the second
Korn inequality. Otherwise there are $u_n\in\ker\Pi$ of unit $H^1$ norm
with $e(u_n)\to0$ in $L^2$. A subsequence converges in $L^2$, and
the second Korn inequality applied to differences makes it Cauchy in
$H^1$. Its limit is rigid and belongs to $\ker\Pi$, contradicting the
unit norm.
The weighted Gram matrix on $\mathcal R$ is positive definite, since
an affine field of zero weighted norm vanishes on the interior ball
and hence everywhere.
Therefore
\begin{equation}
 \|\Pi u\|_{H^1}\le C\|\Pi u\|_H
 \le C(\|u\|_H+\|R\|_\infty^{1/2}\|u-\Pi u\|_2).
\end{equation}
Combining the inequalities proves the assertion.
\end{proof}

\begin{lemma}\label{lem:boundary-recovery}
On a coordinate half-cube $Q_+$ with physical face $y_3=0$ consider
\begin{equation}
 \mathfrak a(u,\varphi)=\int_{Q_+}
 C_{i\alpha j\beta}\partial_\beta u_j\partial_\alpha\varphi_i.
\end{equation}
Assume major symmetry $C_{i\alpha j\beta}=C_{j\beta i\alpha}$, $C\in W^{k+1,\infty}$, $k=0$ or $1$, and,
for fixed $\kappa>0$, $K\ge0$,
\begin{equation}\label{eq:local-garding}
 \mathfrak a(v,v)\ge\kappa\|Dv\|_2^2-K\|v\|_2^2
\end{equation}
for fields supported away from the artificial faces. Assume also that
$M_{ij}=C_{i3j3}$ has a uniformly bounded inverse. If $u\in H^1$
satisfies
\begin{equation}\label{eq:local-traction-weak}
 \mathfrak a(u,\varphi)=\int f\cdot\varphi+\int S:D\varphi,
 \qquad f\in H^k,\quad S\in H^{k+1},
\end{equation}
for all such tests, including tests nonzero on the physical face,
then on each smaller half-cube $Q'_+$,
\begin{equation}\label{eq:local-recovery}
 \|u\|_{H^{k+2}(Q'_+)}
 \le C(\|u\|_{H^1(Q_+)}+\|f\|_{H^k(Q_+)}+\|S\|_{H^{k+1}(Q_+)}).
\end{equation}
The constant depends only on the two patches, $\kappa,K$,
$\|C\|_{W^{k+1,\infty}}$, and the bound for $M^{-1}$.
The corresponding interior statement holds on nested cubes.
\end{lemma}

\begin{proof}
\emph{Tangential derivatives.}
Choose a cutoff $\chi$ supported away from the artificial faces and
equal to one on a smaller patch. In a tangential direction define
$\delta_hu(y)=[u(y+he_\tau)-u(y)]/h$ and
$\delta_{-h}u(y)=[u(y)-u(y-he_\tau)]/h$.
Put $v=\delta_hu$ and test by $-\delta_{-h}(\chi^2v)$.
Discrete integration by parts gives
\begin{align}\label{eq:tangential-identity}
 \int CDv:D(\chi^2v)
 &=-\int f\cdot\delta_{-h}(\chi^2v)
   +\int\delta_hS:D(\chi^2v)\notag\\
 &\quad-\int(\delta_hC)Du(\cdot+he_\tau):D(\chi^2v).
\end{align}
All difference quotients are taken where both translated arguments lie in the patch. For small $|h|$ this includes the cutoff support. Only $u\in H^1$ is used for fixed $h$.
By major symmetry,
\begin{align*}
 \int CDv:D(\chi^2 v)
   &=\mathfrak a(\chi v,\chi v)
    -\int C(v\otimes D\chi):(v\otimes D\chi)\\
   &\ge c\|\chi Dv\|_2^2-C_0\|v\|_2^2,
\end{align*}
where we used~\eqref{eq:local-garding} on $\chi v$.
The difference-quotient inequalities give
\begin{equation}
 \|v\|_2\le\|\partial_\tau u\|_2,\quad
 \|\delta_{-h}(\chi^2v)\|_2\le C(\|\chi Dv\|_2+\|v\|_2),
 \quad\|\delta_hS\|_2\le\|\partial_\tau S\|_2.
\end{equation}
Put $X=\|\chi Dv\|_2$ and $L=\|u\|_{H^1}+\|f\|_2+\|S\|_{H^1}$.
Since $\|\delta_hC\|_\infty\le\|DC\|_\infty$, the three terms on the
right of~\eqref{eq:tangential-identity} are bounded in sum by
\[
 C_1(\|f\|_2+\|\partial_\tau S\|_2+
        \|DC\|_\infty\|Du\|_2)(X+\|v\|_2).
\]
Consequently $cX^2\le C_2LX+C_2 L^2\le
(c/2)X^2+(C_2^2/(2c)+C_2)L^2$. This is uniform in $h$.
For each interior test $\psi$ on the smaller half-cube and each component,
\[
 \lim_{h\to0}\int\partial_\alpha v_i\,\psi
   =-\lim_{h\to0}\int\partial_\alpha u_i\,\delta_{-h}\psi
   =-\int\partial_\alpha u_i\,\partial_\tau\psi.
\]
Thus the weak $L^2$ limit is $\partial_\tau\partial_\alpha u_i$,
and the bound holds over the entire smaller half-cube. In an interior patch all directions are available.

\emph{Normal recovery.}
The distributional equation is $-\partial_\alpha
(C_{i\alpha j\beta}\partial_\beta u_j)=f_i-\partial_\alpha S_{i\alpha}$.
Thus
\begin{align}\label{eq:normal-recovery}
 -M_{ij}\partial_{33}u_j
 &=f_i-\partial_\alpha S_{i\alpha}
 +\sum_{(\alpha,\beta)\ne(3,3)}
       C_{i\alpha j\beta}\partial_{\alpha\beta}u_j\notag\\
 &\quad+\sum_{\alpha,\beta}
       (\partial_\alpha C_{i\alpha j\beta})\partial_\beta u_j.
\end{align}
Every term on the right is in $L^2$. Multiplication by
$M^{-1}\in W^{1,\infty}$ is legitimate first in $H^{-1}$ and then
identifies $\partial_{33}u$ with an $L^2$ function. This proves
\eqref{eq:local-recovery} for $k=0$ starting from a weak solution $u\in H^1$.

\emph{Third derivatives.}
Now take $f\in H^1$, $S\in H^2$ and $C\in W^{2,\infty}$.
The preceding estimate first gives $u\in H^2$ on an intermediate
patch. For $\tau=1,2$, tangential differentiation of the weak equation
then yields
\begin{equation}\label{eq:derived-traction}
 \mathfrak a(\partial_\tau u,\varphi)
 =\int\partial_\tau f\cdot\varphi
   +\int[\partial_\tau S-(\partial_\tau C)Du]:D\varphi.
\end{equation}
Indeed, test the original equation with $-\partial_\tau\varphi$
for smooth $\varphi$ supported away from the artificial faces and
integrate in the tangential direction. No boundary integral arises
on the flat physical face. The body force belongs to $L^2$, and
the new stress has $H^1$ norm bounded by
$C_0(\|S\|_{H^2}+\|C\|_{W^{2,\infty}}\|u\|_{H^2})$.
Density therefore extends the identity to the allowed $H^1$ tests.
Apply the already proved $H^2$ estimate to $\partial_\tau u$.
This gives all third derivatives with a tangential index. Differentiate
\eqref{eq:normal-recovery} in the normal direction. Every third
derivative on its right has such an index. More explicitly, with a
prime on the sum excluding only $(3,3)$,
\begin{align*}
 -M_{ij}\partial_{333}u_j
 &=\partial_3 f_i-\partial_{3\alpha}S_{i\alpha}
       +(\partial_3M_{ij})\partial_{33}u_j\\
 &\quad+\sum_{\alpha,\beta}'\bigl[
    (\partial_3 C_{i\alpha j\beta})\partial_{\alpha\beta}u_j
    +C_{i\alpha j\beta}\partial_{3\alpha\beta}u_j\bigr]\\
 &\quad+\sum_{\alpha,\beta}\bigl[
   (\partial_{3\alpha}C_{i\alpha j\beta})\partial_\beta u_j
   +(\partial_\alpha C_{i\alpha j\beta})\partial_{3\beta}u_j\bigr].
\end{align*}
The right side has $L^2$ norm bounded by
$C_0(\|f\|_{H^1}+\|S\|_{H^2}+\|u\|_{H^2}
+\sum_{\tau=1,2}\|\partial_\tau u\|_{H^2})$ there. Inverting $M$
recovers $\partial_{333}u$. Nested cutoffs give \eqref{eq:local-recovery}.
Thus the recovery retains the full natural boundary condition
in~\eqref{eq:derived-traction}.
\end{proof}

For use on $\Omega$, let $x=\chi(y)$ be a boundary chart,
$\jmath_\chi=|\det D\chi|$ and $\Lambda_\chi=(D\chi)^{-1}$. Cartesian vector components
are retained. A tensor $A_{ikjl}$ and sources $f,S$ transform to
\begin{equation}\label{eq:flattened-tensor}
 C_{i\alpha j\beta}=\jmath_\chi A_{ikjl}(\chi)(\Lambda_\chi)_{\alpha k}(\Lambda_\chi)_{\beta l},
 \qquad\widetilde f_i=\jmath_\chi f_i(\chi),\qquad
 \widetilde S_{i\alpha}=\jmath_\chi S_{ik}(\chi)(\Lambda_\chi)_{\alpha k}.
\end{equation}
The~$C^{3,\beta}$ boundary charts and their inverses preserve the required source norms. In particular, $C\in W^{2,\infty}$ whenever~$A$ has this regularity. For the Lam\'e tensor, pull a test field back to the physical patch and extend it by zero across the artificial faces. Applying~\eqref{eq:weighted-korn} there, bounding the weighted term by the unweighted $L^2$ norm and returning to the chart gives~\eqref{eq:local-garding}. The normal symbol is
\begin{equation}\label{eq:lame-symbol}
 A(\zeta)b=\nu_s|\zeta|^2b
       +(\nu_b+\nu_s/3)(\zeta\cdot b)\zeta.
\end{equation}
Throughout the chart, $M$ is the symbol at $\zeta=\Lambda_\chi^T e_3$ multiplied by $\jmath_\chi$. Since $|\zeta|$ and $\jmath_\chi$ are bounded away from zero on the closed patch, $M$ has a uniformly bounded inverse. A finite covering and
Lemma~\ref{lem:boundary-recovery} prove
\begin{equation}\label{eq:constant-traction}
 a_0(u,\varphi)=\int f\cdot\varphi+\int S:D\varphi
 \quad\Longrightarrow\quad
 \|u\|_{H^{k+2}}\le C(\|u\|_{H^1}+\|f\|_{H^k}+\|S\|_{H^{k+1}}).
\end{equation}
The estimate requires only that the solution initially belong to~$H^1$.

The frozen traction satisfies the complementing condition as well.
At a nonzero tangential frequency, a decaying solution in a half-space
with zero traction has zero integrated strain energy. Indeed, rotate
the frequency to $(\kappa,0)$, $\kappa\ne0$, and set
$D_\kappa v=(i\kappa v,0,v')$, $S=\mathbb T(D_\kappa v)$.
Integration in the normal coordinate $t>0$ gives
\begin{align*}
 0&=\int_0^\infty\big(-i\kappa Se_1-(Se_3)'\big)\cdot\bar v\,dt\\
  &=-\big[(Se_3)\cdot\bar v\big]_0^\infty
        +\int_0^\infty S:\overline{D_\kappa v}\,dt\\
  &=\int_0^\infty\big(2\nu_s|\dev\operatorname{sym}D_\kappa v|^2
          +\nu_b|\Tr D_\kappa v|^2\big)\,dt .
\end{align*}
The endpoints vanish by decay and the traction at zero. Thus
$\operatorname{sym}D_\kappa v=0$.
The equations $i\kappa v_1=0$, $i\kappa v_2/2=0$, and
$(v_1'+i\kappa v_3)/2=0$ force all three components to vanish.
Affine changes of coordinates preserve this conclusion. The variational estimate uses coercivity on symmetric gradients and allows the elasticity tensor to vanish on skew matrices.

\begin{proposition}\label{prop:deformed-traction}
There are $r,C>0$ such that, for $Y=\Id+\xi$ with
$\|\xi\|_{H^3}\le r$, the form
\begin{equation}
 a_Y(u,v)=\int A(DY)Du:Dv,
 \qquad A(F)Du=\det F\,\mathbb T(DuF^{-1})F^{-T},
\end{equation}
satisfies
\begin{equation}\label{eq:deformed-korn}
 \|u\|_{H^1}^2\le C(a_Y(u,u)+\|u\|_H^2).
\end{equation}
If $u\in H^1$ solves
$a_Y(u,\varphi)=\int f\cdot\varphi+\int S:D\varphi$
for all $\varphi\in H^1$, with $f\in H^k$, $S\in H^{k+1}$,
$k=0,1$, then
\begin{equation}\label{eq:deformed-recovery}
 \|u\|_{H^{k+2}}\le C(\|u\|_{H^1}+\|f\|_{H^k}+\|S\|_{H^{k+1}}).
\end{equation}
The constants are uniform on this ball. The traction is
$A(DY)Du\,n=Sn$, with trace in $H^{k+1/2}(\partial\Omega)$
after recovery.
\end{proposition}
\begin{proof}
Set $C_Y=A(DY)-A(I)$. Matrix inversion and the $H^2$ algebra give
$\|C_Y\|_{H^2}\le C\|\xi\|_{H^3}$. The form is symmetric,
and its integrand is the physical symmetric strain pairing multiplied
by $\det DY$. In particular, $a_Y(u,u)\ge0$. Perturbing
\eqref{eq:weighted-korn} by at most
$C\|C_Y\|_\infty\|Du\|_2^2$ proves \eqref{eq:deformed-korn}
for small $r$.

First construct the constant-tensor shifted inverse $T_0$ by
\begin{equation}
 a_0(v,\varphi)+(v,\varphi)_H=\int g\cdot\varphi+\int S:D\varphi.
\end{equation}
Weighted Korn and Lax--Milgram give an $H^1$ solution. Its unshifted
body force is $g-Rv$. For $k=0,1$ this is $H^k$ when $g\in H^k$,
because $R\in W^{1,\infty}$ and $v\in H^1$.
Equation~\eqref{eq:constant-traction} thus gives
\begin{equation}
 \|T_0(g,S)\|_{H^{k+2}}\le C(\|g\|_{H^k}+\|S\|_{H^{k+1}}).
\end{equation}
For the given weak solution $u$, the body force $g=f+Ru$ already belongs
to $H^k$, before higher regularity has been proved. On $H^{k+2}$ use
the contraction $v\mapsto T_0(g,S-C_YDv)$, since
\begin{equation}
 \|C_YDv\|_{H^{k+1}}\le C\|C_Y\|_{H^2}\|v\|_{H^{k+2}},
 \qquad k=0,1.
\end{equation}
In fact, if $C_T$ is the maximum inverse bound for $k=0,1$ and
$C_P$ bounds both products, take $r$ so that
$C_TC_P\|C_Y\|_{H^2}\le1/2$. The fixed point $v$ then satisfies
\[
 \|v\|_{H^{k+2}}\le
  2C_T\big(\|f\|_{H^k}+\|R\|_{W^{1,\infty}}C\|u\|_{H^1}
            +\|S\|_{H^{k+1}}\big).
\]
Subtracting the shifted equations for $v$ and $u$ gives
\[
 a_Y(v-u,v-u)+\|v-u\|_H^2=0.
\]
Coercivity identifies them and proves \eqref{eq:deformed-recovery}.
This establishes the higher regularity before absorbing any such
unknown norm. Finally $A(DY)Du-S$ has divergence $-f$ and zero
weak normal trace. Its recovered $H^{k+1}$ regularity identifies
this with the asserted Sobolev traction.
\end{proof}

\begin{corollary}\label{cor:averaged-traction}
The weighted Korn and recovery estimates of
Proposition~\ref{prop:deformed-traction} also hold with $A(DY)$
replaced by any major-symmetric tensor $\widehat A$ sufficiently
close to $A(I)$ in $H^2$. The form with the added term $(u,v)_H$
is coercive. In particular, the estimates hold for the average
$\int_0^1A(DY_\sigma)\,d\sigma$ for any strongly measurable family $\sigma\mapsto Y_\sigma$ in the same small $H^3$ ball.
\end{corollary}
\begin{proof}
Set $C_* = \widehat A-A(I)$. The perturbative Korn bound and the
contraction $v\mapsto T_0(f+Ru,S-C_*Dv)$ use only major symmetry
and smallness of $\|C_*\|_{H^2}$. Thus the preceding proof applies.
An average of the physical tensors has these properties because
the integrands are major-symmetric and uniformly close to $A(I)$ in $H^2$.
More precisely, the integral is a Bochner integral in $H^2$, with
\[
 \left\|\int_0^1A(DY_\sigma)\,d\sigma-A(I)\right\|_{H^2}
 \le C\int_0^1\|Y_\sigma-\Id\|_{H^3}\,d\sigma\le Cr .
\]
The averaged physical form is also nonnegative, since its strain energy
is an average of nonnegative strain energies.
\end{proof}

\begin{proposition}\label{prop:bulk-traction}
Let $q\in W^{2,\infty}(\Omega)$ be nonnegative with zero boundary
trace, and fix $s>0$. Set
\begin{equation}
 \Sigma_{s,q}(u)=s\mathbb T(Du)+q\operatorname{div}u\,I.
\end{equation}
If $u\in H^1$ solves, for every $\varphi\in H^1$,
\begin{equation}
 \int\Sigma_{s,q}(u):D\varphi=\int f\cdot\varphi+\int S:D\varphi,
 \qquad f\in H^k,\quad S\in H^{k+1},\quad k=0,1,
\end{equation}
then
\begin{equation}\label{eq:bulk-recovery}
 \|u\|_{H^{k+2}}\le C_{s,q}(\|u\|_{H^1}+\|f\|_{H^k}+\|S\|_{H^{k+1}}).
\end{equation}
For $k=0$, $q\in W^{1,\infty}$ suffices. The constant may depend
on the domain atlas, viscosities, $s$, $1/s$, and
$\|q\|_{W^{k+1,\infty}}$. The estimate allows $q/s$ to be arbitrarily large.
The traction is $\Sigma_{s,q}(u)n=Sn$, equivalently
$s\mathbb T(Du)n=Sn$ after recovery. Adding $c(u,\varphi)_H$,
$c>0$, gives a unique $H^{k+2}$ solution with a bound by the data
alone, whose constant also depends on $c,1/c,R$.
\end{proposition}
\begin{proof}
Since $q\ge0$, the quadratic form dominates $s a_0(u,u)$. For the unshifted estimate apply the unweighted Korn inequality $\|u\|_{H^1}^2\le C_\Omega(\|e(u)\|_2^2+\|u\|_2^2)$ to the localized fields. This gives~\eqref{eq:local-garding} independently of $R$, with the $q$-term retained in the principal form. The principal symbol is
\begin{equation}
 A_{s,q}(x,\zeta)b=s\nu_s|\zeta|^2b+
       [s(\nu_b+\nu_s/3)+q(x)](\zeta\cdot b)\zeta,
\end{equation}
which is bounded below by $s\nu_s|\zeta|^2I$.
The transformed coefficients in \eqref{eq:flattened-tensor} have
the required $W^{k+1,\infty}$ bounds. Apply the full weak-to-strong
proof of Lemma~\ref{lem:boundary-recovery} in each patch.
Its first commutators contain $Dq\,Du\in L^2$. For $k=1$, once $u\in H^2$ locally up to the boundary, the stress contribution $Dq\,Du$ belongs to $H^1$ since $D^2q\,Du$ and $Dq\,D^2u$ both belong to $L^2$.
This proves \eqref{eq:bulk-recovery}. At the boundary the frozen
tensor and traction are $s$ times Lam\'e because $q=0$, so the
half-space argument also verifies the complementing condition.

The weak normal trace of $\Sigma_{s,q}(u)-S$ is zero.
After recovery it is the Sobolev trace, and the $q$ term vanishes
there. For the shifted equation, weighted Korn gives coercivity
with constant at least a fixed multiple of $\min(s,c)$.
Lax--Milgram first gives $u\in H^1$. The body force $f-cRu$ in the
unshifted equation then belongs to $H^k$. The recovery estimate gives
the stated regularity and bound for the shifted problem. In the unshifted
problem, the kernel of rigid motions requires a separate solvability argument.
\end{proof}

For the stellar pencil $p_0=P(R)$ and $q_0=RP'(R)$ satisfy these
coefficient assumptions by Lemma~\ref{packet:pressure}. There is one
additional first-order pressure term. With
$\mathcal K(D\zeta)=(\operatorname{div}\zeta)I-(D\zeta)^T$,
\begin{equation}\label{eq:pressure-first-order}
 \Div\mathcal K(D\zeta)=0,\qquad
 \Div(p_0\mathcal K(D\zeta))=
       (\operatorname{div}\zeta)Dp_0-(D\zeta)^TDp_0=:L_p\zeta.
\end{equation}
Since $p_0=0$ on the boundary, integration by parts and $H^1$
approximation give
$\int p_0\mathcal K(D\zeta):D\varphi=-\int L_p\zeta\cdot\varphi$.
Moreover $L_p:H^1\to L^2$ and $L_p:H^2\to H^1$ are bounded.
The cancellation in~\eqref{eq:pressure-first-order} follows from
$\partial_i\partial_j\zeta_j=\partial_j\partial_i\zeta_j$ in
distributions. Thus the only surviving term contains one derivative
of the pressure coefficient and one of $\zeta$.
\subsection{The weighted Hilbert triple}\label{sec:frozen}
Let $\mathcal V=H^1(\Omega;\R^3)$, $H=L^2_R(\Omega;\R^3)$ and
$\langle\iota_R v,\varphi\rangle=(v,\varphi)_H$. We assume $R>0$
almost everywhere, as holds for the fixed star. Write $CH$ and
$L^2H$ for time norms with values in $H$.

\begin{lemma}\label{lem:weighted-pivot}
The Hilbert triple $\mathcal V\subset H\subset\mathcal V^*$ has
dense embeddings, the first compact. For $\epsilon>0$,
\begin{equation}\label{eq:weighted-interpolation}
 \|v\|_{H^1}\le\epsilon\|v\|_{H^m}+C_\epsilon\|v\|_H,
 \qquad m=2,3 .
\end{equation}
There is an $H$-orthonormal basis in $\mathcal V$ whose partial
sum projections are orthogonal in both spaces. If
$v\in L^2(0,T;\mathcal V)$ and $(\iota_Rv)_t\in L^2(0,T;\mathcal V^*)$,
then $v$ has a continuous representative in $H$ and, for
$0\le s\le t\le T$,
\begin{equation}\label{eq:weighted-time-identity}
 \|v(t)\|_H^2-\|v(s)\|_H^2
 =2\int_s^t\langle(\iota_Rv)_\tau,v\rangle\,d\tau .
\end{equation}
\end{lemma}
\begin{proof}
Boundedness of $R$ and Rellich compactness give the first compact
embedding. Truncation in magnitude followed by smooth approximation
in unweighted $L^2$ gives density in $H$. The second embedding
has dense range by duality and injectivity of the first.
Failure of \eqref{eq:weighted-interpolation} for some $\epsilon$
would give a sequence of $H^1$ norm one bounded in $H^m$ and
converging to zero in $H$. A strongly convergent subsequence in
$H^1$ contradicts injectivity.

Diagonalize the compact positive operator on $\mathcal V$ defined by
$(\mathscr T u,\varphi)_{\mathcal V}=(u,\varphi)_H$.
Its kernel is zero. Normalize the eigenvectors $e_j$ in $H$.
Their span is dense in $\mathcal V$ and hence in $H$.
The associated projections $P_n$ are orthogonal in both spaces,
$P_n^*\iota_R=\iota_RP_n$ and $P_n^*\to I$ strongly on
$\mathcal V^*$ by the Riesz identification. Each coefficient
$(v,e_j)_H$ has derivative $\langle(\iota_R v)_t,e_j\rangle\in L^2$.
For $w=(P_n-P_m)v$ integrate the finite-dimensional norm identity
from $s$ to $t$ and average in $s$ to obtain
\[
 \sup_t\|w(t)\|_H^2\le T^{-1}\|w\|_{L^2H}^2
              +2\|w\|_{L^2\mathcal V}\|(\iota_Rw)_t\|_{L^2\mathcal V^*}.
\]
All three norms on the right tend to zero. Thus $P_nv$ converges
in $CH$. The integrands of the projected identities converge in
$L^1$ by strong convergence in $L^2\mathcal V$ and $L^2\mathcal V^*$,
which proves \eqref{eq:weighted-time-identity}.
\end{proof}
\subsection{Compatible coordinates and local evolution}\label{sec:local}
Throughout this subsection we use the fixed-star hypotheses of Sect.~\ref{sec:setup}, including the equilibrium identity. The coefficient estimates below hold on a common small deformation ball as in Sects.~\ref{sec:maps} and~\ref{sec:traction}.
Write
$\mathcal P_0(Y)=S_p(Y)-S_p(\Id)$ and
$\mathcal G(Y)=g[Y]-g[\Id]-B^2(Y-\Id)$.

\begin{proposition}\label{prop:chart}
Fix $c>0$. Near the equilibrium, compatible states are parametrized
by $(Y-\Id,W)\in H^3\times H$, where $W=cU-V$.
There is a unique $U=K(Y,W)\in H^2$, and $V=cU-W$.
The chart is $C^1$ into $H^3\times H^2\times H$, its inverse is
the restriction of $(Y-\Id,U,V)\mapsto(Y-\Id,cU-V)$, and
\begin{equation}\label{eq:chart-bound}
 \|U\|_{H^2}+\|V\|_H\le C(\|Y-\Id\|_{H^3}+\|W\|_H).
\end{equation}
If $W\in H^1$, then
\begin{equation}\label{eq:chart-high}
 \|K(Y,W)\|_{H^3}\le C(\|Y-\Id\|_{H^3}+\|W\|_{H^1}).
\end{equation}
Moreover $K:H^3\times H^1\to H^3$ is locally Lipschitz on this
higher-regularity part of the chart.
\end{proposition}
\begin{proof}
The chart equation is, for all $\varphi\in H^1$,
\[
 ((cI+2B)U,\varphi)_H+\int A(DY)DU:D\varphi
       =\int\mathcal P_0(Y):D\varphi+(\mathcal G(Y)+W,\varphi)_H.
\]
The left form is coercive by weighted Korn. Its skew part contributes
zero on the diagonal. Lax--Milgram gives a unique $H^1$ solution.
The deformed traction recovery, with stress in $H^1$ and body force in
$L^2$, gives $H^2$ and \eqref{eq:chart-bound}. Here
$\|RW\|_2\le\|R\|_\infty^{1/2}\|W\|_H$.
Subtract two chart equations. Their additional stress is
$[A(DY_2)-A(DY_1)]DU_2$, whose $H^1$ norm is bounded by
$C\|Y_2-Y_1\|_{H^3}\|U_2\|_{H^2}$, using
$H^2\cdot H^1\subset H^1$. Coercivity and the same recovery give
local Lipschitz dependence. The inverse is the restriction of the continuous map
$(Y-\Id,U,V)\mapsto(Y-\Id,cU-V)$. The argument uses the complete weighted
residual, with the pressure and viscous stresses in weak form.

To prove $C^1$ dependence, for $(\eta,Z)\in H^3\times H$ let
$\dot U$ solve the coercive linear equation
\begin{align}
 ((cI+2B)\dot U,\varphi)_H+\int A(DY)D\dot U:D\varphi
 &=\int[DS_p(Y)\eta-DA(DY)[D\eta]DU]:D\varphi\notag\\
 &\quad+(Dg[Y]\eta-B^2\eta+Z,\varphi)_H.
 \label{eq:chart-derivative}
\end{align}
Its stress belongs to $H^1$ by $H^2\cdot H^1\subset H^1$. The unweighted
body force $R(Dg[Y]\eta-B^2\eta+Z)$ belongs to $L^2$ since
$\|RZ\|_2^2\le\|R\|_\infty\|Z\|_H^2$.
Coercivity and traction recovery give
$\|\dot U\|_{H^2}\le C(\|\eta\|_{H^3}+\|Z\|_H)$.
Subtract this equation from the chart difference, keeping the
original operator on the left. The remaining stresses are the
$C^1$ pressure remainder, the coefficient Taylor remainder times
$DU$, and the first coefficient difference times $D(U_{\rm new}-U)$.
Their $H^1$ norms are respectively
$o(\|\eta\|_{H^3})$, $o(\|\eta\|_{H^3})\|U\|_{H^2}$ and
$O(\|\eta\|_{H^3}(\|\eta\|_{H^3}+\|Z\|_H))$.
To track the signs put $A_*=A(DY)$,
$\delta A=A(DY+D\eta)-A_*$ and $\delta U=U_{\rm new}-U$.
The equation for $\delta U-\dot U$ has the original left form and stress
\begin{align*}
 &S_p(Y+\eta)-S_p(Y)-DS_p(Y)\eta\\
 &\qquad-\big(\delta A-DA(DY)[D\eta]\big)DU-\delta A\,D\delta U .
\end{align*}
Indeed, the exact change of the viscous stress is
$A_*D\delta U+\delta A\,DU+\delta A\,D\delta U$.
The gravity remainder is $o(\|\eta\|_{H^3})$ in $L^2$ after
multiplication by $R$. The same recovery makes the solution remainder
$o(\|\eta\|_{H^3}+\|Z\|_H)$ in $H^2$.
Subtracting \eqref{eq:chart-derivative} at two base points and using
continuity of the pressure/gravity derivatives and matrix coefficients
proves operator continuity of this derivative. Thus the elliptic chart
maps $K$ and $V=cK-W$ are both $C^1$.

For $W\in H^1$, the original chart equation has stress in $H^2$
and body force $R[\mathcal G(Y)+W-(cI+2B)U]\in H^1$,
since its weak solution is already $H^1$ and $R\in W^{1,\infty}$.
The $k=1$ traction recovery and the coercive low-norm bound give
\eqref{eq:chart-high}. For $U_i=K(Y_i,W_i)$ with $W_i\in H^1$,
the additional stress in the difference equation now has $H^2$
norm at most $C\|Y_1-Y_2\|_{H^3}\|U_2\|_{H^3}$. The remaining
stress difference has $H^2$ norm at most $C\|Y_1-Y_2\|_{H^3}$.
The body force, after moving the shifted term to the right, is
\[
 R\big[\mathcal G(Y_1)-\mathcal G(Y_2)+W_1-W_2-(cI+2B)(U_1-U_2)\big].
\]
Apply \eqref{eq:deformed-recovery} with $k=1$ and use the
$H^1$ difference bound from coercivity. This gives
\[
 \|U_1-U_2\|_{H^3}
 \le C\big[(1+\|U_2\|_{H^3})\|Y_1-Y_2\|_{H^3}
                        +\|W_1-W_2\|_{H^1}\big].
\]
The natural viscous traction is zero because the pressure stress
has zero boundary trace.
\end{proof}

\subsubsection{The parabolic equation for the free coordinate}
At each time we recover the velocity by solving an elliptic problem with the prescribed traction. The free coordinate~$W$ evolves by a parabolic equation in the weighted space in which its initial value is prescribed.

For~$u,\varphi\in\mathcal V=H^1$ set
\begin{align}
 \langle\mathcal A_Yu,\varphi\rangle
 &=a_Y(u,\varphi)+(2Bu,\varphi)_H\,,\qquad L_Y=c\iota_R+\mathcal A_Y\,,\notag\\
 \langle\mathcal F(Y),\varphi\rangle
 &=\int\mathcal P_0(Y):D\varphi+(\mathcal G(Y),\varphi)_H\,.\label{eq:weakAF}
\end{align}
By \eqref{eq:equilibrium},
$\nabla P(R)=R\nabla w=R(g[\Id]-B^2y)$.
Integration by parts with $P(R)|_{\partial\Omega}=0$ gives the
equilibrium subtraction in \eqref{eq:weakAF}. On any compact interval
$I$ of positive length we allow an additional source
\[
 \langle\ell,\varphi\rangle=\int S:D\varphi+(k,\varphi)_H,
\]
where $S\in CH^1\cap L^2H^2\cap H^1(I;L^2)$ and
$k\in CH\cap L^2H^1\cap H^1(I;H)$.
Write $\mathcal F(I)$ for this space of pairs and use the norm
\begin{equation}\label{B1:source-norm}
 \begin{aligned}
 \|(S,k)\|_{\mathcal F(I)}^2
   & =\|S\|_{CH^1}^2+\|S\|_{L^2H^2}^2+\|S_t\|_{L^2L^2}^2\\
   &\quad+\|k\|_{CH}^2+\|k\|_{L^2H^1}^2+\|k_t\|_{L^2H}^2 .
 \end{aligned}
\end{equation}
On $I=[0,T]$, $0<T\le1$, abbreviate this norm by
$\|(S,k)\|_{\rm src}$. The traction $Sn$ may be nonzero.
Put $\mathcal W_T=CH\cap L^2\mathcal V$ and
$\mathcal B_T=CH^3\times\mathcal W_T$, with sum norms on the
intersection and product. Throughout this construction $q$ has
the meaning given in Corollary~\ref{cor:two-norms}.

\begin{lemma}\label{lem:W-equiv}
For~$(Y-\Id,W)\in\mathcal B_T$ with small deformation, set
\begin{equation}\label{eq:W-static}
 U=L_Y^{-1}(\iota_R W+\mathcal F(Y)+\ell)\,.
\end{equation}
This defines a~$C^q$ map of the paths and sources into~$CH^2\cap L^2H^3$. In the class~\eqref{eq:strongclass}, the system
$\iota_R U_t+\mathcal A_YU=\mathcal F(Y)+\ell$, $Y_t=U$,
is equivalent to~\eqref{eq:W-static} coupled to
\begin{align}
 Y_t&=U\,,\qquad W=cU-V\,,\notag\\
 (\iota_R W)_t+\mathcal A_YW
 &=c(\mathcal F(Y)+\ell)-\mathcal F'(Y)U+\mathcal A'_Y[U]U-\ell_t\,.\label{eq:W-evolution}
\end{align}
In the converse direction we assume only $(Y-\Id,W)\in\mathcal B_T$ with small deformation and the equations for $Y_t$ and $(\iota_R W)_t$ in distributions, with $U$ given by~\eqref{eq:W-static}. We set $V=cU-W$ and derive $U_t=V$.
\end{lemma}
\begin{proof}
By~\eqref{eq:deformed-korn}, $\langle L_Yu,u\rangle\ge c_0\|u\|_{\mathcal V}^2$ with~$c_0>0$ uniform. Thus~$L_Y:\mathcal V\to\mathcal V^*$ is an isomorphism by Lax--Milgram. For an unweighted body force~$f$ and stress~$G$, let~$T(f,G)$ be the inverse at~$\Id$ applied to~$\varphi\mapsto\int_\Omega(f\cdot\varphi+G:D\varphi)$. Moving~$R(cI+2B)u$ to the right in~\eqref{eq:constant-traction} and using~$R\in W^{1,\infty}$ gives, for~$i=0,1$,
\begin{align*}
 \|T(f,G)\|_{H^{i+2}}&\le C(\|f\|_{H^i}+\|G\|_{H^{i+1}})\,,\\
 \|T(0,(A(DY)-A(I))Du)\|_{H^{i+2}}
 &\le C\|Y-\Id\|_{H^3}\|u\|_{H^{i+2}}\,.
\end{align*}
For the second line use~$H^2\cdot H^{i+1}\subset H^{i+1}$. Call the operator in that line~$B_Y$. The inverse for~$Y$ is~$\sum_{n\ge0}(-B_Y)^nT$ in both norms when~$\|B_Y\|<1/2$. The sums agree by weak uniqueness and are analytic in~$Y$. In particular, the coefficient of~$W$ in~\eqref{eq:W-static} acts both from~$H$ to~$H^2$ and from~$\mathcal V$ to~$H^3$, since
\begin{equation*}
 \|RW\|_2\le\|R\|_\infty^{1/2}\|W\|_H,\qquad
 \|RW\|_{H^1}\le C\|W\|_{H^1}\,.
\end{equation*}
The stress and body force for the remaining terms are~$(\mathcal P_0(Y)+S,R(\mathcal G(Y)+k))$. Use~\eqref{eq:two-norms} and Lemma~\ref{packet:gravity}. Continuous path substitution preserves~$C^q$ because the range of a given path is compact, so continuity of each derivative is uniform for perturbations of that path tending to zero in supremum norm. The operator-valued coefficients multiply the respective continuous and square-integrable data boundedly. In particular, with~$X_T=CH^2\cap L^2H^3$,
\begin{equation}\label{eq:W-recover}
 \|U\|_{X_T}\le C\big(\|Y-\Id\|_{CH^3}+\|W\|_{\mathcal W_T}+\|(S,k)\|_{\rm src}\big)\,,
\end{equation}
and its first variation satisfies an analogous estimate.
Indeed, denote increments by $(\eta,Z,\widehat S,\widehat k)$ and
the corresponding variation of $\ell$ by $\widehat\ell$.
Differentiation of the inverse series, or of its defining equation, yields
\[
 L_Y\dot U=\iota_R Z+\mathcal F'(Y)\eta+\widehat\ell-\mathcal A'_Y[\eta]U.
\]
For $i=0,1$ the stress satisfies
\begin{align*}
 &\|DS_p(Y)\eta+\widehat S-DA(DY)[D\eta]DU\|_{H^{i+1}}\\
 &\qquad\le C\|\eta\|_{H^3}(1+\|U\|_{H^{i+2}})
                 +\|\widehat S\|_{H^{i+1}}.
\end{align*}
Use the two bounds for $RZ$ above, also with $Z$ replaced by
$\widehat k$, and $\|R D\mathcal G(Y)\eta\|_{H^1}\le C\|\eta\|_{H^3}$.
Taking the time supremum for $i=0$ and the $L^2$ norm for $i=1$ gives
\[
 \|\dot U\|_{X_T}\le C\big((1+\|U\|_{X_T})\|\eta\|_{CH^3}
    +\|Z\|_{\mathcal W_T}+\|(\widehat S,\widehat k)\|_{\rm src}\big)
\]
uniformly for $0<T\le1$.

For a strong solution, $Y_t=U\in L^2H^3$ and
$U_t=V\in L^2\mathcal V$. Consequently $L_Y$ belongs to
$H^1(0,T;\mathcal L(\mathcal V,\mathcal V^*))$ and
$\mathcal F(Y)\in H^1(0,T;\mathcal V^*)$. Differentiating
$L_YU=\iota_R W+\mathcal F(Y)+\ell$ in $\mathcal V^*$ and
substituting~$U_t=cU-W$ gives
\begin{align*}
 (\iota_R W)_t
 &=L_Y(cU-W)+\mathcal A'_Y[U]U-\mathcal F'(Y)U-\ell_t\\
 &=c(\mathcal F(Y)+\ell)-\mathcal A_YW+\mathcal A'_Y[U]U-\mathcal F'(Y)U-\ell_t\,.
\end{align*}
Conversely,~\eqref{eq:W-recover} and~$Y_t=U$ give~$Y\in H^1_tH^3$. The right-hand side of~\eqref{eq:W-evolution} belongs to~$L^2\mathcal V^*$ by
\begin{align*}
 \|\mathcal F'(Y)U\|_{\mathcal V^*}&\le C\|U\|_{H^1},&
 \|\mathcal A'_Y[U]U\|_{\mathcal V^*}
 &\le C\|DU\|_4^2\le C\|U\|_{H^2}^2\,,\\
 \|\ell_t\|_{\mathcal V^*}&\le C(\|S_t\|_2+\|k_t\|_H),&
 \|\mathcal A_YW\|_{\mathcal V^*}&\le C\|W\|_{\mathcal V}\,.
\end{align*}
The first bound follows from \eqref{packet:weakp} and
\eqref{packet:weakgravity}. Hence $\iota_R W\in H^1_t\mathcal V^*$.
Now $L_Y\in H^1_t\mathcal L(\mathcal V,\mathcal V^*)$ because
$Y\in H^1_tH^3$ and the coefficient map is smooth into $H^2$.
The uniformly bounded inverses satisfy
\[
 L_Z^{-1}-L_Y^{-1}=L_Z^{-1}(L_Y-L_Z)L_Y^{-1},\qquad
 (L_Y^{-1})_t=-L_Y^{-1}\mathcal A'_Y[U]L_Y^{-1}
              \in L^2_t\mathcal L(\mathcal V^*,\mathcal V).
\]
The chain rule follows by smooth approximation in $H^1_tH^3$,
which gives uniform convergence of the operators and strong $L^2$
convergence of their time derivatives. In particular
$\mathcal F(Y)+\ell\in H^1_t\mathcal V^*$. Both factors on the
right of \eqref{eq:W-static} now have $H^1$ time regularity in
their respective spaces. The product rule first gives
$U\in H^1_t\mathcal V$ and then
\begin{align*}
 L_YU_t&=(\iota_R W)_t+\mathcal F'(Y)U+\ell_t-\mathcal A'_Y[U]U\\
 &=c(\mathcal F(Y)+\ell)-\mathcal A_YW\\
 &=c(L_YU-\iota_R W)-\mathcal A_YW=L_Y(cU-W)\,.
\end{align*}
Injectivity proves~$U_t=V\in\mathcal W_T$, and~$(\iota_R V)_t=c\iota_R V-(\iota_R W)_t\in L^2\mathcal V^*$. Equation~\eqref{eq:W-static} now gives the momentum identity at every time by continuity. At time zero, the choice~$W_0=cU_0-V_0$ recovers any pair satisfying~$\iota_RV_0+\mathcal A_{Y_0}U_0=\mathcal F(Y_0)+\ell(0)$ by elliptic uniqueness, with traction~$A(DY_0)DU_0 n=S(0)n$. In this identity, the initial acceleration enters only through the weighted pairing.
\end{proof}

\begin{theorem}[Local strong evolution]\label{thm:local}
Under the fixed-star hypotheses of Sect.~\ref{sec:setup}, including the base EOS~\eqref{eq:eos} and fixed $\nu_s,\nu_b>0$, there are
$d_*,T_*,C>0$ such that every compatible initial state with
\[
 d_0^2=\|Y_0-\Id\|_{H^3}^2+\|U_0\|_H^2+\|V_0\|_H^2\le d_*^2
\]
has a unique solution of \eqref{eq:weak} on $[0,T_*]$ satisfying
\begin{equation}\label{eq:strongclass}
 Y-\Id\in CH^3,\quad U\in CH^2\cap L^2H^3,\quad
 V=U_t\in CH\cap L^2H^1,\quad(\iota_RV)_t\in L^2(0,T_*;\mathcal V^*).
\end{equation}
Moreover
\begin{equation}\label{eq:localbound}
 \sup_{0\le t\le T_*}(\|Y-\Id\|_{H^3}^2+\|U\|_{H^2}^2+\|V\|_H^2)
 +\int_0^{T_*}(\|U\|_{H^3}^2+\|V\|_{H^1}^2)\,dt\le Cd_0^2.
\end{equation}
The time and bound are uniform on this ball, and the solution is
locally Lipschitz in the initial graph state. It preserves the physical
vacuum and all symmetries of the initial data under orthogonal maps
preserving the reference star and commuting with $B$. It can be
restarted uniformly while its graph state remains in a fixed
sufficiently small ball.
Under the EOS assumptions of Corollary~\ref{cor:two-norms}, the
solution map in free initial coordinates is $C^q$ with values in
\[
 C([0,T_*];H^3)\times (CH^2\cap L^2H^3)\times(CH\cap L^2H^1)
\]
for the triple $(Y-\Id,U,V)$. The map to $(\iota_R V)_t$ with
values in $L^2(0,T_*;\mathcal V^*)$ is also $C^q$.
In the forced problem, let
$\|d\|=\|Y_0-\Id\|_{H^3}+\|W_0\|_H+\|(S,k)\|_{\rm src}$.
For small $\|d\|$, recover $U_0$ by~\eqref{eq:W-static} at $t=0$
and put $V_0=cU_0-W_0$. The path depends jointly $C^q$ on these
free data and sources, with $C\|d\|^2$ on the right
of~\eqref{eq:localbound}. For symmetry preservation we impose
the same symmetries on~$(S,k)$.
\end{theorem}
\begin{proof}
\emph{The fixed linear equation.}
Denote the solution of~$(\iota_R w)_t+\mathcal A_{\Id}w=h$, $w(0)=w_0$, by~$\mathcal S(w_0,h)$. We need
\begin{equation}\label{eq:W-linear}
 \|w\|_{\mathcal W_T}+\|(\iota_R w)_t\|_{L^2\mathcal V^*}
 \le C(\|w_0\|_H+\|h\|_{L^2\mathcal V^*})\,.
\end{equation}
Project onto the first~$n$ vectors of the triple basis used in~\eqref{eq:weighted-time-identity}. The finite system with the projected data has identity mass matrix. Testing with~$w_n$, using skew symmetry and~\eqref{eq:weighted-korn}, gives
\begin{equation*}
 \tfrac12(\|w_n\|_H^2)'+c_1\|w_n\|_{\mathcal V}^2
 \le C\|w_n\|_H^2+\tfrac12c_1\|w_n\|_{\mathcal V}^2+C\|h\|_{\mathcal V^*}^2\,.
\end{equation*}
Indeed, if $e_i$ are the $H$-normalized basis elements and
$w_n=\sum_{i=1}^n u_i e_i$, the coefficient vector solves
\[
 u'+M_nu=b_n,\quad (M_n)_{ij}=\langle\mathcal A_{\Id}e_j,e_i\rangle,
 \quad (b_n)_i=\langle h,e_i\rangle,\quad u_i(0)=(w_0,e_i)_H.
\]
Its solution $e^{-tM_n}u(0)+\int_0^t e^{-(t-s)M_n}b_n(s)\,ds$
is absolutely continuous. After moving half of the coercive
term to the left, multiplication by $2e^{-2Ct}$ and integration give
\[
 e^{-2Ct}\|w_n(t)\|_H^2+c_1\int_0^t e^{-2Cs}\|w_n\|_{\mathcal V}^2\,ds
 \le\|w_0\|_H^2+2C\int_0^t e^{-2Cs}\|h\|_{\mathcal V^*}^2\,ds .
\]
For $T\le1$ the weights lie between $e^{-2C}$ and one, giving
the bound in~\eqref{eq:W-linear} for $\|w_n\|_{\mathcal W_T}$. Since the projections are contractions in~$\mathcal V$, the projected equation gives~$\|(\iota_R w_n)_t\|_{\mathcal V^*}\le\|h\|_{\mathcal V^*}+C\|w_n\|_{\mathcal V}$. Pass to weak limits in both square-integrable spaces. For~$\chi\in C^1([0,T])$ with $\chi(T)=0$ and fixed~$\varphi\in\mathcal V$, the projected tests converge strongly and yield
\begin{equation*}
 -\int_0^T(w,\varphi)_H\chi'+\int_0^T\langle\mathcal A_{\Id}w-h,\varphi\rangle\chi
 =(w_0,\varphi)_H\chi(0)\,.
\end{equation*}
By~\eqref{eq:weighted-time-identity} the limit has a continuous trace in $H$. Integration by parts identifies the initial value as $w_0$. The same energy estimate for the limit yields~\eqref{eq:W-linear}, and its application to differences gives uniqueness.

\emph{The path map.}
Put~$x=(Y-\Id,W)$ and~$d=(Y_0-\Id,W_0,S,k)$, using the norm of the theorem. With~$U$ from~\eqref{eq:W-static} define
\begin{align}
 H_d(x)&=(\mathcal A_{\Id}-\mathcal A_Y)W+c(\mathcal F(Y)+\ell)
 -\mathcal F'(Y)U+\mathcal A'_Y[U]U-\ell_t\,,\notag\\
 \mathcal T_d(x)&=\left(Y_0-\Id+\int_0^\cdot U(t)\,dt,\ \mathcal S(W_0,H_d(x))\right).\label{eq:W-map}
\end{align}
The map $(x,d)\mapsto\mathcal T_d(x)$ is $C^q$ into $\mathcal B_T$
on an open ball. Indeed, by \eqref{eq:two-norms} and
Lemma~\ref{packet:gravity}, $\mathcal F\in C^{q+1}(H^3,\mathcal V^*)$
and its derivatives through order $q+1$ admit one $H^1$ direction.
For $0\le j\le q$ the derivatives of $\mathcal F'(Y)U$ are sums
over $I\subset\{1,\ldots,j\}$ of terms
\[
 \mathcal F^{(|I|+1)}(Y)[(\eta_i)_{i\in I},D^{j-|I|}U[h_{I^c}]],
\]
where $h_i$ are increments and $\eta_i$ their deformation parts.
Each $L^2\mathcal V^*$ norm is bounded by
\[
 C\sqrt T\prod_{i\in I}\|\eta_i\|_{CH^3}
                \|D^{j-|I|}U[h_{I^c}]\|_{CH^2}.
\]
This uses the weak slot for the velocity and the continuous
operator norm extension, including when $|I|=q$.
For the coefficient times $W$, use the product rule with an
$L^\infty_{t,x}$ coefficient and one $L^2_tL^2_x$ gradient of $W$
or of its variation. In the last viscous term each product has a
bounded coefficient and two velocity gradients, including their
variations, with
\begin{equation*}
 \|Dv\,Dw\|_{L^2_t L^2_x}\le\sqrt T\|Dv\|_{CL^4}\|Dw\|_{CL^4}
 \le C\sqrt T\|v\|_{X_T}\|w\|_{X_T}\,.
\end{equation*}
These continuous multilinear operations also give continuity of every derivative.

On a ball~$\|x\|_{\mathcal B_T}+\|d\|\le r$ write~$(\eta,Z)$ for a unit path increment and~$\dot U$ for the corresponding variation. We have~$\|U\|_{X_T}\le Cr$ and~$\|\dot U\|_{X_T}\le C$. The four path-dependent terms in~$H_d$ satisfy
\begin{align*}
 \|(\mathcal A_{\Id}-\mathcal A_Y)Z-\mathcal A'_Y[\eta]W\|_{L^2\mathcal V^*}
 &\le C(r\|Z\|_{L^2\mathcal V}+\|\eta\|_{CH^3}\|W\|_{L^2\mathcal V})\,,\\
 c\|\mathcal F'(Y)\eta\|_{L^2\mathcal V^*}
 +\|\mathcal F'(Y)\dot U\|_{L^2\mathcal V^*}
 &\le C\sqrt T(\|\eta\|_{CH^3}+\|\dot U\|_{CH^2})\,,\\
 \|\mathcal F''(Y)[\eta,U]\|_{L^2\mathcal V^*}
 &\le C\|\eta\|_{CH^3}\|U\|_{L^2H^3}\,,\\
 \|\delta(\mathcal A'_Y[U]U)\|_{L^2\mathcal V^*}
 &\le C\sqrt T(r^2+2r)\,.
\end{align*}
Here $\mathcal F'(Y)\dot U$ gains $\sqrt T$ from the weak slot.
For $\mathcal F''(Y)[\eta,U]$ the displayed estimate uses
$\|U\|_{L^2H^3}\le Cr$ on the path ball. The last line has factors
$(D\eta,DU,DU)$, $(D\dot U,DU)$ and $(DU,D\dot U)$.
The time integral in the first component of \eqref{eq:W-map}
has norm at most $\sqrt T$ from $L^2H^3$ to $CH^3$.
Thus \eqref{eq:W-linear} gives
\begin{equation*}
 \|D_x\mathcal T_0(0)\|\le C\sqrt T,\qquad
 \|D_x\mathcal T_d(x)\|\le C(\sqrt T+r)\,.
\end{equation*}
Choose $r$ and $T_*\le1$ so that the last bound is below $1/2$ for $0<T\le T_*$. At $x=0$, estimates~\eqref{eq:W-recover} and~\eqref{eq:W-linear} give $\|\mathcal T_d(0)\|\le C\|d\|$, uniformly in $T$. The viscous product there costs at most $C\sqrt T\|d\|^2$. Take $\|d\|<r/4$ with $C\|d\|<r/8$. Then $\mathcal T_d$ maps the closed path ball of radius $r/4$ strictly into itself and contracts there. More precisely,
\[
 \|\mathcal T_d(x)\|_{\mathcal B_T}
 \le C\|d\|+\tfrac12\|x\|_{\mathcal B_T}<r/8+r/8=r/4 .
\]
Its fixed point satisfies $\|x\|\le 2C\|d\|$. The derivative in
$x$ of $x-\mathcal T_d(x)$ is invertible since
\[
 (I-D_x\mathcal T_d(x))^{-1}
    =\sum_{n=0}^\infty (D_x\mathcal T_d(x))^n,\qquad
 \big\|(I-D_x\mathcal T_d(x))^{-1}\big\|\le 2 .
\]
The Banach implicit function theorem gives $C^q$ dependence on
the open data ball, with first derivative
$D_d x=(I-D_x\mathcal T_d(x))^{-1}D_d\mathcal T_d(x)$.
Lemma~\ref{lem:W-equiv} gives \eqref{eq:strongclass} and
\eqref{eq:localbound}, since $\|W_0\|_H\le c\|U_0\|_H+\|V_0\|_H$.
By Lemma~\ref{lem:W-equiv}, the map to $U$ is $C^q$ into
$CH^2\cap L^2H^3$. Subtraction in $CH\cap L^2H^1$ gives the same
regularity for $V=cU-W$. Together with the first component $Y-\Id$ of
the fixed point, this proves the assertion for the entire path.
In addition,
\[
 (\iota_R V)_t=c\iota_R V+\mathcal A_{\Id}W-H_d(x)
\]
has the same $C^q$ dependence into $L^2\mathcal V^*$.
For $T=T_*$ continuity of the derivative at zero gives a uniform
bound on a smaller ball. Under $\mathsf E_4$ the same argument
bounds the second derivative. Integrating on line segments gives
a Lipschitz differential and a quadratic Taylor remainder there,
also for time evaluations in the continuous path norms.

If another strong path agrees with this solution through time $s<T_*$, the
restarted data on $[s,s+\delta]$ have norm less than $r/2$.
Indeed the state at $s$ has norm less than $r/4$, and the source
norm cannot increase under restriction. By continuity in $H^3\times H$
and absolute continuity of the time integral of $\|W\|_{\mathcal V}^2$,
the competing path has norm less than $r/2$ on this interval for
small $\delta>0$. Both restrictions solve the same fixed point problem
by Lemma~\ref{lem:W-equiv}, with the same contraction estimate.
Their agreement thus extends to $s+\delta$. The set of times through which they agree is closed by continuity, so agreement persists to $T_*$. The uniform time for unforced restart follows by applying the construction to the current compatible state.

\emph{An energy estimate for comparison on longer intervals.} We record separately the unforced difference inequality.
For two unforced strong solutions remaining in this deformation ball, put
$\eta=Y_1-Y_2$, $v=U_1-U_2$, $z=V_1-V_2$.
Let $m$ bound their $L^\infty H^2$ velocities. The difference
equation with $a_{Y_1}$ on the left has stress and body force
\[
 \begin{aligned}
 S_\Delta&=S_p(Y_1)-S_p(Y_2)-[A(DY_1)-A(DY_2)]DU_2,\\
 f_\Delta&=R[\mathcal G(Y_1)-\mathcal G(Y_2)-z-2Bv].
 \end{aligned}
\]
Apply \eqref{eq:deformed-recovery} with $k=0,1$.
At the lower order $\|Rz\|_2\le C\|z\|_H$, and at the higher
order $\|Rz\|_{H^1}\le C\|z\|_{H^1}$ almost everywhere.
The coefficient difference costs $C\|\eta\|_{H^3}$ in $H^2$.
Use \eqref{eq:weighted-interpolation} at order $k+2$ to absorb
the terms $C\|v\|_{H^1}$. This gives
\begin{align}
 \|v\|_{H^2}
 &\le C[\|z\|_H+\|v\|_H+(1+m)\|\eta\|_{H^3}],\label{eq:diff-recover2}\\
 \|v\|_{H^3}
 &\le C[\|z\|_{H^1}+\|v\|_H+
                          (1+\|U_2\|_{H^3})\|\eta\|_{H^3}].
 \label{eq:diff-recover3}
\end{align}
Write $\Delta F=F_1-F_2$ for the difference of corresponding quantities.
Here $A_i=A(DY_i)$ and $A_{i,t}=DA(DY_i)[DU_i]$.
Since $A_i\in H^1_tH^2$ and $DU_i\in H^1_tL^2$, the product
rule for $H^2\cdot L^2\subset L^2$ yields
$(A_i DU_i)_t=A_{i,t}DU_i+A_i DV_i$ in $L^2_tL^2$.
Subtracting and keeping $A_1Dz$ on the left gives
\begin{align*}
 \langle(\iota_Rz)_t,\varphi\rangle
  +(2Bz,\varphi)_H+a_{Y_1}(z,\varphi)
  &=\int S_1^*:D\varphi+(f_1^*,\varphi)_H,\\
 S_1^*&=\Delta(DS_p(Y)U)-\Delta(A_tDU)-\Delta A\,DV_2,\\
 f_1^*&=\Delta(Dg[Y]U)-B^2v .
\end{align*}
The last two terms of $S_1^*$ satisfy
\[
 \|\Delta A\,DV_2\|_2\le C\|\eta\|_{H^3}\|V_2\|_{H^1},\qquad
 \|\Delta(A_tDU)\|_2\le C_m(\|v\|_{H^2}+\|\eta\|_{H^3}).
\]
For the second bound put $F_i=DY_i$ and expand
\begin{align*}
 \Delta(A_tDU)
 &=DA(F_1)[Dv]DU_1+DA(F_1)[DU_2]Dv\\
 &\qquad+\big(DA(F_1)-DA(F_2)\big)[DU_2]DU_2,\\
 \|\Delta(A_tDU)\|_2
 &\le C\|Dv\|_4(\|DU_1\|_4+\|DU_2\|_4)
       +C\|D\eta\|_\infty\|DU_2\|_4^2.
\end{align*}
Use $H^1\hookrightarrow L^4$ for the gradients and the $L^\infty$ bound
$C\|\eta\|_{H^3}$ for the coefficient difference. The mixed pressure
and gravity estimates give
\[
 \|\Delta(DS_p(Y)U)\|_2+\|\Delta(Dg[Y]U)\|_H
                \le C_m(\|v\|_{H^1}+\|\eta\|_{H^3}).
\]
Put $E_*=\|\eta\|_{H^3}^2+\|v\|_H^2+\|z\|_H^2$ and
$D_*=1+\|V_2\|_{H^1}^2+\|U_2\|_{H^3}^2$. By the preceding bounds,
\eqref{eq:diff-recover2} and $\|B^2v\|_H\le\omega^2\|v\|_H$,
\[
 \|S_1^*\|_2+\|f_1^*\|_H\le C_m(D_*E_*)^{1/2}.
\]
This bound is square integrable in time. We may take $\varphi=z$ and use
\eqref{eq:weighted-time-identity}. The Coriolis term vanishes since
$B^T=-B$. Young's inequality, Korn's inequality and
\eqref{eq:diff-recover3} give
\begin{align*}
 (\|z\|_H^2+\|v\|_H^2)'+c_0\|z\|_{H^1}^2
 &\le C_m D_* E_* ,\\
 \|v\|_{H^3}^2 &\le C_2(\|z\|_{H^1}^2+D_*E_*).
\end{align*}
Here $(\|v\|_H^2)'=2(v,z)_H\le E_*$. Add $\epsilon(\|\eta\|_{H^3}^2)'\le\epsilon(E_*+\|v\|_{H^3}^2)$ to the first inequality. Then add~$\epsilon\|v\|_{H^3}^2$ to both sides and use the second inequality to bound the two resulting terms on the right. Choose $0<\epsilon<1$ with $2\epsilon C_2<c_0/2$, and put $\mathcal E=E_*-(1-\epsilon)\|\eta\|_{H^3}^2$. Using $E_*\le\epsilon^{-1}\mathcal E$ yields
\begin{equation}\label{eq:difference}
 \mathcal E'+c_1(\|z\|_{H^1}^2+\|v\|_{H^3}^2)
 \le C_m(1+\|V_2\|_{H^1}^2+\|U_2\|_{H^3}^2)\mathcal E,
\end{equation}
where $\mathcal E\asymp
\|\eta\|_{H^3}^2+\|v\|_H^2+\|z\|_H^2$.
On the common local interval the coefficient has a uniformly bounded integral by~\eqref{eq:localbound}. Gronwall's inequality and~\eqref{eq:diff-recover2} give Lipschitz dependence in the graph norm and uniqueness.
In integrated form, set $B_m(t)=C_m\int_0^tD_*(s)\,ds$.
Multiplying~\eqref{eq:difference} by $e^{-B_m(t)}$ gives
\[
 \mathcal E(t)+c_1\int_0^t
       (\|z\|_{H^1}^2+\|v\|_{H^3}^2)\,ds
 \le e^{B_m(t)}\mathcal E(0),
\]
since $e^{B_m(t)-B_m(s)}\ge1$ for $s\le t$.

The momentum identity is continuous in time with values in
$\mathcal V^*$. Thus at each time the state satisfies the
compatibility identity, including $\ell(t)$ in the forced case. For an orthogonal map $O$ preserving $\Omega$ and $R$ and
commuting with $B$, the equation is invariant under
$Y(y)\mapsto O^TY(Oy)$ and the analogous transformation of vector
fields, with $S(y)\mapsto O^TS(Oy)O$. This follows by change of
variables in the Newton integral and the identity
$\mathbb T(O^TMO)=O^T\mathbb T(M)O$. Uniqueness consequently
preserves the indicated symmetries, including axial rotations and,
when imposed, reflection across the equatorial plane. Finally $Y$ remains a $C^1$ diffeomorphism and the
vacuum trace established in the pressure section gives
\[
 \Tr_{\partial\Omega}[(\nabla_xh(\rho))\circ Y]
       =j^{1-\gamma}F^{-T}Dw,\qquad
 (\partial_{n_Y}h(\rho))\circ Y
       =j^{1-\gamma}|F^{-T}n|\,\partial_nw<0.
\]
By Lemma~\ref{packet:vacuum}, the pulled-back gradient is the sum of
a continuous field and an $H^1_0$ field. Its trace is the restriction
of the continuous summand to the boundary.
\end{proof}
%============================================================================
\section{The physical phase space and qualitative instability}\label{sec:physical}

Fix an equilibrium satisfying the geometric and pressure hypotheses of Sect.~\ref{sec:setup}. Put~$M=\int_\Omega R$, $I_0=\int_\Omega r^2R$ and~$J=\omega I_0$. All triples and coordinate balls in this section are axisymmetric. We first identify material descriptions of the same physical state. We then restrict the dynamics to states with angular momentum~$J$, zero axial momentum, and zero axial first moment. The construction of the physical space, the conservation laws, and uniform continuation apply for every value of the unstable index, including zero. If the reference star and the data are reflection symmetric, we may impose that symmetry as well.

Proposition~\ref{prop:chart} gives free coordinates $(Y,W)$, where
$W=cU-V$, and
\begin{equation}\label{eq:physical-chart-bound}
 \|U\|_{H^2}+\|V\|_H
 \le C\bigl(\|Y-\Id\|_{H^3}+\|W\|_H\bigr).
\end{equation}
Theorem~\ref{thm:local} gives a uniform existence time for a sufficiently
small coordinate ball and the regularity
\begin{equation}\label{eq:physical-class}
 Y-\Id\in C H^3,\qquad
 U=Y_t\in C H^2\cap L^2H^3,\qquad
 V=U_t\in C H\cap L^2H^1.
\end{equation}
Here and below $H=L^2(\Omega,R\,dy;\R^3)$, and time spaces refer to
each compact existence interval. Axisymmetry of a map or field means
equivariance under rotations about the $z$ axis. Reflection symmetry,
when imposed, means equivariance under $S=\operatorname{diag}(1,1,-1)$.

The last time-regularity condition of~\eqref{eq:strongclass} follows from~\eqref{eq:physical-class} and the equation. By a fixed relabeling (Lemma~\ref{lem:physical-relabel}) we may work in a small chart locally in time. Indeed, $Y_t=U\in L^2H^3$ and $U_t=V\in L^2H^1$. The latter equality holds in distributions on the interior, where $R$ is locally bounded below. As $U,V\in L^2H^1$, it gives $U\in H^1_tH^1$ on the full domain. With the notation of~\eqref{eq:weakAF}, differentiation in distributions gives
\[
 (\iota_R V)_t=\mathcal F'(Y)U-\mathcal A'_Y[U]U-\mathcal A_Y V
       \quad\text{in }L^2(I;(H^1)^*).
\]
In particular, the product rule for $\mathcal A_YU$ can be applied in the dual of $H^1$, since $Y\in H^1(I;H^3)$, the coefficients are smooth functions of $DY$ on the chart, and $U\in H^1(I;H^1)$. The first term is bounded by $C\|U\|_{H^1}$ in the dual norm, the second by $C\|DU\|_4^2$ and the last by $C\|V\|_{H^1}$. For example, differentiating the coefficient of $DU$ in the
bilinear form and testing on $\varphi$ costs
\[
 \left|\int_\Omega (DA(F)[DU]DU):D\varphi\right|
 \le C\|DU\|_4^2\|D\varphi\|_2,\qquad
 \int_I\|DU\|_4^4\,dt\le C |I|\|U\|_{C(I;H^2)}^4 .
\]
Here $H^1\hookrightarrow L^4$ on the bounded three-dimensional domain.
These are the chain rules used in Lemma~\ref{lem:W-equiv}. Thus the local uniqueness theorem applies to the material representatives used below.

We derive the material identity~\eqref{eq:weak} from the inertial equations.
Put $O(t)=e^{tB}$ and $X(t,y)=O(t)Y(t,y)$.
For smooth motions the identities $O_t=OB$, $O^TO=I$ and $\det O=1$
give
\begin{align*}
 X_t&=O(U+BY),\qquad X_{tt}=O(U_t+2BU+B^2Y),\\
 (Dv)(t,X)&=D_yX_t(D_yX)^{-1}=O(DUF^{-1}+B)O^T,\\
 (\det D_y X)_t&=j\Tr(DUF^{-1})=j(\operatorname{div}v)(t,X).
\end{align*}
Consequently $\partial_t(\rho(t,X)j)=j(\rho_t+\Div(\rho v))(t,X)=0$.
In the Newton integral change the integration variable to $O Y(z)$.
Since $|Oa|=|a|$, we obtain
\[
 O^T\nabla\phi(t,X(t,y))
 =-\int_\Omega\frac{O^TO(Y(y)-Y(z))}{|O(Y(y)-Y(z))|^3}
                  \rho(t,X(t,z))j(z)\,dz=g[Y](y).
\]
For a test field with $\psi(X)=O\varphi$ we have
$D\psi(X)=O D\varphi F^{-1}O^T$.
The equality $\mathbb T(OLO^T)=O\mathbb T(L)O^T$ and
$\mathbb T(B)=0$ give the rotating stress
$\Sigma=\mathbb T(DUF^{-1})-P(R/j)I$.
Writing $\Sigma_{\rm in}(X)=O\Sigma O^T$, integration by parts gives
\[
 \int_{\Omega(t)}\Div\Sigma_{\rm in}\cdot\psi\,dx
 =\int_{\partial\Omega(t)}(\Sigma_{\rm in} n)\cdot\psi\,dS
    -\int_{\Omega(t)}\Sigma_{\rm in}:D\psi\,dx .
\]
The boundary term vanishes by the traction condition. The stress pairing
on the left of the weak equation is therefore
\[
 \int_{\Omega(t)}\Sigma_{\rm in}:D\psi\,dx
 =\int_\Omega j\Sigma:(D\varphi F^{-1})\,dy
 =\int_\Omega (j\Sigma F^{-T}):D\varphi\,dy .
\]
Together with $\rho(t,X)j=R$ this gives~\eqref{eq:weak}.

For a path in~\eqref{eq:physical-class}, the pulled-back velocity gradient belongs to $H^1$, since $DU\in H^1$ and $F^{-1}\in H^2$ acts by multiplication on $H^1$ in three dimensions. Thus $S_v\in H^1$. The pressure stress has zero trace by Lemma~\ref{packet:pressure} and $P(0)=0$.
Write $\Sigma$ for the full pulled-back stress, with the Piola
factor included. After testing in the interior, the remaining boundary
functional on a test field $Z$ is
\[
 \int_\Omega \big(\Sigma:DZ+\Div\Sigma\cdot Z\big)
       =\langle\Sigma n,\Tr Z\rangle_{\partial\Omega}.
\]
For the unforced equation $\Sigma\in H^1$ at almost every time.
The trace map from $H^1$ onto $H^{1/2}(\partial\Omega)$ therefore
identifies testing against all $H^1$ fields with zero total traction.
In the forced weak formulation any additional stress contributes
to the same functional through its pairing with $DZ$.

\subsection{Relabeling and the quotient topology}

Let $\mathcal G_{R,\mathrm{ax}}$ consist of orientation-preserving
$C^1$ diffeomorphisms $\psi$ of $\overline\Omega$ onto itself, with
$\psi,\psi^{-1}\in H^3$, equivariant under axial rotations, such that
\begin{equation}\label{eq:physical-group}
 R(\psi(y))\det D\psi(y)=R(y).
\end{equation}
If the reference star is reflection symmetric and we work in the reflection-symmetric subspace, we use the subgroup of relabelings that also commute with~$S$.

\begin{lemma}\label{lem:physical-relabel}
The set $\mathcal G_{R,\mathrm{ax}}$ is a group. Each fixed right
composition by one of its elements is a homeomorphism on $H^3$ maps,
on $H^2$ and $H^1$ vector fields, and an isometry on $H$. The action
\begin{equation}\label{eq:physical-action}
 (Y,U,V)\cdot\psi=(Y\circ\psi,U\circ\psi,V\circ\psi)
\end{equation}
preserves the weak equation, compatibility, and natural traction.
Where both chart coordinates are defined,
\begin{equation}\label{eq:physical-chart-covariance}
 K(Y\circ\psi,W\circ\psi)=K(Y,W)\circ\psi.
\end{equation}
Two compatible triples determine the same physical density and relative
velocity exactly when they belong to the same orbit of this action.
\end{lemma}

\begin{proof}
Write $k_\psi=\det D\psi$. For two such maps $\psi,\chi$,
\[
 (R\circ\psi\circ\chi)k_{\psi\circ\chi}
   =\big((R\circ\psi)k_\psi\big)\circ\chi\, k_\chi=R,\qquad
 (R\circ\psi^{-1})k_{\psi^{-1}}
   =\left(\frac{R}{k_\psi}\right)\circ\psi^{-1}=R .
\]
The commutation relations with rotations pass to both maps. A $C^1$
diffeomorphism of the compact closure has bounded derivative and inverse
derivative and a positive Jacobian lower bound. Change of variables and
the chain rule therefore give the $H^1$ composition bound. For clarity, abbreviate $\psi_i=\partial_i\psi$ and
$\psi_{ij}=\partial_i\partial_j\psi$. For scalar $f$ the componentwise
formulas are
\begin{align*}
 \partial_{ij}(f\circ\psi)
 &=D^2f(\psi)[\psi_i,\psi_j]+Df(\psi)\psi_{ij},\\
 \partial_{ijk}(f\circ\psi)
 &=D^3f(\psi)[\psi_i,\psi_j,\psi_k]+Df(\psi)\partial_{ijk}\psi\\
 &\quad+D^2f(\psi)[\psi_{ij},\psi_k]
       +D^2f(\psi)[\psi_{ik},\psi_j]+D^2f(\psi)[\psi_{jk},\psi_i].
\end{align*}
For $1\le p<\infty$, $\|a\circ\psi\|_p\le(\inf k_\psi)^{-1/p}\|a\|_p$.
At second
order the extra product is $(Df\circ\psi)D^2\psi$, estimated by
$L^6\cdot L^3\subset L^2$. At third order the mixed product uses
$D^2f\circ\psi\in L^6$, $D^2\psi\in L^3$, and bounded first
derivatives. The remaining product uses $Df\in L^\infty$ and
$D^3\psi\in L^2$. The formulas for the derivatives of the inverse
give the same bounds, since the highest-order terms contain either
$D^3\psi$ or two factors of $D^2\psi$, whose product lies in
$L^3\subset L^2$. Indeed, with $\chi=\psi^{-1}$ and $L=(D\psi\circ\chi)^{-1}$ one has
\begin{align*}
 D\chi&=L,\qquad \chi_{ij}=-L\,D^2\psi(\chi)[\chi_i,\chi_j],\\
 \partial_{ijk}\chi
 &=-L\big(D^3\psi(\chi)[\chi_i,\chi_j,\chi_k]
       +D^2\psi(\chi)[\chi_{ij},\chi_k]\\
 &\hspace{27mm}
       +D^2\psi(\chi)[\chi_{ik},\chi_j]
       +D^2\psi(\chi)[\chi_{jk},\chi_i]\big).
\end{align*}
The first-order composition rule applied to $D\psi$ gives
$D\chi\in W^{1,6}$, using the same change of variables with exponent
six and matrix inversion on the compact range. The second derivative
formula can then be differentiated in distributions, since
$D^2\psi\circ\chi\in H^1$ and the factors $D\chi$ lie in
$W^{1,6}\cap L^\infty$.
These formulas also give uniform local inversion
bounds near the identity. Approximation proves the weak chain rules
and continuity. Applying the estimates to the inverse proves that each composition operator is a homeomorphism. For maps, use
$Y\circ\psi-\Id=(Y-\Id)\circ\psi+(\psi-\Id)$. Finally,
\[
 \int_\Omega R|f\circ\psi|^2=\int_\Omega R|f|^2
\]
by \eqref{eq:physical-group}.

Put $k=\det D\psi$. The transformed deformation satisfies
$F'=(F\circ\psi)D\psi$, $j'=(j\circ\psi)k$, and
$R/j'=(R/j)\circ\psi$. For $U'=U\circ\psi$,
\[
 DU'(F')^{-1}=(DU\circ\psi)D\psi(D\psi)^{-1}(F^{-1}\circ\psi)
                =(DUF^{-1})\circ\psi .
\]
Thus for either physical stress $\Sigma$,
\[
 j'(\Sigma\circ\psi)(F')^{-T}
 =\big(j\Sigma F^{-T}\big)\circ\psi\,k(D\psi)^{-T}.
\]
Both material stresses satisfy the Piola transformation law
\begin{equation}\label{eq:physical-piola}
 S'=(S\circ\psi)\operatorname{cof}D\psi.
\end{equation}
For $\varphi'=\varphi\circ\psi$, we have $D\varphi'=(D\varphi\circ\psi)D\psi$. Since $\operatorname{cof}D\psi=k(D\psi)^{-T}$, contraction gives
$S':D\varphi'=k(S:D\varphi)\circ\psi$. A change of variables yields $\int S':D\varphi'=\int S:D\varphi$. Thus the full stress pairing,
including its natural boundary condition, is preserved. The remaining pairings in the weak equation
use the invariant measure $R\,dy$, and changing variables in the
Newton integral gives $g[Y\circ\psi]=g[Y]\circ\psi$. Fixed
composition preserves the pivot derivative since~$\langle(\iota_R(V\circ\psi))_t,\varphi\rangle=\langle(\iota_R V)_t,\varphi\circ\psi^{-1}\rangle$ by weighted change of variables and the bounded inverse composition on~$H^1$. In particular, composition commutes with time differentiation in all spaces of
\eqref{eq:physical-class}. This proves covariance. The identity
$W'=cU'-V'=W\circ\psi$ and uniqueness for the
elliptic chart equation give \eqref{eq:physical-chart-covariance}.

Suppose two reconstructed densities agree. Their positivity sets
agree, and $\psi=Y_1^{-1}\circ Y_2$ is an equivariant $H^3$
diffeomorphism with $H^3$ inverse. In fact the preceding inverse and composition formulas apply between $\Omega$ and the common image. The $C^1$ bounds on each map and inverse control the Jacobians, and the two second derivatives in the third-order chain rule are in $L^4$ by change of variables and Sobolev embedding. The two mass identities give
\eqref{eq:physical-group}. Equality of relative velocities gives
$U_2=U_1\circ\psi$. It remains to identify acceleration. On the common
physical domain, set $v_{\rm rel}=U_i\circ Y_i^{-1}$, $g_\rho=\nabla\Npot\rho$, and
$a_i=V_i\circ Y_i^{-1}$. The compatible weak identity, tested in the
interior, reads
\begin{equation}\label{eq:physical-acceleration}
 \rho(a_i+2B_\omega v_{\rm rel}+B_\omega^2x-g_\rho)
 -\operatorname{div}\mathbb T(Dv_{\rm rel})+\nabla P(\rho)=0.
\end{equation}
Both $a_i$ are locally $L^2$, since $\rho$ is bounded below on each
compact interior set. Subtraction gives $\rho(a_1-a_2)=0$. The
boundary has zero mass, so $V_2=V_1\circ\psi$ in $H$, and the same
holds for $W$. The converse follows from
reconstruction and~\eqref{eq:physical-group}.
\end{proof}

Choose a coordinate ball $\mathcal C_r$ on which the chart and local
theorem apply. We identify $(Y,W)$ in this ball with the compatible triple $(Y,K(Y,W),cK(Y,W)-W)$ in the graph topology. Define its saturation and the physical phase space by
\begin{equation}\label{eq:physical-quotient}
 \mathfrak C=\bigcup_{\psi\in\mathcal G_{R,\mathrm{ax}}}
                \mathcal C_r\cdot\psi,
 \qquad \mathfrak P=\mathfrak C/\mathcal G_{R,\mathrm{ax}}.
\end{equation}
The topology on $\mathfrak C$ is the relative graph topology, and
$\mathfrak P$ has the quotient topology. Write $\pi$ for the quotient
map. For $0<\varepsilon<r$ put
\begin{equation}\label{eq:physical-neighborhood}
 \mathcal U_\varepsilon=\pi(\mathcal C_\varepsilon),\qquad
 \mathcal C_\varepsilon=
 \{(Y,W):\|Y-\Id\|_{H^3}+\|W\|_H<\varepsilon\}.
\end{equation}
Each class in~$\mathfrak P$ contains a compatible triple in~$\mathcal C_r$. Other triples in the same class may lie outside~$\mathcal C_r$. For example, $(e^{\theta Q}\Id,0,0)$ represents the reference state for every $\theta$, even when its displacement is large in $H^3$. Thus smallness in $\mathcal U_\varepsilon$ yields a choice of small representative at each time. A physical strong solution on an interval is a path in~$\mathfrak P$ which, locally in time, is the projection of a material solution of~\eqref{eq:weak} in the class~\eqref{eq:physical-class}.

\begin{proposition}\label{prop:physical-topology}
The phase space~$\mathfrak P$ is Hausdorff. The sets
$\mathcal U_\varepsilon$ are open and form a neighborhood basis at
the reference state. On each interval where its states lie in $\mathfrak C$, a material
solution induces a continuous physical solution. Two physical solutions
from the same state agree on their common forward interval.
\end{proposition}

\begin{proof}
The chart is a homeomorphism for the graph topology. The forward
map is continuous by Proposition~\ref{prop:chart}, and its inverse
$(Y,U,V)\mapsto(Y,cU-V)$ is continuous in the graph norm.
Elliptic uniqueness implies that every sufficiently close compatible
triple is in that chart. Thus $\mathcal C_\varepsilon$ is relatively
open in $\mathfrak C$. Each fixed group action is a graph
homeomorphism, so
\[
 \pi^{-1}(\mathcal U_\varepsilon)
 =\bigcup_\psi\mathcal C_\varepsilon\cdot\psi
\]
is open. The inverse image of any open neighborhood of the reference
state contains the triple $(\Id,0,0)$ and hence some $\mathcal C_\varepsilon$.
This proves the neighborhood basis assertion.

For separation, extend the density and relative momentum by zero. In a small chart
their reconstruction is continuous into $C^0(\R^3)\times C^0(\R^3)$.
Indeed, extend the displacement and velocity with fixed bounded
Sobolev extension operators and a compact cutoff. The global map
$\widetilde Y=\Id+\widetilde\xi$ is a diffeomorphism for small
$\|\xi\|_{H^3}$, and, with $R_{\mathrm{ext}}$ the zero extension,
\begin{equation}\label{eq:physical-zero-extension}
 \rho=\left(\frac{R_{\mathrm{ext}}}{\det D\widetilde Y}\right)
                       \circ\widetilde Y^{-1},\qquad
 m_{\rm rel}=\left(\frac{R_{\mathrm{ext}}\widetilde U}{\det D\widetilde Y}\right)
                       \circ\widetilde Y^{-1}.
\end{equation}
Here $m_{\rm rel}=\rho v_{\rm rel}$, where $v_{\rm rel}=v-B_\omega x$ in the fluid. The Sobolev convergences give $C^1$ convergence of
maps and $C^0$ convergence of velocities. To track the inverse in this assertion, let $\widetilde Y_n\to\widetilde Y$
uniformly and take $L$ to be a common Lipschitz constant for their
inverses. Setting $y=\widetilde Y^{-1}(x)$ gives
\begin{align*}
 |\widetilde Y_n^{-1}(x)-y|
 &\le L|x-\widetilde Y_n(y)|\le L\|\widetilde Y_n-\widetilde Y\|_\infty,\\
 \|a_n\circ\widetilde Y_n^{-1}-a\circ\widetilde Y^{-1}\|_\infty
 &\le\|a_n-a\|_\infty+
       \omega_a\big(L\|\widetilde Y_n-\widetilde Y\|_\infty\big),
\end{align*}
where $\omega_a$ is the modulus of continuity of either of the two
compactly supported quotients in~\eqref{eq:physical-zero-extension}.
The right side tends to zero because the Jacobians have a common
positive lower bound.
The products vanish at the
reference boundary, so the zero extensions are continuous and
independent of the velocity extension. Continuity on the saturation follows
by fixed relabeling. The fields are constant on each orbit and hence
define a continuous map from the quotient to a Hausdorff function
space. The pair $(\rho,m_{\rm rel})$ separates orbits, since $\{\rho>0\}$
determines the domain and $v_{\rm rel}=m_{\rm rel}/\rho$ there. Lemma~\ref{lem:physical-relabel}
then identifies the orbit. Pulling back disjoint open neighborhoods
of distinct images gives disjoint open neighborhoods in the quotient,
which proves Hausdorffness.

For a common initial physical state, choose one compatible triple in $\mathcal C_r$. Apply a fixed relabeling to each local material solution so that both start from this triple. Covariance preserves both equations, and graph continuity keeps both material solutions in the local uniqueness class for a short time.
Theorem~\ref{thm:local} gives forward uniqueness. If the two projections coincide up to a time interior to their common interval, continuity and Hausdorffness give equality at that time, and a new common representative extends equality to its right. This proves uniqueness on the common forward interval. Graph continuity and continuity of $\pi$ give physical
continuity.
\end{proof}

\begin{proposition}\label{prop:physical-restart}
For sufficiently small $\varepsilon$, a physical solution that remains
in $\mathcal U_\varepsilon$ throughout its maximal interval continues
for all positive time. Each continuation is a physical-vacuum strong
solution in charts of class \eqref{eq:physical-class}.
\end{proposition}

\begin{proof}
By~\eqref{eq:physical-chart-bound}, all compatible triples in
$\mathcal C_\varepsilon$ lie in the same data ball of Theorem~\ref{thm:local}. In fact, the initial norm $d_0$ in that theorem is at most $C\varepsilon$ because $H^2$ embeds continuously in $H$.
At any time, choose such a triple for the current physical state and
solve the material equation for the common time~$T_*$. By~\eqref{eq:localbound}, \mbox{$\sup_{t\le T_*}(\|Y-\Id\|_{H^3}+\|cU-V\|_H)\le C\varepsilon$}, so the solution stays strictly inside the larger chart for sufficiently small~$\varepsilon$. Proposition~\ref{prop:physical-topology}
identifies this solution with the previous physical solution on their
overlap. Starting within $T_*/2$ of a finite maximal endpoint would
extend beyond it. Repeated starts spaced by $T_*/2$ give global
continuation. There are only finitely many starts on each finite time
interval. Composing the finitely many fixed transition relabelings
gives a single labeling on that interval. Covariance preserves
\eqref{eq:physical-class}, although the resulting material path may leave
the fixed small chart. In fact, on each overlap the transition
$\psi(t)=Y_1(t)^{-1}\circ Y_2(t)$ satisfies
\[
 DY_1(t,\psi(t))\partial_t\psi(t)=U_2(t)-U_1(t)\circ\psi(t)=0.
\]
Here $Y_i\in C H^3\cap C^1 H^2$ gives joint $C^1$ regularity, and the
last equality follows from equality of the physical velocities.
Thus the transition is constant, and differentiation of the velocity
identity in these fixed labels also identifies the accelerations.
\end{proof}

Intersecting these neighborhoods with the set of states satisfying~\eqref{eq:setup-constraints} gives relatively open neighborhoods. A trajectory satisfying the constraints leaves such an intersection exactly when it leaves~$\mathcal U_\varepsilon$.

\subsection{Conservation and the energy identity}

Write $\mathcal J$ for axial angular momentum, $\mathcal P_z$ for axial momentum and $\mathcal Z_z$ for the axial first moment. The inertial velocity in rotating components is
$v\circ Y=U+B_\omega Y$. Define
\begin{align*}
 \mathcal J&=(U,QY)_H+\omega\|QY\|_H^2,&
 \mathcal P_z&=(U,e_z)_H,&
 \mathcal Z_z&=\int_\Omega RY_z.
\end{align*}
The inertial energy in material coordinates is
\begin{equation}\label{eq:physical-energy-definition}
 \begin{split}
 E(Y,U)={}&\frac12\|U+B_\omega Y\|_H^2
 +\int_\Omega j\Phi(R/j)\\
 &-\frac12\iint_{\Omega^2}
       \frac{R(y)R(y')}{|Y(y)-Y(y')|}\,dy\,dy'.
 \end{split}
\end{equation}
We use $E(\rho,v)$ for the same quantity in Eulerian coordinates. Define the dissipation by
\begin{equation}\label{eq:physical-dissipation}
 \mathcal D(v)=\int_{Y(\Omega)}
 \bigl(2\nu_s|\dev e(v)|^2+\nu_b|\operatorname{div}v|^2\bigr),
 \qquad e(v)=\tfrac12(Dv+Dv^T).
\end{equation}

Cheng, Lin, and Wang~\cite[(3.10)]{source} derived the energy dissipation identity for smooth solutions. We establish it in the strong solution class~\eqref{eq:physical-class} together with the conservation laws.

\begin{proposition}\label{prop:physical-energy}
On any interval containing zero, every solution in the class~\eqref{eq:physical-class} satisfies
\begin{equation}\label{eq:physical-energy-law}
 \mathcal J'=0,\qquad \mathcal P_z'=0,\qquad
 \mathcal Z_z'=\mathcal P_z,\qquad
 E(t)+\int_0^t\mathcal D(s)\,ds=E(0).
\end{equation}
These identities persist through physical continuation.
\end{proposition}

\begin{proof}
The identities $Y_t=U\in L^2H^3$ and $U_t=V\in C H$ give absolute
continuity into $H^3$ and $H$, respectively. The finite moments are
absolutely continuous. Since $(U,QU)_H=0$, differentiating the angular
momentum gives
\begin{align*}
 \mathcal J'
 &= (V,QY)_H+(U,QU)_H+2\omega(QU,QY)_H\\
 &= (V+2B_\omega U,QY)_H .
\end{align*}
Use $\varphi=QY$ in \eqref{eq:weak}.
The physical gradient is skew, whereas the two physical stresses are symmetric.
In fact,
\[
 D(QY)F^{-1}=Q,\qquad
 S_v:D(QY)=j\mathbb T(DUF^{-1}):Q=0,\qquad
 S_p:D(QY)=jP(R/j)\Tr Q=0 .
\]
Also $B_\omega^2Y\cdot QY=-\omega^2Y_\perp\cdot QY=0$.
For $Z=QY$ or $Z=e_z$, interchange $y$ and $y'$ in one copy of the
gravity integral. With $[Z]=Z(y)-Z(y')$ this gives
\[
 2(g[Y],Z)_H
 =-\iint_{\Omega^2}R(y)R(y')\,\frac{[Y]\cdot[Z]}{|[Y]|^3}\,dy\,dy'=0,
\]
since $[Z]=Q[Y]$ or $[Z]=0$. Before symmetrization the absolute value of the integrand is bounded by $C|y-y'|^{-2}$ in a small chart, which is integrable in three dimensions.
Thus $\mathcal J'=0$. The test $e_z$ gives $\mathcal P_z'=0$, and
$Y_t=U$ gives the center identity. Mass is exactly $M$ by reconstruction.

Since $(sh(s)-\Phi(s))'=s h'(s)=P'(s)$ and
$\Phi(0)=P(0)=0$, integration gives $s h(s)-\Phi(s)=P(s)$.
Write $s=R/j$ at a material point. Using
$j_t=\operatorname{cof}F:DU=j\Tr(DUF^{-1})$ and $s_t=-sj_t/j$,
we obtain
\begin{align*}
 \frac{d}{dt}\int_\Omega j\Phi(R/j)\,dy
 &=\int_\Omega\big(\Phi(s)-s h(s)\big)j_t\,dy\\
 &=-\int_\Omega jP(s)\Tr(DUF^{-1})\,dy
   =-\int_\Omega S_p(Y):DU\,dy .
\end{align*}
The scalar dependence on the positive Jacobian is continuously
differentiable with bounded derivative on its fixed compact range.
This gives the chain rule for the absolutely continuous $H^3$ map.
For the gravitational energy, write $[Y]=Y(y)-Y(y')$ and $[U]=U(y)-U(y')$ in the next display. Differentiating the kernel and interchanging $y$ and $y'$ in the second term gives
\[
 -\frac12\frac{d}{dt}\iint_{\Omega^2}\frac{R(y)R(y')}{|[Y]|}\,dy\,dy'
 =\frac12\iint_{\Omega^2}R(y)R(y')\frac{[Y]\cdot[U]}{|[Y]|^3}\,dy\,dy'
 =-(g[Y],U)_H .
\]
On each small chart we have a uniform lower bound $|[Y]|\ge c|y-y'|$. Thus the absolute value of the differentiated kernel is bounded by $C\|U(t)\|_{H^3}|y-y'|^{-1}$ almost everywhere. This is integrable on $I\times\Omega^2$ for compact $I$ by $U\in L^2H^3$. A finite cover in time and fixed relabelings give the same differentiation rule for the physical solution. The
kinetic chain rule follows from absolute continuity in $H$.

To combine the work terms, put $L=DUF^{-1}$.
The skew part of $L$ pairs to zero with the symmetric stress and
$\operatorname{sym}L=e(v)\circ Y$ in rotating components. Hence
\begin{align*}
 \int_\Omega S_v:DU\,dy
 &=\int_\Omega j\mathbb T(L):L\,dy\\
 &=\int_\Omega j\left(2\nu_s|\dev(\operatorname{sym}L)|^2
                         +\nu_b|\Tr L|^2\right)dy=\mathcal D(v).
\end{align*}
As $B_\omega^T=-B_\omega$, we have $(2B_\omega U,U)_H=0$ and
$(B_\omega^2Y,U)_H=-(B_\omega Y,B_\omega U)_H$.
Testing \eqref{eq:weak} with $U$ now yields
\begin{align*}
 \frac{d}{dt}\left(\tfrac12\|U\|_H^2-\tfrac12\|B_\omega Y\|_H^2\right)
 &=(g[Y],U)_H+\int_\Omega S_p:DU\,dy-\mathcal D(v)\\
 &=-\frac{d}{dt}\left(\int_\Omega j\Phi(R/j)\,dy
   -\tfrac12\iint_{\Omega^2}\frac{R(y)R(y')}{|[Y]|}\,dy\,dy'\right)
   -\mathcal D(v).
\end{align*}
The kinetic cross term in $E$ equals $\omega(U,QY)_H$ and
$\omega^2\|QY\|_H^2=\|B_\omega Y\|_H^2$.
Thus
$E_{\rm rot}'=-\mathcal D$, where
\[
 E_{\rm rot}=E-\omega\mathcal J
 =\tfrac12\|U\|_H^2-\tfrac12\|B_\omega Y\|_H^2
   +\int j\Phi(R/j)
   -\tfrac12\iint\frac{RR'}{|Y-Y'|}.
\]
In the double integral a prime denotes evaluation at the second material point. Conservation of
$\mathcal J$ proves the energy identity. All terms are continuous at
time zero and their derivatives are integrable, so the integrated
identity includes that time. The only traction condition is the
one incorporated in~\eqref{eq:weak}.
Relabeling preserves every integral, so the identities persist across
overlaps.
\end{proof}

In the following change of variables, let $X(t,y)=O(t)Y(t,y)$ denote the inertial position, with $O(t)=e^{tB_\omega}$. Use $\psi=O^T\varphi(t,X)$ in~\eqref{eq:weak} with a smooth ambient test compactly supported in space and in the open time interval. Since $X_t=v(t,X)$ and $\psi_t=-B_\omega\psi+O^T(\varphi_t+D\varphi\,v)(t,X)$, integration by parts gives
\[
 \int (X_{tt},\varphi(t,X))_H\,dt
 =-\int (X_t,(\varphi_t+D\varphi\,v)(t,X))_H\,dt .
\]
Here~$X_t\in C^1_tH$. The chain rule holds in $H$ since $\varphi$ is smooth with bounded derivatives and $X_t$ is continuous into $H^2$. The endpoint terms vanish. On a compact time support meeting several charts, split the test by a smooth partition of unity in time. The terms from derivatives of the partition cancel on summation because the reconstructed momentum agrees on overlaps. For a scalar test~$\chi$, integrating the total time derivative of~$\chi(t,X)$ against~$R$ gives~$\iint\rho(\chi_t+v\cdot\nabla\chi)=0$. The change of variables for the stress following~\eqref{eq:weak} gives the global momentum identity
\begin{equation}\label{eq:physical-global-momentum}
 \iint\bigl[\rho v\cdot\varphi_t
 +\rho v\otimes v:D\varphi+P(\rho)\operatorname{div}\varphi
 -\mathbb T(Dv):D\varphi
 +\rho\nabla\Npot\rho\cdot\varphi\bigr]=0.
\end{equation}
Here the viscous stress is computed inside the fluid and then extended by zero. No spatial derivative of a zero extension of the velocity occurs. The weak identity~\eqref{eq:weak} incorporates the natural traction, and the pressure vanishes on the boundary. If the material equation is initially given only for equivariant tests, we average an arbitrary test over axial rotations and, when reflection symmetry is imposed, over the group generated by~$S$ as well. Equivariance then gives the identity for every ambient test. Since the Eulerian fields are axisymmetric, we can use~\eqref{eq:physical-global-momentum} in a single fixed frame.

\subsection{Compactness of densities and Korn estimates on moving domains}

\begin{proposition}\label{prop:physical-compact}
For sufficiently small fixed $\varepsilon>0$, the densities in
$\mathcal U_\varepsilon$ belong to a compact set
$\mathcal K_\varepsilon\subset C^0(\R^3)$. They are uniformly bounded,
are supported in a common ball and converge uniformly to $R_{\mathrm{ext}}$
as $\varepsilon\to0$. Each limit density is positive on a connected
$C^1$ image of $\Omega$ and zero elsewhere. The deformation maps of
triples in $\mathcal C_\varepsilon$ and their $C^1$ limits have a
common bi-Lipschitz bound. The densities have uniform vacuum rates
and moments of inertia at least $I_0/2$.
\end{proposition}

\begin{proof}
Use one compactly supported bounded extension of the displacement in
$H^3$. For a small ball the global extension
$\widetilde Y=\Id+\widetilde\xi$ satisfies
$\|D\widetilde\xi\|_\infty\le C_{\rm ext}\varepsilon<1/2$ even on the closed ball. The maps and their inverses
are uniformly bi-Lipschitz, and all images of $\Omega$ lie in a fixed
ball. Every sequence of displacements $Y-\Id$ with $(Y,W)\in\mathcal C_\varepsilon$
has a weakly convergent subsequence in $H^3$. By compact embedding on
the fixed extension support, the corresponding extensions converge
strongly in $C^1$. The limiting deformation satisfies the same derivative
bound on its displacement and is a global diffeomorphism. The inverses and
Jacobians converge uniformly. Formula
\eqref{eq:physical-zero-extension} then gives uniform convergence of
the zero-extended densities. Their closure is the desired compact set.
Each limiting map has displacement norm at most $\varepsilon$.

The positive domains are images of the connected reference domain.
Their boundaries are small $C^1$ normal graphs over the reference surface. Indeed, composing the boundary restriction of $Y$ with nearest-point projection in a tubular neighborhood gives a map of $\partial\Omega$ that is $C^1$ close to the identity. The local inverse theorem in finitely many boundary charts gives uniform local injectivity. Pairs of points separated by a fixed positive distance remain distinct by uniform closeness. The image is both open and closed in each boundary component, so the map is onto. Let $d_Y$ denote distance to
$\partial(Y\Omega)$. For $y\in\Omega$ and $p\in\partial\Omega$,
\[
 \tfrac12|y-p|\le |Y(y)-Y(p)|\le\tfrac32|y-p|
 \quad\Longrightarrow\quad
 \tfrac12 d(y)\le d_Y(Y(y))\le\tfrac32d(y)
\]
by taking infima. The determinant satisfies $2^{-3}\le j\le(3/2)^3$.
Bi-Lipschitz distance comparison and $R\asymp d^\alpha$
give uniform vacuum rates and strict interior positivity. The zero extension satisfies
\begin{align*}
 \|\rho-R_{\mathrm{ext}}\|_\infty
 &\le\|R_{\mathrm{ext}}\|_\infty
       \|(\det D\widetilde Y)^{-1}-1\|_\infty
    +\|DR_{\mathrm{ext}}\|_\infty\|\widetilde Y-\Id\|_\infty
 \le C\varepsilon .
\end{align*}
Finally $I(\rho)=\int_\Omega R|Y_\perp|^2$ and
\[
 |I(\rho)-I_0|\le M\|Y-\Id\|_\infty
         \left(2\sup_{y\in\Omega}|y_\perp|+\|Y-\Id\|_\infty\right)\to0
\]
uniformly as $\varepsilon\to0$, which proves the lower bound. The
geometric estimates use the uniform $C^1$ and bi-Lipschitz bounds above.
\end{proof}

For a fixed domain, Cheng, Lin, and Wang~\cite[Lemma 3.1]{source} proved a weighted Korn inequality for axisymmetric fields. We need a constant uniform over the moving domains.

\begin{proposition}\label{prop:physical-korn}
For an axisymmetric $H^1$ velocity on any domain in this family,
subject to $\int\rho v_z=0$ and $\int\rho v\cdot Qx=J$,
\begin{equation}\label{eq:physical-korn}
 \left\|v-\frac{J}{I(\rho)}Qx\right\|_{H^1(Y\Omega)}
 \le C\mathcal D(v)^{1/2},
\end{equation}
with a uniform constant.
\end{proposition}

\begin{proof}
Pull back to $\Omega$. Since
$D(v\circ Y)=(Dv\circ Y)F$, the error in its symmetric part is at
most $C\|F-I\|_\infty\|Dv\|_2$. The fixed-domain second Korn inequality, followed by change of variables, gives
\[
 \|v\|_{H^1(Y\Omega)}
 \le C_0\bigl(\|e(v)\|_2+\|v\|_2\bigr)
     +C_1\varepsilon\|Dv\|_2 .
\]
Both constants can be chosen for the whole family by uniform bounds on the Jacobians and their inverses. Shrink the radius until $C_1\varepsilon\le1/2$. Absorption gives
\begin{equation}\label{eq:physical-second-korn}
 \|v\|_{H^1(Y\Omega)}
 \le C(\|e(v)\|_{L^2(Y\Omega)}+\|v\|_{L^2(Y\Omega)}).
\end{equation}

Apply this estimate to~$r_v=v-(J/I(\rho))Qx$, which has the same strain as~$v$ and satisfies~$\int\rho r_v\cdot Z=0$ for~$Z=e_z,Qx$. If the strain alone did not control the~$H^1$ norm uniformly on this constrained space, there would be equivariant remainders~$r_n$ on~$Y_n\Omega$ with unit~$H^1$ norm and~$\|e(r_n)\|_2\to0$. Passing to a subsequence, we have~$Y_n\to Y_*$ in~$C^1$ and~$w_n=r_n\circ Y_n\to w_*$ weakly in~$H^1$ and strongly in~$L^2$ by the uniform geometric bounds and Rellich compactness. Since
\begin{equation*}
 Dw_n(DY_n)^{-1}\rightharpoonup Dw_*(DY_*)^{-1}\quad\text{in }L^2,
 \qquad \|e(r_n)\circ Y_n\|_2\le C\|e(r_n)\|_2\to0\,,
\end{equation*}
the equivariant limit~$r_*=w_*\circ Y_*^{-1}$ has zero strain. The identity~$\partial_i\partial_j r_k=\partial_i e_{jk}(r)+\partial_j e_{ik}(r)-\partial_k e_{ij}(r)$ makes it affine with skew gradient on the connected limit domain. Axial rotations fix both its translation vector and its rotation axis, so~$r_*=a e_z+bQx$. Passing to the limit in~$\int_\Omega Rw_n\cdot Z(Y_n)=0$ gives~$aM=b\int_\Omega R|QY_*|^2=0$. Thus~$w_*=0$ by the inertia bound, and~$\|r_n\|_2\le C\|w_n\|_2\to0$, contradicting~\eqref{eq:physical-second-korn}. This proves~\eqref{eq:physical-korn} since~$\mathcal D(v)\ge\min(2\nu_s,3\nu_b)\|e(v)\|_2^2$.
\end{proof}

\subsection{Constrained data of lower energy}\label{sec:energy-index}

Cheng, Lin, and Wang~\cite[Lemma 5.8 and (4.19)--(4.22)]{source} reduced the negative index at fixed mass and angular momentum to that of~$Q_J$ on~$X_0$ and showed that centering preserves the index. Under the fixed-star hypotheses of Sect.~\ref{sec:intro-fixed}, we derive the reduction along curves satisfying both constraints exactly.

Set
\begin{equation}\label{eq:physical-fixedJ-energy}
 \mathcal F_J(\rho)=\int\Phi(\rho)
 -\tfrac12\int\rho\Npot\rho+\frac{J^2}{2I(\rho)}.
\end{equation}

For $Z\ne0$ let $\Pi_Z$ denote the $H$-orthogonal projection onto its span.
At fixed angular momentum, completing the square gives
\begin{equation}\label{eq:physical-best-kinetic}
 \begin{aligned}
 K_{\rm opt}(\rho,v)
 &:=\min_{\beta\in\R}\frac12\int\rho|v-\beta Qx|^2
   =\frac12\int\rho\left|v-\frac{J}{I(\rho)}Qx\right|^2\\
 &=\frac12\|(I-\Pi_{QY})U\|_H^2,\qquad
 E(\rho,v)=\mathcal F_J(\rho)+K_{\rm opt}(\rho,v).
 \end{aligned}
\end{equation}
Indeed, the quantity minimized is
$\tfrac12\int\rho|v|^2-\beta J+\tfrac12\beta^2I(\rho)$, and
$(v-\beta Qx)\circ Y=U+(\omega-\beta)QY$. This minimum is invariant
under relabeling. It is also the minimum over all angular velocities
$\boldsymbol\beta\in\R^3$ for the fields $\boldsymbol\beta\times x$.
Indeed, by axisymmetry $\int\rho\,x\times v=J e_z$ and the inertia
matrix $\mathsf I_\rho=\int\rho(|x|^2I-x\otimes x)$ satisfies
$\mathsf I_\rho e_z=I(\rho)e_z$. This matrix is positive definite
since the fluid occupies an open set. The minimizing equation
$\mathsf I_\rho\boldsymbol\beta=J e_z$ thus has the unique solution
$\boldsymbol\beta=(J/I(\rho))e_z$.
First take a smooth axisymmetric density variation $\sigma$ compactly supported in $\Omega$, with $\int\sigma=0$. Set $\rho_\delta=R+\delta\sigma$ and $v_\delta=(J/I(\rho_\delta))Qx+\delta u_\delta$, where $(u_\delta,Qx)_{L^2_{\rho_\delta}}=0$ and $u_\delta\to u$ in $H$. For $u\perp_H Qx$ put $I_\sigma=\int_\Omega r^2\sigma$ and take
\[
 u_\delta=u-\frac{\delta\int_\Omega\sigma u\cdot Qx}{I_0+\delta I_\sigma}Qx .
\]
This is the desired orthogonal projection since
$\int_\Omega \rho_\delta u\cdot Qx=\delta\int_\Omega\sigma u\cdot Qx$.
The numerator is finite by the interior support of $\sigma$.
We have $\|u_\delta-u\|_H=O(|\delta|)$ and
\[
 \frac{v_\delta-\omega Qx}{\delta}
 =u_\delta-\frac{\omega I_\sigma}{I_0+\delta I_\sigma}Qx
 \ \longrightarrow\ u-\frac{\omega I_\sigma}{I_0}Qx\quad\text{in }H .
\]
Conversely, for the same density path, every differentiable velocity path
through $\omega Qx$ that preserves angular momentum has tangent $\dot v$ satisfying
\[
 0=\left.\partial_\delta\int_\Omega\rho_\delta v_\delta\cdot Qx\right|_0
   =(\dot v,Qx)_H+\omega I_\sigma .
\]
This fixes precisely the indicated component along $Qx$.
For the remaining kinetic term we use
\begin{align*}
 \left|\int_\Omega\rho_\delta|u_\delta|^2-\|u\|_H^2\right|
 &\le\|\rho_\delta/R-1\|_\infty\|u_\delta\|_H^2\\
 &\quad+\|u_\delta-u\|_H(\|u_\delta\|_H+\|u\|_H)=o(1).
\end{align*}
Thus the squared difference from rigid rotation contributes
$\delta^2\|u\|_H^2/2+o(\delta^2)$ to the energy.
By symmetry of the Newton kernel,
\begin{align*}
 \frac{d}{d\delta}\mathcal F_J(\rho_\delta)
 &=\int_\Omega\big(h(\rho_\delta)-\Npot\rho_\delta\big)\sigma
         -\frac{J^2 I_\sigma}{2(I_0+\delta I_\sigma)^2},\\
 \frac{d^2}{d\delta^2}\mathcal F_J(\rho_\delta)
 &=\int_\Omega h'(\rho_\delta)\sigma^2-\int_\Omega\sigma\Npot\sigma
         +\frac{J^2 I_\sigma^2}{(I_0+\delta I_\sigma)^3}.
\end{align*}
Differentiation of the internal term is on a compact subset of the
fluid where $\rho_\delta$ stays bounded away from zero.
By~\eqref{eq:equilibrium} the first derivative at zero is
$\bar k\int_\Omega\sigma=0$. The second derivative at zero is
\[
 \int h'(R)\sigma^2-\int\sigma\Npot\sigma+
 \frac{J^2}{I_0^3}\left(\int r^2\sigma\right)^2=Q_J[\sigma].
\]
The constrained second variation thus extends as $Q_J[\sigma]+\|u\|_H^2$ to $X_0\times\{Qx\}^{\perp_H}$. For this extension, density follows by truncating away from the surface, smoothing, averaging over rotations, and correcting the integral with a fixed interior bump. Explicitly, let $f\in X_0$. The truncated functions
$f\,\mathbf 1_{\{d>1/n\}}$ tend to $f$ in $X$ by dominated convergence.
On each compact interior support the weight $h'(R)$ is bounded above
and below, so smooth approximation followed by rotation averaging gives
$f_n\in C_c^\infty(\Omega)$ with $\|f_n-f\|_X\to0$.
For a smooth axisymmetric interior bump $\chi$ with integral one, set
$\sigma_n=f_n-\chi\int_\Omega f_n$. Then
\[
 \|\sigma_n-f\|_X
 \le\left(1+\|\chi\|_X\left(\int_\Omega\frac{1}{h'(R)}\right)^{1/2}\right)
                \|f_n-f\|_X\to0 .
\]
Since $1/h'(R)$ is bounded, $X\hookrightarrow L^2$ and the mass and
inertia functionals are continuous on $X$. The Newton kernel belongs to
$L^2(\Omega^2)$, so the extended form is continuous. Every negative
subspace projects injectively onto a negative density subspace, and the
choice $u=0$ gives the converse. The index is therefore $m$.
Zero axial momentum leaves the index unchanged. Indeed, $e_z\perp_H Qx$,
and one can also subtract the axial projection in $L^2_{\rho_\delta}$.
Centering leaves the index unchanged as well. Put $\tau=-\partial_zR$. Since $h'(R)\tau=-\partial_z w$ and $1/h'(R)$ is bounded, $\tau\in X$. The zero extension of $R$ has no surface term in its first derivatives. Hence $\int\tau=\int r^2\tau=0$, $\int z\tau=M$, and $\Npot\tau=-\partial_z\Npot R$. Differentiation of~\eqref{eq:equilibrium} in $z$ gives $h'(R)\tau-\Npot\tau=0$, so $Q_J(\tau,\sigma)=0$ for every $\sigma\in X$. Thus $\sigma\mapsto\sigma-M^{-1}(\int z\sigma)\tau$ preserves $Q_J$ and is injective on every negative subspace.
\paragraph{The topology of the variation.}
The form above extends the second variations along interior tests.
It need not give a Taylor formula for nonlinear density differences in $X$.
For example, take a spherical polytrope $P(s)=Ks^\gamma$ with $J=0$ and
$6/5<\gamma\le3/2$. Set $Y=a\Id$ with $a>1$ close to one and $U=0$.
These centered data are compatible. The pressure vanishes at the
surface, the viscous stress is zero, and scaling the Newton field and
enthalpy gradient gives $V=(a^{-2}-a^{2-3\gamma})\nabla w\to0$ in $H$.
Yet $a^{-3}R(x/a)$ is positive on the old boundary.
Thus $a^{-3}R(\cdot/a)-R$ on $\Omega$ has infinite $X$ norm, since
$h'(R)\asymp d^{1-\alpha}$ with $\alpha\ge2$.

Even for fixed support a remainder $o(\|\sigma\|_X^2)$ can fail.
For the same star, take a nonnegative nonzero
$\chi\in C_c^\infty(1,2)$ and an interior radial unit-mass bump $\chi_0$.
Put $\sigma_\epsilon=R\chi(d/\epsilon)-m_\epsilon\chi_0$, with
$m_\epsilon=\int R\chi(d/\epsilon)$. These perturbations preserve mass
and center, and $R+\sigma_\epsilon$ stays positive in $\Omega$.
Since $\alpha\gamma=\alpha+1$, integration in the normal variable gives
$m_\epsilon\asymp\epsilon^{\alpha+1}$ and
$\|\sigma_\epsilon\|_X^2\asymp\epsilon^{\alpha+2}$.
Indeed, $h'(R)R^2=K\gamma R^\gamma$ on the shell, and the disjoint
interior correction contributes $O(\epsilon^{2\alpha+2})$ to the squared norm.
On the shell, the internal energy remainder after second order is
\[
 \frac{KR^\gamma}{\gamma-1}
 \left((1+t)^\gamma-1-\gamma t-\tfrac12\gamma(\gamma-1)t^2\right),
 \qquad t=\chi(d/\epsilon).
\]
The bracket is strictly negative for $t>0$ since $\gamma<2$.
Its contribution has magnitude comparable to $\epsilon^{\alpha+2}$
by restricting to a subinterval where $\chi$ is bounded below.
The interior remainder is $O(m_\epsilon^3)$, and gravity is quadratic.
Consequently the absolute remainder divided by $\|\sigma_\epsilon\|_X^2$ has strictly positive lower limit.

\paragraph{Taylor expansion in material coordinates.}
Let $E_0=E(R,\omega Qx)$ and let $Q_0$ be the form in~\eqref{eq:QJ}
without the inertia term. For $Y=\Id+\xi$ and $\mathcal J=J$, put
$e=\|\xi\|_{H^3}+\|U\|_H$. As $e\to0$ we have
\begin{equation}\label{eq:physical-material-Taylor}
 \begin{aligned}
 E(Y,U)-E_0
 &=\tfrac12\big(Q_0[C\xi]+\|U\|_H^2\big)+O(e^3)\\
 &=\tfrac12\big(Q_J[C\xi]+\|(I-\Pi_{Qy})U\|_H^2\big)+O(e^3).
 \end{aligned}
\end{equation}
Indeed, write $E-\omega\mathcal J=\tfrac12\|U\|_H^2+\mathscr V_\omega(Y)$
as in the proof of Proposition~\ref{prop:physical-energy}. Then
\[
 D\mathscr V_\omega(Y)[\eta]
 =(B^2Y-g[Y],\eta)_H-\int S_p(Y):D\eta .
\]
This vanishes at $\Id$ by equilibrium. Its derivative there, tested
twice on $\xi$, is $Q_0[C\xi]$ by the material identity
\eqref{eq:material-eulerian-form}, proved below directly from
\eqref{eq:equilibrium} and~\eqref{eq:stress}. The third derivative
of $\mathscr V_\omega$ is bounded on a small $H^3$ ball.
For the internal term the third derivative of $j\Phi(R/j)$ in $j$ is
$-(2sP'(s)+s^2P''(s))/j^2$, $s=R/j$, uniformly bounded by~\eqref{eq:eos}.
The determinant is polynomial in $DY$. Each differentiation of the
Newton kernel contributes a Lipschitz increment of the direction,
so the differentiated integrands through third order are bounded by
$C|y-y'|^{-1}$ for unit $H^3$ directions. This proves the first line.
For the second, expand the exact angular momentum constraint:
\begin{align*}
 (U,Qy)_H&=-2\omega(Qy,Q\xi)_H-(U,Q\xi)_H-\omega\|Q\xi\|_H^2\\
         &=-\omega\int r^2 C\xi+O(e^2).
\end{align*}
Here $\int r^2 C\xi=2(Qy,Q\xi)_H$ by integration by parts, since $R$ has zero trace.
Squaring and dividing by $\|Qy\|_H^2=I_0$ gives exactly the inertia
term up to $O(e^3)$.

\begin{lemma}\label{lem:physical-dense-range}
The images $C\xi=-\operatorname{div}(R\xi)$ of smooth compactly supported
axisymmetric meridional fields are dense in $X_0$.
With $(\xi,e_z)_H=0$ their images are dense in $X_{0,c}$.
All these fields satisfy $(\xi,Qy)_H=0$. For a reflection-symmetric
star one may use reflection-equivariant fields for even targets.
The assertions hold over both $\R$ and $\mathbb C$.
\end{lemma}
\begin{proof}
For the centered density result on a constrained velocity space see
also~\cite[Proposition 4.3(1)]{source}. We give the interior approximation.
Every image has integral zero. If $f\in X$ annihilates all these
images without the center condition, axial averaging and reflection
in a meridional plane give
$\int h'(R)\bar f\operatorname{div}(R\xi)=0$
for arbitrary compactly supported smooth vector tests.
Indeed, these averages project onto the meridional fields and leave
the pairing unchanged. Locally $h'(R)f\in L^2$, so one can test with
a smooth compactly supported field divided by $R$ by interior $H^1$
approximation. Thus $\nabla(h'(R)f)=0$ distributionally.
Connectedness gives $f=\mathrm{const}/h'(R)$, the mass covector.
This proves the first assertion.
Since $\int z C\xi=(\xi,e_z)_H$ and the first moment is continuous in
$X$, one centers the approximants to a centered target by subtracting
$(\xi,e_z)_H\zeta$ with $\zeta$ a fixed interior meridional test
satisfying $(\zeta,e_z)_H=1$. The correction tends to zero.
Averaging under equatorial reflection gives the even case.
\end{proof}
\begin{proposition}\label{prop:physical-negative}
Assume $Q_J$ has a negative direction in
$X_{0,c}=\{f\in X:\int f=\int zf=0\}$.
There are compatible initial states tending to the reference in the
chart, with the same mass and angular momentum, zero axial momentum,
zero axial first moment, and strictly lower energy. If the reference is reflection
symmetric and the negative direction is even, the data can be chosen
reflection symmetric.
\end{proposition}

\begin{proof}
By Lemma~\ref{lem:physical-dense-range} and continuity of $Q_J$,
choose a real smooth compactly supported axisymmetric displacement
$\xi$ with $(\xi,e_z)_H=0$ and $Q_J[q]<0$, where $q=C\xi$.
For a complex negative direction, at least one of its real and imaginary parts is negative for the real form. If the star is reflection symmetric and the direction is even, take $\xi$ reflection equivariant.
Set $Y_\delta=\Id+\delta\xi$ and let $\rho_\delta$ be the pushforward
of $R$. For small $|\delta|$ the map $Y_\delta$ is a diffeomorphism onto $\Omega$,
since the zero extension of $\delta\xi$ is a contraction and vanishes
outside an interior compact set. On this set $R\in C^3$.
The identity $Y_\delta^{-1}=\Id-\delta\xi\circ Y_\delta^{-1}$
gives $Y_\delta^{-1}=\Id-\delta\xi+O_{C^1}(\delta^2)$, and hence
\[
 h_\delta:=\rho_\delta-R
 =\frac{R\circ Y_\delta^{-1}}{(\det DY_\delta)\circ Y_\delta^{-1}}-R
 =-\delta(DR\cdot\xi+R\operatorname{div}\xi)+O_{C^1}(\delta^2).
\]
The difference vanishes in a fixed collar. Choose $b_\delta=J/I(\rho_\delta)$
and $v_\delta=b_\delta Qx$. The mass and angular momentum are exact,
the axial momentum vanishes and
$\int z\rho_\delta=\int R(y_z+\delta\xi_z)=0$.
Since $b_\delta-\omega=O(\delta)$, the relative velocity
$U_\delta=(b_\delta-\omega)QY_\delta$ satisfies
$\|(I-\Pi_{Qy})U_\delta\|_H=O(\delta^2)$.
Formula~\eqref{eq:physical-material-Taylor} now gives
\begin{equation}\label{eq:physical-negative-energy}
 E(\rho_\delta,v_\delta)-E_0
 =\tfrac12\delta^2Q_J[q]+O(|\delta|^3)<0
 \qquad (0<|\delta|\ll1).
\end{equation}

As $DU_\delta(DY_\delta)^{-1}$ is skew, the viscous stress vanishes identically. In~\eqref{eq:weak}, pressure has zero trace and the change of variables gives the pressure contribution~$-\nabla h(\rho_\delta)$ to the acceleration. With~$H_\delta=h(\rho_\delta)-h(R)-\Npot h_\delta$, subtract the equilibrium relation at~$Y_\delta$ to obtain
\begin{equation}\label{eq:physical-initial-acceleration}
 V_\delta=2\omega(b_\delta-\omega)(Y_\delta)_\perp-\nabla H_\delta(Y_\delta)\,.
\end{equation}
Indeed~$-2BU_\delta=2\omega(b_\delta-\omega)(Y_\delta)_\perp$. The enthalpy difference is~$O_{C^1}(|\delta|)$ and~$\|\nabla\Npot h_\delta\|_\infty\le C\|h_\delta\|_\infty$ by integrability of~$|x|^{-2}$ on bounded sets. Since~$I(\rho_\delta)=I_0+O(|\delta|)$ we have~$\|U_\delta\|_{H^2}+\|V_\delta\|_H=O(|\delta|)$. This proves compatibility, including the natural traction, and smallness in the chart.
\end{proof}

\subsection{Isolation on the centered axisymmetric slice}

\begin{proposition}\label{prop:physical-isolation}
Suppose the reference extended enthalpy has the sign and transverse
boundary properties stated in Sect.~\ref{sec:setup}, and
\begin{equation}\label{eq:physical-index}
 \ker(Q_J|_{X_0})=\operatorname{span}\{\tau\},\qquad
 \tau=-\partial_zR,\qquad \int z\tau=M.
\end{equation}
Then the reference equilibrium is isolated among axisymmetric rigid
equilibria with continuous, compactly supported density, a connected
positive set, the same~$M,J$, and zero axial first moment. Here closeness
means $C^0$ closeness of the extended enthalpies on the fixed bounded
neighborhood. The competing equilibria need neither be reflection
symmetric nor belong to the slowly rotating family.
\end{proposition}

\begin{proof}
Let $\mathcal B$ be a fixed bounded neighborhood of the reference
support on which the stated extended-enthalpy signs hold. For the slowly rotating family it may be taken to be the enclosing ball in that construction. Its reference extended enthalpy
$\bar q=\bar k+\Npot R+\omega^2r^2/2$ is positive exactly on
$\Omega$ and has a negative exterior margin outside a surface collar.
Extend $G=h^{-1}$ by zero for negative arguments. Since $\alpha>1$,
the extension is $C^1$, with $G'(0)=0$.
On $C_{\rm ax}(\overline{\mathcal B})\times\R^2$ introduce
an auxiliary vertical-force scalar $\ell$ and define
\begin{equation}\label{eq:physical-isolation-map}
 \mathcal H(q,k,\ell)=
 \left(q-\Npot G(q)-\frac{J^2r^2}{2I(G(q))^2}-k-\ell z,
       \int G(q)-M,\int zG(q)\right).
\end{equation}
The range of $\bar q$ is compact and its maximum lies strictly below
the upper endpoint of the enthalpy range if that endpoint is finite.
Choose a compact interval containing this range in its interior on
which the extended $G$ is defined. On a sufficiently small uniform
ball, the fundamental theorem of calculus gives
\[
 \|G(q+\eta)-G(q)-G'(q)\eta\|_\infty
 \le \omega_{G'}(\|\eta\|_\infty)\|\eta\|_\infty,\qquad
 \omega_{G'}(s)=\sup_{|u-v|\le s}|G'(u)-G'(v)|\to0,
\]
where the supremum is taken on that interval.
Densities are extended by zero off $\mathcal B$ when taking their
Newton potential. The map $\mathcal H$ is $C^1$ near the reference
point, since scalar composition is $C^1$ in the uniform norm, the
moment of inertia is bounded away from zero, and the Newton potential
defines a bounded linear operator on continuous densities. Actual
rigid equilibria have $\ell=0$.

Write $a=G'(\bar q)$, zero outside $\Omega$. The derivative is
\begin{equation}\label{eq:physical-isolation-derivative}
 (\eta,k_1,\ell_1)\longmapsto
 \left(\eta-\Npot(a\eta)
 +\frac{\omega^2r^2}{I_0}\int r^2a\eta-k_1-\ell_1z,
       \int a\eta,\int za\eta\right).
\end{equation}
For the centrifugal term, the sign and factor follow from
\[
 \left.\frac{d}{dt}\right|_{0}
 \left(-\frac{J^2r^2}{2I(G(\bar q+t\eta))^2}\right)
 =\frac{J^2r^2}{I_0^3}\int_{\mathcal B}r^2a\eta
 =\frac{\omega^2r^2}{I_0}\int_{\mathcal B}r^2a\eta .
\]
Its base part $(\eta-k_1-\ell_1z,\int a\eta,\int za\eta)$
is an isomorphism. Given its first component $f$, write
$\eta=f+k_1+\ell_1z$. The last two equations determine the scalars
through the Gram matrix
\[
 \begin{pmatrix}\int a&\int za\\\int za&\int z^2a\end{pmatrix}.
\]
It is positive definite, because $a>0$ on a three-dimensional open
set and a nonzero affine function of $z$ cannot vanish there. The
Newton term is compact in $C^0$, by the uniform potential-gradient
bound and Arzel\`a--Ascoli, and the inertia term has finite rank.
Thus \eqref{eq:physical-isolation-derivative} is Fredholm of index zero.

Write~$L_J$ for the form operator obtained by polarizing~\eqref{eq:QJ}. For a kernel vector put $\sigma=a\eta$. Since $a=1/h'(R)$ in $\Omega$, we have $\|\sigma\|_X^2=\int_\Omega a|\eta|^2<\infty$. The two scalar equations give $\sigma\in X_0$,
$\int z\sigma=0$, and, in the form dual,
\[
 L_J\sigma=k_1+\ell_1z.
\]
Pairing with $\tau=-\partial_zR$ gives $\ell_1M=0$, since $L_J\tau=0$, $\int\tau=0$, and $\int z\tau=M$ by Sect.~\ref{sec:energy-index}. With $\ell_1=0$, the full constrained-kernel
statement in \eqref{eq:physical-index} gives $\sigma=b\tau$.
The center constraint gives $bM=0$. Hence $\sigma=0$, and the first
component of \eqref{eq:physical-isolation-derivative} gives
$\eta=k_1$. The mass component and $\int a>0$ then give $k_1=0$.
This proves injectivity and hence invertibility.

We justify the use of the positive part in~\eqref{eq:physical-isolation-map} for every nearby rigid star in the connected-support class of Sect.~\ref{sec:setup}. Suppose~$q_n=k_n+\Npot\rho_n+b_n^2r^2/2\to\bar q$ uniformly on~$\overline{\mathcal B}$, where~$b_n=J/I(\rho_n)$ and~$q_n=h(\rho_n)$ on the fluid. Choose a connected interior core by removing a sufficiently thin normal collar from~$\Omega$. It contains two points with different values of~$R$, by transversality. It has~$q_n>0$ throughout for large~$n$ and cannot meet a fluid boundary. If it were entirely empty of fluid along a subsequence, then~$\Delta q_n=2b_n^2$ there. Take two nonnegative smooth
tests $\chi_i$ supported in small neighborhoods of the two points in the
core, each of integral one, with $\int R\chi_1\ne\int R\chi_2$.
Uniform convergence would imply
\[
 0=2b_n^2\int(\chi_1-\chi_2)=\int q_n\Delta(\chi_1-\chi_2)
 \longrightarrow -4\pi\int R(\chi_1-\chi_2)\ne0 ,
\]
since $\Delta\bar q=2\omega^2-4\pi R$. Hence the core is occupied. The negative exterior margin on a shell separating the core from~$\partial\mathcal B$ and connectedness prevent fluid outside that shell.

On~$\mathcal B$, $0\le\rho_n\le G(q_n)$, and
\begin{equation*}
 \|G(q_n)-\rho_n\|_1=\int_{\mathcal B}G(q_n)-M\longrightarrow0\,.
\end{equation*}
Thus~$\rho_n\to R$ in~$L^1$ with uniform~$L^\infty$ bounds, giving~$b_n\to\omega$. Splitting the kernels at radius~$a$ bounds the potential and gradient differences by~$C(a\|\rho_n-R\|_\infty+a^{-2}\|\rho_n-R\|_1)$ for~$0<a<1$. Taking~$n\to\infty$ and then~$a\downarrow0$ gives~$k_n\to\bar k$ by evaluation at a core point and~$q_n\to\bar q$ in~$C^1$. The outward derivative is therefore strictly negative along each normal in a fixed thin collar. The first fluid boundary there must be the unique zero, and no further fluid can occur on that normal. This proves~$\rho_n=G(q_n)$ throughout~$\mathcal B$ for large~$n$.

The Banach inverse function theorem gives a neighborhood in which
$(\bar q,\bar k,0)$ is the only zero of
\eqref{eq:physical-isolation-map}. Every nearby centered rigid
equilibrium has $\rho=G(q)$, angular velocity $J/I(\rho)$ and
$\ell=0$, so it is this zero. If the reference is reflection symmetric, one may omit both the auxiliary scalar and the center equation when restricting the map to the reflection-symmetric subspace.
\end{proof}

\subsection{The late-time limit and escape}

\begin{proposition}\label{prop:physical-limit}
Assume that the reference is isolated among centered rigid equilibria
with fixed $M,J$ in the extended-enthalpy $C^0$ topology, as is ensured
by Proposition~\ref{prop:physical-isolation} under its kernel hypothesis.
Fix a sufficiently small $\varepsilon>0$ and impose
\eqref{eq:setup-constraints}. For any global physical strong solution
remaining in $\mathcal U_\varepsilon$, as $t\to\infty$,
\[
 E(t)\to E_0,\qquad \|\rho(t)-R\|_\infty\to0,\qquad
 K_{\rm opt}(\rho(t),v(t))\to0 .
\]
The normal graphs of the moving boundaries over $\partial\Omega$
converge to zero in $C^1$.
Moreover, for every $g>0$ there is $d_g>0$ such that each unit time
interval $[t,t+1]$ spent in $\mathcal U_\varepsilon$ with
$E(t)\le E_0-g$ satisfies
\[
 \int_t^{t+1}\mathcal D(v(s))\,ds\ge d_g .
\]
Consequently solutions starting in $\mathcal U_\varepsilon$ with
this energy gap leave it within a common finite time depending on
$g$, the neighborhood, the fixed star and the viscosities.
\end{proposition}

\begin{proof}
The support and density bounds control the Newton potential uniformly.
Thus $E\ge E_{\min}$ throughout $\mathcal U_\varepsilon$ for a common
finite $E_{\min}$. Consider any sequence of solutions, possibly
different, remaining in $\mathcal U_\varepsilon$ on respective
intervals $[t_n,t_n+1]$ such that
$\epsilon_n=\int_{t_n}^{t_n+1}\mathcal D(t)\,dt\to0$.
We suppress the solution index when using the original time variable.
By Proposition~\ref{prop:physical-compact}, after passing to a subsequence
$\rho(t_n)\to\rho_\infty$ uniformly.
Write $v=b(t)Qx+r_v$, where $b(t)=J/I(\rho(t))$.
Then $\|r_v\|_{H^1}\le C\sqrt{\mathcal D}$ on the fluid domain
by~\eqref{eq:physical-korn}.

Differentiating the rotation invariance of~$\int\rho(x)\varphi(e^{sQ}x)\,dx$ at zero gives~$\operatorname{div}(\rho Qx)=0$ for the zero extension. Thus for a smooth compactly supported scalar test the continuous mass pairing has distributional derivative~$\int\rho r_v\cdot\nabla\varphi$, bounded by~$C\sqrt{\mathcal D}\|\nabla\varphi\|_\infty$. Integration and Cauchy--Schwarz give
\begin{equation}\label{eq:physical-window-mass}
 \sup_{0\le s\le1}
 \left|\int(\rho(t_n+s)-\rho(t_n))\varphi\right|
 \le C\|\nabla\varphi\|_\infty\sqrt{\epsilon_n}.
\end{equation}
For~$0\le s\le1$ write~$\rho_n(s)=\rho(t_n+s)$ and likewise for~$v_n,b_n$. Compactness gives~$\rho_n\to\rho_\infty$ in~$C^0$ and~$L^1$ uniformly in~$s$, since every sequence of times has a convergent density subsequence whose limit is fixed by~\eqref{eq:physical-window-mass}. Mass and center pass to the limit, and the inertia bound gives uniform convergence~$b_n\to b_\infty=J/I(\rho_\infty)$.

To pass both momentum and flux to the limit, extend the weighted fields by zero and put~$W_n=\sqrt{\rho_n}(1,v_n)$. On the unit time interval
\begin{equation*}
 \|W_n-\sqrt{\rho_n}(1,b_nQx)\|_{L^2_{s,x}}^2
 =\int_0^1\!\int\rho_n|v_n-b_nQx|^2\,dx\,ds\le C\epsilon_n\,.
\end{equation*}
Hence~$W_n\to\sqrt{\rho_\infty}(1,b_\infty Qx)$ in~$L^2_{s,x}$ by uniform convergence on the common support ball. Writing $W_\infty$ for this limit, we have
\[
 \|W_n\otimes W_n-W_\infty\otimes W_\infty\|_1
 \le(\|W_n\|_2+\|W_\infty\|_2)\|W_n-W_\infty\|_2\to0 .
\]
Here the norms are in space and time. Pressure converges there by continuity, and the viscous stress tends to zero in~$L^2_{s,x}$ since its squared norm is at most~$\max(2\nu_s,3\nu_b)\epsilon_n$ by orthogonality of the trace and trace-free parts. Splitting the Newton gradient kernel at radius~$a>0$ gives
\begin{equation}\label{eq:physical-newton-gradient}
 \|\nabla\Npot f\|_\infty
 \le C\bigl(a\|f\|_\infty+a^{-2}\|f\|_1\bigr).
\end{equation}
With~$a=1$ this gives uniform convergence of the fields and hence~$L^1$ convergence of the gravitational force densities.

Test~\eqref{eq:physical-global-momentum} with~$\eta(t-t_n)\varphi(x)$, where~$\eta\in C_c^\infty(0,1)$ has integral one and~$\varphi$ is a smooth compactly supported vector field. The limiting momentum is stationary, so its pairing with~$\eta'$ vanishes. Testing~$\operatorname{div}(\rho_\infty Qx)=0$ with~$Qx\cdot\varphi$ and using~$Q^2x=-x_\perp$ gives~$\int\rho_\infty Qx\otimes Qx:D\varphi=\int\rho_\infty x_\perp\cdot\varphi$. Thus globally
\begin{equation}\label{eq:physical-limit-equilibrium}
 \nabla P(\rho_\infty)-\rho_\infty\nabla\Npot\rho_\infty
                  -\rho_\infty b_\infty^2x_\perp=0.
\end{equation}

By Proposition~\ref{prop:physical-compact}, the positive set is a connected image of~$\Omega$ with the same vacuum rate. Equation~\eqref{eq:physical-limit-equilibrium} gives~$P(\rho_\infty)$ a continuous distributional gradient. In the interior~$P'>0$, so inversion gives~$\nabla h(\rho_\infty)=\nabla P(\rho_\infty)/\rho_\infty$. Integration there gives a single constant~$k_\infty$ with
\begin{equation}\label{eq:physical-limit-enthalpy}
 h(\rho_\infty)=k_\infty+\Npot\rho_\infty
                           +\tfrac12b_\infty^2r^2.
\end{equation}
Evaluate this identity
at a fixed interior point common to all small image domains. Uniform closeness of $\rho_\infty$ to $R_{\mathrm{ext}}$,
continuity of $h$ at its positive reference value, convergence of
potentials, and $b_\infty\to\omega$ as $\varepsilon\to0$
show that $k_\infty\to\bar k$. The extended function
\[
 q_\infty=k_\infty+\Npot\rho_\infty
                         +\tfrac12b_\infty^2r^2
\]
is consequently $C^1$ close to $\bar q$ on $\mathcal B$. The
gradient bound follows from \eqref{eq:physical-newton-gradient}.

We must identify its positive set on the whole neighborhood $\mathcal B$.
Continuity of \eqref{eq:physical-limit-enthalpy} and $h(0)=0$
show that $q_\infty$ vanishes on the limiting fluid boundary.
This boundary and the zero surface of the transverse $C^1$-close
function $q_\infty$ are normal graphs in the reference collar.
Along each reference normal the derivative stays strictly negative,
so there is only one zero and the graphs coincide. The strict
reference signs persist in the interior and exterior cores of
$\mathcal B$. Therefore $\{q_\infty>0\}$ is exactly the
limiting positive domain and $\rho_\infty=G(q_\infty)$ on
$\mathcal B$. This identifies the positive set within the fixed
neighborhood. The limiting mass and axial first moment,
$b_\infty=J/I(\rho_\infty)$, and
the assumed centered isolation now imply
$\rho_\infty=R$ and $b_\infty=\omega$ for sufficiently small
fixed $\varepsilon$.

At fixed angular momentum we have
\begin{equation}\label{eq:physical-kinetic-split}
 E(\rho,v)=\mathcal F_J(\rho)+\tfrac12\int\rho|r_v|^2.
\end{equation}
Averaging over $[t_n,t_n+1]$, the kinetic remainder is
$O(\epsilon_n)$ by the estimate for $W_n$.
Uniform convergence of the densities on the common support ball
gives uniform convergence of the internal energy, inertia and Newton
potential, using local integrability of $|x|^{-1}$. Thus the mean
energies tend to $\mathcal F_J(R)=E_0$. Since each subsequence admits
the same argument, the density convergence uniformly on the unit
intervals and the convergence of mean energies hold for the full
sequence.
In fact, for $0\le s\le1$ the energy identity gives
\[
 0\le E(t_n+s)-E(t_n+1)\le\epsilon_n.
\]
The difference from the interval mean is at most $\epsilon_n$.
Hence the energy tends uniformly to $E_0$ on these intervals, and
\eqref{eq:physical-kinetic-split} gives uniform convergence of
$K_{\rm opt}$ to zero there.

For a single trapped global solution, the energy law and lower bound
give a finite energy limit and $\epsilon_n\to0$ for every $t_n\to\infty$.
The means lie between $E(t_n+1)$ and $E(t_n)$, so this limit is $E_0$.
Also $\rho(t)\to R$ uniformly, and~\eqref{eq:physical-kinetic-split}
now gives $K_{\rm opt}\to0$ at all late times.
For any sequence of such times, choose representatives in
$\mathcal C_\varepsilon$. Their maps have a $C^1$-convergent subsequence
by Proposition~\ref{prop:physical-compact}. The limit sends $\Omega$
onto $\{R>0\}=\Omega$. The nearest-point parametrizations of the
boundaries and their inverses converge in $C^1$ by the uniform
inverse bounds in the collar. Thus the height functions converge
to zero in $C^1$ along that subsequence, proving the full limit.

If the claimed $d_g$ failed, there would be a sequence of unit intervals
as above with $E(t_n)\le E_0-g$ and $\epsilon_n\to0$. Monotonicity would
bound their mean energies by $E_0-g$, a contradiction.
As long as the solution stays in $\mathcal U_\varepsilon$, it can
be restarted for a common positive time by
Proposition~\ref{prop:physical-restart}. If it stayed for $N$ full
unit intervals, then $E_{\min}\le E(N)\le E_0-g-Nd_g$.
Taking an integer $N>(E_0-E_{\min})/d_g$ gives the exit bound.
The dependence of this bound on the energy gap $g$ enters through $d_g$.
\end{proof}

\begin{theorem}[Nonlinear instability in the physical phase space]\label{thm:qual}
Assume the base EOS and local geometric hypotheses, a negative
constrained direction in $X_{0,c}$, and isolation of the reference
among centered rigid equilibria with the same $M,J$ in the
extended-enthalpy $C^0$ topology. Then there
is a fixed $\varepsilon>0$ and a sequence of compatible axisymmetric
initial states converging to the reference in the physical quotient
topology, with exactly the same $M,J$, zero axial momentum, and zero
axial first moment. Their solutions leave $\mathcal U_\varepsilon$ in
finite time within their physical strong existence intervals. If the
negative direction is even and the reference is reflection symmetric,
we may choose reflection-symmetric initial states while retaining the
full axisymmetric physical phase space. In the slowly rotating regime~\eqref{eq:parameter-regime},
\eqref{eq:index-full} gives a negative direction in $X_{0,c}$ and
implies centered isolation under the sign and transversality hypotheses of Sect.~\ref{sec:setup}.
Indeed, an even negative direction is centered, and
Proposition~\ref{prop:physical-isolation} supplies isolation.
\end{theorem}

\begin{proof}
Take the lower-energy data of Proposition~\ref{prop:physical-negative}
and the neighborhood from Proposition~\ref{prop:physical-limit}.
For $0<|\delta|$ small, the initial state belongs to this neighborhood
and~\eqref{eq:physical-negative-energy} gives
\[
 E(0)\le E_0-g_\delta,\qquad
 g_\delta=-\tfrac14\delta^2 Q_J[q]>0 .
\]
Indeed the cubic remainder is bounded by $\delta^2|Q_J[q]|/4$ once $|\delta|$ is sufficiently small for the chosen direction.
Proposition~\ref{prop:physical-limit} applied with $g=g_\delta$
gives finite-time departure during strong existence.
The neighborhood is independent of $\delta$, although the time bound
may depend on it. The construction respects the stated symmetries.
\end{proof}

Theorem~\ref{thm:qual} combines the construction of data of lower energy with uniform continuation, isolation of the centered equilibrium, and the energy limit along trapped trajectories. On the unstable manifold, Corollary~\ref{B2:exit} gives a lower bound for the relative kinetic energy at exit. In the one-mode case, Corollary~\ref{cor:base-energy} gives the exact time to reach a prescribed absolute amplitude.
%============================================================================
\section{The strong generator and spectral transfer}\label{sec:strong-foundation}
\subsection{The displacement pencil and elliptic regularity}
\label{sec:displacement-pencil}
Throughout this section we impose the fixed-star hypotheses of Sect.~\ref{sec:intro-fixed} and write $B=B_\omega$. Unless stated otherwise, all fields are axisymmetric. Thus $X$, $H$ and $\mathcal V$ in the spectral arguments denote the invariant subspaces of $L^2_{h'(R)}$, $L^2_R$ and $H^1$, respectively. When testing against arbitrary fields, we use the same integral pairings on the corresponding unrestricted spaces. For $\varphi\in H^1$ write $O_\theta=e^{\theta Q}$ and set
\[
 \varphi_{\rm ax}(x)=\frac1{2\pi}\int_0^{2\pi}
                    O_\theta^{-1}\varphi(O_\theta x)\,d\theta .
\]
Since $D[O_\theta^{-1}\varphi(O_\theta x)]=O_\theta^{-1}(D\varphi)(O_\theta x)O_\theta$, this projection has norm at most one on $H^1$. Every rotation-invariant continuous functional $\ell$ satisfies $\ell(\varphi)=\ell(\varphi_{\rm ax})$, so identities on axisymmetric tests extend to all $H^1$ tests. The same argument with $(\varphi(x)+S\varphi(Sx))/2$ applies when the equilibrium and the functionals are also reflection symmetric. We first relate the displacement pencil to the generator $A_E$ in the density--velocity space $\mathcal E=X\times H$. Its domain is given in~\eqref{eq:source-complete-domain}, and its realization by a closed form is justified in Sect.~\ref{sec:B1-strong}.

For the density component of $T$, the derivative of the pushforward
is taken in distributions on $\R^3$.
For a smooth axisymmetric displacement $\xi$, let $\rho_\delta$ be the
pushforward of $R$ by $\Id+\delta\xi$. For a smooth compactly supported
scalar test function $\varphi$,
\[
 \left.\frac{d}{d\delta}\right|_{\delta=0}\int_{\R^3}\rho_\delta\varphi
 =\int_\Omega R\,\xi\cdot\nabla\varphi=\int_\Omega C\xi\,\varphi .
\]
The zero trace of $R$ eliminates the surface term. For the norm of
the variation, Cheng, Lin, and Wang~\cite[Lemma 4.2]{source}
proved boundedness of $C:H^1_{\rm ax}\to X$ for $4/3<\gamma<2$
under their pressure hypotheses. In the present range~\eqref{eq:eos},
$C\xi=-R\operatorname{div}\xi-\nabla R\cdot\xi$ and
\[
 h'(R)R^2=RP'(R)\asymp d^{\alpha+1},\qquad
 h'(R)|\nabla R|^2=\frac{R}{P'(R)}|\nabla w|^2\le C d^{\alpha-1}
\]
near the boundary. The interior coefficients are bounded. Therefore
\begin{equation}\label{eq:lift-density-bound}
 h'(R)|C\xi|^2
 \le C\bigl(d^{\alpha+1}|D\xi|^2+d^{\alpha-1}|\xi|^2\bigr),
 \qquad \|C\xi\|_X\le C\|\xi\|_{H^1}.
\end{equation}
Since $\alpha>1$, $C$ extends to a bounded map from $\mathcal V$
into $X_0$. The estimate holds also without symmetry, in the
unrestricted scalar space $L^2(\Omega,h'(R)\,dx)$.
For $\xi\in H^3$, dominated convergence gives the same derivative
on test functions. It is this derivative that belongs to $X$.
The finite density increments in Sect.~\ref{sec:energy-index}
need not lie in $X$.

For $\xi=Y-\Id$, define
\begin{align}
 \Phi_*(\xi)&=S_p(\Id+\xi)-S_p(\Id),&
 G_*(\xi)&=g[\Id+\xi]-g[\Id]-B^2\xi,\notag\\
 P_1\xi&=D\Phi_*(0)\xi,&G_1\xi&=DG_*(0)\xi,\notag\\
 H_*(\xi,U)&=[A(I+D\xi)-A(I)]DU-\Phi_*(\xi)+P_1\xi,&
 N_g(\xi)&=G_*(\xi)-G_1\xi\,.
 \label{eq:quantitative-remainders}
\end{align}
Under~\eqref{eq:eos}, $H_*$ is $C^1$ from a neighborhood of zero in $H^3\times H^2$ into $H^1$, and $N_g$ is analytic from a neighborhood of zero in $H^3$ into $H^2$. Both maps vanish at zero. Indeed, differentiating in the direction $(\eta,u)$ gives
\begin{align*}
 DH_*(\xi,U)[\eta,u]
 &=DA(I+D\xi)[D\eta]DU+[A(I+D\xi)-A(I)]Du\\
 &\quad-(D\Phi_*(\xi)-P_1)\eta,\\
 DN_g(\xi)\eta&=(DG_*(\xi)-G_1)\eta .
\end{align*}
By Lemmas~\ref{packet:pressure} and~\ref{packet:gravity} and the product bound $H^2\cdot H^1\subset H^1$, these expressions are continuous in the indicated operator norms and vanish at zero. For $U\in H^3$, the stress remainder also takes values in $H^2$. Under $\mathsf E_4$, Proposition~\ref{prop:B0-pressure}
with $q=2$, the algebra property of $H^2$ and Taylor's formula give
\[
 \|H_*(\xi,U)\|_{H^2}
 \le C\|\xi\|_{H^3}\big(\|\xi\|_{H^3}+\|U\|_{H^3}\big).
\] The expansions of order~$N$ in Appendix~\ref{sec:quant} use~$\mathsf E_{N+3}$. Write~$a_0=a_{\Id}$, so that
$a_0(u,\varphi)=\int_\Omega\mathbb T(Du):D\varphi$.
Subtracting the equilibrium identity from~\eqref{eq:weak} gives
\begin{equation}\label{eq:quantitative-linear-plus}
 (U_t+2BU-G_1\xi,\varphi)_H+a_0(U,\varphi)-\int P_1\xi:D\varphi
 =-\int H_*(\xi,U):D\varphi+(N_g(\xi),\varphi)_H\,.
\end{equation}
For $s>0$, define the displacement pencil on $\mathcal V_{\rm ax}=H^1_{\rm ax}(\Omega;\R^3)$ by
\begin{equation}\label{eq:displacement-pencil}
 \langle\mathcal P(s)\zeta,\varphi\rangle
 =(s^2\zeta+2sB\zeta-G_1\zeta,\varphi)_H
       +s a_0(\zeta,\varphi)-\int P_1\zeta:D\varphi\,.
\end{equation}
We display the forms first over the reals. On complexification we use the antidual and take the Hermitian extensions of the symmetric forms. Pairings are linear in their first argument. Every test argument is conjugated, even where the bar is suppressed. In particular, the final square in $Q_J$ becomes a modulus squared. We use formula~\eqref{eq:displacement-pencil} also for complex $s$, without conjugating $s$.

\begin{proposition}\label{prop:pencil}
For each real $s>0$ in $\rho(A_E)$, each equivariant tensor
$S\in H^2$ and each equivariant vector $f\in H^1$, the equation
\begin{equation}\label{eq:forced-pencil}
 \langle\mathcal P(s)\zeta,\varphi\rangle
              =-\int S:D\varphi+(f,\varphi)_H
\end{equation}
has a unique axisymmetric solution $\zeta\in H^3$, and
\begin{equation}\label{eq:forced-pencil-bound}
 \|\zeta\|_{H^3}\le C_s(\|S\|_{H^2}+\|f\|_{H^1})\,.
\end{equation}
Its traction is $s\mathbb T(D\zeta)n=-Sn$. For a reflection-symmetric star, reflection-equivariant data give a reflection-equivariant solution. The estimate is pointwise in $s$.
\end{proposition}

\begin{proof}
\emph{The principal form.}
Put $p_0=P(R)$ and $q_0=RP'(R)$. For $F_\epsilon=I+\epsilon D\zeta$ and $j_\epsilon=\det F_\epsilon$, first take a smooth displacement and evaluate at $\epsilon=0$. The three factors of the pressure stress have derivatives
\[
 j'_0=\operatorname{div}\zeta,\qquad
 \left.\partial_\epsilon P(R/j_\epsilon)\right|_0=-q_0\operatorname{div}\zeta,\qquad
 \left.\partial_\epsilon F_\epsilon^{-T}\right|_0=-(D\zeta)^T .
\]
Multiplication gives
\begin{equation}\label{eq:linear-pressure-stress}
 P_1\zeta=p_0\bigl((\operatorname{div}\zeta)I-(D\zeta)^T\bigr)
                      -q_0\operatorname{div}\zeta\,I\,.
\end{equation}
Both coefficients belong to $W^{2,\infty}$ by Lemma~\ref{packet:pressure}, vanish on the boundary, and are nonnegative. With $L_p$ from~\eqref{eq:pressure-first-order},
\begin{equation}\label{eq:pressure-form-split}
 -\int P_1\zeta:D\varphi
 =\int q_0\operatorname{div}\zeta\operatorname{div}\varphi
                      +\int L_p\zeta\cdot\varphi\,.
\end{equation}
The cancellation of the second derivatives in the $p_0$ term and
the absence of a boundary contribution follow from
\eqref{eq:pressure-first-order} and $p_0|_{\partial\Omega}=0$.
The shifted principal form satisfies, for fixed $c>0$,
\begin{align*}
 s a_0(\zeta,\zeta)+\int q_0|\operatorname{div}\zeta|^2+c\|\zeta\|_H^2
 &\ge\min(s,c)\big(a_0(\zeta,\zeta)+\|\zeta\|_H^2\big)\\
 &\ge C^{-1}\min(s,c)\|\zeta\|_{H^1}^2
\end{align*}
by~\eqref{eq:weighted-korn}.

The remaining terms are compact from $\mathcal V_{\rm ax}$ to its dual. Indeed, $L_p$ and $G_1$ map $H^1$ boundedly into $L^2$, and the inclusion $L^2\to(H^1)^*$ is compact, being the adjoint of the Rellich embedding. The mass and Coriolis terms are compact by $H^1\Subset L^2$ and boundedness of multiplication by $R$ on $L^2$. Restriction to the invariant axisymmetric space retains the coercive isomorphism and compactness. Hence $\mathcal P(s)$ is Fredholm of index zero.

\emph{The complete generator residual.}
Put $L_0\sigma=h'(R)\sigma+V_\sigma$, where $V_\sigma=-\Npot\sigma$.
Since $1/h'(R)$ is bounded, $X\hookrightarrow L^2$.
The Newton kernel belongs to $L^2(\Omega^2)$, so the pairing
\[
 \langle L_0\sigma,\tau\rangle
 = (\sigma,\tau)_X-\int_\Omega (\Npot\sigma)\,\overline{\tau}\,dx
\]
defines a bounded map $L_0:X\to X^*$.

The identity connecting the two formulations is
\begin{equation}\label{eq:material-eulerian-form}
 -\int P_1\zeta:D\varphi-(G_1\zeta,\varphi)_H
       =\langle L_0C\zeta,C\varphi\rangle\,.
\end{equation}
To verify it, first take smooth fields. Since $w=h(R)$,
\begin{align}
 h'(R)C\zeta&=-P'(R)\operatorname{div}\zeta-Dw\cdot\zeta,\notag\\
 \Div P_1\zeta&=R\nabla(h'(R)C\zeta)+RD^2w\,\zeta,\notag\\
 Dg[\Id]\zeta&=-\nabla V_{C\zeta}-D^2V_R\,\zeta\,.
 \label{eq:material-cancellation}
\end{align}
For the second line, use $\nabla p_0=R\nabla w$ and $\nabla q_0=\nabla p_0+R\nabla P'(R)$ to expand~\eqref{eq:linear-pressure-stress}, obtaining
\[
 \Div P_1\zeta=-R\nabla(P'(R)\operatorname{div}\zeta)
                   -R(D\zeta)^T\nabla w
 =R\nabla(h'(R)C\zeta)+RD^2w\,\zeta.
\]
For the last line take $\zeta$ to be the restriction of a smooth compactly supported field and set $Y^{\varepsilon}=\Id+\varepsilon\zeta$ for small real $\varepsilon$. The inverse is $\Id-\varepsilon\zeta+O(\varepsilon^2)$ in $C^1$ on compact sets. Since $R_{\rm ext}\in C^1_c$ by $\alpha>1$, the transported density satisfies
\[
 \rho^{\varepsilon}
 =\left(\frac{R_{\rm ext}}{\det DY^{\varepsilon}}\right)\circ(Y^{\varepsilon})^{-1}
 =R_{\rm ext}-\varepsilon\big(\nabla R_{\rm ext}\cdot\zeta
       +R_{\rm ext}\operatorname{div}\zeta\big)+o(|\varepsilon|)
\]
uniformly, with all supports in a common compact set. If the uniform remainder $r_\epsilon$ is supported in $B_L$, then on $B_L$
\[
 \|\nabla\Npot r_\epsilon\|_{L^\infty(B_L)}
 \le\|r_\epsilon\|_\infty\int_{|z|\le2L}|z|^{-2}\,dz
 =8\pi L\|r_\epsilon\|_\infty=o(|\epsilon|).
\]
This estimate holds for every larger fixed $L$ as well. Differentiating $g[Y^\varepsilon]=-\nabla V_{\rho^\varepsilon}\circ Y^\varepsilon$ gives the last line of~\eqref{eq:material-cancellation}, since $V_R$ is $C^2$ by placing one derivative on $R_{\rm ext}$.
In fact $D^2(r^2/2)=I-e_z\otimes e_z$ and $B^2=-\omega^2(I-e_z\otimes e_z)$, so twice differentiating~\eqref{eq:equilibrium} gives $D^2w+D^2V_R+B^2=0$. In the difference $\Div P_1\zeta-RG_1\zeta$ the undifferentiated displacement thus has coefficient $R(D^2w+D^2V_R+B^2)=0$, leaving
\begin{equation}
 \Div P_1\zeta-RG_1\zeta
       =R\nabla(h'(R)C\zeta+V_{C\zeta})\,.
\end{equation}
The pressure traction vanishes since $p_0=q_0=0$ on the boundary. For $a=h'(R)C\zeta+V_{C\zeta}$, integration by parts first in the stress and then against $R\varphi\in H^1_0$ gives
\begin{align*}
 -\int P_1\zeta:D\bar\varphi-(G_1\zeta,\varphi)_H
 &=\int (\Div P_1\zeta-RG_1\zeta)\cdot\bar\varphi\\
 &=\int\nabla a\cdot R\bar\varphi
 =-\int a\operatorname{div}(R\bar\varphi)\\
 &=\langle L_0 C\zeta,C\varphi\rangle .
\end{align*}
For these smooth fields $a\in H^1$. Indeed, by~\eqref{eq:eos},
\[
 \nabla(P'(R))=\frac{RP''(R)}{P'(R)}\nabla w,\qquad
 \lim_{R\downarrow0}\frac{RP''(R)}{P'(R)}=\gamma-1 .
\]
Thus $P'(R)$ is Lipschitz and $h'(R)C\zeta=-P'(R)\operatorname{div}\zeta-Dw\cdot\zeta$ belongs to $H^1$. The potential term has bounded gradient by the same integral estimate applied to $C\zeta$. This proves~\eqref{eq:material-eulerian-form}. Both sides extend continuously to $\zeta,\varphi\in H^1$, since $P_1:H^1\to L^2$, $G_1:H^1\to L^2$, $C:H^1\to X$, and $L_0:X\to X^*$ are bounded. Density proves the assertion.

Write $\iota_R:H\to\mathcal V_{\rm ax}^*$ for the weighted pivot embedding and $\mathsf D$ for the viscous form operator. Thus $\langle\mathsf D u,\varphi\rangle=a_0(u,\varphi)$ and
$\langle C^*L_0\sigma,\varphi\rangle=\langle L_0\sigma,C\varphi\rangle$.
The domain of the energy generator is
\begin{equation}\label{eq:source-complete-domain}
 D(A_E)=\left\{(\sigma,u)\in X\times\mathcal V_{\rm ax}:
 \mathsf D u+\iota_R(2Bu)+C^*L_0\sigma\in\iota_RH\right\}.
\end{equation}
On this domain $A_E(\sigma,u)=(Cu,-f)$, where $\iota_R f$ is the sum in~\eqref{eq:source-complete-domain}. This agrees with~\cite[(3.15)--(3.17) and Lemma D.3]{source} in the pressure range considered there. We justify the realization for~\eqref{eq:eos} below. If $0\ne\zeta\in\ker\mathcal P(s)$, set $\sigma=C\zeta$ and $u=s\zeta$. Then~\eqref{eq:material-eulerian-form} gives
\begin{equation}\label{eq:kernel-generator-transfer}
 Cu=s\sigma,\qquad
 \mathsf D u+\iota_R(2Bu)+C^*L_0\sigma=\iota_R(-su)\,.
\end{equation}
The complete residual therefore belongs to the pivot space. Since $s>0$ and $\zeta\ne0$, we have $u=s\zeta\ne0$, so $(\sigma,u)$ is a generator eigenvector. Conversely, the generator eigenvalue equation at $s\ne0$ gives $u\in H^1$ and $s\sigma=Cu$. Taking $\zeta=u/s$ gives the homogeneous equation for the pencil in~\eqref{eq:displacement-pencil}. The assumed energy resolvent condition thus implies $\ker\mathcal P(s)=\{0\}$.
Since $\mathcal P(s)$ is Fredholm of index zero, injectivity gives surjectivity. The bounded inverse theorem yields
\[
 \|\zeta\|_{H^1}\le C_s\big(\|S\|_{L^2}+\|f\|_H\big).
\]
In particular, if $m=1$ and $\lambda$ is the growing eigenvalue,
Theorem~\ref{thm:direct-index} gives $n\lambda\in\rho(A_E)$ for
every integer $n\ge2$. Its proof uses the energy resolvent
directly.

\emph{Boundary recovery.}
Averaging an arbitrary $H^1$ test over axial rotations shows that the axisymmetric solution satisfies~\eqref{eq:forced-pencil} against every $H^1$ test. By~\eqref{eq:pressure-form-split}, its principal stress and body force are
\begin{align}
 \Sigma_{s,q_0}(\zeta)&=s\mathbb T(D\zeta)+q_0\operatorname{div}\zeta\,I,\notag\\
 F&=Rf-R(s^2\zeta+2sB\zeta-G_1\zeta)-L_p\zeta\,.
 \label{eq:pencil-recovery-body}
\end{align}
The stress source is $-S$.
In particular, for $k=0,1$ and $\zeta\in H^{k+1}$ one has
\[
 \|F\|_{H^k}
 \le C_s\bigl(\|f\|_{H^k}+\|\zeta\|_{H^{k+1}}+\|G_1\zeta\|_{H^k}\bigr).
\]
Initially $F\in L^2$, so Proposition~\ref{prop:bulk-traction} gives $\zeta\in H^2$. The two realizations $Dg[\Id]:H^1\to L^2$ and $Dg[\Id]:H^3\to H^2$ agree on smooth fields by Lemma~\ref{packet:gravity}. Interpolating at $1/2$ gives $Dg[\Id]:H^2\to H^1$. Since $R\in W^{1,\infty}$ and $L_p:H^2\to H^1$, the body force in~\eqref{eq:pencil-recovery-body} now belongs to $H^1$. A second application of Proposition~\ref{prop:bulk-traction} gives $\zeta\in H^3$. More precisely the successive bounds are
\begin{align*}
 \|\zeta\|_{H^2}
 &\le C_s\bigl(\|\zeta\|_{H^1}+\|S\|_{H^1}+\|f\|_2\bigr),\\
 \|\zeta\|_{H^3}
 &\le C_s\bigl(\|\zeta\|_{H^2}+\|S\|_{H^2}+\|f\|_{H^1}\bigr)\\
 &\le C'_s\bigl(\|S\|_{H^2}+\|f\|_{H^1}\bigr),
\end{align*}
where the last step uses the weak inverse bound and $\|f\|_H\le\|R\|_\infty^{1/2}\|f\|_2$. This proves~\eqref{eq:forced-pencil-bound}. The natural traction is $\Sigma_{s,q_0}(\zeta)n=-Sn$. Since $q_0=0$ on the boundary, this gives the stated Lam\'e traction. Uniqueness and reflection covariance preserve reflection symmetry. The constants in these estimates may depend on $s$.
\end{proof}

In the reflection-symmetric regime~\eqref{eq:parameter-regime}, set
$\sigma_\pm(x)=(\sigma(x)\pm\sigma(Sx))/2$.
For $\sigma\in X_0$ both components have zero mass.
The change of variables $(x,y)\mapsto(Sx,Sy)$ changes the sign
of the mixed Newton integral and preserves its kernel.
Also $h'(R)$ and $r^2$ are even. By~\cite[Proposition 6.1]{source}, $Q_J[\sigma_-]\ge0$, so
\[
 Q_J(\sigma_+,\sigma_-)=0,\qquad
 Q_J[\sigma]=Q_J[\sigma_+]+Q_J[\sigma_-]\ge Q_J[\sigma_+].
\]
On any negative subspace the even projection is therefore injective,
with negative image. Conversely each even negative direction is
admissible in $X_0$. The full axisymmetric index in
\eqref{eq:parameter-regime} is one.

\begin{lemma}\label{lem:mode-lift}
Every eigenvector $(\sigma_1,u_1)$ of $A_E$ at a real eigenvalue $\lambda>0$ has a material lift $\xi_1\in H^3$ with $u_1=\lambda\xi_1$ and $\sigma_1=-\operatorname{div}(R\xi_1)$. It may be normalized by $\|u_1\|_H=1$.
In the reflection-symmetric one-mode regime~\eqref{eq:index-full}
for the slowly rotating family, the mode is reflection-equivariant.
\end{lemma}
\begin{proof}
The domain condition gives $u_1\in H^1$. Set $\xi_1=u_1/\lambda$. The continuity equation gives $\sigma_1=C\xi_1$. The transfer identity above gives $\mathcal P(\lambda)\xi_1=0$. The two boundary-recovery steps in the proof of Proposition~\ref{prop:pencil}, with zero source, give $\xi_1\in H^3$. The velocity is nonzero, since otherwise the continuity equation would give $\sigma_1=0$.

By the parity decomposition above and Theorem~\ref{thm:direct-index},
the unstable eigenspace in the one-mode regime has dimension one.
Equatorial reflection commutes with the generator, so it acts by
$+1$ or $-1$ on this space. If it acts by $-1$, then $\sigma_1$ is
odd and $\int r^2\sigma_1=0$. Hence
$\langle L_0\sigma_1,\sigma_1\rangle=Q_J[\sigma_1]\ge0$.
Pairing the momentum equation with $u_1$, taking real parts and
using $Cu_1=\lambda\sigma_1$ now gives
\begin{equation}
 \lambda\bigl(\|u_1\|_H^2+Q_J[\sigma_1]\bigr)+a_0(u_1,u_1)=0\,.
\end{equation}
Thus $\lambda\|u_1\|_H^2\le0$, a contradiction.
The growing mode is therefore reflection-equivariant.
Scaling gives the normalization.
\end{proof}

\subsection{The strong phase space and the unstable projection}
\label{sec:B1-strong}

We linearize at the fixed star in the axisymmetric class, imposing reflection symmetry as well when specified. For spectral questions we complexify the spaces.
We use the first path derivative at equilibrium from Theorem~\ref{thm:local}. Write $\mathcal V=H^1_{\rm ax}(\Omega;\mathbb R^3)$,
$H=L^2_R$, $X=L^2_{h'(R)}$, and
\[
 C\xi=-\operatorname{div}(R\xi),\qquad
 P_1\xi=DS_p(\Id)\xi,\qquad
 G_1\xi=Dg[\Id]\xi-B^2\xi.
\]
Lemmas~\ref{packet:pressure} and \ref{packet:gravity} give
\begin{equation}\label{B1:force-bounds}
 \|P_1\xi\|_{H^2}+\|G_1\xi\|_{H^2}\le C\|\xi\|_{H^3},
 \qquad
 \|P_1\xi\|_2+\|G_1\xi\|_H+\|C\xi\|_X
       \le C\|\xi\|_{H^1}.
\end{equation}
In addition $G_1:H^2\to H^1$ is bounded, by interpolation of
the compatible $H^1\to L^2$ and $H^3\to H^2$ estimates.
Every $P_1\xi$ with $\xi\in H^3$ has zero boundary trace.
Put
\begin{equation}\label{B1:compatibility}
 \langle\mathcal M(\xi,u,v),\varphi\rangle
 =(v+2Bu-G_1\xi,\varphi)_H+a_0(u,\varphi)
                         -\int P_1\xi:D\varphi.
\end{equation}
Here $a_0(u,\varphi)=\int_\Omega\mathbb T(Du):D\varphi$ is
the constant-viscosity Lam\'e form. Thus the linear equation is $\xi_t=u$, $u_t=v$,
$\mathcal M(\xi,u,v)=0$. In complex spaces every test slot is
conjugated.

\subsubsection{Linear coordinates and evolution}

\begin{proposition}\label{B1:chart}
The space
\[
 \mathcal X_g=\{(\xi,u,v)\in H^3\times H^2\times H:
                         \mathcal M(\xi,u,v)=0\}
\]
is a closed Hilbert subspace of the product. For each fixed $c>0$,
the map
\[
 (\xi,u,v)\longmapsto(\xi,W),\qquad W=cu-v,
\]
is a bounded linear isomorphism from $\mathcal X_g$ onto
$H^3\times H$. Its inverse has the form
$(\xi,W)\mapsto(\xi,K_0(\xi,W),cK_0(\xi,W)-W)$, and
\begin{equation}\label{B1:chart-norm}
 \|u\|_{H^2}+\|v\|_H\le C(\|\xi\|_{H^3}+\|W\|_H).
\end{equation}
Also $\|\xi\|_{H^3}^2+\|u\|_H^2+\|v\|_H^2$ is an
equivalent squared norm on $\mathcal X_g$.
\end{proposition}
\begin{proof}
The compatibility map in \eqref{B1:compatibility} is continuous into
$\mathcal V^*$, proving closedness. For prescribed $(\xi,W)$ solve
\[
 ((cI+2B)u,\varphi)_H+a_0(u,\varphi)
       =\int P_1\xi:D\varphi+(G_1\xi+W,\varphi)_H.
\]
The real part on the diagonal is at least $\min(1,c)(a_0(u,u)+\|u\|_H^2)$ because $B^*=-B$. Thus weighted Korn, Lax--Milgram and \eqref{B1:force-bounds} give
\[
 \|u\|_{H^1}\le C\big(\|P_1\xi\|_2+\|G_1\xi\|_H+\|W\|_H\big)
 \le C'\big(\|\xi\|_{H^1}+\|W\|_H\big).
\]
For $f_0=R[G_1\xi+W-(cI+2B)u]$, the inequality
$\|Rb\|_2^2=\int R^2|b|^2\le\|R\|_\infty\|b\|_H^2$ gives
$\|f_0\|_2\le C(\|\xi\|_{H^1}+\|W\|_H)$.
The constant traction estimate~\eqref{eq:constant-traction} now yields
\[
 \|u\|_{H^2}\le C\big(\|u\|_{H^1}+\|P_1\xi\|_{H^1}+\|f_0\|_2\big)
 \le C'\big(\|\xi\|_{H^3}+\|W\|_H\big).
\]
Since $\|cu-W\|_H\le c\|u\|_H+\|W\|_H$, this proves \eqref{B1:chart-norm}.
Taking $v=cu-W$ proves surjectivity and compatibility, and uniqueness
of the coercive equation proves injectivity. Finally, substituting $W=cu-v$ in~\eqref{B1:chart-norm} gives
\begin{equation}\label{B1:recovery2}
 \|u\|_{H^2}\le C(\|\xi\|_{H^3}+\|u\|_H+\|v\|_H),
\end{equation}
which proves the final assertion. The resulting natural traction is
$\mathbb T(Du)n=P_1\xi\,n=0$. Compatibility retains the complete
weighted residual as well as this trace.
\end{proof}

\begin{proposition}\label{B1:evolution}
There is a strongly continuous semigroup $S_g(t)$ on $\mathcal X_g$.
Its orbit is the unique linear solution with
\begin{align}\label{B1:class}
 &\xi\in C H^3,\qquad u\in C H^2\cap L^2H^3,
       \qquad v=u_t\in C H\cap L^2H^1,\notag\\
 &\xi_t=u,\qquad (\iota_Rv)_t\in L^2\mathcal V^*.
\end{align}
These assertions hold on every finite interval, including its initial
time. There are finite $M,\omega_g$ such that
\begin{equation}\label{B1:coarse-growth}
 \|S_g(t)Z\|_{\mathcal X_g}\le Me^{\omega_g t}\|Z\|_{\mathcal X_g},
 \qquad t\ge0.
\end{equation}
On one fixed interval $[0,T_0]$ the norm in \eqref{B1:class}, including
the two integrated spatial norms, is bounded by $C\|Z\|_{\mathcal X_g}$.
For compatible initial data, the initial acceleration $v\in H$ is subject to no additional traction condition.
\end{proposition}
\begin{proof}
We first work over the reals. Differentiate the unforced solution map of Theorem~\ref{thm:local} at the equilibrium, i.e.\ at $(Y_0-\Id,W_0)=(0,0)$, in the free direction~$(\xi_0,cu_0-v_0)$. Proposition~\ref{B1:chart} and~\eqref{eq:chart-derivative} identify the initial triple. Differentiating the integrated kinematics and the weak equation gives
\begin{equation*}
 \xi(t)=\xi_0+\int_0^t u(s)\,ds,\quad u(t)=u_0+\int_0^t v(s)\,ds,\quad \mathcal M(\xi,u,v)=0\,.
\end{equation*}
Since $u_t=v\in L^2\mathcal V$ and $\xi_t=u\in L^2 H^3$, differentiating the momentum identity in distributions yields~$(\iota_Rv)_t=-\mathcal A_{\Id}v+\mathcal F'(\Id)u$ in~$L^2\mathcal V^*$. Thus~\eqref{B1:class} and its estimate follow from boundedness of the path differential. Conversely, any solution in this class has~$W=cu-v$ satisfying
\begin{equation*}
 L_{\Id}u=\iota_R W+\mathcal F'(\Id)\xi,\qquad
 (\iota_R W)_t+\mathcal A_{\Id}W=c\mathcal F'(\Id)\xi-\mathcal F'(\Id)u\,.
\end{equation*}
For the evolution equation, use $\iota_Rv=-\mathcal A_{\Id}u+\mathcal F'(\Id)\xi$ to compute
\begin{align*}
 (\iota_R W)_t+\mathcal A_{\Id}W
 &=c\iota_Rv-(\iota_Rv)_t+c\mathcal A_{\Id}u-\mathcal A_{\Id}v\\
 &=c(\iota_Rv+\mathcal A_{\Id}u)-\mathcal F'(\Id)u .
\end{align*}
The two terms containing $\mathcal A_{\Id}v$ cancel in $L^2\mathcal V^*$, with no trace of $v$ required at $t=0$.
Together with $\xi_t=u$ and the prescribed initial values this gives the linearization of~\eqref{eq:W-map}. For two solutions with the same data, the difference of their $(\xi,W)$ paths is fixed by $D_x\mathcal T_0(0)$, whose norm is below $1/2$ on a sufficiently short interval. This proves uniqueness on the common short interval. The terminal state is compatible by continuity. Translation and iteration give the semigroup property and strong continuity at every time. If the bound for~$0\le t\le T_0$ is~$K\ge1$, then for~$t=nT_0+s$ with~$0\le s<T_0$ the norm is bounded by~$K^{n+1}\le K\exp(t\log K/T_0)$, proving~\eqref{B1:coarse-growth}.
Applying the real construction to the real and imaginary parts
separately gives the complex semigroup and the same uniqueness
in the complex path class.
\end{proof}

For a real growing mode $(\sigma_1,u_1)$, put
$\xi_1=u_1/\lambda$ as in Lemma~\ref{lem:mode-lift}.
By uniqueness, the path differential at equilibrium in the free direction
$(\xi_1,cu_1-\lambda u_1)$ is
$e^{\lambda t}(\xi_1,u_1,\lambda u_1)$.
Differentiating the conserved momenta in
\eqref{eq:physical-energy-law} along this direction and cancelling
$e^{\lambda t}-1$ for $t>0$ gives
\[
 (u_1,e_z)_H=0,\qquad
 (u_1,Qy)_H+2\omega(Qy,Q\xi_1)_H=0.
\]
Since $\sigma_1=C\xi_1$ and $R$ vanishes on the boundary, the mass
variation is zero, $\int z\sigma_1=(\xi_1,e_z)_H=0$, and
$\int r^2\sigma_1=2(Qy,Q\xi_1)_H$.

\subsubsection{The domain of the strong generator}

\begin{proposition}\label{B1:domain}
The generator $A_g$ of $S_g$ has domain
\begin{equation}\label{B1:generator-domain}
 \begin{gathered}
 D(A_g)=\{(\xi,u,v)\in\mathcal X_g:
       u\in H^3,\ v\in H^2,\
       \text{there is }a\in H\text{ with }\mathcal M(u,v,a)=0\},
 \\ A_g(\xi,u,v)=(u,v,a).
 \end{gathered}
\end{equation}
The vector $a$ is unique. In particular, the second compatibility
identity imposes a single condition on the complete residual.
\end{proposition}
\begin{proof}
If the strong difference quotient at zero converges to
$(\eta,w,a)\in\mathcal X_g$, the already proved kinematics in the
weaker spaces force $\eta=u$ and $w=v$. Hence $u\in H^3$,
$v\in H^2$, and closedness of $\mathcal X_g$ gives
$\mathcal M(u,v,a)=0$. Injectivity of $\iota_R$ proves uniqueness
of $a$.

Conversely, let $Z_0=(\xi,u,v)$ satisfy the conditions on the right of
\eqref{B1:generator-domain}, and solve the linear problem with derivative initial data
$Z_1=(u,v,a)\in\mathcal X_g$. Write its orbit as
$(\eta(t),w(t),z(t))$ and set
\[
 \widetilde Z(t)=Z_0+\int_0^t S_g(s)Z_1\,ds
\]
as an integral in $\mathcal X_g$. Since $\eta_t=w$, $w_t=z$,
$\eta(0)=u$ and $w(0)=v$, its velocity component is $\eta(t)$,
and its acceleration component is $w(t)$. Consequently its first
two components satisfy the required kinematics. Linearity of
compatibility puts $\widetilde Z(t)$ in $\mathcal X_g$. Here $\eta\in C H^3$, $w\in C H^2$ and $w_t=z\in C H$, so $\widetilde Z$ satisfies~\eqref{B1:class}. Uniqueness identifies it with
$S_g(t)Z_0$. Differentiating its integral at zero in $\mathcal X_g$
proves the reverse inclusion and the formula for $A_g$.

To prove density of the domain, consider the averages
$Z_\tau=\tau^{-1}\int_0^\tau S_g(s)Z\,ds$. They converge to $Z$ and satisfy
$A_gZ_\tau=\tau^{-1}(S_g(\tau)Z-Z)$. Indeed, as $h\downarrow0$,
\begin{align*}
 \frac{S_g(h)Z_\tau-Z_\tau}{h}
 &=\frac1\tau\left(\frac1h\int_\tau^{\tau+h} S_g(t)Z\,dt
                    -\frac1h\int_0^h S_g(t)Z\,dt\right)\\
 &\longrightarrow\frac{S_g(\tau)Z-Z}{\tau}
       \quad\text{in }\mathcal X_g .
\end{align*}
The additional
compatibility condition on $D(A_g)$ imposes zero natural traction
on $v$. The norm of~$\mathcal X_g$ alone gives no traction trace for $v\in H$.
\end{proof}

\subsubsection{The energy generator and the sign of growing modes}

We justify the energy-space realization~\eqref{eq:source-complete-domain} for the entire pressure range~\eqref{eq:eos}. On $X\times\mathcal V$ consider the form
\begin{align*}
 \mathfrak a((\sigma,u),(\tau,v))
  ={}&-(Cu,\tau)_X+d(u,v)+2(Bu,v)_H+\langle L_0\sigma,Cv\rangle ,
 \qquad d=a_0 .
\end{align*}
The form domain embeds densely in $\mathcal E$ by interior approximation and axial averaging. Boundedness follows from~\eqref{eq:lift-density-bound} and the bounded Newton kernel operator on $L^2(\Omega)$, since $X\hookrightarrow L^2$. On the diagonal the two $X$ pairings contribute $-(Cu,\sigma)_X+(\sigma,Cu)_X$ and the rotation contributes $2(Bu,u)_H$, all together purely imaginary. Thus
\[
 \operatorname{Re}\mathfrak a((\sigma,u),(\sigma,u))
 =d(u,u)-\operatorname{Re}\int_\Omega(\Npot\sigma)\,\overline{Cu}\,dx .
\]
The Newton term is bounded by $C\|\sigma\|_X\|u\|_{H^1}$. Choose $\kappa_K>0$ with $d[u]+\|u\|_H^2\ge\kappa_K\|u\|_{H^1}^2$ by~\eqref{eq:weighted-korn}, writing $d[u]=d(u,u)$. Then for $x=(\sigma,u)$ and $a\ge1$,
\[
 \operatorname{Re}\mathfrak a(x,x)+a\|x\|_{\mathcal E}^2
 \ge \tfrac{\kappa_K}{2}\|u\|_{H^1}^2+
         \bigl(a-C^2/(2\kappa_K)\bigr)\|\sigma\|_X^2 .
\]
Fix $a$ large enough that the last coefficient is positive. Boundedness and this estimate control the imaginary part by the shifted real part, and the corresponding form norm is equivalent to the complete norm on $X\times\mathcal V$. By~\cite[Theorem 4.3 and Remark 4.4]{aet}, the negative of the operator associated with~$\mathfrak a$ generates an analytic semigroup~$S_E(t)$. To identify the operator, let $\mathfrak a((\sigma,u),(\tau,v))=((f,g),(\tau,v))_{\mathcal E}$ for every $(\tau,v)\in X\times\mathcal V$. Testing separately in the two components gives $f=-Cu$ and $\iota_Rg=\mathsf D u+\iota_R(2Bu)+C^*L_0\sigma$. Conversely these relations give the form identity for every test. Thus the operator associated with the unshifted form is $-A_E$ on precisely the domain~\eqref{eq:source-complete-domain}.
\par
Write $\Lambda_+$ for the spectrum of $A_E$ in the open right half-plane. We first consider its eigenvectors.
\begin{lemma}\label{lem:signature}
Every eigenvalue in~$\Lambda_+$ is real and positive and admits no Jordan chain of length two.
\end{lemma}
\begin{proof}
Split the velocity into its meridional and toroidal parts~$p,b$. Reflection in a meridional plane acting on both the argument and the components is an orthogonal involution on axisymmetric fields in~$H$ and in~$H^1$. Its two eigenspaces, the meridional and toroidal subspaces, are orthogonal for~$d=a_0$ by invariance of the strain pairing. We write $d[p,q]=d(p,q)$ and $d[p]=d(p,p)$, with the same convention for other forms. Moreover~$Cb=0$ by axisymmetry, first on smooth fields and then by~\eqref{eq:lift-density-bound}. Define $J_{\rm t}p=p_r e_\theta$. Its $H$-adjoint satisfies $J_{\rm t}^*b=b_\theta e_r$, as follows by integrating the pointwise scalar product against $R$. These maps are restrictions of $Q$ and $-Q$ to the respective subspaces, hence bounded also on $H^1$ across the axis. Thus $B(p+b)=\omega(J_{\rm t}p-J_{\rm t}^*b)$. On~$x=(\sigma,p,b)$, $y=(\tau,q,h)$ define the Hermitian form, linear in its first variable,
\begin{equation}\label{eq:signature}
 [x,y]=-\langle L_0\sigma,\tau\rangle+(p,q)_H-(b,h)_H\,.
\end{equation}
For~$x,y\in D(A_E)$, testing the complete momentum residual against~$q-h$ gives
\begin{align*}
 [A_Ex,y]={}&-\langle L_0Cp,\tau\rangle-\langle L_0\sigma,Cq\rangle-d[p,q]+d[b,h]\\
 &+2\omega\big((b,J_{\rm t}q)_H+(J_{\rm t}p,h)_H\big)=[x,A_Ey]\,.
\end{align*}
The last equality follows by Hermitian symmetry of the displayed expression, with the minus sign on the toroidal component making the two rotation terms adjoints. For~$A_Ex=sx$ with~$x\ne0$ and~$\operatorname{Re}s>0$, test instead with~$p+b$. Since~$Cp=s\sigma$, the density term is~$\bar s\langle L_0\sigma,\sigma\rangle$. Taking real parts eliminates the rotation and gives
\begin{align}
 (\operatorname{Re}s)(\|p\|_H^2+\|b\|_H^2+\langle L_0\sigma,\sigma\rangle)
 &=-d[p]-d[b]\,,\notag\\
 [x,x]&=2\|p\|_H^2+\frac{d[p]+d[b]}{\operatorname{Re}s}>0\,.\label{eq:positive-type}
\end{align}
Indeed~$p=0$ would give~$\sigma=0$ and then~$b=0$ by the first line. Since $[A_Ex,x]=[x,A_Ex]$, we have $(s-\bar s)[x,x]=0$, so~$s$ is real. If~$(A_E-s)y=x$, symmetry gives~$[x,x]=[y,(A_E-s)x]=0$. Thus no eigenvector at such an eigenvalue can lie in the range of $A_E-s$. The eigenspace may still have dimension greater than one.
\end{proof}

\subsubsection{Counting growing modes by a monotone form}\label{sec:direct-index}

Cheng, Lin, and Wang~\cite[Theorem 1.1]{source} proved the axisymmetric index formula for regular equilibria under their Hypothesis~1.1. We prove it directly under the geometric hypotheses of Sect.~\ref{sec:setup} for the full range~\eqref{eq:eos}, including soft polytropes. For a positive real spectral parameter, eliminating the toroidal velocity replaces the skew coupling by a nonnegative form that is nondecreasing in the parameter. This same form determines the small-viscosity limit in Sect.~\ref{sec:secular}.

Use $d=a_0$ and denote the meridional and toroidal subspaces of
$H$ by $H_{\rm m},H_{\rm t}$, with $H^1$ subspaces $V_{\rm m},V_{\rm t}$.
Write $q_{\rm rot}=Qx$ and $\Pi$ for the orthogonal projection onto
its span.

\begin{lemma}\label{lem:B3-viscous}
The meridional and toroidal subspaces are orthogonal for both the mass inner product and $d$. The nonnegative self-adjoint viscous operator therefore splits as $D_{\rm m}\oplus D_{\rm t}$ with the form domains $V_{\rm m},V_{\rm t}$. The toroidal kernel is $\operatorname{span}\{q_{\rm rot}\}$. On its $H$-orthogonal complement, $D_{{\rm t},\perp}$ is bounded below by a positive constant and has a bounded positive inverse.
\end{lemma}

\begin{proof}
The reflection preceding~\eqref{eq:signature} preserves $d$ and the
mass inner product. The two eigenspaces are orthogonal for both,
and averaging and projection give density of their smooth fields.
By~\eqref{eq:weighted-korn}, $d+\|\cdot\|_H^2$ is equivalent to the squared~$H^1$ norm. Applying~\cite[Theorem 4.2]{aet} to the shifted symmetric form on each subspace and subtracting the identity gives the self-adjoint operators~$D_{\rm m}$ and~$D_{\rm t}$. A field of zero dissipation has zero symmetric gradient,
hence is $a+b\times x$ by connectedness. Axisymmetry forces both
vectors to be axial and the toroidal condition removes the translation.
If the gap failed, $v_j\perp q_{\rm rot}$ in $V_{\rm t}$ with
$\|v_j\|_H=1$ and $d[v_j]\to0$ would be bounded in $H^1$. By compactness
in $H$ and weak lower semicontinuity, a limit would be a unit vector
in the kernel orthogonal to it. The positive lower bound on the
complement gives the bounded positive inverse by the spectral theorem.
\end{proof}

For $s\ne0$ with $-s\in\rho(D_{\rm t})$ decompose the velocity
as $u=s\eta+b$ with $\eta\in V_{\rm m}$ and $b\in V_{\rm t}$.
In the homogeneous equation for $A_E$, $Cb=0$ and the toroidal
tests give $(s+D_{\rm t})b=-2\omega sJ_{\rm t}\eta$ in form sense.
The right side is in $H_{\rm t}$, so $b\in D(D_{\rm t})$ and
\begin{equation}\label{eq:index-elim}
 \sigma=C\eta,\qquad b=-2\omega s(s+D_{\rm t})^{-1}J_{\rm t}\eta\,.
\end{equation}
Substitution into the meridional term $-2\omega(b,J_{\rm t}\zeta)_H$
gives the sesquilinear form $\mathcal K_s(\eta,\zeta)$ on
$V_{\rm m}$. In each term we use $\zeta$ in the conjugate slot
and keep $s$ in the linear slot. The diagonal is
\begin{align}
 \mathcal K_s[\eta]={}&Q_0[C\eta]+s\,d[\eta]+s^2\|\eta\|_H^2
  +4\omega^2\big(s(s+D_{\rm t})^{-1}J_{\rm t}\eta,J_{\rm t}\eta\big)_H .
 \label{eq:index-K}
\end{align}
Here $Q_0(\sigma,\tau)=\langle L_0\sigma,\tau\rangle$.
Conversely, if $\mathcal K_s(\eta,\zeta)=0$ for all $\zeta\in V_{\rm m}$,
then~\eqref{eq:index-elim} restores both momentum equations. Their
sum has residual $-su\in H$ and $Cu=s\sigma$, giving
\eqref{eq:source-complete-domain}. This identifies the two kernels
bijectively, including for nonreal $s$ in the stated range.

\begin{theorem}[Index at a fixed star]\label{thm:direct-index}
Under the fixed-star hypotheses of Sect.~\ref{sec:setup}, the full axisymmetric operator has
\begin{equation}\label{B2:source-spectrum}
 \operatorname{spec}(A_E)\cap\{\operatorname{Re}s>0\}
   =\Lambda_+=\{s_1,\ldots,s_\ell\},\qquad
 \sum_{s\in\Lambda_+}\dim\ker(s-A_E)=n^-(Q_J|_{X_0})<\infty\,.
\end{equation}
Each of these eigenvalues is isolated, real, positive and semisimple. The set may be empty.
\end{theorem}
\begin{proof}
\emph{Resolvent reduction.}
Write $d=a_0$, $Q_0(\sigma,\tau)=\langle L_0\sigma,\tau\rangle$ and $\mathcal V=H^1_{\rm ax}$. For $\operatorname{Re}s>0$ the equation $(s-A_E)(\sigma,u)=(f,g)$ gives $\sigma=(f+Cu)/s$ and
\begin{align}
 s(u,v)_H+d(u,v)+2(Bu,v)_H+s^{-1}Q_0(Cu,Cv)
   &=(g,v)_H-s^{-1}Q_0(f,Cv) \label{eq:index-res}
\end{align}
for all $v\in\mathcal V$. Conversely, the equation puts the full residual in $\iota_R H$ and recovers the solution on the operator domain. After conjugating by $\sigma\mapsto\sqrt{h'(R)}\sigma$, the Newton form has kernel
\begin{equation}\label{eq:index-compact}
 \frac{1}{\sqrt{h'(R(x))h'(R(y))}\,|x-y|}\in L^2(\Omega^2)
\end{equation}
since $1/h'(R)=O(w^{\alpha-1})$ at the boundary. This proves compactness on $X$ and finiteness of the negative index, since the other terms of $Q_J$ are the identity and a nonnegative correction of rank at most one (zero if $\omega=0$). Omitting the Newton term on the left of~\eqref{eq:index-res} gives a coercive form on $\mathcal V$ by~\eqref{eq:weighted-korn} and $\operatorname{Re}(1/s)>0$. Thus the full form is Fredholm of index zero from $\mathcal V$ to $\mathcal V^*$.
More explicitly, if $B_s$ denotes the operator of the form with the Newton term omitted, then
\begin{align*}
 \operatorname{Re}\langle B_su,u\rangle
 &=d[u]+(\operatorname{Re}s)\|u\|_H^2
          +\frac{\operatorname{Re}s}{|s|^2}\|Cu\|_X^2\\
 &\ge \kappa_K\min(1,\operatorname{Re}s)\|u\|_{H^1}^2 .
\end{align*}
The omitted map is $-s^{-1}N$, where $\langle Nu,v\rangle=\int(\Npot Cu)\overline{Cv}$. The two bounded maps $C$ and $C^*$ preserve compactness of the intervening Newton operator from $X$ to $X^*$.

For sufficiently large real $s$ the full form is coercive. To see this, extend $Ru$ by zero, put $\phi=\Npot Cu$ and integrate the Poisson equation on $\R^3$ to obtain
\begin{equation}\label{eq:newton-displacement-bound}
 \frac{\|\nabla\phi\|_{L^2(\R^3)}^2}{4\pi}
 =\int Cu\,\bar\phi=\int Ru\cdot\nabla\bar\phi
 \le\|R\|_\infty^{1/2}\|u\|_H\|\nabla\phi\|_{L^2(\R^3)}\,.
\end{equation}
Here $Ru\in H^1_0(\Omega)$, so its zero extension has divergence $-Cu$ extended by zero, with no boundary measure. The Newton potential belongs to $H^2_{\rm loc}$ by interior elliptic regularity. At infinity, $\phi=O(|x|^{-1})$ and $\nabla\phi=O(|x|^{-2})$, so the outer flux on $\partial B_L$ has absolute value bounded by $C L^2L^{-1}L^{-2}=C/L$. Dividing~\eqref{eq:newton-displacement-bound} by $\|\nabla\phi\|_2$ if this is nonzero gives
\[
 \langle Nu,u\rangle=\frac{\|\nabla\phi\|_2^2}{4\pi}
 \le 4\pi\|R\|_\infty\|u\|_H^2 ,
\]
also valid if the gradient vanishes. Both gradient norms here are over $\mathbb R^3$.

In particular, for real $s>0$,
\[
 \operatorname{Re}\langle(B_s-s^{-1}N)u,u\rangle
 \ge d[u]+\left(s-\frac{4\pi\|R\|_\infty}{s}\right)\|u\|_H^2
             +s^{-1}\|Cu\|_X^2 .
\]
The coefficient of $\|u\|_H^2$ is at least $s/2$ for $s^2\ge 8\pi\|R\|_\infty$. For complex $s$ in the open right half-plane the full operator factors as $B_s(I-s^{-1}B_s^{-1}N)$. The inverse $B_s^{-1}$ depends holomorphically on $s$ by local Neumann series, and $B_s^{-1}N$ is compact.
Set $K(s)=s^{-1}B_s^{-1}N$ on $\mathcal V$. We give the local reduction
behind the analytic Fredholm theorem~\cite[preprint, Theorem 3.3]{ghn}.
Near any $s_0$ choose a constant finite-rank product
$L_1L_2$ through $\mathbb C^k$ with $\|K(s_0)-L_1L_2\|<1/2$,
by projecting the relatively compact image of the unit ball onto a finite-dimensional
subspace. On a small disk, $E=I-K(s)+L_1L_2$ is invertible. Put
$D=I_k-L_2E^{-1}L_1$. Where $\det D\ne0$,
\[
 (I-K(s))^{-1}
   =E^{-1}+E^{-1}L_1D^{-1}L_2E^{-1}.
\]
Conversely a nonzero $h\in\ker D$ gives the nonzero kernel vector
$E^{-1}L_1h$ of $I-K(s)$. The determinant is nontrivial on every
such disk. Start at a regular large positive $s$ and proceed to the
given disk along a finite chain of overlapping disks. In each overlap there is a regular point,
since the preceding determinant has only isolated zeros.
The adjugate formula gives poles of finite order, and each negative
Laurent coefficient is a finite sum of operators factoring through
$\mathbb C^k$.
Multiplication by the holomorphic factor $B_s^{-1}$ thus gives the meromorphic family~$\mathcal R_s=(B_s-s^{-1}N)^{-1}=(I-s^{-1}B_s^{-1}N)^{-1}B_s^{-1}$ with finite-rank principal parts. At a regular point, set $\Gamma_s(f,g)=\iota_R g-s^{-1}C^*L_0f$. Then
\[
 (s-A_E)^{-1}(f,g)
 =\big(s^{-1}f+s^{-1}C\mathcal R_s\Gamma_s(f,g),\,
                \mathcal R_s\Gamma_s(f,g)\big) .
\]
Here $\Gamma_s:\mathcal E\to\mathcal V^*$ is bounded and holomorphic. Each negative Laurent coefficient on the right is a finite sum of compositions containing a negative Laurent coefficient of $\mathcal R_s$, hence has finite rank. At each point of noninvertibility $s_0$, a nonzero homogeneous solution gives an eigenvector. The singularity of $(s-A_E)^{-1}$ is a pole, since on that eigenvector the resolvent acts by multiplication by $(s-s_0)^{-1}$. Its Riesz projection has finite rank. On the finite-dimensional range, Lemma~\ref{lem:signature} excludes all nontrivial Jordan blocks. Thus each such eigenvalue is real, positive, and semisimple.

\emph{The real parameter.}
For $s>0$ the preceding reduction applies by Lemma~\ref{lem:B3-viscous}.
Since~$R$ has zero trace, $\int r^2C\eta=2(J_{\rm t}\eta,q_{\rm rot})_H$. Thus
\[
 4\omega^2\|\Pi J_{\rm t}\eta\|_H^2
   =\frac{\omega^2}{I_0}\left|\int_\Omega r^2 C\eta\,dx\right|^2.
\]
This is the correction in~$Q_J$. The multipliers~$s/(s+t)$ for~$t\ge0$ are nondecreasing in~$s$, bounded by one and converge to~$\mathbf1_{\{0\}}(t)$ as~$s\downarrow0$. Hence~$s(s+D_{\rm t})^{-1}\ge\Pi$ and converges strongly to~$\Pi$ by spectral dominated convergence. Consequently
\begin{equation}\label{eq:index-limit}
 \mathcal K_s[\eta]\ge Q_J[C\eta]+s\,d[\eta]+s^2\|\eta\|_H^2,\qquad
 \lim_{s\downarrow0}\mathcal K_s[\eta]=Q_J[C\eta] .
\end{equation}

\emph{Counting the crossings.}
By Lemma~\ref{lem:physical-dense-range}, $C(V_{\rm m})$ is dense in~$X_0$. Put~$m=n^-(Q_J|_{X_0})$. By~\eqref{eq:index-limit}, $C$ maps any negative subspace of~$\mathcal K_s$ injectively onto a negative subspace of~$Q_J$, so~$n^-(\mathcal K_s)\le m$. Conversely, approximate a basis of a maximal negative space by~$C\eta_i$ with~$\eta_i\in V_{\rm m}$. Negative definiteness of the Gram matrix persists under this approximation and then, by polarization of the limit, for~$(\mathcal K_s(\eta_i,\eta_j))$ at small~$s>0$. Thus the initial index is~$m$. For~$s^2>4\pi\|R\|_\infty$, positivity follows from~\eqref{eq:newton-displacement-bound}.

The forms are norm-continuous on~$V_{\rm m}$ for~$s>0$, since~$t/(s+t)^2\le1/(4s)$. At~$s_0>0$ the~$H^1$ representative is coercive up to the compact Newton term. Its negative, zero and positive spaces~$V_-,V_0,V_+$ therefore have~$n_0=\dim V_-<\infty$, $k_0=\dim V_0<\infty$ and a spectral gap off~$V_0$. The signs on~$V_\pm$ persist near~$s_0$. Moreover, for~$s>s_0$,
\begin{equation*}
 \mathcal K_s[\eta]-\mathcal K_{s_0}[\eta]
 \ge(s^2-s_0^2)\|\eta\|_H^2
\end{equation*}
by monotonicity of the multiplier, with the reverse inequality for
$s<s_0$. Since $R>0$ in $\Omega$, the mass norm is strictly positive
on every nonzero vector. Thus just to the right $V_0\oplus V_+$
is positive of codimension $n_0$, and $V_-$ remains negative of
dimension $n_0$. Just to the left $V_-\oplus V_0$ is negative of
dimension $n_0+k_0$, and $V_+$ remains positive of codimension
$n_0+k_0$. A negative space projects injectively onto the orthogonal
complement of any positive space. This gives the respective indices
$n_0$ and $n_0+k_0$.

The index drops by the nullity at each root. Since the total drop is at most~$m$, there are at most~$m$ roots, even near zero. The index is locally constant elsewhere, so the nullities sum to~$m$. By~\eqref{eq:index-elim} and semisimplicity these are the algebraic multiplicities, proving~\eqref{B2:source-spectrum}.
\end{proof}

Write $m_s=\dim_{\mathbb C}\ker(s-A_E)$ for the rank of the Riesz projection at $s\in\Lambda_+$. Let $P_E$ be the sum of these projections and put
\begin{equation*}
 E_u=\operatorname{Ran}P_E,\qquad A_u=A_E|_{E_u},\qquad
 \lambda_*=\min_{s\in\Lambda_+}s\quad(\Lambda_+\ne\varnothing).
\end{equation*}
For the empty set take $P_E=0$, $E_u=\{0\}$ and interpret inverses on that space accordingly. Write $\pi_\sigma,\pi_u$ for the two coordinate projections. In a further invariant symmetry class, the spectral data refer to the restriction. For example, on a reflection-symmetric star the equatorial reflection projection preserves both generator domains and commutes with the generators by the form identities. It therefore commutes with their resolvents. A full-space count applies there only after identifying the corresponding eigenspaces.

\subsubsection{The link between the two generators}

Combining~\eqref{B1:compatibility} with~\eqref{eq:material-eulerian-form} gives, for all $\varphi\in\mathcal V$,
\begin{equation}\label{B1:form-transfer}
 \langle\mathcal M(\xi,u,v),\varphi\rangle
 =(v+2Bu,\varphi)_H+d(u,\varphi)+\langle L_0 C\xi,C\varphi\rangle .
\end{equation}

\begin{proposition}\label{B1:intertwining}
The map
\[
 T:\mathcal X_g\longrightarrow\mathcal E,
 \qquad T(\xi,u,v)=(C\xi,u)
\]
is bounded into $D(A_E)$ with its graph norm, and
\begin{equation}\label{B1:intertwining-identities}
 A_ETZ=(Cu,v),\qquad TS_g(t)=S_E(t)T.
\end{equation}
On $D(A_g)$, $TA_g=A_ET$.
\end{proposition}
\begin{proof}
Boundedness of $C:H^1\to X$ proves boundedness of $T$.
For every compatible state \eqref{B1:form-transfer} says that the
complete energy-space momentum residual is $-\iota_Rv$. Thus
$TZ\in D(A_E)$, and its stated image has norm bounded by
$C\|Z\|_{\mathcal X_g}$. Along a strong orbit,
$C\xi$ is continuously differentiable in $X$ with derivative $Cu$,
and $u$ is continuously differentiable in $H$ with derivative $v$.
Therefore $TS_g(t)Z$ is a classical energy-space solution with
initial value $TZ$. Uniqueness for the energy semigroup proves
\eqref{B1:intertwining-identities}. The generator identity on its
domain also follows by taking the strong derivative at zero.
\end{proof}

\subsubsection{Right-half-plane resolvents in the strong space}

We extend the boundary estimate to complex spectral parameters.
Let $q\in W^{2,\infty}$ be real, nonnegative, with zero boundary
trace, and let $\operatorname{Re}s>0$. The estimates for
$\Sigma_{s,q}(u)=s\mathbb T(Du)+q\operatorname{div}u\,I$ remain
valid for complex $s$. Besides the domain and the viscosities,
the constants depend on $|s|$, $(\operatorname{Re}s)^{-1}$ and
$\|q\|_{W^{k+1,\infty}}$ at order $k+2$. Indeed the real part of its quadratic
form is
\[
 (\operatorname{Re}s)a_0(u,u)+\int q|\operatorname{div}u|^2.
\]
The localized Korn inequality gives the same G{\aa}rding inequality for the real part.
In the tangential difference-quotient proof take real parts after
testing by $-\delta_{-h}(\chi^2\delta_hu)$, with conjugation of the
test. With $v=\delta_hu$ and the transformed tensor $C$ of~\eqref{eq:flattened-tensor}, the difference between
$\operatorname{Re}\int CDv:D(\chi^2\bar v)$ and
$\operatorname{Re}\int CD(\chi v):D(\chi\bar v)$
is the real part of
\[
 \int \big(CX:\bar Y-CY:\bar X-CY:\bar Y\big),
 \qquad X=\chi Dv,\quad Y=v\otimes\nabla\chi .
\]
Here $C$ denotes the local coefficient tensor, with the tangential translate when required. For a local G{\aa}rding constant $\kappa>0$ the absolute value is at most
\[
 C_0\|v\|_2\|X\|_2+C_0\|v\|_2^2
 \le \tfrac{\kappa}{4}\|X\|_2^2+
     (C_0+C_0^2/\kappa)\|v\|_2^2 .
\]
Since $\|X\|_2^2\le2\|D(\chi v)\|_2^2+2\|Y\|_2^2$, this costs at most half the derivative bound. On the translated patch the $L^2$ norm of $v$ is bounded by that of the corresponding tangential derivative of $u$ on the larger patch. The coefficient commutators and stress terms have exactly the
same norms as in the real proof. The transformed normal matrix has
coercive Hermitian part, since before the coordinate change its
symbol satisfies
\[
 \operatorname{Re}\bigl(A_{s,q}(x,\zeta)b\cdot\bar b\bigr)
 \ge (\operatorname{Re}s)\nu_s|\zeta|^2|b|^2.
\]
For the transformed normal matrix $M=(C_{i3j3})$, the symbol bound at $\zeta=\Lambda_\chi^Te_3$ in~\eqref{eq:flattened-tensor} gives $|Mb|\,|b|\ge\operatorname{Re}(Mb\cdot\bar b)\ge c_s|b|^2$ with $c_s>0$. In particular
\[
 \|M^{-1}\|_\infty\le c_s^{-1},\qquad
 \partial_kM^{-1}=-M^{-1}(\partial_kM)M^{-1}.
\]
Here $\chi$ in the chart notation denotes the change of coordinates. Write the local equation as $-\Div(CDu)=\widetilde f-\Div\widetilde S$. Its normal part is
\begin{align*}
 M_{ij}\partial_{33}u_j
 &=-\widetilde f_i+\partial_\alpha\widetilde S_{i\alpha}
     -(\partial_\alpha C_{i\alpha j\beta})\partial_\beta u_j\\
 &\quad-\sum_{(\alpha,\beta)\ne(3,3)}C_{i\alpha j\beta}\partial_{\alpha\beta}u_j .
\end{align*}
Every second derivative on the right has a tangential index, so the right-hand side belongs to $L^2$ by the difference-quotient bound. For the next order, a tangential derivative $\partial_\tau u$ has body force $\partial_\tau\widetilde f$ and stress $\partial_\tau\widetilde S-(\partial_\tau C)Du$ in the local weak equation. In particular,
\[
 \|(\partial_\tau C)Du\|_{H^1}
 \le C_1\bigl(\|D^2 C\|_\infty\|Du\|_2+\|DC\|_\infty\|Du\|_{H^1}\bigr).
\]
The preceding $H^2$ recovery on nested patches applies to $\partial_\tau u$. If $F_3$ denotes the right-hand side of the normal equation, this gives $\partial_3F_3\in L^2$ and then
$\partial_{333}u=(\partial_3M^{-1})F_3+M^{-1}\partial_3 F_3\in L^2$. Thus, starting from $H^1$,
\begin{equation}\label{B1:complex-recovery}
 \|u\|_{H^{k+2}}
 \le C_s(\|u\|_{H^1}+\|f\|_{H^k}+\|S\|_{H^{k+1}}),
 \qquad k=0,1,
\end{equation}
for body force~$f$ and stress~$S$. Here real parts are used only for estimates. Integration by parts in the original complex identity gives the full complex traction. Equivalently, one recovers both components of the boundary pairing by testing with $\varphi$ and $i\varphi$.
In particular this applies to $q=q_0=RP'(R)$, since
$p_0=P(R)$ and $q_0$ belong to $W^{2,\infty}$ and vanish
on the boundary by Lemma~\ref{packet:pressure}.

\begin{proposition}\label{B2:lift}
The velocity component of every vector in $E_u$ belongs to
$H^3$. The map
\begin{equation}\label{B2:lift-formula}
 \mathscr L e=
 \bigl(\pi_u A_u^{-1}e,\ \pi_u e,\ \pi_u A_u e\bigr)
\end{equation}
is a bounded map $E_u\to D(A_g)\subset\mathcal X_g$ and satisfies
\[
 T\mathscr L=I_{E_u},\qquad A_g\mathscr L=\mathscr L A_u,
 \qquad S_g(t)\mathscr L=\mathscr L e^{tA_u}.
\]
Here $D(A_g)$ carries its graph norm. Both the lifted state
and its image under $A_g$ satisfy the natural traction condition.
\end{proposition}
\begin{proof}
By Theorem~\ref{thm:direct-index}, $E_u$ is the direct sum of the positive eigenspaces. Take $e=(\sigma,u)$ with $A_Ee=se$. By Lemma~\ref{lem:mode-lift}, $\xi=u/s\in H^3$ and $C\xi=\sigma$. Set $v=su$. Testing the energy equation and using~\eqref{B1:form-transfer} gives $\mathcal M(\xi,u,v)=0$. Since $(u,v,sv)=s(\xi,u,v)$ is compatible as well,~\eqref{B1:generator-domain} gives $A_g(\xi,u,v)=s(\xi,u,v)$. This triple is exactly~\eqref{B2:lift-formula}. Linearity gives the identities on $E_u$, finite dimensionality gives boundedness in the graph norm, and uniqueness gives the semigroup formula.
\end{proof}

\begin{proposition}\label{B1:RHP}
In the complex strong space,
\begin{equation}\label{B1:strong-RHP}
 \operatorname{spec}(A_g)\cap\{\operatorname{Re}s>0\}=\Lambda_+.
\end{equation}
In particular, every other point of this open half-plane belongs to the
resolvent set of $A_g$. The resolvent bounds here are pointwise in $s$.
\end{proposition}
\begin{proof}
For~$\operatorname{Re}s>0$ outside~$\Lambda_+$ and~$F=(f,g,h)\in\mathcal X_g$ let~$(\sigma,u)=(s-A_E)^{-1}(Cf,g)$. Then~$s\sigma=C(u+f)$ and
\begin{equation*}
 (su+2Bu,\varphi)_H+a_0(u,\varphi)+\langle L_0\sigma,C\varphi\rangle=(g,\varphi)_H\,.
\end{equation*}
Set $\alpha_s=\operatorname{Re}s>0$. Testing with $u$ and using the constant $\kappa_K$ above yields
\begin{align*}
 \kappa_K\min(1,\alpha_s)\|u\|_{H^1}^2
 &\le\alpha_s\|u\|_H^2+d[u]\\
 &\le\|g\|_H\|u\|_H+\|L_0\|\,\|\sigma\|_X\|Cu\|_X\\
 &\le C(\|g\|_H+\|\sigma\|_X)\|u\|_{H^1}.
\end{align*}
The energy resolvent bounds $\|\sigma\|_X$ by $C_s(\|Cf\|_X+\|g\|_H)$. Dividing when $u\ne0$ gives $\|u\|_{H^1}\le C_s\|F\|_{\mathcal X_g}$, also valid for $u=0$. Multiply the equation by~$s$ and apply~\eqref{eq:material-eulerian-form} to both~$u$ and~$f$. This yields
\begin{equation}\label{B1:resolvent-pencil}
 \langle\mathcal P(s)u,\varphi\rangle
       =\int P_1f:D\bar\varphi+(sg+G_1f,\varphi)_H,
 \quad
 \xi=(u+f)/s,\quad v=su-g,\quad a=sv-h\,.
\end{equation}
By~\eqref{eq:pressure-form-split}, the principal stress is $\Sigma_{s,q_0}(u)$, the stress source is $P_1f\in H^2$, and the body force is
\[
 F_s=R(sg+G_1f+G_1u-s^2u-2sBu)-L_pu .
\]
Initially $F_s\in L^2$ by~\eqref{B1:force-bounds} and $G_1:H^1\to L^2$. Estimate~\eqref{B1:complex-recovery} with $k=0$ gives $u\in H^2$. Then $F_s\in H^1$ by $G_1,L_p:H^2\to H^1$ and $R\in W^{1,\infty}$. Since $\|f\|_{H^3}+\|g\|_{H^2}\le C\|F\|_{\mathcal X_g}$, the estimate with $k=1$ gives $\|u\|_{H^3}\le C_s\|F\|_{\mathcal X_g}$. Thus $\xi\in H^3$, $v\in H^2$, $a\in H$. Since $s\xi=u+f$, $v=su-g$ and the first slots are linear,
\[
 s\langle\mathcal M(\xi,u,v),\varphi\rangle
 =\langle\mathcal P(s)u,\varphi\rangle
   -\int P_1 f:D\bar\varphi-(sg+G_1f,\varphi)_H=0.
\]
Moreover linearity gives the exact second identity
\[
 \mathcal M(u,v,a)
   =s\mathcal M(\xi,u,v)-\mathcal M(f,g,h)=0.
\]
Thus $Z=(\xi,u,v)\in D(A_g)$ and $(s-A_g)Z=F$.
For uniqueness, if $Z\in D(A_g)$ satisfies $(s-A_g)Z=0$, then $(s-A_E)TZ=0$ by Proposition~\ref{B1:intertwining}. Hence $C\xi=u=0$, and $s\xi=u$, $v=su$ then give $\xi=v=0$. The two recoveries and~\eqref{B1:resolvent-pencil} yield $\|Z\|_{\mathcal X_g}\le C_s\|F\|_{\mathcal X_g}$, so the resolvent of~$A_g$ is bounded on~$\mathcal X_g$. Proposition~\ref{B2:lift} supplies the reverse inclusion for every
unstable eigenspace of $A_E$, proving
\eqref{B1:strong-RHP}.
\end{proof}

\subsubsection{The bounded unstable projection}

\begin{proposition}\label{B2:projection}\label{B1:projection}
The operator
\[
 P_g=\mathscr L P_E T
\]
is a bounded commuting projection on $\mathcal X_g$. Its range
$\mathcal U=\mathscr L E_u$ is the full unstable spectral subspace of~$A_g$,
and $A_g|_{\mathcal U}$ is similar to $A_u$, hence semisimple. The remaining spectrum of $A_g$ lies in the closed left half-plane.
In the full real axisymmetric space the unstable dimension is
\begin{equation}\label{B2:dimension}
 m=\sum_{s\in\Lambda_+}m_s
   =\sum_{s\in\Lambda_+}\dim_{\mathbb R}\ker_{\mathbb R}(A_g-s)
   =\dim_{\mathbb C} E_u.
\end{equation}
Under a reflection restriction, the same dimension formula uses only the restricted eigenspaces and their multiplicities.
\end{proposition}
\begin{proof}
If $\Lambda_+$ is empty, both projections vanish by Proposition~\ref{B1:RHP}. Otherwise take a union of disjoint positively oriented small circles in the right half-plane enclosing just~$\Lambda_+$. By Proposition~\ref{B1:RHP} these are common resolvent contours. Write~$P_g$ initially for the contour projection. For $Z\in\mathcal X_g$ and $s$ on these circles, put $Y=(s-A_g)^{-1}Z$. Then $Y\in D(A_g)$, $TY\in D(A_E)$ and
\[
 (s-A_E)TY=sTY-TA_gY=T(s-A_g)Y=TZ .
\]
Applying the energy resolvent and integrating gives
\begin{equation}\label{eq:contour-transfer}
 T(s-A_g)^{-1}=(s-A_E)^{-1}T,\qquad TP_g=P_ET\,.
\end{equation}
On~$\ker T$ we have~$u=0$ and~$C\xi=0$, so compatibility and~\eqref{B1:form-transfer} force~$v=0$. Since $\mathcal M(0,0,0)=0$, Proposition~\ref{B1:domain} gives $\ker T\subset D(A_g)$ and $A_g|_{\ker T}=0$. Thus~$P_g$ vanishes there by the contour integral of~$1/s$. Also, $P_g\mathscr L=\mathscr L$ by the eigenvector calculation. For $Z\in\mathcal X_g$ put $Z_*=P_gZ-\mathscr L P_ETZ$. Equations~\eqref{eq:contour-transfer} and $T\mathscr L=I_{E_u}$ imply $TZ_*=0$, whereas $P_g\mathscr L=\mathscr L$ gives $P_gZ_*=Z_*$. Since $P_g$ vanishes on $\ker T$, these identities imply $Z_*=0$. Thus $P_g=\mathscr L P_E T$, and $T$ maps $\operatorname{Ran}P_g$ onto~$E_u$ with inverse $\mathscr L$. In particular, the restricted generators are similar. By the Riesz decomposition~\cite[Proposition IV.1.16(iv)]{engel-nagel}, the spectrum of the complementary generator lies in the closed left half-plane. Since the eigenspaces are invariant under conjugation, their complex dimensions equal the real dimensions of their real parts, as in~\eqref{B2:dimension}.

In the full axisymmetric phase space, the closure of the range of~$T$ in the energy norm is
\begin{equation}\label{eq:rangeT}
 \overline{\operatorname{Ran}T}=X_0\times H\,.
\end{equation}
Indeed, smooth compactly supported axisymmetric~$\xi,u$ can be chosen independently. Taking
\[
 v=R^{-1}\Div\big(\mathbb T(Du)-P_1\xi\big)+G_1\xi-2Bu
\]
gives a compatible triple, since the stress has compact support where
$R$ is bounded below and $G_1\xi\in H$. Such velocities are dense by
cutoff, smoothing and axial averaging. Lemma~\ref{lem:physical-dense-range}
gives density of the first components in $X_0$. The reverse inclusion
follows from the zero trace of $R$. Under a reflection restriction
apply the commuting reflection projection to the approximants.
\end{proof}

The linear constraints defining a closed invariant subspace of $\mathcal X_g$ are
\[
 (u,e_z)_H=0,\qquad (\xi,e_z)_H=0,\qquad
 (u,Qy)_H+\omega\int r^2C\xi=0.
\]
We verify invariance first on the full axisymmetric space, before any reflection restriction. Integration by parts gives $\int zCu=(u,e_z)_H$. Since $Ce_z=-\partial_zR$ with no surface measure, differentiating~\eqref{eq:equilibrium} in $z$ gives $L_0Ce_z=-\partial_z(w-\Npot R)=0$. The two rigid tests $e_z,Qy$ have zero strain and $CQy=0$. Thus
\begin{equation*}
 \tfrac{d}{dt}(u,e_z)_H=0,\qquad
 \tfrac{d}{dt}(u,Qy)_H=-2(Bu,Qy)_H=-\omega\int r^2Cu .
\end{equation*}
The first moment satisfies $\frac{d}{dt}(\xi,e_z)_H=(u,e_z)_H$. In the reflection-equivariant subspace both axial quantities vanish by parity. These identities extend the conservation laws for the linearized equation in~\cite[Proposition 3.2]{source} to the full range~\eqref{eq:eos}. For any conserved linear functional $\ell$ we have $\ell A_g=0$ on $D(A_g)$. On $\ker(A_g-s)^k$ with $s\ne0$ put $N_s=A_g-sI$. The identity
\[
 A_g\,\frac1s\sum_{j=0}^{k-1}(-N_s/s)^j=I-(-N_s/s)^k=I
\]
gives an inverse on this subspace. Hence $\ell$ vanishes there. The axial first moment composed with $A_g$ equals the axial momentum, so the same argument gives vanishing of the first moment. Hence both~$P_g$ and~$I-P_g$ preserve the constrained subspace. The density perturbation automatically has zero mass since~$C\xi$ is the divergence of a field extended by zero.

\subsubsection{Stationary relabelings and normalization of the displacement}

\begin{proposition}\label{B1:labels}
The exact kernel of the physical linear map is
\begin{equation}\label{B1:label-kernel}
 \ker T=\{(\xi,0,0):\xi\in H^3,\ \operatorname{div}(R\xi)=0\}.
\end{equation}
Every vector in this space belongs to~$D(A_g)$ and is annihilated by~$A_g$.
The space is infinite-dimensional after imposing the linear constraints,
including in the reflection-equivariant class for a reflection-symmetric star. A nonzero velocity direction
is never in this kernel.
\end{proposition}
\begin{proof}
If $TZ=0$, then $u=0$ and $C\xi=0$. Equations
\eqref{B1:compatibility} and \eqref{B1:form-transfer} force
$(v,\varphi)_H=0$ for every $\varphi\in H^1$, so $v=0$.
Conversely these conditions imply compatibility. The extra generator
compatibility is $\mathcal M(0,0,0)=0$, and therefore $A_gZ=0$.

For explicit examples take infinitely many independent smooth
axisymmetric scalars $\chi$ supported on an interior annular region
and set $\xi=\chi(r,z)Qx$. Both $R$ and $\chi$ are invariant under
the rotation field $Qx$, and $\operatorname{div}Qx=0$. Hence
$\operatorname{div}(R\xi)=0$. Choosing $\chi$ even in $z$ gives
reflection equivariance. These fields generate mass-preserving
relabelings, since their compactly supported flow $\psi_s$ satisfies
$\frac d{ds}[R(\psi_s)\det D\psi_s]
 =\operatorname{div}(R\xi)(\psi_s)\det D\psi_s=0$.
They meet the center constraint because
$(\xi,e_z)_H=\int zC\xi=0$, and the angular constraint likewise
uses $C\xi=0$. For a meridional example, choose a smooth stream function
$\psi(r,z)$ compactly supported away from the axis and boundary and put
\[
 \xi_r=-\frac{\partial_z\psi}{rR},\qquad
 \xi_z=\frac{\partial_r\psi}{rR},\qquad \xi_\theta=0.
\]
Indeed, on this support
\[
 \operatorname{div}(R\xi)=\frac1r\partial_r(rR\xi_r)+\partial_z(R\xi_z)
 =\frac{-\partial_r\partial_z\psi+\partial_z\partial_r\psi}{r}=0 .
\]
Interior positivity and the available $C^3$ regularity
of $R$ give $\xi\in H^3$. Taking $\psi$ odd in $z$ gives reflection
equivariance. Finally, since $T$ retains $u$ as its velocity component,
it distinguishes any nonzero velocity from a stationary relabeling even when $Cu=0$.
\end{proof}

\begin{proposition}\label{B1:past-gauge}
Let $Z(t)=(\xi,u,v)$ be a strong solution of the linearized equations and suppose
$\|Z(t)\|_{\mathcal X_g}\le C e^{\beta t}$ for $t\le0$, with
$\beta>0$. Then
\begin{equation}\label{B1:past-integral}
 \xi(t)=\int_{-\infty}^t u(s)\,ds\quad\hbox{in }H^3,
 \qquad \int_{-\infty}^t\|u(s)\|_{H^3}\,ds<\infty.
\end{equation}
Two such solutions with the same density perturbation and velocity for all~$t\le0$ are identical.
\end{proposition}
\begin{proof}
Apply the fixed-interval integrated bound of
Proposition~\ref{B1:evolution} on consecutive intervals of length
$T_0$. Cauchy--Schwarz bounds each $L^1H^3$ velocity norm by a
constant times the $\mathcal X_g$ norm at the left endpoint. In detail, with $I_j=[t-(j+1)T_0,t-jT_0]$ and the path constant $C_0$ from that proposition,
\begin{align*}
 \sum_{j\ge0}\int_{I_j}\|u(s)\|_{H^3}\,ds
 &\le C_0\sqrt{T_0}\sum_{j\ge0}\|Z(t-(j+1)T_0)\|_{\mathcal X_g}\\
 &\le CC_0\sqrt{T_0}\,e^{\beta t}
             \frac{e^{-\beta T_0}}{1-e^{-\beta T_0}} .
\end{align*}
Integrating~$\xi_t=u$ from a finite initial time and using~$\xi(t)\to0$ in~$H^3$ as~$t\to-\infty$ proves~\eqref{B1:past-integral}.
If two such solutions have the same density perturbation and velocity, the difference of their displacements is constant and tends to zero as~$t\to-\infty$. Hence their displacements coincide, as do their accelerations. This normalization eliminates stationary relabelings. The strong quotient norm remains distinct from the energy norm.
\end{proof}

\begin{remark}
The form argument gives analyticity in the energy space. Intertwining
controls $TS_g(t)Z$ in the energy norm. The sequence in
Proposition~\ref{prop:no-inverse} has vanishing energy norm and unit
distance from the subspace~$\ker T$ in the strong norm.
In Sect.~\ref{sec:B1-analytic},
we identify a sectorial block generator in the strong chart and prove
that $S_g$ is analytic. We also bound its growth on the complement of
the unstable space in the strong norm.
\end{remark}
\subsection{Analyticity and growth on the complementary subspace}
\label{sec:B1-analytic}

We prove analyticity directly in the strong coordinates of Sect.~\ref{sec:B1-strong}. This gives a growth estimate on the complement of the unstable space in the norm used for the nonlinear evolution. We use the weighted bounds in~\eqref{eq:eos} through the third derivative near vacuum. We may impose reflection symmetry in addition to axisymmetry and use sesquilinear pairings in the complex spaces.

\subsubsection{The mechanical force in the weighted space}

Write $w=h(R)$ and $C\xi=-\operatorname{div}(R\xi)$ as before.
Define the mechanical operator $\mathcal Q$ on $H^2$ by
\begin{align}\label{B1a:Q-formula}
 \mathcal Q\xi={}&-P'(R)\nabla\operatorname{div}\xi
       -\nabla(P'(R))\operatorname{div}\xi
       -D^2w\,\xi-(D\xi)^TDw-\nabla\Npot(C\xi).
\end{align}
This operator is distinct from the axial rotation matrix $Q$.

\begin{lemma}\label{B1a:mechanical}
The operator $\mathcal Q:H^2\to L^2$ is bounded. Through the embedding $L^2\hookrightarrow H$, it represents
the complete mechanical form in the sense that
\begin{equation}\label{B1a:Q-represents}
 (\mathcal Q\xi,\varphi)_H
 =\langle L_0C\xi,C\varphi\rangle
 =-\int P_1\xi:D\bar\varphi-(G_1\xi,\varphi)_H,
 \qquad \varphi\in H^1.
\end{equation}
\end{lemma}
\begin{proof}
Differentiate~$h'(R)C\xi-\Npot(C\xi)$ using~$h'(R)C\xi=-P'(R)\operatorname{div}\xi-Dw\cdot\xi$ to obtain~\eqref{B1a:Q-formula}. Since~$w\in C^{3,\beta}$ and~$RP''(R)/P'(R)$ is bounded by the vacuum asymptotics and positivity away from vacuum, $P'(R)\in W^{1,\infty}$ by
\begin{equation}\label{B1a:Pprime-gradient}
 \nabla(P'(R))=\frac{RP''(R)}{P'(R)}Dw.
\end{equation}
Also~$R\in W^{1,\infty}$ gives~$C:H^1\to L^2$. The Newton kernel and its gradient are integrable on the ball of radius~$\operatorname{diam}\Omega$, so Young's inequality gives~$\Npot:L^2(\Omega)\to H^1(\Omega)$. Thus the scalar potential is bounded in~$H^1$ by~$C\|\xi\|_{H^2}$ and its gradient in~\eqref{B1a:Q-formula} belongs to~$L^2$. Integrate against~$R\varphi\in H^1_0$ by the zero trace of~$R$, then use the material form identity to obtain~\eqref{B1a:Q-represents}.
\end{proof}

\subsubsection{The viscous operator and its shifted inverse}

Let $D$ be the nonnegative self-adjoint operator on $H$ associated
with the constant viscous form $a_0$ on $\mathcal V=H^1$, so that
\begin{equation}\label{B1a:viscous-domain}
 D(D)=\{b\in H^1:\exists f\in H,
             \ a_0(b,\varphi)=(f,\varphi)_H\ \forall\varphi\in H^1\},
 \qquad Db=f.
\end{equation}
In this subsection $Db$ denotes the viscous operator applied to $b$, while $D\varphi$ in a stress integral still denotes the Jacobian matrix. The form incorporates the natural traction condition. By the dense embeddings of the weighted Hilbert triple and the weighted Korn inequality, the form~$a_0+(\cdot,\cdot)_H$ is closed and its norm is equivalent to the~$H^1$ norm. Equivalently, the Lax--Milgram theorem gives the resolvents at positive shifts. Their symmetry and positivity yield the same nonnegative self-adjoint operator. Set
\[
 D_B=D+2B,\quad D(D_B)=D(D),\quad L=(c+D_B)^{-1},\quad c>0.
\]
Coercivity of the real part at this fixed $c$ gives $L$ directly.

\begin{lemma}\label{B1a:viscous-bounds}
There are bounds
\begin{align}\label{B1a:D-recovery}
 \|b\|_{H^2}&\le C(\|Db\|_H+\|b\|_H),&& b\in D(D),\notag\\
 \|b\|_{H^1}^2&\le C(\|Db\|_H\|b\|_H+\|b\|_H^2),&& b\in D(D),\\
 \|Lf\|_{H^2}&\le C\|f\|_H,
 &\quad \|Lf\|_{H^3}&\le C\|f\|_{H^1}.\label{B1a:L-recovery}
\end{align}
The operator $K=L\mathcal Q$, initially defined using
$\mathcal Q:H^2\to H$, is bounded from $H^3$ to $H^3$.
Consequently $\mathcal QL:H\to H$ and
$\mathcal QK+c\mathcal Q:H^3\to H$ are bounded.
\end{lemma}
\begin{proof}
By~\eqref{B1a:viscous-domain}, $a_0(b,b)=(Db,b)_H$ and the body force is~$RDb\in L^2$. Thus weighted Korn and~\eqref{eq:constant-traction} give~\eqref{B1a:D-recovery} and zero natural traction in~$H^{1/2}$.

For~$b=Lf$, coercivity gives~$\|b\|_{H^1}\le C\|f\|_H$. The unshifted body force~$R[f-(cI+2B)b]$ lies in~$L^2$ for~$f\in H$ and in~$H^1$ for~$f\in H^1$, since~$R\in W^{1,\infty}$. The two traction estimates yield~\eqref{B1a:L-recovery}.

For~$b=K\xi$ use~\eqref{B1a:Q-represents} in stress form. The stress~$-P_1\xi\in H^2$ and body force~$-R[G_1\xi+(cI+2B)b]\in H^1$ have combined norm bounded by~$C(\|\xi\|_{H^3}+\|b\|_{H^1})\le C'\|\xi\|_{H^3}$ by coercivity and~$\mathcal Q:H^2\to H$. Traction recovery gives~$K:H^3\to H^3$. The remaining bounds follow by composition.
\end{proof}

\subsubsection{The generator in free coordinates}

Let $\mathcal H_g=H^3\times H$. In this subsection $\mathcal J$
denotes the linear isomorphism of Proposition~\ref{B1:chart},
\[
 \mathcal J:\mathcal X_g\longrightarrow\mathcal H_g,\qquad
 \mathcal J(\xi,u,v)=(\xi,W),\qquad W=cu-v .
\]
The solution operator on triples is $S_g(t)$. In the free coordinates
$(\xi,W)$ the semigroup is $\mathcal J S_g(t)\mathcal J^{-1}$,
whose generator acts on $\mathcal J D(A_g)$.
For every graph state,~\eqref{B1a:Q-represents} gives $a_0(u,\varphi)=-(v+2Bu+\mathcal Q\xi,\varphi)_H$ for all $\varphi\in\mathcal V$. Since $v+2Bu+\mathcal Q\xi\in H$, definition~\eqref{B1a:viscous-domain} implies $u\in D(D)$ and
\begin{equation}\label{B1a:represented-momentum}
 v+D_Bu+\mathcal Q\xi=0.
\end{equation}
Solving the chart equation gives
\begin{equation}\label{B1a:chart-formula}
 u=LW-K\xi.
\end{equation}

\begin{proposition}\label{B1a:block}
The conjugated generator $\mathbb G=\mathcal J A_g\mathcal J^{-1}$
has domain and action
\begin{align}\label{B1a:block-domain}
 D(\mathbb G)&=H^3\times D(D),\notag\\
 \mathbb G\binom{\xi}{W}
 &=\begin{pmatrix}
       -K&L\\
       -(\mathcal QK+c\mathcal Q)&-D_B+\mathcal QL
    \end{pmatrix}\binom{\xi}{W}.
\end{align}
On $D(D)$, the upper-right block $L$ maps into $H^3$.
\end{proposition}
\begin{proof}
Every graph state has~$u\in D(D)$. For~$Z\in D(A_g)$, derivative compatibility gives~$v\in D(D)$ with~$D_Bv=-a-\mathcal Q u$, hence~$W=cu-v\in D(D)$. Conversely, given~$\xi\in H^3$ and~$W\in D(D)\subset H^2$, \eqref{B1a:chart-formula} and Lemma~\ref{B1a:viscous-bounds} give~$u\in H^3$. Now~$v=cu-W\in D(D)\subset H^2$ and~$a=-D_Bv-\mathcal Q u\in H$ supplies derivative compatibility. Proposition~\ref{B1:domain} proves the reverse inclusion in~\eqref{B1a:block-domain}.

Since~$(c+D_B)u=W-\mathcal Q\xi$, we have~$\xi_t=u$ and
\begin{equation*}
 W_t=(c+D_B)(cu-W)+\mathcal Q u=-D_BW-c\mathcal Q\xi+\mathcal Q u\,.
\end{equation*}
Substituting~\eqref{B1a:chart-formula} gives the stated blocks.
\end{proof}

\subsubsection{A sectorial resolvent bound}

\begin{theorem}\label{B1a:analytic}
The semigroup~$S_g$ on~$\mathcal X_g$ is analytic. More explicitly, for each
$0<\vartheta<\pi/2$ there are $R_\vartheta,C_\vartheta<\infty$
such that
\begin{equation}\label{B1a:sector-resolvent}
 |s|\ge R_\vartheta,\quad |\arg s|\le\pi-\vartheta
 \quad\Longrightarrow\quad
 s\in\rho(\mathbb G),\qquad
 \|(s-\mathbb G)^{-1}\|_{\mathcal L(\mathcal H_g)}
                                      \le C_\vartheta/|s|.
\end{equation}
The same estimate holds in the equivalent compatible graph norm.
\end{theorem}
\begin{proof}
In the stated sector~$|s+d|\ge\sin(\vartheta/2)(|s|+d)$ for~$d\ge0$. Thus the spectral theorem for~$D$ bounds both~$s(s+D)^{-1}$ and~$D(s+D)^{-1}$ by~$C_\vartheta$. Since~$\|2B(s+D)^{-1}\|<1/2$ for large~$|s|$, right multiplication of~$(s+D)^{-1}$ by~$(I+2B(s+D)^{-1})^{-1}$ gives
\begin{equation}\label{B1a:DB-sector}
 \|(s+D_B)^{-1}\|\le C_\vartheta/|s|,
 \qquad \|D(s+D_B)^{-1}\|\le C_\vartheta.
\end{equation}
Applying~\eqref{B1a:D-recovery} to~$b=(s+D_B)^{-1}f$ and using~\eqref{B1a:DB-sector} yields
\begin{equation}\label{B1a:half-order}
 \|(s+D_B)^{-1}f\|_{H^1}
                    \le C_\vartheta |s|^{-1/2}\|f\|_H,
 \qquad |s|\ge\max(1,R_\vartheta).
\end{equation}

To eliminate~$LW$ in~\eqref{B1a:block-domain}, observe that~\eqref{B1a:L-recovery} bounds~$L^2=L\circ L$ from~$H$ to~$H^3$. Hence~$\mathcal S_0(\xi,W)=(\eta,W)=(\xi+L^2W,W)$ is a bounded isomorphism preserving the domain in both directions. Since~$L^2D_BW=LW-cL^2W$ on~$D(D)$, setting~$F=\mathcal Q(LW-K\xi)-c\mathcal Q\xi$ gives
\begin{align}
 \eta_t&=LW-K\xi-L^2D_BW+L^2F=-K\xi+cL^2W+L^2F\,,\notag\\
 W_t&=-DW-2BW+F,\qquad \xi=\eta-L^2W\,.\label{eq:shear}
\end{align}
Lemmas~\ref{B1a:mechanical} and~\ref{B1a:viscous-bounds} bound~$F$ in~$H$ by~$C(\|\eta\|_{H^3}+\|W\|_H)$. Thus~$\mathcal S_0\mathbb G\mathcal S_0^{-1}=G_0+E$ with~$G_0=\operatorname{diag}(0,-D)$ and~$E$ bounded on~$\mathcal H_g$. Factoring~$s-G_0-E=(I-ER_0(s))(s-G_0)$ with~$R_0(s)=(s-G_0)^{-1}$ gives, for large~$|s|$,
\begin{equation}\label{eq:bounded-neumann}
 \|ER_0(s)\|\le C_\vartheta\|E\|/|s|<1/2,\qquad
 (s-\mathbb G)^{-1}=\mathcal S_0^{-1}R_0(s)\sum_{j\ge0}(ER_0(s))^j\mathcal S_0
\end{equation}
and hence the asserted bound in both equivalent norms. In particular,
the upper-right entry of $\mathcal S_0$ acts by successive applications
of $L:H\to H^2\hookrightarrow H^1$ and $L:H^1\to H^3$.

For analyticity, the spectral theorem gives the holomorphic contraction~$U_0(z)=\operatorname{diag}(I,e^{-zD})$ for~$\operatorname{Re}z>0$. Iterate
\begin{equation*}
 U_{n+1}(z)=z\int_0^1 U_0((1-r)z)E U_n(rz)\,dr\,.
\end{equation*}
For $0<r<1$ the integrands are holomorphic in $z$. Inductively
$\|U_n(rz)\|\le(r|z|\|E\|)^n/n!$, so integration in $r$ gives
$\|U_{n+1}(z)\|\le(|z|\|E\|)^{n+1}/(n+1)!$. The bounds are
locally uniform and justify integration of the holomorphic
operator families and summation in operator norm. At zero $U_0$
converges strongly to $I$ by dominated convergence in the spectral
measure of $D$, and the tail is bounded by $e^{|z|\|E\|}-1$.
On the positive real axis variation of constants identifies the
sum with the semigroup of $G_0+E$. The semigroup law extends by
holomorphy in each variable. Conjugating back by
$\mathcal S_0\mathcal J$ proves the assertion.
\end{proof}

\subsubsection{Growth on the complementary space}

Analyticity converts the spectral bound on the complementary subspace into a growth estimate in the strong norm.

Let $P_g$ be the full unstable Riesz projection identified in
Proposition~\ref{B1:projection}.

\begin{corollary}\label{B1a:CS-growth}
For every $\varepsilon>0$ there is $C_\varepsilon<\infty$ such that
\begin{equation}\label{B1a:CS-bound}
 \|S_g(t)(I-P_g)\|_{\mathcal L(\mathcal X_g)}
                         \le C_\varepsilon e^{\varepsilon t},
 \qquad t\ge0.
\end{equation}
Moreover $S_g(t)P_g=\mathscr L e^{tA_u}P_ET$.
In the one-mode case this is $e^{\lambda t}P_g$.
The bound in~\eqref{B1a:CS-bound} allows subexponential growth
on the complement, since $C_\varepsilon$ may grow as
$\varepsilon\downarrow0$.
\end{corollary}
\begin{proof}
By Proposition~\ref{B2:projection}, $\ker P_g$ reduces~$S_g$, and the part of~$A_g$ there has spectral bound at most zero. The restriction is analytic by Theorem~\ref{B1a:analytic}, since commutation with~$P_g$ extends by holomorphy. Its growth bound therefore equals its spectral bound by~\cite[Corollary IV.3.12(iii)]{engel-nagel}. Composing with~$I-P_g$ and using~\eqref{B1:coarse-growth} on~$[0,1]$ gives~\eqref{B1a:CS-bound}. On the unstable range use~$P_g=\mathscr L P_ET$ and Proposition~\ref{B2:lift}.
\end{proof}

\begin{corollary}\label{B1a:linear-ancient}
Every strong solution of the linearized equations satisfying
$\|Z(t)\|_{\mathcal X_g}\le C e^{\beta t}$ for $t\le0$ and some
$\beta>0$ has the form $Z(t)=\mathscr L e^{tA_u}e$ for some $e\in E_u$.
If $E_u$ is a simple real eigenline, this is $a e^{\lambda t}Z_1$,
where $Z_1$ is any fixed nonzero lifted eigenvector.
\end{corollary}
\begin{proof}
Fix~$t\le0$ and~$0<\varepsilon<\beta$. For~$\tau>0$,
\begin{equation*}
 \|(I-P_g)Z(t)\|_{\mathcal X_g}
 =\|S_g(\tau)(I-P_g)Z(t-\tau)\|_{\mathcal X_g}
 \le C_\varepsilon C e^{\beta t-(\beta-\varepsilon)\tau}\,.
\end{equation*}
Letting~$\tau\to\infty$ puts every~$Z(t)$ in the unstable range. Inverting~$TZ(0)=e^{-tA_u}TZ(t)$ on~$E_u$ gives~$Z(t)=\mathscr L e^{tA_u}TZ(0)$.
\end{proof}

\begin{remark}
When $\Lambda_+\ne\varnothing$, the unstable spectrum is separated
from the remaining spectrum by a gap. In the compatible chart we
combine~\eqref{B1a:CS-bound} with the $C^1$ solution map to
construct the unstable manifold at a prescribed positive rate of
backward decay. We then impose the constraints and identify
material representatives.
\end{remark}
\subsection{The energy norm and the strong norm}
\label{sec:bridge}

We proved Corollary~\ref{B1a:CS-growth} in the compatibility chart. The following proposition explains why the strong norm is essential. Even after removing the unstable subspace and the stationary relabelings, the strong norm of a compatible state cannot be controlled by the energy norm of its image under $T$.

\subsubsection{A sequence with vanishing energy norm}
Let~$\mathcal X_g$ denote the linear compatible graph and~$\mathcal E=X\times H$ the energy space for the density and velocity. The projection to these physical variables is
\[
 T(\xi,u,v)=(-\operatorname{div}(R\xi),u).
\]
All norms here refer to the same fixed equilibrium. The graph includes
$\xi\in H^3$, $u\in H^2$ and $v\in H$. Its norm is equivalent to
$\|\xi\|_{H^3}+\|u\|_H+\|v\|_H$ on compatible triples.

\begin{proposition}
\label{prop:no-inverse}
There is a sequence $x_n\in\mathcal X_g$ satisfying the linearized mass,
angular momentum, axial momentum and center constraints such that
\[
 \|x_n\|_{\mathcal X_g}\asymp1,\qquad
 0<\|Tx_n\|_{\mathcal E}\longrightarrow0.
\]
The sequence may be chosen in $\ker P_g$ with
$\operatorname{dist}_{\mathcal X_g}(x_n,\ker T)=1$.
Consequently, on the strong center-stable subspace, the ratio
$\|x\|_{\mathcal X_g}/\|Tx\|_{\mathcal E}$ is unbounded among states
with $Tx\ne0$.
\end{proposition}
\begin{proof}
The map~$T$ is compact by~$H^3\Subset H^1$,~\eqref{eq:lift-density-bound} and~$H^2\Subset L^2\hookrightarrow H$. Consider the linear space of triples
\begin{equation*}
 x_\chi=(\chi e_z,0,-\mathcal Q(\chi e_z)),\qquad
 \chi\in C^\infty_c(\Omega)\ \text{axisymmetric}\,.
\end{equation*}
These are compatible by~\eqref{B1a:Q-represents}. The map~$T$ is injective on this space, since~$\partial_z(R\chi)=0$ after zero extension implies that~$R\chi$ is constant along each vertical line and hence is zero by compact support. One may also restrict to odd~$\chi$ under reflection symmetry. Imposing the four linear constraints and~$P_gx_\chi=0$ defines a subspace of codimension at most~$4+m$ in this test space. Let $M$ denote the closed constrained space in $\ker P_g$ and $N=\ker T$. By Proposition~\ref{B1:labels}, the constraint formulas and $P_g=\mathscr L P_ET$ give $N\subset M$. The preceding test space gives infinitely many independent images under $T$ even after imposing the finitely many conditions. Since $N$ is closed, $M=N\oplus(M\cap N^\perp)$, and $T(M)=T(M\cap N^\perp)$. It follows that $M\cap N^\perp$ is infinite-dimensional. Choose an orthonormal sequence $(x_n)$ there in the Hilbert graph norm. In particular, $\operatorname{dist}(x_n,N)=1$. In the graph inner product, for every $y\in\mathcal X_g$,
\[
 \sum_{n\ge1}|(x_n,y)_{\mathcal X_g}|^2\le\|y\|_{\mathcal X_g}^2,
 \qquad (x_n,y)_{\mathcal X_g}\longrightarrow0 .
\]
Every subsequence of $Tx_n$ therefore has a norm-convergent subsequence by compactness, with weak limit zero since $(Tx_n,e)_{\mathcal E}=(x_n,T^*e)_{\mathcal X_g}\to0$ for $e\in\mathcal E$. Thus $\|Tx_n\|_{\mathcal E}\to0$. Orthogonality to the kernel gives $Tx_n\ne0$ for every $n$. Since~$(I-P_g)x_n=x_n$, both assertions follow.
\end{proof}
%============================================================================
\section{The unstable manifold and its physical states}
\label{sec:B2}

Fix the axisymmetric equilibrium, geometry and positive viscosities of Sect.~\ref{sec:setup}.
Here~$\beta$ denotes a rate of decay as~$t\to-\infty$ and is independent of the H\"older exponent of the boundary.
Take~$q=1$ under the base pressure assumptions or~$q\ge2$ under~$\mathsf E_{q+2}$, as in Corollary~\ref{cor:two-norms}. By Theorem~\ref{thm:local} the solution maps into the path space are~$C^q$.

For the manifold construction assume $\Lambda_+\ne\varnothing$ in~\eqref{B2:source-spectrum}. The range~$\mathcal U=\operatorname{Ran}P_g$ of the unstable Riesz projection in the real strong space has dimension~$m$, the total algebraic multiplicity in~\eqref{B2:dimension}. Put~$\lambda_*=\min_{s\in\Lambda_+}\operatorname{Re}s>0$. Propositions~\ref{B2:lift} and~\ref{B2:projection} identify this range, and Lemma~\ref{lem:signature} gives a real eigenbasis. Corollary~\ref{B1a:CS-growth}
supplies the growth estimate on the complementary subspace. The constants may depend on the star, its geometry and pressure bounds, the viscosities, the separation of the unstable spectrum and, where specified, the prescribed decay rate. In particular, the bounds may deteriorate as a positive eigenvalue approaches zero.

We use the physical phase space~$\mathfrak P$, the relabeling group~$\mathcal G_{R,\mathrm{ax}}$, the quotient map~$\pi$, and the neighborhoods~$\mathcal U_\eta$ of Sect.~\ref{sec:physical}. A physical strong solution~$p(t)$ on~$(-\infty,0]$ converges exponentially to the equilibrium as~$t\to-\infty$ with rate~$\beta_0>0$ if, for some~$C>0$ and~$t_0<0$ with $Ce^{\beta_0t_0}$ below the chart radius,
\begin{equation}\label{B1i:physical-rate}
 p(t)\in\mathcal U_{Ce^{\beta_0t}},\qquad t\le t_0.
\end{equation}
We measure the rate using the images~$\mathcal U_\eta$ of compatible balls. For each $t\le t_0$, we may choose a compatible triple in the corresponding ball that projects to $p(t)$, independently of the choices at other times.

Let $T_*>0$ be a common local existence time on a fixed small
compatible chart ball, as in Theorem~\ref{thm:local}.

\subsection{The local graph in compatible coordinates}

Over the reals, denote the linear chart of Proposition~\ref{B1:chart} by
\[
 \mathcal J:\mathcal X_g\longrightarrow\mathcal H_g,\qquad
 \mathcal J(\xi,u,v)=(\xi,cu-v).
\]
Let $F_t^{\rm fr}$ denote the local time map in the free variables
$(Y-\Id,cU-V)$ in $\mathcal H_g$. Throughout this section we use
$x=\mathcal J^{-1}(Y-\Id,cU-V)\in\mathcal X_g$ and
\[
 F_t=\mathcal J^{-1}F_t^{\rm fr}\mathcal J,\qquad
 DF_t(0)=S_g(t)\quad\text{on }\mathcal X_g
\]
by Proposition~\ref{B1:evolution}. In these variables the derivative
of the compatible lift at zero is the inclusion of the linear
compatible graph in $H^3\times H^2\times H$.
Write~$P=P_g$ and~$Q_c=I-P$, where the subscript distinguishes the complementary projection from the skew matrix $Q$ in $B=\omega Q$. Choose a real eigenbasis $e_i^E=(\sigma_i,u_i)$ of $E_u$, with $u_i=p_i+b_i$ in the meridional and toroidal splitting and eigenvalues $\lambda_i$. Take it orthogonal for~\eqref{eq:signature}. Indeed the bracket symmetry gives orthogonality at distinct rates, and~\eqref{eq:positive-type} gives positive definiteness on each eigenspace. Put $e_i=\mathscr L e_i^E$, $D_+=\operatorname{diag}(\lambda_i)$ and $\Lambda=\max\Lambda_+$. Use $\|\cdot\|$ for the norm of $\mathcal X_g$ and $|\cdot|$ for the Euclidean norm in the lifted basis $(e_i)$. We identify vectors of $\mathcal U$ with their coefficient vectors in this basis. In estimates involving $P$, its norm is taken from $\mathcal X_g$ into $\mathcal U$ with this Euclidean norm. The construction uses the~$C^q$ regularity of each short-time map, the uniform local bound on solution paths, uniqueness, and the semigroup identity wherever the maps are defined.

\begin{theorem}[The local unstable manifold in compatible coordinates]\label{B2:manifold}
Under the geometric and pressure assumptions above, suppose that the unstable
spectrum $\Lambda_+$ in~\eqref{B2:source-spectrum} is nonempty.
For each fixed $0<\beta<\lambda_*$ there is a local embedded manifold of class~$C^q$
\[
 W^u_{\rm loc}=\{a+H_u(a):a\in\mathcal U,\ |a|<r\},
 \qquad H_u(a)\in Q_c\mathcal X_g,
 \quad H_u(0)=DH_u(0)=0,
\]
of real dimension $m$ given by \eqref{B2:dimension}. The manifold is locally
invariant. Each point on the manifold sufficiently close to the equilibrium is the value at time zero of a unique strong solution~$x(t)$ on~$(-\infty,0]$ that remains in a fixed small compatible neighborhood and satisfies
\begin{equation}\label{B2:backward-class}
 \sup_{t\le0}e^{-\beta t}\|x(t)\|_{\mathcal X_g}<\infty.
\end{equation}
Conversely, every strong solution on~$(-\infty,0]$ that remains in this neighborhood and satisfies~\eqref{B2:backward-class} lies on the graph. For any two choices of~$\beta\in(0,\lambda_*)$, the graphs coincide near the origin. The construction applies irrespective of scalar or multi-index resonance relations among the unstable eigenvalues.
Local invariance holds along each common local flow segment up to
exit from the chosen larger graph chart.

The compatible lift is~$C^q$ into
$H^3\times H^2\times H$ and projects injectively into the physical
phase space~$\mathfrak P$ of Sect.~\ref{sec:physical}. On the physical image,
$m$ relabeling-invariant velocity observables give $C^q$ coordinates.
Every point has the reference mass and angular momentum, zero axial
momentum, and zero axial first moment. If a physical strong solution~$p$ on~$(-\infty,0]$ satisfies~\eqref{B1i:physical-rate} for some~$\beta_0>0$, then, for some~$t_1<0$, it has a unique material lift on~$(-\infty,t_1]$ whose deformation tends to~$\Id$ in~$H^3$ as~$t\to-\infty$. For every~$0<\beta<\min(\beta_0,\lambda_*)$, there exists~$s_\beta\le t_1$ such that this lift lies on the corresponding graph for all~$t\le s_\beta$. The identification persists on every common local continuation in the graph chart. The choice of~$s_\beta$ may depend on the rate and the constant in the exponential bound. In addition,
Theorem~\ref{B2:physical-noexit} gives one physical neighborhood
in which this characterization holds for all positive exponential rates.
\end{theorem}
\begin{proof}
Fix $0<\varepsilon<\beta<\rho<\lambda_*$ and $0<\tau\le T_*$.
Use the eigenbasis given by Lemma~\ref{lem:signature} and Proposition~\ref{B2:lift}. In its Euclidean norm the backward linear group has norm at most $e^{-\lambda_*t}$ for $t\ge0$. Equivalence of norms in finite dimension gives
\begin{equation}\label{B2:backward-linear}
 \|e^{-tA_u}\|\le M_\rho e^{-\rho t},\qquad t\ge0\,.
\end{equation}
Here~$A_u$ is identified with the restriction of~$A_g$ by the lift. We take $M_\rho$ large enough for the map from $(\mathcal U,|\cdot|)$ into $\mathcal X_g$ and also for the induced norm on $\mathcal U$. Set~$L=DF_\tau(0)$ and~$N=F_\tau-L$, so~$DN(0)=N(0)=0$.
We apply the Perron--Irwin method~\cite[author version, Introduction]{chaperon} to the time-$\tau$ map~$F_\tau$. Put~$L_u=L|_{\mathcal U}$ and~$L_c=L|_{Q_c\mathcal X_g}$. For~$a=Px_0$, we seek the backward orbit in the weighted sequence space
\[
 \mathfrak X_\beta=\{(x_k)_{k\le0}:
        \|x\|_\beta=\sup_{k\le0}e^{-\beta k\tau}\|x_k\|<\infty\}.
\]
Solve~$x_{k+1}-Lx_k=z_k$ in~$\mathfrak X_\beta$ with~$Px_0=a$, where~$\sup_{k<0}e^{-\beta k\tau}\|z_k\|<\infty$. Iterate backward on~$\mathcal U$ and forward from~$-n$ on the complement. For fixed~$k$, \eqref{B1a:CS-bound} gives
\begin{equation*}
 \|L_c^{k+n}Q_cx_{-n}\|\le C_\varepsilon\|Q_c\|
 e^{\varepsilon(k+n)\tau-\beta n\tau}\|x\|_\beta\longrightarrow0\,.
\end{equation*}
For an orbit of~$F_\tau$, we have~$z_j=N(x_j)$ and obtain
\begin{align}
 Px_k&=L_u^k a-\sum_{j=k}^{-1}L_u^{k-1-j}PN(x_j),
                                      \label{B2:LP-u}\\
 Q_cx_k&=\sum_{j=-\infty}^{k-1}L_c^{k-1-j}Q_cN(x_j).
                                      \label{B2:LP-c}
\end{align}
Here~$N(x_j)=O(\|x_j\|)$ as~$j\to-\infty$. For general~$z$ let~$\mathscr A a=(L_u^k a)_{k\le0}$ and~$\mathscr K_u z,\mathscr K_c z$ be the signed sums in~\eqref{B2:LP-u}--\eqref{B2:LP-c} with~$z_j$ replacing~$N(x_j)$. Both sums converge absolutely with the bounds
\begin{align}
 \|\mathscr A\|&\le M_\rho,\notag\\
 \|\mathscr K_u\|&\le
 M_\rho\|P\|\frac{e^{-\rho\tau}}
                        {1-e^{-(\rho-\beta)\tau}},\notag\\
 \|\mathscr K_c\|&\le
 C_\varepsilon\|Q_c\|\frac{e^{-\beta\tau}}
                        {1-e^{-(\beta-\varepsilon)\tau}}.
 \label{B2:geometric-operators}
\end{align}
For the complementary term we use \eqref{B1a:CS-bound} with
a strictly positive exponent $\varepsilon$.
Set $\mathscr K=\mathscr K_u+\mathscr K_c$ and let $C_\beta$
be the sum of the last two bounds. In the unstable sum set~$j=k+n$ and in the complementary sum set~$j=k-1-n$. After weighting, the scalar factors are respectively~$e^{-\rho\tau}e^{-(\rho-\beta)n\tau}$ and~$e^{-\beta\tau}e^{-(\beta-\varepsilon)n\tau}$ for~$n\ge0$, proving~\eqref{B2:geometric-operators}.

On a small open ball in~$\mathfrak X_\beta$ consider
\begin{equation}\label{eq:sequence-inverse}
 \mathscr H(x)=\left(Px_0,(x_{k+1}-F_\tau(x_k))_{k<0}\right)
 \ \in\ \mathcal U\times\mathfrak X_\beta^-\,,
\end{equation}
where the second space uses the same norm over~$k<0$. Only indices $j<0$ occur in the sums defining $\mathscr K$, so its estimates hold on this space as well. The shift has norm at most~$e^{\beta\tau}$. Since $F_\tau(0)=0$ and $DF_\tau$ is bounded near zero, the sequence $(F_\tau(x_k))_{k<0}$ belongs to $\mathfrak X_\beta^-$ for $\|x\|_\beta$ sufficiently small. For~$1\le j\le q$, pointwise substitution of the derivative satisfies
\begin{equation}\label{B2:weighted-Nemytskii}
 e^{-\beta k\tau}\|D^jF_\tau(x_k)[h^1_k,\ldots,h^j_k]\|
 \le C_j e^{(j-1)\beta k\tau}\prod_i\|h^i\|_\beta\,.
\end{equation}
The constants are uniform by continuity at zero. Let~$\mathcal N_j$ denote pointwise substitution of~$D^jF_\tau$ for $0\le j\le q$. Fix $1\le j\le q$. Since~$x_k\to0$ and~$\sup_k\|h_k\|\le\|h\|_\beta$,
\begin{equation*}
 \omega_j(h)=\sup_{k<0,\,0\le t\le1}
 \|D^jF_\tau(x_k+t h_k)-D^jF_\tau(x_k)\|\longrightarrow0
 \quad(\|h\|_\beta\to0)\,.
\end{equation*}
Indeed, continuity at zero controls the tail and only finitely many indices remain. By~\eqref{B2:weighted-Nemytskii} with the derivative difference in place of~$D^jF_\tau$, the corresponding operator difference is bounded by~$\omega_j(h)$ since~$e^{(j-1)\beta k\tau}\le1$. Integrating this difference applied to~$h$ along the segment gives
\begin{equation*}
 \|\mathcal N_{j-1}(x+h)-\mathcal N_{j-1}(x)-\mathcal N_j(x)[h]\|
 \le\omega_j(h)\|h\|_\beta\,.
\end{equation*}
This proves~$\mathscr H\in C^q$.

The linear recurrence solved above gives~$D\mathscr H(0)^{-1}(a,z)=\mathscr A a+\mathscr K z$. Indeed, the unstable sum is empty at zero, and subtraction of successive terms after multiplication of the earlier one by~$L$ leaves precisely~$Pz_k$ and~$Q_cz_k$. Uniqueness follows from the same formulas with~$a=z=0$. The inverse function theorem gives~$x(a)=\mathscr H^{-1}(a,0)$, or equivalently~$x=\mathscr A a+\mathscr T(x)$ with~$\mathscr T(x)=\mathscr K(N(x_j))_{j<0}$. Choose a smaller sequence ball in the uniqueness domain of radius~$r_{\rm seq}$ such that
$\delta=C_\beta\sup_{\|y\|\le r_{\rm seq}}\|DN(y)\|<1/2$.
For $\|x\|_\beta<r_{\rm seq}$,
\[
 \|D\mathscr T(x)h\|_\beta
 \le C_\beta\sup_{k<0}e^{-\beta k\tau}\|DN(x_k)h_k\|
 \le\delta\|h\|_\beta.
\]
Reduce the parameter radius so that $x(a)$ belongs to this ball.
Differentiating $x(a)=\mathscr A a+\mathscr T(x(a))$ gives
$(I-D\mathscr T(x(a)))D_ax(a)=\mathscr A$. Since
$\sum_{\ell\ge0}\|D\mathscr T(x(a))^\ell\|\le(1-\delta)^{-1}$,
we obtain
\begin{align}
 D_ax(a)&=R_a\mathscr A,\qquad R_a=(I-D\mathscr T(x(a)))^{-1}\,,\label{B2:fixed-point-derivative}\\
 \sup_{k\le0}e^{-\beta k\tau}\|D_ax_k(a)\|&\le\|\mathscr A\|/(1-\delta)\,.\label{B2:parameter-bound}
\end{align}
If~$q\ge2$ and~$\|D^2F_\tau\|\le K$, the identity~$R_a-R_b=R_a(D\mathscr T(x(a))-D\mathscr T(x(b)))R_b$ and
\[
 \|D\mathscr T(x(a))-D\mathscr T(x(b))\|
 \le C_\beta K\|x(a)-x(b)\|_\beta
 \le C_\beta K\|\mathscr A\||a-b|/(1-\delta)
\]
give
\begin{equation}\label{B2:fixed-point-C11}
 \|D_ax(a)-D_ax(b)\|_{\mathcal L(\mathcal U,\mathfrak X_\beta)}
 \le (1-\delta)^{-3}\|\mathscr A\|^2 C_\beta K|a-b|\,.
\end{equation}
Since $Dx_k(0)=L_u^k$, we have $x_0(a)=g(a)=a+H_u(a)$ with $DH_u(0)=0$.
Let $\Psi(x)$ denote the compatible triple at free coordinates $\mathcal J x$
given by~\eqref{eq:W-static} at zero source. Evaluation of the $C^q$
path map of Theorem~\ref{thm:local} at time zero gives
$\Psi\in C^q$ with values in $H^3\times H^2\times H$.
Write $\widehat g=\Psi\circ g$. For $q\ge2$ we have
\begin{align*}
 D(\Psi\circ g)(a)-D(\Psi\circ g)(b)
 &=\bigl(D\Psi(g(a))-D\Psi(g(b))\bigr)Dg(a)\\
 &\quad+D\Psi(g(b))\bigl(Dg(a)-Dg(b)\bigr).
\end{align*}
The first term has norm at most $\sup\|D^2\Psi\|\sup\|Dg\|^2|a-b|$
on a smaller ball. For the second use~\eqref{B2:fixed-point-C11}
at index zero. This gives
\begin{equation}\label{B2:material-lift-C11}
 \|D(\Psi\circ g)(a)-D(\Psi\circ g)(b)\|\le C|a-b|\,.
\end{equation}

Consider any backward orbit of~$F_\tau$ with finite weighted norm. This norm may be large. If~$\sup_k\|x_k\|\le r_0$, then $\|N(x_k)\|\le\sup_{\|y\|\le r_0}\|DN(y)\|\|x_k\|$ because $N(0)=0$. Hence the recurrence gives
\begin{equation}\label{eq:weighted-capture}
 \|x\|_\beta\le M_\rho|Px_0|+
 C_\beta\sup_{\|y\|\le r_0}\|DN(y)\|\,\|x\|_\beta\,.
\end{equation}
Choose~$r_0$ inside the local path domain to make the last coefficient smaller than~$1/2$. Independently take~$r>0$ within the inverse theorem's parameter domain, with~$2M_\rho r$ below its uniqueness radius. For~$|Px_0|<r$, absorption gives $\|x\|_\beta\le2M_\rho|Px_0|$, so uniqueness for~\eqref{eq:sequence-inverse} identifies the sequence with~$x(Px_0)$.

By~\eqref{B2:parameter-bound}, $\|x_k(a)\|\le C_\beta'|a|e^{\beta k\tau}$. For $k<0$ define $x(t)=F_{t-k\tau}(x_k(a))$ on $[k\tau,(k+1)\tau]$. By~\eqref{eq:localbound} and equivalence of the chart norms,
\[
 \|x(t)\|\le C\|x_k(a)\|\le CC_\beta'|a|e^{\beta k\tau}
 \le CC_\beta'|a|e^{\beta t}.
\]
The recurrence gives equality of the two traces at each endpoint. Uniqueness of the local flow identifies the concatenated path with every material orbit having the same samples. Reduce~$r$ so that~$CC_\beta'r<r_0$. Consider the neighborhood
\[
 \{x:\|x\|<r_0,\ |Px|<r\}.
\]
The solutions just constructed with~$|a|<r$ remain in the first ball, and those with~$\|P\|CC_\beta'|a|<r$ remain in the intersection. For any solution with finite weighted norm that stays in the first ball and ends in the intersection, sampling at multiples of~$\tau$ gives~\eqref{eq:weighted-capture}. For~$s\le0$, the translated solution on~$t\le0$ satisfies
\[
 \sup_{t\le0}e^{-\beta t}\|x(t+s)\|
 \le e^{\beta s}\sup_{u\le0}e^{-\beta u}\|x(u)\|.
\]
Thus the same argument applies to every time translate of a solution that remains in the intersection. It also applies to any finite forward extension of a solution on the graph as long as it remains in the intersection. Indeed, for any such forward time~$s>0$,
\begin{align*}
 \sup_{t\le0}e^{-\beta t}\|x(t+s)\|
 &=e^{\beta s}\sup_{u\le s} e^{-\beta u}\|x(u)\|\\
 &\le e^{\beta s}\max\left\{\sup_{u\le0} e^{-\beta u}\|x(u)\|,
                                  \sup_{0\le u\le s}\|x(u)\|\right\}<\infty.
\end{align*}
This proves local invariance. If $0<\beta_1<\beta_2<\lambda_*$ and
$x^{(2)}(t;a)$ is the solution constructed with rate $\beta_2$, then
\[
 \sup_{t\le0}e^{-\beta_1t}\|x^{(2)}(t;a)\|
 \le C_{\beta_2}' C|a|
       \sup_{t\le0}e^{(\beta_2-\beta_1)t}
 = C_{\beta_2}' C|a| .
\]
Shrink $|a|$ so that $C_{\beta_2}' C|a|$ is below the first ball radius
for rate $\beta_1$ and $a$ lies in both parameter balls. Uniqueness
at rate $\beta_1$ with the prescribed projection $Px(0)=a$ then gives
$x^{(2)}(t;a)=x^{(1)}(t;a)$ for all $t\le0$, so the two graphs coincide near the origin. The remaining physical assertions follow below from Lemma~\ref{B1i:physical-normalization}, Proposition~\ref{B2:physical} and Theorem~\ref{B2:physical-noexit}, which use only the material conclusions just established.
\end{proof}

\subsection{Normalization of the material lift}

\begin{lemma}\label{B1i:physical-normalization}
Every physical strong solution on~$(-\infty,0]$ satisfying
\eqref{B1i:physical-rate} has, on some interval $(-\infty,t_1]$ with $t_1<0$,
a unique material lift $(Y,U,V)$ satisfying
\begin{equation}\label{B1i:normalized-physical-bound}
 \|Y(t)-\Id\|_{H^3}+\|U(t)\|_{H^2}+\|V(t)\|_H
                         \le C' e^{\beta_0t}.
\end{equation}
The lift belongs to the local strong solution class on each compact time
interval and retains natural traction and the physical-vacuum trace.
It is unique among all material lifts of the same physical solution whose deformations tend to~$\Id$ in~$H^3$ as~$t\to-\infty$.
\end{lemma}
\begin{proof}
Fix $0<\tau\le T_*$ and $t_n=-n\tau$. For every sufficiently large
$n$, choose a compatible triple $Z_n^0=(Y_n^0,U_n^0,V_n^0)$ projecting
to $p(t_n)$ with
$\|Y_n^0-\Id\|_{H^3}+\|cU_n^0-V_n^0\|_H<C e^{-\beta_0n\tau}$,
as permitted by~\eqref{eq:physical-neighborhood}.
By~\eqref{eq:physical-chart-bound}, its graph distance to equilibrium
is at most $C_0 e^{-\beta_0n\tau}$, with $C_0$ independent of $n$.
Evolve it on
$I_n=[t_n,t_{n-1}]$. The uniform local estimate relative to the
equilibrium gives
\begin{equation}\label{B1i:local-piece}
 \sup_{I_n}\bigl(\|Y_n-\Id\|_{H^3}
           +\|U_n\|_{H^2}+\|V_n\|_H\bigr)
                 \le C_1 e^{-\beta_0n\tau}.
\end{equation}
By~\eqref{eq:localbound} we also have
$\|U_n\|_{L^2(I_n;H^3)}+\|V_n\|_{L^2(I_n;H^1)}
\le C_1 e^{-\beta_0n\tau}$ after increasing $C_1$. For sufficiently large $n$, the path bound keeps each piece inside the chart used to define the quotient. Proposition~\ref{prop:physical-topology} identifies its projection with $p$ on $I_n$. Write $Y_n^+$
for its endpoint deformation at $t_{n-1}$. At this endpoint the
transition relabeling is
\[
 \psi_n=(Y_n^+)^{-1}\circ Y_{n-1}^0
              \in\mathcal G_{R,\mathrm{ax}},\qquad
 \|\psi_n-\Id\|_{H^3}\le C_2 e^{-\beta_0(n-1)\tau}.
\]
The group assertion follows from Lemma~\ref{lem:physical-relabel} at the common endpoint. We use the uniform form of its composition bounds. For self-diffeomorphisms~$\chi$ of~$\overline\Omega$ in a small~$H^3$ ball of radius~$r$ about~$\Id$,
\begin{equation}\label{B1i:composition-bound}
 \|f\circ\chi\|_{H^j}\le C_r\|f\|_{H^j},\quad j=1,2,3.
\end{equation}
At order three the terms contain $D^3f\circ\chi$ times bounded
first derivatives, $(D^2f\circ\chi)D^2\chi\,D\chi$ and
$(Df\circ\chi)D^3\chi$. Use $L^6\cdot L^3\subset L^2$ for the
middle term and $L^\infty\cdot L^2\subset L^2$ for the last.
The Jacobian is bounded away from zero uniformly. At order two use
the same $L^6\cdot L^3$ estimate for $(Df\circ\chi)D^2\chi$.
For $\chi^{-1}$ the third derivative formula also uses
$\|D^2\chi\|_4^2$, uniformly bounded on this ball. Composition on $H$
is isometric for relabelings.

To estimate~$\psi_n$, extend~$Y_n^+-\Id$ to a small compactly supported~$H^3$ field~$f$ as in Lemma~\ref{packet:vacuum}. The inverse~$G$ of~$\Id+f$ has the same uniform derivative bounds by those inverse formulas on~$\R^3$. Thus~$G-\Id=-f\circ G$ gives~$\|G-\Id\|_{H^3(\R^3)}\le C\|f\|_{H^3(\R^3)}$. In
\begin{equation*}
 \psi_n-\Id=(G-\Id)\circ Y_{n-1}^0+Y_{n-1}^0-\Id
\end{equation*}
the same composition estimate applies since the outer displacement is global. This proves the transition bound by~\eqref{B1i:local-piece}.

Choose $N\ge2$ so large that the sum of the transition bounds for $n>N$,
multiplied by $C_r$, is less than half the radius of this ball. Put
$\chi_N=\Id$ and recursively
\[
 \chi_n=\psi_n\circ\chi_{n-1},\qquad n>N.
\]
Then
\[
 Y_n^+\circ\chi_n=Y_{n-1}^0\circ\chi_{n-1},\qquad
 \chi_n-\chi_{n-1}=(\psi_n-\Id)\circ\chi_{n-1}.
\]
An induction using \eqref{B1i:composition-bound} keeps every $\chi_n$
in the chosen ball. The increments have summable $H^3$ norms, since
\[
 \sum_{j>n}\|\chi_j-\chi_{j-1}\|_{H^3}
 \le C_r C_2\,\frac{e^{-\beta_0 n\tau}}{1-e^{-\beta_0\tau}} .
\]
Thus $\chi_n$ converges in $H^3$ to
$\chi_\infty$, with
\begin{equation}\label{B1i:transition-tail}
 \|\chi_n-\chi_\infty\|_{H^3}
                        \le C_3e^{-\beta_0n\tau}.
\end{equation}
The strong $H^3$ convergence implies $C^1$ convergence, so the limit
has positive determinant and a uniform inverse-derivative bound.
For each point of $\overline\Omega$, choose its preimages under
$\chi_n$ and pass to a convergent subsequence. Uniform convergence
then gives a preimage under $\chi_\infty$, proving surjectivity.
Injectivity follows from the uniform global bi-Lipschitz bounds
for the near-identity extensions, even on a nonconvex domain.
The mass identity passes to the limit in $C^0$, because $R$ is continuous and $\chi_n\to\chi_\infty$ in $C^1$. Positivity of the determinant implies that $R(\chi_\infty(y))>0$ exactly when $R(y)>0$, so the interior and boundary are each mapped onto themselves. The inverse derivative formulas and the preceding $H^3$ chain-rule estimates give $\chi_\infty^{-1}\in H^3$. Equivariance also passes to the limit. Thus
$\chi_\infty\in\mathcal G_{R,\mathrm{ax}}$. In particular, for $\theta_n=\chi_n\circ\chi_\infty^{-1}$,
\[
 \theta_n-\Id=(\chi_n-\chi_\infty)\circ\chi_\infty^{-1},\qquad
 \|\theta_n-\Id\|_{H^3}\le C e^{-\beta_0n\tau},\qquad
 R(\theta_n)\det D\theta_n=R .
\]
The constants for composition with $\theta_n$ and $\theta_n^{-1}$
are uniform, by applying~\eqref{B1i:composition-bound} separately
to the two factors and their inverses.

On $I_n$, $n\ge N$, set $(\widehat Y,\widehat U,\widehat V)=(Y_n,U_n,V_n)\circ\theta_n$.
For $n>N$ we have $\psi_n\circ\theta_{n-1}=\theta_n$, so Lemma~\ref{lem:physical-relabel} identifies all three endpoint traces, including acceleration in~$H$. The same lemma gives covariance of the equations, traction and pivot derivative on each piece, and the vacuum trace is preserved by the fixed change of labels. After increasing $N$, the estimate below places $\widehat Y$ in the ball of Lemma~\ref{packet:vacuum} on every piece. Every compact interval meets only finitely many pieces. Matching traces exclude jumps in the distributional time derivatives.

By~\eqref{B1i:composition-bound} and the weighted isometry,
\begin{align*}
 \|\widehat Y(t)-\Id\|_{H^3}
 &\le C\|Y_n(t)-\Id\|_{H^3}+\|\theta_n-\Id\|_{H^3},\\
 \|\widehat U(t)\|_{H^2}+\|\widehat V(t)\|_H
 &\le C\|U_n(t)\|_{H^2}+\|V_n(t)\|_H,\\
 \int_{I_n}\bigl(\|\widehat U\|_{H^3}^2+\|\widehat V\|_{H^1}^2\bigr)\,dt
 &\le C\int_{I_n}\bigl(\|U_n\|_{H^3}^2+\|V_n\|_{H^1}^2\bigr)\,dt
 \le C'e^{-2\beta_0n\tau}.
\end{align*}
The last bound uses~\eqref{eq:localbound} on the original pieces. Equations~\eqref{B1i:local-piece}--\eqref{B1i:transition-tail} and~$e^{-\beta_0n\tau}\le e^{\beta_0t}$ on~$I_n$ now give~\eqref{B1i:normalized-physical-bound}.

For two material lifts of the same physical solution, define at each
time $\psi(t)=Y_1(t)^{-1}\circ Y_2(t)$. On every compact time
interval the kinematics give $Y_i\in C^1_tH^2\subset C^1_tC^0$
and $DY_i\in C_tH^2\subset C_tC^0$, with invertible spatial
derivatives. The parameter-dependent inverse function theorem, first
at each interior label, therefore permits the pointwise time chain
rule. Equality of physical velocities gives
\begin{equation*}
 DY_1(t,\psi(t,y))\,\partial_t\psi(t,y)
      =U_2(t,y)-U_1(t,\psi(t,y))=0.
\end{equation*}
Thus $\psi(t)$ is constant on every compact interval in both time
directions, and continuity extends the identity to the boundary.
These constants agree on overlaps. Passing to the limit in~$C^1$ as~$t\to-\infty$ gives~$\Id=\Id\circ\psi$, hence~$\psi=\Id$. Thus the normalized material lift is unique.
\end{proof}

\subsection{Constraints and velocity coordinates}

\begin{proposition}\label{B2:physical}
Every point of the manifold has the reference mass and angular momentum,
zero axial momentum, and zero axial first moment. The local projection
of the manifold to physical density and velocity states is injective.
After shrinking the parameter ball, its image is homeomorphic to the
ball. The $m$ velocity observables form a $C^q$ coordinate system
for the differentiable structure transported from the material graph
to this image.
The characterization of physical solutions in Theorem~\ref{B2:manifold} holds for all sufficiently negative times and on every common local continuation in the graph chart.
\end{proposition}
\begin{proof}
The material mass is fixed. The other conserved momenta are continuous
functions of the strong state. Since solutions on the graph converge to the equilibrium as~$t\to-\infty$, the conserved momenta equal their equilibrium values. In particular,~$\mathcal P_z=0$.
By~\eqref{eq:physical-energy-law}, the axial first moment
$\mathcal Z_z=\int RY_z$ satisfies $\mathcal Z_z'=\mathcal P_z=0$.
Its limit as~$t\to-\infty$ is zero by the choice of origin. Thus every point on the graph satisfies the constraints. Differentiating with respect to the parameter at $a=0$ gives the tangent constraints in every unstable direction. For a tangent displacement and velocity $(\xi,u)$,
\begin{align*}
 0&=D\mathcal P_z(\Id,0)[\xi,u]=(u,e_z)_H,\qquad
 0=D\mathcal Z_z(\Id,0)[\xi,u]=(\xi,e_z)_H,\\
 0&=D\mathcal J(\Id,0)[\xi,u]
    =(u,Qy)_H+2\omega(Q\xi,Qy)_H
    =(u,Qy)_H+\omega\int_\Omega r^2 C\xi .
\end{align*}
For the last equality,
$\int_\Omega r^2 C\xi=\int_\Omega R\nabla(r^2)\cdot\xi=2(Q\xi,Qy)_H$
as $R\xi$ has zero trace.

To prove that velocity tests suffice, take a real
$x=(\sigma,u)\in E_u$ and set $(\sigma(t),u(t))=e^{tA_u}x$. The continuity equation and the momentum equation tested against~$u$ give
\begin{align*}
 \tfrac12\partial_t\langle L_0\sigma,\sigma\rangle&=\langle L_0\sigma,Cu\rangle\,,\\
 \tfrac12\partial_t\|u\|_H^2&=-d[u]-\langle L_0\sigma,Cu\rangle\,.
\end{align*}
Fix $0<\rho<\lambda_*$. By finite dimensionality and the mode regularity in
Proposition~\ref{B2:lift}, \eqref{B2:backward-linear} gives
$\|\sigma(t)\|_X+\|u(t)\|_{H^1}\le C e^{\rho t}\|x\|_{X\times H}$
for $t\le0$. In particular, for every $T>0$,
\[
 \bigl|\langle L_0\sigma(-T),\sigma(-T)\rangle\bigr|
  +\|u(-T)\|_H^2+\int_{-\infty}^{-T} d[u(t)]\,dt
 \le C_\rho e^{-2\rho T}\|x\|_{X\times H}^2 .
\]
Here the Newton form is bounded on $X$, and
$\int_{-\infty}^{-T}e^{2\rho t}\,dt=e^{-2\rho T}/(2\rho)$.
Adding the two differential identities, integrating over $[-T,0]$,
and letting $T\to\infty$ yields
\begin{equation}\label{eq:past-linear-energy}
 \langle L_0\sigma,\sigma\rangle+\|u\|_H^2
 =-2\int_{-\infty}^0d[u(t)]\,dt\le0\,.
\end{equation}
If~$\sigma=0$ then~$u=0$. Hence the density projection $\pi_\sigma:(\sigma,u)\mapsto\sigma$ is injective on~$E_u$. Since $A_u x\in E_u$ and $Cu=\pi_\sigma A_u x$, the relation $Cu=0$ gives $A_u x=0$. The restriction $A_u$ is invertible, so $x=0$. In particular the velocity projection is injective on $E_u$. Since the toroidal component has zero weighted divergence, the meridional component already determines~$x$. Moreover~$d[u]=0$ would imply~$u=\alpha e_z+bQy$ by rigidity and axisymmetry. The axial momentum constraint removes~$\alpha$, and~$C(Qy)=0$. Thus~$d[u]$ is positive definite on the velocity image.

For real compactly supported smooth ambient tests use
\begin{equation}\label{B2:observables}
 \mathcal O_{f,\psi}(Y,U)=\int Rf(Y)+\int RU\cdot\psi(Y),\quad
 D\mathcal O_{f,\psi}(\Id,0)[\xi,u]=\int f C\xi+(u,\psi)_H\,.
\end{equation}
Indeed
$\int R\,Df\cdot\xi=\int f C\xi+\int_{\partial\Omega} f R\xi\cdot n=\int fC\xi$
by the zero trace of $R$, and the derivative of $\psi(Y)$ is multiplied by the zero equilibrium velocity. Changing variables in $\mathcal O_{f,\psi}$ gives
\[
 \int_{Y(\Omega)}\rho(x)
       \bigl(f(x)+(v(x)-Bx)\cdot\psi(x)\bigr)\,dx,
\]
where $v$ is the inertial velocity in rotating components. These observables are invariant under relabeling and descend continuously to the quotient. To see smoothness in the material variables, for $l\ge1$ set
$\xi=(\xi_1,\ldots,\xi_l)$ and let $\xi_{\widehat i}$ omit the $i$th
entry. For increments $(\xi_i,u_i)$ the $l$th differential is
\begin{align*}
 &\int R\,D^lf(Y)[\xi]
   +\int R\,U\cdot D^l\psi(Y)[\xi]
   +\sum_{i=1}^l\int R\,u_i\cdot D^{l-1}\psi(Y)[\xi_{\widehat i}] .
\end{align*}
Its absolute value is bounded by
\[
 C_l(1+\|U\|_H)\prod_{i=1}^l(\|\xi_i\|_{H^3}+\|u_i\|_H),
\]
since $\int R|u_i|\le(\int R)^{1/2}\|u_i\|_H$ and
$\|\xi_i\|_\infty\le C\|\xi_i\|_{H^3}$.
The same estimate one order higher bounds the Taylor remainder
by integration along a segment.

Use the lifted basis $e_i$ fixed above, with velocities $u_i$. Smooth tests separate their span by the velocity injectivity just proved. The map~$\psi\mapsto((u_i,\psi)_H)_i$ is onto. Indeed, a nonzero annihilator would yield a nontrivial linear combination of the~$u_i$ that vanishes distributionally after multiplication by~$R$, contradicting their independence in $H$. Choose~$\psi_j$ giving the coordinate vectors. On physical states put
$\mathcal O=(\mathcal O_{0,\psi_j})_{1\le j\le m}$, and on the
parameter ball set $z=\Theta(a)=\mathcal O(\pi\widehat g(a))$.
Since $D\widehat g(0)e_i$ has velocity $u_i$,
\eqref{B2:observables} gives $D\Theta_j(0)e_i=\delta_{ij}$. Thus
$D\Theta(0)=I$ in this basis. This composite is $C^q$ by the material formula~\eqref{B2:observables}. The inverse function theorem on the graph therefore gives~$C^q$ coordinates. On the image of a smaller ball, $\Theta^{-1}\circ\mathcal O$ is a continuous inverse of $\pi\circ\widehat g$, proving injectivity and the asserted homeomorphism.

Along a graph trajectory we differentiate $U$ in $H$ and $\psi_j(Y)$ in $C^0$ to obtain
\begin{equation}\label{eq:obs-ode}
 z_j'=\int R\big(V\cdot\psi_j(Y)+U\cdot D\psi_j(Y)U\big)=:F_j(z)\,.
\end{equation}
Indeed~$U_t=V\in CH$ and~$Y_t=U\in CH^2$. The expression on the right is smooth on $H^3\times H^2\times H$ by Cauchy--Schwarz and the embedding $H^3\hookrightarrow L^\infty$. Restricting it to the lift in the new coordinates gives~$F\in C^q$ with~$DF(0)=\operatorname{diag}(\lambda_i)$, since~$\delta V_i=\lambda_i u_i$. In fact,
\[
 \partial_{z_i}F_j(0)
 =\int R\,\lambda_i u_i\cdot\psi_j(y)
 =\lambda_i\delta_{ij},
\]
because $U(0)=V(0)=0$ at the equilibrium parameter and
$D\Theta^{-1}(0)=I$. By compactness of the unit sphere and positivity of $d$ on the velocity image, we have~$\|\sum z_i u_i\|_H^2\asymp d[\sum z_i u_i]\asymp |z|^2$. In~$H^2$ we have~$U(z)=\sum z_i u_i+o(|z|)$. Write $\mathcal D(Y,U)$ for~\eqref{eq:physical-dissipation} pulled back using~\eqref{eq:reconstruct}. The skew part $B$ contributes no strain, so $\mathcal D(Y,U)=\int A(DY)DU:DU$. Set $u_z=\sum_i z_i u_i$. Since the coefficient is locally Lipschitz,
$\|A(DY)-A(I)\|_\infty\le C\|Y-\Id\|_{H^3}=O(|z|)$.
By subtraction,
\begin{align*}
 |\mathcal D(Y,U)-d[u_z]|
 &\le \|A(DY)-A(I)\|_\infty\|DU\|_2^2\\
 &\quad+\|A(I)\|\|D(U-u_z)\|_2
                  (\|DU\|_2+\|Du_z\|_2)\\
 &\le O(|z|^3)+o(|z|)\,O(|z|)=o(|z|^2).
\end{align*}
Also $|\|U\|_H-\|u_z\|_H|\le C\|U-u_z\|_{H^2}=o(|z|)$. Thus
\begin{equation}\label{eq:multikinetic}
 \|U(z)\|_H\asymp |z|,\qquad \mathcal D(Y(z),U(z))
 =d\left[\sum z_i u_i\right]+o(|z|^2)\asymp |z|^2\,.
\end{equation}
The constants are uniform in direction for the fixed equilibrium.
The estimate also controls the kinetic energy relative to the best
rigid rotation, $K_{\rm opt}$ in~\eqref{eq:physical-best-kinetic}.
In fact, $Y\mapsto\Pi_{QY}$ is smooth in operator norm near $\Id$
since $\|QY\|_H^2$ stays positive. Thus
\begin{equation}\label{eq:graph-optimized-kinetic}
  2K_{\rm opt}=\|(I-\Pi_{QY})U\|_H^2
    =\|(I-\Pi_{Qy})u_z\|_H^2+o(|z|^2)\asymp |z|^2 .
\end{equation}
If $(I-\Pi_{Qy})u_z=0$, then $Cu_z=0$ since $C(Qy)=0$.
The injectivity proved after~\eqref{eq:past-linear-energy} forces $z=0$.
Compactness of the unit sphere now gives the lower bound.

Infinitesimal relabelings $(\xi,0,0)$ with $C\xi=0$ lie in $\ker T$ and hence in the kernel of the complementary generator by Propositions~\ref{B2:projection} and~\ref{B1:labels}. If a time-independent
admissible relabeling~$\psi$ relates two normalized material solutions on~$(-\infty,0]$, then~$Y(t)\to\Id$ implies~$Y(t)\circ\psi\to\psi$ uniformly.
Since both deformations tend to $\Id$, we have $\psi=\Id$. Thus
the normalization fixes the material labels and retains every physical
velocity direction. The argument uses only the local quotient topology.

Finally, let~$p(t)$ satisfy~\eqref{B1i:physical-rate} with rate~$\beta_0>0$. By Lemma~\ref{B1i:physical-normalization}, its normalized material lift has graph norm~$O(e^{\beta_0t})$ for all sufficiently negative times. Fix~$0<\beta<\min(\beta_0,\lambda_*)$ and choose~$s<0$ so that the lift remains in the corresponding compatible neighborhood for all~$t\le s$. After translating~$s$ to time zero, the lift satisfies~\eqref{B2:backward-class}. By the material part of Theorem~\ref{B2:manifold}, it lies on the graph. The graphs for any two admissible rates coincide near the origin. Uniqueness of physical solutions extends the identification to every common local continuation in the graph chart. The lemma gives uniqueness among lifts whose deformations tend to the identity in~$H^3$ as~$t\to-\infty$. Here the compatible neighborhood may depend on the decay rate. In Theorem~\ref{B2:physical-noexit} we use the velocity coordinates to choose a single physical neighborhood for all positive rates. The choice of~$s$ may still depend on the solution.
\end{proof}
 
\subsection{Projected dynamics and exit times}

The velocity observables are defined on the physical quotient. For
quantitative estimates we also use coordinates on the normalized lift.
For $x=g(a)$ with $\widehat g(a)=(\Id+\xi,U,V)$ put
\begin{equation}\label{eq:lifted-projections}
 \mathbf y_i=\frac{[(C\xi,U),e_i^E]}{h_i},
 \qquad h_i=[e_i^E,e_i^E]>0,\qquad 1\le i\le m .
\end{equation}
Here $C\xi$ is the linear variation of density on the reference domain.
The map $a\mapsto\mathbf y$ is $C^q$ with derivative $I$ at zero
by $T\mathscr L=I$ and bracket orthogonality. Thus $\mathbf y$
gives local coordinates.

We claim that the reduced evolution has the form
\begin{equation}\label{eq:projected-dynamics}
 \dot{\mathbf y}=D_+\mathbf y+N(\mathbf y),\qquad
 N\in C^q,\qquad |N(\mathbf y)|\le C|\mathbf y|^2,\quad
 \|DN(\mathbf y)\|\le C|\mathbf y| .
\end{equation}
Indeed $\xi_t=U$ in $H^2$, $C:H^1\to X$ is bounded, and $U_t=V$ in $H$.
Test~\eqref{eq:quantitative-linear-plus} with $\varphi_i=p_i-b_i$.
By~\eqref{B1:form-transfer},
\begin{align*}
 h_i\dot{\mathbf y}_i
 &=-\langle L_0 CU,\sigma_i\rangle
   -\langle L_0 C\xi,Cp_i\rangle-d(U,\varphi_i)-2(BU,\varphi_i)_H\\
 &\quad-\int H_*(\xi,U):D\varphi_i+(N_g(\xi),\varphi_i)_H .
\end{align*}
Write $U=p+b_{\rm t}$ and $\psi=p-b_{\rm t}$. Then $C\psi=CU$,
$Cp_i=\lambda_i\sigma_i$ and $d(U,\varphi_i)=d(u_i,\psi)$.
The rotation terms satisfy
\[
 (BU,\varphi_i)_H
 =-\omega\big((J_{\rm t}p,b_i)_H+(b_{\rm t},J_{\rm t}p_i)_H\big)
 =(Bu_i,\psi)_H .
\]
Testing the eigenmode equation with $\psi$ gives
\[
 -\langle L_0 CU,\sigma_i\rangle-d(u_i,\psi)-2(Bu_i,\psi)_H
 =\lambda_i(u_i,\psi)_H .
\]
Thus the first line equals $\lambda_i h_i\mathbf y_i$.
This cancellation only uses the weak forms, without a domain
assumption on $(C\xi,U)$. Write
\[
 \mathscr R(\xi,U)[\varphi]=-\int H_*(\xi,U):D\varphi
                             +(N_g(\xi),\varphi)_H .
\]
With $l=\|\xi\|_{H^3}+\|U\|_{H^1}$ we have
\begin{equation}\label{eq:weak-graph-remainder}
 \|\mathscr R\|_{\mathcal V^*}\le C\|\xi\|_{H^3}l,\qquad
 \|D\mathscr R\|_{\mathcal L(H^3\times H^1,\mathcal V^*)}\le Cl .
\end{equation}
In fact~\eqref{eq:two-norms} bounds the second pressure derivative
into $L^2$ even for $q=1$, the gravity map is analytic, and
$A(I+D\xi)-A(I)$ is $O(\|\xi\|_{H^3})$ in $L^\infty$ with bounded
first derivative. Taylor's formula and the product rule
in~\eqref{eq:quantitative-remainders} give both bounds and
$\mathscr R\in C^q$. Composing $N_i=h_i^{-1}\mathscr R[\varphi_i]$
with the $C^q$ lift in $\mathbf y$ proves~\eqref{eq:projected-dynamics}.

We next compare this projection to the graph parameter. Let
$W=cU-V$ and $u_{\rm lin}=K_0(\xi,W)$ as in
Proposition~\ref{B1:chart}. Thus $Tx=(C\xi,u_{\rm lin})$.
For $w=U-u_{\rm lin}$, subtracting the two static equations gives
\[
 a_0(w,\varphi)+((cI+2B)w,\varphi)_H=\mathscr R(\xi,U)[\varphi] .
\]
The form on the left is fixed and coercive by~\eqref{eq:deformed-korn}.
Since $(\xi,U)$ is $O(|a|)$ in $H^3\times H^1$ with bounded parameter
derivative,~\eqref{eq:weak-graph-remainder}
gives $\|w\|_{H^1}\le C|a|^2$ and $\|D_aw\|_{\mathcal L(\mathcal U,H^1)}
\le C|a|$. Moreover, for $s$ on the unstable resolvent contours and
$X'\in\mathcal E$, bracket symmetry gives
\[
 [(s-A_E)^{-1}X',e_i^E]=(s-\lambda_i)^{-1}[X',e_i^E].
\]
Contour integration and~\eqref{eq:contour-transfer} yield
$[Tx,e_i^E]=[TP_gx,e_i^E]=h_i a_i$. Hence
\begin{equation}\label{eq:coordinate-projection-error}
 \mathbf y_i-a_i=(w,\varphi_i)_H/h_i,\qquad
 \mathbf y=a+O(|a|^2),\qquad D_a\mathbf y=I+O(|a|).
\end{equation}
Thus $a$ is differentiable in time as the local $C^1$ inverse
coordinate of $\mathbf y$. By~\eqref{eq:projected-dynamics},
\[
 \dot a=(D_a\mathbf y)^{-1}\big(D_+\mathbf y+N(\mathbf y)\big)
       =(I+O(|a|))\big(D_+a+O(|a|^2)\big)
       =D_+a+O(|a|^2).
\]
The estimate holds under the base pressure law.

\begin{corollary}\label{B2:exit}
There are $r_0,C>0$ and $0<c_1\le C_2$ such that for every
$0<\delta=|a(0)|<r\le r_0$ the solution first reaches $|a|=r$
at a time $T_\delta$ satisfying
\begin{equation}\label{eq:sharp-graph-exit}
 \frac{\log(r/\delta)-Cr}{\Lambda}
 \le T_\delta\le \frac{\log(r/\delta)+Cr}{\lambda_*} .
\end{equation}
The constants are independent of the initial direction. The solution
continues across the sphere inside a fixed larger compatible chart.
At contact its strong distance to equilibrium and its observable norm
are bounded below by fixed positive multiples of $r$.

For $K=K_{\rm rel}=\tfrac12\|U\|_H^2$ or $K=K_{\rm opt}$,
$c_1|a|^2\le K\le C_2|a|^2$ on the ball.
If $0<K_0<c_1r^2$ and $\delta<\sqrt{K_0/C_2}$, the first contact
$T_K$ with $K=K_0$ satisfies
\begin{equation}\label{eq:sharp-kinetic-exit}
 \frac{\log(\sqrt{K_0/C_2}/\delta)-Cr}{\Lambda}
 \le T_K\le
 \min\left\{T_\delta,\frac{\log(\sqrt{K_0/c_1}/\delta)+Cr}{\lambda_*}\right\}.
\end{equation}
The energy on the graph, with $E_0$ its equilibrium value, satisfies
\begin{equation}\label{eq:graph-energy-matrix}
 E_0-E(\mathbf y)=
 \sum_{i,j=1}^m\frac{d(u_i,u_j)}{\lambda_i+\lambda_j}
                       \mathbf y_i\mathbf y_j+o(|\mathbf y|^2)
 \asymp |\mathbf y|^2 .
\end{equation}
\end{corollary}
\begin{proof}
With $A=|a|>0$, the radial equation gives
\[
 \lambda_*-C A\le(\log A)'\le\Lambda+C A,\qquad
 A'\ge \tfrac12\lambda_* A
\]
on a sufficiently small ball. Thus on each interval $[s,t]$
there, $\int_s^t A(u)\,du\le 2(A(t)-A(s))/\lambda_*$.
Increasing $C$ gives
\begin{equation}\label{eq:log-estimate}
 \lambda_*(t-s)-C(A(t)-A(s))
 \le\log\frac{A(t)}{A(s)}
 \le\Lambda(t-s)+C(A(t)-A(s)).
\end{equation}
Choose the closed ball of radius $r_0$ strictly inside this chart.
Compactness of its lifted image and the local theorem give a common
positive continuation time into the larger chart. Without contact,
one could continue to $2\log(r/\delta)/\lambda_*$, when $A$ is
already at least $r$. The derivative is positive at contact, and
\eqref{eq:log-estimate} gives~\eqref{eq:sharp-graph-exit}, even with
$r-\delta$ in the error terms. Moreover,
$\|g(a)\|_{\mathcal X_g}\ge |a|/\|P\|$ and $|z|\ge |a|/2$
after shrinking the ball. Equations~\eqref{eq:multikinetic}
and~\eqref{eq:graph-optimized-kinetic} give the kinetic bounds.
Since $K(0)<K_0<K(T_\delta)$, continuity gives a first contact
with $\sqrt{K_0/C_2}\le A(T_K)\le\sqrt{K_0/c_1}$.
Apply~\eqref{eq:log-estimate} up to that time to obtain
\eqref{eq:sharp-kinetic-exit}. No monotonicity of $K$ is needed.

For small initial parameters the backward orbit stays in the chart
by Theorem~\ref{B2:manifold}. Taking the upper endpoint to be zero
in~\eqref{eq:log-estimate} gives
\begin{equation}\label{eq:past-endpoint}
 e^{-Cr_0}A(0)e^{\Lambda t}\le A(t)
 \le e^{Cr_0}A(0)e^{\lambda_*t},\qquad t\le0 .
\end{equation}
A nonzero orbit cannot meet zero by uniqueness for the reduced
$C^1$ equation. For each fixed $t\le0$, differentiability of its
flow at zero gives
$\mathbf y(t)=e^{tD_+}\mathbf y(0)+o(|\mathbf y(0)|)$.
The observable coordinates and $\mathbf y$ agree to first order.
Thus~\eqref{eq:multikinetic} gives
\[
 \mathcal D(t)=d\Big[\sum_i e^{\lambda_i t}\mathbf y_i(0)u_i\Big]
               +o(|\mathbf y(0)|^2).
\]
By~\eqref{eq:past-endpoint} both quadratic-size terms are bounded by
$C|\mathbf y(0)|^2e^{2\lambda_*t}$. Integrating the energy law
\eqref{eq:physical-energy-law} from the past, using continuity of
the energy at equilibrium and dominated convergence after division
by $|\mathbf y(0)|^2$, proves~\eqref{eq:graph-energy-matrix}.
For $b\in\mathbb R^m$ its leading quadratic form is
$\int_{-\infty}^0 d[\sum_i e^{\lambda_i t}b_i u_i]\,dt$.
Indeed each cross term integrates with factor
$(\lambda_i+\lambda_j)^{-1}$. When $b\ne0$ the integrand is positive
at $t=0$ by Proposition~\ref{B2:physical}, hence on an interval of
positive length. The minimum on the unit sphere is positive.
\end{proof}

\subsection{The full axisymmetric index}

\begin{corollary}\label{B2:NSP-index}
Let $(R,\omega Qy)$ be a fixed axisymmetric NSP equilibrium in rigid rotation with
positive constant shear and bulk viscosities. Assume its positive set
$\Omega$ is nonempty, bounded, connected, axisymmetric and $C^{3,\beta}$,
with the H\"older exponent of Sect.~\ref{sec:intro-fixed}. Assume $\int zR=0$ and
\[
 w=h(R)\in C^{3,\beta}(\overline\Omega),\qquad
 w>0\ \hbox{in }\Omega,\quad w=0,\quad-\partial_nw>0
       \ \hbox{on }\partial\Omega.
\]
Assume the pressure hypotheses of Sect.~\ref{sec:intro-fixed}, with~\eqref{eq:eos} near zero, and extend $R$ by zero outside
$\Omega$. Work in the full axisymmetric strong phase space. Set
\begin{align*}
 X&=L^2_{h'(R),\mathrm{ax}}(\Omega;\mathbb C),&
 X_0&=\{\sigma\in X:\textstyle\int\sigma=0\},&
 I&=\int r^2R,\\
 Q_J[\sigma]&=\int h'(R)|\sigma|^2
       -\int\Npot\sigma\,\bar\sigma
       +\frac{\omega^2}{I}\left|\int r^2\sigma\right|^2.
\end{align*}
If $m=n^-(Q_J|_{X_0})>0$, then $m$ is finite and there is a local~$C^1$ unstable manifold of real dimension $m$. It satisfies the constraints, projects injectively to physical states and has the exit estimates of Corollary~\ref{B2:exit}. The characterization by exponential convergence as~$t\to-\infty$ holds for every fixed rate strictly between zero and the least unstable eigenvalue, with the common physical neighborhood of Theorem~\ref{B2:physical-noexit}. Under~$\mathsf E_{q+2}$ for~$q\ge2$ the manifold and its compatible lift are $C^q$.
\end{corollary}
\begin{proof}
Theorem~\ref{thm:direct-index} applies on the full axisymmetric energy space, with the stated geometry and pressure range. Its form and its constrained density space are precisely those in this corollary. Lemma~\ref{lem:signature} gives real semisimple unstable eigenvalues.
Each complex eigenspace is the complexification of its real part,
so the algebraic count equals the sum of the real dimensions. Propositions~\ref{B2:lift} and~\ref{B2:projection} identify their direct sum with the strong unstable space. Theorem~\ref{thm:local} supplies the time map and its regularity independently of this count. Theorem~\ref{B2:manifold}, Proposition~\ref{B2:physical}, Corollary~\ref{B2:exit} and Theorem~\ref{B2:physical-noexit} now give all the assertions with this dimension.
\end{proof}

\begin{remark}
For any further symmetry restriction, one must identify which unstable
modes remain. In Sect.~\ref{sec:radial}, we do so for spherical stars
and construct examples with arbitrarily large lower bounds on the index.
If the unstable spectrum is empty, then for each fixed~$\beta>0$ the complementary estimate in~\eqref{eq:weighted-capture} implies that every material solution on~$(-\infty,0]$ that stays in a sufficiently small chart neighborhood and converges exponentially to the equilibrium at rate~$\beta$ as~$t\to-\infty$ coincides with the equilibrium.

Now suppose the unstable spectrum is nonempty and a material solution on~$(-\infty,0]$ converges exponentially to the equilibrium as~$t\to-\infty$. Choose~$\beta$ below both its decay rate and~$\lambda_*$. The solution lies on the corresponding graph for all sufficiently negative times. For any two such choices, the graphs coincide near the origin, and local invariance extends the identification as long as the solution stays in the graph chart. The choice of a sufficiently negative time may depend on the decay rate and the constant in the exponential bound. Theorem~\ref{B2:physical-noexit} gives a single physical neighborhood for all positive decay rates. The normalized lifts of these solutions satisfy a common bound at the endpoint rate $\lambda_*$.

Convergence as $t\to-\infty$ alone is weaker. Even an analytic
finite-dimensional system with the same linear spectral pattern can
have solutions that converge only algebraically as~$t\to-\infty$, as in
\[
 \dot x=x^2,\quad \dot z=\lambda z,\quad
 x(t)=(c-t)^{-1},\quad z(t)=0,\quad t\le0,\quad c,\lambda>0.
\]
For large $c$, these solutions remain arbitrarily small and tend to
zero as~$t\to-\infty$. They have $x(t)>0$, whereas the unstable manifold
characterized by exponential decay is $x=0$. Thus a zero linear
rate can allow algebraic convergence outside the strong unstable
manifold.
\end{remark}
\subsection{One physical neighborhood for all positive rates}

\begin{theorem}[Characterization of the unstable manifold in physical variables]
\label{B2:physical-noexit}
Under the hypotheses of Theorem~\ref{B2:manifold}, fix one reference
rate $\bar\beta\in(0,\lambda_*)$ and its graph
$g(a)=a+H_u(a)$, with compatible lift $\widehat g(a)$.
There are a parameter radius $r>0$ and a physical neighborhood
$\mathcal U_\rho$ of the reference state such that every physical
strong solution~$p(t)$, $t\le0$, which remains in
$\mathcal U_\rho$ and satisfies \eqref{B1i:physical-rate} for
\emph{some} $\beta_0>0$ has
\[
 p(t)=\pi\widehat g(a(t)),\qquad |a(t)|<r,\quad t\le0.
\]
Its normalized material lift is unique. Conversely, for every parameter in a sufficiently small open ball about zero, the backward orbit constructed in Theorem~\ref{B2:manifold} projects into~$\mathcal U_\rho$ for all~$t\le0$. Thus, near the equilibrium, these solutions characterize the physical image of the unstable manifold.

For a fixed reference graph and equilibrium the neighborhood is
independent of the decay rate and constant in~\eqref{B1i:physical-rate}.
In chart coordinates the normalized material lift satisfies
\[
 c|a(0)|e^{\Lambda t}\le\|x(t)\|_{\mathcal X_g}
       \le C|a(0)|e^{\lambda_*t},\qquad t\le0 .
\]
For each nonstationary solution there is a unique
$\lambda_j\in\Lambda_+$ and a unique nonzero real
$v\in\ker(A_g-\lambda_j)$ such that
\begin{equation}\label{eq:leading-past}
 x(t)=e^{\lambda_jt}\big(v+o_{\mathcal X_g}(1)\big)
       \qquad(t\to-\infty).
\end{equation}
The observable coordinates $z(t)$ have the same leading coefficient
in the chosen basis. The initial assumption of exponential convergence
is essential to the argument, and constants may deteriorate as a
positive eigenvalue approaches zero.
\end{theorem}
\begin{proof}
Apply Corollary~\ref{B2:exit} to the reference graph. Choose its exit radius~$r$ small enough that~$\overline B_r$ lies in the parameter domain and its lift stays inside the compatible chart of Theorems~\ref{B2:manifold} and~\ref{thm:local}. For the velocity coordinates~$z=\Theta(a)=\mathcal O(\pi\widehat g(a))$ of Proposition~\ref{B2:physical}, we may require~$\|D\Theta-I\|\le1/2$ there. Integrating along rays gives~$|a|/2\le|\Theta(a)|\le3|a|/2$, and hence
\begin{equation}\label{B2:observable-barrier}
 m_r:=\min_{|a|=r}|\Theta(a)|>0.
\end{equation}
For~$p\in\mathcal U_\rho$, take a representative in~$\mathcal C_\rho$. By~\eqref{eq:physical-chart-bound},
\[
 |\mathcal O(p)|^2
 \le\|U\|_H^2\sum_{j=1}^m\int_\Omega R|\psi_j(Y)|^2
 \le C^2\rho^2\left(\int_\Omega R\right)
             \sum_{j=1}^m\|\psi_j\|_\infty^2=:C_*^2\rho^2 .
\]
Choose~$\rho$ below the chart radius and~$r/(4C_*)$. Then~$\mathcal U_\rho$ is a neighborhood by Proposition~\ref{prop:physical-topology}, and~$|\mathcal O|<m_r/2$ there. This choice depends only on the reference graph and equilibrium.

Let~$p$ satisfy~\eqref{B1i:physical-rate} and stay in~$\mathcal U_\rho$. Lemma~\ref{B1i:physical-normalization} and Proposition~\ref{B2:physical} show that its normalized lift lies on the graph for each~$0<\beta<\min(\beta_0,\lambda_*)$ for all sufficiently negative times. Since the graphs coincide near the origin, we can choose~$t_0<0$ so that the lift lies on the reference graph with parameter in~$B_{r/2}$ for all~$t\le t_0$. If~$a(t_0)=0$, the forward solution is stationary. Otherwise Corollary~\ref{B2:exit} continues the material solution from~$t_0$ through its first contact with~$|a|=r$. By physical uniqueness its projection is~$p$ up to that contact or time zero, whichever comes first. Contact at~$t_1\le0$ would give~$|\mathcal O(p(t_1))|\ge m_r$, a contradiction. This proves the representation through time zero. Uniqueness of the normalized lift follows from the lemma up to~$t_0$ and from uniqueness of material solutions thereafter.

Now~\eqref{eq:past-endpoint} and $\|g(a)\|_{\mathcal X_g}\asymp|a|$
give the two asserted bounds. For a nonstationary orbit we have
$|\mathbf y(t)|\ge c'|a(0)|e^{\Lambda t}$ and initially
$\mathbf y(t)=O(e^{\nu t})$ with $\nu=\lambda_*$. Given such an
upper estimate, $N(\mathbf y(t))=O(e^{2\nu t})$.
If $\lambda_i<2\nu$, integrate
$(e^{-\lambda_i t}\mathbf y_i)'=e^{-\lambda_i t}N_i(\mathbf y)$
from the past. The derivative is integrable, so for a constant $v_i$,
\[
 \mathbf y_i(t)=v_i e^{\lambda_i t}+O(e^{2\nu t}).
\]
For $\lambda_i\ge2\nu$, integration from zero gives
$\mathbf y_i(t)=O((1+|t|)e^{2\nu t})$, including the equality case.
If any $v_i\ne0$, take the smallest corresponding rate $\lambda_j$
and put $v=\sum_{\lambda_i=\lambda_j}v_i e_i$. The inverse coordinate
map $\mathbf y\mapsto x$ has derivative $\mathbf h\mapsto\sum_i h_i e_i$
at zero, and $\mathbf y\mapsto z$ has derivative $I$. This proves
\eqref{eq:leading-past} and the observable limit. The rate and vector
are unique by comparison of the leading exponentials. Otherwise we
can replace $\nu$ by $3\nu/2$ and repeat. Failure to find a nonzero
coefficient after finitely many steps would give an upper exponent
larger than $\Lambda$, contradicting the lower bound.

Conversely, Theorem~\ref{B2:manifold} gives~$\|x(t;a)\|_{\mathcal X_g}\le C|a|e^{\bar\beta t}$ for~$t\le0$. By~\eqref{eq:physical-neighborhood}, the backward orbit projects into~$\mathcal U_\rho$ for sufficiently small~$|a|$.
\end{proof}
\subsection{Exact amplitudes for the fastest modes}

\begin{theorem}\label{thm:fast-band}
Choose a cutoff $\lambda_f\in\Lambda_+$ with $2\lambda_f>\Lambda$.
Let $E_f$ be the span of the lifted modes with $\lambda_i\ge\lambda_f$
and $D_f$ the restriction of $D_+$ to their coefficient space.
There is a locally invariant $C^q$ submanifold of $W^u_{\rm loc}$
tangent to $E_f$ at equilibrium, parametrized in the compatible
chart by a $C^q$ map $\Gamma_f$ with $\Gamma_f(0)=0$ and
\begin{equation}\label{eq:fast-band-law}
 D\Gamma_f(0)b=\sum_{\lambda_i\ge\lambda_f} b_i e_i,\qquad
 F_t\Gamma_f(b)=\Gamma_f(e^{tD_f}b)
\end{equation}
for $t\ge0$ while the intervening parameters stay in the parameter
ball. The path $x(t)=\Gamma_f(e^{tD_f}b)$ for $t\le0$ is the
backward solution through $\Gamma_f(b)$.
The manifold has the physical embedding of Proposition~\ref{B2:physical}.
In particular, the construction includes the entire eigenspace at
$\Lambda$. If $2\lambda_*>\Lambda$, taking $\lambda_f=\lambda_*$
gives such a parametrization of the full graph near zero.
\end{theorem}
\begin{proof}
Let $\lambda_s$ be the largest omitted positive rate, or zero if
there is none. Repeat the sequence-space argument in the proof of
Theorem~\ref{B2:manifold} with the spectral projection onto $E_f$
and rates $\lambda_s<\varepsilon<\beta<\rho<\lambda_f$.
The added complementary modes form a finite sum of semisimple
eigenspaces with forward growth at most $Ce^{\lambda_s t}$.
Thus the complementary estimate holds with exponent $\varepsilon$,
and the backward estimate on $E_f$ holds with exponent $\rho$.
Both sums in~\eqref{B2:geometric-operators} converge. The same
inverse map construction and continuation argument give a $C^q$
graph with the backward bound at rate $\beta$. By the characterization
at a rate below $\min(\beta,\lambda_*)$, this graph lies locally in
$W^u_{\rm loc}$. It agrees locally with that graph if no mode is omitted.

The components $\zeta=(\mathbf y_i)_{\lambda_i\ge\lambda_f}$ are
coordinates on this smaller graph by their derivative at zero.
Write $x=\gamma_f(\zeta)$ in the compatible chart. Restriction of
\eqref{eq:projected-dynamics} gives
\[
 \dot\zeta=D_f\zeta+N_f(\zeta),\qquad N_f\in C^q,\quad
 |N_f(\zeta)|\le C|\zeta|^2,\quad \|DN_f(\zeta)\|\le C|\zeta|.
\]
Indeed $\mathbf y(\zeta)=O(|\zeta|)$ and $D_\zeta\mathbf y$
is bounded, so both estimates follow by composition.
Write $Z(t,\zeta)$ for the reduced solution with $Z(0,\zeta)=\zeta$.
Choose $\Lambda/2<\gamma<\lambda_f$ and a closed ball about zero
inside the smaller graph chart on which $\|DN_f\|\le\lambda_f-\gamma$.
For $G(\zeta)=D_f\zeta+N_f(\zeta)$,
\[
 h\cdot DG(\zeta)h\ge\gamma|h|^2,\qquad
 \zeta\cdot G(\zeta)=\int_0^1\zeta\cdot DG(s\zeta)\zeta\,ds
                 \ge\gamma|\zeta|^2 .
\]
Thus $e^{-2\gamma t}|Z(t,\zeta)|^2$ is nondecreasing in $t$.
The orbit stays in the ball for negative times and extends to
$-\infty$ by compactness. For $h'=DG(Z)h$ the same inequality
gives $|h(t)|\le e^{\gamma(t-s)}|h(s)|$ for $t\le s\le0$.
Consequently
\[
 |Z(t,\zeta)|\le e^{\gamma t}|\zeta|,\qquad
 \|D_\zeta^j Z(t,\zeta)\|\le C_j e^{\gamma t},
 \qquad 1\le j\le q,\quad t\le0 .
\]
For $j\ge2$, the $j$th variation has zero initial data and its
inhomogeneous terms involve at least two lower variations. Induction
bounds them by $Ce^{2\gamma s}$ since the derivatives of $N_f$ are
bounded on a smaller closed ball. Convolution gives the asserted
estimate by $\int_t^0 e^{\gamma(t-s)}e^{2\gamma s}\,ds
\le e^{\gamma t}/\gamma$.

Define the amplitude map
\begin{equation}\label{eq:fast-amplitude}
 \mathfrak b_f(\zeta)
 =\lim_{t\to-\infty}e^{-tD_f}Z(t,\zeta)
 =\zeta-\int_{-\infty}^0 e^{-sD_f}N_f(Z(s,\zeta))\,ds .
\end{equation}
The integrand and its derivatives in $\zeta$ through order $q$ are
bounded by $Ce^{(2\gamma-\Lambda)s}$. Indeed the undifferentiated
term is quadratic in $Z$, terms with one outer derivative contain
$DN_f(Z)=O(|Z|)$ and a variation, and all other differentiated
terms contain at least two variations. The majorant is integrable.
Thus $\mathfrak b_f$ is $C^q$ with derivative $I$ at zero.
For each local segment, uniqueness of the reduced flow gives
$Z(s,Z(t,\zeta))=Z(s+t,\zeta)$ for sufficiently negative $s$.
Taking the limit in~\eqref{eq:fast-amplitude} gives
$\mathfrak b_f(Z(t,\zeta))=e^{tD_f}\mathfrak b_f(\zeta)$.
Put $\Gamma_f=\gamma_f\circ\mathfrak b_f^{-1}$ on an amplitude
ball with closure inside the inverse chart. Local invariance and
uniqueness of the reduced equation identify the forward material
flow on the graph with this reduced flow on each short interval.
Compactness of the lifted closed ball permits iteration while the
amplitudes stay in the ball. Since $|e^{tD_f}b|\le|b|$ for $t\le0$,
evolving forward from the left endpoint of each finite backward
interval realizes the stated material solution.
\end{proof}

The strict inequality on the cutoff is used in~\eqref{eq:fast-amplitude}.
At equality, the system $\dot x=x$, $\dot y=2y+x^2$ gives
$e^{-2t}y(t)=y(0)+t x(0)^2$, so this limit need not exist.

\begin{corollary}\label{cor:fastest}
For any fixed star with $m>0$, take $\lambda_f=\Lambda$ and a unit
vector $v$ in the fastest coefficient space. For
$0<\delta<\theta$ sufficiently small, the initial chart point
$\Gamma_f(\delta v)$ has size $O(\delta)$ and reaches
$\Gamma_f(\theta v)$ at the first time its amplitude norm equals $\theta$,
\[
 T=\Lambda^{-1}\log(\theta/\delta),\qquad
 \|U(T)\|_H\ge c\theta,\qquad K_{\rm opt}(T)\ge c\theta^2 .
\]
The constants are uniform in $v$, including at a repeated eigenvalue.
\end{corollary}
\begin{proof}
The amplitude equals $\delta e^{\Lambda t}v$ by~\eqref{eq:fast-band-law}.
The graph parameter of $\Gamma_f(b)$ has norm comparable to $|b|$
by its injective derivative at zero. Apply Corollary~\ref{B2:exit}.
\end{proof}
%============================================================================
\section{The one-dimensional local unstable manifold}
\label{sec:B1-intrinsic}

Throughout this section we assume the fixed-star hypotheses and $m=1$, except in Corollary~\ref{cor:viscous-inviscid}, where we verify the index condition. By Theorem~\ref{thm:intro-index}, the full unstable Riesz projection has rank one and the unique unstable eigenvalue~$\lambda$ is real, positive, and algebraically simple. We choose a coordinate on the unstable curve by prescribing the leading amplitude of the solution as time tends to minus infinity. As in Theorem~\ref{B2:manifold}, take $q=1$ under the base pressure law and $q\ge2$ under $\mathsf E_{q+2}$. Theorem~\ref{thm:fast-band} gives the exact amplitude at both levels of regularity. We record the scalar formula and distinguish the orders of the Taylor remainders.

Write $\mathcal X=H^3\times H$ for the real free chart, restricted to
axisymmetric fields, with the reference star at the origin. Its coordinates are
$x=(Y-\Id,W)$, $W=cU-V$. Here we work directly in
$\mathcal X=\mathcal H_g$, so the linear operators on $\mathcal X$ are
\[
 S(t)=\mathcal J S_g(t)\mathcal J^{-1},\qquad
 \mathsf P=\mathcal J P_g\mathcal J^{-1},\qquad
 \mathsf Q=I-\mathsf P .
\]
Corollary~\ref{B1a:CS-growth} gives
\begin{equation}\label{B1i:linear-bounds}
 S(t)\mathsf P=e^{\lambda t}\mathsf P,\qquad
 \|S(t)\mathsf Q\|\le C_\varepsilon e^{\varepsilon t}
 \quad(t\ge0,\ \varepsilon>0),
 \qquad \dim\mathsf P\mathcal X=1.
\end{equation}
Choose a nonzero real eigenvector~$e$ spanning the unstable line. Its lift to the tangent space is
$Z_1=(\xi_1,u_1,\lambda u_1)$, where $u_1=\lambda\xi_1\ne0$.
We identify $\mathsf P\mathcal X$ with $\mathbb R$ using $e$.
In applying Sect.~\ref{sec:B2} here, take its single lifted basis
vector to be $Z_1$.
Write $B=\omega Q$ for the fixed rotating-frame matrix, and let
$\Phi_t$ be the nonlinear local map in these coordinates. When $q\ge2$, the solution map into the path space is $C^2$ by Theorem~\ref{thm:local}. The second derivative of this path map is bounded on a sufficiently small ball by continuity at zero. Evaluation at time $t$ is uniformly bounded in the continuous path norm. Taylor's formula therefore gives, for some $T_*,r>0$,
\begin{equation}\label{B1i:time-Taylor}
 \sup_{0\le t\le T_*}\|\Phi_t(x)-S(t)x\|\le C\|x\|^2,
 \qquad \sup_{0\le t\le T_*}\|D\Phi_t(x)-S(t)\|\le C\|x\|,
 \quad \|x\|<r.
\end{equation}
Indeed the two bounds follow by integrating $D^2\Phi_t$ along
the segment from $0$ to $x$, with factors $1/2$ and $1$ respectively.
All solutions used below retain the original natural traction and the
physical-vacuum trace of the local theorem.

\subsection{Backward orbits on the unstable curve}

\begin{proposition}\label{B1i:LP}
For each fixed $0<\beta<\lambda$ there is a $C^q$ curve
$a\mapsto x_\beta(a)$ in a sufficiently small compatible chart, with
$\mathsf P x_\beta(a)=ae$ and $x_\beta'(0)=e$. Each point on this curve is the value at time zero of a unique small solution~$x(t)$ on~$(-\infty,0]$ satisfying
\begin{equation}\label{B1i:beta-past}
 \sup_{t\le0}e^{-\beta t}\|x(t)\|<\infty.
\end{equation}
Conversely, every material solution on~$(-\infty,0]$ that stays in a sufficiently small chart neighborhood and satisfies~\eqref{B1i:beta-past} coincides with the solution corresponding to the parameter~$a$ determined by~$\mathsf P x(0)=ae$. For any two choices of~$\beta$, the curves coincide near the origin. The chart radius may depend on~$\beta$.
\end{proposition}
\begin{proof}
Under the chart isomorphism, Theorem~\ref{B2:manifold} with~$m=1$ gives~$x_\beta(a)=ae+H_u(ae)$, with~$H_u$ transported to~$\mathsf Q\mathcal X$. Thus~$x_\beta'(0)=e$, and~\eqref{B1i:beta-past} is precisely~\eqref{B2:backward-class} in an equivalent norm. For~$0<\tau\le T_*$ set~$L=S(\tau)$, $L_c=L|_{\mathsf Q\mathcal X}$, $N=\Phi_\tau-L$ and~$r_u=e^{\lambda\tau}$. By~\eqref{B1i:linear-bounds}, the unstable restriction is multiplication by~$r_u$. Hence for~$x_k=x(k\tau)$, \eqref{B2:LP-u}--\eqref{B2:LP-c} read
\begin{align}
 \mathsf P x_k&=r_u^k ae-
       \sum_{j=k}^{-1}r_u^{k-1-j}\mathsf P N(x_j),
                                      \label{B1i:LP-u}\\
 \mathsf Q x_k&=\sum_{j=-\infty}^{k-1}
       L_c^{k-1-j}\mathsf Q N(x_j),
                                      \label{B1i:LP-c}
\end{align}
where the sum in~\eqref{B1i:LP-u} is empty at~$k=0$. The bounds in~\eqref{B2:geometric-operators} apply with~$0<\varepsilon<\beta<\rho<\lambda$, and~\eqref{B2:parameter-bound} along~$ae$ gives
\begin{equation}\label{B1i:parameter-bound}
 \sup_{k\le0}e^{-\beta k\tau}\|\partial_a x_k(a)\|\le C_\beta.
\end{equation}
For any material solution satisfying~\eqref{B1i:beta-past},~\eqref{eq:weighted-capture} bounds the weighted norm of its samples by~$C_\beta|a|$ once the unweighted chart radius is small enough to absorb the last term. Since~$|a|\|e\|=\|\mathsf P x(0)\|$, shrinking that radius places the sequence in the ball where the fixed point is unique. Theorem~\ref{B2:manifold} gives uniqueness between successive sampling times and shows that the curves coincide near the origin.
\end{proof}

\subsection{Parametrization by the asymptotic amplitude}

\begin{theorem}\label{B1i:normalized-curve}
Assume $q\ge2$ and $\mathsf E_{q+2}$. There is a~$C^q$ curve $\Gamma:(-b_0,b_0)\to\mathcal X$ satisfying
\begin{equation}\label{B1i:normalized-curve-eq}
 \Gamma(b)=be+O(b^2),\qquad \Gamma'(0)=e,
 \qquad \Phi_t\Gamma(b)=\Gamma(e^{\lambda t}b)\quad(t\ge0)
\end{equation}
as long as the intervening parameters stay in $(-b_0,b_0)$.
For each $|b|<b_0$, the formula $x(t)=\Gamma(e^{\lambda t}b)$ defines
a solution on~$(-\infty,0]$ through~$\Gamma(b)$ at time zero, with
\begin{equation}\label{B1i:normalized-asymptotic}
 \Gamma(e^{\lambda t}b)=be^{\lambda t}e+O(b^2e^{2\lambda t}),
 \qquad t\le0.
\end{equation}
Every material solution on~$(-\infty,0]$ with~$\|x(t)\|\le C e^{\beta_0t}$ for some~$\beta_0>0$ has this representation for all sufficiently negative times and on every common local continuation. For a fixed time origin, the amplitude
$b\in\R$ is uniquely determined by $\lim_{t\to-\infty}e^{-\lambda t}x(t)=be$.
For sufficiently negative times, only the product~$be^{\lambda t}$ must lie in~$(-b_0,b_0)$. If~$\beta_0>\lambda$, the solution coincides with the equilibrium throughout their common interval of existence.
\end{theorem}
\begin{proof}
Apply Theorem~\ref{thm:fast-band} to the whole one-dimensional graph.
Conjugating by the linear chart isomorphism gives $\Gamma'(0)=e$
and the flow law in~\eqref{B1i:normalized-curve-eq}.
Taylor's formula with bounded $\Gamma''$ gives the two quadratic
estimates including~\eqref{B1i:normalized-asymptotic}.

For the scalar formula, let $z$ be any $C^q$ coordinate on the graph
with derivative one in the direction $e$ at the origin and $z=0$
there, such that $z'=f(z)=\lambda z+O(z^2)$ with $f\in C^q$.
The coordinate in~\eqref{eq:lifted-projections} has these properties.
On either side of zero put
\begin{equation}\label{eq:scalar-amplitude}
 \mathfrak b(z)=z\exp\left(\int_0^z
                \left(\frac{\lambda}{f(s)}-\frac1s\right)\,ds\right).
\end{equation}
For small $s\ne0$, $f(s)/s\ge\lambda/2$ and
\[
 \left|\frac{\lambda}{f(s)}-\frac1s\right|
 =\frac{|\lambda s-f(s)|}{|s f(s)|}\le C .
\]
The exponent in~\eqref{eq:scalar-amplitude} is therefore $O(|z|)$
on both sides. Setting $\mathfrak b(0)=0$ gives $\mathfrak b'(0)=1$.
For $z\ne0$, differentiation gives
$\mathfrak b'(z)f(z)=\lambda\mathfrak b(z)$, whence
$\mathfrak b'(z)=(\mathfrak b(z)/z)(\lambda z/f(z))\to1$. Along the
backward orbit the constant $e^{-\lambda t}\mathfrak b(z(t))$
equals $\lim_{t\to-\infty} e^{-\lambda t}z(t)$.
By~\eqref{B1i:normalized-asymptotic} and the coordinate normalization
this is the amplitude supplied by Theorem~\ref{thm:fast-band}.
Consequently the scalar change of coordinate is $C^q$.

For any material solution with the stated exponential bound, take
$0<\beta<\min(\beta_0,\lambda)$. For sufficiently negative $s$,
the translated solution $t\mapsto x(s+t)$ stays in the small chart
and has weighted norm at most $Ce^{\beta_0s}$ on $t\le0$.
Proposition~\ref{B1i:LP} and agreement of the graphs give the
representation $x(t)=\Gamma(be^{\lambda t})$ for $t\le s$ with
$b=e^{-\lambda s}\mathfrak b(z(s))$. Forward uniqueness continues it.
Differentiability at zero gives $e^{-\lambda t}x(t)\to be$, determining
$b$ and forcing $b=0$ if $\beta_0>\lambda$.
\end{proof}

\begin{corollary}\label{cor:base-amplitude}
Under the fixed-star hypotheses of Sect.~\ref{sec:setup} with $m=1$, the curve admits an exact $C^1$ amplitude parametrization with~$\Gamma(b)=be+o(b)$. The law $\Phi_t\Gamma(b)=\Gamma(e^{\lambda t}b)$ holds while the intervening parameters remain in the chart. The limit and uniqueness conclusions of Theorem~\ref{B1i:normalized-curve} still hold.
\end{corollary}
\begin{proof}
Use Theorem~\ref{thm:fast-band} with $q=1$ and $\lambda_f=\lambda$.
It gives the flow law and $\Gamma'(0)=e$, hence the asserted
first-order expansion. The identification of an arbitrary exponentially
convergent orbit in the preceding proof uses only this expansion,
Proposition~\ref{B1i:LP} and uniqueness. The scalar formula
\eqref{eq:scalar-amplitude} also applies with the projection
\eqref{eq:lifted-projections}, by~\eqref{eq:projected-dynamics}.
\end{proof}

Even under the base pressure law, the projected solutions constructed above satisfy~\eqref{B1i:physical-rate} with $\beta_0=\lambda$ since $\|\Gamma(be^{\lambda t})\|=O(|b|e^{\lambda t})$. Lemma~\ref{B1i:physical-normalization} and forward uniqueness therefore give each such solution a unique material lift normalized by $Y(t)\to\Id$ in $H^3$ as $t\to-\infty$.

\subsection{Amplitude as a physical coordinate}

Let~$\widehat\Gamma$ denote the compatible lift of~$\Gamma$. By the injectivity and fixed-neighborhood results of Sect.~\ref{sec:B2}, the amplitude determines the physical solution as long as it remains on this part of the curve.

\begin{theorem}\label{B1i:physical-intrinsic}
For the normalized curve in Theorem~\ref{B1i:normalized-curve} or Corollary~\ref{cor:base-amplitude}, restrict the parameter to a smaller interval. Then
$\pi\widehat\Gamma$ is an embedded one-dimensional $C^q$ curve, where $q=1$
under the base EOS and $q\ge2$ under $\mathsf E_{q+2}$.
More precisely, the curve has a $C^q$ compatible lift, its
parametrization is a homeomorphism onto its image, and a continuous
physical observable provides a $C^q$ coordinate with nonzero derivative.
This differentiable structure is defined on the curve alone. Solutions on the curve have the
reference mass and angular momentum, zero axial momentum, and zero
axial first moment.

Every physical strong solution on~$(-\infty,0]$ satisfying~\eqref{B1i:physical-rate} agrees with~$\pi\widehat\Gamma(be^{\lambda t})$ for all sufficiently negative times and on every common local continuation. The amplitude~$b$ is unique, as is the normalized material lift on these intervals. There is a physical neighborhood~$\mathcal U_\rho$, independent of the positive decay rate, such that every solution satisfying~\eqref{B1i:physical-rate} and remaining in this neighborhood for all~$t\le0$ lies on the curve throughout that interval. Conversely, the backward orbit of each point in a sufficiently small open portion of the physical curve remains in~$\mathcal U_\rho$.
\end{theorem}
\begin{proof}
Use the velocity test~$\varphi$ from Proposition~\ref{B2:physical} for the basis~$e$, so~$(u_1,\varphi)_H=1$. It may be averaged over axial rotations since~$(u_1,O^T\varphi(O\,\cdot))_H=(u_1,\varphi)_H$ by the change of variables~$x=Oy$ and equivariance. With~$f=0$ in~\eqref{B2:observables}, the observable
\begin{equation}\label{B1i:physical-observable}
\mathcal O(Y,U)=\int_\Omega R(y)U(y)\cdot\varphi(Y(y))\,dy
       =\int_{Y(\Omega)}\rho(x)(v(x)-Bx)\cdot\varphi(x)\,dx
\end{equation}
is invariant under relabeling, continuous on the quotient and smooth in the material variables. The two parametrizations describe the same curve near the equilibrium. Indeed, writing~$\mathsf P\Gamma(b)=a(b)e$, we have~$a(0)=0$ and~$a'(0)=1$. Thus~$a$ is a local~$C^q$ diffeomorphism, and Proposition~\ref{B2:physical} gives the lift, embedding and constraints. In particular~$\Theta_1(b)=\mathcal O(\pi\widehat\Gamma(b))$ satisfies~$\Theta_1'(0)=(u_1,\varphi)_H$, and~$\Theta_1^{-1}\circ\mathcal O$ is the continuous inverse on the physical image.

For all sufficiently negative times, Lemma~\ref{B1i:physical-normalization} gives a unique normalized material lift with the same decay rate for each physical solution satisfying~\eqref{B1i:physical-rate}. Theorem~\ref{B1i:normalized-curve} for~$q\ge2$ and Corollary~\ref{cor:base-amplitude} for~$q=1$ give its amplitude there. Forward uniqueness continues the identification. Since~$\Theta_1(s)=s(u_1,\varphi)_H+o(|s|)$, the amplitude is also determined directly by
\[
 b=\frac{1}{(u_1,\varphi)_H}\lim_{t\to-\infty}
          e^{-\lambda t}\mathcal O(p(t)).
\]
Given a small interval~$|b|<b_1$, choose the ball in the proof of Theorem~\ref{B2:physical-noexit} inside its image under~$a$. If the physical solution remains in the corresponding neighborhood, its normalized lift stays in this chart through time zero, so the amplitude formula holds throughout. Conversely, choose the initial amplitude small enough that the physical solution stays in this neighborhood for all nonpositive times, as in that theorem. The inequality~$|be^{\lambda t}|\le|b|$ for~$t\le0$ keeps the backward orbit in the amplitude chart.

If the reference and equations are invariant under equatorial reflection and the
selected unstable eigenvector is reflection-equivariant, the reflected
solution has the same amplitude and hence is identical by uniqueness.
The full axisymmetric statement is independent of these parity assumptions.
\end{proof}

\begin{corollary}\label{B1i:kinetic-escape}
Assume $\mathsf E_4$ and normalize the growing mode by $\|u_1\|_H=1$. There are fixed
$\theta_0,C>0$ such that, for $0<\delta<\theta<\theta_0$, the
initial state $\widehat\Gamma(\delta)$ has graph distance at most
$C\delta$ from the reference, satisfies the exact reference constraints,
and has a physical-vacuum strong solution up to
\begin{equation}\label{B1i:log-time}
 T_\delta=\lambda^{-1}\log(\theta/\delta).
\end{equation}
At that time
\begin{equation}\label{B1i:kinetic-lower}
 \|U(T_\delta)\|_H
 =\left(\int_{\Omega(T_\delta)}\rho\,
              |v-Bx|^2\,dx\right)^{1/2}
 \ge\theta/2.
\end{equation}
The same conclusion holds for initial amplitude $b=-\delta$, with
$\delta$ denoting the absolute value of the initial amplitude. Given a prescribed
initial graph-norm tolerance $0<\varepsilon<C\theta$, choose
$\delta=\varepsilon/C$. The initial norm is then at most
$\varepsilon$. The first time at which $|b|=\theta$ is exactly
$\lambda^{-1}\log(C\theta/\varepsilon)$. The velocity may reach
$\theta/2$ earlier. This assertion concerns the specified data.
Proposition~\ref{prop:curve-energy} gives the energy for both signs
of the amplitude.
\end{corollary}
\begin{proof}
Theorem~\ref{B1i:physical-intrinsic} gives the constraints. The following estimates need only a~$C^1$ lift. On a small closed amplitude interval, its bounded derivative gives graph distance at most~$C|b|$. Since~$U'(0)=u_1$, shrink the interval so that~$\|U'(b)-u_1\|_H\le1/2$. Integration from zero gives~$\|U(b)-bu_1\|_H\le|b|/2$ for both signs.

By~\eqref{B1i:normalized-curve-eq} the solution has amplitude~$\pm\delta e^{\lambda t}$, whose modulus first reaches~$\theta$ at~\eqref{B1i:log-time}. There~$\|U(\pm\theta)\|_H\ge\theta\|u_1\|_H-\theta/2=\theta/2$. Changing variables by~$x=Y(y)$ with~$\rho(Y)j=R$ and~$v(Y)-BY=U$ gives~\eqref{B1i:kinetic-lower}. Substitution of~$\delta=\varepsilon/C$ gives the asserted time for the prescribed tolerance.
\end{proof}

\begin{remark}
Under the hypotheses of Appendix~\ref{sec:quant}, the finite expansion consists of the Taylor coefficients of this same normalized curve. The solutions with prescribed polynomial initial displacement are compared to the curve only in forward time. The characterization of the unstable curve concerns solutions that converge exponentially to the equilibrium as~$t\to-\infty$.
\end{remark}
\subsection{Energy and the inviscid stability threshold}\label{sec:consequences}
We compute the energy and dissipation on the normalized curve for both signs of the amplitude. Here~$a$ denotes the amplitude called~$b$ in Theorem~\ref{B1i:normalized-curve}, and~$\mathcal D_\Gamma(a)$ is the dissipation~\eqref{eq:physical-dissipation} at the corresponding state. We normalize the growing mode by~$\|u_1\|_H=1$, with~$u_1=\lambda\xi_1$ and~$\lambda>0$.
Write
\begin{equation}\label{eq:curve-reference-dissipation}
 d_0(u,v)=\int_\Omega\mathbb T(Du):Dv,\qquad
 d_*=d_0(u_1,u_1).
\end{equation}
The stress convention is
$\mathbb T(M)=\nu_s(M+M^T-\frac23\Tr(M)I)+\nu_b\Tr(M)I$,
where both viscosities are positive.

\begin{proposition}\label{prop:curve-energy}
Assume $\mathsf E_4$. Let $\widehat\Gamma$ be the compatible lift of the normalized curve
in Theorem~\ref{B1i:normalized-curve}, and let
$E_\Gamma(a)$ be its inertial energy, as defined in \eqref{eq:physical-energy-definition}.
Let $E_0$ be the energy of the reference equilibrium.
For both signs of $a$ in a sufficiently small interval about zero, we have
\begin{align}
 \mathcal D_\Gamma(a)&=d_*a^2+O(|a|^3),\qquad d_*>0,
                                   \label{eq:curve-dissipation-expansion}\\
 E_\Gamma(a)-E_0&=-\frac{d_0(u_1,u_1)}{2\lambda}a^2+O(|a|^3).
                                   \label{eq:curve-energy-expansion}
\end{align}
Every sufficiently small nonzero curve state has energy strictly below
$E_0$, and energy strictly decreases along either forward orbit while
it remains on this local curve.
\end{proposition}

\begin{proof}
The first-order Taylor expansion of the compatible lift, with its quadratic remainder, gives
\begin{equation}\label{eq:curve-leading-state}
 Y(a)=\Id+a\xi_1+O_{H^3}(a^2),\qquad
 U(a)=au_1+O_{H^2}(a^2).
\end{equation}
As in the proof of~\eqref{eq:multikinetic}, $Dv\circ Y=L+B_\omega$ with~$L=DUF^{-1}$. Since~$B_\omega$ is skew and~$\mathbb T(L)$ symmetric, $A(F)DU:DU=j\mathbb T(L):L=j\mathbb T(L):(e(v)\circ Y)$. Changing variables gives
\begin{equation}\label{eq:curve-material-dissipation}
 \mathcal D(Y,U)=\int_\Omega A(DY)DU:DU
 =\int_{Y(\Omega)}
       \bigl(2\nu_s|\dev e(v)|^2+\nu_b|\operatorname{div}v|^2\bigr)\,dx.
\end{equation}
Use the coefficient estimate~$\|A(DY)-A(I)\|_\infty\le C\|Y-\Id\|_{H^3}$ from the same proof. The part with coefficient~$A(I)$ differs from~$a^2d_*$ by~$d_0(U-au_1,U+au_1)$, so~\eqref{eq:curve-leading-state} gives
\begin{align}
 |\mathcal D_\Gamma(a)-a^2d_*|
 &\le C\|Y-\Id\|_{H^3}\|U\|_{H^1}^2\notag\\
 &\quad+C\|U-au_1\|_{H^1}
               \bigl(\|U\|_{H^1}+|a|\|u_1\|_{H^1}\bigr)
 \le C|a|^3 .
 \label{eq:curve-dissipation-remainder}
\end{align}
For~$\sigma_1=C\xi_1$, the tangent constraints obtained from~\eqref{eq:setup-constraints} in Proposition~\ref{B2:physical} and~$u_1=\lambda\xi_1$ give
\begin{equation}\label{eq:curve-mode-constraints}
 \lambda\sigma_1=-\operatorname{div}(Ru_1),\qquad
 \int R(u_1)_z=0,\qquad
 \omega\int r^2\sigma_1+\int Ru_1\cdot Qy=0.
\end{equation}
Now~$d_*=d[u_1]>0$ by positivity on the unstable velocity space proved in Proposition~\ref{B2:physical}. Indeed, a rigid axisymmetric velocity satisfying~\eqref{eq:curve-mode-constraints} has only the rotation component, hence~$Cu_1=0$. Injectivity of~$(\sigma,u)\mapsto Cu$ on~$E_u$ would give~$u_1=0$, contrary to normalization.

For either sign of the amplitude, time translation in~\eqref{eq:physical-energy-law} gives, for finite
$s<t$,
\begin{equation}\label{eq:curve-finite-time-energy}
 E(t)+\int_s^t\mathcal D(\tau)\,d\tau=E(s).
\end{equation}
Graph convergence to $(\Id,0,0)$ as $s\to-\infty$ implies
$E(s)\to E_0$. The kinetic term is continuous in $U\in H$ and
$Y\in H^3$. The internal-energy integrand $j\Phi(R/j)$ converges
by dominated convergence on its bounded density range. The gravitational
integrand is bounded by $C\|R\|_\infty^2|x-y|^{-1}$, because the
maps have a common bi-Lipschitz lower bound. This kernel is integrable
on $\Omega^2$.

For either sign, the parameter obeys
$a(\tau)=a(t)e^{\lambda(\tau-t)}$. Its dissipation is integrable at
$-\infty$ by \eqref{eq:curve-dissipation-remainder}. Letting
$s\to-\infty$ in \eqref{eq:curve-finite-time-energy} gives
\begin{align}
 E_\Gamma(a(t))-E_0
   &=-\int_{-\infty}^t
       \bigl[d_*a(t)^2e^{2\lambda(\tau-t)}
                  +O(|a(t)|^3e^{3\lambda(\tau-t)})\bigr]\,d\tau\notag\\
   &=-\frac{d_*}{2\lambda}a(t)^2+O(|a(t)|^3).
 \label{eq:curve-past-energy}
\end{align}
More explicitly, for $a=a(t)$ and $m=2,3$,
\[
 \int_{-\infty}^t |a(\tau)|^m\,d\tau
 =|a|^m\int_0^\infty e^{-m\lambda r}\,dr=\frac{|a|^m}{m\lambda}.
\]
If $C_D$ bounds the cubic remainder in~\eqref{eq:curve-dissipation-remainder},
the energy error is at most $C_D|a|^3/(3\lambda)$. For either sign,
choose $|a|$ small enough that $C_D|a|\le d_*/2$. Then
$\mathcal D_\Gamma(a)\ge d_*a^2/2$, and integration gives
\[
 E_\Gamma(a)-E_0\le-\frac{d_*}{4\lambda}a^2,\qquad
 E(t)-E(s)\le-\frac{d_*}{4\lambda}\big(a(t)^2-a(s)^2\big)<0
\]
on a nonzero orbit for $s<t$ in this interval.
\end{proof}

\begin{corollary}\label{cor:base-energy}
Under the hypotheses of Corollary~\ref{cor:base-amplitude}, normalize $\|u_1\|_H=1$. Both signs obey~\eqref{B1i:log-time}--\eqref{B1i:kinetic-lower} with absolute amplitudes, and
\[
 \mathcal D_\Gamma(a)=d_*a^2+o(a^2),\qquad
 E_\Gamma(a)-E_0=-d_*a^2/(2\lambda)+o(a^2).
\]
\end{corollary}
\begin{proof}
With the exact law of Corollary~\ref{cor:base-amplitude}, the~$C^1$ estimate in the proof of Corollary~\ref{B1i:kinetic-escape} gives~\eqref{B1i:log-time}--\eqref{B1i:kinetic-lower}. In the velocity coordinate of Proposition~\ref{B2:physical}, $z(a)=a+o(a)$ since~$\Gamma'(0)=e$ and the test pairs to one with~$u_1$. Thus~\eqref{eq:multikinetic} gives~$\mathcal D_\Gamma(a)=d_*a^2+o(a^2)$ with~$d_*>0$ for the mode satisfying~\eqref{eq:curve-mode-constraints}. This uses no cubic bound from~\eqref{eq:curve-dissipation-remainder}. Put
$\epsilon(r)=\sup_{0<|b|\le r}|\mathcal D_\Gamma(b)/b^2-d_*|$.
This tends to zero. With $a=a(t)$, the absolute error in the integral of the dissipation from~$-\infty$ to~$t$ is bounded by
\[
 \epsilon(|a|)|a|^2\int_{-\infty}^t e^{2\lambda(\tau-t)}\,d\tau
 =\epsilon(|a|)|a|^2/(2\lambda).
\]
The continuity argument following~\eqref{eq:curve-finite-time-energy} uses only the base hypotheses.
\end{proof}

For a single mode one can also locate first contact with a prescribed
kinetic energy. For $\sigma\in\{-1,1\}$ put
$K_\sigma(s)=\tfrac12\|U(\sigma s)\|_H^2$ for $s\ge0$.
The $C^1$ lift and $\|u_1\|_H=1$ give
\[
 K_\sigma'(s)
 =(\sigma s u_1+o_H(s),\sigma U'(\sigma s))_H
 =(\sigma s u_1+o_H(s),\sigma u_1+o_H(1))_H=s+o(s).
\]
Choose $s_0>0$ in the chart with $K_\sigma'(s)\ge s/2$ for
$0<s\le s_0$ and both signs. For each $\sigma\in\{-1,1\}$ and
$0<K<\min_{\tau=\pm1}K_\tau(s_0)$ there is a unique
$s_\sigma(K)\in(0,s_0)$ with $K_\sigma(s_\sigma(K))=K$.
Since $K_\sigma(s)=s^2(1+o(1))/2$,
$s_\sigma(K)=\sqrt{2K}(1+o(1))$ as $K\downarrow0$. Starting at
$\sigma\delta$ with $0<\delta<s_\sigma(K)$, the first time when the
relative kinetic energy equals $K$ is
\[
 T_{\sigma,K}=\lambda^{-1}\log\!\left(\frac{s_\sigma(K)}{\delta}\right).
\]

\begin{corollary}
\label{cor:viscous-inviscid}
Assume the base pressure law and the additional hypotheses of Sect.~\ref{sec:intro-family} on slowly rotating equilibria. The spherical mass function has its first
nondegenerate maximum at $\mu_*$, with $M_0'(\mu)>0$ for $0<\mu<\mu_*$,
$M_0'(\mu_*)=0$ and $M_0''(\mu_*)<0$. The fixed interval
$[\mu_-,\mu_+]\Subset(0,\mu_e)$ contains $\mu_*$ in its interior
and no other critical point of $M_0$. The equilibria belong to the
fixed-angular-momentum family of~\cite[Theorem 1.2]{source}.
For sufficiently small fixed nonzero $J=\kappa$, in the regime
\eqref{eq:parameter-regime}, choose
$0<\delta_\kappa<\mu_+-\mu_*^\kappa$ small enough that the
following interval, including its right endpoint, lies within the
inviscid stability interval of~\cite[Theorem 1.3]{source}.
For every fixed equilibrium with
\[
 \mu_*^\kappa<\mu\le\mu_*^\kappa+\delta_\kappa,
\]
the NSP star is nonlinearly unstable in the physical strong topology
of Theorem~\ref{thm:qual}, while the same Euler--Poisson equilibrium
is axisymmetrically spectrally stable.
For the NSP star, Corollaries~\ref{cor:base-amplitude} and
\ref{cor:base-energy} give an intrinsic unstable curve and logarithmic
kinetic escape. The energy lies strictly below the equilibrium energy
for all sufficiently small nonzero amplitudes of either sign.
Under $\mathsf E_4$, Proposition~\ref{prop:curve-energy} gives a cubic
remainder in the energy expansion.
\end{corollary}
\begin{proof}
The displayed interval lies on the decreasing part of
$\mu\mapsto M_\kappa(\mu)$. Equation~\eqref{eq:index-full} and
nonnegativity on odd densities give $m=1$. Work over the reals for the constrained forms. Writing
$\sigma=\sigma_{\rm ev}+\sigma_{\rm odd}$, reflection invariance
gives $Q_J[\sigma]=Q_J[\sigma_{\rm ev}]+Q_J[\sigma_{\rm odd}]$.
The even projection is injective on any negative subspace, and the
image remains negative. Its dimension is thus at most one. Conversely,
the even negative direction is centered by oddness of $z\sigma_{\rm ev}$.
For $\tau=-\partial_z R$ we have $\int z\tau=M$ by the zero trace of $R$.
The decomposition
\[
 \sigma=\left(\sigma-\frac{\int z\sigma}{M}\tau\right)
                 +\frac{\int z\sigma}{M}\tau
 \quad\text{gives}\quad X_0=X_{0,c}\oplus\R\tau .
\] Since $\tau$ spans the kernel on $X_0$,
any element of the kernel on $X_{0,c}$ also pairs to zero with $\tau$ and hence belongs to $\R\tau$. Its axial moment then forces it to vanish.
Proposition~\ref{prop:physical-isolation} and Theorem~\ref{thm:qual}
therefore give physical instability. The one-mode results above apply by
Theorem~\ref{thm:intro-index}. Finally,
\cite[Theorem 1.3]{source} gives axisymmetric Euler--Poisson spectral
stability throughout this interval, including its upper endpoint.
\end{proof}
The Euler--Poisson assertion is spectral stability for axisymmetric perturbations, defined by the absence of spectrum in the open right half-plane.
%============================================================================
\addtocontents{toc}{\protect\newpage}
\section{Zero frequency and the turning point}\label{sec:B3}

At a fixed star of positive index, the unstable spectrum is separated from the rest of the spectrum. At zero, stationary relabelings account for an infinite-dimensional kernel of the material generator. The vacuum boundary also produces approximate zero modes in the constrained density--velocity space. We determine the Fredholm essential spectrum in this energy space and show that the same interval persists in the linear strong quotient by stationary relabelings. We then study the neutral mode at the continued mass maximum and the growing mode on its decreasing side.

\subsection{The reduced generator in physical variables}

All quantities in this subsection concern one fixed star. We use complex Hilbert spaces with inner products linear in the first argument and take $X^*$ and $V_\diamond^*$ to be the anti-duals. Let $X=L^2_{h'(R),{\rm ax}}(\Omega)$, $H=L^2_{R,{\rm ax}}(\Omega;\mathbb C^3)$, and
\begin{equation}
 X_{00}=X_{0,c}=\{\sigma\in X:\textstyle\int\sigma=\int z\sigma=0\},\qquad
 q_{\rm rot}=re_\theta,\qquad I=(q_{\rm rot},q_{\rm rot})_H\,.
\end{equation}
Let $H_\diamond$ be the $H$-orthogonal complement of $e_z,q_{\rm rot}$ and $V_\diamond=H^1_{\rm ax}\cap H_\diamond$. The space $V_\diamond$ is dense in $H_\diamond$, since one can approximate in $H$ by smooth axisymmetric fields and subtract their projections onto $e_z$ and $q_{\rm rot}$. The viscous form $d=a_0$ is coercive on $V_\diamond$. Otherwise there would be $v_n\in V_\diamond$ with $\|v_n\|_{H^1}=1$ and $d[v_n]\to0$. A subsequence converges weakly in $H^1$ and strongly in $H$ to a field of zero strain. The only axisymmetric rigid fields are linear combinations of $e_z$ and $q_{\rm rot}$, so this limit vanishes. The weighted Korn inequality~\eqref{eq:weighted-korn} now contradicts the normalization. Set
\begin{equation}
 C v=-\operatorname{div}(Rv),\qquad
 L_J=h'(R)-\Npot+\frac{\omega^2}{I}\mathfrak r^*\mathfrak r,\qquad
 \mathfrak r(\sigma)=\int r^2\sigma\,.
\end{equation}
We use $C$ on $H^1_{\rm ax}$ and denote its restrictions by the same letter. Since $Rv$ has zero trace, $\int Cv=0$ and $\int zCv=(v,e_z)_H$. For $p\in\{1,z,r^2\}$ we will use the estimate
\[
 \left|\int_\Omega p\sigma\right|
 \le \left(\int_\Omega\frac{|p|^2}{h'(R)}\right)^{1/2}\|\sigma\|_X.
\]
The constants are finite since $1/h'(R)=R/P'(R)$ is bounded near the boundary
by the vacuum law and $\Omega$ is bounded.
By Lemma~\ref{lem:physical-dense-range}, $C:V_\diamond\to X_{00}$ has dense range for the full pressure range~\eqref{eq:eos}. The centered meridional approximants in that lemma are already orthogonal to $q_{\rm rot}$. This extends the density assertion of~\cite[Proposition 4.3]{source}.

The form operator $L_J:X\to X^*$ acts through the anti-dual pairing, with angular momentum term $(\omega^2/I)\mathfrak r(\sigma)\overline{\mathfrak r(\tau)}$. Let $R_X:X\to X^*$ be the Riesz map. We identify $H_\diamond$ with its image in $V_\diamond^*$ under the pivot injection $\iota_H$ given by the $H$ inner product. Regarding $C$ as a map from $V_\diamond$ to $X$, we write
$\langle C^*f,v\rangle=\langle f,Cv\rangle$ for $f\in X^*$ and $v\in V_\diamond$.

We use the reduction of~\cite[Section 3.4, Propositions 3.3 and 3.5]{source}. For the full range~\eqref{eq:eos}, consider the four linear constraints
\[
 \int\sigma=0,\qquad (u,q_{\rm rot})_H+\omega\mathfrak r(\sigma)=0,\qquad
 (u,e_z)_H=0,\qquad \int z\sigma=0.
\]
On~$D(A_E)$, testing momentum against the two rigid fields and using~$Cq_{\rm rot}=0$, $L_0Ce_z=0$ and~$B^*e_z=0$ gives
\begin{equation*}
 (u_t,q_{\rm rot})_H=-2\omega\int Rr u_r=-\omega\mathfrak r(Cu),\qquad (u_t,e_z)_H=0\,.
\end{equation*}
Since~$\sigma_t=Cu$, the first three constraints are conserved and~$(\int z\sigma)'=(u,e_z)_H$. The integrated identities extend by density, proving invariance of the closed constrained subspace. On it the Routh transformation and reduced evolution are
\begin{equation}
 u=v-\frac{\omega}{I}\mathfrak r(\sigma)q_{\rm rot},\qquad
 \sigma_t=Cv,\qquad v_t+\mathsf D v+\mathsf G v+C^*L_J\sigma=0\,.
 \label{eq:B3-Routh}
\end{equation}
Here $\mathsf D:V_\diamond\to V_\diamond^*$ is induced by $d$,
and $\mathsf G$ acts on $H_\diamond$ as a bounded skew-adjoint
operator. In a form identity its action means
$\iota_H\mathsf G|_{V_\diamond}:V_\diamond\to V_\diamond^*$. In components,
\begin{equation}
 \mathsf G(v_r,v_z,v_\theta)=
 \left(-2\omega v_\theta,\ 0,\
 2\omega\left(v_r-\frac rI\int Rr v_r\right)\right)\,.
 \label{eq:B3-G}
\end{equation}
The realization on~$\mathcal E_{\rm red}=X_{00}\times H_\diamond$ is
\begin{align}
 A_{\rm red}(\sigma,v)&=(Cv,-\mathsf D v-\mathsf G v-C^*L_J\sigma),\notag\\
 D(A_{\rm red})&=\{(\sigma,v)\in X_{00}\times V_\diamond:
                    \mathsf D v+\mathsf G v+C^*L_J\sigma\in H_\diamond\}\,.
 \label{eq:B3-domain}
\end{align}
Indeed, the angular constraint gives the displayed decomposition of $u$ with $v\in H_\diamond$. In the momentum equation tested against $\zeta\in V_\diamond$, the rigid component contributes only
\begin{equation*}
 -\frac{2\omega^2}I\mathfrak r(\sigma)(Qq_{\rm rot},\zeta)_H
 =\frac{\omega^2}I\mathfrak r(\sigma)\overline{\mathfrak r(C\zeta)}\,.
\end{equation*}
Here $Qq_{\rm rot}=-r e_r$ and $\mathfrak r(C\zeta)=2\int Rr\zeta_r$.
The orthogonal compression of $2B$ to $H_\diamond$ is skew-adjoint. It subtracts $(2\omega/I)(\int Rr v_r)q_{\rm rot}$ from $2Bv$, giving~\eqref{eq:B3-G}. For $v\in V_\diamond$ this correction equals $(\omega/I)\mathfrak r(Cv)q_{\rm rot}$. Both changes of variables are bounded by continuity of $\mathfrak r$ on $X$.

If the reduced momentum residual is represented by~$h\in H_\diamond$, the two rigid tests above give the full representative
\begin{equation*}
 h+\frac{\omega}{I}\mathfrak r(Cv)q_{\rm rot}\in H\,.
\end{equation*}
These tests and $V_\diamond$ span $H^1_{\rm ax}$. Conversely,
projection of the full residual gives $h$. The inverse transformation
applied to $(Cv,-h)$ has velocity component
$-h-(\omega/I)\mathfrak r(Cv)q_{\rm rot}$. It therefore recovers
$A_E(\sigma,u)$ on the constrained subspace. This proves the
conjugacy of~\eqref{eq:B3-domain} with the part of $A_E$ there,
including its domain and natural traction.

\begin{proposition}\label{prop:B3-density}
There is $\rho_*>0$, depending on the fixed star, such that the form inverse
\begin{equation}
 T(s)=(s\,\iota_H+\mathsf D+\mathsf G)^{-1}:V_\diamond^*\to V_\diamond
 \label{eq:B3-T}
\end{equation}
exists and is analytic for $|s|<\rho_*$. It also exists for $\operatorname{Re}s\ge0$. For all $s$ in the union of these regions, the eigenvalue equation for $A_{\rm red}$ is equivalent to
\begin{equation}
 F(s)\sigma=0,\qquad
 F(s)=sI_{X_{00}}+C T(s)C^*L_J,\qquad
 v=-T(s)C^*L_J\sigma\,.
 \label{eq:B3-density-pencil}
\end{equation}
The equivalence includes the complete operator domain. More generally, solving the resolvent equation with datum $(f,g)\in X_{00}\times H_\diamond$ is equivalent to
\begin{equation}
 F(s)\sigma=f+C T(s)g,\qquad
 v=T(s)(g-C^*L_J\sigma)\,.
 \label{eq:B3-density-forced}
\end{equation}
Consequently, for such $s$, the operator $F(s):X_{00}\to X_{00}$ is invertible if and only if $s\in\rho(A_{\rm red})$.
\end{proposition}

\begin{proof}
For~$\operatorname{Re}s\ge0$ the real part of the form is~$d[v]+(\operatorname{Re}s)\|v\|_H^2\ge c\|v\|_{H^1}^2$. Thus Lax--Milgram gives~$\|T(s)\|_{V_\diamond^*\to V_\diamond}\le c^{-1}$. Near zero~$T(s)=(I+sT(0)\iota_H)^{-1}T(0)$ is analytic by the Neumann series.

Solving the momentum equation in~\eqref{eq:B3-domain} for~$v$ and substituting in~$s\sigma-Cv=f$ gives~\eqref{eq:B3-density-forced}. Conversely, the reconstructed pair satisfies~$\mathsf Dv+\mathsf Gv+C^*L_J\sigma=g-sv\in H_\diamond$, hence lies in the operator domain and solves both equations. In the homogeneous case~$\sigma=0$ forces~$v=0$. If~$F(s)$ is invertible, the reconstruction is bounded by composition of bounded maps, also in graph norm since~$A_{\rm red}(\sigma,v)=s(\sigma,v)-(f,g)$. Conversely, for~$s\in\rho(A_{\rm red})$ and arbitrary~$f$, taking~$g=0$ in~\eqref{eq:B3-density-forced} gives a unique density solution with bounded dependence on~$f$.
\end{proof}

Although $T(0)$ is invertible, Theorem~\ref{prop:B3-no-gap} shows that $F(0)$ fails to be Fredholm even when $Q_J|_{X_{00}}$ has finite-dimensional kernel.

\subsection{The meridional form near zero}

Recall $J_{\rm t}\eta=\eta_r e_\theta$ and write $u=s\eta+u_{\rm t}$.
In the splitting of Lemma~\ref{lem:B3-viscous}, put
$\Pi_{\rm rot}=\Pi$, $\Pi_\perp=I_{H_{\rm t}}-\Pi_{\rm rot}$.
For $0<|s|$ below the toroidal gap, or for real $s>0$,
\eqref{eq:index-elim} with $b=u_{\rm t}$ becomes
\begin{equation}
 (s+D_{\rm t})u_{\rm t}=-2\omega sJ_{\rm t}\eta,\qquad
 u_{\rm t}=-2\omega\{\Pi_{\rm rot}
            +s(s+D_{{\rm t},\perp})^{-1}\Pi_\perp\}J_{\rm t}\eta\,.
 \label{eq:B3-swirl}
\end{equation}
Indeed $(s+D_{\rm t})^{-1}\Pi_{\rm rot}=s^{-1}\Pi_{\rm rot}$.

\begin{proposition}\label{prop:B3-meridional}
For small $s\ne0$, the meridional displacement equation is the exact form equation
\begin{align}
 0={}&s^2(\eta,\zeta)_H+s\,d[\eta,\zeta]
       +\langle L_0 C\eta,C\zeta\rangle\notag\\
 &+4\omega^2\bigl(\{\Pi_{\rm rot}
            +s(s+D_{{\rm t},\perp})^{-1}\Pi_\perp\}
                       J_{\rm t}\eta,J_{\rm t}\zeta\bigr)_H
 \quad(\zeta\in V_{\rm m})\,,
 \label{eq:B3-meridional}
\end{align}
where $L_0=h'(R)-\Npot$. Its analytic extension to zero has the expansion
\begin{equation}
 \langle L_J C\eta,C\zeta\rangle
      +s\,d_{\rm eff}[\eta,\zeta]+O(|s|^2)\|\eta\|_H\|\zeta\|_H\,,
 \label{eq:B3-expansion}
\end{equation}
with
\begin{equation}
 d_{\rm eff}[\eta,\zeta]
   =d[\eta,\zeta]+4\omega^2
       (D_{{\rm t},\perp}^{-1}\Pi_\perp J_{\rm t}\eta,
                                  \Pi_\perp J_{\rm t}\zeta)_H\,.
 \label{eq:B3-effective-damping}
\end{equation}
On meridional fields orthogonal to $e_z$, this form is positive and coercive in $H^1$.
\end{proposition}

\begin{proof}
Substituting the splitting in~\eqref{eq:B3-swirl} into the
sesquilinear form of~\eqref{eq:index-K} gives~\eqref{eq:B3-meridional}.
As in the derivation of~\eqref{eq:index-limit}, $\mathfrak r(C\eta)=2(J_{\rm t}\eta,q_{\rm rot})_H$,
so the rigid part contributes
$(\omega^2/I)\mathfrak r(C\eta)\overline{\mathfrak r(C\zeta)}$,
the fixed-$J$ Routh stiffness. On the complement let
$D_\perp=D_{{\rm t},\perp}\ge\gamma_{\rm t}I$ with
$\gamma_{\rm t}>0$. Then
\begin{equation*}
 s(s+D_\perp)^{-1}=sD_\perp^{-1}-s^2(s+D_\perp)^{-1}D_\perp^{-1}\,.
\end{equation*}
The last product of inverses is analytic and bounded by~$2/\gamma_{\rm t}^2$ for~$|s|<\gamma_{\rm t}/2$. Since~$J_{\rm t}$ and~$\Pi_\perp$ are contractions, adding the inertial term gives~\eqref{eq:B3-expansion}. The correction in~\eqref{eq:B3-effective-damping} is nonnegative and~$V_{\rm m}\cap e_z^\perp\subset V_\diamond$, giving coercivity.
\end{proof}

Conversely, \eqref{eq:index-elim} reconstructs the density and toroidal velocity on the complete domain~\eqref{eq:source-complete-domain}, as shown after~\eqref{eq:index-K}.

For the material displacement the two toroidal components in~\eqref{eq:B3-swirl} are orthogonal. Thus
\[
 \|u_{\rm t}/s\|_H^2=
 \frac{4\omega^2}{|s|^2}\|\Pi_{\rm rot}J_{\rm t}\eta\|_H^2
 +4\omega^2\|(s+D_{{\rm t},\perp})^{-1}\Pi_\perp J_{\rm t}\eta\|_H^2.
\]
If $\|\eta\|_H$ and $|\omega|$ stay bounded and the toroidal gap is uniform, the second term stays bounded near zero. Then $\|u_{\rm t}/s\|_H\to\infty$ precisely when
$|\omega|\|\Pi_{\rm rot}J_{\rm t}\eta\|_H/|s|\to\infty$.
Both terms vanish at~$\omega=0$. Even if the reduced velocities converge, a bound on the material displacements as $s$ tends to zero requires control of the displayed ratio.

\subsection{Approximate zero modes and essential spectrum}

\begin{theorem}[Failure of the Fredholm property at zero]\label{prop:B3-no-gap}
At every fixed star under the base physical-vacuum hypotheses with $\alpha=(\gamma-1)^{-1}>1$, there are
$Z_n=(\sigma_n,v_n)\in D(A_{\rm red})$ such that
\begin{equation}
 \|Z_n\|_{\mathcal E_{\rm red}}\longrightarrow1,\qquad
 Z_n\rightharpoonup0,\qquad
 \|A_{\rm red}Z_n\|_{\mathcal E_{\rm red}}\longrightarrow0\,.
 \label{eq:B3-Weyl}
\end{equation}
The densities can be chosen in the common kernel of any prescribed finite collection of bounded linear functionals on the density space, with zero mass and zero axial first moment. For a reflection-symmetric star, the densities may also be chosen even in $z$. Neither $F(0):X_{00}\to X_{00}$ nor $A_{\rm red}:D(A_{\rm red})\to\mathcal E_{\rm red}$, with the graph norm on its domain, is Fredholm. In particular, zero is not an isolated spectral point of finite algebraic multiplicity for $A_{\rm red}$ on this physical constrained energy space.
For every closed subspace $Y\subset\mathcal E_{\rm red}$ of finite
codimension, the part of $A_{\rm red}$ in $Y$ fails to be bounded
below at zero.
\end{theorem}

\begin{proof}
Let $\Omega_\delta=\{x\in\Omega:0<\operatorname{dist}(x,\partial\Omega)<\delta\}$. For a sequence $\delta_n\downarrow0$, we construct $\sigma_n$ of unit $X$ norm in each collar $\Omega_{\delta_n}$. Let $\ell_1,\ldots,\ell_k$ include
the mass and moment as well as the prescribed constraints, extending any
functional originally defined on $X_{00}$ to $X$ by orthogonal projection.
Choose $k+1$ bumps $\psi_i$ on disjoint small open disks in the $(r,z)$
cross-section of the collar away from the axis and extend them by revolution.
In the even case take the disks in $z>0$ and add their reflected copies.
Then the system
\[
 \sum_{i=1}^{k+1}\ell_j(\psi_i)a_i=0\quad(1\le j\le k)
\]
has a nonzero solution. Disjointness gives
$\|\sum_i a_i\psi_i\|_X^2=\sum_i|a_i|^2\|\psi_i\|_X^2>0$, so the stated
normalization is possible in every collar. Taking the normalized sum gives the required $\sigma_n$.
For any $\tau\in X$,
\begin{equation}
 |(\sigma_n,\tau)_X|
 \le \|\tau\,1_{\Omega_{\delta_n}}\|_X\longrightarrow0\,,
\end{equation}
so $\sigma_n\rightharpoonup0$ in $X_{00}$.

The local pressure part is small in the dual viscous form norm. Since $DR=(R/P'(R))Dw$ and $h'=P'/R$,
\begin{align}
 \int_{\Omega_\delta}h'(R)|C\varphi|^2
 &\le 2\sup_{\Omega_\delta}(RP'(R))\|\operatorname{div}\varphi\|_2^2
       +2\sup_{\Omega_\delta}\left(\frac R{P'(R)}|Dw|^2\right)
                                      \|\varphi\|_2^2\notag\\
 &\le C(\delta^{\alpha+1}+\delta^{\alpha-1})\|\varphi\|_{H^1}^2\,.
 \label{eq:B3-collar-dual}
\end{align}
Both powers are positive. More precisely, writing $t=\operatorname{dist}(x,\partial\Omega)$, we use
\[
 R\asymp t^\alpha,\qquad P'(R)\asymp R^{\gamma-1}\asymp t,\qquad
 h'(R)|\nabla R|^2=\frac R{P'(R)}|\nabla w|^2\le Ct^{\alpha-1}.
\]
For $\varphi\in V_\diamond$ this gives
\[
 \big|\langle C^*R_X\sigma_n,\varphi\rangle\big|
 =\left|\int_{\Omega_{\delta_n}}h'(R)\sigma_n\overline{C\varphi}\right|
 \le\|\sigma_n\|_X
       \left(\int_{\Omega_{\delta_n}}h'(R)|C\varphi|^2\right)^{1/2}.
\]
The weighted Cauchy--Schwarz inequality therefore gives
\begin{equation}
 \|C^*R_X\sigma_n\|_{V_\diamond^*}
       \le C(\delta_n^{(\alpha+1)/2}
                    +\delta_n^{(\alpha-1)/2})\longrightarrow0\,.
 \label{eq:B3-local-small}
\end{equation}
The estimate uses only first derivatives of the equilibrium density and constants for the fixed star. It holds for every $\alpha>1$, including $\alpha=3/2$.

By~\eqref{eq:index-compact}, $R_X^{-1}\Npot$ is compact on $X$, so $\|R_X^{-1}\Npot\sigma_n\|_X\to0$. Boundedness of $C^*R_X:X\to V_\diamond^*$ gives $\|C^*\Npot\sigma_n\|_{V_\diamond^*}\to0$. The finite-rank Routh term also tends to zero on this weakly null sequence. Together with~\eqref{eq:B3-local-small}, this proves
\begin{equation}
 \|C^*L_J\sigma_n\|_{V_\diamond^*}\longrightarrow0\,.
\end{equation}

Define $v_n=-T(0)C^*L_J\sigma_n$. Proposition~\ref{prop:B3-density} gives $v_n\to0$ in $V_\diamond$ and the exact identity
$\mathsf D v_n+\mathsf G v_n+C^*L_J\sigma_n=0$ in $V_\diamond^*$.
The zero residual is represented in $H_\diamond$. Hence $Z_n$ belongs to the actual domain~\eqref{eq:B3-domain}, with
$A_{\rm red}Z_n=(Cv_n,0)\to0$.
If the chosen densities are even, uniqueness of the form inverse and reflection symmetry give reflection-equivariant velocities. This proves~\eqref{eq:B3-Weyl} for states satisfying the natural traction condition.

A bounded operator~$S$ between Hilbert spaces with closed range and finite-dimensional kernel~$N$ satisfies~$\|W\|\le\|P_NW\|+C\|SW\|$ by bounded inversion on~$N^\perp$. Thus no weakly null sequence of asymptotic unit norm can have images tending to zero. Apply this first to~$F(0)$, since~$F(0)\sigma_n=-Cv_n\to0$, and then to~$A_{\rm red}$ on its graph domain. Indeed~$(Z_n,A_{\rm red}Z_n)\rightharpoonup(0,0)$ in the product energy space, so~$Z_n$ is weakly null in the graph norm and its graph norm tends to one. Neither operator is Fredholm.

Put $A=A_{\rm red}$ and let $Y$ be a closed subspace of finite
codimension in $E=\mathcal E_{\rm red}$. For the quotient map
$\pi_Y:E\to E/Y$, the domain of the part $A_Y$ in $Y$ is
\[
 D(A_Y)=\{W\in D(A): W\in Y,\ AW\in Y\}
       =\ker\big[W\mapsto(\pi_Y W,\pi_Y AW)\big].
\]
The map on the right is bounded in the graph norm and has finite rank.
Thus the graph-orthogonal projection $P_Y:D(A)\to D(A_Y)$ has
finite-rank complement. Since $Z_n\rightharpoonup0$ in $D(A)$,
\[
 \|Z_n-P_YZ_n\|_{D(A)}\longrightarrow0,\qquad
 \|P_Y Z_n\|_E\longrightarrow1,\qquad
 \|A_Y P_Y Z_n\|_E\longrightarrow0 .
\]
In particular $A_Y$ has no bounded inverse at zero. If zero were
isolated for $A$ with finite-rank Riesz projection $\Pi_0$,
the spectral decomposition for $A$ would give a bounded
inverse for its part in $Y=\ker\Pi_0$, contradicting this estimate.
\end{proof}

The nonzero density components distinguish these approximate modes from
stationary relabelings. In fact, zero is the right endpoint of an
interval of essential spectrum. For a closed operator $A$ on $E$ we use
\[
 \sigma_{\rm ess}(A)
 =\{s\in\mathbb C:sI-A:D(A)\longrightarrow E
                       \text{ is not Fredholm}\},
\]
with the graph norm on $D(A)$. Put
\[
 \ell=\nu_b+\tfrac43\nu_s,\qquad
 k(x)=\frac{R(x)P'(R(x))}{\ell},\qquad
 k_{\max}=\max_{\overline\Omega}k .
\]

\begin{proposition}[Essential spectrum in the reduced energy space]
\label{prop:B3-essential-energy}
Under the fixed-star hypotheses of Sect.~\ref{sec:intro-fixed}, the
realization~\eqref{eq:B3-domain} satisfies
\[
 \sigma_{\rm ess}(A_{\rm red})=[-k_{\max},0].
\]
No sign or kernel condition on the constrained form $Q_J$ is needed.
\end{proposition}

\begin{proof}
Write $S=\mathsf D+\mathsf G:V_\diamond\to V_\diamond^*$.
By coercivity, $S$ and $\mathsf D$ are isomorphisms. The map
\[
 (\sigma,h)\longmapsto(\sigma,v),\qquad
 v=S^{-1}(\iota_H h-C^*L_J\sigma)
\]
is an isomorphism from $X_{00}\times H_\diamond$ onto
$D(A_{\rm red})$ with its graph norm. Indeed, it bounds $v$ in
$V_\diamond$ and $A_{\rm red}(\sigma,v)=(Cv,-h)$, which also gives
the inverse. In these coordinates $sI-A_{\rm red}$ sends
$(\sigma,h)$ to $(s\sigma-Cv,h+sv)$. Write
$i:V_\diamond\hookrightarrow H_\diamond$ for the compact inclusion.
Its adjoint, under the pivot identification, is $\iota_H$.
The off-diagonal term $-CS^{-1}\iota_H h$ is compact, as is
$sv=siS^{-1}(\iota_H h-C^*L_J\sigma)$. Thus for every complex $s$
this map differs from
\[
 \operatorname{diag}\big(sI_{X_{00}}+CS^{-1}C^*L_J,\ I_{H_\diamond}\big)
\]
by a compact operator. This reduction uses $T(0)=S^{-1}$ even
at parameters for which the form inverse $T(s)$ is undefined.

The map $L_J-R_X:X\to X^*$ is compact by~\eqref{eq:index-compact}
and the finite rank of the moment term. Also $\mathsf G$ factors
through the compact inclusion into $H_\diamond$, so
$S^{-1}-\mathsf D^{-1}=-S^{-1}\mathsf G\mathsf D^{-1}$ is compact.
By invariance of Fredholmness under compact perturbations, it remains
to test $sI_X+B_\sigma$, where
\[
 B_\sigma=C\mathsf D^{-1}C^*R_X:X\longrightarrow X .
\]
Indeed, $B_\sigma$ takes values in $X_{00}$, and adjoining
$X_{00}^\perp$ to the density block changes only finite-dimensional
blocks and finite-rank terms, also when $s=0$.

Let $U:X\to L^2_{\rm ax}(\Omega)$ be the unitary multiplication by
$\sqrt{h'(R)}$, write $M_a$ for multiplication by $a=\sqrt{RP'(R)}$,
and put $J_d v=\operatorname{div}v$ on $V_\diamond$. Then
\[
 UCv=-aJ_d v-\frac{\nabla w\cdot v}{\sqrt{h'(R)}} .
\]
The last term is compact from $V_\diamond$ into $L^2$ by the
boundedness of its coefficient and Rellich's theorem. Taking adjoints
and identifying $L^2_{\rm ax}$ with its anti-dual, we obtain
\[
 UB_\sigma U^{-1}=M_aJ_d\mathsf D^{-1}J_d^*M_a
                        \quad\text{modulo compact operators}.
\]

For $f\in L^2_{\rm ax}$ let $u=\mathsf D^{-1}J_d^*f$. The equation
\[
 d[u,\varphi]=\int f\,\overline{\operatorname{div}\varphi}
\]
extends from $V_\diamond$ to all axisymmetric $H^1$ tests, since
$e_z$ and $q_{\rm rot}$ have zero strain and zero divergence.
Averaging over rotations now allows every interior test. Thus
\[
 -\nu_s\Delta u-(\nu_b+\tfrac13\nu_s)\nabla\operatorname{div}u
       =-\nabla f,\qquad
 \Delta(\ell\operatorname{div}u-f)=0
 \quad\text{in }\Omega .
\]
The harmonic remainder $H_f=\ell\operatorname{div}u-f$ satisfies
$\|H_f\|_2\le C\|f\|_2$ by coercivity. For fixed $\delta>0$,
interior estimates and a finite covering give compactness of
$f\mapsto 1_{\Omega\setminus\Omega_\delta}aH_f$ in $L^2$.
The omitted collar term has operator norm at most
$C\sup_{\Omega_\delta}a\to0$. Thus $f\mapsto aH_f$ is compact.
In particular
\[
 M_a J_d\mathsf D^{-1}J_d^* M_a g
   =\ell^{-1}a^2g+\ell^{-1}a H_{ag}=kg+\ell^{-1}aH_{ag}.
\]
It follows that $UB_\sigma U^{-1}$ differs from multiplication by
$k$ by a compact operator.

The continuous function $k$ maps the connected set $\overline\Omega$
onto $[0,k_{\max}]$. Off $[-k_{\max},0]$, multiplication by $s+k$
has bounded inverse. For $s$ in that interval, each open set
$\{x\in\Omega:|s+k(x)|<1/n\}$ contains a nonempty axisymmetric
open patch away from the axis. The axisymmetric $L^2$ functions
supported there form an infinite-dimensional space. Choosing
successive unit vectors orthogonal to all previous ones gives a
weakly null sequence whose images under $s+k$ tend to zero.
The closed-range estimate in the proof of
Theorem~\ref{prop:B3-no-gap} excludes Fredholmness.
\end{proof}

Proposition~\ref{prop:no-inverse} gives a sequence with
$\operatorname{dist}_{\mathcal X_g}(x_n,\ker T)=1$ and
$\|Tx_n\|_{\mathcal E}\to0$. We therefore construct approximate
eigenvectors directly in the strong norm.

\begin{proposition}[Essential spectrum in the linear strong quotient]
\label{prop:B3-essential-strong}
Under the same fixed-star hypotheses, let $\bar A_g$ generate the
semigroup induced by $S_g$ on $\mathcal X_g/\ker T$. Then
\[
 [-k_{\max},0]\ \subseteq\ \sigma_{\rm ess}(\bar A_g).
\]
The inclusion holds for the part in any closed subspace of finite
codimension, in particular after imposing the linearized constraints.
\end{proposition}

\begin{proof}
By Proposition~\ref{B1:labels}, $\ker T\subset D(A_g)$ consists of
stationary vectors. The induced semigroup is strongly continuous.
For large real $s$ its resolvent is induced by $(sI-A_g)^{-1}$
by the Laplace formula. Taking ranges gives
$D(\bar A_g)=D(A_g)/\ker T$, with $\bar A_g[Z]=[A_g Z]$.
In the free coordinates of~\eqref{B1a:block-domain}, with $\mathcal J$
the linear chart used there, the stationary relabelings form
$\mathcal J(\ker T)=N\times\{0\}$, where
$N=\{\xi\in H^3_{\rm ax}:C\xi=0\}$. We may compute the quotient norm
using the equivalent product norm on $H^3_{\rm ax}\times H$.

Fix $0\le\tau\le k_{\max}$. Choose axisymmetric open sets
$O_n\Subset\Omega$ away from the axis with $|k-\tau|<1/n$ there,
and real axisymmetric $\chi_n\in C^\infty_c(O_n)$ with
$\|\chi_n\|_2=1$. Set
\[
 \xi=\xi_{n,m}=m^{-3}\chi_n e^{imz}e_z,\qquad W=0 .
\]
These pairs belong to $D(\mathbb G)$ by~\eqref{B1a:block-domain}.
With $n$ fixed and $m\to\infty$, only $\partial_z^3\xi$ among
derivatives through order three has a term of order one. Hence
\[
 \|\xi\|_{H^2}\longrightarrow0,\qquad
 \|\xi\|_{H^3}^2=\sum_{|\beta|\le3}\|\partial^\beta\xi\|_2^2
          \longrightarrow1,\qquad \xi\rightharpoonup0\ \text{in } H^3 .
\]

Use $K=L\mathcal Q$ from Lemma~\ref{B1a:viscous-bounds} and set
$b=(K-\tau I)\xi$. Since $\mathcal Q:H^2\to H$ and $L:H\to H^2$
are bounded, $b\to0$ in $H^2$ and
$(\mathcal QK+c\mathcal Q)\xi\to0$ in $H$.
Since $\xi$ is compactly supported, its viscous traction vanishes.
The definition of $L$ and integration by parts give
\begin{align*}
 d[b,\varphi]&=\int \big(F-R(cI+2B)b\big)\cdot\bar\varphi,\\
 F&=R\mathcal Q\xi-\tau\big\{R(cI+2B)\xi-\nu_s\Delta\xi
             -(\nu_b+\tfrac13\nu_s)\nabla\operatorname{div}\xi\big\}.
\end{align*}
By~\eqref{B1a:Q-formula},
\[
 F=(\tau\ell-RP'(R))\partial_z^2\xi+o_{H^1}(1)
 \qquad(m\to\infty,\ n\ \text{fixed}).
\]
Indeed, for $\xi=m^{-3}\chi_n e^{imz}e_z$ one has
$\partial_z^j(\xi\cdot e_z)=(im)^j m^{-3}\chi_ne^{imz}
+O_{L^2,n}(m^{j-4})$ for $1\le j\le3$.
Any derivative of order at most three containing a transverse
derivative has $L^2$ norm at most $C_n/m$. The lower-order local
terms in $F$ have $H^1$ norm at most $C_n\|\xi\|_{H^2}$.
For the nonlocal term,
$\|\nabla\Npot(C\xi)\|_{H^1(\Omega)}\le C\|C\xi\|_2$ by local
integrability of the gradient kernel and the bounded Fourier
multipliers for the Hessian after zero extension of $C\xi$.
Thus $\limsup_m\|F\|_{H^1}\le\ell/n$, since a derivative on the
leading coefficient contributes $o(1)$ for fixed $n$.
Using $R\in W^{1,\infty}$ and~\eqref{eq:constant-traction} gives
\[
 \limsup_m\|b\|_{H^3}\le C/n,\qquad
 \limsup_m\|(\mathbb G+\tau I)(\xi_{n,m},0)\|_{\mathcal H_g}
               \le C/n
\]
with $C$ independent of $n$.

It remains to bound the quotient norm from below. Let $P_N$ be
the $H^3$-orthogonal projection onto $N$ and put $\eta=(I-P_N)\xi$.
For each fixed $n$, $\eta\rightharpoonup0$ in $H^3$, hence
$\eta\to0$ in $H^2$. On $O_n$ the product rule gives
\begin{align*}
 \partial_z^2 C\eta+R\,\partial_z^2\operatorname{div}\eta
 &=-2R_z\partial_z\operatorname{div}\eta
   -R_{zz}\operatorname{div}\eta-\partial_z^2(\nabla R\cdot\eta).
\end{align*}
Since $R$ is $C^3$ and bounded below by a positive constant on
$\overline{O_n}$, we have
\[
 \|R^{-1}\partial_z^2 C\eta+\partial_z^2\operatorname{div}\eta
      \|_{L^2(O_n)}\le C_n\|\eta\|_{H^2}.
\]
The same bound holds for $\xi$. As $C\eta=C\xi$ and
$\|\partial_z^2\operatorname{div}\xi\|_{L^2(O_n)}\to1$, we get
\[
 1\le C\liminf_m\|\eta\|_{H^3}
     = C\liminf_m\operatorname{dist}_{H^3}(\xi_{n,m},N)
\]
with an absolute constant. Thus no uniform interior lower bound
for $R$ as $n\to\infty$ is needed.

Choose $m=m(n)$ so the residual is at most $(C+1)/n$,
the quotient norm stays bounded below, $\|\xi_{n,m}\|_{H^3}\le2$
and $\|\xi_{n,m}\|_{H^2}<1/n$. The sequence is weakly null in
$H^3$ since every weakly convergent subsequence has limit zero in
$H^2$. Passing to the quotient and normalizing yields unit vectors
$y_n\rightharpoonup0$ with $(\bar A_g+\tau I)y_n\to0$. Hence
$\bar A_g y_n\rightharpoonup0$ as well. The graph-orthogonal
projection used in Theorem~\ref{prop:B3-no-gap} changes the sequence
by $o(1)$ in graph norm for the part in any closed subspace of
finite codimension. The same closed-range estimate rules out
Fredholmness there. The linearized constraints descend to the
quotient since they vanish on $\ker T$.
\end{proof}

Both constructions use linear state spaces. The nonlinear physical
space $\mathfrak P$ enters the dynamics through its quotient topology.

\subsection{The neutral mode and stationary relabelings}

\begin{proposition}\label{prop:B3-neutral}
At the fixed-$J$ maximum continued from the first spherical maximum on the interval of Sect.~\ref{sec:setup}, the centered constrained kernel is
$\ker(Q_J|_{X_{00}})=\operatorname{span}\{f_*\}$,
where $f_*=\partial_\mu R|_{\mu_*^\kappa}$ is reflection even. Then
\begin{equation}
 \ker A_{\rm red}=\operatorname{span}\{(f_*,0)\},\qquad
 \ker A_{\rm red}^2=\ker A_{\rm red}\,.
 \label{eq:B3-neutral}
\end{equation}
Thus the reduced neutral mode has no nontrivial Jordan chain, although zero belongs to the essential spectrum by Proposition~\ref{prop:B3-essential-energy}.
\end{proposition}

\begin{proof}
By~\cite[Lemma 5.11 and Proposition 6.1]{source}, the full kernel on~$X_0$ is spanned by~$f_*$ and~$\tau=-\partial_z R$, with~$L_J\tau=0$. The decomposition~$X_0=X_{00}\oplus\mathbb C\tau$ follows from~$\int z\tau=M$, and~$f_*\in X_{00}$ by evenness and criticality. A vector in the restricted kernel pairs to zero also with~$\tau$, so belongs to the full kernel. This gives exactly the claimed centered kernel in the complexified space.

Suppose~$A_{\rm red}(\sigma,v)=(b f_*,0)$, allowing~$b=0$. Testing momentum with~$v$ and using skew-adjointness gives
\begin{equation*}
 d[v]=-\operatorname{Re}\langle L_J\sigma,b f_*\rangle=0
\end{equation*}
since~$Cv=b f_*$ and~$f_*$ is in the constrained form kernel. Coercivity forces~$v=0$, hence~$b=0$. Now~$C^*L_J\sigma=0$ is equivalent to membership in the constrained kernel by density of~$C(V_\diamond)$ in~$X_{00}$. This identifies the kernel and excludes nontrivial chains on the domain of the square.
\end{proof}

In the original physical variables the same reduced neutral vector is
\begin{equation}
 (\sigma,u)=\left(f_*,-\frac{\omega}{I}\mathfrak r(f_*)q_{\rm rot}\right)\,.
 \label{eq:B3-physical-neutral}
\end{equation}
Indeed, differentiating $\omega I=J$ gives exactly this rigid velocity. To verify the unreduced momentum equation, take any axisymmetric test field $\varphi\in H^1$. Since $L_J f_*$ is constant and $\int C\varphi=0$,
\[
 \langle L_0 f_*,C\varphi\rangle
 =-\frac{\omega^2}{I}\mathfrak r(f_*)\overline{\mathfrak r(C\varphi)}
 =-(2Bu,\varphi)_H ,
\]
where $Qq_{\rm rot}=-x_\perp$. The viscous term vanishes and $Cu=0$. In the material graph, the stationary directions $(\xi,0,0)$ with $C\xi=0$ form the infinite-dimensional kernel of $T$ identified in Proposition~\ref{B1:labels}. If $\xi_*\in H^3$ satisfies $C\xi_*=f_*$, then~\eqref{B1:form-transfer} gives $\mathcal M(\xi_*,u,0)=0$ and $\mathcal M(u,0,0)=0$. Thus~\eqref{B1:generator-domain} gives
\begin{equation}
 A_g(\xi_*,u,0)=(u,0,0),\qquad C u=0\,.
 \label{eq:B3-material-drift}
\end{equation}
Thus the material displacement can drift along a stationary relabeling when $u\ne0$. The kernel calculation for $A_{\rm red}$ takes place entirely in density and velocity variables.

The physical quotient identifies maps related by an $R$-mass-preserving relabeling. Differentiating composition formally in a relabeling direction $\eta\in H^3$ gives $DY\,\eta$. The $H^3$ bound on $Y$ controls this product only in $H^2$. Thus the usual implicit function argument based on differentiability of the action in $H^3$ is unavailable at this regularity, even under $\mathsf E_4$. On the unstable manifold, Proposition~\ref{B2:physical} gives coordinates directly through velocity observables.

\subsection{Constrained stiffness and the choice of a displacement}

We now work over the reals on the fixed-$J$ family of Sect.~\ref{sec:intro-family}. Write $\delta=\mu-\mu_*^\kappa$, $f_\delta=\partial_\mu R_\delta$, and let $c_\delta$ be the negative of the constant in~\eqref{eq:equilibrium}. Primes denote differentiation in $\mu$ at fixed $J=\kappa$. A zero subscript on a family quantity denotes evaluation at the continued maximum, so $M''_0=M_\kappa''(\mu_*^\kappa)$. We retain $L_0=h'(R)-\Npot$ for the operator without the angular momentum correction. The differentiated equilibrium equation, the sign of $c'_0$ and nondegeneracy of the maximum give~\cite[Proposition 5.6 and Lemmas 5.9--5.10]{source}
\begin{equation}
 L_{J,\delta}f_\delta=-c_\delta'\,\mathbf1,\qquad
 \int f_\delta=M_\delta',\qquad c_0'>0,\quad M_0''<0\,.
\end{equation}
Choose an even axisymmetric density $\chi_\delta$ of mass one with uniformly bounded $|Q_{J,\delta}[\chi_\delta]|$. We will use $\chi_\delta=R_\delta/M_\delta$, for which $\|R_\delta\|_{X_\delta}^2=\int R_\delta P'(R_\delta)$ is uniformly bounded, where $X_\delta=L^2_{h'(R_\delta)}(\Omega_\delta)$ and $\Omega_\delta=\{R_\delta>0\}$. The mass-corrected tangent satisfies
\begin{equation}
 \widehat f_\delta=f_\delta-M_\delta'\chi_\delta,\qquad
 Q_{J,\delta}[\widehat f_\delta]
       =c_\delta'M_\delta'+(M_\delta')^2Q_{J,\delta}[\chi_\delta]\,.
 \label{eq:B3-constrained-crossing}
\end{equation}
Indeed, $Q_{J,\delta}[f_\delta]=-c'_\delta M'_\delta$, whereas the cross term equals $-2M'_\delta\langle L_{J,\delta}f_\delta,\chi_\delta\rangle=2c'_\delta M'_\delta$. By the parameter regularity in~\eqref{eq:slope-input} below, $c'_\delta\to c'_0$ and $M'_\delta=\delta\int_0^1M''_{u\delta}\,du=M''_0\delta+o(|\delta|)$. Thus
\begin{equation}
 Q_{J,\delta}[\widehat f_\delta]
       =c_0'M_0''\,\delta+o(|\delta|)\,.
 \label{eq:B3-stiffness-slope}
\end{equation}
The coefficient is strictly negative. The uncorrected tangent has nonzero mass for small $\delta\ne0$ and gives the opposite sign.

The zero-frequency form in~\eqref{eq:B3-expansion} depends only on the density $C\eta$. Its first-order term distinguishes lifts of the same density. The following projection selects the lift of least effective dissipation.

\begin{lemma}\label{lem:B3-gauge}
Let $V_{{\rm m},0}=\{\eta\in V_{\rm m}:(\eta,e_z)_H=0\}$. If $C\eta_0=f_*$ for some $\eta_0\in V_{{\rm m},0}$, then there is a unique lift $\eta_{\rm eff}$ in this space satisfying
\begin{equation}\label{eq:B3-dynamic-gauge}
 d_{\rm eff}[\eta_{\rm eff},n]=0
       \quad\text{for every }n\in V_{{\rm m},0}\text{ with }Cn=0\,.
\end{equation}
It minimizes $d_{\rm eff}[\eta,\eta]$ among these lifts and satisfies
$\|\eta_{\rm eff}\|_{H^1}\le C\|\eta_0\|_{H^1}$.
The minimum is positive for $f_*\ne0$.
\end{lemma}
\begin{proof}
The kernel $N$ of the bounded map $C:V_{{\rm m},0}\to X_{00}$ is closed. Proposition~\ref{prop:B3-meridional} makes $d_{\rm eff}$ an equivalent Hilbert inner product on $V_{{\rm m},0}$. Let $P_N$ denote the orthogonal projection in this inner product. Then $\eta_{\rm eff}=(I-P_N)\eta_0$ satisfies~\eqref{eq:B3-dynamic-gauge}, and all lifts are $\eta_{\rm eff}+n$ with $n\in N$. Their squared norms are $d_{\rm eff}[\eta_{\rm eff}]+d_{\rm eff}[n]$. This proves the assertions by norm equivalence and $C\eta_{\rm eff}=f_*$.
\end{proof}

\subsection{The right derivative of the growth rate at the continued maximum}\label{sec:right-slope}
Fix sufficiently small $|\kappa|$ under the hypotheses of Sect.~\ref{sec:intro-family}. The viscosities are fixed and positive, and constants may depend on them and on $\kappa$. The subscript $\mathrm{ev}$ denotes evenness in $z$ for scalars and equivariance under equatorial reflection for vector fields. Here $\Omega_\delta$ is the stellar domain at $\mu_*^\kappa+\delta$, distinct from the collars in the proof of Theorem~\ref{prop:B3-no-gap}. We use the signed enthalpy
\[
 w_\delta=-c_\delta+\Npot R_\delta+\tfrac12\omega_\delta^2r^2
\]
on the common enclosing ball $\mathcal B$. It agrees with $h(R_\delta)$ in $\Omega_\delta$. Derivatives in~$\mu$ are taken at fixed~$J=\kappa$ and fixed spatial point. We use the following properties of this family.
\begin{align}
 &w_\delta\in C^2_\mu(C^1(\overline{\mathcal B})),\qquad
 \sup_\delta\|w_\delta\|_{C^{3,\beta}(\overline{\mathcal B})}<\infty\,,\notag\\
 &R_\delta=G(w_\delta),\qquad f_\delta=G'(w_\delta)\partial_\mu w_\delta,
 \qquad L_{J,\delta}f_\delta=-c'_\delta\mathbf1\,.\label{eq:slope-input}
\end{align}
The inverse enthalpy $G=h^{-1}$ is extended by zero to negative arguments. The equation for $L_{J,\delta}f_\delta$ holds in the form dual on $\Omega_\delta$. Indeed, differentiating $\omega_\delta I_\delta=J$ gives
\[
 \omega_\delta'=-\frac{\omega_\delta}{I_\delta}\int_{\Omega_\delta}r^2 f_\delta\,dx.
\]
Substitution in the derivative of $h(R_\delta)=w_\delta$ in the fluid gives precisely the nonnegative correction of rank at most one in $L_{J,\delta}$. In detail, in the positive set
\begin{align*}
 h'(R_\delta) f_\delta
   &=-c'_\delta+\Npot f_\delta+\omega_\delta\omega'_\delta r^2\\
   &=-c'_\delta+\Npot f_\delta
     -\frac{\omega_\delta^2 r^2}{I_\delta}\int_{\Omega_\delta}r^2 f_\delta\,dx .
\end{align*}
Both sides define elements of $X_\delta^*$, since
$\int h'(R_\delta)|f_\delta|^2=\int G'(w_\delta)|\partial_\mu w_\delta|^2<\infty$.
The parameter bounds and $C^2$ regularity of $M,I,c,\omega$ follow from~\cite[Propositions 5.3 and 5.5]{source} by composing the signed enthalpy with $\mu\mapsto(\mu,\omega(\mu,\kappa)^2)$. The uniform spatial bound, strict convexity and transversality follow from~\cite[Proposition 5.4 and Appendix B]{source}. The $C^2$ estimate with values in $C^1$ concerns the signed enthalpy. The zero-extended density is $C^1$ in the uniform norm since $G\in C^1$ and $G'(0)=0$. In particular differentiation creates no surface term. We have $f_*=f_0\ne0$ since its central value is one.

For small $\delta>0$, the even and odd subspaces are orthogonal for $Q_{J,\delta}$ by reflection symmetry. Thus~\eqref{eq:index-full} and nonnegativity on odd densities give full index one. Theorem~\ref{thm:direct-index} and Lemma~\ref{lem:mode-lift} give a unique growing eigenvalue $\lambda_\delta$, real and simple, with a reflection-equivariant mode. We compare this mode with a trial displacement at the critical star.

\begin{lemma}\label{lem:critical-lift}\label{crit:lift}
Let $E$ be the space of real, axisymmetric meridional $H^1$ fields on $\Omega_0$ equivariant under equatorial reflection, and set $g=(\partial_\mu w)_0$. There exists a compactly supported Lipschitz field $\eta$ on $\R^3$ whose restriction belongs to $E$ and satisfies
\begin{equation}\label{crit:transport}
 -\operatorname{div}(R_0\eta)=f_*,
 \qquad g+\nabla w_0\cdot\eta+P'(R_0)\operatorname{div}\eta=0
     \quad\text{a.e.\ in }\Omega_0 .
\end{equation}
The field is equivariant under axial rotations, equatorial reflection and meridional plane reflections, and can be chosen radial when $J=0$. The minimum
\begin{equation}\label{eq:min-damping}
 d_{\min}=\min\{D_*[\xi]:\xi\in E,\ C_0\xi=f_*\},\qquad
 D_*=d_{{\rm eff},0}
\end{equation}
is positive and is attained by a unique $\eta_*\in E$.
\end{lemma}
\begin{proof}
Use inward normal coordinates in a thin collar, replacing distance by $t=w_0(x)$. By transversality the coordinate map $x=\Psi(y,t)$, $y\in\partial\Omega_0$, is $C^2$ and the volume element is $j(y,t)\,dS_0(y)\,dt$, with $j$ of class $C^1$ and bounded away from zero. Put $\widetilde g=g\circ\Psi$. For the collar field $\eta_c\circ\Psi=b\,\partial_t\Psi$, testing against scalars gives $j(C_0\eta_c)\circ\Psi=-\partial_t(jG b)$. Take
\begin{equation}\label{eq:collar-b}
 b(y,t)=-\frac{\int_0^t G'(s)j(y,s)\widetilde g(y,s)\,ds}{j(y,t)G(t)}\,.
\end{equation}
Then $C_0\eta_c=f_*$ in the collar. Since $\int_0^t G'(s)\,ds=G(t)$, tangential differentiation gives $|b|+|\nabla_y b|\le C\|j\widetilde g\|_{C^1}$. Integration by parts and $\int_0^tG(s)\,ds\le tG(t)$ give
\begin{align*}
 b+\widetilde g
 &=\frac{\int_0^t G(s)\partial_s(j\widetilde g)(y,s)\,ds}{j(y,t)G(t)}=O(t),\\
 b_t&=-j_t b/j-(G'/G)(b+\widetilde g)=O(1)
\end{align*}
since $G'/G=O(1/t)$. Thus $\eta_c$ is Lipschitz up to the surface.

Choose a smooth cutoff $\chi(w_0)$ supported in the collar and equal to one near the surface. As $(\nabla w_0\cdot\eta_c)\circ\Psi=b$, the residual
\[
 e=f_*-C_0(\chi(w_0)\eta_c)
   =(1-\chi(w_0))f_*+\chi'(w_0)R_0\,\nabla w_0\cdot\eta_c
\]
is compactly supported in $\Omega_0$ and Lipschitz, since $G$ is $C^2$ away from zero and $g\in C^1$. Its integral vanishes by $M'_0=0$ and zero boundary flux.

We solve $\operatorname{div} Z=-e$ with a compactly supported Lipschitz field in $\Omega_0$. Cover the support by finitely many open boxes compactly contained in $\Omega_0$, adjoining overlapping boxes along interior paths to connect the cover. Split $-e$ by a smooth partition of unity. Root a spanning tree of the overlap graph. From each leaf subtract its integral times a smooth unit-integral bump in its overlap with the parent and add the same function to the parent. Proceed inward. Every piece now has integral zero, including the root by total mass, as in the proof of Lemma~1 in~\cite[Section 3]{moser}. For one piece $F$, set $F_1(x_2,x_3)=\int F\,dx_1$ and $F_2(x_3)=\int F_1\,dx_2$. With smooth unit-integral bumps $\chi_i$ in the corresponding coordinate intervals, take the primitives from $-\infty$ in $x_1,x_2,x_3$, respectively, of
\[
 F-\chi_1F_1,\qquad \chi_1(F_1-\chi_2F_2),\qquad \chi_1\chi_2 F_2 .
\]
These integrands sum to $F$, and each has integral zero in its integration variable. Their primitives vanish near both ends of the corresponding intervals and are Lipschitz in the transverse variables by integration over bounded intervals. Summing over boxes gives $Z$.

Add $Z/R_0$ to $\chi(w_0)\eta_c$, extending the correction by zero off its compact interior support. Extend the resulting field componentwise by a Lipschitz extension to $\R^3$ and multiply by a compact cutoff equal to one near $\overline\Omega_0$. Average the field under the group generated by axial rotations, equatorial reflection and reflection in a meridional plane. The last symmetry excludes a toroidal component. For $J=0$ we can instead average over all orthogonal transformations, since $R_0$ and $f_*$ are radial. In either case these data are invariant, so the averaged field $\eta$ still solves $C_0\eta=f_*$. This identity holds on $\R^3$ in distributions for the zero-extended densities by the zero trace of $R_0\eta$. Multiplication in the fluid by $h'(R_0)$ gives the second identity in~\eqref{crit:transport}.

Every element of $E$ is orthogonal to $e_z$ by parity. The orthogonal projection in Lemma~\ref{lem:B3-gauge} preserves equatorial symmetry by uniqueness and invariance of $D_*$ and $f_*$. It gives the minimizer in~\eqref{eq:min-damping}, with $d_{\min}>0$ since $f_*\ne0$. This argument gives $H^1$ regularity for $\eta_*$. The Lipschitz lift $\eta$ will be used separately in Sect.~\ref{sec:critical}.
\end{proof}

\begin{lemma}\label{lem:transport}
There are $C^1$ diffeomorphisms equivariant under axial rotations, equatorial reflection and reflections in meridional planes, written~$T_\delta:\Omega_0\to\Omega_\delta$ with~$\|T_\delta-\Id\|_{C^1}\le C\delta$ for small~$\delta\ge0$. Put~$j_\delta=\det DT_\delta$, $\widetilde R=R_\delta\circ T_\delta$, $\eta^\delta=\eta\circ T_\delta^{-1}$ and
\begin{equation*}
 \mathcal U_\delta z=\sqrt{j_\delta h'(\widetilde R)}\,z\circ T_\delta,\quad
 X_\delta=L^2_{h'(R_\delta)}(\Omega_\delta),\quad
 \widehat f_\delta=f_\delta-M'_\delta R_\delta/M_\delta\,.
\end{equation*}
Here $X_\delta$ is the full weighted density space on the varying star. We denote its value at $\delta=0$ by $X_0^{\rm crit}$ to distinguish it from the zero-mass space $X_0$. The isometry~$\mathcal U_\delta:X_\delta\to L^2(\Omega_0)$ satisfies, for every $\eta\in E$,
\begin{align}
 \|\mathcal U_\delta C_\delta\eta^\delta-\mathcal U_0 C_0\eta\|_2
 &\le C\delta\|\eta\|_{H^1}\,,\notag\\
 \|\mathcal U_\delta\widehat f_\delta-\mathcal U_0 f_*\|_2&\le C\delta\,.\label{eq:transport}
\end{align}
For every even axisymmetric density perturbation $\zeta\in X_\delta$ with $\int_{\Omega_\delta}\zeta\,dx=0$,
\begin{align}
 |Q_{J,\delta}(\widehat f_\delta,\zeta)|&\le C\delta\|\zeta\|_{X_\delta}\,,\notag\\
 Q_{J,\delta}[\zeta]&\ge c_1\|\zeta\|_{X_\delta}^2
 \qquad\text{if }\zeta\perp_{X_\delta}\widehat f_\delta\,.\label{eq:gap-density}
\end{align}
Here~$c_1>0$ is independent of~$\delta$.
\end{lemma}
\begin{proof}
In signed distance coordinates, with $n_0$ the outward unit normal, write~$x=y-t n_0(y)$ and~$F_\delta(y,t)=w_\delta(x)$. On a fixed two-sided collar~$\partial_tF_\delta\ge c>0$. Solve~$F_\delta(y,t_\delta)=F_0(y,t)$ on a smaller collar. The mean value theorem gives~$|t_\delta-t|\le C\|F_\delta-F_0\|_\infty\le C\delta$, and
\begin{equation*}
 \partial_t t_\delta=\frac{\partial_t F_0(y,t)}{\partial_t F_\delta(y,t_\delta)},\qquad
 \partial_y t_\delta=\frac{\partial_y F_0(y,t)-\partial_y F_\delta(y,t_\delta)}
 {\partial_t F_\delta(y,t_\delta)}\,.
\end{equation*}
By~\eqref{eq:slope-input} and the uniform spatial second derivative bound, $\partial_t t_\delta=1+O(\delta)$ and $\partial_y t_\delta=O(\delta)$. Replace $t$ by $\theta_\delta=t+\chi(t)(t_\delta-t)$ with a smooth cutoff equal to one near zero and vanishing near both edges of the smaller collar. Then
\[
 \partial_t\theta_\delta
 =1+\chi'(t)(t_\delta-t)+\chi(t)(\partial_t t_\delta-1)
 \ge1-C\delta>1/2,\qquad |\partial_y\theta_\delta|\le C\delta .
\]
Thus $T_\delta(y-t n_0(y))=y-\theta_\delta n_0(y)$ extends by the identity to a diffeomorphism $C^1$ close to the identity. The preserved signs off the collar and strict monotonicity on each normal give $T_\delta\Omega_0=\Omega_\delta$, with $\widetilde R=R_0$ near the boundary. Uniqueness on each normal gives the stated equivariance. Off the axis $T_\delta$ preserves azimuth, since it preserves each meridional plane and deforms continuously from the identity through equivariant diffeomorphisms. Hence composition respects the velocity splitting. The bounds on $DT_\delta$ and its inverse give uniform $H^1$ composition bounds in both directions.

Change of variables gives the isometry. Using~$\nabla R=R\nabla w/P'(R)$, with tildes denoting composition, gives
\begin{align*}
 \mathcal U_\delta C_\delta\eta^\delta
 &=-\sqrt{j_\delta}\left(\sqrt{\widetilde R P'(\widetilde R)}
       \Tr(D\eta(DT_\delta)^{-1})
   +\sqrt{\frac{\widetilde R}{P'(\widetilde R)}}\,
       \widetilde{\nabla w}\cdot\eta\right),\\
 \mathcal U_\delta f_\delta
 &=\sqrt{j_\delta}\sqrt{\frac{\widetilde R}{P'(\widetilde R)}}\,
      \widetilde{\partial_\mu w}\,.
\end{align*}
The bound on $DT_\delta-I$ gives $\|\sqrt{j_\delta}-1\|_\infty\le\|j_\delta-1\|_\infty\le C\delta$. In the boundary collar where $\widetilde R=R_0$, the two factors $\sqrt{\widetilde R P'(\widetilde R)}$ and $\sqrt{\widetilde R/P'(\widetilde R)}$ are independent of $\delta$ and bounded by~\eqref{eq:eos}. Off this collar the density is bounded away from zero, so both factors differ from their critical values by $O(\delta)$. Both tilded derivatives of~$w$ differ from their critical values by~$O(\delta)$ in supremum norm, by~\eqref{eq:slope-input} and the spatial Lipschitz bounds. Since~$\|R_\delta\|_{X_\delta}^2=\int R_\delta P'(R_\delta)\le C$ and~$M'_\delta=O(\delta)$, this proves~\eqref{eq:transport}. For zero-mass~$\zeta$,
\begin{equation*}
 Q_{J,\delta}(\widehat f_\delta,\zeta)
 =-\frac{M'_\delta}{M_\delta}Q_{J,\delta}(R_\delta,\zeta)\,.
\end{equation*}

In the common~$L^2$ space put~$b_\delta=\sqrt{j_\delta/h'(\widetilde R)}$ and~$m_\delta=b_\delta(r^2\circ T_\delta)$. These represent mass and the radial moment and differ from their critical values by~$O(\delta)$ uniformly. The representative of~$Q_{J,\delta}$ is
\begin{equation*}
 B_\delta=I-N_\delta+\frac{\omega_\delta^2}{I_\delta}(\cdot,m_\delta)_2m_\delta,\qquad
 N_\delta(x,y)=\frac{b_\delta(x)b_\delta(y)}{|T_\delta x-T_\delta y|}\,.
\end{equation*}
By convexity, integrating~$DT_\delta-I$ along segments gives~$|T_\delta x-T_\delta y|=(1+O(\delta))|x-y|$. Thus the kernel difference is bounded by~$C\delta/|x-y|$ in three dimensions, giving~$O(\delta)$ convergence in Hilbert--Schmidt norm. The rank-one term has the same rate in operator norm. Hence~$\|B_\delta-B_0\|\le C\delta$ and the preceding zero-mass identity proves the first estimate in~\eqref{eq:gap-density}.

In $L^2_{\rm ax,ev}$ let $P_\delta$ project orthogonally off $b_\delta$ and $\mathcal U_\delta\widehat f_\delta$. Their inner product is $\int\widehat f_\delta=0$. Both vectors converge at rate $O(\delta)$ to nonzero limits. Subtracting the projections onto their normalized spans from the identity therefore gives $\|P_\delta-P_0\|\le C\delta$. By~\cite[Lemma 5.11 and Proposition 6.1]{source}, the critical form on even zero-mass densities is nonnegative with kernel spanned by $f_*$. Thus
\begin{equation*}
 I+P_0(B_0-I)P_0=P_0B_0P_0+I-P_0
\end{equation*}
is nonnegative and injective, since a zero of a nonnegative quadratic form lies in its kernel by Cauchy--Schwarz. As the identity plus a compact self-adjoint operator, it is bounded below by a positive constant. Norm convergence preserves half this bound for small $\delta$. Restriction to $\operatorname{ran}P_\delta$ proves the gap in~\eqref{eq:gap-density}. This bound holds for densities. The pullback by $C_0$ still vanishes on the displacement kernel $\ker C_0$.
\end{proof}

For $\eta\in E$ put $A_\delta[\eta]=Q_{J,\delta}[C_\delta\eta^\delta]$ and
$h_{\eta,\delta}=\Pi_{\perp,\delta}J_{\rm t}\eta^\delta$.
The meridional pencil, transported to $E$, is the symmetric form
\begin{align}
 K_\delta(s)[\eta]={}&A_\delta[\eta]+s\,d_\delta[\eta^\delta]
                         +s^2\|\eta^\delta\|_{H_\delta}^2\notag\\
 &+4\omega_\delta^2s\big((s+D_{{\rm t},\perp,\delta})^{-1}
            h_{\eta,\delta},h_{\eta,\delta}\big)_{H_\delta}\,.
 \label{eq:K-trans}
\end{align}
Here $H_\delta=L^2_{R_\delta}(\Omega_\delta)$ for velocities. Since $D_{{\rm t},\delta}\ge0$, formula~\eqref{eq:B3-swirl} and the substitution in Proposition~\ref{prop:B3-meridional} give~\eqref{eq:K-trans} for every real $s>0$.

\begin{lemma}\label{lem:damping-limit}
For small $\delta\ge0$ and every $s>0$ we have $K_\delta(s)\ge A_\delta+c_2sD_*$ with $c_2>0$ independent of both parameters. Moreover, as $(s,\delta)\to(0,0)$ through this range,
\begin{equation}\label{eq:damping-limit}
 K_\delta(s)[\eta]=A_\delta[\eta]+s\{D_*[\eta]+o(1)\|\eta\|_{H^1}^2\}
\end{equation}
uniformly in $\eta$.
\end{lemma}
\begin{proof}
Let $P^\delta=(DT_\delta)^{-1}$. For either velocity subspace the pulled-back viscous form is
\[
 \int_{\Omega_0} j_\delta\mathbb T(Du P^\delta):(Dv P^\delta)\,.
\]
Subtracting its critical value gives a bound by
$C(\|j_\delta-1\|_\infty+\|P^\delta-I\|_\infty)\|Du\|_2\|Dv\|_2$.
The pivot coefficient $j_\delta\widetilde R$ converges uniformly to $R_0$, so the pivot forms converge in norm on $H^1$. On $E$, $d_0$ controls $H^1$ by Korn's inequality and the exclusion of vertical translation. As $D_*$ is equivalent to the squared $H^1$ norm, we have
\[
 d_\delta[\eta^\delta]\ge d_0[\eta]-C\delta\|\eta\|_{H^1}^2
 \ge (c_d-C\delta)\|\eta\|_{H^1}^2
 \ge c_2D_*[\eta]
\]
for all sufficiently small $\delta\ge0$. The other two terms beyond $A_\delta$ and $s d_\delta$ in~\eqref{eq:K-trans} are nonnegative.

For continuity at zero let $q_\delta(x)=Qx$ on $\Omega_\delta$, and stabilize the full toroidal form by setting
\begin{equation*}
 \mathcal D_{s,\delta}[b]=d_\delta[b]+s\|b\|_{H_\delta}^2
                 +I_\delta^{-1}|(b,q_\delta)_{H_\delta}|^2\,.
\end{equation*}
At $(0,0)$ write $b=b_\perp+\ell q_0$. The sum is
$d_0[b_\perp]+I_0|\ell|^2\ge c\|b\|_{H^1}^2$
by Lemma~\ref{lem:B3-viscous}. Transport to the full toroidal $H^1$ space $V$ on $\Omega_0$. Since $q_\delta\circ T_\delta=QT_\delta$ and $I_\delta\to I_0>0$, the operators $D_{s,\delta}:V\to V^*$ induced by the transported forms converge in norm. Coercivity persists, so the Lax--Milgram theorem gives uniformly bounded inverses. The identity
\[
 D_{s,\delta}^{-1}-D_{0,0}^{-1}
 =D_{s,\delta}^{-1}(D_{0,0}-D_{s,\delta})D_{0,0}^{-1}
\]
gives inverse convergence. The right-hand sides
$\ell_{\eta,\delta}(b)=(h_{\eta,\delta},b^\delta)_{H_\delta}$
converge in operator norm $E\to V^*$ by the same coefficient bounds and the formula
$\Pi_{\perp,\delta}v=v-I_\delta^{-1}(v,q_\delta)_{H_\delta}q_\delta$.
Here $J_{\rm t}$ commutes with transport because azimuth is preserved. In particular, the input $J_{\rm t}\eta$ is estimated only in $L^2$, and the transported pairing uses the uniformly convergent weight $j_\delta\widetilde R$. Testing the equation for $u=D_{s,\delta}^{-1}\ell_{\eta,\delta}$ by the pullback of $q_\delta$ gives
$(1+s)(u^\delta,q_\delta)_{H_\delta}=0$.
Thus $u^\delta=(s+D_{{\rm t},\perp,\delta})^{-1}h_{\eta,\delta}$.
In~\eqref{eq:K-trans} the last pairing is
$\ell_{\eta,\delta}(D_{s,\delta}^{-1}\ell_{\eta,\delta})$.
More precisely, since~$j_\delta\widetilde R$, $QT_\delta$ and~$I_\delta$ differ from their critical values by~$O(\delta)$ uniformly, the preceding projection and form formulas give
\begin{equation*}
 \|\ell_{\eta,\delta}-\ell_{\eta,0}\|_{V^*}\le C\delta\|\eta\|_{H^1},\qquad
 \|D_{s,\delta}-D_{0,0}\|_{V\to V^*}\le C(s+\delta)\,.
\end{equation*}
By the inverse identity and uniform coercivity the pairing differs from its critical value by at most~$C(s+\delta)\|\eta\|_{H^1}^2$. Together with the viscous limit, continuity of~$\omega_\delta$ and~$s\|\eta^\delta\|_{H_\delta}^2\le Cs\|\eta\|_{H^1}^2$, this proves~\eqref{eq:damping-limit} by~\eqref{eq:B3-effective-damping}.
\end{proof}

\begin{theorem}[Right derivative of the growth rate at fixed angular momentum]\label{thm:right-slope}
Under the hypotheses of Sect.~\ref{sec:setup} on the slowly rotating equilibria, for each fixed sufficiently small $|\kappa|$,
\begin{equation}\label{eq:right-slope}
 \lambda_\delta=-\frac{c'_0 M''_0}{d_{\min}}\,\delta+o(\delta)
 \qquad(\delta\downarrow0)\,.
\end{equation}
Here $\lambda_0=0$ and the coefficient is strictly positive. Let $\eta_\delta\in E$ be the pullback of the meridional velocity of a real growing mode divided by $\lambda_\delta$. Normalize by $D_*[\eta_\delta]=1$ and choose the sign so that
\[
 C_\delta\eta_\delta^\delta=a_\delta\widehat f_\delta+z_\delta,\qquad
 z_\delta\perp_{X_\delta}\widehat f_\delta,\qquad a_\delta\ge0 .
\]
Then, as $\delta\downarrow0$,
\begin{equation}\label{eq:right-mode}
 \eta_\delta\longrightarrow\frac{\eta_*}{\sqrt{d_{\min}}}
     \ \text{in }H^1(\Omega_0),\quad
 a_\delta\longrightarrow\frac1{\sqrt{d_{\min}}},\quad
 \|z_\delta\|_{X_\delta}=o(\sqrt\delta).
\end{equation}
\end{theorem}
\begin{proof}
The growing mode can be chosen real by simplicity and reality of the eigenvalue. By~\eqref{eq:index-elim} its meridional velocity is nonzero, and~\eqref{eq:B3-swirl} recovers the toroidal component. Thus the stated normalization is possible and $\eta_\delta$ lies in the kernel of $K_\delta(\lambda_\delta)$. The index-one crossing argument in Theorem~\ref{thm:direct-index} gives nonnegativity at this sole positive root, in particular on $E$.

Put $k_{\rm turn}=c'_0M''_0<0$ and $Z=\|z_\delta\|_{X_\delta}$. Reflection makes both density components even. Their masses vanish since $\int C_\delta\eta_\delta^\delta=0$ by the zero trace of $R_\delta$ and $\int\widehat f_\delta=M'_\delta-M'_\delta=0$. By~\eqref{eq:transport} and $D_*[\eta_\delta]=1$, the density $C_\delta\eta_\delta^\delta$ stays bounded in $X_\delta$, whereas $\|\widehat f_\delta\|_{X_\delta}\to\|f_*\|_{X_0^{\rm crit}}>0$. Orthogonal projection therefore bounds $a_\delta$. Lemma~\ref{lem:damping-limit}, \eqref{eq:B3-stiffness-slope} and~\eqref{eq:gap-density} give
\begin{align*}
 0&\ge a_\delta^2(k_{\rm turn}\delta+o(\delta))-C\delta Z+c_1 Z^2+c_2\lambda_\delta\\
  &\ge -C'\delta+\tfrac12c_1Z^2+c_2\lambda_\delta\,.
\end{align*}
Hence~$\lambda_\delta=O(\delta)$ and~$Z=O(\sqrt\delta)$, so~\eqref{eq:damping-limit} applies at the root.

Test the nonnegative form on the minimizing lift~$\eta_*$. By~\eqref{eq:transport}, $e_\delta=C_\delta\eta_*^\delta-\widehat f_\delta$ has zero mass and norm~$O(\delta)$. The mixed term is~$O(\delta^2)$ by~\eqref{eq:gap-density}, as is~$Q_{J,\delta}[e_\delta]$ by uniform boundedness. Thus~\eqref{eq:damping-limit} gives
\begin{equation*}
 0\le K_\delta(\lambda_\delta)[\eta_*]
 =k_{\rm turn}\delta+\lambda_\delta d_{\min}+o(\delta)\,.
\end{equation*}
On~$\eta_\delta$ the mixed term is~$O(\delta Z)=o(\delta)$ by~\eqref{eq:gap-density}. Dropping~$Q_{J,\delta}[z_\delta]\ge0$ and using~\eqref{eq:damping-limit} yields
\begin{equation*}
 -k_{\rm turn}/d_{\min}+o(1)
 \le\lambda_\delta/\delta\le -k_{\rm turn}a_\delta^2+o(1)\,.
\end{equation*}

From any sequence~$\delta\downarrow0$ extract a subsequence with~$\eta_\delta\rightharpoonup\eta$ in~$E$ and~$a_\delta\to a$. By~\eqref{eq:transport},
\[
 \|\mathcal U_0 C_0\eta_\delta-a\mathcal U_0 f_*\|_2
 \le C(\delta+|a_\delta-a|)+Z\to0\,.
\]
Hence $C_0\eta=a f_*$. Minimality and weak lower semicontinuity give $a^2d_{\min}\le D_*[\eta]\le1$. Since $-k_{\rm turn}>0$, the two slope bounds force equality throughout. This gives~\eqref{eq:right-slope} and $a=1/\sqrt{d_{\min}}$. By uniqueness, $\eta=\eta_*/\sqrt{d_{\min}}$. Convergence of the $D_*^{1/2}$ norms yields strong convergence in $H^1$, and the limit is independent of the subsequence.

Finally, return to the kernel equation before dropping the nonnegative term. Since $Z=O(\sqrt\delta)$, the mixed term is $O(\delta Z)=o(\delta)$. Using~\eqref{eq:damping-limit} and the two limits just proved gives
\[
 c_1Z^2\le Q_{J,\delta}[z_\delta]
 =-k_{\rm turn}\delta a_\delta^2-\lambda_\delta+o(\delta)
 =o(\delta).
\]
This completes~\eqref{eq:right-mode}.
\end{proof}
The normalization $C_0\eta_*=f_*$ fixes the scale of the effective damping. Formula~\eqref{eq:right-slope} is one-sided. The limit is taken at fixed angular momentum and fixed viscosities.

\subsection{Consequences for local dynamics}

For a fixed star in~\eqref{eq:parameter-regime}, the complementary semigroup estimate~\eqref{B1a:CS-bound} gives~$\|S_g(t)(I-P_g)\|\le C_\varepsilon e^{\varepsilon t}$ for every~$\varepsilon>0$. Together with differentiability of the solution map in Theorem~\ref{thm:local}, this estimate suffices for the construction in Theorem~\ref{B2:manifold}. Here $C_\varepsilon$ depends on the star and on $\varepsilon$.

At the continued maximum under the hypotheses of Sect.~\ref{sec:intro-family}, the constrained form is nonnegative by~\cite[Theorems 1.1 and 1.2]{source}. Theorem~\ref{thm:direct-index} and Proposition~\ref{B1:RHP} therefore exclude spectrum in the open right half-plane for both $A_E$ and $A_g$.

By Propositions~\ref{prop:B3-essential-energy} and~\ref{prop:B3-essential-strong}, zero is nonisolated in both the constrained physical energy space and the linear strong quotient. The neutral density direction alone does not provide a finite-rank center projection. The nonlinear argument below uses constrained energy and isolation of the critical equilibrium.
%============================================================================
\section{Instability at the continued mass maximum}\label{sec:critical}

At the continued maximum the constrained form $Q_J|_{X_0}$ is nonnegative. We compare the energy at fixed mass with the energy along the nearby equilibrium family. Smoothing the Lipschitz lift from Lemma~\ref{lem:critical-lift} at a scale $o(\sqrt s)$ gives compatible data close in the strong topology while preserving the cubic energy deficit.

\subsection{The critical star}
Under the hypotheses of Sect.~\ref{sec:intro-family}, fix sufficiently small $|J|$, including $J=0$, and positive constant viscosities. Take $\mu=\mu_*^J$, the lower endpoint excluded by~\eqref{eq:parameter-regime}. We use $s$ for the increment of central density along the comparison family of~\cite{source}. In the fixed enclosing ball $\mathcal B$ write
\begin{equation*}
 q_s=-c_s+\Npot R_s+\frac{\omega_s^2 r^2}{2},\qquad R_s=G(q_s),\quad
 I(\rho)=\int r^2\rho,\quad \omega_s=J/I(R_s),\quad M_s=\int R_s .
\end{equation*}
Thus $q_s$ is the signed enthalpy $w_\delta$ of Sect.~\ref{sec:right-slope} at $\delta=s$. We extend $R_s$ by zero outside $\mathcal B$ and use $G$ only up to a little above the maximum enthalpy. Write $R=R_0$, $\Omega=\{R>0\}$ and $w=q_0|_\Omega$. Recall from~\eqref{eq:physical-fixedJ-energy} that $\mathcal F_J(\rho)$ is the energy at the rigid velocity $(J/I(\rho))Qx$.

\begin{theorem}[Critical nonlinear instability]\label{crit:main}
The critical star is nonlinearly unstable in the full axisymmetric strong physical topology of~Sect.~\ref{sec:physical}. There are reflection-symmetric compatible data converging to the critical state with the same mass and angular momentum and zero axial momentum and first moment. For $J=0$ the data may be chosen radial. Their initial inertial velocities are rigid and their densities $\rho_s$, for $s\downarrow0$, satisfy
\begin{equation}\label{crit:cubic}
 \mathcal F_J(\rho_s)-\mathcal F_J(R)=\tfrac16 c'_0M''_0s^3+o(s^3),\qquad c'_0M''_0<0 .
\end{equation}
Each corresponding solution leaves a fixed physical neighborhood in finite time within its strong existence interval.
\end{theorem}

With the same central-density normalization in~\eqref{eq:right-slope} and~\eqref{crit:cubic}, the two coefficients satisfy
\begin{equation}\label{eq:slope-cubic}
 \lambda'_+(0)=-\frac{6}{d_{\min}}
      \lim_{s\downarrow0}\frac{\mathcal F_J(\rho_s)-\mathcal F_J(R)}{s^3}.
\end{equation}
Here the derivative is taken along the equilibrium family and the energy is evaluated on the mass-preserving data of Theorem~\ref{crit:main}. The critical star has no spectrum in the open right half-plane in either linear realization. The departure in Theorem~\ref{crit:main} follows from the sign of the cubic energy difference.

Put $g=(\partial_s q_s)_{s=0}$. By~\eqref{eq:slope-input} and the properties of the continued maximum, we have
\[
 M'_0=0,\qquad M''_0<0,\qquad c'_0>0,\qquad
 q_s=q_0+s g+O_{C^1(\overline{\mathcal B})}(s^2).
\]
The signed enthalpy $q_0$ vanishes transversely on $\partial\Omega$ and has a negative exterior margin away from the surface. Near zero, $G(t)\asymp t^\alpha$ and $G'(t)=O(t^{\alpha-1})$ for $t>0$, where $\alpha=1/(\gamma-1)>1$. In the notation of Sect.~\ref{sec:B3}, set $f=f_*=G'(q_0)g$ and $\tau=-\partial_z R$. By Proposition~\ref{prop:B3-neutral} and the differentiated equilibrium identity,
\begin{equation}\label{crit:kernel}
 L_Jf=-c'_0\mathbf1,\quad L_J\tau=0,\quad
 \ker(Q_J|_{X_0})=\operatorname{span}\{f,\tau\}.
\end{equation}
The kernel is that of the restricted bilinear form. Both densities have zero mass. Reflection symmetry gives $\int z f=0$, and integration by parts gives $\int z\tau=-\int z\,\partial_zR=\int R=M_0$.

\subsection{Isolation at the critical mass}
\begin{lemma}\label{crit:iso}
In the uniform topology on the signed enthalpies on $\overline{\mathcal B}$, the critical star is isolated among centered axisymmetric rigid equilibria with continuous, compactly supported density, connected positive set, mass $M_0$ and angular momentum $J$.
\end{lemma}
\begin{proof}
We allow the mass to vary, use $c$ as parameter and impose the axial first moment as a scalar constraint. For $(q,\ell)\in C_{\rm ax}(\overline{\mathcal B})\times\R$ near $(q_0,0)$ we extend $G(q)$ by zero outside $\mathcal B$. Since $I(G(q))>0$ in a neighborhood of $q_0$, we can define
\begin{equation*}
 \mathcal H_c(q,\ell)=
 \left(q-\Npot G(q)-\frac{J^2r^2}{2I(G(q))^2}+c-\ell z,\ \int zG(q)\right).
\end{equation*}
This map is $C^1$ since $G$ is $C^1$ across zero. Write $a=G'(q_0)$, extended by zero outside the fluid. The derivative in $(q,\ell)$ at $(q_0,0,c_0)$ is
\[
 (v,l)\longmapsto
 \left(v-lz-\Npot(av)+\frac{\omega_0^2r^2}{I(R)}\int r^2av,\ 
       \int z a v\right).
\]
For the unperturbed system $v-lz=F$, $\int zav=\beta$, the inverse is
\[
 l=\frac{\beta-\int zaF}{\int z^2a},\qquad
 v=F+lz,\qquad \|v\|_\infty+|l|\le C(\|F\|_\infty+|\beta|).
\]
The derivative $D_{(q,\ell)}\mathcal H_{c_0}(q_0,0)$ is a compact perturbation of $(v,l)\mapsto(v-lz,\int z a v)$, an isomorphism since $\int z^2a>0$. Indeed, bounded densities have uniformly bounded, equicontinuous potentials, and the inertia correction has finite rank. For a kernel vector set $\sigma=av$. Since $a=1/h'(R)$ in $\Omega$, we have $\|\sigma\|_X^2=\int a v^2<\infty$ and
\begin{equation*}
 L_J\sigma=l z,\qquad \int z\sigma=0.
\end{equation*}
Pairing with $f$ and $\tau$ in turn gives
\begin{align*}
 -c'_0\int \sigma
 &=\langle L_J f,\sigma\rangle=\langle L_J\sigma,f\rangle=l\int zf=0,\\
 lM_0&=\langle L_J\sigma,\tau\rangle=\langle L_J\tau,\sigma\rangle=0 .
\end{align*}
Since $c'_0>0$ and $M_0>0$, we have $\int\sigma=0$ and $l=0$. Thus $L_J\sigma=0$ and~\eqref{crit:kernel} gives $\sigma=b f+d\tau$. Centering forces $dM_0=0$, and then $L_J(bf)=-bc'_0\mathbf1=0$ forces $b=0$. The first component of the derivative gives $v=0$ throughout the ball, including the vacuum. The Fredholm alternative proves invertibility. The implicit function theorem gives a unique nearby pair $(q,\ell)$ for each $c$ near $c_0$. As $c'_0\ne0$, the scalar map $s\mapsto c_s$ is a local diffeomorphism, so the known pairs $(q_s,0)$ exhaust these zeros.

To apply uniqueness to an arbitrary competing rigid star, we must know that $\rho=G(q)$ throughout $\mathcal B$. The geometric argument in the proof of Proposition~\ref{prop:physical-isolation} uses only connectedness, equal mass, transversality and the strict signs off the collar. Indeed, along a sequence $q\to q_0$ uniformly, the positive interior core must be occupied. Otherwise $\Delta q$ would be constant on that core, contradicting $\Delta q_0=2\omega_0^2-4\pi R$ there by testing against a difference of two bumps of equal integral. The exterior negative shell then confines the connected fluid. Since $0\le\rho\le G(q)$ and $\int\rho=M_0$, we have $\|G(q)-\rho\|_1\to0$. Hence $\rho\to R$ in $L^1$ with uniformly bounded densities. The Newton potential converges in $C^1$ by splitting the kernel and its gradient as in~\eqref{eq:physical-newton-gradient}. Convergence of the inertia and evaluation at a core point give $c\to c_0$ and then $q\to q_0$ in $C^1$. Strict monotonicity along each collar normal forces the unique zero of $q$ there to be the fluid boundary. This proves the required representation.

Thus the implicit function theorem places every nearby centered competitor in the known family. For small $|s|$, continuity gives $M''_{us}\le M''_0/2<0$ for $0\le u\le1$.
As $M'_0=0$,
\[
 M_s-M_0=s^2\int_0^1(1-u)M''_{us}\,du
 \le\tfrac14 M''_0 s^2 .
\]
Hence the mass constraint $M_s=M_0$ forces $s=0$.
\end{proof}

\subsection{Smoothing the critical displacement}
Take the compactly supported Lipschitz lift $\eta$ of Lemma~\ref{lem:critical-lift}. In the present notation~\eqref{crit:transport} reads
\[
 -\operatorname{div}(R\eta)=f,\qquad
 g+\nabla w\cdot\eta+P'(R)\operatorname{div}\eta=0
 \quad\text{a.e.\ in }\Omega.
\]
Let $S_\varepsilon$ denote convolution with $\varepsilon^{-3}K(\cdot/\varepsilon)$, where $K$ is smooth, radial, nonnegative, supported in the unit ball and of integral one. For $\tau_h v(x)=v(x-h)$ put
\[
 \omega_\eta(t)=\sup_{|h|\le t}\|\tau_h D\eta-D\eta\|_{L^2(\R^3)},\qquad
 \ell_s=\big(\omega_\eta(\sqrt s)+\sqrt s\big)^{1/4},\qquad
 \varepsilon=\sqrt s\,\ell_s .
\]
Translation continuity gives $\ell_s\to0$, while $\ell_s\ge s^{1/8}$, so $\varepsilon=o(\sqrt s)$ and $s/\varepsilon\le s^{3/8}\to0$. Set $\eta_\varepsilon=S_\varepsilon\eta$ and
\begin{equation*}
 Y=\Id+s\eta_\varepsilon,\qquad j_Y=\det DY,\qquad
 \rho_s(Y(x))=R(x)/j_Y(x)\quad(x\in\Omega).
\end{equation*}
Extend $\rho_s$ by zero outside $Y\Omega$. The map $Y$ is a global diffeomorphism for small $s>0$ since $\|s D\eta_\varepsilon\|_\infty=O(s)$ and the displacement has compact support. The radial smoothing kernel preserves the imposed symmetries, including full rotational equivariance in the radial case.
\begin{lemma}\label{crit:smooth}
As $s\downarrow0$,
\[
 \|Y-\Id\|_{H^3(\Omega)}=o(1),\qquad
 \|h(\rho_s)-q_s\|_{L^\infty(Y\Omega)}=o(s^{3/2}).
\]
\end{lemma}
\begin{proof}
Lipschitz continuity gives
\[
 \|s\eta_\varepsilon\|_{W^{1,\infty}}\le Cs,\qquad
 \|sD^2\eta_\varepsilon\|_\infty\le Cs/\varepsilon=o(1).
\]
Since $\int\partial_{ij}K=0$,
\[
 s\,\partial_{ijk}\eta_\varepsilon(x)=
 \frac{s}{\varepsilon^2}\int_{\R^3}\partial_{ij}K(y)
   \big(\partial_k\eta(x-\varepsilon y)-\partial_k\eta(x)\big)\,dy .
\]
For small $s$ we have $\varepsilon\le\sqrt s$. Minkowski's inequality gives
\[
 s\|D^3\eta_\varepsilon\|_2
 \le C\ell_s^{-2}\omega_\eta(\sqrt s)
 \le C\ell_s^2\longrightarrow0 .
\]
This proves the $H^3$ bound.

Set $A=\nabla w$ and $p=P'(R)$. These coefficients and $g$ are Lipschitz up to the boundary. In fact $\nabla p=(RP''(R)/P'(R))\nabla w$ is bounded by~\eqref{eq:eos}, and $p$ vanishes at the surface. We claim
\begin{equation}\label{crit:comm}
 \|g+A\cdot\eta_\varepsilon+p\,\operatorname{div}\eta_\varepsilon\|_{L^\infty(\Omega)}
 \le C\varepsilon .
\end{equation}
At points of distance greater than $\varepsilon$ from the boundary, subtract the convolution of the second equation in~\eqref{crit:transport}. The differences of $g,A,p$ over a displacement of length at most $\varepsilon$ are $O(\varepsilon)$, while $\eta$ and $D\eta$ are bounded. In the remaining collar $p=O(\varepsilon)$, and~\eqref{crit:transport} gives $g+A\cdot\eta=-p\,\operatorname{div}\eta=O(\varepsilon)$ almost everywhere. The estimates $\|\eta_\varepsilon-\eta\|_\infty\le C\varepsilon$ and $\|D\eta_\varepsilon\|_\infty\le C$ prove~\eqref{crit:comm} there as well.

Uniformly on $\Omega$,
\begin{align*}
 j_Y&=1+s\,\operatorname{div}\eta_\varepsilon+O(s^2),\\
 h(R/j_Y)&=w-sp\,\operatorname{div}\eta_\varepsilon+O(s^2),\\
 q_s(Y)&=w+s(g+A\cdot\eta_\varepsilon)+O(s^2).
\end{align*}
The first line follows from the determinant polynomial and boundedness of $D\eta_\varepsilon$. For the second, the first two derivatives of $h(R/j)$ in $j$ are $-P'(R/j)/j$ and $(P'(R/j)+(R/j)P''(R/j))/j^2$, uniformly bounded near $j=1$. The third uses $q_s=q_0+sg+O_{C^1}(s^2)$ from~\eqref{eq:slope-input}, the bounded Hessian of $q_0$ and the Lipschitz bound on $g$. Subtracting the last two identities and using~\eqref{crit:comm} yields
\[
 \|h(\rho_s)-q_s\|_{L^\infty(Y\Omega)}
 \le C(s\varepsilon+s^2)=o(s^{3/2}).
\]
\end{proof}

\subsection{The energy deficit and compatible initial data}
\begin{proof}[Proof of Theorem~\ref{crit:main}]
Write $D_s=Y\Omega$, $\Omega_s=\{R_s>0\}$ and $e_s=\rho_s-R_s$. For small $s$, $D_s\cup\Omega_s\Subset\mathcal B$. We use signed enthalpies only in $\mathcal B$ and extend the energy remainders by zero outside this ball. The mass of $\rho_s$ equals $M_0$ by construction. Define $\mathcal H(q)=\int_0^q G(t)\,dt$ and put $u=h(\rho_s)$. Differentiation for $q>0$ and evaluation at zero give $\Phi(G(q))=qG(q)-\mathcal H(q)$. Since $G(u)=\rho_s$, we obtain
\begin{align*}
 B_s&=\Phi(\rho_s)-\Phi(R_s)-q_s e_s\\
 &= \mathcal H(q_s)-\mathcal H(u)-G(u)(q_s-u).
\end{align*}
The identity also holds for $q_s<0$ since $G$ vanishes there. On $D_s$,
\[
 B_s=(q_s-u)^2\int_0^1(1-\theta)G'\big(u+\theta(q_s-u)\big)\,d\theta .
\]
Consequently $0\le B_s\le \tfrac12\|G'\|_\infty|q_s-u|^2$ and $|e_s|\le\|G'\|_\infty|q_s-u|$, even across zero. For $x$ in the missed shell $S_s=\Omega_s\setminus D_s$, $q_0(Y^{-1}x)\le0$, so
\[
 0<q_s(x)\le q_s(x)-q_0(Y^{-1}x)\le Cs
\]
by $\|Y^{-1}-\Id\|_\infty+\|q_s-q_0\|_\infty=O(s)$ and the Lipschitz bound on $q_0$. Thus $|q_0(x)|\le Cs$, and transversality confines $S_s$ to a collar of width $O(s)$. There $B_s=\mathcal H(q_s)$ and $|e_s|=G(q_s)$. Both vanish outside $D_s\cup\Omega_s$. Collar coordinates give
\begin{align*}
 |S_s|&\le\int_{\partial\Omega}\int_{-Cs}^{Cs}C'\,dt\,dS\le C''s,\\
 \int_{S_s}B_s&\le C|S_s|\int_0^{Cs}t^\alpha\,dt\le C's^{\alpha+2},\\
 \int_{S_s}|e_s|^2&\le C|S_s|\,s^{2\alpha}\le C's^{2\alpha+1}.
\end{align*}
Both $\alpha+2$ and $2\alpha+1$ exceed $3$. Since $D_s\subset\mathcal B$, Lemma~\ref{crit:smooth} gives
\[
 \int_{D_s}(B_s+|e_s|^2)
 \le C|\mathcal B|\,\|h(\rho_s)-q_s\|_{L^\infty(D_s)}^2=o(s^3).
\]
Adding the two regions yields $\int B_s+\|e_s\|_2^2=o(s^3)$.
The Newton kernel is square integrable on $\mathcal B^2$ and $I$ is a bounded linear functional on $L^2(\mathcal B)$. Thus $|\int e_s\Npot e_s|+|I(e_s)|^2\le C\|e_s\|_2^2=o(s^3)$. Put $I_s=I(R_s)$ and $\widehat I_s=I(\rho_s)$. Both tend to $I(R)>0$, since $R_s\to R$ uniformly and $\|e_s\|_2\to0$. Use
\[
 \widehat I_s^{-1}-I_s^{-1}+\frac{\widehat I_s-I_s}{I_s^2}
 =\frac{(\widehat I_s-I_s)^2}{\widehat I_s I_s^2}
\]
and the defining equation for $q_s$. The three parts of the energy difference are
\begin{align*}
 \int(\Phi(\rho_s)-\Phi(R_s))&=\int_{\mathcal B}q_s e_s+\int B_s,\\
 -\tfrac12\int(\rho_s\Npot\rho_s-R_s\Npot R_s)
 &=-\int e_s\Npot R_s-\tfrac12\int e_s\Npot e_s,\\
 \frac{J^2}{2\widehat I_s}-\frac{J^2}{2 I_s}
 &=-\tfrac12\omega_s^2 I(e_s)
     +\frac{J^2 I(e_s)^2}{2\widehat I_s I_s^2}.
\end{align*}
The middle line uses symmetry of the Newton kernel, and the last uses
$\widehat I_s-I_s=I(e_s)$.
The linear term in $e_s$ is $\int(q_s-\Npot R_s-\tfrac12\omega_s^2r^2)e_s=-c_s(M_0-M_s)$. We obtain
\begin{align*}
 &\mathcal F_J(\rho_s)-\mathcal F_J(R_s)+c_s(M_0-M_s)\\
 &\hspace{8mm}=\int B_s-\tfrac12\int e_s\Npot e_s
  +\frac{J^2(\widehat I_s-I_s)^2}{2\widehat I_s I_s^2}=o(s^3).
\end{align*}
Along the family of slowly rotating equilibria, $s\mapsto R_s$ is $C^1$ in the uniform norm and $R'_s=G'(q_s)q_s'$ vanishes off the fluid. The first variation is therefore
\[
 \frac{d}{ds}\mathcal F_J(R_s)
 =\int_{\mathcal B}\left(h(R_s)-\Npot R_s-\tfrac12\omega_s^2 r^2\right)R_s'\,dx
 =-c_s M_s'.
\]
Integration by parts cancels the endpoint term against the mass correction and yields
\begin{align*}
 \mathcal F_J(\rho_s)-\mathcal F_J(R)
 &=-\int_0^s c_tM_t'\,dt+c_s(M_s-M_0)+o(s^3)\\
 &=\int_0^s c'_t(M_t-M_0)\,dt+o(s^3)
 =\frac{c'_0 M''_0}{6}s^3+o(s^3).
\end{align*}
Indeed, $M_t-M_0=t^2\int_0^1(1-u)M''_{ut}\,du$ and $c'_t\to c'_0$, so only two parameter derivatives are needed. This proves~\eqref{crit:cubic} and, together with~\eqref{eq:right-slope}, also~\eqref{eq:slope-cubic}.

It remains to check compatibility in the strong topology. Put $\widehat\omega_s=J/\widehat I_s$, $B=\omega_0Q$ and $U=(\widehat\omega_s-\omega_0)QY$. The angular momentum is exactly $J$ and reflection gives centering. The axial velocity vanishes. In the variables of~\eqref{eq:reconstruct}, with $v(Y)=U+BY$ at the initial time,
\begin{align*}
 \int_{D_s}\rho_s v\cdot Qx
 &=\widehat\omega_s\int_\Omega R|QY|^2
 =\widehat\omega_s\widehat I_s=J,\\
 \int_{D_s}x_3\rho_s(x)\,dx&=\int_\Omega RY_3=0,\qquad
 \int_{D_s}\rho_s v\cdot e_z=\widehat\omega_s\int_\Omega R\,QY\cdot e_z=0.
\end{align*}
Moreover $DU(DY)^{-1}=(\widehat\omega_s-\omega_0)Q$.
Since $DU(DY)^{-1}$ is skew and $P(\rho_s)$ has zero trace, the traction condition holds. Define the relative acceleration by
\begin{equation*}
 V=-2BU-B^2Y+(\nabla\Npot\rho_s)\circ Y-(DY)^{-T}\nabla h(R/j_Y).
\end{equation*}
Indeed, $\nabla P(\rho_s)=\rho_s\nabla h(\rho_s)$ in the fluid. When we integrate by parts against $\varphi\circ Y^{-1}$, the surface term vanishes, so
\begin{equation*}
 \int S_p(Y):D\varphi
 =-\int_\Omega R(DY)^{-T}\nabla h(R/j_Y)\cdot\varphi\,.
\end{equation*}
This gives~\eqref{eq:weak} with $U_t=V$. We have $U\to0$ in $H^2$ and
\begin{equation*}
 \nabla h(R/j_Y)=\frac{P'(R/j_Y)}{P'(R)}\nabla w
                     -P'(R/j_Y)\nabla\log j_Y .
\end{equation*}
The bound on $\rho P''(\rho)/P'(\rho)$ implies
\[
 \left|\log\frac{P'(R/j_Y)}{P'(R)}\right|\le C|\log j_Y|\le Cs
 \quad\text{in }\Omega .
\]
In fact these bounds follow directly from
\begin{align*}
 \log P'(R/j_Y)-\log P'(R)
   &=-\int_0^{\log j_Y}\frac{Re^{-u}P''(Re^{-u})}{P'(Re^{-u})}\,du,\\
 \partial_i\log j_Y&=\Tr\big((DY)^{-1}\partial_i DY\big),\\
 \|\nabla\log j_Y\|_\infty
 &\le C\|(DY)^{-1}\|_\infty\,s\|D^2\eta_\varepsilon\|_\infty
 \le C's/\varepsilon=o(1).
\end{align*}
Thus the ratio tends uniformly to one. In particular,
\begin{align*}
 |\widehat I_s-I(R)|&=\left|\int_\Omega R\big(|QY|^2-|Qx|^2\big)\right|
 \le M_0\|Y-\Id\|_\infty\big(\|Y\|_\infty+\|\Id\|_\infty\big)
 \le Cs,\\
 \|U\|_{H^2}&\le\frac{|J|\,|\widehat I_s-I(R)|}{\widehat I_s I(R)}\|Y\|_{H^2}
     \le Cs,\\
 \|(DY)^{-T}\nabla h(R/j_Y)-\nabla w\|_\infty
 &\le C\left(s+\|\nabla\log j_Y\|_\infty\right)
 \le C'(s+s/\varepsilon)=o(1).
\end{align*}
The zero extensions satisfy $\|\rho_s-R\|_\infty=O(s)$ by Lipschitz continuity of $R$ and the global change of variables. On the common bounded ball, local integrability of $|x|^{-2}$ gives $\|\nabla\Npot(\rho_s-R)\|_\infty\to0$. Uniform continuity of $\nabla\Npot R$ and $Y\to\Id$ uniformly then give $(\nabla\Npot\rho_s)\circ Y\to\nabla\Npot R$ uniformly on $\Omega$. Since $(DY)^{-T}\to I$ uniformly, the limiting acceleration is $-B^2x+\nabla\Npot R-\nabla w=0$ by the critical equilibrium identity. Thus $V\to0$ in $L^2_R$. Together with Lemma~\ref{crit:smooth} this proves strong convergence of the compatible triples.

Fix a sufficiently small physical neighborhood as in Propositions~\ref{prop:physical-restart}, \ref{prop:physical-energy} and~\ref{prop:physical-limit}, using Lemma~\ref{crit:iso}. For all sufficiently small $s>0$ the constructed data belong to this neighborhood. A solution staying there throughout its maximal strong interval would extend globally and have $E(t)\to\mathcal F_J(R)$. This contradicts energy dissipation since $E(0)=\mathcal F_J(\rho_s)<\mathcal F_J(R)$ by~\eqref{crit:cubic}. Thus each solution leaves in finite time. The energy gap tends to zero with $s$, so the fixed-gap bound of Proposition~\ref{prop:physical-limit} gives no rate here.
\end{proof}
%============================================================================
\section{Growth as the shear viscosity vanishes}\label{sec:secular}

In Theorem~\ref{thm:right-slope} we varied the star at fixed viscosities. We now fix a rotating star with one growing viscous mode and a positive inviscid form modulo axial translation. We let the shear viscosity tend to zero while its product with the bulk viscosity tends to a finite nonnegative limit. In~\eqref{eq:index-K} the toroidal resolvent depends on the ratio of the growth rate to the shear viscosity. A variational threshold determines the limit of this ratio.

\subsection{A variational threshold for the growth rate}

Fix a star as in Corollary~\ref{cor:viscous-inviscid}, on the decreasing side of the continued maximum. Thus $J\ne0$ is small, $\mu>\mu_*^J$ and $n^-(Q_J|_{X_0})=1$. The equilibrium is independent of viscosity since its strain vanishes. Write $L$ for the equatorial radius and $r$ for cylindrical radius. For densities extended by zero let
\begin{equation*}
 m_f(r)=\int_0^r u\int_\R f(u,z)\,dz\,du .
\end{equation*}
As in~\cite[Section 7, proof of Theorem 1.3]{source}, we restrict the interval so that the inviscid form satisfies
\begin{equation}\label{eq:sec-ep}
 Q_{\rm EP}[\sigma]=Q_0[\sigma]+8\pi\omega^2\int_0^L\frac{m_\sigma^2}{m_R'}\,dr
 \ge0\quad(\sigma\in X_0),\qquad
 \ker(Q_{\rm EP}|_{X_0})=\R\partial_zR .
\end{equation}
All forms in this section are real, with $Q_0[\sigma]=\langle L_0\sigma,\sigma\rangle$. The proof uses both assertions in~\eqref{eq:sec-ep}.

We record a bound at the two endpoints of the column integral. Put $a_R=1/h'(R)$ in the fluid and extend it by zero. For $\sigma\in X_0$, Cauchy--Schwarz and zero mass give
\[
 |m_\sigma(r)|^2\le \frac{\|\sigma\|_X^2}{2\pi}
 \min\left\{\int_0^r u\int_\R a_R(u,z)\,dz\,du,\
             \int_r^L u\int_\R a_R(u,z)\,dz\,du\right\}.
\]
At the axis the first integral is $O(r^2)$ and $m_R'(r)\asymp r$.
Strict convexity and equatorial symmetry place all fluid points with $r$ close to $L$ near the equatorial circle. There $-\partial_r w\ge c>0$ by transversality. Hence $-\partial_r R\ge c a_R$ almost everywhere in this outer cylindrical region, also for the zero extension. Integration at fixed $z$ bounds the second integral by
\[
 \frac{L}{c}\int_\R R(r,z)\,dz=\frac{L}{cr}m_R'(r).
\]
Since $m_R'$ is continuous and strictly positive on $(0,L)$, the quotient $m_\sigma^2/m_R'$ is bounded by $C\|\sigma\|_X^2$ throughout this interval.

In the strain identity of Lemma~\ref{lem:weighted-korn}, separate the two viscosity coefficients by writing
\begin{equation*}
 d_s[u]=2\int|\dev e(u)|^2,\qquad d_b[u]=\int|\operatorname{div}u|^2,\qquad
 d=\nu_s d_s+\nu_b d_b .
\end{equation*}
Write $D_1$ for the toroidal operator at unit shear viscosity. Toroidal fields have zero divergence by axisymmetry, first for smooth fields off the axis and then in $L^2$ by approximation. Hence $D_{\rm t}=\nu_sD_1$ on the same operator domain. Put $E=\{\eta\in V_{\rm m}:\int R\eta_z=0\}$. For $a>0$ and $0\le b<\infty$ define
\begin{align}
 B_a[\eta]&=Q_0[C\eta]+4\omega^2
    \big(a(a+D_1)^{-1}J_{\rm t}\eta,J_{\rm t}\eta\big)_H,\notag\\
 A(b)&=\sup\{a>0:\ \exists\,\eta\in E,\ B_a[\eta]+ab\,d_b[\eta]<0\},
 \qquad a_*=A(0).
 \label{eq:sec-threshold}
\end{align}
Here $d_b$ always denotes the unit bulk form, independent of the scalar $b$.

\begin{theorem}[Vanishing shear viscosity with a finite viscosity product]\label{thm:sec-limit}
For this fixed star satisfying~\eqref{eq:sec-ep}, $A$ is continuous and nonincreasing on $[0,\infty)$, with $0<A(b)\le A(0)=a_*<\infty$. The unique positive eigenvalue satisfies
\begin{equation}\label{eq:sec-result}
 \frac{\lambda(\nu_s,\nu_b)}{\nu_s}\longrightarrow A(b)
 \qquad(\nu_s\downarrow0,\ \nu_b>0,\ \nu_s\nu_b\to b<\infty).
\end{equation}
The ratio $\lambda/\nu_s$ increases strictly whenever $\nu_s$ decreases strictly and $\nu_s\nu_b$ does not increase. This includes fixed positive bulk viscosity and fixed positive $\nu_b/\nu_s$.
\end{theorem}

\begin{lemma}\label{lem:sec-root}
Put $a_\nu=\lambda(\nu_s,\nu_b)/\nu_s$. The form
\begin{equation}\label{eq:sec-scale}
 K_{\nu,a}[\eta]=B_a[\eta]+\nu_s^2\big(a d_s[\eta]+a^2\|\eta\|_H^2\big)
                         +\nu_s\nu_b a d_b[\eta]
\end{equation}
on $E$ has a negative direction exactly for $0<a<a_\nu$. At $a_\nu$ it has a nonzero kernel.
\end{lemma}
\begin{proof}
Substitute~$s=\nu_s a$ and~$D_{\rm t}=\nu_sD_1$ in~\eqref{eq:index-K}. Writing~$\eta=\eta_c+t e_z$ with~$\eta_c\in E$ adds only~$s^2t^2M$, since~$L_0Ce_z=-L_0\partial_zR=0$, $J_{\rm t}e_z=0$ and~$e(e_z)=0$. The crossing argument in Theorem~\ref{thm:direct-index} therefore applies on~$E$, with initial index one and a single drop at~$a_\nu$.
\end{proof}

\subsection{A lower bound from the inviscid column energy}

\begin{lemma}\label{lem:sec-finite}
For every finite $b\ge0$ the set defining $A(b)$ is nonempty, and the set defining $A(0)$ is bounded above.
\end{lemma}
\begin{proof}
The index-one hypothesis and the translation kernel of $Q_J$ give a negative direction in $X_{0,c}$ by subtracting a multiple of $Ce_z$ to enforce centering. Lemma~\ref{lem:physical-dense-range} then gives a fixed $\eta\in E$ with $Q_J[C\eta]<0$. By the spectral theorem, $a(a+D_1)^{-1}$ converges strongly to the rigid rotation projection as $a\downarrow0$. As in~\eqref{eq:index-limit}, for this fixed test
\[
 B_a[\eta]+ab\,d_b[\eta]\longrightarrow Q_J[C\eta]<0
\]
for each finite $b\ge0$. This proves nonemptiness. Since $d_b\ge0$, it suffices to bound the set for $b=0$.

If the set were unbounded, take~$a_n\to\infty$ and~$\eta_n\in E$ with~$B_{a_n}[\eta_n]<0$. Then~$\sigma_n=C\eta_n\ne0$. Normalize~$\|\sigma_n\|_X=1$ and pass to~$\sigma_n\rightharpoonup\sigma$ in~$X$. Mass and axial moment are continuous since~$1/h'(R)$ is bounded, so~$\sigma\in X_{0,c}$. Compactness of the Newton form from~\eqref{eq:index-compact} gives
\begin{equation*}
 Q_0[\sigma_n]\longrightarrow 1-\|\sigma\|_X^2+Q_0[\sigma]\,.
\end{equation*}

Put~$u_n=J_{\rm t}\eta_n$ and~$T_n=I_{H_{\rm t}}+D_1/a_n$. For fixed~$v\in V_{\rm t}=D(T_n^{1/2})$, expanding~$\|T_n^{-1/2}u_n-T_n^{1/2}v\|_H^2\ge0$ gives
\begin{equation*}
 (T_n^{-1}u_n,u_n)_H\ge2(u_n,v)_H-\|v\|_H^2-a_n^{-1}d_s[v]\,.
\end{equation*}
Choose $v=g(r)e_\theta$ for $g\in C_c^\infty(0,L)$ and put $F(r)=\int_0^r g(s)\,ds$. The zero trace of $R\eta_n$ gives
\begin{align*}
 (u_n,v)_H&=\int R\eta_n\cdot\nabla F
 =\int\sigma_n F\longrightarrow\int\sigma F
 =-2\pi\int_0^L m_\sigma g\,dr,\\
 \|v\|_H^2&=2\pi\int_0^L m_R' g^2\,dr .
\end{align*}
Indeed~$F$ is constant near each endpoint and defines a continuous functional on~$X$. The absolutely continuous primitive~$m_\sigma$ vanishes at both endpoints by zero mass. Taking the lower limit for fixed~$g$, then the supremum, gives
\begin{align*}
 \liminf_n(T_n^{-1}u_n,u_n)_H
 &\ge 2\pi\sup_g\int_0^L(-2m_\sigma g-m_R'g^2)\,dr\\
 &=2\pi\int_0^L\frac{m_\sigma^2}{m_R'}\,dr .
\end{align*}
For the equality, the bound following~\eqref{eq:sec-ep} gives $g_*=-m_\sigma/m_R'\in L^2((0,L),m_R'\,dr)$. Completing the square subtracts $\int_0^L m_R'|g-g_*|^2\,dr$ from the optimum. Truncation to compact subintervals followed by smooth approximation there makes this error arbitrarily small. The tests are fixed before taking the lower limit in $n$.

Multiplication by $4\omega^2$ now yields
\begin{equation*}
 0\ge\liminf_n B_{a_n}[\eta_n]\ge 1-\|\sigma\|_X^2+Q_{\rm EP}[\sigma].
\end{equation*}
Both terms on the right are nonnegative. Equality forces $\|\sigma\|_X=1$ and $\sigma\in\R\partial_zR$ by~\eqref{eq:sec-ep}. The axial moment is continuous on $X$, and
\begin{equation*}
 \int z\sigma=\lim_n\int z C\eta_n=\lim_n(\eta_n,e_z)_H=0,\qquad
 \int z\partial_zR=-\int R=-M\ne0
\end{equation*}
by the zero trace of $R$. This is impossible.
\end{proof}

\begin{proof}[Proof of Theorem~\ref{thm:sec-limit}]
For each fixed $\eta$, the spectral theorem makes $B_a[\eta]$ continuous and nondecreasing in $a>0$ because the multiplier $a/(a+t)$ has these properties for $t\ge0$ and is bounded by one. Thus the set in~\eqref{eq:sec-threshold} is exactly $(0,A(b))$. It is open by strict negativity on a fixed test and downward closed by monotonicity. Lemma~\ref{lem:sec-finite} and $d_b\ge0$ give $0<A(b)\le A(0)<\infty$, and $A$ is nonincreasing.

Let $b_\nu=\nu_s\nu_b\to b$ as $\nu_s\downarrow0$. For $0<a<A(b)$ take a fixed $\eta$ with $B_a[\eta]+ab\,d_b[\eta]<0$. Then
\[
 K_{\nu,a}[\eta]\longrightarrow B_a[\eta]+ab\,d_b[\eta]<0 .
\]
By Lemma~\ref{lem:sec-root}, $a_\nu>a$ eventually. For $a>A(b)$ choose $A(b)<a'<a$. Eventually $ab_\nu\ge a'b$, since $ab>a'b$ if $b>0$ and $b_\nu\ge0$ if $b=0$. Consequently, as forms on $E$,
\[
 K_{\nu,a}\ge B_a+ab_\nu d_b\ge B_{a'}+a'b\,d_b\ge0.
\]
Hence $a_\nu\le a$ eventually. These bounds prove~\eqref{eq:sec-result} for every finite $b\ge0$, including approach from below when $b>0$.

For an arbitrary sequence $b_n\to b$ in $[0,\infty)$, the same fixed negative test gives $A(b_n)>a$ eventually for every $0<a<A(b)$. For $a>A(b)$ the intermediate choice $a'$ gives $B_a+ab_n d_b\ge B_{a'}+a'b\,d_b\ge0$ eventually, hence $A(b_n)\le a$. This proves continuity, including at zero.

Finally let $\widetilde\nu_s<\nu_s$ and $\widetilde\nu_s\widetilde\nu_b\le\nu_s\nu_b$, with all viscosities positive. On a nonzero kernel vector $\eta_\nu$ of $K_{\nu,a_\nu}$, formula~\eqref{eq:sec-scale} gives
\[
 K_{\widetilde\nu,a_\nu}[\eta_\nu]
 \le(\widetilde\nu_s^2-\nu_s^2)a_\nu^2\|\eta_\nu\|_H^2<0.
\]
Lemma~\ref{lem:sec-root} gives $a_{\widetilde\nu}>a_\nu$.
\end{proof}

The case $b=0$ covers both fixed bulk viscosity and simultaneous vanishing of the viscosities at arbitrary relative rates. Although the toroidal multiplier tends strongly to the identity on each fixed vector as $a\to\infty$, Lemma~\ref{lem:sec-finite} uses varying displacements with only the densities normalized. The column tests pass to the limit through the densities alone.

%============================================================================
\section{A softened equation of state}
\label{sec:eos-application}

We apply the preceding results to the first pressure law in~\cite[Example 5.7, (5.29)]{source},
\begin{equation}\label{eq:softened-EOS}
 P(\rho)=K\rho^{5/3}(1+\rho/\rho_c)^{-5/12},
 \qquad K,\rho_c>0.
\end{equation}
The pressure estimates use the asymptotic behavior of $P$ near vacuum and its regularity at positive densities. The location and nondegeneracy of the first mass maximum depend on the full spherical family.

\begin{proposition}\label{prop:softened-EOS}
The law \eqref{eq:softened-EOS} satisfies the base EOS hypothesis and
$\mathsf E_L$ for every finite integer $L\ge4$, with $\gamma=5/3$ and
$a_0=1$. Its enthalpy satisfies
\begin{equation}\label{eq:softened-enthalpy}
 h(\rho)=\frac{5K}{2}\rho^{2/3}
 \left(1-\frac{4\rho}{15\rho_c}+O(\rho^2)\right),
 \qquad \rho\downarrow0,
\end{equation}
where the constant in the remainder depends on $\rho_c$.
Consequently the vacuum exponent is $\alpha=3/2$.
\end{proposition}

\begin{proof}
With $x=\rho/\rho_c$,
\begin{equation}\label{eq:softened-positive}
 \frac{\rho P'(\rho)}{P(\rho)}
 =\frac53-\frac5{12}\frac{x}{1+x}
 =\frac{20+15x}{12(1+x)}>0.
\end{equation}
In particular $P'>0$ on $(0,\infty)$ and $P(0)=P'(0)=0$.
Put $\psi(y)=((1+y)^{-5/12}-1)/y$, analytic at zero. The two errors are
\[
 \begin{aligned}
 P-K\rho^{5/3}&=(K/\rho_c)\rho^{8/3}\psi(x),\\
 P-K\rho_c^{5/12}\rho^{5/4}&=K\rho_c^{17/12}\rho^{1/4}\psi(1/x).
 \end{aligned}
\]
For $y=x^{\pm1}$ and $F_0=\psi$, differentiation gives
\[
 \partial_\rho^j(\rho^d F_0(y))=\rho^{d-j}F_j(y),\qquad
 F_{j+1}=(d-j)F_j\pm yF_j'.
\]
Thus the derivatives of order $j$ are $O(\rho^{8/3-j})$ at zero
and $O(\rho^{1/4-j})$ at infinity, respectively, proving in particular
the bounds in Definition~\ref{def:B0-family}. Finally,
\[
 h'(\rho)=P'(\rho)/\rho
 =\tfrac{5K}3\rho^{-1/3}-\tfrac{10K}{9\rho_c}\rho^{2/3}
    +O(\rho^{5/3}).
\]
Integration gives~\eqref{eq:softened-enthalpy} and $G(w)\asymp w^{3/2}$ as $w\downarrow0$.
\end{proof}

\begin{proposition}\label{prop:soft-analytic}
Assume the fixed-star hypotheses of Sect.~\ref{sec:intro-fixed}
with one of the laws~\eqref{eq:softened-EOS}, \eqref{eq:many-eos}
or $P(\rho)=K\rho^\gamma$, $K>0$, $6/5<\gamma<2$.
Near this equilibrium the compatibility chart and the map from the
initial free coordinates to the short-time path in the norms
of~\eqref{eq:localbound} are real analytic. If $m>0$, so are the
material graph, its compatible lift and the exact parametrizations
of Theorem~\ref{thm:fast-band} for $2\lambda_f>\Lambda$.
In particular this includes the normalized curve for $m=1$.
\end{proposition}
\begin{proof}
Write $P(s)=Ks^\gamma(1+s/\rho_c)^{-\theta}$, where
$\theta=5/12$ or $1/2$ for the softened laws ($\gamma=5/3$), and
$\theta=0$ for a pure power. For complex $j$ with $|j-1|\le r<1/2$,
$r>0$, put
\[
 H(w,j)=\widetilde H(G(w),j),\qquad
 \widetilde H(s,j)=Ks^\gamma j^{1-\gamma}
              (1+s/(\rho_c j))^{-\theta}.
\]
The two bases involving $j$ have positive real part. The principal
powers are holomorphic in $j$, and
$|\partial_s^i\widetilde H|\le C s^{\gamma-i}$ for
$0<s\le\|R\|_\infty$ and $0\le i\le2$.
Near zero, $G\asymp w^\alpha$, $G'=1/h'(G)=O(w^{\alpha-1})$
and $G''=-h''(G)(G')^3=O(w^{\alpha-2})$. Since
$\alpha\gamma=\alpha+1$, the chain rule gives
\[
 |H|\le Cw^{\alpha+1},\qquad
 |H_w|\le Cw^\alpha,\qquad
 |H_{ww}|\le Cw^{\alpha-1}.
\]
Cauchy's estimate for $H=\sum_{n\ge0}h_n(w)(j-1)^n$ yields
$|h_n^{(i)}(w)|\le Cr^{-n}w^{\alpha+1-i}$ for $0\le i\le2$.
Since $\alpha>1$, the zero extensions are $C^2$.
At the fixed enthalpy,
\[
 D^2(h_n(w))=h_n''(w)Dw\otimes Dw+h_n'(w)D^2w,\qquad
 \|h_n(w)(j-1)^n\|_{H^2}\le C(C_A\|j-1\|_{H^2}/r)^n
\]
with $C_A$ bounding multiplication and the embedding into $L^\infty$.
For $F=I+D\xi$, $\xi=Y-\Id$, the determinant $j=\det F$ satisfies
$\|j-1\|_{H^2}\le C\sum_{i=1}^3\|\xi\|_{H^3}^i$.
Thus both the series for $H$ and $F^{-T}=\sum_{n\ge0}(-(D\xi)^T)^n$
converge normally on a small ball, proving analyticity of
$S_p(Y)=H(w,j)F^{-T}$.

Lemma~\ref{packet:gravity} and the geometric inverse series for~\eqref{eq:W-static} give analytic static recovery in both norms. These series and their derivatives converge absolutely on smaller balls. On paths the same estimates apply with the coefficient norm replaced by its time supremum. Each term linear in $W$ uses one factor in $C H\cap L^2H^1$.
For example, let $T(f,G)$ and $B_Y$ be the reference inverse and
perturbation of Lemma~\ref{lem:W-equiv}. With the external source set
to zero, the static equation reads
\[
 U=\sum_{n=0}^\infty(-B_Y)^n
 T\big(R(W+\mathcal G(Y)),\mathcal P_0(Y)\big).
\]
The simultaneous operator bound in $H^2$ and $H^3$ implies, for
$\sigma=C\|\xi\|_{CH^3}<1/2$,
\begin{align*}
 \|B_Y^nT(RW,0)\|_{CH^2}
 &\le C_0\sigma^n\|W\|_{CH},\\
 \|B_Y^nT(RW,0)\|_{L^2H^3}
 &\le C_0\sigma^n\|W\|_{L^2H^1}.
\end{align*}
For the other two terms use the same estimates with
$\|R\mathcal G(Y)\|_{CH^1}+\|\mathcal P_0(Y)\|_{CH^2}$ in place of
the $W$ norms, since $T_*\le1$. For the quadratic viscous term in~\eqref{eq:W-map} we use
$\|Dv\,Dz\|_{L^2_tL^2_x}\le C\sqrt{T}\|v\|_{CH^2}\|z\|_{CH^2}$
as in the proof of Theorem~\ref{thm:local}. In particular, $\mathcal F'(Y)U$ is analytic into $L^2\mathcal V^*$ by the convergent differentiated series for $\mathcal F$ and the bound $U\in L^2H^3$. To see convergence of this derivative series, write
$\mathcal F(\Id+\xi)=\sum_{n\ge1}\mathcal F_n[\xi,\ldots,\xi]$
with symmetric $n$-linear coefficients of norm $\le C L^n$ from
$(H^3)^n$ to $\mathcal V^*$. Such a bound follows from the Cauchy
estimate for the homogeneous polynomials and polarization, absorbing
$n^n/n!\le e^n$ into $L^n$. Then for $L\|\xi\|_{CH^3}<1$,
\[
 \sum_{n\ge1}n\|\mathcal F_n[\xi,\ldots,\xi,U]\|_{L^2\mathcal V^*}
 \le\frac{CL}{(1-L\|\xi\|_{CH^3})^2}\|U\|_{L^2H^3}.
\]
The remaining term $(\mathcal A_{\Id}-\mathcal A_Y)W$ is analytic
by multiplication of the analytic $CH^2$ matrix coefficient by
$DW\in L^2_tL^2_x$. Composing with the bounded solution operator
$\mathcal S$ and time integration gives analyticity of $\mathcal T_d$.
The derivative of $x-\mathcal T_d(x)$ in $x$ at the origin has the bounded inverse proved in Theorem~\ref{thm:local}. The analytic implicit function theorem therefore gives analytic dependence of $(Y-\Id,W)$ in $\mathcal B_T$ on the free data. Static recovery gives $U$ in $CH^2\cap L^2H^3$ and subtraction gives $V=cU-W$ in $\mathcal W_T$, both analytically in the same data. Evaluation at any fixed time gives an analytic time map.

Write $F_\tau(x)=\sum_{n\ge1}F_n(x)$ for the time map with homogeneous polynomials bounded by $C L^n\|x\|^n$, using a smaller ball of complex convergence. Since
\[
 \sup_{k<0}e^{-\beta k\tau}\|F_n(x_k)\|
 \le C L^n\|x\|_\beta^n\sup_{k<0}e^{(n-1)\beta k\tau}
 \le C L^n\|x\|_\beta^n,
\]
the map~\eqref{eq:sequence-inverse} is analytic with the same invertible derivative as before. In fact, for given $a$ one solves $\mathscr H(x)=(a,0)$ and
projects $(I-P)x_0$ to obtain the graph function. Both evaluation at
$k=0$ and this projection are bounded linear maps. Composition with
the static recovery and $V=cU-W$ gives the analytic lift.

For a band as in Theorem~\ref{thm:fast-band}, the same argument
applies with its spectral projection and decay weight. The fast
coordinates $\zeta$ are bounded linear functionals of the lift with
invertible differential on the graph at zero. Their vector field
$D_f \zeta+N_f(\zeta)$ is analytic by the projected weak equations, since
all pairings use fixed tests and the stresses and gravity are
analytic. Extend it holomorphically to a small complex ball. For
$\Lambda/2<\gamma_1<\lambda_f$, shrink the ball so that
$|N_f(\zeta)|\le(\lambda_f-\gamma_1)|\zeta|$. Taking the real part of
the Hermitian pairing with the solution gives
\[
 \tfrac12\partial_t|Z(t,\zeta)|^2\ge\gamma_1|Z(t,\zeta)|^2,\qquad
 |Z(t,\zeta)|\le e^{\gamma_1t}|\zeta|\quad(t\le0).
\]
Thus the negative-time flow exists in this ball and is holomorphic
in its initial value for each $t\le0$. Since $N_f$ vanishes to
second order, the integrand in~\eqref{eq:fast-amplitude} is bounded
by $C|\zeta|^2e^{(2\gamma_1-\Lambda)t}$. Local uniform convergence
gives a holomorphic amplitude with identity differential at zero.
Its inverse gives the real analytic parametrization on restriction
to real data. For $m=1$ it agrees with the normalized curve by the
limit in~\eqref{B1i:normalized-asymptotic} for the same eigenvector.
\end{proof}

\subsection{Instability at and beyond the continued mass maximum}

Let~$M_0(\mu)$ be the mass of the spherical star with central density~$\mu$. The slow-rotation argument uses the following condition on the spherical mass curve.
\begin{equation}\label{eq:softened-mass-hypothesis}
 \begin{gathered}
 \text{there is }\mu_*>0\text{ such that }\quad
 M_0'(\mu)>0\ (0<\mu<\mu_*),\\
 M_0'(\mu_*)=0,\qquad M_0''(\mu_*)<0.
 \end{gathered}
\end{equation}
For the pressure law~\eqref{eq:softened-EOS}, we have $M_0(\mu)\sim C_0\mu^{1/2}$ at zero and $M_0(\mu)\sim C_\infty\mu^{-1/8}$ at infinity, with positive constants $C_0,C_\infty$ (Lemma~\ref{soft:lem:shoot} below). Thus the mass attains a positive interior maximum. Condition~\eqref{eq:softened-mass-hypothesis} also requires that the first stationary point be a maximum with strictly negative second derivative.

\begin{corollary}\label{cor:softened-application}
For every $K,\rho_c>0$, condition~\eqref{eq:softened-mass-hypothesis} holds for
\eqref{eq:softened-EOS}. In the center-normalized family of slowly
rotating equilibria at fixed angular momentum in~\cite{source}, choose
a star in~\eqref{eq:parameter-regime} on the decreasing side of
the continued maximum at fixed $J=\kappa$.
Its real unstable space has dimension one.
Theorems~\ref{B2:manifold} and~\ref{B1i:normalized-curve} give the local
unstable manifold and the normalized one-mode curve, both real analytic
in material coordinates by Proposition~\ref{prop:soft-analytic}.
Corollary~\ref{B1i:kinetic-escape} gives kinetic escape, and
Proposition~\ref{prop:curve-energy} gives the energy expansion for both signs of the amplitude.
For sufficiently small nonzero $\kappa$, there is a
$\delta_\kappa>0$ such that the equilibria with
$\mu_*^\kappa<\mu\le\min(\mu_*^\kappa+\delta_\kappa,\mu_+)$ are also
spectrally stable under axisymmetric perturbations of the inviscid system.
\end{corollary}

\begin{proof}
Theorem~\ref{soft:thm:first} in Appendix~\ref{sec:curvature} proves the mass condition. Proposition~\ref{prop:softened-EOS} verifies every finite pressure
hypothesis. In particular, \cite[Hypothesis 1.1]{source} holds.
By~\cite[Lemma 5.2]{source}, $\mu_*<\mu_e$ in the notation of
Sect.~\ref{sec:intro-family}. Since $M_0''(\mu_*)<0$ and $M_0$ is
$C^2$, we may choose the interval in that section with no other critical
point. Propositions~5.3--5.5 and Appendix~B of~\cite{source} give a
family of slowly rotating equilibria with a transverse physical vacuum. The support is bounded and connected. Its boundary and the interior
enthalpy up to the boundary are $C^{3,\beta}$ for $0<\beta<1/2$,
and the outward normal derivative of the enthalpy is strictly negative. Thus the family meets the geometric hypotheses of our local theory.
Theorems~1.1 and~1.2 of~\cite{source} give $n^-(Q_J|_{X_0})=1$. By Theorem~\ref{thm:intro-index}, the strong generator therefore has a single positive, algebraically simple eigenvalue, so the nonlinear results apply. The assertion of inviscid spectral
stability follows from~\cite[Theorem 1.3]{source}.
All nonlinear neighborhoods and constants concern the selected star and
fixed positive viscosities.
\end{proof}

At the continuation of this spherical maximum for small $|J|$,
including $J=0$, Theorem~\ref{crit:main} gives nonlinear instability.
On the decreasing side, Theorem~\ref{thm:right-slope} gives the
one-sided slope at the maximum for fixed viscosities. If instead
we fix a star on this side with $J\ne0$ in the interval where
\eqref{eq:sec-ep} holds, Theorem~\ref{thm:sec-limit} gives
$\lambda/\nu_s\to A(b)$ as $\nu_s\downarrow0$ and
$\nu_s\nu_b\to b\in[0,\infty)$.
%============================================================================
\section{Spherical stars and large unstable manifolds}\label{sec:radial}

At a static spherical star every growing axisymmetric mode is radial.
We extend this symmetry to the entire local unstable manifold, then
compare the growth rate, the time of departure and the initial energy
with the radial instability theorem of Jang and Tice~\cite{jt}.
Finally, we construct high-dimensional unstable manifolds for a
second softened pressure law and follow them to small angular momentum.
In this section $s=|y|$ denotes the reference spherical radius,
$L$ the surface radius of a spherical star and $e_s=y/s$.

\subsection{Radial symmetry of the unstable manifold}

\begin{proposition}\label{prop:radiality}
Under the fixed-star hypotheses, suppose $J=0$ and $R$ is spherical on $B_L$. Every unstable eigenvector is radial. If $m>0$, the normalized material graph and all its physical states are radial.
\end{proposition}
\begin{proof}
The form $Q_0$ is nonnegative on densities with zero spherical average, as in~\cite[preprint, p.~39, (3.44) and the following count]{lz}. To see this directly, the Newton operator on each spherical harmonic of degree $\ell$ has kernel
\begin{equation*}
 K_\ell(s,t)=\frac{4\pi}{2\ell+1}\frac{\min(s,t)^\ell}{\max(s,t)^{\ell+1}}
 \quad\text{with measure }d\mu(t)=t^2\,dt .
\end{equation*}
Indeed the radial Green function is regular at zero and decays at infinity, with powers $s^\ell,s^{-\ell-1}$ on the two sides of $t$, and the jump of $s^2\partial_s K_\ell$ is $-4\pi$. The equilibrium gives $h'(R)R'=-4\pi s^{-2}\int_0^s R(t)t^2\,dt$. Differentiating in a Cartesian direction projects onto degree one and gives $K_1 w_1=h'(R)w_1$ for $w_1=-R'>0$ on $(0,L)$, since the extension of $R$ has zero trace from inside. For $\ell\ge1$ we have $K_\ell\le 3K_1/(2\ell+1)$. Multiply
\begin{equation*}
 2|f(s)f(t)|\le |f(s)|^2 w_1(t)/w_1(s)+|f(t)|^2 w_1(s)/w_1(t)
\end{equation*}
by $K_\ell$ and integrate in both variables. In the second summand interchange $s$ and $t$ to get
\begin{align*}
 \left|\int_0^L (K_\ell f)\overline f\,d\mu\right|
 &\le \int_0^L \frac{|f(s)|^2}{w_1(s)}
       \int_0^L K_\ell(s,t)w_1(t)\,d\mu(t)\,d\mu(s)\\
 &\le \frac3{2\ell+1}\int_0^L |f(s)|^2
                      \frac{(K_1w_1)(s)}{w_1(s)}\,d\mu(s)\\
 &=\frac3{2\ell+1}\int_0^L h'(R)|f|^2\,d\mu .
\end{align*} The estimate first holds for smooth $f$ supported in $(0,L)$. Such functions are dense in $L^2((0,L),h'(R)\,d\mu)$ by truncation and smoothing. By~\eqref{eq:index-compact} the Newton form is continuous in this norm. The spherical harmonics are orthogonal for both terms of $Q_0$ since $R$ is radial and $K_\ell$ preserves each harmonic. Summing first over finitely many degrees and then passing to the limit proves the claim.

For an axisymmetric solution the weak identities hold against arbitrary tests by averaging the tests around the axis. We may therefore average the linear equations over all rotations, acting on both the argument and the vector components. With normalized Haar measure on $\mathrm{SO}(3)$, the projection sends $\sigma(y)$ to $\int\sigma(O^{-1}y)\,dO$ and $u(y)$ to $\int O u(O^{-1}y)\,dO$. The rotated fields need not be axisymmetric, but they satisfy the unrestricted
linear weak identities since $B=0$ and $R$ is radial. Their averages
therefore solve the same equations and are axisymmetric. Their ranges consist of radial scalars and radial
vector fields, respectively. Indeed a smooth equivariant vector at
$y\ne0$ is fixed by the rotations about the line through $y$ and
must be parallel to $y$. Approximation and boundedness of the averaging
operator extend this description to the energy spaces. Subtract the average of an eigenvector and denote the difference by $(\sigma_\perp,u_\perp)$. Testing by $u_\perp$ gives, with $Q_0(\cdot,\cdot)$ linear in the first slot,
\[
 0=\lambda\|u_\perp\|_H^2+d[u_\perp]+Q_0(\sigma_\perp,Cu_\perp)
 =\lambda\|u_\perp\|_H^2+d[u_\perp]+\bar\lambda Q_0[\sigma_\perp].
\]
Taking real parts yields
\begin{equation*}
 (\operatorname{Re}\lambda)\big(\|u_\perp\|_H^2+Q_0[\sigma_\perp]\big)=-d[u_\perp]\le0 .
\end{equation*}
Thus $u_\perp=0$ and $\lambda\sigma_\perp=Cu_\perp=0$. There are no generalized eigenvectors beyond these eigenspaces by Lemma~\ref{lem:signature}. Formula~\eqref{B2:lift-formula} then gives radiality of the entire lifted unstable space.

For radial free data the recovery~\eqref{eq:W-static} is rotation
invariant since $B=0$. To apply uniqueness, solve the static and
short-time problems in the unrestricted spaces of
Theorem~\ref{thm:local}. Their solutions are axisymmetric by
uniqueness and hence agree with the axisymmetric solutions. The same
argument for every rotation shows that they are radial. Consequently
$F_\tau$, its differential at zero and the nonlinear remainder $N$
in~\eqref{B2:LP-u}--\eqref{B2:LP-c} preserve the closed radial subspace.
The range of $P$ is radial, so $I-P$ preserves that subspace as well.
The map $x\mapsto\mathscr A a+\mathscr K(N(x_j))_{j<0}$ of
Sect.~\ref{sec:B2} therefore preserves radial sequences. On a small
closed ball its Lipschitz constant is below $1/2$. Choosing the
parameter so that $\|\mathscr A a\|_\beta$ is below half the radius
makes it a self-map. Iteration from zero gives a radial sequence and hence, by the local evolution, a radial solution for~$t\le0$. This proves the assertion for the chosen representatives, and reconstruction gives the physical claim.
\end{proof}

In particular, the exact fastest family of Corollary~\ref{cor:fastest}
consists of radial motions at a static spherical star.

\subsection{Unstable Lane--Emden stars}

\begin{proposition}\label{prop:poly-index}
Let $P(\rho)=K\rho^\gamma$, $K>0$, $6/5<\gamma<4/3$. Every spherical Lane--Emden star with finite positive central density satisfies the fixed-star hypotheses and has $m=1$. Its positive eigenvalue equals the growth rate in~\cite[Theorems 1.1 and 2.1]{jt}.
\end{proposition}
\begin{proof}
For $w\ge0$ we have $G(w)=c_\gamma w^\alpha$ with
$c_\gamma=((\gamma-1)/(K\gamma))^\alpha$ and $3<\alpha<5$.
We use the radial Pohozaev identity which also applies to the limiting profiles
in Appendix~\ref{sec:curvature}. Let $w(0)>0$, $w'(0)=0$ and
$-(s^2w')'=c s^2w^p$, with $c>0$, $1<p<5$. While $w>0$,
\begin{equation}\label{eq:lane-pohozaev}
 \left[s^3\left(\frac{w'^2}{2}+\frac{cw^{p+1}}{p+1}\right)
       +\frac{s^2ww'}2\right]'
 =\frac{c(5-p)}{2(p+1)}s^2w^{p+1}.
\end{equation}
In fact, the derivatives of the three terms in the bracket are
\[
 -\tfrac12s^2w'^2-cs^3w^pw',\qquad
 \tfrac{3c}{p+1}s^2w^{p+1}+cs^3w^pw',\qquad
 \tfrac12s^2w'^2-\tfrac c2s^2w^{p+1},
\]
respectively, by $w''=-2w'/s-cw^p$.
The bracket increases from zero. If $w$ stayed positive, integration
would give $-w'\ge csw^p/3$ and hence
$w^{1-p}\ge w(0)^{1-p}+c(p-1)s^2/6$.
Also $w(s)\ge\int_s^\infty(-w'(t))\,dt\ge-s w'(s)$ since $-s^2w'$ increases.
The bracket would be $O(s^{1-4/(p-1)})$ at infinity, a contradiction.
Continuation up to the first zero follows from
$0\le-w'\le csw(0)^p/3$, and the zero is transverse.

For the stars of~\cite[(1-8), (1-22)--(1-24)]{jt} take
$p=\alpha$, $c=4\pi c_\gamma$. Thus $w(L)=0$ and
$-s^2w'(s)=x(s)=4\pi\int_0^s t^2R(t)\,dt$, with $x(L)=M$.
The bound on $w'$ makes $w^\alpha$ Lipschitz. Two applications of
the boundary Schauder estimates for the Dirichlet problem, first to $w$ and then with
$w^\alpha\in C^{1,\vartheta}$, give $w\in C^{3,\vartheta}$ for
$0<\vartheta<1$. All finite pressure conditions hold.

For these polytropes, Cheng, Lin, and Wang~\cite[Remark 1.3]{clw} showed that the radial linearized viscous problem has exactly one growing mode. We compute the radial index directly and then use the estimate for higher spherical harmonics in the proof of Proposition~\ref{prop:radiality}. For radial $\sigma\in X_0$, the potential $W=\Npot\sigma$ is zero outside the ball by the shell formula. Since $1/h'(R)$ is bounded, $X\hookrightarrow L^2$. The local $H^1$ regularity of the Newton potential and its vanishing exterior trace give $W|_{B_L}\in H^1_0(B_L)$. Hence
$\int_{B_L}\sigma\overline W=(4\pi)^{-1}\int_{B_L}|\nabla W|^2$
by the weak Poisson equation. With $a=G'(w)=1/h'(R)$, completing the square gives
\begin{equation*}
 Q_0[\sigma]=\int h'(R)|\sigma-aW|^2
          +\frac1{4\pi}\int|\nabla W|^2-\int a|W|^2 .
\end{equation*}
The dilation of $w$ gives a test for the index of the last two terms.
Put $d=-s w'/w$ on $(0,L)$. By the equation and positivity of
the bracket in~\eqref{eq:lane-pohozaev},
\[
 sd'=d^2-d+c s^2w^{p-1},\qquad
 c s^2w^{p-1}>\tfrac{p+1}{2}d(1-d).
\]
Thus $d'>0$ for $0<d<1$, and the first identity gives $d'>0$
for $d\ge1$. Since $d(0+)=0$ and $d(L-)=\infty$,
\[
 Z=\left.\partial_b\big[bw(b^{(p-1)/2}s)\big]\right|_{b=1}
   =w+\tfrac{p-1}{2}sw'
\]
has exactly one zero $s_0\in(0,L)$. Differentiating the equation of
the dilates gives $-\Delta Z=4\pi aZ$ in $B_L$.
On the inner ball and the outer annulus separated by $s=s_0$,
integration by parts gives the ground state identity
\[
 \int \big(|\nabla W|^2-4\pi a|W|^2\big)
       =\int Z^2|\nabla(W/Z)|^2\ge0
\]
for smooth tests compactly supported in the respective open set.
The inequality extends by density to $H^1_0$ on each set since $a$
is bounded. Near $s_0>0$ the radial profile of $W=\Npot\sigma$ belongs to $H^1$
in one dimension, so its two traces agree. The single linear condition
$W(s_0)=0$ gives both zero traces there. Summing the inequalities and
using the square completion bounds the radial index by one.

For a radial displacement $\eta e_s$, put $D\eta=\eta'+2\eta/s$, $S\eta=\eta'-\eta/s$, $P_0=P(R)$, $F=x/s^2$. Then
\begin{align}
 Q_0[C(\eta e_s)]&=4\pi\int_0^L \left(\gamma P_0|D\eta|^2
                    +4P_0'|\eta|^2/s\right)s^2\,ds,\label{eq:jt-radial}\\
 d[\eta e_s]&=4\pi\int_0^L
   \left(\nu_b|D\eta|^2+\tfrac43\nu_s|S\eta|^2\right)s^2\,ds .\notag
\end{align}
For smooth fields, $\sigma=C(\eta e_s)=-R D\eta-R'\eta$ and
$(\Npot\sigma)'=4\pi R\eta$. The Newton pairing is
$(4\pi)^{-1}\int_{\R^3}|\nabla\Npot\sigma|^2$. Its radial
integrand after division by $4\pi$ is $4\pi s^2 R^2|\eta|^2$,
since $\int_0^s t^2\sigma(t)\,dt=-s^2R(s)\eta(s)$ and the
exterior field vanishes.
In the pressure square, $h'R^2=\gamma P_0$ and $h'RR'=P_0'$.
After division by $4\pi$ the mixed term integrates to
\[
 \int_0^L P_0'\big(s^2(|\eta|^2)'+4s|\eta|^2\big)\,ds
 =\int_0^L(2sP_0'-s^2P_0'')|\eta|^2\,ds
\]
since $P_0'=-RF$ vanishes at the surface. As $h'R'=-F$ and $F'=4\pi R-2F/s$,
\[
 2sP_0'-s^2P_0''+s^2\big(h'(R)(R')^2-4\pi R^2\big)=4sP_0'.
\]
The trace-free strain has eigenvalues $(2,-1,-1)S\eta/3$, giving
the second formula. Both extend to $H^1$ by smoothing and rotation averaging.
Taking $\eta=s$ gives $D\eta=3$ and
\begin{equation*}
 Q_0[Cy]=4\pi\int_0^L(9\gamma P_0s^2+4s^3P_0')\,ds
 =3(3\gamma-4)\int_{B_L} P_0\,dy<0
\end{equation*}
since $[s^3P_0]_0^L=0$. The density $Cy$ has zero mass by the vanishing trace of $R$. The radial index is therefore one. Orthogonality of the harmonic decomposition and nonnegativity on the higher harmonics, proved in Proposition~\ref{prop:radiality}, give $m=1$.

To identify the rate, let $(\sigma_L,v)$ be the Lagrangian mode of~\cite[Theorem 2.1]{jt} with rate $\lambda>0$, and take $\eta(s)=v(x(s))/\lambda$. Their parameters $\varepsilon,\delta$ equal $\nu_s,\nu_b$.
Their mass-coordinate perturbation $\sigma_L$ differs from the
Eulerian perturbation $\sigma_E$ by the derivative of the equilibrium
density along the displacement. At the center the bounds in~\cite[Theorem 2.1(2)]{jt} give $\eta=O(s)$ and $D\eta=4\pi R\,\partial_x(s^2v)/\lambda=O(1)$, so $\eta'$ is bounded there. Near $L$, the traces of $v$ and $R\partial_x v$ in~\cite[Theorem 2.1(3)]{jt} give bounded $\eta$ and $\eta'=4\pi s^2R\partial_xv/\lambda$. In particular $\eta e_s\in H^1$. The continuity equation in~\cite[(2-8)]{jt} gives
\begin{equation*}
 \sigma_L=-R D\eta,\qquad
 \int_0^{x(s)}\frac{\sigma_L}{R^2}\,dx=-4\pi s^2\eta,\qquad
 \sigma_E=\sigma_L-R'\eta=C(\eta e_s).
\end{equation*}
For the second identity use $dx=4\pi s^2R\,ds$ and $(s^2\eta)'=s^2D\eta$. Multiply the momentum equation in~\cite[(2-9)]{jt} by $R$ and use $\partial_x=(4\pi s^2R)^{-1}\partial_s$. The pressure term, the term involving the integral of $\sigma_L$ and
the viscous term then take the respective forms
\begin{align*}
 4\pi R s^2\partial_x(\gamma P_0\sigma_L/R)
   &=-(\gamma P_0 D\eta)',\\
 \frac{Rx}{\pi s^5}\int_0^x\frac{\sigma_L}{R^2}\,dx'
   &=-4Rx\eta/s^3=4P_0'\eta/s,\\
 16\pi^2 R s^2\partial_x\!\left(R\partial_x(s^2v)\right)
   &=4\pi\partial_s\!\left(\frac{\lambda}{4\pi}D\eta\right)
     =\lambda(D\eta)' .
\end{align*}
The last expression is multiplied by the longitudinal viscosity. Thus, with $\ell=\nu_b+4\nu_s/3$, we have
\begin{equation*}
 \lambda^2 R\eta-(\gamma P_0D\eta)' +4P_0'\eta/s
       =\lambda\ell(D\eta)',\qquad
 \nu_bD\eta(L)+\tfrac43\nu_s S\eta(L)=0 .
\end{equation*}
Test first on a compact subinterval of $(0,L)$ against
$4\pi s^2\bar\zeta$ for a smooth radial vector field $\zeta e_s$,
and pass to the endpoints. The bounds on $\eta,D\eta$ make all
integrated terms finite. The boundary term at the center vanishes
because $\zeta=O(s)$, and the pressure term vanishes at $L$ because
$P_0(L)=0$. For the viscous term we use $(S\eta)'+3S\eta/s=(D\eta)'$. More explicitly,
\[
\begin{aligned}
 \int_0^L \ell(D\eta)'\bar\zeta\,s^2\,ds
 &=\left[s^2\big(\nu_bD\eta+\tfrac43\nu_sS\eta\big)\bar\zeta\right]_0^L\\
 &\quad-\int_0^L\big(\nu_bD\eta\,\overline{D\zeta}
          +\tfrac43\nu_sS\eta\,\overline{S\zeta}\big)s^2\,ds .
\end{aligned}
\]
The boundary term at $L$ vanishes by the traction condition in~\cite[(2-10)]{jt}. After division by $4\pi$, the weak equation is
\begin{align*}
 0={}&\int_0^L\big(\lambda^2R\eta\bar\zeta+
     \gamma P_0 D\eta\,\overline{D\zeta}
     +4P_0'\eta\bar\zeta/s\big)s^2\,ds\\
 &+\lambda\int_0^L\big(\nu_b D\eta\,\overline{D\zeta}
     +\tfrac43\nu_s S\eta\,\overline{S\zeta}\big)s^2\,ds .
\end{align*}
Multiplication by $4\pi$ and polarization of~\eqref{eq:jt-radial}
give $\mathcal K_\lambda(\eta e_s,\zeta e_s)=0$ in~\eqref{eq:index-K},
first on smooth radial fields and then on radial $H^1$ fields by density. Since the displacement is radial
and the form rotation invariant, replacing any test by its rotational
average leaves the pairing unchanged. Thus the mode solves the full
weak problem, and its rate is the unique positive root counted above.
\end{proof}

\begin{corollary}\label{cor:radial-curve}
For $P(\rho)=K\rho^\gamma$ with $K>0$ and $6/5<\gamma<4/3$,
the local strong unstable manifolds of any spherical Lane--Emden
star of finite positive central density for axisymmetric and radial
perturbations coincide near equilibrium in the compatible chart.
This one-dimensional curve admits a real analytic parametrization
$x=\Gamma(b)$ in which $b'=\lambda b$, where $\lambda$ is the
unique positive eigenvalue.
\end{corollary}
\begin{proof}
By Proposition~\ref{prop:poly-index}, $m=1$. The construction in
Proposition~\ref{prop:radiality} yields the same fixed point on
radial sequences as on axisymmetric sequences for each small
unstable parameter, by local injectivity of~\eqref{eq:sequence-inverse}.
Corollary~\ref{cor:intro-amplitude} and
Proposition~\ref{prop:soft-analytic} give the asserted parametrization.
\end{proof}

\begin{proposition}\label{prop:jt-visc}
At a fixed star of Proposition~\ref{prop:poly-index} let $\chi_0$ be the inviscid rate in~\cite[(2-61)]{jt}. Then
\begin{equation*}
 \lim_{(\nu_s,\nu_b)\to(0,0)}\lambda=\chi_0>0,\qquad
 \frac{c}{\nu_b}\le\lambda\le\frac{C}{\nu_b}\quad(\nu_b\ge1)
\end{equation*}
with constants independent of $\nu_s>0$. In particular, the variational formulation used in Theorem~\ref{thm:sec-limit} for rotating stars also yields the two viscosity limits in~\cite[Proposition 2.11]{jt}.
\end{proposition}
\begin{proof}
Use radial $u=\eta e_s\in H^1$ and set $\varphi=s^2\eta$. The bulk form without its coefficient is $d_b[u]=4\pi\int_0^L|\varphi'|^2/s^2\,ds$. For smooth radial fields integration by parts gives
\begin{equation*}
 \int_0^L\frac{|\varphi|^2}{s^4}\,ds
 =-\frac{|\varphi(L)|^2}{3L^3}
   +\frac23\operatorname{Re}\int_0^L\frac{\overline\varphi\varphi'}{s^3}\,ds
 \le\frac49\int_0^L\frac{|\varphi'|^2}{s^2}\,ds ,
\end{equation*}
by Cauchy--Schwarz. The boundary term at zero vanishes since
smooth radiality gives $\varphi=O(s^3)$. Thus $\|u\|_H^2=4\pi\int_0^L R|\varphi|^2/s^2\,ds\le C d_b[u]$. Under $u\mapsto\varphi$, the radial $H^1$ space is isomorphic to the form domain $H^1_2(0,L)$ of~\cite[(2-24)--(2-26)]{jt} in the variable $\varphi$. In
this completion the smooth tests have finite weighted norm.
For example, $\varphi(s)=s$ vanishes at the origin but has
$\int_0^L|\varphi'|^2s^{-2}\,ds=\infty$. Indeed $\eta'=\varphi'/s^2-2\varphi/s^3$ and $|\nabla u|^2=|\eta'|^2+2|\eta/s|^2$ give norm equivalence in both directions. In detail,
\begin{align*}
 \int_0^L\frac{|\varphi'|^2}{s^2}\,ds
 &\le 2\int_0^L \big(s^2|\eta'|^2+4|\eta|^2\big)\,ds,\\
 \int_0^L (s^2|\eta'|^2+2|\eta|^2)\,ds
 &\le\int_0^L\left(2\frac{|\varphi'|^2}{s^2}
     +10\frac{|\varphi|^2}{s^4}\right)\,ds
 \le\left(2+\tfrac{40}9\right)\int_0^L\frac{|\varphi'|^2}{s^2}\,ds,\\
 \int_0^L s^2|\eta|^2\,ds&=\int_0^L\frac{|\varphi|^2}{s^2}\,ds .
\end{align*} Smooth radial vector fields are dense by smoothing and rotation averaging. Conversely, each smooth finite-norm test with $\varphi(0)=0$ has $\varphi'(0)=0$, so the same Hardy inequality holds. Cut it off below $\epsilon$ with a transition on $[\epsilon,2\epsilon]$ of derivative bounded by $C/\epsilon$. The squared error is bounded by
\begin{equation*}
 C\int_0^{2\epsilon}\left(|\varphi'|^2/s^2+|\varphi|^2/s^4\right)\,ds=o(1).
\end{equation*}
This proves equality of the completions. For $\varphi=s^2\eta$,
the variable in~\cite[(2-14)]{jt} associated with the mode above
is $-4\pi\varphi$. The overall factor cancels in a Rayleigh quotient.
Denote by $J_{\rm JT}$ and $E_{0,{\rm JT}},E_{1,{\rm JT}}$ the
functionals of~\cite[(2-37)--(2-39), (2-58)--(2-61)]{jt}.
Since $\varphi'=s^2D\eta$ and $\varphi'-3\varphi/s=s^2S\eta$,
\[
 4\pi J_{\rm JT}(\varphi)=\|u\|_H^2,\qquad
 4\pi E_{0,{\rm JT}}(\varphi)=Q_0[Cu],\qquad
 4\pi E_{1,{\rm JT}}(\varphi)=d[u].
\]
This gives a second identification of the rate. For $\tau>0$,
\[
 \inf_{J_{\rm JT}(\varphi)=1}
    \big(E_{0,{\rm JT}}(\varphi)+\tau E_{1,{\rm JT}}(\varphi)\big)+\tau^2
 =\inf_{0\ne u\in H^1\ {\rm radial}}
    \frac{\mathcal K_\tau[u]}{\|u\|_H^2}.
\]
At $\tau=\lambda$ the right side is zero by nonnegativity of
$\mathcal K_\lambda$ and the existence of a radial kernel vector.
Increasing $\tau$ from $\tau_1$ to $\tau_2$ increases each quotient
by at least $\tau_2^2-\tau_1^2$. Hence $\lambda$ is the unique
positive root of the fixed point equation of~\cite[Proposition 2.10]{jt}.
The inviscid quotient gives
\begin{equation*}
 \chi_0^2=\sup_{0\ne u\in H^1\ {\rm radial}}
  \frac{-Q_0[Cu]}{\|u\|_H^2}\in(0,\infty)
\end{equation*}
by the dilation test and~\eqref{eq:newton-displacement-bound}.

By the crossing count, $\mathcal K_\lambda\ge0$ and its kernel is radial. Testing there and then on an arbitrary fixed radial $u\ne0$ gives
\begin{equation*}
 \lambda^2+c_1\nu_b\lambda\le\chi_0^2,\qquad
 \lambda^2\ge\frac{-Q_0[Cu]-\lambda d[u]}{\|u\|_H^2}.
\end{equation*}
The first inequality gives $\lambda\le\chi_0$. For each fixed
$u\ne0$, $\lambda d[u]\to0$ as both viscosities vanish.
Taking the lower limit in the second inequality and then the
supremum in $u$ yields $\liminf\lambda^2\ge\chi_0^2$.
For $u=y$ the shear term vanishes identically. The kernel inequality implies $c_1\nu_b\lambda\le\chi_0^2$, and the test $y$ gives
\[
 -Q_0[Cy]\le\lambda^2\|y\|_H^2+\nu_b\lambda d_b[y]
 \le\lambda\nu_b\big(\chi_0\|y\|_H^2+d_b[y]\big)
 \quad(\nu_b\ge1).
\]
Thus when $\nu_b\ge1$,
\[
 \frac{-Q_0[Cy]}{\nu_b(\chi_0\|y\|_H^2+d_b[y])}
 \le \lambda\le \frac{\chi_0^2}{c_1\nu_b}.
\]
Both constants are independent of $\nu_s$.
\end{proof}
\subsection{The energy of Jang and Tice in mass coordinates}\label{sec:jt}

To recover the initial energy bound in~\cite[(4-11)--(4-19)]{jt}, we must control a spatial derivative divided by the equilibrium density. The radial momentum equation gives this bound for the velocity divergence. Integrating in time from~$-\infty$ along the unstable curve gives the corresponding estimate for the density.

\begin{theorem}[Escape in the weighted radial energy]\label{thm:jt}
Fix a star as in Proposition~\ref{prop:poly-index} and its positive
viscosities. Write $\lambda$ for its unique positive rate. Let
$\mathcal E_{\rm JT}$ be the total energy in the journal version
of~\cite[(4-19)]{jt}. In that sum we read $E_a^{5,\sigma}$ and
$E_a^{7,\sigma}$ as the velocity terms $E_a^{5,v}$ and $E_a^{7,v}$
defined in~\cite[(4-18)]{jt}, keeping the separate terms
$E_{-1}^{5,\sigma}$ and $E_{-1}^{7,\sigma}$ unchanged.
There are $\theta_0>0$, $C>0$ and $0<\iota_0<\theta_0$ such that
for each $0<\iota\le\iota_0$ both signs of the normalized amplitude
give radial solutions through and beyond
$T^\iota=\lambda^{-1}\log(\theta_0/\iota)$ satisfying
\begin{equation}\label{eq:jt-escape}
 \mathcal E_{\rm JT}(0)^{1/2}\le C\iota,\qquad
 \left(\frac12\int_0^M |v(x,T^\iota)|^2\,dx\right)^{1/2}\ge\theta_0 .
\end{equation}
Here $x$ is enclosed mass and $v$ is the signed radial velocity.
We take $b(0)=\pm4\iota$ on the normalized curve. Then $T^\iota$
is the first time at which $|b|=4\theta_0$. The kinetic energy
may reach $\theta_0^2$ earlier.
The lower bound in~\eqref{eq:jt-escape} implies the escape
bounds in~\cite[Theorem 1.3, (1-28), and Theorem 5.4, (5-49)]{jt}.
\end{theorem}

\begin{proof}
\emph{Mass coordinates.}
Write $k=4\pi$, $x=x(s)$ as above, and use $r=r(s,t)$ for the current spherical radius in this subsection. Let $Y=r e_s$, $U=v e_s$ and
\begin{align*}
 A=r/s,\qquad j=A^2 r_s,\qquad \rho=R/j,\qquad
 \psi=(\rho-R)/R=j^{-1}-1,\qquad D=(\log j)_t .
\end{align*}
Thus $\sigma=R\psi$ in~\cite[(4-2)]{jt}. In the interior we have $dx=k s^2 R\,ds$, $\partial_x=(k s^2R)^{-1}\partial_s$ and $r^3=3k^{-1}\int_0^x \rho^{-1}\,dx'$, since $r(0,t)=0$. The kinematic equation gives $r_t=v$. Differentiation gives
\[
 \partial_x(r^3)=3r^2r_s/(ks^2R)=3/(k\rho),\qquad
 j_t=s^{-2}(2rv r_s+r^2v_s)=kR\,\partial_x(r^2v).
\]
In particular,
\begin{equation*}
 D=k\rho\,\partial_x(r^2v)=v_s/r_s+2v/r,\qquad
 \rho_t=-k\rho^2\partial_x(r^2v).
\end{equation*}
Since $A$ and $r_s$ are positive for small deformations, the image of the ball of radius $s$ is the ball of radius $r(s,t)$. Its mass is $x(s)$ by~\eqref{eq:reconstruct}, so the radial gravitational acceleration is $-x/r^2$ by the shell formula. The radial and tangential eigenvalues of the strain are $v_s/r_s$ and $v/r$. Thus the normal viscous stress is $\nu_bD+(4\nu_s/3)(v_s/r_s-v/r)$. In fact, writing $S=\partial_r v-v/r$ and denoting the normal and tangential stresses by $T_n,T_\tau$, we have
\begin{align*}
 T_n-T_\tau&=2\nu_sS,\qquad
 \partial_r S+\tfrac3r S
 =\partial_{rr}v+\tfrac2r\partial_rv-\tfrac2{r^2}v=\partial_r D,\\
 \partial_rT_n+\tfrac2r(T_n-T_\tau)
 &=\nu_b\partial_r D+\tfrac43\nu_s(\partial_rS+3S/r)=\ell\partial_rD,
\end{align*}
where $\ell=\nu_b+4\nu_s/3$. As $\partial_r=k r^2\rho\partial_x$, the momentum equation and traction become
\begin{equation}\label{eq:jt-motion}
 v_t+k r^2\partial_x P(\rho)+x/r^2=\ell k r^2\partial_xD,\qquad
 \nu_bD+\tfrac43\nu_s(v_s/r_s-v/r)=0\quad(s=L).
\end{equation}
The pressure and density vanish there, and $v(0,t)=0$. In the interior the equilibrium relation $k s^2\partial_x P_0=-x/s^2$ gives
\[
 k r^2\partial_x P(\rho)+x/r^2
 = k r^2\partial_x(P(\rho)-P_0)+x(r^{-2}-r^2/s^4).
\]
Together with the mass identity, this gives the equations
in~\cite[(4-2), (4-3), (4-5)]{jt} with the boundary conditions
in~\cite[(1-19), (1-20)]{jt}.

\emph{Time derivatives and the center.}
Normalize $\|u_1\|_H=1$. Denote the amplitude $b$ of
Corollary~\ref{cor:radial-curve} by $z$ here, so
$z(t)=z(0)e^{\lambda t}$, and put $Z(t)=|z(t)|$.
On a sufficiently small fixed interval the analytic curve has
$Y-\Id=\xi(z)\in C^5_z H^3$. Its time derivative computed in
$H^3$ agrees in $H^2$ with $U$ by the kinematic equation.
For $0\le i\le5$,
\begin{equation}\label{eq:jt-time}
 \|\partial_t^i(Y-\Id)\|_{H^3}=\|(\lambda z\partial_z)^i\xi(z)\|_{H^3}\le C_i Z .
\end{equation}
At $i=0$ the estimate follows from $\xi(0)=0$. For $i>0$ every term contains $z^j\partial_z^j\xi$, $1\le j\le i$. This controls the time derivatives of the velocity through order four, including those in the differentiated boundary condition.
At fixed $x$ the relations $r_t=v$, $\rho_t=-k\rho^2\partial_x(r^2v)$
and~\eqref{eq:jt-motion} determine the initial time derivatives
recursively. To justify the recursion, first restrict to
$\epsilon\le s\le L-\epsilon$. There $r$, $r_s$ and $\rho$ have
positive lower bounds. The radial profiles are smooth functions
of time in $H^3$ for $r,v$ and in $H^2$ for $\rho$, since
$R$ is smooth in the interior. The mass derivative here is a
fixed smooth multiple of $\partial_s$, so the interior equations
can be differentiated in time before taking the endpoint traces
below. For $w_{\rm JT}=r^2v$ the boundary operator
in~\cite[(3-34), (5-21), (5-22)]{jt} satisfies, at $x=M$,
\[
 \mathcal B(w_{\rm JT})-N_{\mathcal B}
 =-k\ell\rho\partial_x w_{\rm JT}+4\nu_s w_{\rm JT}/r^3
 =-\ell D+4\nu_s v/r=-T_n.
\]
Indeed, $kR\partial_x(s^{-3})=-3s^{-4}/s^2=-3s^{-6}$ gives
\[
 \mathcal B(w_{\rm JT})=-k\ell R\partial_x w_{\rm JT}
                         +4\nu_s w_{\rm JT}/s^3.
\]
Subtracting $N_{\mathcal B}=k\ell\sigma\partial_x w_{\rm JT}
 -4\nu_s[(s/r)^3-1]w_{\rm JT}/s^3$ replaces $R$ by $\rho$ and
$s^{-3}$ by $r^{-3}$. Here $r^2v$ and its first three time derivatives are $O(s^3)$
at the center by the $C^1$ embedding and radiality. Dividing by
$s^2$ or $r^2$ gives a vanishing center trace. At the surface,
$\partial_t^i(\rho-R)=R\partial_t^i(j^{-1}-1)$ vanishes for
$0\le i\le3$. The identity $k\rho r^2\partial_xv=v_s/r_s$ gives
a surface trace after each differentiation. In addition,
$kR\partial_xw_{\rm JT}=jD$ and
$k\sigma\partial_xw_{\rm JT}=(1-j)D$, so both terms have separate
traces through order three. These identities give the differentiated
boundary conditions in~\cite[(5-36)]{jt}.
In particular, set $B_1=1/r_s$ and $B_2=1/A$. Since
$v/r=B_2(v/s)$, differentiation of the traction for $0\le i\le3$
yields the identities at $s=L$
\[
 \sum_{a=0}^i\binom ia
 \Big[\ell\,(\partial_t^a B_1)\partial_s v_{i-a}
  +(2\nu_b-4\nu_s/3)(\partial_t^a B_2)v_{i-a}/s\Big]=0,
 \qquad v_j=\partial_t^jv .
\]
Each factor has a continuous trace by~\eqref{eq:jt-time} and the
positive lower bounds on $A,r_s$.

All unweighted spatial norms here are on $B_L$. For any radial vector field $a(s)e_s$ in $H^3$,
\begin{equation*}
 \frac{a(s)}s=\int_0^1 t^2\operatorname{div}(a e_s)(ty)\,dt,\qquad
 \|a/s\|_{H^2}\le C\|a e_s\|_{H^3}.
\end{equation*}
Indeed integrate $(s^2a)'=s^2\operatorname{div}(ae_s)$ and bound the derivatives of the rescaled integrand by $t^{j-3/2}$ times the corresponding norm for $0\le j\le2$. Also $a'=\operatorname{div}(ae_s)-2a/s$. The algebra bound gives $O_{H^2}(Z)$ for $ {A-1},{r_s-1},{j-1},\psi,\log j$ and their first four time derivatives, with $A,r_s,j$ bounded away from zero. After shrinking the interval, $9/10\le\rho/R\le11/10$ in the interior. For these $v_i$ set
\begin{align*}
 d_i&=k\rho\,\partial_x(r^2v_i)=v_{i,s}/r_s+2v_i/r,\\
 S_i&=k\rho r^3\partial_x(v_i/r)=v_{i,s}/r_s-v_i/r .
\end{align*}
Then $d_0=D$ and $\|d_i\|_{H^2}+\|S_i\|_{H^2}\le C Z$ for $0\le i\le3$.

\emph{Division by the density.}
Multiplying~\eqref{eq:jt-motion} by $A^{-2}$ and using $P_0'=-Rx/s^2$ gives
\begin{equation}\label{eq:jt-key}
 \ell\,\frac{\nabla D}{R}
 =A^{-2}v_t e_s+(A^{-4}-j^{-\gamma})\frac{x}{s^2}e_s
   -\gamma K R^{\gamma-1}j^{-\gamma}\nabla\log j .
\end{equation}
Indeed $P(\rho)=P_0j^{-\gamma}$, and $\partial_sP(\rho)/R=-(x/s^2)j^{-\gamma}-\gamma K R^{\gamma-1}j^{-\gamma}\partial_s\log j$. The field $(x/s^2)e_s=-\nabla w$ is $H^2$ and $K\gamma R^{\gamma-1}=(\gamma-1)w$. By~\eqref{eq:jt-time} and $H^2\cdot H^1\subset H^1$, the right side and its first two time derivatives are $O_{H^1}(Z)$. In detail, for $0\le i\le2$,
\begin{align*}
 \ell\,\frac{\partial_t^i\nabla D}{R}
 &=\sum_{a=0}^i\binom ia
      \partial_t^a(A^{-2}) v_{i+1-a} e_s
    -\partial_t^i(A^{-4}-j^{-\gamma})\nabla w\\
 &\quad-(\gamma-1)w\sum_{a=0}^i\binom ia
       \partial_t^a(j^{-\gamma})\nabla\partial_t^{i-a}\log j .
\end{align*}
For a positive factor $F=A$ or $j$,
\[
 \partial_t F^p=pF^{p-1}F_t,\qquad
 \partial_t^2 F^p=pF^{p-1}F_{tt}+p(p-1)F^{p-2}F_t^2 .
\]
Thus the undifferentiated powers and their first two derivatives
are bounded in $H^2$, the derivatives of positive order being $O(Z)$.
The difference $A^{-4}-j^{-\gamma}$ is $O_{H^2}(Z)$ also at order zero,
since it vanishes at equilibrium. The first sum uses at most $v_3 e_s$,
and each derivative of $\log j$ in the last line has $H^2$ norm $O(Z)$. All divided identities first hold in the interior. Since $R$ is independent of time,
\begin{equation*}
 \frac{\nabla\log j(t)}{R}=\int_{-\infty}^t\frac{\nabla D(\tau)}{R}\,d\tau,\qquad
 \left\|\frac{\nabla\log j(t)}R\right\|_{H^1}
 \le C\int_{-\infty}^t Z(\tau)\,d\tau=C Z(t)/\lambda .
\end{equation*}
The integral on the right converges in $H^1(B_L)$. On every compact subset of $B_L$, $1/R$ and its gradient are bounded, so integration from $-T$ and the limit $\log j(-T)\to0$ in $H^2$ identify this integral with the quotient on the left. This procedure avoids assuming any a priori bound for that quotient at the vacuum boundary. With $j_i=\partial_t^i j$ and $\psi_i=\partial_t^i\psi$ this proves
\begin{equation}\label{eq:jt-gradient}
 \left\|\frac{\nabla D}R\right\|_{H^1}
 +\sum_{i=0}^3\left(\left\|\frac{\nabla\psi_i}R\right\|_{H^1}
       +\left\|\frac{\nabla(j_i/j)}R\right\|_{H^1}\right)\le CZ .
\end{equation}
In fact $\nabla\psi=-j^{-1}\nabla\log j$ and $\nabla j=j\nabla\log j$.
Set $b_i=R^{-1}\partial_t^i\nabla\log j$. For $1\le i\le3$ we have
$b_i=R^{-1}\partial_t^{i-1}\nabla D$. For $0\le i\le3$ the quotient rules read
\begin{align*}
 \frac{\nabla\psi_i}{R}&=-\sum_{a=0}^i\binom ia
      \partial_t^a(j^{-1})b_{i-a},\\
 \frac{\nabla(j_i/j)}{R}
 &=\frac1j\sum_{a=0}^i\binom ia j_a b_{i-a}
       -\frac{j_i}j b_0
 =\frac1j\sum_{a=0}^{i-1}\binom ia j_a b_{i-a}.
\end{align*}
The last sum is zero for $i=0$. In each product the coefficient has
bounded $H^2$ norm and $\|b_{i-a}\|_{H^1}\le CZ$. The product rule thus uses at most two time derivatives of~\eqref{eq:jt-key}.

\emph{The weighted terms.}
We give the comparison explicitly. For any of the scalars $f$ in~\eqref{eq:jt-gradient} define
\begin{equation*}
 G_1(f)=\int_0^M\frac{r^2}{\rho}|\partial_x f|^2dx,\qquad
 G_2(f)=\int_0^M R|\partial_x(r^4\partial_x f)|^2dx .
\end{equation*}
If $\nabla f/R=b(s)e_s$, then
\begin{align*}
 G_1(f)&=k^{-1}\int_0^L A^2 j|b|^2 ds\le C\|b e_s\|_{H^1}^2,\\
 k^2R\partial_x(r^4\partial_x f)
   &=s^{-2}\partial_s(s^2 A^4 b)=\operatorname{div}(A^4 b e_s),\\
 G_2(f)&=k^{-4}\|\operatorname{div}(A^4 b e_s)\|_{L^2(B_L)}^2\le C\|b e_s\|_{H^1}^2 .
\end{align*}
For the first inequality,
$|\nabla(be_s)|^2=|b'|^2+2|b/s|^2$ gives
$2k\int_0^L |b|^2\,ds\le\|\nabla(be_s)\|_2^2$.
The divergence identity holds in the distributional sense on $B_L$
because $A^4b e_s\in H^1(B_L)$ and the displayed pointwise formula
holds almost everywhere away from the center. The equality for $G_2(f)$ uses $dx/R=k s^2ds$. In particular, both quantities are $O(Z^2)$.

We compare with the journal definitions in~\cite[pp.~1149--1151,
(4-10)--(4-19)]{jt}. Write
$\langle F\rangle_x=\int_0^M F\,dx$, $h_0=1-s/r$ and
$\nu=\min\{\nu_b,4\nu_s/3\}$. In the notation of that paper
$(r_0,\rho_0,\varepsilon,\delta)=(s,R,\nu_s,\nu_b)$, and
$\partial_t$ holds $x$ fixed. We use the indexing convention
in Theorem~\ref{thm:jt}.

For $0\le i\le3$, set
\[
 B_i^*=\tfrac12\left\langle v_i^2+K\gamma R^{\gamma-1}j^2\psi_i^2\right\rangle_x,
 \qquad
 C_i^*=\tfrac12\left\langle
 \frac{\nu_b d_i^2+(4\nu_s/3)S_i^2}{\rho}
 \right\rangle_x .
\]
Indeed $(1+\sigma/R)^{-2}=j^2$ and
$\partial_t^i(\sigma/R)=\psi_i$. The two strain terms follow from
$k\rho\partial_x(r^2v_i)=d_i$ and
$k\rho r^3\partial_x(v_i/r)=S_i$. By~\cite[(4-11), (4-17)]{jt}, we obtain
\begin{align*}
 E^0&=B_0^*+\tfrac{\nu}{2}\langle h_0^2\rangle_x,
 & E^1&=C_0^*+\tfrac{k^2\ell}{2}
          \langle r^4j|\partial_x\psi|^2\rangle_x,\\
 E^2&=B_1^*, & E^3&=C_1^*,\\
 E^4&=\tfrac{k\ell}{2}G_2(\psi),\\
 E^{1+2i}&=B_i^*, & E^{2+2i}&=C_i^*\qquad(i=2,3).
\end{align*}
For the lower weights in~\cite[(4-13), (4-16), (4-18)]{jt} we obtain
\begin{align*}
 E_b^{0,r}&=\nu\langle h_0^2/\rho\rangle_x,\qquad
 E_b^{1,\sigma}=\tfrac{k^2\ell}{2}G_1(\psi),\\
 E_{-1}^{0,\sigma}+E_{-1}^{2,\sigma}
 &=\langle(\psi_0^2+\psi_1^2)/\rho\rangle_x,\\
 E_{-1}^{5,\sigma}+E_{-1}^{7,\sigma}
 &=\langle(\psi_2^2+\psi_3^2)/R\rangle_x.
\end{align*}
For the auxiliary terms use
$\rho\partial_x(r^2v)=D/k$ and $\rho r^3\partial_x(v/r)=S_0/k$.
Since $R$ is independent of time, differentiating
$kR\partial_x(r^2v)=j_t$ at fixed mass gives
\[
 k\rho\partial_x\partial_t^{i-1}(r^2v)=j_i/j\qquad(i=2,3).
\]
Substitution in~\cite[(4-14), (4-15), (4-18)]{jt} yields
\begin{align*}
 E_a^{3,\sigma}&=k^2\ell^2 G_1(\psi_1),\qquad
 E_{a1}^{3,v}=k^{-2}G_1(D),\\
 E_{a2}^{3,v}&=k^{-2}\langle \rho r^6|\partial_x S_0|^2\rangle_x,\\
 E_{a1}^4&=k\ell G_2(\psi_1),\qquad E_{a2}^4=G_2(D),\\
 E_a^{1+2i,v}&=k^{-2}\langle r^4|\partial_x(j_i/j)|^2\rangle_x
 \qquad(i=2,3),\\
 E_a^{2+2i,\sigma}&=k^2\ell^2\langle r^2|\partial_x\psi_i|^2\rangle_x
 \qquad(i=2,3).
\end{align*}
In particular, $G_2(\psi)$ occurs in $E^4$, whereas the time
derivative inside $E_{a1}^4$ gives $G_2(\psi_1)$.
The bound $r^4j+r^4+r^2\le C r^2/\rho$ follows from
$\rho j=R$ and the uniform upper bounds on $R,\rho,r$.
Thus the derivative terms in $E^1,E_a^{1+2i,v},E_a^{2+2i,\sigma}$
are bounded by constant multiples of $G_1(\psi),G_1(j_i/j),G_1(\psi_i)$,
respectively. For the shear term,
\[
 \langle \rho r^6|\partial_x S_0|^2\rangle_x
 =k^{-1}\int_0^L A^6s^4|\partial_s S_0|^2/j\,ds
 \le C\|S_0\|_{H^1(B_L)}^2 .
\]
These bounds and~\eqref{eq:jt-gradient} control all the spatial
derivative terms by $CZ^2$. For the remaining integrals use
$h_0=(A-1)/A$ and
\[
 \|h_0\|_\infty+\sum_{i=0}^3\big(\|v_i\|_\infty+
 \|\psi_i\|_\infty+\|d_i\|_\infty+\|S_i\|_\infty\big)\le CZ.
\]
Each squared quantity is integrated against a bounded multiple of
$(1+R^{-1})dx$ because $\gamma>1$ and $1/\rho=j/R$. Its total weight is
\[
 \int_0^M (1+R^{-1})\,dx=M+k\int_0^L s^2\,ds=M+kL^3/3 .
\]
This proves $\mathcal E_{\rm JT}(t)\le CZ(t)^2$. The shear
quantity $\rho r^3\partial_x(v/r)$ in~\cite[(4-20)]{jt} is
$S_0/k$. The ratios in that estimate and the radial derivatives
satisfy
\[
 \left\|\frac{v_i}r\right\|_\infty
 +\|\rho r^2\partial_x v_i\|_\infty
 \le \|A^{-1}\|_\infty\|v_i/s\|_\infty
   +\frac1k\|r_s^{-1}\|_\infty\|v_{i,s}\|_\infty\le CZ
 \quad (0\le i\le 2).
\]
For $\rho r^3\partial_x\psi=A^3s\psi_s/(k j)$, use
$|D^2\psi|^2=|\psi_{ss}|^2+2|\psi_s/s|^2$ and
$(s\psi_s)'=\psi_s+s\psi_{ss}$ to get
\begin{align*}
 \|s\psi_s\|_{H^1(0,L)}^2
 &\le\int_0^L\left(s^2|\psi_s|^2+2|\psi_s|^2+2s^2|\psi_{ss}|^2\right)ds\\
 &\le C\|\psi\|_{H^2(B_L)}^2 .
\end{align*}
Thus $\|s\psi_s\|_{L^\infty(0,L)}\le C\|s\psi_s\|_{H^1(0,L)}\le C'Z$.

\emph{Choice of amplitude.}
Take $z(0)=\pm4\iota$ and $4\theta_0$ strictly inside the interval of the estimates. More precisely, Taylor's formula on the lifted curve gives
$\|U(z)-zu_1\|_H\le C_*|z|^2$ there. Take $4C_*\theta_0\le1/2$
and $0<\iota_0<\theta_0$. At $T^\iota$ we have $Z=4\theta_0$ and
\[
 \left(\int_0^M|v|^2\,dx\right)^{1/2}
 =\left(k\int_0^L R|v|^2s^2\,ds\right)^{1/2}
 =\|U\|_H\ge Z-C_*Z^2\ge Z/2.
\] Consequently the square root of the kinetic energy is at least $\sqrt2\,\theta_0$. The initial estimate follows from $Z(0)=4\iota$. Thus~\eqref{eq:jt-escape} holds, with room for local continuation. At this time the first line of~\cite[(4-11)]{jt} gives
\[
 E^0\ge E^{0,v}+E^{0,\sigma}\ge E^{0,v}
     =\tfrac12\|U\|_H^2\ge 2\theta_0^2 .
\]
\end{proof}

\subsection{Stars with arbitrarily many unstable directions}\label{sec:many}

Consider the second law in~\cite[Example 5.7, (5.30)]{source}.
At central density $\mu$ and angular momentum $J$, denote the density
by $R_{\mu,J}$, the mass by $M_J(\mu)$ and the constrained index by
$m(\mu,J)$. We construct negative directions in the high-density
core and use the central-enthalpy variation to locate several
mass extrema on a single interval of slow rotation.

\begin{theorem}\label{thm:many}
Fix $K,\rho_c>0$ and let
\begin{equation}\label{eq:many-eos}
 P_2(\rho)=K\rho^{5/3}(1+\rho/\rho_c)^{-1/2}.
\end{equation}
For any positive integers $N,p$, there are a compact interval
$I_{N,p}\subset(0,\infty)$ of central densities and a number
$J_{N,p}>0$ with the following properties. For every $|J|<J_{N,p}$
and $\mu\in I_{N,p}$ the star at $(\mu,J)$ has a real analytic
local strong unstable manifold in material coordinates of dimension
at least $N$. For each such $J$, the mass $M_J$ has at least $p$
distinct local maxima in the interior of $I_{N,p}$, with a local
minimum between each successive pair of these maxima.
No hypothesis on the first mass maximum is needed.
\end{theorem}
\begin{proof}
\emph{Spherical count.}
We have
\begin{align*}
 \frac{\rho P_2'(\rho)}{P_2(\rho)}
 &=\frac53-\frac{\rho}{2(\rho+\rho_c)}>\frac76,\\
 P_2(\rho)&=
 \begin{cases}
 K\rho^{5/3}(1+O(\rho))&(\rho\downarrow0),\\
 K\rho_c^{1/2}\rho^{7/6}(1+O(\rho^{-1}))&(\rho\to\infty).
 \end{cases}
\end{align*}
The factors after division by the leading powers are analytic in
$\rho$ at zero and in $1/\rho$ at infinity. The $j$th derivatives
of the additive errors are therefore $O(\rho^{8/3-j})$ and
$O(\rho^{1/6-j})$, respectively. This verifies~\eqref{eq:eos} and
\cite[Hypothesis 1.1]{source}. We use the zero extension of $G=h^{-1}$
to negative enthalpies. In particular,
\[
 G(H)\sim c_-H^{3/2}\quad(H\downarrow0),\qquad
 G(H)\sim c_+H^6,\quad HG'(H)/G(H)\to6\quad(H\to\infty)
\]
with positive constants, as follows by integrating $P_2'(\rho)/\rho$
and using $G'=G/P_2'(G)$. For central enthalpy $a=h(\mu)$ the
spherical enthalpy $w$ solves $-(s^2w')'=4\pi s^2G(w)$ with
$w(0)=a$, $w'(0)=0$. The integral equation at zero has a unique
solution by contraction on a short interval. Its first zero is finite
and transverse. Indeed $-s^2w'$ is increasing while $w>0$ and
$-w'\le4\pi G(a)s/3$. If $w$ stayed positive it would tend to zero
and $w(s)\ge -sw'(s)\gtrsim 1/s$ at infinity. Then
$(-s^2w')'\gtrsim s^{1/2}$ would give $w(s)\gtrsim s^{1/2}$.

We prove $m(\mu,0)\to\infty$ directly. Set
$L_a^2=a/(4\pi G(a))$ and $u_a(t)=w(L_at)/a$. Then
\[
 -u_a''-2u_a'/t=F_a(u_a),\qquad F_a(y)=G(ay)/G(a),
 \quad u_a(0)=1,\quad u_a'(0)=0.
\]
On compact positive ranges $F_a\to y^6$ in $C^1$.
Let $u$ solve the limiting initial value problem. As long as $u>0$,
put $\tau=\log t$ and $v=t^{2/5}u$. With dots denoting $\tau$
derivatives,
\[
 \ddot v+\tfrac15\dot v-\tfrac6{25}v+v^6=0,\qquad
 \frac{d}{d\tau}\left(\tfrac12\dot v^2-\tfrac3{25}v^2
                  +\tfrac17v^7\right)=-\tfrac15\dot v^2 .
\]
Since $u=1+O(t^2)$, $u'=O(t)$ at zero, the energy tends to zero
as $\tau\to-\infty$ and is strictly negative at every finite time.
After any fixed time this confines $(v,\dot v)$ to a compact subset
of $(0,\infty)\times\R$. Hence $u$ stays positive for all $t$.
Every limit of forward translates solves the same equation with
constant energy, so $\dot v=0$ on each limiting orbit. The unique
positive equilibrium satisfies $v^5=6/25$. Thus
$6t^2u^5\to36/25$.

On each fixed $[0,T]$ we have $u_a\to u$ in $C^1$ as $a\to\infty$.
Indeed, the monotone functions $y\mapsto F_a(y)$ converge uniformly
on $[0,1]$ to $y^6$. Choose a partition on which the oscillation of
$y^6$ on each cell is smaller than any prescribed tolerance, and
apply convergence at the finitely many endpoints. Both extensions
vanish on the negative axis. With $\epsilon_a$ the uniform error,
the integral equation
\[
 u_a(t)=1-\int_0^t s(1-s/t)F_a(u_a(s))\,ds,\qquad t>0,
\]
and the corresponding equation for $u$ give, since $u_a,u\le1$,
\[
 |u_a(t)-u(t)|\le T^2\epsilon_a/6+
             6\int_0^t s|u_a(s)-u(s)|\,ds.
\]
Apply Gronwall's inequality and then the integrated derivative
equations. In particular, on this interval the rescaled star is
positive for large $a$ and
$4\pi L_a^2G'(a u_a)=F_a'(u_a)\to6u^5$ uniformly.

Choose $0<\epsilon<36/25-1/4$. Far enough to the right in $\tau$
we have $6t^2u^5>1/4+\epsilon$. Dilate and translate a nonzero
real smooth compactly supported bump to obtain $N+1$ functions
$\eta$ with disjoint supports there and
$\int|\dot\eta|^2<\epsilon\int|\eta|^2$. For
$\phi(t)=t^{-1/2}\eta(\log t)$,
\[
 \int_0^\infty (|\phi'|^2-6u^5\phi^2)t^2\,dt
 =\int_{\R}\big[|\dot\eta|^2+(1/4-6t^2u^5)\eta^2\big]\,d\tau<0 .
\]
The mixed term integrates to zero. Fix these supports before
taking $a$ large. For the physical rescalings
$\varphi(s)=\phi(s/L_a)$, put
$D=(4\pi)^{-1}\int|\nabla\varphi|^2$ and
$B=\int G'(w)\varphi^2$. Dividing $D-B$ by $L_a$ gives the preceding
left side with $F_a'(u_a)$ in place of $6u^5$. Thus $B>D>0$
on every nonzero vector in their span, by disjointness.
For $\sigma=G'(w)\varphi$ the pressure square equals $B$ and
\[
 B=\int\sigma\varphi
   =\frac1{4\pi}\int_{\R^3}\nabla\Npot\sigma\cdot\nabla\varphi
   \le \left(D\int\sigma\Npot\sigma\right)^{1/2}.
\]
Consequently $Q_0[\sigma]\le B-B^2/D<0$. Multiplication by $G'(w)$
is injective on the span, and imposing zero mass removes at most
one dimension. We have obtained a radial negative $N$-plane of smooth
interior tests for every sufficiently large $\mu$, including
stationary masses.

For comparison, the inviscid radial count of Lin and Zeng
\cite[preprint, Theorem 1.2(ii) and its proof]{lz} equals this spherical
index $m(\mu,0)$, since $\Phi''=h'$,
$4\pi(-\Delta)^{-1}=\Npot$ and the radial density constraint is zero
mass. The other harmonics are nonnegative by
Proposition~\ref{prop:radiality}. At $M_0'(\mu)=0$ this count is
$n^-(D_\mu^0)-1$ in their notation. Indeed the density tangent
$f=\partial_\mu R_{\mu,0}$ is then a nonzero zero-mass vector
and $L_0 f=-c'\mathbf 1$ with $c'=(M_0/L)'\ne0$.
To check the last inequality, note that $w(L)=0$ and
$w'(L)=-M_0/L^2$ give $c=M_0/L$ for the constant in $w=\Npot R_{\mu,0}-c$. If also $c'=0$, then $L'=0$ and
$\partial_\mu w$ and $\partial_\mu w'$ would both vanish at the
surface. Uniqueness for the homogeneous variational equation
would contradict $\partial_\mu w(0)=h'(\mu)>0$. Here $f\in X$ since $\int h'(R_{\mu,0}) f^2=\int G'(w)|\partial_\mu w|^2$ is finite.
On the plane
spanned by $f$ and any radial interior test of unit mass, the
form has determinant $-(c')^2$. Its form-orthogonal complement
has zero mass, and the zero-mass slice of the plane is the null
line spanned by $f$. Thus the mass constraint removes exactly
one negative direction in the radial density form. For the unconstrained index comparison, equip radial
$\dot H^1(\R^3)$ with squared norm $(4\pi)^{-1}\int|\nabla u|^2$.
The map $Tu=\sqrt{G'(w)}u$ into radial $L^2(B_L)$ is compact by
the Sobolev inequality and local Rellich compactness. Its adjoint is
$T^*v=\Npot(\sqrt{G'(w)}v)$, with zero extension of the source.
The potential form corresponds to $I-T^*T$. Under the isometry
$\sigma=\sqrt{G'(w)}v$ the density form corresponds to $I-TT^*$.
Their negative indices agree since $T$ and $T^*$ identify the
eigenspaces of the two compact products at each eigenvalue above one.
The direct construction above recovers the divergence in~\cite[preprint,
Corollary 3.3]{lz} for the indices $3/2$ and $6$.

\emph{Continuation on compact intervals.}
We give the continuation argument needed here to make explicit why
the restriction $\mu<\mu_e$ in
Sect.~\ref{sec:intro-family} plays no role. Compare
\cite[Propositions 5.3--5.5]{source}.
On a compact interval of positive central densities the spherical
radii vary continuously by transversality and continuous dependence
in the integrated equation. Choose a ball $\mathcal B$ centered at the origin and enclosing
all the stars strictly. For $\zeta=\omega^2$ solve
\[
 W=a+\Npot G(W)-(\Npot G(W))(0)+\tfrac12\zeta r^2
 \quad\text{on }\overline{\mathcal B},
\]
where $r$ is cylindrical radius and the Newton integral is over
$\mathcal B$. At $\zeta=0$ the solution is the spherical enthalpy
continued by its radial equation through the surface. The right side
is $C^1$ on the space of continuous axisymmetric functions even
in $z$, since the extended $G$ is $C^1$. Its derivative in $W$ is
compact there by the uniform gradient bound for Newton potentials
of bounded sources.

At a spherical solution, a kernel vector $V$ for the linearized
equation satisfies $V=\Npot\sigma-(\Npot\sigma)(0)$ with
$\sigma=G'(w)V$. Its spherical mean vanishes by the radial
equation $-\Delta V_{\rm av}=4\pi G'(w)V_{\rm av}$ with zero value
and derivative at the center. The degree-one part vanishes by the
imposed symmetries. For each harmonic of degree $\ell\ge2$, the
corresponding density coefficient satisfies
$h'(R)\sigma_\ell=K_\ell\sigma_\ell$ inside the star.
The estimate in Proposition~\ref{prop:radiality} with
$3/(2\ell+1)<1$ gives $\sigma_\ell=0$. Thus $\sigma=0$ and $V=0$.
Fredholm's alternative and the implicit function theorem give
a $C^1$ family in $(\mu,\zeta)$. For a common strip on the compact
spherical branch, write the equation as $\mathcal H_\mu(W,\zeta)=0$
by moving its right side to the left. The inverses of
$D_W\mathcal H_\mu(w,0)$ are uniformly bounded by continuity.
On a ball of common radius about each spherical solution the map
\[
 W\longmapsto W-D_W\mathcal H_\mu(w,0)^{-1}\mathcal H_\mu(W,\zeta)
\]
has Lipschitz constant at most $1/2$ for all sufficiently small
$|\zeta|$ by compactness and continuity of the derivative.
It moves the center by $O(|\zeta|)$ uniformly. The fixed points
therefore lie strictly inside these balls, and local uniqueness
identifies them with the implicit functions.

The equation gives $C^1$ convergence in space to the spherical
solutions, so the positive set remains connected with transverse
boundary and stays away from $\partial\mathcal B$. Since
$G\in C^{1,1/2}_{\rm loc}$ by the vacuum expansion, interior
elliptic estimates applied first to the bounded source and then to
$G(W)$ give $W\in C^{3,\beta}$ near the closed star for
$0<\beta<1/2$. The boundary has the same regularity.
Reflection symmetry gives centering. With $I=\int r^2G(W)>0$,
the equation $J=\omega I(\mu,\omega^2)$ determines $\omega$ locally
in $(\mu,J)$ and $\omega=O(J)$ uniformly on the compact interval.
This gives fixed-star equilibria $R_{\mu,J}=G(W)$. Since the zero
extension of $G$ is $C^1$, the mass $M_J(\mu)=\int_{\mathcal B}G(W)$
is jointly $C^1$ in $(\mu,J)$ by differentiation on the fixed ball.
In particular, both $M_J$ and its $\mu$-derivative converge uniformly
to their spherical counterparts on the compact interval as $J\to0$.

\emph{Persistence of the negative plane.}
Fix any sufficiently large $\mu_0$ and a real basis $f_1,\ldots,f_N$
of the negative plane constructed there. Its matrix
$G_{\mu_0,0}=(Q_0(f_i,f_j))$ is bounded above by $-2c\,\Id$
for some $c>0$. For nearby $(\mu,J)$ the supports remain interior,
with density bounded away from zero, and $\int f_i=0$ is unchanged.
Write $I_{\mu,J}=\int r^2R_{\mu,J}$ and $l_i=\int r^2 f_i$.
The Newton terms in the matrices of~\eqref{eq:QJ} cancel. By the
$C^1$ dependence in $(\mu,\zeta)$ and $\zeta=O(J^2)$,
\begin{align*}
 (G_{\mu,J}-G_{\mu_0,0})_{ij}
 &=\int\big(h'(R_{\mu,J})-h'(R_{\mu_0,0})\big)f_i f_j
    +\frac{J^2}{I_{\mu,J}^3}l_i l_j\\
 &=O(|\mu-\mu_0|+J^2),
\end{align*}
uniformly over the finitely many entries, since $I_{\mu,J}$ stays
bounded away from zero. Hence
$\|G_{\mu,J}-G_{\mu_0,0}\|_{\rm op}
 \le N\max_{i,j}|(G_{\mu,J}-G_{\mu_0,0})_{ij}|<c$
on a smaller neighborhood. Theorem~\ref{thm:principal} gives
the dimension bound, and Proposition~\ref{prop:soft-analytic}
gives real analyticity at each fixed star.

\emph{Alternating extrema from the variational equation.}
Write $L=L(a)$ for the stellar radius, so $L_a$ still denotes
the length scale of the core. The integral equation for $w$ has
a $C^1$ dependence on $a$ on every fixed finite radial interval.
Indeed, near zero the integral operator has derivative in $w$
bounded by $4\pi s^2\sup |G'|/6$ on a bounded range, since the integral
kernel is $-4\pi r(1-r/s)$ for $0<r<s$. We can therefore
differentiate its fixed point and then continue by the regular
equation away from zero. The extension of $G$ through zero is
$C^1$, and $w'(L)<0$ gives $C^1$ dependence of the first zero.
At fixed $s$ put $z=\partial_a w$ and $q=-s^2\partial_s z$. Then
\[
 z(0)=1,\quad q(0)=0,\qquad
 z'=-q/s^2,\qquad q'=4\pi s^2G'(w)z .
\]
In particular $q=O(s^3)$ locally uniformly in $a$. Since
$(s^2w')'(L)=0$, differentiation of the surface mass gives
\[
 \frac{d}{da} M_0(G(a))=\frac{d}{da}[-L(a)^2w'(L(a),a)]=q(L(a),a).
\]
The vector $(z,q)$ never vanishes by uniqueness away from zero.
Let $\Theta$ be its continuous argument starting at zero. Thus
$(z,q)=(z^2+q^2)^{1/2}(\cos\Theta,\sin\Theta)$ and
\[
 \partial_s\Theta=
 \frac{4\pi s^2G'(w)z^2+q^2/s^2}{z^2+q^2}>0\quad(0<s<L).
\]
Integration from zero defines the same lift for all $a$, with
integrand $O(s^2)$ near zero. Hence $\Theta(L(a),a)$ is continuous.

To count zeros of $z$, let $t=e^\tau$ and set
$Y(\tau)=t^{1/2}z(L_at,a)$, rescaling after differentiation.
From $4\pi L_a^2G'(a u_a)=F_a'(u_a)$ we get
\[
 \ddot Y+V_aY=0,\qquad V_a=t^2F_a'(u_a)-\tfrac14.
\]
Fix $0<2\delta<36/25-1/4$. On any fixed interval of arbitrarily
large finite length sufficiently far to the right in $\tau$,
$6t^2u^5-1/4>2\delta$. By the compact-interval convergence above,
for all sufficiently large $a$ this interval lies inside the
rescaled star and $V_a>\delta$ there. A continuous argument of
$(Y,-\dot Y/\sqrt\delta)$ has derivative
\[
 \frac{V_aY^2+\dot Y^2}{\sqrt\delta\,(Y^2+\dot Y^2/\delta)}
 \ge\sqrt\delta .
\]
Each crossing of $\pi/2$ modulo $\pi$ gives a zero of $z$.
The number of interior zeros therefore tends to infinity, and
so does $\Theta(L(a),a)$ by its strict increase in $s$.

Starting above the density threshold for the negative planes,
choose $2p$ increasing central enthalpies at which the surface
angle takes consecutive values $\pi/2+j\pi$, starting with a
sufficiently large even $j$. Continuity and divergence give these
choices successively. The corresponding central densities
$\mu_1^-<\mu_1^+<\cdots<\mu_p^-<\mu_p^+$ satisfy
$M_0'(\mu_i^-)>0$ and $M_0'(\mu_i^+)<0$, since $h'>0$.
On $I_{N,p}=[\mu_1^-,\mu_p^+]$ a finite cover by the neighborhoods
of the negative planes gives a common $J_{N,p}>0$. By joint $C^1$
dependence of the mass, decreasing $J_{N,p}$ preserves these
derivative signs for $|J|<J_{N,p}$. Each interval
$[\mu_i^-,\mu_i^+]$ then has an interior maximum, and each gap
$[\mu_i^+,\mu_{i+1}^-]$ has an interior minimum.

\emph{Comparison with the mass--radius spiral.}
The spiral theorem of Heinzle and Uggla gives a second construction
of the interval. With $H=h(\rho)$ the index function
in~\cite[preprint, Sect.~2, (2)--(3)]{hu} is
\begin{equation*}
 n(H)=\frac{H}{\rho}\frac{d\rho}{dH}=\frac{H}{P_2'(\rho)}\,.
\end{equation*}
Differentiating the expansions of~$P_2$ above and integrating~$h^\prime(\rho)=P_2^\prime(\rho)/\rho$ give
\begin{align*}
 P_2'(\rho)&=\tfrac53K\rho^{2/3}(1+O(\rho)),&
 h(\rho)&=\tfrac52K\rho^{2/3}(1+O(\rho))&&(\rho\downarrow0)\,,\\
 P_2'(\rho)&=\tfrac76K\sqrt{\rho_c}\rho^{1/6}(1+O(\rho^{-1})),&
 h(\rho)&=7K\sqrt{\rho_c}\rho^{1/6}+O(1)&&(\rho\to\infty)\,.
\end{align*}
Inverting the enthalpy expansions and using
$\frac{d}{dH}P_2(G(H))=G(H)$ give
\[
\begin{aligned}
 G(H)&=c_-H^{3/2}(1+O(H^{3/2})),&
 P_2(G(H))&=\tfrac25 c_-H^{5/2}(1+O(H^{3/2})) &&(H\downarrow0),\\
 G(H)&=c_+H^6(1+O(H^{-1})),&
 P_2(G(H))&=\tfrac17 c_+H^7(1+O(H^{-1})) &&(H\to\infty).
\end{aligned}
\]
Thus~$n(H)=3/2+O(H^{3/2})$ as~$H\downarrow0$ and~$n(H)=6+O(H^{-1})$ as~$H\to\infty$. Since~$P_2$ is smooth and~$P_2'>0$ for~$\rho>0$, $n$ is smooth on~$(0,\infty)$. We check the endpoint regularity in~\cite[preprint, Sect.~3, p.~5, after (7c)]{hu}. For~$0<\varepsilon<1$, put~$\vartheta=H^\varepsilon/(1+H^\varepsilon)$. Since~$d\rho/dH=\rho/P_2'(\rho)$, we have
\begin{equation*}
 \varepsilon\vartheta(1-\vartheta)\frac{dn}{d\vartheta}
 =H\frac{dn}{dH}
 =n\left(1-n\frac{\rho P_2''(\rho)}{P_2'(\rho)}\right)\,.
\end{equation*}
The differentiated expansions of~$P_2$ give~$\rho P_2''/P_2'=2/3+O(\rho)$ at zero and~$1/6+O(\rho^{-1})$ at infinity. Hence~$dn/d\vartheta=O(H^{3/2-\varepsilon})$ as~$H\downarrow0$ and~$dn/d\vartheta=O(H^{\varepsilon-1})$ as~$H\to\infty$. Thus~$n$ extends to a~$C^1$ function of~$\vartheta$ on~$[0,1]$ with endpoint values~$n_0=3/2$ and~$n_1=6$.

Since $0<n_0\le3$ and $n_1>5$, the mass--radius curve has
the spiral asymptotics of Heinzle and Uggla~\cite{hu}
(Theorem~6.4, (31)--(32) of
\href{https://arxiv.org/abs/astro-ph/0211628v1}{arXiv:astro-ph/0211628v1}).
With $H_\mu=h(\mu)$, projection onto the mass coordinate gives
\begin{equation*}
 M_0(\mu)=M_\infty+H_\mu^{-\sigma}
        \big(A\cos(q\log H_\mu+\delta)+o(1)\big),
 \qquad \sigma,q,A>0.
\end{equation*}
For $n_1=6$ the exponents are $\sigma=(n_1-5)/4=1/4$ and
$q=\sqrt{7n_1^2-22n_1-1}/4=\sqrt{119}/4$.
The mass projection is the scalar product of the second row of a
nonsingular matrix with a rotating nonzero vector. Thus $A$ is
the product of their Euclidean norms and is positive.
Absorb the sign of the angle into $\delta$. Since $H_\mu$ increases
to infinity, choose $2p+1$ successive phases at sufficiently large
central densities
\[
 a_0<b_1<a_1<\cdots<b_p<a_p
\]
with cosine $-1$ at each $a_i$ and $1$ at each $b_i$, and with
the remainder smaller than $A/2$ in modulus. Then
$M_0(a_i)<M_\infty<M_0(b_j)$ for all the indicated $i,j$.
A finite subcover of $I_{N,p}=[a_0,a_p]$ by the neighborhoods
above gives a common bound $J_{N,p}>0$ ensuring $m(\mu,J)\ge N$
throughout $I_{N,p}$ for $|J|<J_{N,p}$.
Shrink the bound to ensure
\[
 \sup_{I_{N,p}}|M_J-M_0|<
 \tfrac13\min_{1\le i\le p}
 \big\{M_0(b_i)-M_0(a_{i-1}),\,M_0(b_i)-M_0(a_i)\big\}.
\]
For each such $J$ a maximizer $\mu_i$ on $[a_{i-1},a_i]$
lies in the interior. Between $\mu_i$ and $\mu_{i+1}$ the value
at $a_i$ is strictly below both endpoint values, so a minimum on
$[\mu_i,\mu_{i+1}]$ is also interior. All these extrema are
stationary since $M_J$ is $C^1$. This second argument compares only mass values,
so no differentiation of the spiral remainder is needed.
\end{proof}

Taking $p=2$ gives, in particular, a local maximum preceded
by another local maximum at the same $J$. The bound $J_{N,p}$
may depend on the chosen finite interval, on $N$ and on $p$.
%============================================================================
\appendix
%============================================================================
\section{Path norm and differential of the local flow}\label{sec:differential}
Fix a compact interval $I=[s,s+\tau]$ of positive length.
In the notation of Theorem~\ref{thm:local} we measure variations
of a solution in the following space.
Here $Q$ denotes a triple. We use $B$ for the skew matrix in the rotating-frame equation. For $Q=(\eta,v,z)$ put
\begin{align}
 \|Q\|_{\mathcal Z(I)}^2={}&
 \|\eta\|_{CH^3}^2+\|v\|_{CH^2}^2+\|z\|_{CH}^2
       +\|v\|_{L^2H^3}^2+\|z\|_{L^2H^1}^2,
 \label{B1:path-norm}\\
 &\eta_t=v,\qquad v_t=z .
 \notag
\end{align}
By $\mathcal Z(I)$ we mean the space of triples of finite norm~\eqref{B1:path-norm} satisfying the two kinematic identities in distributions. Indeed,
\[
 C(I;H^3)\times(CH^2\cap L^2H^3)\times(CH\cap L^2H^1)
\]
is complete in the displayed norm. Convergence in $H$ implies distributional convergence on $\Omega$, since $R$ is bounded below on compact subsets of $\Omega$. Hence the two identities define a closed subspace. For example, if $K\Subset\Omega$ and $\phi$ is supported on $I\times K$,
\[
 \left|\int_I\!\int_\Omega (z_n-z)\cdot\phi\right|
 \le (\min_K R)^{-1/2}\|z_n-z\|_{CH}\|\phi\|_{L^1(I;L^2)} .
\]
For the continuous representatives the two identities imply, by integration,
\[
 \eta(t)-\eta(s)=\int_s^t v(r)\,dr\quad\text{in }H^3,\qquad
 v(t)-v(s)=\int_s^t z(r)\,dr\quad\text{in }H^1.
\]
The integrals exist by the two $L^2$ bounds in~\eqref{B1:path-norm}.

Use the sum norm on $X_{\rm ch}=H^3\times H$ with the specified
symmetries. For free initial coordinates $x$ write
$\Phi(x)=(Y-\Id,U,V)$ on the common interval $[0,T_*]$.
Theorem~\ref{thm:local} gives a $C^q$ map into the product of the
five path spaces. Since $\mathcal Z([0,T_*])$ is closed and linear,
all difference quotients and their limits also take values there.
Define $\mathcal E_t(\eta,v,z)=(\eta(t),cv(t)-z(t))$.
For $D\Phi(x)h=(\eta,v,z)$ the free time map
$F_t=\mathcal E_t\Phi$ satisfies $DF_t(x)h=(\eta(t),cv(t)-z(t))$.
In the axisymmetric class put $\mathcal J(\xi,u,v)=(\xi,cu-v)$
on $\mathcal X_g$. Propositions~\ref{B1:chart} and~\ref{B1:evolution}
give
\[
 (D\Phi(0)h)(t)=S_g(t)\mathcal J^{-1}h,\qquad
 DF_t(0)=\mathcal J S_g(t)\mathcal J^{-1}.
\]
Under $\mathsf E_4$, continuity at zero bounds the second derivative
of $\Phi$ on a smaller ball. Integration along the segment from $x$
to $x+h$ gives
\[
 \|\Phi(x+h)-\Phi(x)-D\Phi(x)h\|_{\mathcal Z([0,T_*])}
 \le C\|h\|_{X_{\rm ch}}^2
\]
whenever both endpoints lie in this ball. The constant also bounds
the corresponding remainders at each fixed time, up to the norm
of the coordinate projection.
%============================================================================
\section{Higher-order expansions of the unstable curve}\label{sec:quant}

We use the normalized unstable curve to construct finite expansions and to control solutions with a prescribed initial deformation. Assume the fixed-star hypotheses of Sect.~\ref{sec:setup} and $m=1$. By Theorem~\ref{thm:intro-index}, the spectrum in the open right half-plane consists of one real, algebraically simple eigenvalue $\lambda$. We use the normalization~$\|u_1\|_H=1$ of Lemma~\ref{lem:mode-lift}. For the slowly rotating equilibria in~\eqref{eq:parameter-regime}, the mode and all the constructions below respect reflection symmetry. For other equilibria the reflection assertions require both a reflection-symmetric reference and a reflection-equivariant growing mode.

For material triples and their differences we use the product space
\begin{equation}\label{eq:raw-graph-product}
 \begin{aligned}
 \mathcal Y_g&=H^3(\Omega;\R^3)\times H^2(\Omega;\R^3)\times H,\\
 \| (\eta,v,z)\|_{\mathcal Y_g}
   &=\|\eta\|_{H^3}+\|v\|_{H^2}+\|z\|_H.
 \end{aligned}
\end{equation}
Here the three factors are restricted to axisymmetric fields. The product space imposes no compatibility condition. We reserve~$\mathcal X_g$ for the subspace satisfying the linear compatibility condition.

Fix the deformation ball and the chart parameter~$c>0$. Choose any integer~$N\ge2$, put~$q=N+1$ and impose the pressure condition
\begin{equation}\label{eq:kinetic-eos}
 \mathsf E_{q+2}=\mathsf E_{N+3}.
\end{equation}
Proposition~\ref{prop:B0-pressure} gives a $C^q$ pressure map into $H^2$. Lemma~\ref{packet:gravity} gives analytic dependence of the Newton field on the deformation with values in $H^2$. Since $H^2$ is an algebra, $(Y,U)\mapsto A(DY)DU$ is analytic with values in $H^2$ when both arguments belong to $H^3$ and $Y$ is in the deformation ball. These bounds allow pressure laws that differ from a pure power near vacuum. In particular, a pressure law satisfying the fixed-star hypotheses that is smooth at positive densities and agrees with a polytrope near zero satisfies all the finite derivative bounds used here. The constants may depend on the star, the viscosities, the fixed chart parameter~$c$, the order of expansion, and the chosen coefficient bounds.

\begin{proposition}
\label{prop:finite-jet-comparison}
There are $\theta,\delta_*,C_N>0$, with $\delta_*\le\theta$, such that
for every $0<\delta<\delta_*$ the compatible initial data of
Proposition~\ref{prop:prepare} satisfy
\begin{equation}\label{eq:kinetic-initial-smallness}
 \|Y_0-\Id\|_{H^3}+\|U_0\|_{H^2}+\|V_0\|_H\le C_N\delta.
\end{equation}
They have the reference mass and angular momentum, zero axial momentum,
and zero axial first moment. The strong solution $Z=(Y,U,V)$ exists through
\begin{equation}\label{eq:kinetic-time}
 T_\delta=\lambda^{-1}\log(\theta/\delta)
\end{equation}
and, for $a(t)=\delta e^{\lambda t}$ and the polynomial path
$Z^a=(Y^a,U^a,V^a)$ in \eqref{eq:finite-approximation}, satisfies
\begin{align}\label{eq:finite-jet-comparison-summary}
 \|Z(t)-Z^a(t)\|_{\mathcal Y_g}&\le C_Na(t)^q,\notag\\
 \int_0^t\bigl(\|U-U^a\|_{H^3}^2+\|V-V^a\|_{H^1}^2\bigr)\,ds
   &\le C_Na(t)^{2q},\qquad 0\le t\le T_\delta.
\end{align}
The solution stays in a fixed small material chart and preserves the
exact constraints, orientation, injectivity, positive interior density
and the physical vacuum boundary condition. Reflection equivariance holds when the additional
symmetry hypotheses on the slowly rotating equilibria are imposed.
The constants are fixed for the selected star and may deteriorate
near a turning point or in a zero-viscosity limit.
\end{proposition}

We identify the Taylor coefficients of the exact curve by solving
successive elliptic problems. We record the residual and its traction
for the truncated polynomial. To construct compatible initial data we
use the static chart, then compare the solution with the exact curve
on successive time intervals.
For kinetic escape along the exact curve the base pressure law suffices
by Corollary~\ref{cor:base-energy}.

\subsection{Taylor remainders and pressure derivatives}\label{sec:finite-jet-eos}

\begin{lemma}\label{lem:B0-Taylor}
Let $\mathcal B$ be a Banach space, let $q\ge3$ be an integer, and let
$F\in C^q([-a_*,a_*];\mathcal B)$ with
$F^{(j)}(0)=0$ for $0\le j\le q-1$. Put
$M=\sup_{|a|\le a_*}\|F^{(q)}(a)\|_{\mathcal B}$.
Then, for $j=0,1,2$,
\begin{equation}\label{eq:B0-Taylor}
 \|F^{(j)}(a)\|_{\mathcal B}
                 \le \frac{M|a|^{q-j}}{(q-j)!}.
\end{equation}
For $\mathcal D=\lambda a\partial_a$, this implies
\begin{equation}\label{eq:B0-time-orders}
 \sum_{j=0}^2\|\mathcal D^jF(a)\|_{\mathcal B}
                                      \le C_{q,\lambda}M|a|^q.
\end{equation}
\end{lemma}
\begin{proof}
Taylor's formula on the segment from $0$ to $a$ gives
\[
 F^{(j)}(a)=\frac{a^{q-j}}{(q-j-1)!}
    \int_0^1(1-t)^{q-j-1}F^{(q)}(ta)\,dt .
\]
The weight has integral $1/(q-j)$, giving~\eqref{eq:B0-Taylor}.
Since $\mathcal DF=\lambda aF'$ and $\mathcal D^2F=\lambda^2(aF'+a^2F'')$,
\eqref{eq:B0-time-orders} follows with
$C_{q,\lambda}=1/q!+(|\lambda|+\lambda^2)/(q-1)!+\lambda^2/(q-2)!$.
\end{proof}

\begin{remark}\label{rem:B0-scope}
The higher-order family $\mathsf E_{q+2}$ gives a sufficient derivative
count for the Taylor expansion. With $q=N+1$ this is
precisely $\mathsf E_{N+3}$ in Theorem~\ref{thm:B0-finite}. It allows
pressure laws such as $P(r)=Kr^\gamma(1+cr^{a_0})$ near zero with $c>0$.
For a fixed star of index one, differentiability of the local flow and
the characterization of solutions that converge exponentially to the equilibrium as~$t\to-\infty$
identify the coefficients with those of the normalized unstable curve.

The following example separates the base weighted bounds through
order three from the additional family. Take $b>a_0$ and near zero set
\begin{equation}
 P(r)=Kr^\gamma+\varepsilon r^{\gamma+a_0+3b}\sin(r^{-b}),
 \qquad \varepsilon\ne0.
\end{equation}
To count the powers, put $\nu=\gamma+a_0+3b$. For each $\ell\le4$,
\[
 \partial_r^\ell\big(r^\nu\sin(r^{-b})\big)
 =\sum_{j=0}^\ell c_{\ell j}\,r^{\nu-\ell-jb}\sin^{(j)}(r^{-b}),
\]
where $\sin^{(j)}$ means the ordinary $j$th derivative of the sine.
Indeed, $c_{00}=1$ and the product rule gives
\[
 c_{\ell+1,j}=(\nu-\ell-jb)c_{\ell j}-b\,c_{\ell,j-1},
 \qquad c_{\ell j}=0\ \text{for }j\notin\{0,\ldots,\ell\}.
\]
It follows that $c_{\ell\ell}=(-b)^\ell$. For $0\le\ell\le3$ the
perturbation after $\ell$ derivatives is therefore bounded by
$C_\ell r^{\gamma+a_0+3b-\ell(b+1)}
\le C_\ell r^{\gamma+a_0-\ell}$ for $r\le1$.
The derivative of the oscillatory perturbation is of higher order than
$r^{\gamma-1}$, so $P'>0$ in a sufficiently small interval.
For a global law, multiply the perturbation by $\chi(r/r_0)$, where
$\chi$ is smooth, equals one on $[0,1]$ and vanishes on $[2,\infty)$.
On $[r_0,2r_0]$ the derivative of the cutoff contributes at most
$C|\varepsilon|r^{\gamma+a_0+3b-1}$. Hence, for small $r_0>0$,
the resulting pressure is strictly increasing, smooth at every
positive density and $C^1$ at zero.
The fourth derivative of $P(r)-Kr^\gamma$ has leading oscillatory term
$\varepsilon b^4 r^{\gamma+a_0-b-4}\sin(r^{-b})$, with a remainder
bounded by $Cr^{\gamma+a_0-4}$. Indeed, every other term has at most three factors from differentiating the phase. Along $r_k=(\pi/2+2\pi k)^{-1/b}$ the sine equals one, so
\[
 \frac{|(P-Kr^\gamma)^{(4)}(r_k)|}{r_k^{\gamma+\widetilde a-4}}
 =r_k^{a_0-b-\widetilde a}\bigl(|\varepsilon|b^4+O(r_k^b)\bigr)
 \longrightarrow\infty\qquad(\widetilde a>0).
\]
Changing the leading exponent or its coefficient cannot repair the
bound, since $P(r)/r^\gamma\to K>0$ already determines both.
Thus the base weighted bounds do not imply $\mathsf E_4$.
\end{remark}
\subsection{The recursion and the exact curve}

For an integer~$N\ge2$, start with~$\xi_1=u_1/\lambda$ and determine~$\xi_2,\ldots,\xi_N\in H^3$ recursively. For a Banach-valued map $F$ of class $C^n$, write $[a^n]F=F^{(n)}(0)/n!$. Given the coefficients of lower degree, set
\begin{equation}
 \xi^{<n}(a)=\sum_{j=1}^{n-1}a^j\xi_j,\qquad
 U^{<n}(a)=\lambda a\partial_a\xi^{<n}(a)
\end{equation}
and define
\begin{equation}\label{eq:coefficient-sources}
 S_n=[a^n]H_*(\xi^{<n},U^{<n}),\qquad
 f_n=[a^n]N_g(\xi^{<n})\,.
\end{equation}
These coefficients belong to~$H^2$ by~\eqref{eq:quantitative-remainders} and the mapping bounds above, since $\xi^{<n}$ and $U^{<n}$ are $H^3$-valued polynomials with zero constant terms. Both remainders and their first derivatives vanish at the origin. More explicitly, put $X_j=(\xi_j,j\lambda\xi_j)$ and
$\mathscr H(\xi,U)=(H_*(\xi,U),N_g(\xi))$. Taylor's formula from
$H^3\times H^3$ into the product of the two $H^2$ spaces gives
\[
 (S_n,f_n)=\sum_{\ell=2}^n\frac1{\ell!}
 \sum_{\substack{j_1+\cdots+j_\ell=n\\ j_1,\ldots,j_\ell\ge1}}
 D^\ell\mathscr H(0)[X_{j_1},\ldots,X_{j_\ell}].
\]
Each index is at most $n-\ell+1\le n-1$. In particular the second-order
sources are
\begin{align*}
 S_2&=DA(I)[D\xi_1]Du_1-\tfrac12 D^2\Phi_*(0)[\xi_1,\xi_1],\\
 f_2&=\tfrac12 D^2G_*(0)[\xi_1,\xi_1].
\end{align*}
Any nonlinear term containing $\xi_n$ or $n\lambda\xi_n$ would have
degree at least $n+1$. Since $m=1$, every $n\lambda$ with $n\ge2$ lies in the resolvent set of $A_E$. Thus Proposition~\ref{prop:pencil} uniquely determines~$\xi_n\in H^3$ from
\begin{equation}\label{eq:coefficient-equation}
 \langle\mathcal P(n\lambda)\xi_n,\varphi\rangle
          =-\int S_n:D\varphi+(f_n,\varphi)_H,\qquad 2\le n\le N\,.
\end{equation}
The stresses and the Newton field transform covariantly, so both sources are equivariant. Uniqueness preserves axial symmetry and, when imposed, reflection symmetry. Only finitely many inversions are required.

Write $\mathcal D_a=\lambda a\partial_a$. With the superscript $a$ indicating dependence on the scalar amplitude, put
\begin{equation}\label{eq:finite-approximation}
 \xi^a=\sum_{n=1}^Na^n\xi_n,\qquad Y^a=\Id+\xi^a,
 \qquad U^a=\mathcal D_a\xi^a,
 \qquad V^a=\mathcal D_a^2\xi^a\,.
\end{equation}

\begin{theorem}[Higher-order asymptotics of the normalized curve]
\label{thm:B0-finite}\label{thm:jet-asymptotic}
For each~$N\ge2$ under~\eqref{eq:kinetic-eos}, the compatible
lift of the intrinsic normalized curve has the expansion
\begin{equation}\label{eq:curvejet}
 \widehat\Gamma(a)- (\Id,0,0)
   =\sum_{k=1}^N a^kz_k+O_{\mathcal Y_g}(|a|^{N+1}),\qquad
 z_k=(\xi_k,k\lambda\xi_k,k^2\lambda^2\xi_k),
\end{equation}
where $\mathcal Y_g$ carries the product norm in~\eqref{eq:raw-graph-product}.
The normalized mode fixes $\xi_1=u_1/\lambda$, and
\eqref{eq:coefficient-equation} determines $\xi_k$ for $2\le k\le N$.
The full curve satisfies the nonlinear compatibility condition.
The higher coefficients satisfy the inhomogeneous identities
\eqref{eq:coefficient-equation}, so the expansion is taken in
$\mathcal Y_g$ without any assumption of linear compatibility for them. For the corresponding solutions on the unstable curve, if $|a(0)|$ is sufficiently small, then for every $t\le0$ we have
\begin{equation}\label{eq:jet-dissipation-tail}
 \int_{-\infty}^t\left(
 \|U-U^a\|_{H^3}^2+\|V-V^a\|_{H^1}^2\right)\,ds
 \le C_N|a(t)|^{2(N+1)},\qquad a(t)=a(0)e^{\lambda t}.
\end{equation}
In fact,
\[
 \|U(a)-U^a\|_{H^3}+\|V(a)-V^a\|_{H^2}\le C_N |a|^{N+1}.
\]
\end{theorem}
\begin{proof}
Put $\widehat\Gamma=(Y,U,V)$. By Theorems~\ref{B2:manifold}
and~\ref{B1i:normalized-curve} the lift is $C^q$ into $\mathcal Y_g$.
Differentiation along $a(t)=ae^{\lambda t}$ gives
\begin{equation}\label{eq:jet-kinematics}
 U(a)=\lambda aY'(a),\qquad V(a)=\lambda aU'(a)\,.
\end{equation}
Initially these equalities hold in $H^2$ and $H$. The right sides
take values in $H^3$ and $H^2$, respectively, which embed injectively
in the former spaces. Let $y_j=[a^j]Y$. For $G=Y,U$ in $H^3,H^2$,
respectively, apply Lemma~\ref{lem:B0-Taylor} to
$G-\sum_{j=0}^Na^j[a^j]G$. With $q=N+1$ this gives
\[
 \left\|a G'(a)-\sum_{j=1}^N j a^j [a^j]G\right\|\le C_N|a|^q.
\]
Comparing in $H^2$ and $H$, respectively, gives
$[a^j]U=j\lambda y_j$ and $[a^j]V=(j\lambda)^2y_j$ for
$1\le j\le N$. The preceding estimate for $Y'$ and $U'$, with the
factor $a$, gives the corresponding errors $O(|a|^q)$ in $H^3$ for
$U$ and $H^2$ for $V$. The same lemma gives the $H^3$ error for $Y$.

The tangent normalization gives $y_1=\xi_1$. Suppose $y_j=\xi_j$
for $1\le j<n\le N$. Put $\mathscr X=(Y-\Id,U)$ and
$\mathscr X_{<n}=(\xi^{<n},U^{<n})$. In $H^3\times H^3$,
\[
 \mathscr X-\mathscr X_{<n}
 =a^n(y_n,n\lambda y_n)+O(|a|^{n+1})
\]
by the estimates above, since $n+1\le q$.
As $D\mathscr H(0)=0$,
\[
 \|\mathscr H(\mathscr X)-\mathscr H(\mathscr X_{<n})\|_{H^2\times H^2}
 \le C(\|\mathscr X\|+\|\mathscr X_{<n}\|)\|\mathscr X-\mathscr X_{<n}\|
 =O(|a|^{n+1})
\]
by integration along the segment in $H^3\times H^3$. Thus the nonlinear
coefficient is exactly~\eqref{eq:coefficient-sources}. Comparing degree
$n$ in~\eqref{eq:quantitative-linear-plus} gives, for every $\varphi\in H^1$,
\begin{align*}
 &((n\lambda)^2 y_n+2n\lambda B y_n-G_1 y_n,\varphi)_H
 +n\lambda a_0(y_n,\varphi)-\int P_1y_n:D\varphi\\
 &\hspace{25mm}=-\int S_n:D\varphi+(f_n,\varphi)_H\,.
\end{align*}
Writing $\mathbf n$ for the outer unit normal, we obtain the traction
$n\lambda\mathbb T(Dy_n)\mathbf n=-S_n\mathbf n$ because $P_1y_n$ has zero trace. Since~$n\lambda$ is in the energy resolvent for~$n\ge2$, Proposition~\ref{prop:pencil} gives~$y_n=\xi_n$. Finally the squared velocity and acceleration errors integrate to at most
\begin{equation*}
 C_N |a(t)|^{2q}\int_{-\infty}^t e^{2q\lambda(s-t)}\,ds
 =\frac{C_N}{2q\lambda}|a(t)|^{2q}\,,
\end{equation*}
which proves~\eqref{eq:jet-dissipation-tail}.
\end{proof}

\subsection{The residual and its traction}
Define the paired residuals
\begin{equation}\label{eq:paired-residual}
 \mathcal S=H_*(\xi^a,U^a)-\sum_{n=2}^Na^nS_n,
 \qquad f_{\rm res}=N_g(\xi^a)-\sum_{n=2}^Na^nf_n\,.
\end{equation}
The formula following~\eqref{eq:coefficient-sources} gives
$[a^n](\mathcal S,f_{\rm res})=0$ for $0\le n\le N$.
Multiply~\eqref{eq:coefficient-equation} by $a^n$ and add the mode
equation at degree one. Since $\mathcal D_a(a^n)=n\lambda a^n$,
the sum of the right sides is
\[
 -\int(H_*(\xi^a,U^a)-\mathcal S):D\varphi
 +(N_g(\xi^a)-f_{\rm res},\varphi)_H .
\]
Restoring the nonlinear terms by~\eqref{eq:quantitative-linear-plus} yields
\begin{align}\label{eq:approximate-momentum}
 (V^a+2BU^a,\varphi)_H+a_{Y^a}(U^a,\varphi)
 &=\int\Phi_*(\xi^a):D\varphi+(G_*(\xi^a),\varphi)_H\notag\\
 &\quad+\int\mathcal S:D\varphi-(f_{\rm res},\varphi)_H\,.
\end{align}
Set
\[
 T^a=S_v(Y^a,U^a)-\Phi_*(\xi^a)-\mathcal S,\qquad
 h^a=V^a+2BU^a-G_*(\xi^a)+f_{\rm res}.
\]
By axial averaging~\eqref{eq:approximate-momentum} holds for all $H^1$
tests. Hence $\Div T^a=Rh^a$ in the interior, and since $T^a\in H^2$,
\[
 \int_{\partial\Omega}(T^a n)\cdot\varphi
   =\int_\Omega T^a:D\varphi+(h^a,\varphi)_H=0.
\]
Surjectivity of the trace and $\Phi_*(\xi^a)|_{\partial\Omega}=0$ give
$S_v(Y^a,U^a)n=\mathcal S n$.

There are finite $B_N,K_N$ and $\theta_N>0$ such that, for $|a|\le\theta_N$,
\begin{align}
 \|\xi^a\|_{H^3}+\|U^a\|_{H^3}+\|V^a\|_{H^3}
       &\le B_N|a|,\notag\\
 \|U^a-a u_1\|_H&\le B_Na^2,\label{eq:approximation-bounds}\\
 \sum_{m=0}^2\left(\|\mathcal D_a^m\mathcal S\|_{H^2}
                +\|\mathcal D_a^m f_{\rm res}\|_{H^2}\right)
       &\le K_N|a|^q\,.
 \label{eq:residual-derivatives}
\end{align}
For $\theta_N\le1$ use $\mathcal D_a^m(a^n)=(n\lambda)^ma^n$ with
\[
 B_N=(1+\|R\|_\infty^{1/2})\sum_{n=1}^N
       (1+n\lambda+n^2\lambda^2)\|\xi_n\|_{H^3}.
\]
Shrink $\theta_N$ until $B_N\theta_N$ lies in the deformation ball.
The pair in~\eqref{eq:paired-residual} is $C^q$ into $H^2\times H^2$
by~\eqref{eq:kinetic-eos}. Lemma~\ref{lem:B0-Taylor} therefore gives
\eqref{eq:residual-derivatives}. Along $a(t)=\delta e^{\lambda t}$,
$\partial_t=\mathcal D_a$ and, increasing $K_N$ if needed,
\begin{equation}\label{eq:comparison-residual-bound}
 \mathfrak R^2:=\|\mathcal S\|_{H^2}^2+\|\mathcal S_t\|_2^2
                 +\|f_{\rm res}\|_{H^1}^2+\|\partial_t f_{\rm res}\|_H^2
 \le K_N^2a(t)^{2q}\,.
\end{equation}
In particular, both residuals belong to $C^2(I;H^2)$ on each
compact interval $I$ with $|a(t)|\le\theta_N$. These estimates
describe the defect of the polynomial path itself. The comparison
below uses the unforced local solution map.

\subsection{Correction of the initial data to satisfy the constraints}

Write $P_z=\mathcal P_z$ and $Z_z=\mathcal Z_z/M$ for the axial momentum and the axial coordinate of the center of mass. Thus
\begin{equation}\label{eq:material-constraint-functionals}
 I[Y]=\|QY\|_H^2,\quad
 \mathcal J(Y,U)=(U,QY)_H+\omega I[Y],\quad
 P_z=(U,e_z)_H,\quad Z_z=M^{-1}(Y,e_z)_H\,.
\end{equation}
The material mass is $\int R=M$. Put $J_*=\omega I[\Id]=J$.
By Proposition~\ref{B2:physical}, $P_z=0$, $Z_z=Z_z(\Id)$ and
$\mathcal J=J_*$ on the exact curve. Theorem~\ref{thm:jet-asymptotic}
identifies $(Y^a,U^a)$ as its Taylor polynomial. Since $P_z,Z_z$
are linear, their constraints hold identically on this polynomial.
For $\mathcal J$, set $y_0=\Id$, $y_i=\xi_i$ for $1\le i\le N$.
Only terms of degree greater than $N$ remain, so
\[
 \mathcal J(Y^a,U^a)-J_*=
 \sum_{\substack{0\le i,j\le N\\i+j>N}}a^{i+j}
          (i\lambda y_i+\omega Qy_i,Qy_j)_H .
\]
In particular, since $q=N+1$,
\begin{equation}\label{eq:angular-defect-order}
 |\mathcal J(Y^a,U^a)-J_*|\le C_N|a|^q\,.
\end{equation}

To identify the residual pairings, restore the equilibrium identity
$\int S_p(\Id):D\varphi+(g[\Id]-B^2\Id,\varphi)_H=0$
in~\eqref{eq:approximate-momentum}. Use the torque and force
cancellations in the proof of Proposition~\ref{prop:physical-energy}.
Indeed $D(QY^a)(DY^a)^{-1}=Q$ is skew and $De_z=0$.
For the Newton term the symmetrized numerator is
$\Delta Y^a\cdot Q\Delta Y^a=0$ or $\Delta Y^a\cdot 0=0$,
where $\Delta$ denotes a two-point difference. Moreover,
$(B^2Y^a,QY^a)_H=(B^2Y^a,e_z)_H=0$, and
\[
 \mathcal D_a\mathcal J
 =(V^a,QY^a)_H+(U^a,QU^a)_H+2\omega(QU^a,QY^a)_H
 =(V^a+2BU^a,QY^a)_H .
\]
Thus the two tests give
\begin{equation}\label{eq:approximate-angular-defect}
 \mathcal D_a\mathcal J(Y^a,U^a)
     =\int\mathcal S:D(QY^a)-(f_{\rm res},QY^a)_H
     =O_N(|a|^q)\,,
\end{equation}
and $\mathcal D_aP_z(U^a)=-(f_{\rm res},e_z)_H$. Consequently
\begin{equation}\label{eq:exact-axial-defect}
 P_z(U^a)=0,\qquad (f_{\rm res}(a),e_z)_H=0,
 \qquad Z_z(Y^a)=Z_z(\Id)\,.
\end{equation}
The torque estimate also follows by applying $\mathcal D_a$ to the
finite sum above.

\begin{proposition}\label{prop:prepare}
Fix $c>0$ independently of $N$. For all sufficiently small $\delta>0$, the approximation admits axisymmetric compatible data with $Y_0=Y^a(\delta)$, mass $M$, angular momentum $J_*$, $P_z=0$, $Z_z=Z_z(\Id)=0$, and
\begin{equation}\label{eq:prepared-error}
 \|U_0-U^a(\delta)\|_{H^3}
                    +\|V_0-V^a(\delta)\|_H\le C_N\delta^q\,.
\end{equation}
These data satisfy~\eqref{eq:kinetic-initial-smallness}.
For reflection-equivariant data in the reflection-symmetric equilibrium family, the corrected initial data have the same symmetry.
\end{proposition}
\begin{proof}
Evaluate all polynomial quantities at $a=\delta$. Keep the
prescribed deformation and recover the velocity by~\eqref{eq:W-static}
with zero source, setting
\begin{equation}\label{eq:preparation-equation}
 Y_0=Y^a,\qquad W^a=cU^a-V^a,\qquad
 \widetilde U_0=K(Y_0,W^a),\qquad
 \widetilde V_0=c\widetilde U_0-W^a .
\end{equation}
This gives compatible data with zero natural traction.
For the exact curve set $W(\delta)=cU(\delta)-V(\delta)$.
The stronger estimates in Theorem~\ref{thm:jet-asymptotic} give
\[
 \|Y_0-Y(\delta)\|_{H^3}+\|W^a-W(\delta)\|_{H^1}\le C_N\delta^q .
\]
The static recovery is locally Lipschitz from $H^3\times H^1$
into $H^3$ by Proposition~\ref{prop:chart}.
Indeed the additional stress in subtracting the two chart equations
is $[A(DY(\delta))-A(DY_0)]DU(\delta)$, bounded in $H^2$ by
$C\|Y_0-Y(\delta)\|_{H^3}\|U(\delta)\|_{H^3}$.
Apply~\eqref{eq:deformed-recovery} with $k=1$ after the coercive
estimate. Comparison first with $U(\delta)$ and then with $U^a$ gives
\begin{equation}\label{eq:first-preparation}
 e_0:=\widetilde U_0-U^a,\qquad
 \|e_0\|_{H^3}\le C_N\delta^q,\qquad
 \widetilde V_0=V^a+ce_0 .
\end{equation}
Since $(U^a,e_z)_H=0$ identically in the amplitude, differentiation
gives $(V^a,e_z)_H=0$, hence $(W^a,e_z)_H=0$.
Testing the static equation with $e_z$ gives
$c(\widetilde U_0,e_z)_H=0$ by the zero net Newton force and $Be_z=0$.
Mass and center are unchanged.

Next put
\begin{equation}\label{eq:angular-preparation}
 b=\frac{J_*-\mathcal J(Y_0,\widetilde U_0)}{I[Y_0]},
 \quad w_0=bQY_0,
 \quad U_0=\widetilde U_0+w_0,
 \quad V_0=\widetilde V_0-2Bw_0\,.
\end{equation}
By~\eqref{eq:approximation-bounds}, $I[Y_0]=I[\Id]+O_N(\delta)$.
Hence~\eqref{eq:angular-defect-order} and~\eqref{eq:first-preparation} give
\[
 |b|\le\frac{C_N\delta^q+\|e_0\|_H\sqrt{I[Y_0]}}{I[Y_0]}
       \le C_N'\delta^q.
\]
Since $Dw_0(DY_0)^{-1}=bQ$ is skew, $\mathbb T(bQ)=0$. Therefore
\[
 a_{Y_0}(w_0,\varphi)+(-2Bw_0+2Bw_0,\varphi)_H=0,\qquad
 (w_0,QY_0)_H=bI[Y_0],\qquad (w_0,e_z)_H=0 .
\]
This preserves compatibility and corrects the angular momentum exactly.
Covariance and uniqueness preserve the imposed symmetries.
By~\eqref{eq:angular-preparation},
\[
 U_0-U^a=e_0+w_0,\qquad V_0-V^a=ce_0-2Bw_0,\qquad
 W_0-(cU^a-V^a)=(cI+2B)w_0 .
\]
As $\|QY_0\|_{H^3}$ is bounded, these identities give
\eqref{eq:prepared-error} and, with~\eqref{eq:approximation-bounds},
\eqref{eq:kinetic-initial-smallness}.
\end{proof}

\subsection{Comparison and continuation}
\begin{proof}[Proof of Proposition~\ref{prop:finite-jet-comparison}]
Work in the free chart of Sect.~\ref{sec:B1-intrinsic}. Fix~$0<\tau\le T_*$ and write~$r=e^{\lambda\tau}$ and~$L=D\Phi_\tau(0)$. For~$\lambda<\mu<q\lambda$ use
\begin{equation}\label{eq:step-norm}
 |x|_*=\sup_{n\ge0}e^{-\mu n\tau}\|L^n x\|\,.
\end{equation}
By~\eqref{B1i:linear-bounds} with $0<\varepsilon<\lambda$,
$\|L^n\|\le C e^{\lambda n\tau}$, so $\|x\|\le |x|_*\le C\|x\|$.
Shifting the supremum gives $\|L\|_*\le e^{\mu\tau}$.
Fix $e^{\mu\tau}<\kappa<r^q$. By Theorem~\ref{thm:local}, on some
ball $|x|_*<b$ the full path map on $[0,T_*]$ has bounded derivative
and $\|D\Phi_\tau(x)-L\|_*\le\kappa-e^{\mu\tau}$. Integration along
segments gives $|\Phi_\tau(x)-\Phi_\tau(y)|_*\le\kappa|x-y|_*$
and a uniform Lipschitz bound for the paths on every shorter interval.

At each step for which the solution with these initial data exists, let $x_j$ be its free
coordinates at $j\tau$, and put~$a_j=\delta r^j$, $d_j=|x_j-\Gamma(a_j)|_*$. The linear map $\mathcal L_c(\eta,v,z)=(\eta,cv-z)$ satisfies
\[
 |\mathcal L_c(\eta,v,z)|_*
 \le C\big(\|\eta\|_{H^3}+c\|R\|_\infty^{1/2}\|v\|_{H^2}
                      +\|z\|_H\big).
\]
Using $x_0-\Gamma(\delta)=\mathcal L_c(Z(0)-\widehat\Gamma(\delta))$,
\eqref{eq:prepared-error} and \eqref{eq:curvejet} give
\[
 d_0\le C_c\big(\|Z(0)-Z^a(\delta)\|_{\mathcal Y_g}
         +\|Z^a(\delta)-\widehat\Gamma(\delta)\|_{\mathcal Y_g}\big)
 \le C_N\delta^q .
\] With this initial-error constant fixed, choose $0<\theta\le\theta_N$ strictly inside the interval for $\Gamma$ and so small that
\begin{equation}\label{eq:step-ball}
 \sup_{|a|\le\theta}|\Gamma(a)|_*+C_N\theta^q<b/2\,.
\end{equation}
Take $\delta_*\le\theta$ within the range of Proposition~\ref{prop:prepare}. If~$a_{j+1}\le\theta$ and~$x_j$ is in the ball, the solution exists for the next step. Since $\Phi_\tau\Gamma(a_j)=\Gamma(a_{j+1})$ by~\eqref{B1i:normalized-curve-eq}, the Lipschitz estimate yields $d_{j+1}\le\kappa d_j$. Starting at $j=0$ and using~\eqref{eq:step-ball} to keep the next point inside the ball gives
\begin{equation*}
 d_j\le C_N\kappa^j\delta^q=C_Na_j^q(\kappa/r^q)^j\le C_Na_j^q,\qquad |x_j|_*<b/2\,.
\end{equation*}
The common local time also covers the last partial step.
On each nonempty step $I_j=[j\tau,\min((j+1)\tau,T_\delta)]$
of positive length the path estimate gives
\[
 \|Z-\widehat\Gamma(a(\cdot))\|_{\mathcal Z(I_j)}\le C d_j
\]
with the path norm~\eqref{B1:path-norm}. By Theorem~\ref{thm:jet-asymptotic},
the difference $\widehat\Gamma(a(s))-Z^a(a(s))$ is bounded in
$H^3\times H^3\times H^2$ by $C_N a(s)^q$. Thus, for $s\in I_j$,
\begin{align*}
 \|Z(s)-Z^a(a(s))\|_{\mathcal Y_g}
 &\le Cd_j+C_N a(s)^q\le C_N' a(s)^q,\\
 \int_{I_j\cap[0,t]}(\|U-U^a\|_{H^3}^2+\|V-V^a\|_{H^1}^2)\,ds
 &\le C d_j^2+C_N\tau r^{2q}a_j^{2q}.
\end{align*}
Take $n=\lfloor t/\tau\rfloor$. If $t=n\tau>0$, the pointwise
bound at $t$ follows from the preceding closed step, and the last
integral has length zero. At $t=0$ use the initial estimate.
Since $a_j^{2q}=a_n^{2q}r^{-2q(n-j)}$ and $a_n\le a(t)$,
the sum of the integrals is bounded by
\begin{equation}\label{eq:error-dissipation}
 C_N(1+\tau r^{2q})\sum_{j=0}^n a_j^{2q}
 \le \frac{C_N(1+\tau r^{2q})}{1-r^{-2q}}a(t)^{2q}\,.
\end{equation}
The path bound keeps all intermediate states in the common chart after a final reduction of~$\theta$, with $\delta_*$ decreased as needed to retain $\delta_*\le\theta$. Proposition~\ref{prop:prepare}, the conservation laws and the local theorem give the stated constraints, symmetries, injectivity and vacuum trace. In particular, the argument applies for every~$N\ge2$ by the choice~$\kappa<r^q$.
\end{proof}

\begin{corollary}\label{thm:kinetic}
After decreasing $\theta$ and $\delta_*$ in
Proposition~\ref{prop:finite-jet-comparison}, its solutions satisfy
\begin{equation}\label{eq:kinetic-escape}
 \|U(T_\delta)\|_H
 =\left(\int_{\Omega(T_\delta)}\rho
              |v-Bx|^2\,dx\right)^{1/2}
 \ge\frac\theta2.
\end{equation}
Here $\delta$ is the modal parameter. The initial graph distance is at most
$C_N\delta$, so any $0<\delta<\min(\delta_*,\varepsilon/C_N)$ meets
a prescribed initial tolerance $\varepsilon>0$.
\end{corollary}
\begin{proof}
Using $\|u_1\|_H=1$ and $\|v\|_H\le\|R\|_\infty^{1/2}\|v\|_{H^2}$, absorb the embedding constant into $C_N$. By \eqref{eq:approximation-bounds} and the comparison,
\[
 \|U(T_\delta)\|_H\ge\theta-B_N\theta^2-C_N\theta^q\ge\theta/2
\]
by choosing $B_N\theta\le1/4$ and $C_N\theta^{q-1}\le1/4$,
with the constants fixed before this final reduction. The physical identity is the same
material mass identity as in \eqref{B1i:kinetic-lower}. This establishes
escape for these initial data.
\end{proof}

%============================================================================
\section{The first mass maximum for the softened pressure}\label{sec:curvature}
We prove~\eqref{eq:softened-mass-hypothesis} for the pressure law~\eqref{eq:softened-EOS}. At the first critical point of the mass curve, the variation of the volume enclosed by a shell of fixed mass has one sign throughout the star. A boundary identity relates the curvature of the mass curve to the third variation of the energy in this direction. Two integrations by parts and a bound on the logarithmic derivative of the pressure determine the sign. In this appendix~$r$ is the spherical radius, $R(a)$ is the surface radius, and~$B$ denotes a pressure coefficient.
 
\subsection{The spherical shooting problem}
The pressure law
\begin{equation}\label{soft:eq:eos}
 P(\rho)=K\rho^{5/3}(1+\rho/\rho_c)^{-5/12}\,,\qquad K,\rho_c>0\,,
\end{equation}
is the first law in~\cite[Example 5.7, (5.29)]{source}. The turning-point results in~\cite[Theorems 1.2 and 1.3]{source} require three conditions on the spherical mass curve. They are precisely the conditions in~\eqref{eq:softened-mass-hypothesis}, or equivalently~\cite[(1.13)]{source}.

Define the enthalpy~$h(\rho)=\int_0^\rho P'(\sigma)\,d\sigma/\sigma$ and its inverse~$G=h^{-1}$ on~$[0,\infty)$. Write~$a=h(\mu)$ for the enthalpy at central density~$\mu$. In units with gravitational constant one, let~$w=w(r,a)$ solve
\begin{equation}\label{soft:eq:ode}
 w_{rr}+\frac2r w_r+4\pi G(w)=0\,,\qquad w(0,a)=a\,,\quad w_r(0,a)=0\,.
\end{equation}
The surface radius~$R(a)$ is the first zero of~$w$. The total mass is
\begin{equation*}
 M_0(\mu)=M(a)=4\pi\int_0^{R(a)}r^2 G(w(r,a))\,dr=-R(a)^2w_r(R(a),a)\,.
\end{equation*}

\begin{theorem}\label{soft:thm:first}
For every~$K,\rho_c>0$, the function~$M_0$ belongs to~$C^2((0,\infty))$. There exists~$\mu_*>0$ such that
\begin{equation*}
 M_0'(\mu)>0\quad(0<\mu<\mu_*)\,,\qquad M_0'(\mu_*)=0\,,\qquad M_0''(\mu_*)<0\,.
\end{equation*}
\end{theorem}

The density, enthalpy, length and mass units~$\rho_c$, $K\rho_c^{2/3}$, $K^{1/2}\rho_c^{-1/6}$ and~$K^{3/2}\rho_c^{1/2}$ reduce~\eqref{soft:eq:eos}--\eqref{soft:eq:ode} to~$K=\rho_c=1$. These positive rescalings preserve all three signs. In fact the dimensionless central density is $\mu/\rho_c$, so the first two mass derivatives acquire the respective positive factors $K^{3/2}\rho_c^{-1/2}$ and $K^{3/2}\rho_c^{-3/2}$. We use the dimensionless units below.

\paragraph{Pressure coefficients.}
Write~$B(\rho)=\rho P'(\rho)$ and use a dot for~$\rho\,d/d\rho$. The logarithmic slopes of pressure and of~$B$ are
\begin{align}
 \Gamma&=\frac BP=\frac53-\frac5{12}\frac{\rho}{1+\rho}\,,&
 \dot\Gamma&=-\frac{5\rho}{12(1+\rho)^2}\,,\notag\\
 \Theta&=\frac{\dot B}{B}=\Gamma+\frac{\dot\Gamma}{\Gamma}
 =2-\frac{16+60\rho+27\rho^2}{12(4+3\rho)(1+\rho)}\,.\label{soft:eq:theta}
\end{align}
In particular,~$P'>0$ for~$\rho>0$. We have
\begin{equation*}
 \Theta'(\rho)=-\frac{128+120\rho+9\rho^2}{12(4+3\rho)^2(1+\rho)^2}<0\,,\qquad
 \frac54<\Theta<\Gamma<\frac53\,.
\end{equation*}
The lower bound follows from strict decrease and $\lim_{\rho\to\infty}\Theta(\rho)=5/4$. Direct integration gives~$h(\rho)\sim(5/2)\rho^{2/3}$ at zero and~$h(\rho)\sim5\rho^{1/4}$ at infinity. Thus
\begin{equation}\label{soft:eq:inverse}
 G(w)\sim(2w/5)^{3/2}\quad(w\downarrow0)\,,\qquad
 G(w)\sim(w/5)^4\quad(w\to\infty)\,.
\end{equation}
For $\rho=G(w)>0$, $G'(w)=\rho/P'(\rho)$ and
$G''(w)=(2-\Theta(\rho))G'(w)^2/\rho$ since $h'=B/\rho^2$.
Thus $G'(w)=O(w^{1/2})$ and $G''(w)=O(w^{-1/2})$ near zero.
The extension~$G(w)=0$ on~$w\le0$ is~$C^1$.

\begin{lemma}\label{soft:lem:shoot}
For every~$a>0$ the first zero is finite and transverse. Both~$R$ and~$M$ are~$C^2$ in~$a$. Moreover, for some $C_-,C_+>0$,
\[
 M(a)\sim C_-a^{3/4}\quad(a\downarrow0),\qquad
 M(a)\sim C_+a^{-1/2}\quad(a\to\infty).
\]
Equivalently, the exponents in terms of the central density are $1/2$ and $-1/8$, respectively.
\end{lemma}
\begin{proof}
Set $m=-r^2 w_r$. At the center, the integrated equation is
\begin{equation}\label{eq:softened-shoot}
 w(r,a)=a-4\pi\int_0^r s(1-s/r)G(w(s,a))\,ds.
\end{equation}
In the ball $\|w-a\|_\infty\le a/2$ on $[0,r_0]$, the displacement
from $a$ and the Lipschitz constant of the right side are bounded by
$(2\pi r_0^2/3)\sup G$ and $(2\pi r_0^2/3)\sup |G'|$, respectively,
since $\int_0^r s(1-s/r)\,ds=r^2/6$. Taking $r_0$ small gives a smooth
contraction with smooth dependence on $a$. Thus $w-a=O(r^2)$ with
two parameter derivatives. Substitution in~\eqref{eq:softened-shoot}
and $m_r=4\pi r^2G(w)$ gives, in the same sense,
\[
 w=a-\tfrac{2\pi}3 G(a)r^2+O(r^4),\qquad
 m=\tfrac{4\pi}3 G(a)r^3+O(r^5).
\]

While $w>0$, $m_r>0$ and $0\le-w_r\le4\pi r G(a)/3$, so continuation
is possible up to the first zero. If $w$ remained positive, its limit
would be zero since a positive limit implies $m\gtrsim r^3$.
Then $w(r)=\int_r^\infty m(s)s^{-2}\,ds\ge m(r)/r\gtrsim 1/r$
at infinity. By~\eqref{soft:eq:inverse}, $m_r\gtrsim r^{1/2}$, giving
$w(r)\gtrsim r^{1/2}$, a contradiction. Hence $w_r(R)=-M/R^2<0$.

To justify two derivatives at the moving surface, fix a small positive enthalpy level below the central value and use~$w$ as independent variable from that level through zero. The equations become
\begin{equation*}
 \frac{dr}{dw}=-\frac{r^2}{m}\,,\qquad
 \frac{dm}{dw}=-\frac{4\pi r^4G(w)}{m}\,.
\end{equation*}
The data at the positive level are smooth in $a$ by transversality.
Locally in $a$, $m$ stays bounded away from zero. Write the system as
$u_w=F(w,u)$, $u=(r,m)$. Since $G$ extends as a $C^1$ function,
$F$ is $C^1$ in $w$ and smooth in $u$. At fixed $w$,
\[
 (u_a)_w=F_u u_a,\qquad
 (u_{aa})_w=F_u u_{aa}+F_{uu}[u_a,u_a].
\]
These linear equations have continuous bounded coefficients through
zero. Together with $u_{ww}=F_w+F_u F$ they give joint $C^2$
regularity there and hence $R,M\in C^2$. Inverting $r_w\ne0$ gives
the same regularity for $w,m$ in $(r,a)$.

Both mass limits follow by the scaling
$\ell=(a/(4\pi G(a)))^{1/2}$, $u_a(s)=w(\ell s,a)/a$. We have
\[
 u_a''+2s^{-1}u_a'+F_a(u_a)=0,\qquad F_a(y)=G(ay)/G(a),
 \quad u_a(0)=1,\quad u_a'(0)=0.
\]
By~\eqref{soft:eq:inverse}, $F_a(y)\to F(y)=(y_+)^p$ for
$p=3/2$ as $a\downarrow0$ and $p=4$ as $a\to\infty$.
In either case $\epsilon_a=\sup_{y\le1}|F_a-F|\to0$. Indeed both
functions vanish for $y\le0$, and on each subinterval of a partition
of $[0,1]$ monotonicity bounds the error by the largest endpoint error
plus the oscillation of $F$. With the zero extension,
$0\le-u_a'(s)\le s/3$, so the rescaled solutions are global.
For the limiting solution $u$ and $s\le L$, the integral equations give
\[
 |u_a(s)-u(s)|\le L^2\epsilon_a/6+p\int_0^s t|u_a(t)-u(t)|\,dt,
 \qquad
 |u_a'(s)-u'(s)|\le\tfrac{s}{3}(\epsilon_a+p\|u_a-u\|_{C[0,L]}).
\]
Gronwall's inequality gives local $C^1$ convergence.
By~\eqref{eq:lane-pohozaev} and the argument there, $u$ has a finite
transverse first zero $s_*$. Hence $s_a=R(a)/\ell\to s_*$ and
\[
 M(a)=a\ell[-s_a^2u_a'(s_a)]\sim [-s_*^2u'(s_*)]a\ell,
 \qquad a\ell\sim C a^{(3-p)/2}.
\]
The exponents are $3/4$ and $-1/2$, respectively. Since $a=h(\mu)$
the corresponding density exponents are $1/2$ and $-1/8$.
\end{proof}

\subsection{Volume variation at the first critical point}
Set~$x=4\pi r^3/3$ and~$b(a)=4\pi R(a)^3/3$. Regard~$w,m,\rho=G(w)$ and~$p=P(\rho)$ as functions of~$(x,a)$, with subscripts denoting partial derivatives. Write~$k=4/3$ and~$c=(4\pi/3)^{1/3}/3$. Then
\begin{equation}\label{soft:eq:volume}
 m_x=\rho\,,\qquad w_x=-c m x^{-k}\,,\qquad
 p_x=\rho w_x=-c m\rho x^{-k}\,.
\end{equation}
At $x=b$, transversality gives $\rho\asymp(b-x)^{3/2}$ and
$m_x=\rho$, $m_{xa}=G'(w)w_a$, $m_{xx}=G'(w)w_x$ all vanish.
Thus the chain rule for $M(a)=m(b(a),a)$ gives
\begin{equation}\label{soft:eq:boundary-mass}
 M'(a)=m_a(b,a)\,,\qquad M''(a)=m_{aa}(b,a)\,.
\end{equation}
In radial coordinates put $q=w_a$, $z=w_{aa}$.
Differentiating~\eqref{soft:eq:ode} in the interior gives
\begin{align}
 q''+2r^{-1}q'+4\pi G'(w)q&=0,&q(0)&=1,&q'(0)&=0,\notag\\
 z''+2r^{-1}z'+4\pi G'(w)z&=-4\pi G''(w)q^2,
 &z(0)&=0,&z'(0)&=0.\label{eq:softened-variations}
\end{align}
Here primes on $q,z$ denote radial derivatives. Since $x$ depends
only on $r$, $q'=-m_a/r^2$ and $z'=-m_{aa}/r^2$ extend continuously
to $R$ by Lemma~\ref{soft:lem:shoot}. Hence
\begin{equation}\label{eq:softened-mass-derivatives}
 M'(a)=-R^2q'(R),\qquad M''(a)=-R^2z'(R).
\end{equation}
Multiplying the two variation equations by $-r^2z$ and $r^2q$,
respectively, and adding gives
\begin{equation}\label{eq:softened-curvature-test}
 \begin{aligned}
 \big[r^2(qz'-q'z)\big]'&=-4\pi r^2G''(w)q^3,\\
 q(R)M''(a)-z(R)M'(a)&=4\pi\int_0^R r^2G''(w)q^3\,dr .
 \end{aligned}
\end{equation}
The center flux vanishes by the central expansions, and the integral
converges since $G''(w)=O((R-r)^{-1/2})$. At a stationary point
$q'(R)=0$ and $q(R)\ne0$ by uniqueness, so the integral determines
$M''(a)$ and $M_0''(\mu)=h'(\mu)^2M''(a)$ there. Although
$G''>0$ by~\eqref{soft:eq:theta}, $q(0)=1$ and
$4\pi\int_0^R r^2G'(w)q\,dr=-R^2q'(R)=0$, so $q$ changes sign.
To determine the sign in~\eqref{eq:softened-curvature-test} at the first stationary point,
we vary the volume at fixed enclosed mass. We return to the volume
coordinate, so $q(b)$ denotes the surface value $q(R)$
in~\eqref{eq:softened-curvature-test}.

For an interior shell with mass~$m$ write~$x=X(m,a)$ for its volume. Use~$D_a$ for differentiation with~$m$ fixed, evaluating the result at~$m=m(x,a)$. We measure compression by the negative volume derivative $f$ and its relative versions $t$ and $g$, defined by
\begin{equation}\label{soft:eq:f}
 f=-X_a=\frac{m_a}{\rho}\,,\qquad t=f_x\,,\qquad g=\frac{f}{x}\,.
\end{equation}
Thus~$D_a=\partial_a-f\partial_x$. Since $X_m=1/\rho$, differentiation of $X_a=-f(X(m,a),a)$
with respect to $m$ yields $X_{am}=-t/\rho$ and therefore
$D_a\rho=\rho t$. Also~$\partial_m p=-c m X^{-k}$ in shell coordinates. Differentiating the pressure and this last equation at fixed mass gives
\begin{equation}\label{soft:eq:linear}
 D_a p=Bt=\rho q-fp_x\,,\qquad (Bt)_x=k p_x g\,.
\end{equation}
Indeed~$\partial_m D_a p=k g\,\partial_m p$ and~$\partial_x=\rho\partial_m$. The central expansion in Lemma~\ref{soft:lem:shoot} yields~$m=G(a)x+O(x^{5/3})$ with two parameter derivatives. Hence~$g(0)=G'(a)/G(a)>0$ and~$t(0)=g(0)$ by~\eqref{soft:eq:linear}, since~$x p_x=O(x^{2/3})$. Endpoint values of the shell variations denote one-sided limits.

\begin{lemma}\label{soft:lem:positive}
There is a first zero~$a_*$ of~$M'$, with~$M'(a)>0$ on~$(0,a_*)$. At~$a_*$ we have~$q(b)<0$ and~$f>0$ on~$(0,b]$. Both~$g$ and~$t$ extend to positive continuous functions on~$[0,b]$.
\end{lemma}
\begin{proof}
First consider any critical point. Since~$m_a(b)=0$ and $\rho_x=G'(w)w_x<0$ in the interior, the quotient in~\eqref{soft:eq:f} has the finite limit
\begin{equation}\label{soft:eq:surface-f}
 f(b)=\lim_{x\uparrow b}\frac{\rho_a}{\rho_x}=\frac{q(b)}{w_x(b)}
\end{equation}
by l'H\^opital's rule. Thus~$Bt\to0$ by~\eqref{soft:eq:linear}. Integrating the second equation from~$x$ to~$b$ gives
\begin{equation}\label{soft:eq:average}
 \Gamma t=\frac{k}{p(x)}\int_x^b(-p_u(u))g(u)\,du\,,\qquad
 t(b)=\frac{k}{\Gamma(0)}g(b)\,,
\end{equation}
where~$\Gamma(0)=5/3$ denotes the zero-density value. The last limit follows from continuity of $g$ at $b$ and the fact that the nonnegative weights $-p_u/p(x)$ integrate to one on $[x,b]$.

For $0<y<b$, multiply the second identity in~\eqref{soft:eq:linear} by~$f$ and integrate by parts on $(0,y)$ using~$(f^2/x)_x=2gt-g^2$. More explicitly,
\begin{align*}
 \int_0^y Bt^2\,dx
 &=[fBt]_0^y-k\int_0^y p_x f^2/x\,dx\\
 &=[fBt-kp f^2/x]_0^y+k\int_0^y p(2gt-g^2)\,dx.
\end{align*}
Since $f=O(x)$ and $t$ stays bounded at the center, both lower
boundary terms vanish. Using $B=\Gamma p$ and
$\Gamma t^2-k(2gt-g^2)=(\Gamma-k)t^2+k(t-g)^2$, we obtain
\begin{equation}\label{soft:eq:virial}
 \int_0^y p\big[(\Gamma-k)t^2+k(t-g)^2\big]\,dx
 =\left[fBt-kp\,\frac{f^2}{x}\right]_0^y\,.
\end{equation}
For small~$a$ we have~$\Gamma>k$ throughout the star, since~$\rho\le G(a)$ and~$\Gamma(0)>k$. Since $t(0)>0$, the integral is strictly positive for every $y>0$. If $f(y)=0$ at an interior point, both boundary terms would vanish. As $g(0)>0$, this implies $m_a(x)=\rho(x)f(x)>0$ on $(0,b)$
and hence $M'(a)=m_a(b)\ge0$ by continuity. Equality would make the surface limits~\eqref{soft:eq:surface-f}--\eqref{soft:eq:average} applicable, and the right side of~\eqref{soft:eq:virial} would vanish as~$y\uparrow b$. This proves strict increase at small~$a$. Lemma~\ref{soft:lem:shoot} gives~$M(a)\to0$ at infinity. The mean value theorem and continuity of~$M'$ now give a first zero~$a_*>0$.

To continue positivity of~$m_a$ up to~$a_*$, observe that a double zero in the interior is impossible. Indeed
\begin{equation}\label{soft:eq:linear-euler}
 q_x=-c x^{-k}m_a\,,\qquad (m_a)_x=G'(w)q\,.
\end{equation}
Such a zero would give~$q=m_a=0$ at the same point and hence identically by uniqueness, contradicting~$q(0)=1$. Fix $a_1<a_*$ and choose $a_0\in(0,a_1)$ in the small-$a$ range just treated. The function $m_a(x,a)/x$, evaluated at $x=b(a)u$, extends continuously to $[0,1]\times[a_0,a_1]$ by the locally uniform central expansion and the surface regularity in Lemma~\ref{soft:lem:shoot}. Its endpoint values are $G'(a)>0$ and $M'(a)/b(a)>0$. Its minimum over $u\in[0,1]$ depends continuously on $a$ and is positive at $a_0$. If this minimum vanished for the first time, $m_a$ would have an interior double zero. Hence it is positive up to $a_1$, which is arbitrary. At~$a_*$ continuity gives $m_a\ge0$ in the interior. An interior zero would again have $(m_a)_x=0$, which is impossible by~\eqref{soft:eq:linear-euler}. Thus~$q$ decreases strictly. Since~$\int_0^b G'(w)q\,dx=m_a(b)-m_a(0)=0$, we get~$q(b)<0$. Equations~\eqref{soft:eq:surface-f} and~\eqref{soft:eq:average} give the remaining assertions.
\end{proof}

\subsection{Curvature and the third variation}
Throughout the rest of this appendix we evaluate all profiles at~$a_*$. The second variation of the shell volume can be singular at the surface. We eliminate its integral on compact subintervals before passing to the surface limit. The resulting cubic form involves only the first variation of the volume.

\begin{lemma}\label{soft:lem:cubic}
With the notation of Lemma~\ref{soft:lem:positive},
\begin{equation}\label{soft:eq:cubic}
 -q(b)M''(a_*)=\int_0^b B\big[(\Theta-k)t^3+(k+1)t(g-t)^2\big]\,dx=:I\,.
\end{equation}
\end{lemma}
\begin{proof}
On interior shells put~$s=X_{aa}$ and~$p_2=D_a^2p$. Since $t=-X_{am}/X_m$, differentiation at fixed mass gives $D_a t=t^2-X_{aam}/X_m=t^2-s_x$. Using $D_a B=\Theta Bt$, we obtain
\begin{equation}\label{soft:eq:second}
 p_2=B\big[(\Theta+1)t^2-s_x\big]\,,\qquad
 (p_2)_x=p_x\left[k(k+1)g^2-\frac{k s}{x}\right]\,.
\end{equation}
For the second equality, at fixed $m$ we have
\begin{align*}
 \partial_m p_2
 &=\partial_a^2(-c m X^{-k})\\
 &=ckm X^{-k-1}X_{aa}-ck(k+1)m X^{-k-2}X_a^2\\
 &=(-cm X^{-k})\big[k(k+1)g^2-k s/x\big].
\end{align*}
Multiplication by $\rho$ converts $\partial_m$ to $\partial_x$. In the derivative of~$f p_2+Bt\,s$ we obtain
\begin{align*}
 (f p_2+Bt\,s)_x
 &=tB\big[(\Theta+1)t^2-s_x\big]+Bt\,s_x\\
 &\quad+xg\,p_x\big[k(k+1)g^2-ks/x\big]+kp_xg s.
\end{align*}
The two terms in~$s_x$ cancel, as do the two in~$s$. Hence
\begin{equation}\label{soft:eq:flux}
 (f p_2+Bt\,s)_x=B(\Theta+1)t^3+k(k+1)x p_x g^3\,.
\end{equation}

To evaluate this flux, differentiate~$m(X(m,a),a)=m$ and~$p(X(m,a),a)$ twice at fixed mass. The resulting expressions are
\begin{equation}\label{soft:eq:s}
 \rho s=-m_{aa}+2f\rho_a-f^2\rho_x\,,\qquad
 p_2=p_{aa}-2f p_{ax}+f^2p_{xx}+s p_x\,.
\end{equation}
Near zero the central expansion gives~$f=O(x)$, $m_{aa}=O(x)$, $\rho_x=O(x^{-1/3})$, $p_{ax}=O(x^{-1/3})$ and~$p_{xx}=O(x^{-4/3})$ by~\eqref{soft:eq:volume}. Thus~$s=O(x)$, $p_2=O(1)$ and the flux vanishes there. At~$b$,~\eqref{soft:eq:boundary-mass} and~\eqref{soft:eq:s} imply~$\rho s\to-M''(a_*)$. The first partial derivatives of both~$p_a=\rho q$ and~$p_x=\rho w_x$ vanish there, since~$w$ is~$C^2$ and~$\rho,\rho_x,\rho_a$ tend to zero. More explicitly, with $d_b=b-x$ we have $\rho=O(d_b^{3/2})$,
$\rho_x,\rho_a=O(d_b^{1/2})$ and $f=O(1)$. Hence
\begin{align*}
 p_{aa}&=\rho_a q+\rho q_a=O(d_b^{1/2}),\\
 p_{ax}&=\rho_x q+\rho q_x=O(d_b^{1/2}),\\
 p_{xx}&=\rho_x w_x+\rho w_{xx}=O(d_b^{1/2}),\\
 p_2&=(\rho s)w_x+O(d_b^{1/2}).
\end{align*}
Consequently
\begin{equation*}
 Bt\,s=P'(\rho)t(\rho s)\longrightarrow0\,,\qquad
 p_2\longrightarrow-w_x(b)M''(a_*)\,.
\end{equation*}
The surface flux equals~$-q(b)M''(a_*)$ by~\eqref{soft:eq:surface-f}.
In particular the term $s p_x=(\rho s)w_x$ contributes at the surface
even though $p_x(b)=0$. Both terms on the right of~\eqref{soft:eq:flux} are integrable.
Indeed, $t,g,\Theta,B$ are bounded, $xp_x=O(x^{2/3})$ at zero
and $xp_x=O((b-x)^{3/2})$ at the surface. By~\eqref{soft:eq:linear} we have
\begin{equation*}
 k\int_0^b x p_x g^3\,dx=\int_0^b x g^2(Bt)_x\,dx
 =-\int_0^b Bt(2gt-g^2)\,dx\,,
\end{equation*}
where~$xg^2Bt$ vanishes at both ends. The resulting integrand is
\[
 B\big[(\Theta+1)t^3-(k+1)t(2gt-g^2)\big]
 =B\big[(\Theta-k)t^3+(k+1)t(g-t)^2\big],
\]
which proves~\eqref{soft:eq:cubic}.
\end{proof}

\paragraph{Energy interpretation.}
For a shell profile $X$ on the fixed mass interval $[0,M(a_*)]$, put $e(u)=u\Phi(1/u)$ for $u>0$. Since $s h(s)-\Phi(s)=P(s)$, this choice fixes the additive constant in the internal energy per unit mass. The radial energy at zero velocity is
\begin{equation*}
 \mathcal E[X]=\int_0^{M(a_*)}\left[e(X_m)-\frac{c}{k-1}m X^{1-k}\right]dm\,,
 \qquad e'(u)=-P(1/u)\,.
\end{equation*}
Indeed, for~$r(m)=(3X(m)/(4\pi))^{1/3}$, the kernel of degree zero in the proof of Proposition~\ref{prop:radiality} gives the gravitational energy
\begin{equation*}
 -\frac12\int_0^{M(a_*)}\!\int_0^{M(a_*)}\frac{dm'\,dm}{\max\{r(m),r(m')\}}
 =-\int_0^{M(a_*)}\frac{m}{r(m)}\,dm\,,
\end{equation*}
since~$r$ is increasing and the two triangles contribute equally. Here~$-cm X^{1-k}/(k-1)=-m/r$. Write~$\zeta=-f\circ X$,
$X=X(\cdot,a_*)$. Since $M(a_*)-m\asymp(b-x)^{5/2}$,
$X_m=1/\rho\asymp(M(a_*)-m)^{-3/5}$ is integrable at the surface.
Thus $X$ is absolutely continuous up to the surface and $\zeta$ is defined
there by continuity from interior shells.
The path $X+\varepsilon\zeta$ multiplies $X$ and $X_m$ by
$1-\varepsilon g$ and $1-\varepsilon t$, respectively. Both factors
lie in $[1/2,3/2]$ for small $|\varepsilon|$. For $u=1/\rho$,
\[
 ue'(u)=-P/\rho,\qquad u^2e''(u)=P',\qquad
 u^3e'''(u)=-(\Theta+1)P'.
\]
All three are $O(\rho^{2/3})$ at vacuum, $e$ has a finite limit at
infinity and $mX^{1-k}=O(x^{2-k})$ at the center. Thus the integrands
through three derivatives are bounded in $dm$. Writing
$E(\varepsilon)=\mathcal E[X+\varepsilon\zeta]$, we obtain
\begin{align*}
 E'(0)&=[-p\zeta]_0^{M(a_*)}
       +\int_0^{M(a_*)}(\partial_m p+cmX^{-k})\zeta\,dm=0,\\
 E''(0)&=\int_0^b (Bt^2+k x p_xg^2)\,dx=[fBt]_0^b=0,\\
 E'''(0)&=\int_0^b\big[B(\Theta+1)t^3+k(k+1)x p_xg^3\big]\,dx
        =I=-q(b)M''(a_*).
\end{align*}
Here $dm=\rho\,dx$, $p_x=-cm\rho x^{-k}$, and the last two equalities
follow from~\eqref{soft:eq:linear} and~\eqref{soft:eq:flux}.
Thus~\eqref{eq:softened-curvature-test} also gives
$I=-4\pi\int_0^R r^2G''(w)q^3\,dr$ at $a=a_*$.
To express this identity in the central-density normalization of
Sect.~\ref{sec:critical}, let $c_{\rm sph}(\mu)=M(a)/R(a)$ with
$a=h(\mu)$. Here $c_{\rm sph}$ is the negative of the constant
$\bar k$ in~\eqref{eq:equilibrium} for the spherical star. Differentiating $w(R(a),a)=0$ and using
$w_r(R)=-M/R^2$ gives $R'(a_*)=R^2 q(R)/M$. Since $M'(a_*)=0$, the derivative of $M/R$ with respect to $a$ is $-q(R)$ there. Hence
\[
 c_{\rm sph}'(\mu_*)M_0''(\mu_*)=h'(\mu_*)^3 I .
\]
The three powers of $h'(\mu_*)$ account for the change of
normalization in the cubic variation.

\subsection{Sign of the cubic form}
Put
\begin{equation*}
 d=g-t,\qquad D=-\frac{xp_x}{p},\qquad v=\frac{D}{\Gamma}=-\frac{x\rho_x}{\rho},
 \qquad A=kg-\Gamma t.
\end{equation*}
Here $D,v$ are positive on $(0,b)$. Since $\rho\asymp(b-x)^{3/2}$ and $p\asymp(b-x)^{5/2}$, equation~\eqref{soft:eq:volume} gives $v\asymp(b-x)^{-1}$ at the surface. We first control the product $vA$.

\begin{lemma}\label{soft:lem:control}
On $(0,b)$ we have $d>0$, $D_x>0$ and $0\le vA\le t$.
\end{lemma}
\begin{proof}
Since $xg_x=-d$ and $xB_x/B=-\Theta v$, equation~\eqref{soft:eq:linear} gives
\begin{equation*}
 xt_x=v(\Theta t-kg),\qquad xd_x=(kv-1)d+v(k-\Theta)t,\qquad
 (x\rho^k d)_x=\rho^k v(k-\Theta)t.
\end{equation*}
The function $x\rho^k d$ tends to zero at both ends since $d$ is bounded. The coefficient $k-\Theta$ decreases strictly as $x$ increases, since $\Theta'(\rho)<0$ and $\rho_x<0$. The derivative is integrable, since $\rho^k v=O(b-x)$ near $b$
and $v=O(x^{2/3})$ at zero. Integrating yields
$\int_0^b \rho^k v(k-\Theta)t\,dx=0$.
Since $t,v,\rho>0$, the factor $k-\Theta$ must take both signs and
can change sign only once, at some $x_0$, from positive to negative.
For $0<x\le x_0$ and $x_0<x<b$, respectively, we have
\[
 x\rho^k d=
 \begin{cases}
  \displaystyle\int_0^x \rho^k v(k-\Theta)t\,du>0,&x\le x_0,\\
  \displaystyle\int_x^b \rho^k v(\Theta-k)t\,du>0,&x>x_0,
 \end{cases}
\]
where the integrands are evaluated at $u$. In particular, $g$ is decreasing, so~\eqref{soft:eq:average} gives $\Gamma t\le kg$, that is, $A\ge0$.

Set $y=x\rho/m$. Logarithmic differentiation of $m_x=\rho$, $D=cm\rho x^{1-k}/p$ and $v=cm\rho x^{1-k}/B$ gives
\begin{align*}
 xy_x&=y(1-v-y),\\
 xD_x/D&=y-1/3+(\Gamma-1)v,\\
 xv_x/v&=y-1/3+(\Theta-1)v.
\end{align*}
For $Z=y+3v/5-1$ this yields
\begin{align*}
 xZ_x&=y(1-v-y)+\tfrac35 v\big(y-\tfrac13+(\Theta-1)v\big)\\
 &=(-y+v/5)Z+\tfrac35(\Theta-6/5)v^2,\\
 (m\rho^{1/5}Z)_x&=\frac{3m\rho^{1/5}}{5x}(\Theta-6/5)v^2>0.
\end{align*}
Indeed $x(\log(m\rho^{1/5}))_x=y-v/5$. At the center $y\to1$, $v=O(x^{2/3})$, so $m\rho^{1/5}Z\to0$. Thus $Z>0$ and
\begin{equation*}
 xD_x/D>y-1/3+v/5=(2y+Z)/3>0
\end{equation*}
because $\Gamma>5/4$.

For $x\le u<b$ we now have
$\log(p(u)/p(x))=-\int_x^u D(s)\,ds/s\le-D(x)\log(u/x)$.
Also $f_x=t>0$ gives $g(u)\ge xg(x)/u$. By integration by parts and $p(b)=0$,
\[
 \int_x^b (-p_u(u))\,\frac{x}{u}\,du
 =\left[-p(u)\frac{x}{u}\right]_{u=x}^{u=b}
      -\int_x^b\frac{xp(u)}{u^2}\,du
 =p(x)-\int_x^b\frac{xp(u)}{u^2}\,du.
\]
In the comparison integral, the change of variable $z=x/u$ gives
\[
 \int_x^\infty \frac{x}{u^2}(x/u)^{D(x)}\,du
 =\int_0^1 z^{D(x)}\,dz=\frac1{1+D(x)} .
\]
Substitution in~\eqref{soft:eq:average} now gives
\begin{align*}
 \Gamma t
 &\ge kg(x)\left[1-\int_x^b\frac{xp(u)}{p(x)u^2}\,du\right]\\
 &\ge kg(x)\left[1-\int_x^\infty\frac{x}{u^2}(x/u)^{D(x)}\,du\right]
 =kg(x)\frac{D(x)}{1+D(x)}.
\end{align*}
Thus $DA\le\Gamma t$ and $vA\le t$.
\end{proof}

\begin{proof}[Proof of Theorem~\ref{soft:thm:first}]
Use $pA=kpg-Bt$ and~\eqref{soft:eq:linear} to write
\begin{align*}
 x(pA)_x&=kx p_xg+k p xg_x-x(Bt)_x=-kp d,\\
 (xpA)_x&=p(A-kd)=-(\Gamma-k)pt,\\
 x(\Gamma t)_x&=x(Bt/p)_x=\frac{xp_x}p(kg-\Gamma t)=-DA .
\end{align*}
Multiply the identity for $(xpA)_x$ by $H=\Gamma t g$ and integrate by parts. Since $x H_x=-D A g-\Gamma t d$ and $xpA H$ vanishes at both ends,
\begin{equation*}
 \int_0^b B(\Gamma-k)t^2g\,dx
 =\int_0^b p A x H_x\,dx
 =-\int_0^b B(v A^2g+A t d)\,dx.
\end{equation*}
By $t=g-d$ and $\Theta-\Gamma=\dot\Gamma/\Gamma$, the first summand in~\eqref{soft:eq:cubic} has the decomposition
\[
 (\Theta-k)t^3=\frac{\dot\Gamma}{\Gamma}t^3
        +(\Gamma-k)t^2g-(\Gamma-k)t^2d .
\]
The terms linear in $A t d$ and $(\Gamma-k)t^2d$ combine as
\[
 -Atd-(\Gamma-k)t^2d=-td\big[A+(\Gamma-k)t\big]
 =-ktd(g-t)=-ktd^2 .
\]
Hence
\begin{align*}
 I&=\int_0^b B\left[\frac{\dot\Gamma}{\Gamma}t^3
 -v A^2g-A t d-(\Gamma-k)t^2d+(k+1)t d^2\right]dx\\
 &=\int_0^b B\left[\frac{\dot\Gamma}{\Gamma}t^3+t d^2-v A^2g\right]dx.
\end{align*}
To eliminate the remaining positive term, use the two derivative identities once more, now with the factor $\Gamma t d$. The product rule gives
\begin{align*}
 \frac{(xp A\Gamma t d)_x}{B}
 &=-(\Gamma-k)t^2d-vA^2d+A t\big[(kv-1)d+v(k-\Theta)t\big]\\
 &=-kt d^2+vA\left[(t-d)A-\frac{\dot\Gamma}{\Gamma}t^2\right],
\end{align*}
where $kd+(k-\Theta)t=A-(\dot\Gamma/\Gamma)t$. In fact the terms without $v$ sum to $-ktd^2$ as above, and the other terms are
\[
 vA\{-Ad+t[kd+(k-\Theta)t]\}
 =vA\left\{-Ad+tA-\frac{\dot\Gamma}{\Gamma}t^2\right\}.
\]
The endpoint values of $xpA\Gamma t d$ vanish. Both integrations can first be taken on compact interior intervals. The resulting integrands are bounded by a constant times $B$ since $g,t,d,A$ are bounded and $0\le vA\le t$ by Lemma~\ref{soft:lem:control}. Integrating the last derivative gives
\[
 \int_0^b Bt d^2\,dx
 =\frac1k\int_0^b BvA\left[(t-d)A-\frac{\dot\Gamma}{\Gamma}t^2\right]dx .
\]
Substituting this into the expression for $I$ yields
\begin{equation*}
 I=\int_0^b B\left[
 \frac{\dot\Gamma}{\Gamma}t^3\left(1-\frac{vA}{kt}\right)
 +v A^2\left(\frac{t-d}{k}-g\right)\right]dx<0.
\end{equation*}
Indeed $B,t>0$ throughout the interior and $\dot\Gamma<0$. By Lemma~\ref{soft:lem:control} and $k=4/3$,
\[
 1-\frac{vA}{kt}\ge 1-\frac1k=\frac14,\qquad
 \frac{t-d}{k}-g=-\left(1-\frac1k\right)t-\left(1+\frac1k\right)d
 =-\frac14 t-\frac74d<0.
\]
Consequently the first term in brackets is strictly negative at every interior point and the second is nonpositive. Equation~\eqref{soft:eq:cubic} and $-q(b)>0$ imply $M''(a_*)=I/(-q(b))<0$.

Finally $M_0(\mu)=M(h(\mu))$. At $\mu_*=G(a_*)$ we have $h(\mu_*)=a_*$, $h'(\mu_*)>0$ and $M'(a_*)=0$. Thus
\begin{align*}
 M_0'(\mu)&=M'(h(\mu))h'(\mu),\\
 M_0''(\mu_*)&=M''(a_*)h'(\mu_*)^2+M'(a_*)h''(\mu_*)
              =M''(a_*)h'(\mu_*)^2<0.
\end{align*}
For $0<\mu<\mu_*$, strict monotonicity of $h$ gives $0<h(\mu)<a_*$, so Lemma~\ref{soft:lem:positive} gives $M_0'(\mu)>0$ by the first identity.
\end{proof}
\clearpage
\setcounter{section}{18}
\section{Supplement. Comparison and forced evolution}\label{sec:supplement}
This supplement treats paths on compact intervals for a fixed star.
We use the Hilbert triple of Sect.~\ref{sec:frozen}, the source
norm~\eqref{B1:source-norm} and the path norm~\eqref{B1:path-norm}.

\subsection{Evolution with prescribed coefficients}\label{sec:supp-frozen}
We retain the weight~$R$ in the time derivative. At each time step an elliptic estimate gives spatial regularity, and differences of successive momentum equations control the acceleration. At the first step we use~\eqref{eq:frozen-initial} because the initial acceleration is prescribed only in the weighted space.

Fix an upper time bound $T_0>0$ and the skew matrix
$B_\omega x=\omega e_z\times x$. We use
\[
 CH^k=C([0,T];H^k(\Omega)),\qquad
 L^2H^k=L^2(0,T;H^k(\Omega)).
\]
The spaces~$CH$ and~$L^2H$ use the weighted norm. Let~$\bar Y-\Id\in CH^3$ and suppose that~$\bar Y$ stays in the ball about the identity specified in Proposition~\ref{prop:deformed-traction}. We assume the following time regularity and use the notation
\begin{align}\label{eq:frozen-coefficients}
 &A(t)=A(D\bar Y(t))\in CH^2\cap W^{1,\infty}(0,T;H^1),\notag\\
 &K_A=\|A_t\|_{L^\infty H^1},\qquad
 a(t;u,\varphi)=\int A(t)Du:D\varphi.
\end{align}
The form~$a(t;\cdot,\cdot)$ is symmetric and nonnegative for each~$t$. The constants in the spatial estimates of Sect.~\ref{sec:traction} are uniform in~$t$.

\begin{proposition}\label{prop:frozen}
Let $0<T\le T_0$ and assume \eqref{eq:frozen-coefficients}. Suppose
\begin{equation}\label{eq:frozen-sources}
 G\in CH^1\cap L^2H^2\cap H^1(0,T;L^2),\qquad
 f\in H^1(0,T;H),\qquad Rf\in L^2H^1.
\end{equation}
Let $U_0\in H^2$, $V_0\in H$ satisfy, for every $\varphi\in\mathcal V$,
\begin{equation}\label{eq:frozen-initial}
 (V_0+2B_\omega U_0,\varphi)_H+a(0;U_0,\varphi)
       =\int G(0):D\varphi+(f(0),\varphi)_H.
\end{equation}
There is a unique solution of
\begin{equation}\label{eq:frozen-evolution}
 (U_t+2B_\omega U,\varphi)_H+a(t;U,\varphi)
       =\int G:D\varphi+(f,\varphi)_H,\qquad U(0)=U_0,
\end{equation}
with
\begin{align}\label{eq:frozen-class}
 &U\in CH^2\cap L^2H^3\cap H^1(0,T;\mathcal V),\qquad
 V=U_t\in CH\cap L^2\mathcal V,\notag\\
 &(\iota_R V)_t\in L^2\mathcal V^*,\qquad V(0)=V_0.
\end{align}
Define
\begin{align}
 \mathfrak A_T={}&\|U_0\|_H^2+\|V_0\|_H^2
       +\|G_t\|_{L^2L^2}^2+\|f_t\|_{L^2H}^2\notag\\
       &+K_A^2(\|G\|_{L^2H^1}^2+\|f\|_{L^2H}^2),\label{eq:frozen-data}\\
 \mathfrak B_T={}&\|G\|_{CH^1}^2+\|f\|_{CH}^2,\qquad
 \mathfrak C_T=\|G\|_{L^2H^2}^2+\|Rf\|_{L^2H^1}^2.\notag
\end{align}
For a constant depending only on $T_0$, the fixed spatial data,
$\omega$, and the coefficient ball,
\begin{align}
 \|U\|_{CH}^2+\|V\|_{CH}^2+\|V\|_{L^2\mathcal V}^2
   &\le Ce^{C(1+K_A^2)T}\mathfrak A_T,\label{eq:frozen-low}\\
 \|U\|_{CH^2}^2&\le C(e^{C(1+K_A^2)T}\mathfrak A_T+\mathfrak B_T),\notag\\
 \|U\|_{L^2H^3}^2&\le C(e^{C(1+K_A^2)T}\mathfrak A_T+\mathfrak C_T).
 \label{eq:frozen-high}
\end{align}
In addition,
\begin{equation}\label{eq:frozen-dual}
 \|(\iota_RV)_t\|_{L^2\mathcal V^*}
 \le C(\|V\|_{L^2\mathcal V}+\|G_t\|_{L^2L^2}
          +\|f_t\|_{L^2H}+K_A\|U\|_{L^2H^2}).
\end{equation}
The natural traction is $A(t)DU\,n=Gn$ in $H^{1/2}$ at every time,
and in $H^{3/2}$ almost everywhere when the higher norms are finite.
The differentiated weak equation has the entire stress $G_t-A_tDU$.
The initial acceleration $V_0\in H$ enters~\eqref{eq:frozen-initial}
only through the weighted pairing. We impose no traction condition on $V_0$.
\end{proposition}

\begin{proof}
\emph{Source averages.}
Set $h=T/m$, $t_k=kh$, $I_k=(t_{k-1},t_k]$, $A_k=A(t_k)$,
and let $G_k,f_k$ be interval averages for $k\ge1$.
Use the traces $A_0=A(0)$, $G_0=G(0)$, $f_0=f(0)$ and write $\delta g_k=(g_k-g_{k-1})/h$.
If $g\in H^1(0,T;X)$ is Hilbert-valued and $g_k$ are these averages,
then
\begin{equation}\label{eq:first-average}
 g_1-g_0=\int_0^h(1-s/h)g'(s)\,ds,\qquad
 h^{-1}\|g_1-g_0\|_X^2\le\tfrac13\int_0^h\|g'(s)\|_X^2\,ds.
\end{equation}
For $k\ge2$,
$\delta g_k=h^{-2}\int_{I_k}\int_{t-h}^tg'(s)\,ds\,dt$, so Jensen gives
\begin{equation}\label{eq:average-sum}
 h\sum_{k=2}^m\|\delta g_k\|_X^2
 \le h^{-1}\int_h^T\int_{t-h}^t\|g'(s)\|_X^2\,ds\,dt
 \le\|g'\|_{L^2X}^2.
\end{equation}
Thus the sum including the first interval is bounded by
$4\|g'\|_{L^2X}^2/3$.
The constants follow from two elementary integrals. On $I_1$,
$\int_0^h(1-s/h)^2ds=h/3$. On the remaining cells, interchanging
the order of integration gives
\[
 \frac1h\int_h^T\int_{t-h}^t\|g'(s)\|_X^2\,ds\,dt
 =\int_0^T\frac{|[s,s+h]\cap[h,T]|}{h}\|g'(s)\|_X^2\,ds ,
\]
where the weight is at most one.
The step quotients converge to $g'$ in $L^2X$. On $[h,T]$ they
are cell averages of the backward difference quotient, which converges
by translation continuity of $g'$. Cell averaging converges strongly
on $L^2X$ by continuous-function approximation. On the first cell, $h\|\delta g_1\|_X^2\to0$ by \eqref{eq:first-average}, and $\int_0^h\|g'\|_X^2\to0$.
Apply this to $G$ with $X=L^2$ and to $f$ with $X=H$.
Write $A_h^+$ and $\delta A_h$ for the step functions with
values $A_k$ and $\delta A_k$ on $I_k$, respectively. Then
\begin{equation}\label{eq:coefficient-averages}
 \delta A_k=h^{-1}\int_{I_k}A_t(s)\,ds,\qquad
 \|\delta A_k\|_{H^1}\le K_A,\qquad
 \delta A_h\longrightarrow A_t\quad\hbox{in }L^2H^1.
\end{equation}
Also $A_h^+\to A$ uniformly in $H^2$. Jensen bounds the sums of
the source spatial norms by their corresponding time integrals.

\emph{Exact time steps.}
Given $U_{k-1}\in\mathcal V$, solve
\begin{equation}\label{eq:rothe-step}
 (U_k-U_{k-1}+2hB_\omega U_k,\varphi)_H
       +h a_k(U_k,\varphi)
       =h\int G_k:D\varphi+h(f_k,\varphi)_H,
\end{equation}
where $a_k=a(t_k;\cdot,\cdot)$ for $k\ge1$. At index zero use the
form $a(0;\cdot,\cdot)$ in~\eqref{eq:frozen-initial}, evaluated at
$\bar Y(0)$. We denote the form equal to $a_k$ on $I_k$ by $a_h$.
Weighted Korn and nonnegativity imply, uniformly for $0<h\le1$,
\begin{equation}\label{eq:step-coercivity}
 \|u\|_H^2+h a_k(u,u)\ge c(\|u\|_H^2+h\|u\|_{H^1}^2).
\end{equation}
The skew term vanishes on the diagonal, so coercivity is unchanged. Lax--Milgram gives
$U_k\in\mathcal V$ and hence $V_k=(U_k-U_{k-1})/h\in\mathcal V$.
The elliptic equation for $U_k$ has stress $G_k\in H^2$ and body force $Rf_k-R(V_k+2B_\omega U_k)\in H^1$, since $Rf_k$ is the average of $Rf$ over $I_k$. Consequently
$U_k\in H^3$ for every $k\ge1$, before any limit is taken.
For clarity, the body-force estimates used at the two levels are
\begin{align*}
 \|R(f_k-V_k-2B_\omega U_k)\|_2
 &\le \|R\|_\infty^{1/2}
    (\|f_k\|_H+\|V_k\|_H+2|\omega|\|U_k\|_H),\\
 \|R(f_k-V_k-2B_\omega U_k)\|_{H^1}
 &\le \|Rf_k\|_{H^1}+C(\|V_k\|_{H^1}+\|U_k\|_{H^1}).
\end{align*}
In both estimates for $U_k$ the resulting term
$C_*\|U_k\|_{H^1}$ is bounded by
$\tfrac12\|U_k\|_{H^\ell}+C'\|U_k\|_H$, taking
$\epsilon=(2C_*)^{-1}$ in~\eqref{eq:weighted-interpolation} for
$\ell=2,3$ respectively.
Using \eqref{eq:weighted-interpolation} in the recovery estimates gives
\begin{align}
 \|U_k\|_{H^2}&\le C(\|V_k\|_H+\|U_k\|_H
                             +\|G_k\|_{H^1}+\|f_k\|_H),\label{eq:discrete-recovery2}\\
 \|U_k\|_{H^3}&\le C(\|V_k\|_{H^1}+\|U_k\|_H
                             +\|G_k\|_{H^2}+\|Rf_k\|_{H^1}).
 \label{eq:discrete-recovery3}
\end{align}
The $H^2$ estimate also holds at index zero by
\eqref{eq:frozen-initial}. The density enters these estimates through
$R\in W^{1,\infty}$ and $\|RV_k\|_2\le C\|V_k\|_H$.

Subtract consecutive momentum identities, using
\eqref{eq:frozen-initial} at index zero. In the viscous term,
\[
 \frac{A_kDU_k-A_{k-1}DU_{k-1}}{h}
      =A_kDV_k+\delta A_kDU_{k-1}.
\]
Thus for every $k\ge1$,
\begin{equation}\label{eq:discrete-acceleration}
 (\delta V_k+2B_\omega V_k,\varphi)_H+a_k(V_k,\varphi)
 =\int(\delta G_k-\delta A_kDU_{k-1}):D\varphi
                                  +(\delta f_k,\varphi)_H.
\end{equation}
At $k=1$, the initial acceleration $V_0\in H$ enters only through
the weighted pairing in the difference quotient. The coefficient stress obeys
$\|\delta A_kDU_{k-1}\|_2\le CK_A\|U_{k-1}\|_{H^2}$ by
$H^1\hookrightarrow L^4$. Testing by $V_k$ gives
\begin{align}
 &\|V_k\|_H^2-\|V_{k-1}\|_H^2+\|V_k-V_{k-1}\|_H^2
                      +ch\|V_k\|_{H^1}^2\notag\\
 &\quad\le Ch(\|V_k\|_H^2+\|\delta G_k\|_2^2
          +\|\delta f_k\|_H^2+K_A^2\|U_{k-1}\|_{H^2}^2).
 \label{eq:discrete-energy}
\end{align}
Here polarization gives the first three terms, skewness cancels the Coriolis term and Young's inequality absorbs half the positive~$H^1$ term from weighted Korn. Set~$Z_k=\|U_k\|_H^2+\|V_k\|_H^2$ and~$L_k=\|G_k\|_{H^1}^2+\|f_k\|_H^2$. Adding~$\|U_k\|_H^2-\|U_{k-1}\|_H^2\le h Z_k$ and applying~\eqref{eq:discrete-recovery2} gives
\begin{align*}
 (1-Ch) Z_k+ch\|V_k\|_{H^1}^2
 &\le (1+Ch K_A^2)Z_{k-1}\\
 &\quad +Ch(\|\delta G_k\|_2^2+\|\delta f_k\|_H^2+K_A^2 L_{k-1}).
\end{align*}
For~$Ch\le1/2$ put~$\theta=(1+Ch K_A^2)/(1-Ch)$. Multiply the inequality at index~$i$ by~$\theta^{k-i}/(1-Ch)$ and sum from~$1$ to~$k$. The intermediate energies cancel and~$1\le\theta^{k-i}\le\theta^k\le e^{2C(1+K_A^2)T}$. Thus, using~\eqref{eq:first-average}--\eqref{eq:average-sum} and~$h\sum_{i=1}^m L_{i-1}\le hL_0+\|G\|_{L^2H^1}^2+\|f\|_{L^2H}^2$, we obtain
\begin{equation}\label{eq:discrete-bound}
 \max_{0\le k\le m} Z_k+h\sum_{k=1}^m\|V_k\|_{H^1}^2
 \le Ce^{C(1+K_A^2)T}(\mathfrak A_T+K_A^2hL_0).
\end{equation}
The first-cell contribution~$K_A^2hL_0$ vanishes for fixed data as~$h\to0$.
The recovery estimates now give uniform $\ell^\infty H^2$ and $\ell_h^2H^3$ velocity bounds, with indices starting at zero and one, respectively. Here $\|\{v_k\}\|_{\ell_h^2 X}^2=h\sum_{k=1}^m\|v_k\|_X^2$. Equation~\eqref{eq:discrete-acceleration}
also gives a uniform $\ell_h^2\mathcal V^*$ bound on
$\iota_R\delta V_k$, including the first index.

\emph{The first acceleration value.}
Multiplying \eqref{eq:discrete-acceleration} at $k=1$ by $h$ gives
\begin{equation}
 (V_1+2hB_\omega V_1,\varphi)_H+h a_1(V_1,\varphi)
 =(V_0+f_1-f_0,\varphi)_H+\int T_1:D\varphi,
\end{equation}
where $T_1=G_1-G_0-(A_1-A_0)DU_0$.
Let~$J_hz$ solve this equation with right side~$(z,\varphi)_H$. Testing with~$J_hz$ gives~$\|J_hz\|_H\le\|z\|_H$ by skewness and nonnegativity. For~$z\in\mathcal V$ test the difference equation for~$e=J_hz-z$ with~$e$. Its right side~$-ha_1(z,e)-2h(B_\omega z,e)_H$ is bounded by~$Ch\|z\|_{H^1}\|e\|_{H^1}$. Hence~\eqref{eq:step-coercivity} and Young's inequality give
\begin{equation}\label{eq:varying-resolvent}
 \|J_hz-z\|_H\le C\sqrt h\|z\|_{H^1}.
\end{equation}
This estimate is uniform in the coefficient. By contraction and density, $J_hz\to z$ in~$H$ for every~$z\in H$. Applying the same coercivity estimate to the difference with stress~$T_1$ gives
\begin{equation}
 \|V_1-J_hV_0\|_H^2
 \le C(\|f_1-f_0\|_H^2+h^{-1}\|T_1\|_2^2).
\end{equation}
The right-hand side tends to zero, since the stress term is bounded by
$C\int_0^h\|G_t\|_2^2+ChK_A^2\|U_0\|_{H^2}^2$ and the body force
term by $Ch\int_0^h\|f_t\|_H^2$.
Thus $V_1\to V_0$ in $H$. To identify the trace of the weak limit
we retain the endpoint term in the discrete time integration below.

\emph{Velocity compactness.}
Let $U_h^+,V_h^+$ be right-step interpolants and $U_h^\ell,V_h^\ell$
affine interpolants, including their actual initial values.
The $L^2H^3$ and $L^2\mathcal V$ bounds apply to $U_h^+$ and $V_h^+$,
respectively. The affine interpolants include the initial data, for which
we assume only $U_0\in H^2$ and $V_0\in H$ in space. For $t\in I_k$,
\[
 U_h^+(t)-U_h^\ell(t)=(t_k-t)V_k,\qquad
 \iota_R(V_h^+(t)-V_h^\ell(t))=(t_k-t)\iota_R\delta V_k .
\]
The integral $\int_{I_k}(t_k-t)^2\,dt=h^3/3$ thus gives the following
comparison of each interpolant with its right-step counterpart.
\begin{align}
 \|U_h^+-U_h^\ell\|_{L^2\mathcal V}
       &\le h\|V_h^+\|_{L^2\mathcal V}/\sqrt3,\label{eq:step-affine}\\
 \|\iota_R(V_h^+-V_h^\ell)\|_{L^2\mathcal V^*}
       &\le h\|(\iota_R V_h^\ell)_t\|_{L^2\mathcal V^*}/\sqrt3.\notag
\end{align}
Since~$(U_h^\ell)_t=V_h^+$ is bounded in~$L^2\mathcal V$, the affine velocities are equicontinuous in~$\mathcal V$. Their uniform~$H^2$ bound and Rellich compactness give a subsequence converging in~$C\mathcal V$ by the Arzel\`a--Ascoli theorem. By~\eqref{eq:step-affine}, $U_h^+$ converges to the same limit in~$L^2\mathcal V$. Interpolating differences by~$\|w\|_{L^2H^2}^2\le C\|w\|_{L^2\mathcal V}\|w\|_{L^2H^3}$ gives strong convergence at the intermediate order. Thus, after further extraction,
\begin{equation}\label{eq:strong-step-limit}
 U_h^+\to U\ \hbox{in }L^2H^2,\qquad
 U_h^+\rightharpoonup U\ \hbox{in }L^2H^3,\qquad
 V_h^+\rightharpoonup V\ \hbox{in }L^2\mathcal V.
\end{equation}
The uniform bounds give weak-star convergence to the same limits in~$L^\infty H^2$ and~$L^\infty H$, respectively. The affine velocities converge weakly in~$H^1(0,T;\mathcal V)$, so~\eqref{eq:step-affine} and continuity of the trace give~$U_t=V$ and~$U(0)=U_0$. The lagged step~$U_h^-=U_{k-1}$ also converges to~$U$ in~$L^2H^2$ by translation continuity, extending~$U_h^+$ and~$U$ to negative times by~$U_0\in H^2$ on a fixed finite interval.

\emph{Both limiting equations.}
In~\eqref{eq:rothe-step} divided by $h$, the cell averages of $G,f$ converge strongly in $L^2H^1,L^2H$, respectively. Together with $A_h^+\to A$ in $L^\infty H^2$ and~\eqref{eq:strong-step-limit} this gives~\eqref{eq:frozen-evolution} almost everywhere in time.
For the acceleration equation the crucial product has the strong limit
\begin{equation}\label{eq:coefficient-time-limit}
 \delta A_hDU_h^-\longrightarrow A_tDU\quad\hbox{in }L^2L^2.
\end{equation}
Its difference is bounded by
$C K_A\|U_h^--U\|_{L^2H^2}
+C\|\delta A_h-A_t\|_{L^2H^1}\|U\|_{L^\infty H^2}$.
The remaining sources converge by the average-quotient calculation.
For the principal term, $A_h^+DV_h^+\rightharpoonup A DV$ in~$L^2L^2$ since~$A_h^+\to A$ uniformly and~$DV_h^+$ converges weakly there.

For $\chi\in C^1([0,T])$ with $\chi(T)=0$, integrate
\eqref{eq:discrete-acceleration}, writing the time difference quotient as the derivative of the affine acceleration. The exact identity is
\begin{align}
 &-\int_0^T(V_h^\ell,\varphi)_H\chi'
 -(V_0,\varphi)_H\chi(0)
 +\int_0^T[(2B_\omega V_h^+,\varphi)_H+a_h(V_h^+,\varphi)]\chi\notag\\
 &\qquad=\int_0^T\left[\int(\delta G_h-\delta A_hDU_h^-):D\varphi
                                     +(\delta f_h,\varphi)_H\right]\chi.
 \label{eq:acceleration-ibp}
\end{align}
The affine acceleration is bounded in $L^\infty H$. By
\eqref{eq:step-affine}, its difference from $V_h^+$ tends to zero
against every test in $L^2\mathcal V$. Density in $L^2H$ and the
uniform $L^2H$ bounds identify its weak $L^2H$ limit as $V$.
It follows that
\[
 \langle(\iota_R V)_t,\varphi\rangle+(2B_\omega V,\varphi)_H
       +a(t;V,\varphi)
 =\int (G_t-A_tDU):D\varphi+(f_t,\varphi)_H
\]
in distributions in $(0,T)$. For tests with $\chi(T)=0$ the
integrated identity retains $-(V_0,\varphi)_H\chi(0)$ on the left.
All terms other than the time derivative belong to
$L^2\mathcal V^*$. Together with
$\|A_tDU\|_2\le CK_A\|U\|_{H^2}$ this gives
\eqref{eq:frozen-dual}.

\emph{Continuity and initial traces.}
Lemma~\ref{lem:weighted-pivot} gives $V\in CH$. Integration
by parts in the limiting identity~\eqref{eq:acceleration-ibp} gives
$V(0)=V_0$ by the density of $\mathcal V$ in $H$.

We already have $U\in C\mathcal V$. Thus~\eqref{eq:frozen-evolution}
holds at every time in $\mathcal V^*$ by continuity, with
$V$ in place of $U_t$. Put $b=R(f-V-2B_\omega U)\in CL^2$.
Proposition~\ref{prop:deformed-traction} gives $U(t)\in H^2$ at
every time. Subtract the equations at $t$ and $s$ and retain $A(t)$
on the left. The same proposition gives
\begin{align*}
 \|U(t)-U(s)\|_{H^2}
 &\le C\big(\|U(t)-U(s)\|_{H^1}+\|b(t)-b(s)\|_2
             +\|G(t)-G(s)\|_{H^1}\\
 &\hspace{17mm}+\|A(t)-A(s)\|_{H^2}\|U(s)\|_{H^2}\big).
\end{align*}
Taking $t\to s$ proves $U\in CH^2$, including at $s=0$, where the
$\mathcal V$ trace is $U_0$.
Lower semicontinuity in \eqref{eq:discrete-bound}, followed by the
two elliptic recoveries, proves \eqref{eq:frozen-low}--\eqref{eq:frozen-high}.
The factor $1+T$ from integrating lower norms is absorbed using $T\le T_0$.
Finally the difference of two solutions with identical data satisfies
$\frac12(\|\delta U\|_H^2)'+a(t;\delta U,\delta U)=0$.
Nonnegativity and zero initial value give uniqueness.
\end{proof}

\subsection{Comparison with a forced path}\label{sec:comparison}
Write $H=L^2_R(\Omega;\mathbb R^3)$, $\mathcal V=H^1(\Omega;\mathbb R^3)$,
$B=B_\omega$, $\xi=Y-\Id$,
$\mathcal P_0(Y)=S_p(Y)-S_p(\Id)$ and
$\mathcal G(Y)=g[Y]-g[\Id]-B^2(Y-\Id)$.
On a compact interval~$I=[t_0,t_1]$ with $t_0<t_1$ we write
$CH^k=C(I;H^k(\Omega))$. We take tensor norms componentwise.
We use the path spaces and kinematic identities $Y-\Id\in CH^3$,
$U\in CH^2\cap L^2H^3$, $V=U_t\in CH\cap L^2H^1$, $Y_t=U$.

\begin{proposition}\label{packet:forced}\label{prop:forced-comparison}
There are fixed $r_0,c_0,C_0>0$, depending only on the selected star,
viscosities, domain and fixed force-map ball, with the following property.
Let $(Y,U,V)$ be an exact compatible solution and let
$(Y^a,U^a,V^a)$ belong to the same path spaces and satisfy the
kinematic identities. Suppose $(Y^a,U^a,V^a)$ solves
\begin{equation}\label{packet:approx-weak}\begin{aligned}
 &(V^a+2BU^a,\varphi)_H+\int A(DY^a)DU^a:D\varphi\\
 &\quad=\int\mathcal P_0(Y^a):D\varphi+(\mathcal G(Y^a),\varphi)_H
       +\int S:D\varphi-(f,\varphi)_H.\end{aligned}
\end{equation}
Assume
\begin{equation}
 S\in CH^1\cap L^2H^2\cap H^1(I;L^2),\qquad
 f\in CH\cap L^2H^1\cap H^1(I;H),
\end{equation}
and define, almost everywhere,
\begin{equation}
 \mathfrak R^2=\|S\|_{H^2}^2+\|S_t\|_2^2
                         +\|f\|_{H^1}^2+\|f_t\|_H^2.
\end{equation}
Suppose both deformations have $H^3$ distance at most $r_0$ from
$\Id$, $\|U^a\|_{H^3}+\|V^a\|_{H^1}\le1$ almost everywhere,
and $\mathfrak R\le1$. Set $(\eta,v,z)=(Y-Y^a,U-U^a,V-V^a)$.
There is one fixed quadratic energy
\begin{equation}
 E=\epsilon\|\eta\|_{H^3}^2+\|v\|_H^2+\|z\|_H^2
\end{equation}
(with a fixed sufficiently small $\epsilon>0$), equivalent to the
displayed sum without $\epsilon$, such that whenever $E\le r_0^2$,
\begin{align}
 \|v\|_{H^2}&\le C(\sqrt E+\mathfrak R),\label{packet:forced-recover}\\
 E'+c_0(\|z\|_{H^1}^2+\|v\|_{H^3}^2)
       &\le C_0 E+C_0\mathfrak R^2.\label{packet:forced-energy}
\end{align}
The differential inequalities hold almost everywhere. Their integrated
energy form starts with the actual $E(t_0)$. At an endpoint, velocity
recovery uses the continuous quantity $\|S\|_{H^1}+\|f\|_H$ in place
of $\mathfrak R$, so it requires no traces of $S_t$ or $f_t$.
The exact and approximate initial states must satisfy their respective
weak momentum identities at $t_0$. We impose no separate traction
conditions on the initial accelerations.
The constants are fixed before any finite expansion or its order is chosen.
\end{proposition}

\begin{proof}
With the principal viscous coefficient evaluated at $Y$, the difference has stress and body force
\begin{align}
 T&=\mathcal P_0(Y)-\mathcal P_0(Y^a)-(A(DY)-A(DY^a))DU^a-S,\label{packet:Tdiff}\\
 k&=\mathcal G(Y)-\mathcal G(Y^a)+f.\notag
\end{align}
It therefore has traction $A(DY)Dv\,n=Tn$, including $-Sn$.
The $H^2$ multiplication estimates, the pressure bounds and elliptic
recovery give
\begin{align}
 \|v\|_{H^2}&\le C(\|z\|_H+\|v\|_H+\|\eta\|_{H^3}
                                      +\|S\|_{H^1}+\|f\|_H),\label{packet:er2}\\
 \|v\|_{H^3}&\le C(\|z\|_{H^1}+\|v\|_H+\|\eta\|_{H^3}
                                      +\|S\|_{H^2}+\|f\|_{H^1}).\label{packet:er3}
\end{align}
Here $Rz\in L^2$ for $z\in H$, and $Rz\in H^1$ for $z\in H^1$,
using $R\in W^{1,\infty}$. Lower $H^1$ terms can be absorbed using
$\|v\|_{H^1}\le\delta\|v\|_{H^k}+C_\delta\|v\|_H$ for $k=2,3$.
This is~\eqref{eq:weighted-interpolation}.
The coefficient source in \eqref{packet:Tdiff} is bounded in $H^\ell$
by $C\|\eta\|_{H^3}\|U^a\|_{H^{\ell+1}}$, for $\ell=1,2$.
The $H^2$ bound on $U^a$ holds at every time by continuity, even though its $H^3$ bound is assumed only almost everywhere. Continuity of the weak identities therefore gives~\eqref{packet:er2} at the endpoints with the continuous traces of $S$ and $f$, and~\eqref{packet:er3} holds almost everywhere.

Differentiate the weak difference equation. After moving
$[\partial_t A(DY)]Dv$ to its right side, its viscous stress consists of
\begin{equation}\label{packet:visc-diff}
 -[A_t(DY)-A_t(DY^a)]DU^a
 -[A(DY)-A(DY^a)]DV^a-A_t(DY)Dv.
\end{equation}
The coefficient derivative is interpreted as
$A_t(DY)=DA(DY)[DU]$. Subtract it as
\begin{equation}
 A_t(DY)-A_t(DY^a)=DA(DY)[Dv]
                 +[DA(DY)-DA(DY^a)][DU^a].
\end{equation}
Since $H^1\hookrightarrow L^4$, the $L^2$ norm of
\eqref{packet:visc-diff} is at most
\begin{equation}
 C\bigl[\|v\|_{H^2}+\|v\|_{H^2}^2
            +\|\eta\|_{H^3}(1+\|V^a\|_{H^1})\bigr].
\end{equation}
The differentiated pressure difference equals
$DS_p(Y)v+[DS_p(Y)-DS_p(Y^a)]U^a$, whose $L^2$ norm is bounded by
$C(\|v\|_{H^1}+\|\eta\|_{H^3}\|U^a\|_{H^1})$.
The derivative of $\mathcal G(Y)-\mathcal G(Y^a)$ has the same
bound in $H$ by Lemma~\ref{packet:gravity} and boundedness of $B^2$.
The stress in the differentiated equation is the sum of~\eqref{packet:visc-diff}, the differentiated pressure difference and~$-S_t$. The body force is the time derivative of the difference of the gravitational fields plus the terms~$-B^2v$ and~$+f_t$. These signs follow from subtracting~\eqref{packet:approx-weak}.

The same energy argument applies to the averaged equation below.
Write~$E_*=\|\eta\|_{H^3}^2+\|v\|_H^2+\|z\|_H^2$,
$D_1=\|z\|_{H^1}^2$ and $D_3=\|v\|_{H^3}^2$. Suppose $F\ge E_*$
bounds the squared $\mathcal V^*$ norm of the differentiated source
up to a fixed factor, and $D_3\le C_2(D_1+F)$. In the present case
\eqref{packet:er2} gives
$\|v\|_{H^2}^2\le C(E_*+\mathfrak R^2)$.
Squaring the differentiated stress bound produces a term
$\|v\|_{H^2}^4\le C(E_*^2+\mathfrak R^4)$.
Testing by~$z$ in the weighted Hilbert triple and using
\eqref{eq:weighted-time-identity}, skewness, weighted Korn and
Young's inequality gives
\begin{equation*}
 (\|z\|_H^2+\|v\|_H^2)'+cD_1\le CF\,,
\end{equation*}
since~$2(v,z)_H\le E_*$. Add~$\epsilon(\|\eta\|_{H^3}^2)'\le\epsilon(E_*+D_3)$ to this inequality. Then add~$\epsilon D_3$ to both sides and apply the recovery estimate to the two resulting terms on the right. For~$0<\epsilon<1$ we obtain
\begin{equation*}
 E'+(c-2\epsilon C_2)D_1+\epsilon D_3\le (C+1+2C_2)F\,.
\end{equation*}

Here~\eqref{packet:er2} and~\eqref{packet:er3} give precisely these two bounds with~$F=E_*+E_*^2+\mathfrak R^2+\mathfrak R^4$. Fix~$2\epsilon C_2<c/2$. Since~$E_*\le E/\epsilon$, $E\le r_0^2$ and~$\mathfrak R\le1$ give~$F\le C_\epsilon(E+\mathfrak R^2)$, proving~\eqref{packet:forced-energy} with~$c_0=\min(c/2,\epsilon)$.
To justify the differentiation, use $Y,Y^a\in H^1(I;H^3)$ and the
chain rule in $H^2$ for $A$ and $S_p$. The velocity gradients
belong to $CH^1\cap H^1(I;L^2)$. The product rule into $L^2L^2$
follows by time regularization, using the bounded products
$H^2\cdot L^2\subset L^2$ and $H^1\cdot H^1\subset L^2$.
The time derivative of the body force belongs to $L^2H$. Hence
$(\iota_R z)_t\in L^2(I;(H^1)^*)$, as needed for the test by $z$.
The Hilbert-triple energy identity includes the given $H$ initial traces.
In particular, on an interval $[a,b]\subset I$ on which
$E\le r_0^2$, multiplication by $e^{-C_0(t-a)}$ yields
\begin{align*}
 E(b)&+c_0\int_a^b e^{C_0(b-t)}
       (\|z\|_{H^1}^2+\|v\|_{H^3}^2)\,dt\\
 &\le e^{C_0(b-a)}E(a)+C_0\int_a^b e^{C_0(b-t)}\mathfrak R(t)^2\,dt .
\end{align*}
For $a=t_0$ this uses the actual initial discrepancies, including
the acceleration discrepancy in $H$.
The constants in these estimates are independent of the order
and coefficients of any subsequent finite expansion.
\end{proof}

\subsubsection{Averaged linearization}\label{sec:averaged}
For this proposition write $A(Y)=A(DY)$, with $DA(Y)[\eta]$ denoting
the coefficient derivative in the direction $D\eta$.

\begin{proposition}\label{packet:averaged}\label{prop:averaged-comparison}
Let $Z_\sigma=(Y_\sigma-\Id,U_\sigma,V_\sigma)$, $0\le\sigma\le1$,
be a strongly measurable family in the path spaces above satisfying
$Y_{\sigma,t}=U_\sigma$, $U_{\sigma,t}=V_\sigma$.
Assume their $CH^3\times CH^2\times CH$ norms are uniformly bounded,
their deformations are in the fixed small geometric ball, and
$\sup_{\sigma,t}\|U_\sigma(t)\|_{H^2}\le1$.
Assume in addition that the averaged dissipation is integrable,
\begin{equation}
 d(t)=\int_0^1(\|U_\sigma(t)\|_{H^3}^2
                         +\|V_\sigma(t)\|_{H^1}^2)\,d\sigma\in L^1(I).
\end{equation}
Suppose that the components of $Q=(\eta,v,z)$ satisfy
\begin{equation}
 \eta\in CH^3,\qquad v\in CH^2\cap L^2H^3,\qquad
 z\in CH\cap L^2H^1,
\end{equation}
and that $\eta_t=v$ and $v_t=z$. Assume also that for all $\varphi\in H^1$ and all $t\in I$, including $t_0$, we have
\begin{align}
 (z+2Bv,\varphi)_H+\int\overline A Dv:D\varphi
 &=\int_0^1\int[DS_p(Y_\sigma)\eta
                  -DA(Y_\sigma)[\eta]DU_\sigma]:D\varphi\,d\sigma\notag\\
 &\quad+\int_0^1(D\mathcal G(Y_\sigma)\eta,\varphi)_H\,d\sigma
              +\int T:D\varphi+(k,\varphi)_H,\label{packet:av-eq}
\end{align}
where $\overline A=\int_0^1A(Y_\sigma)\,d\sigma$.
Take $T,k$ in the source spaces of Proposition~\ref{packet:forced},
and set
\begin{equation}
 r_1=\|T\|_{H^1}+\|k\|_H,\qquad
 r_2^2=\|T\|_{H^2}^2+\|T_t\|_2^2+\|k\|_{H^1}^2+\|k_t\|_H^2.
\end{equation}
Then, with a fixed sufficiently small $\epsilon>0$, the quadratic energy
$E_Q=\epsilon\|\eta\|_{H^3}^2+\|v\|_H^2+\|z\|_H^2$ satisfies
\begin{align}
 \|v\|_{H^2}&\le C(\sqrt{E_Q}+r_1),\label{packet:av-recover}\\
 E_Q'+c(\|z\|_{H^1}^2+\|v\|_{H^3}^2)
 &\le K_{\rm cmp}(1+d(t))E_Q+Cr_2^2.\label{packet:av-energy}
\end{align}
The differential bounds hold almost everywhere. Their integrated
form starts at $E_Q(t_0)$, and endpoint recovery uses the continuous
quantity $r_1$. If $\sup_{\sigma,t}\|U_\sigma(t)\|_{H^2}\le M$
in place of the bound one, the constants may also depend on $M$.
They are independent of $\sup_\sigma\|V_\sigma\|_{CH}$,
the length of $I$ and the size of $\int_I d(t)\,dt$.
\end{proposition}

\begin{proof}
The averaged tensor remains a small $H^2$ perturbation of the
constant Lam\'e tensor. Corollary~\ref{cor:averaged-traction} applies with body force
\[
 R\left(\int_0^1 D\mathcal G(Y_\sigma)\eta\,d\sigma+k-z-2Bv\right).
\]
The stress term containing $DU_\sigma$ has $H^1$ norm bounded by
$C\|\eta\|_{H^3}\|U_\sigma\|_{H^2}$, by the product bound
$H^2\cdot H^1\subset H^1$. Absorbing $\|v\|_{H^1}$ by
\eqref{eq:weighted-interpolation} yields~\eqref{packet:av-recover}.
The corresponding $H^3$ estimate gives
\begin{equation}\label{packet:av-high}
 \|v\|_{H^3}\le C\bigl[\|z\|_{H^1}+\|v\|_H
       +(1+\sqrt d)\|\eta\|_{H^3}+\|T\|_{H^2}+\|k\|_{H^1}\bigr].
\end{equation}
Here the factor $\sqrt d$ comes from integrating
$\|DA(Y_\sigma)[\eta]DU_\sigma\|_{H^2}\le C\|\eta\|_{H^3}\|U_\sigma\|_{H^3}$
and applying Cauchy--Schwarz in $\sigma$.

The differentiated stress, including the derivative of the left
coefficient moved to the right, is the $\sigma$ average of
\begin{align}
 &D^2S_p(Y_\sigma)[U_\sigma,\eta]+DS_p(Y_\sigma)v
     -D^2A(Y_\sigma)[U_\sigma,\eta]DU_\sigma\notag\\
 &\hspace{5mm}-DA(Y_\sigma)[v]DU_\sigma
     -DA(Y_\sigma)[\eta]DV_\sigma
     -DA(Y_\sigma)[U_\sigma]Dv,\label{packet:av-stress}
\end{align}
plus $T_t$. Its $L^2$ norm is bounded by
$C[\|v\|_{H^2}+(1+\sqrt d)\|\eta\|_{H^3}]+\|T_t\|_2$.
To check the least regular term explicitly,
\begin{equation}
 \|DA(Y_\sigma)[\eta]DV_\sigma\|_2
       \le C\|D\eta\|_\infty\|DV_\sigma\|_2
       \le C\|\eta\|_{H^3}\|V_\sigma\|_{H^1}.
\end{equation}
For the other viscous terms of~\eqref{packet:av-stress}, suppress the subscript~$\sigma$. Bounded coefficient derivatives give a combined bound~$C(\|D\eta\|_\infty\|DU\|_4^2+\|Dv\|_4\|DU\|_4)$, controlled by~$C(\|\eta\|_{H^3}+\|v\|_{H^2})$. The pressure terms cost~$C(\|U\|_{H^1}\|\eta\|_{H^3}+\|v\|_{H^1})$ by symmetry on the strong directions and~\eqref{packet:weakp2} with~$U$ in the weak slot.
The differentiated body force is
$\int_0^1[D^2\mathcal G(Y_\sigma)[U_\sigma,\eta]
+D\mathcal G(Y_\sigma)v]\,d\sigma+k_t$.
The weak mixed gravity estimate gives its $H$ bound by
$C(\|\eta\|_{H^3}+\|v\|_{H^1})+\|k_t\|_H$.

For almost every $\sigma$, the chain rule applies to
$Y_\sigma,\eta\in H^1(I;H^3)$, with the derivative of $DS_p$ taken
into $L^2$ as in~\eqref{eq:two-norms}. For the products with
$DU_\sigma$, use $DU_\sigma\in CH^1\cap H^1(I;L^2)$.
For almost every $\sigma$, the $L^2$ and $H$ norms of the
differentiated stress and body force before averaging, squared and
summed, are bounded by
\[
 C_M\bigl[\|v\|_{H^2}^2+
 (1+\|V_\sigma\|_{H^1}^2)\|\eta\|_{H^3}^2+r_2^2\bigr].
\]
This is integrable in $(t,\sigma)$ by the hypothesis on $d$. Testing
against smooth compactly supported functions of time and applying
Fubini gives the differentiated equation under the average. In
particular, $(\iota_R z)_t\in L^2\mathcal V^*$.

Apply the preceding proof's energy argument with~$E_*=\|\eta\|_{H^3}^2+\|v\|_H^2+\|z\|_H^2$ and
\begin{equation*}
 F=E_*+d\|\eta\|_{H^3}^2+r_2^2\,.
\end{equation*}
Indeed, before introducing~$\epsilon$, the recovery calculation for~\eqref{packet:av-recover} gives~$\|v\|_{H^2}\le C(\sqrt{E_*}+r_1)$. Thus~$r_1\le Cr_2$ and the differentiated bounds above control the squared~$\mathcal V^*$ norm of the source by~$CF$. The test by~$z$ uses~\eqref{eq:weighted-time-identity} and averaged Korn, and~\eqref{packet:av-high} gives~$D_3\le C_2(D_1+F)$ with~$D_3=\|v\|_{H^3}^2$ and~$D_1=\|z\|_{H^1}^2$. The same absorption with~$2\epsilon C_2<c/2$ therefore gives~\eqref{packet:av-energy}, since~$F\le\epsilon^{-1}(1+d)E_Q+r_2^2$. Multiplication by~$\exp(-K_{\rm cmp}\int_{t_0}^t(1+d(s))\,ds)$ yields the integrated bound from~$E_Q(t_0)$ with the same weight on the source. At the endpoints~\eqref{packet:av-recover} uses only the continuous traces entering~$r_1$. For a velocity bound $M$, the three viscous terms in~\eqref{packet:av-stress}
other than the one containing $DV_\sigma$ are bounded in $L^2$ by
$C(1+M)^2(\|\eta\|_{H^3}+\|v\|_{H^2})$ by the same $L^4$ estimate.
The term containing $DV_\sigma$ retains its preceding bound.
\end{proof}
\subsection{The linearized equation and the derivative of the solution map}
\label{sec:B1-linearized}

Theorem~\ref{thm:local} gives differentiability of the solution map near the equilibrium in the rotating frame. We identify its derivative by solving the linearized equation, allowing an additional forcing term. A subdivision of the time interval permits the use of the prescribed-coefficient estimates even when the integrated dissipation is large.

From this subsection onward we assume $\mathsf E_4$ of
Definition~\ref{def:B0-family}, with $6/5<\gamma<2$. Fix the reference star,
domain, viscosities and a sufficiently small deformation ball.
Put $H=L^2_R(\Omega;\mathbb R^3)$, $\mathcal V=H^1(\Omega;\mathbb R^3)$,
and let $\iota_R:H\to\mathcal V^*$ be the weighted pivot injection.
Write
\[
 A(Y)=A(DY),\qquad P(Y)=S_p(Y),\qquad
 F(Y)=g[Y]-g[\Id]-B^2(Y-\Id).
\]
In~$DA(Y)[\eta]$ the matrix increment is~$D\eta$. In particular, $P(Y)$ here is a tensor, whereas $P(s)$ in~\eqref{eq:eos} is the scalar pressure law. These conventions apply for the rest of this supplement. We may restrict all spaces to the symmetry classes of Sect.~\ref{sec:setup}. In that case~$X_{\rm ch}$ denotes the chart space with the chosen symmetries.

\subsubsection{Force estimates and the initial tangent}

On $I=[s,s+\tau]$ we use the space $\mathcal F(I)$
of~\eqref{B1:source-norm} and the space $\mathcal Z(I)$
of Appendix~\ref{sec:differential}.
The assumption on the body force in~$L^2H^1$ agrees with Proposition~\ref{prop:forced-comparison}. For the linearized problem we use $+\int S:D\varphi+(k,\varphi)_H$ on the right of the equation, so that $k=-f$ in~\eqref{packet:approx-weak}. Proposition~\ref{prop:frozen} alone requires only $Rk\in L^2H^1$ in place of $k\in L^2H^1$, with the same time regularity in $H$. We use the stronger norm~\eqref{B1:source-norm} when applying the comparison estimate.

Proposition~\ref{prop:B0-pressure} with~$q=2$ and Lemma~\ref{packet:gravity} give two sets of bounds, one in the strong norms and one with a direction of lower regularity. Put~$\boldsymbol\eta_j=(\eta_1,\ldots,\eta_j)$, with~$\boldsymbol\eta_0$ empty.
\begin{align}
 \|D^jP(Y)[\eta_1,\ldots,\eta_j]\|_{H^2}
 +\|D^jF(Y)[\eta_1,\ldots,\eta_j]\|_{H^2}
 &\le C_j\prod_i\|\eta_i\|_{H^3},\quad 0\le j\le2,
 \label{B1:strong-force}\\
 \|D^jP(Y)[\boldsymbol\eta_{j-1},w]\|_2
 +\|D^jF(Y)[\boldsymbol\eta_{j-1},w]\|_H
 &\le C_j\prod_{i<j}\|\eta_i\|_{H^3}\|w\|_{H^1},\quad 1\le j\le3.
 \label{B1:weak-force}
\end{align}
The maps $P,F:H^3\to H^2$ are $C^2$ with bounded second derivatives on the fixed ball. For mixed derivatives of order one or two, integration of the next derivative along a segment bounds the difference. The mixed third derivative is continuous in operator norm. For the pressure, $D^3P$ in~\eqref{B1:weak-force} denotes the extension defined by the matrix formula in Proposition~\ref{prop:B0-pressure}. At third order, only the mixed bound and continuity in operator norm enter the argument. We estimate gravity in unweighted~$L^2$ before using its continuous embedding into~$H$.
Matrix derivatives of $A$ obey the analogous pointwise and $H^2$
algebra estimates. All constants below may depend on the fixed star,
the coefficient ball, $c>0$, and a fixed upper time bound $T_0$.
Their additional dependence on a bound $M$ for $\|U\|_{CH^2}$ is
displayed by the subscript $M$.

\begin{lemma}
\label{lem:E4-three-point}
Let $E,F$ be Banach spaces, let $f:B_E(x_*,r)\to F$ be
Fr\'echet differentiable, and suppose
\[
 \|f(x+h)-f(x)-Df(x)h\|_F\le C\|h\|_E^2
\]
whenever both points lie in the ball, with the same $C$.
Then $Df$ is $6C$-Lipschitz on $B_E(x_*,r/4)$.
\end{lemma}
\begin{proof}
Write the remainder as $R_x(h)$. For $x,y$ in the smaller ball,
put $d=y-x$, $\delta=\|d\|_E$. If $\delta>0$, take a unit vector
$e\in E$ and set $b=\delta e$. The points $x,y,y+b$ all lie
in the original ball, since $\|y+b-x_*\|<3r/4$. Direct
subtraction gives
\[
 (Df(y)-Df(x))b=R_x(d+b)-R_x(d)-R_y(b).
\]
The right side has norm at most
$C[(2\delta)^2+\delta^2+\delta^2]=6C\delta^2$.
Divide by $\delta$ and take the supremum over $e$. The case
$x=y$ is immediate. The proof uses only first-order Taylor remainders.
\end{proof}

Let $X_{\rm ch}=H^3(\Omega;\mathbb R^3)\times H$, restricted to the specified symmetry class when applicable. For $x=(Y-\Id,W)$ near zero in $X_{\rm ch}$, Proposition~\ref{prop:chart} gives
\[
 U=K(Y,W),\qquad V=cU-W.
\]
At a fixed base point $x_0=(Y_0-\Id,W_0)$ write $U_0=K(Y_0,W_0)$. For an increment $h=(\eta_0,\zeta_0)\in X_{\rm ch}$ define
\[
 v_0=DK(Y_0,W_0)[\eta_0,\zeta_0],\qquad
 z_0=cv_0-\zeta_0 .
\]
In~\eqref{eq:chart-derivative}, take $(\dot U,Z)=(v_0,\zeta_0)$
and combine the two terms in $cv_0-\zeta_0=z_0$. This gives
\begin{align}
 (z_0+2Bv_0,\varphi)_H+\int A(Y_0)Dv_0:D\varphi
 ={}&\int[DP(Y_0)\eta_0-DA(Y_0)[\eta_0]DU_0]:D\varphi
 \notag\\
 &+(DF(Y_0)\eta_0,\varphi)_H .
 \label{B1:tangent-initial}
\end{align}
Here~$\zeta_0\in H$ is the increment of the free coordinate, so the compatible acceleration~$z_0=cv_0-\zeta_0$ is determined in~$H$.

We now estimate the chart remainder under $\mathsf E_4$.

\begin{lemma}\label{lem:B1-chart}
On a smaller fixed chart ball,
\[
 \|K(Y+\eta,W+\zeta)-K(Y,W)-DK(Y,W)[\eta,\zeta]\|_{H^2}
 \le C(\|\eta\|_{H^3}+\|\zeta\|_H)^2 .
\]
The analogous acceleration remainder is $c$ times this velocity
remainder. The derivative of the chart is locally Lipschitz.
\end{lemma}

\begin{proof}
For $x=(\xi,W)$ write $K(x)=K(\Id+\xi,W)$ in the coordinates of
Proposition~\ref{prop:chart}. This is the velocity at time zero.
Evaluation on $CH^2$ is bounded,
so Theorem~\ref{thm:local} with $q=2$ gives $K\in C^2$.
On a ball where $\|D^2K\|\le C$ we have
\[
 K(x+h)-K(x)-DK(x)h
   =\int_0^1(1-t)D^2K(x+th)[h,h]\,dt,\qquad
 \|DK(x+h)-DK(x)\|\le C\|h\|.
\]
The velocity error is thus at most $C\|h\|^2/2$, and $V=cK-W$
gives the acceleration error.
\end{proof}

\subsubsection{The forced linearized evolution}

Fix an unforced solution~$(Y,U,V)$ in the strong class
of Theorem~\ref{thm:local} on~$I=[s,s+\tau]$.
Thus $Y_t=U$, $U_t=V$, and
\[
 Y-\Id\in CH^3,\quad U\in CH^2\cap L^2H^3,\quad
 V\in CH\cap L^2H^1.
\]
Set
\[
 M=\|U\|_{CH^2},\qquad
 D_I=\int_I(\|U\|_{H^3}^2+\|V\|_{H^1}^2)\,dt .
\]
These quantities need only be finite. The reference deformation stays in the fixed geometric ball.

\begin{proposition}\label{prop:B1-linear}
Let $(S,k)\in\mathcal F(I)$ and let
$\eta_0\in H^3$, $v_0\in H^2$, $z_0\in H$ satisfy
\begin{align}
 (z_0+2Bv_0,\varphi)_H+\int A(Y(s))Dv_0:D\varphi
 ={}&\int[DP(Y(s))\eta_0-DA(Y(s))[\eta_0]DU(s)+S(s)]:D\varphi
 \notag\\
 &+(DF(Y(s))\eta_0+k(s),\varphi)_H
 \label{B1:forced-initial}
\end{align}
for every $\varphi\in\mathcal V$.
There is a unique $Q=(\eta,v,z)\in\mathcal Z(I)$ with these initial
values such that $(\iota_Rz)_t\in L^2(I;\mathcal V^*)$ and, for every
$t\in I$ and $\varphi\in\mathcal V$,
\begin{align}
 (z+2Bv,\varphi)_H+\int A(Y)Dv:D\varphi
 ={}&\int[DP(Y)\eta-DA(Y)[\eta]DU+S]:D\varphi
 \notag\\
 &+(DF(Y)\eta+k,\varphi)_H .
 \label{B1:linear-equation}
\end{align}
For $\tau\le T_0$,
\begin{equation}
 \|Q\|_{\mathcal Z(I)}^2
 \le C_M\exp\!\bigl(C_M(\tau+D_I)\bigr)
 \left(\|\eta_0\|_{H^3}^2+\|v_0\|_{H^2}^2+\|z_0\|_H^2
                       +\|(S,k)\|_{\mathcal F(I)}^2\right).
 \label{B1:linear-bound}
\end{equation}
The constants $C_M$ depend only on $M$ and the fixed data.
The higher norms of $U$ and $V$ enter the estimate through $D_I$.
The traction $Sn$ may be nonzero.
\end{proposition}

\begin{proof}
We first construct a solution and then derive the energy estimate.

\emph{The coefficient and source bounds.}
The coefficient in the principal part satisfies~\eqref{eq:frozen-coefficients}, since
\[
 A(Y)\in CH^2\cap W^{1,\infty}(I;H^1),\qquad
 \|A(Y)_t\|_{L^\infty H^1}\le C M.
\]
Here $A_t=DA(Y)[U]$ and $H^2\cdot H^1\subset H^1$.
Consider the Banach space
\[
 \mathcal E(I)=L^\infty(I;H^2)\cap L^2(I;H^3),\qquad
 \|\bar v\|_{\mathcal E}^2
       =\|\bar v\|_{L^\infty H^2}^2+\|\bar v\|_{L^2H^3}^2 .
\]
Completeness follows from the continuous embeddings of both factors into distributions. For $\bar v\in\mathcal E(I)$ define
\[
 \bar\eta(t)=\eta_0+\int_s^t\bar v(r)\,dr,\qquad
 G_{\bar v}=DP(Y)\bar\eta-DA(Y)[\bar\eta]DU+S,\qquad
 f_{\bar v}=DF(Y)\bar\eta+k .
\]
For every input $\bar v\in\mathcal E(I)$, we have $\bar\eta(s)=\eta_0$
and $\bar\eta\in CH^3$, with
\begin{equation}
 H_\eta:=\|\bar\eta\|_{CH^3}
       \le\|\eta_0\|_{H^3}+\sqrt{\tau}\|\bar v\|_{L^2H^3}.
 \label{B1:volterra-gain}
\end{equation}
The sources satisfy~\eqref{eq:frozen-sources}. In particular,
$G_{\bar v}$ is continuous in $H^1$, since $U$ is continuous in $H^2$,
and is square integrable in $H^2$, using only $U\in L^2H^3$.
Their distributional derivatives are
\begin{align}
 (G_{\bar v})_t={}&
 D^2P(Y)[U,\bar\eta]+DP(Y)\bar v
 -D^2A(Y)[U,\bar\eta]DU-DA(Y)[\bar v]DU
 \notag\\
 &-DA(Y)[\bar\eta]DV+S_t, \label{B1:input-source-time}\\
 (f_{\bar v})_t={}&D^2F(Y)[U,\bar\eta]+DF(Y)\bar v+k_t.
 \notag
\end{align}
These formulas involve $\bar v$ and its spatial gradient, and $V$ enters only through $DV$.

To estimate these sources, for $i=1,2$ we first use
\begin{align*}
 \|G_{\bar v}-S\|_{H^i}
 &\le C\|\bar\eta\|_{H^3}
      +C\|DA(Y)[\bar\eta]\|_{H^2}\|DU\|_{H^i}
 \le C H_\eta(1+\|U\|_{H^{i+1}}),\\
 \|f_{\bar v}-k\|_H+\|R(f_{\bar v}-k)\|_{H^1}
 &\le C\|DF(Y)\bar\eta\|_{H^1}\le C H_\eta .
\end{align*}
For $i=1$ take the supremum in time. For $i=2$ integrate the square,
using $\int_I(1+\|U\|_{H^3})^2\,dt\le 2(\tau+D_I)$.
The bounds needed for Proposition~\ref{prop:frozen} are
\begin{align}
 \|G_{\bar v}\|_{CH^1}^2+\|f_{\bar v}\|_{CH}^2
 &\le C_M H_\eta^2+
       C(\|S\|_{CH^1}^2+\|k\|_{CH}^2), \label{B1:source-traces}\\
 \|G_{\bar v}\|_{L^2H^2}^2+\|Rf_{\bar v}\|_{L^2H^1}^2
 &\le C_M(\tau+D_I)H_\eta^2+
       C(\|S\|_{L^2H^2}^2+\|k\|_{L^2H^1}^2), \label{B1:source-high}\\
 \|(G_{\bar v})_t\|_{L^2L^2}^2+
                  \|(f_{\bar v})_t\|_{L^2H}^2
 &\le C_M\bigl[(\tau+D_I)H_\eta^2+
                 \tau\|\bar v\|_{L^\infty H^2}^2\bigr]
 \notag\\
 &\quad+C(\|S_t\|_{L^2L^2}^2+\|k_t\|_{L^2H}^2).
 \label{B1:source-time}
\end{align}
For the last line the two factors $DU$ and $D\bar v$ are in $L^4$,
whereas
\[
 \|DA(Y)[\bar\eta]DV\|_2
       \le C H_\eta\|V\|_{H^1}.
\]
For the other viscosity terms the pointwise coefficient formulas give
\[
 \begin{aligned}
 \|D^2A(Y)[U,\bar\eta]DU\|_2
 &\le C\|D\bar\eta\|_\infty\|DU\|_4^2,\\
 \|DA(Y)[\bar v]DU\|_2
 &\le C\|D\bar v\|_4\|DU\|_4 .
 \end{aligned}
\]
The mixed force bounds~\eqref{B1:weak-force} apply to the pressure and gravity terms. For example, $U(t)\in H^3$ for almost every $t$, so symmetry
allows us to put $U$ in the last slot of $D^2P$ and $D^2F$ and
then use only its $H^1$ norm. More explicitly, at such times
\begin{align*}
 &\|D^2P(Y)[U,\bar\eta]+DP(Y)\bar v\|_2
     +\|D^2F(Y)[U,\bar\eta]+DF(Y)\bar v\|_H\\
 &\hspace{22mm}\le C\bigl(\|U\|_{H^1}H_\eta+\|\bar v\|_{H^1}\bigr),\\
 &\|(G_{\bar v})_t-S_t\|_2+\|(f_{\bar v})_t-k_t\|_H\\
 &\hspace{22mm}\le C_M\bigl[(1+\|V\|_{H^1})H_\eta+\|\bar v\|_{H^2}\bigr].
\end{align*}
Here $\int_I\|\bar v\|_{H^2}^2\,dt\le \tau\|\bar v\|_{L^\infty H^2}^2$.
The factor $\tau$ yields a contraction on sufficiently short intervals even when the
integrated higher norms of the base path are large.
In~\eqref{eq:frozen-data} the sum $\|G_{\bar v}\|_{L^2H^1}^2+\|f_{\bar v}\|_{L^2H}^2$ is bounded by $\tau$ times the right side of~\eqref{B1:source-traces}. Multiplication by $R$ requires only
$R\in W^{1,\infty}$.

For~\eqref{B1:input-source-time}, the Banach-space chain rule applies
since $Y,\bar\eta\in H^1(I;H^3)$. In the viscous product take
$C_0=DA(Y)[\bar\eta]\in H^1(I;H^2)$ and $D_0=DU\in H^1(I;L^2)$.
For smooth paths,
\[
 \|(C_0D_0)_t\|_{L^2L^2}\le C\big(
 \|C_{0,t}\|_{L^2H^2}\|D_0\|_{CL^2}
 +\|C_0\|_{CH^2}\|D_{0,t}\|_{L^2L^2}\big).
\]
Bilinearity, density and $H^1(I;X)\hookrightarrow C(I;X)$ give the
product rule on this fixed interval. The bounds
\eqref{B1:source-traces}--\eqref{B1:source-time} use the actual suprema.
As $\bar\eta(s)=\eta_0$, the traces of $G_{\bar v},f_{\bar v}$ satisfy
\eqref{B1:forced-initial} for every input.

\emph{Construction by contraction.}
First take $\tau\le T_0$. Apply Proposition~\ref{prop:frozen} with principal coefficient
$A(Y)$, sources $G_{\bar v},f_{\bar v}$ and data $(v_0,z_0)$.
Let $\mathcal T\bar v$ be its velocity output, with acceleration
$z_{\rm out}$. Combining its estimates with
\eqref{B1:source-traces}--\eqref{B1:source-time} gives
\begin{align}
 \|\mathcal T\bar v\|_{\mathcal E}^2+
       \|z_{\rm out}\|_{CH}^2+\|z_{\rm out}\|_{L^2H^1}^2
 \le C_M\bigl[&
 \|v_0\|_H^2+\|z_0\|_H^2+
 (1+D_I)\|\eta_0\|_{H^3}^2+\|(S,k)\|_{\mathcal F}^2
 \notag\\
 &+\tau(1+D_I)\|\bar v\|_{\mathcal E}^2\bigr].
 \label{B1:map-bound}
\end{align}
Indeed, the input terms are bounded by a constant times
$(1+\tau+D_I)H_\eta^2+\tau\|\bar v\|_{L^\infty H^2}^2$.
Use $H_\eta^2\le 2\|\eta_0\|_{H^3}^2+2\tau\|\bar v\|_{L^2H^3}^2$
and $1+\tau+D_I\le(1+T_0)(1+D_I)$.
Here $C_M$ includes the exponential factor in the estimate for the problem with prescribed coefficients on intervals of length at
most $T_0$ and is independent~of~$D_I$.

For two inputs with the same data, the difference has zero
$\eta_0,v_0,z_0$ and zero external sources. The remaining terms
are linear in the input differences, so the same calculation gives
\begin{equation}
 \|\mathcal T\bar v_1-\mathcal T\bar v_2\|_{\mathcal E}^2
 \le C_M\tau(1+D_I)\|\bar v_1-\bar v_2\|_{\mathcal E}^2 .
 \label{B1:contraction}
\end{equation}
For any finite $I$, take a finite partition into intervals
$I_j=[s_{j-1},s_j]$ of length at most $\ell<\min\{T_0,[4C_M(1+D_I)]^{-1}\}$.
Since $D_{I_j}\le D_I$, by~\eqref{B1:contraction} the map has a unique
fixed point in $\mathcal E(I_j)$ on each successive interval.
The fixed point has the $CH^2$ representative provided by
Proposition~\ref{prop:frozen}. In particular, $v$ has a trace at
both ends, as does $z=v_t\in CH$. The dissipation and pivot bounds
hold on each subinterval.
Integrating $v$ gives $\eta$ with the specified left endpoint.
Continuity in~\eqref{B1:linear-equation} supplies compatibility for
the next piece. For a compactly supported time test $\varphi$ the
interface terms in $-\int_I(z,\varphi_t)_H\,dt$ sum to
\[
 \sum_{j}(z_{j+1}(s_j)-z_j(s_j),\varphi(s_j))_H=0
\]
at the interior nodes $s_j$. Thus the piecewise pivot derivative
belongs to $L^2(I;\mathcal V^*)$ on the whole interval.

\emph{The complete acceleration equation.}
After moving the derivative of the left coefficient to the right,
the stress in the differentiated linearized equation is
\begin{align}
 &D^2P(Y)[U,\eta]+DP(Y)v
 -D^2A(Y)[U,\eta]DU-DA(Y)[v]DU
 \notag\\
 &\hspace{10mm}-DA(Y)[\eta]DV-DA(Y)[U]Dv+S_t ,
 \label{B1:full-acceleration-stress}
\end{align}
and the differentiated body force is $D^2F(Y)[U,\eta]+DF(Y)v+k_t$. The left side is
\[
 \langle(\iota_Rz)_t,\varphi\rangle+(2Bz,\varphi)_H
          +\int A(Y)Dz:D\varphi .
\]
In particular the term $-DA(Y)[U]Dv$ in~\eqref{B1:full-acceleration-stress} is controlled in $L^2$ by $C\|DU\|_4\|Dv\|_4$ at almost every time.
Thus $(\iota_Rz)_t\in L^2\mathcal V^*$, with, for example,
\begin{align}
 \|(\iota_Rz)_t\|_{L^2\mathcal V^*}
 \le C_M\bigl[&
 \|z\|_{L^2H^1}+\|v\|_{L^2H^2}
       +(\sqrt{\tau}+\|V\|_{L^2H^1})\|\eta\|_{CH^3}
 \notag\\
 &+\|S_t\|_{L^2L^2}+\|k_t\|_{L^2H}\bigr].
 \label{B1:pivot-bound}
\end{align}
The differentiated equation involves $V$ only through $DV$.
At every time the natural traction satisfies
\[
 A(Y)Dv\,n=[DP(Y)\eta-DA(Y)[\eta]DU+S]n
\]
in $H^{1/2}$. For almost every time the traction belongs to $H^{3/2}$.
The pressure derivative has zero boundary trace. The other stress terms
may have nonzero traces, so the weak equation for $z$ retains the full
stress~\eqref{B1:full-acceleration-stress}.

\emph{A posteriori bound and uniqueness.}
Apply Proposition~\ref{prop:averaged-comparison} with
$(Y_\sigma,U_\sigma,V_\sigma)=(Y,U,V)$ and $T=S$ in~\eqref{packet:av-eq}.
The differentiated stress contains $V$ only through $DV$.
With $b(t)=C_M\int_s^t(1+\|U(r)\|_{H^3}^2+\|V(r)\|_{H^1}^2)\,dr$
and $D_Q=\|z\|_{H^1}^2+\|v\|_{H^3}^2$, the integrated bound gives
\[
 E_Q(t)+c_M\int_s^t D_Q\,dr
 \le e^{b(t)}\big(E_Q(s)+C_M\|(S,k)\|_{\mathcal F(I)}^2\big)
\]
since $1\le e^{b(t)-b(r)}\le e^{b(t)}$ for $s\le r\le t$.
Now $b(t)\le C_M(\tau+D_I)$, and~\eqref{packet:av-recover} gives
$\|v\|_{H^2}\le C_M(\sqrt{E_Q}+\|S\|_{H^1}+\|k\|_H)$ at each time.
Taking the supremum for $E_Q$ and the full interval for $D_Q$ proves
\eqref{B1:linear-bound} independently of the partition.
Applying it to differences gives uniqueness.
\end{proof}

\subsubsection{The nonlinear remainder in the full source norm}

Let $Z=(Y-\Id,U,V)$ and $\widetilde Z=(Y+\eta-\Id,U+v,V+z)$
be two unforced strong solutions from the same initial-data ball in
Theorem~\ref{thm:local}, on a common interval $I=[s,s+\tau]$ with
$\tau\le\min(T_*,T_0)$. Set $\widetilde U=U+v$ and write
\[
 Q_\Delta=(\eta,v,z),\qquad
 L=\|Q_\Delta\|_{\mathcal Z(I)},\qquad
 M_1=1+\|U\|_{CH^2}+\|\widetilde U\|_{CH^2}.
\]
For initial chart distance $\varepsilon$, Theorem~\ref{thm:local}
and Proposition~\ref{prop:chart} give
\begin{equation}
 L\le C\varepsilon .
 \label{B1:full-lipschitz}
\end{equation}
Indeed $V=cK-W$ and the chart bound give
$\mathcal E(s)\le C\varepsilon^2$ in~\eqref{eq:difference}.
By~\eqref{eq:localbound} the exponent in its integrated form is
uniformly bounded. Hence
\[
 \sup_I\mathcal E+\int_I(\|v\|_{H^3}^2+\|z\|_{H^1}^2)\,dt
 \le C\varepsilon^2,\qquad
 \|v\|_{CH^2}^2\le C\sup_I\mathcal E
\]
by~\eqref{eq:diff-recover2}. For $\mathcal L=P,A,F$ put
\[
 \Delta\mathcal L=\mathcal L(Y+\eta)-\mathcal L(Y),\qquad
 R_{\mathcal L}=\Delta\mathcal L-D\mathcal L(Y)[\eta].
\]
Subtracting the two equations gives
\begin{align}
 (z+2Bv,\varphi)_H+\int A(Y)Dv:D\varphi
 ={}&\int[DP(Y)\eta-DA(Y)[\eta]DU+T_\Delta]:D\varphi
 \notag\\
 &+(DF(Y)\eta+k_\Delta,\varphi)_H, \label{B1:finite-difference}\\
 T_\Delta={}&R_P-R_A DU-\Delta A Dv,\qquad k_\Delta=R_F .
 \label{B1:quadratic-source}
\end{align}
In fact, the viscous stress difference is
$A(Y)Dv+\Delta A\,DU+\Delta A\,Dv$. Moving its last two terms
to the right gives both minus signs in the stress remainder and retains
the boundary contribution in the weak identity.

\begin{lemma}\label{lem:B1-remainder}
For $L$ bounded by a fixed small constant,
\begin{equation}
 \|(T_\Delta,k_\Delta)\|_{\mathcal F(I)}
       \le C_{M_1,T_0}(1+\sqrt{D_I})L^2 .
 \label{B1:quadratic-source-bound}
\end{equation}
Here $D_I$ is computed from the base path alone.
\end{lemma}

\begin{proof}
Taylor's formula in the $H^2$ coefficient algebra gives
\[
 \|R_P\|_{H^2}+\|R_A\|_{H^2}+\|R_F\|_{H^2}
       \le C\|\eta\|_{H^3}^2,\qquad
 \|\Delta A\|_{H^2}\le C\|\eta\|_{H^3}.
\]
Consequently
\begin{align}
 \|T_\Delta\|_{CH^1}
 &\le C_{M_1}\bigl(\|\eta\|_{CH^3}^2+
                      \|\eta\|_{CH^3}\|v\|_{CH^2}\bigr), \label{B1:R-trace}\\
 \|T_\Delta\|_{L^2H^2}
 &\le C\bigl[(\sqrt{\tau}+\|U\|_{L^2H^3})\|\eta\|_{CH^3}^2
                      +\|\eta\|_{CH^3}\|v\|_{L^2H^3}\bigr].
 \label{B1:R-high}
\end{align}
The $CH$ and $L^2H^1$ norms of $k_\Delta$ are bounded by
$C(1+\sqrt{\tau})\|\eta\|_{CH^3}^2$.

For $\mathcal L=P,A,F$, set $Y_r=Y+r\eta$. As
$Y,\eta\in H^1(I;H^3)$, the chain rule gives
\begin{align*}
 (R_{\mathcal L})_t={}&
  \big(D\mathcal L(Y+\eta)-D\mathcal L(Y)
                 -D^2\mathcal L(Y)[\eta,\cdot]\big)U\\
 &+\big(D\mathcal L(Y+\eta)-D\mathcal L(Y)\big)v .
\end{align*}
Expanding the first difference to second order and the second to
first order in the lower target norms yields
\begin{align}
 (R_{\mathcal L})_t
 &=\int_0^1\!\big[(1-r)D^3\mathcal L(Y_r)[\eta,\eta,U]
               +D^2\mathcal L(Y_r)[\eta,v]\big]\,dr,
 \label{B1:R-force-time}\\
 (T_\Delta)_t
 &=(R_P)_t-(R_A)_tDU-R_A DV-(\Delta A)_tDv-\Delta A Dz .
 \label{B1:R-stress-time}
\end{align}
In the first line we take the Taylor expansion of $D\mathcal L$ in
the lower norm. In particular,
\begin{equation}\label{eq:E4-exact-pressure-time}
 (R_P)_t=
 \int_0^1(1-r)D^3P(Y+r\eta)[\eta,\eta,U]\,dr
       +(DP(Y+\eta)-DP(Y))v .
\end{equation}
For $P,F$ the integral formula follows first for smooth directions
and then by continuity in~\eqref{B1:weak-force}. The product rule
for~\eqref{B1:R-stress-time} is the one used in~\eqref{B1:input-source-time}.
The mixed bounds and $\int_0^1(1-r)\,dr=1/2$ give
\[
 \|(R_P)_t\|_2+\|(R_F)_t\|_H
 \le C\bigl(\|\eta\|_{H^3}^2\|U\|_{H^1}
                    +\|\eta\|_{H^3}\|v\|_{H^1}\bigr).
\]
For $A$ apply the matrix Taylor formula pointwise to $DY_r$.
Since $(\Delta A)_t=(DA(Y+\eta)-DA(Y))[U]+DA(Y+\eta)[v]$,
\[
 |(R_A)_t|\le C(|D\eta|^2|DU|+|D\eta||Dv|),\qquad
 |(\Delta A)_t|\le C(|D\eta||DU|+|Dv|).
\]
Thus by H\"older's inequality
\begin{align*}
 \|(R_A)_tDU\|_2+\|(\Delta A)_tDv\|_2
 &\le C(\|D\eta\|_\infty\|DU\|_4+\|Dv\|_4)^2,\\
 \|R_A DV\|_2+\|\Delta A Dz\|_2
 &\le C\|\eta\|_{H^3}(\|\eta\|_{H^3}\|V\|_{H^1}+\|z\|_{H^1}).
\end{align*}
Using $H^1\hookrightarrow L^4$ on velocity gradients gives
\begin{align}
 \|(T_\Delta)_t\|_2
 \le C_{M_1}\bigl[
 &(1+\|V\|_{H^1})\|\eta\|_{H^3}^2
 +\|\eta\|_{H^3}\|v\|_{H^2}
 \notag\\
 &+\|v\|_{H^2}^2+\|\eta\|_{H^3}\|z\|_{H^1}\bigr].
 \label{B1:R-time-bound}
\end{align}
Consequently
\[
 \|(T_\Delta)_t\|_{L^2L^2}+\|(k_\Delta)_t\|_{L^2H}
 \le C_{M_1}\big[(\sqrt{\tau}+\|V\|_{L^2H^1})L^2
                     +L\|z\|_{L^2H^1}\big].
\]
Combine this with~\eqref{B1:R-trace}--\eqref{B1:R-high},
$\|z\|_{L^2H^1}\le L$ and $\|V\|_{L^2H^1}\le\sqrt{D_I}$
to obtain~\eqref{B1:quadratic-source-bound}.
\end{proof}

\subsubsection{Fr\'echet differentiability on the compatible chart}

Choose an open chart ball $\mathcal O\subset X_{\rm ch}$, with closure in the
initial-data ball of Theorem~\ref{thm:local}, so small that its solutions stay in the
fixed geometric and strong graph balls on one common interval $[0,T_*]$.
This follows from~\eqref{eq:localbound} and Proposition~\ref{prop:chart}. Take $T_0\ge T_*$ in the preceding estimates. Define the solution map in material variables by
\[
 \Phi:\mathcal O\longrightarrow \mathcal Z([0,T_*]),\qquad
 \Phi(x)=(Y-\Id,U,V).
\]
The target is the linear space of kinematic triples, with differences
measured in the norm~\eqref{B1:path-norm}.

\begin{theorem}[$C^1$ regularity of the local solution map]\label{thm:B1-C1}
Under $\mathsf E_4$, $\Phi$ is Fr\'echet differentiable.
Its derivative is locally Lipschitz in operator norm.
For $x\in\mathcal O$ and $h=(\eta_0,\zeta_0)\in X_{\rm ch}$,
$D\Phi(x)h$ is the unique solution of
\eqref{B1:linear-equation} with $S=k=0$ and initial triple
$(\eta_0,DK(Y_0,W_0)h,cDK(Y_0,W_0)h-\zeta_0)$
satisfying~\eqref{B1:tangent-initial}. For the joint derivative
of the forced solution map at $(x,0)$ in direction $(h,(S,k))$,
the same equation holds with sources $(S,k)$ and initial triple
$(\eta_0,v_0,cv_0-\zeta_0)$, where
\[
 v_0=DK(Y_0,W_0)h+L_{Y_0}^{-1}\ell(0),\qquad
 \langle\ell(t),\varphi\rangle=\int S(t):D\varphi+(k(t),\varphi)_H .
\]
On a smaller fixed ball there is a uniform quadratic estimate
\begin{equation}
 \|\Phi(x+h)-\Phi(x)-D\Phi(x)h\|_{\mathcal Z([0,T_*])}
       \le C\|h\|_{X_{\rm ch}}^2
 \label{B1:flow-remainder}
\end{equation}
whenever the indicated points remain in that ball.
Consequently every fixed-time chart map
\[
 F_t(x)=(Y(t)-\Id,cU(t)-V(t)),\qquad 0\le t\le T_*,
\]
is $C^1$ with locally Lipschitz derivative, uniformly on this time
interval, and
\[
 DF_t(x)h=(\eta(t),cv(t)-z(t)).
\]
\end{theorem}

\begin{proof}
We identify the joint differential from Theorem~\ref{thm:local}
in the data direction $h$ and source direction $(S,k)$.
Use $L_Y,\mathcal A_Y,\mathcal F(Y)$ from~\eqref{eq:weakAF} and
differentiate~\eqref{eq:W-static} in $C([0,T_*];\mathcal V^*)$
at zero source, writing $\ell$ for the functional associated to
$(S,k)$ and $\delta W=cv-z$. This gives
\[
 L_Yv+\mathcal A'_Y[\eta]U
 =\iota_R(cv-z)+\mathcal F'(Y)\eta+\ell .
\]
Canceling $c\iota_Rv$ yields~\eqref{B1:linear-equation}. The
integrated kinematic identities give $\eta_t=v$ and $v_t=z$.
At $t=0$, the free coordinate gives $cv_0-z_0=\zeta_0$.
Substitution into~\eqref{B1:forced-initial} yields
\begin{align*}
 L_{Y_0}v_0&=\iota_R\zeta_0+\mathcal F'(Y_0)\eta_0
                 -\mathcal A'_{Y_0}[\eta_0]U_0+\ell(0),\\
 v_0&=DK(Y_0,W_0)[\eta_0,\zeta_0]+L_{Y_0}^{-1}\ell(0),
 \qquad z_0=cv_0-\zeta_0 .
\end{align*}
By the coercivity and traction estimate for the same operator,
\[
 \|L_{Y_0}^{-1}\ell(0)\|_{H^2}
 \le C\bigl(\|S(0)\|_{H^1}+\|k(0)\|_H\bigr)
 \le C'\|(S,k)\|_{\mathcal F}.
\]
Thus the initial velocity includes the source trace even when $h=0$.
The time derivative of the linear equation gives~\eqref{B1:pivot-bound}.
Uniqueness in Proposition~\ref{prop:B1-linear} identifies the differential,
with~\eqref{B1:tangent-initial} when $(S,k)=0$.

In the latter case put $Q=\Phi(x+h)-\Phi(x)-D\Phi(x)h$ and
$R_K=K(x+h)-K(x)-DK(x)h$. By~\eqref{B1:finite-difference}, $Q$
has sources $(T_\Delta,k_\Delta)$ and initial values $(0,R_K,cR_K)$.
Indeed, at time zero subtraction gives exactly~\eqref{B1:forced-initial},
\[
 ((cI+2B)R_K,\varphi)_H+a_{Y_0}(R_K,\varphi)
 =\int T_\Delta(0):D\varphi+(k_\Delta(0),\varphi)_H .
\]
By~\eqref{B1:linear-bound}, Lemmas~\ref{lem:B1-chart}
and~\ref{lem:B1-remainder}, and~\eqref{B1:full-lipschitz},
\[
 \|Q\|_{\mathcal Z}\le C\big(\|R_K\|_{H^2}
       +\|(T_\Delta,k_\Delta)\|_{\mathcal F}\big)
       \le C'\|h\|_{X_{\rm ch}}^2
\]
uniformly by~\eqref{eq:localbound}. This proves~\eqref{B1:flow-remainder},
and Lemma~\ref{lem:E4-three-point} gives a Lipschitz bound on a smaller
ball. Local Lipschitz continuity throughout $\mathcal O$ follows from
Theorem~\ref{thm:local} with $q=2$.
Finally $F_t=\mathcal E_t\Phi$ with $\mathcal E_t$ as in
Appendix~\ref{sec:differential}. In the sum norm on $X_{\rm ch}$,
\[
 \|\mathcal E_t(\eta,v,z)\|_{X_{\rm ch}}
 \le\|\eta\|_{CH^3}+c\|R\|_\infty^{1/2}\|v\|_{CH^2}+\|z\|_{CH}
 \le (2+c\|R\|_\infty^{1/2})\|(\eta,v,z)\|_{\mathcal Z}.
\]
\end{proof}

\begin{remark}
Evaluation also gives $C^q$ dependence under the assumptions of
Corollary~\ref{cor:two-norms}. In the axisymmetric free coordinates
$DF_t(0)=\mathcal J S_g(t)\mathcal J^{-1}$ by
Proposition~\ref{B1:evolution}. These derivatives act on the initial
data. Time differentiation of the full path in the graph norm
requires additional domain regularity.
\end{remark}
\subsection{Regularity under the fourth-order pressure hypothesis}
\label{sec:B1-finite-EOS}

\begin{corollary}
\label{cor:B1-E4}
Fix the strong reference geometry of Sect.~\ref{sec:setup}, positive
viscosities, and an EOS satisfying $\mathsf E_4$.
The compatibility chart has a locally Lipschitz differential.
Proposition~\ref{prop:B1-linear} gives a solution of the forced linearized
problem in the full graph and dissipation path class. The local solution
maps are $C^2$ by Theorem~\ref{thm:local} and satisfy the uniform $C^{1,1}$
bounds of Theorem~\ref{thm:B1-C1}. These conclusions use only the stated
geometry, positive viscosities, and $\mathsf E_4$.

For each fixed star, the constants are uniform on a sufficiently small
chart ball and a fixed local time interval. The neighborhood and constants
may depend on the star, its strong geometry, the fourth-order weighted
EOS bounds, the fixed shift~$c$, and the viscosities.
\end{corollary}
\begin{proof}
Proposition~\ref{prop:B0-pressure} with $q=2$ and
Lemma~\ref{packet:gravity} give~\eqref{B1:strong-force}--\eqref{B1:weak-force}.
In particular~\eqref{B1:R-high} uses two derivatives into $H^2$,
while~\eqref{eq:E4-exact-pressure-time} uses the mixed third
derivative into $L^2$. For the pressure alone these bounds give
\begin{align}
 \|R_P\|_{H^2}&\le C\|\eta\|_{H^3}^2,\notag\\
 \|(R_P)_t\|_2&\le C\bigl(\|\eta\|_{H^3}^2\|U\|_{H^1}
                   +\|\eta\|_{H^3}\|v\|_{H^1}\bigr).
 \label{eq:E4-pressure-remainder-bounds}
\end{align}
Lemma~\ref{lem:B1-chart}, Proposition~\ref{prop:B1-linear} and
Theorems~\ref{thm:local} and~\ref{thm:B1-C1} now apply. The bound~\eqref{eq:localbound}
controls the path norms uniformly. Continuity at zero bounds the
second derivative of the joint path map on a smaller ball, so
integration along segments gives a uniform Lipschitz bound for
its first derivative there.
\end{proof}

\begin{remark}
\label{rem:B1-E4-count}
The path map~\eqref{eq:W-map} uses two pressure derivatives
into~$H^2$ and three into~$L^2$ for $C^2$ dependence. In general,
for $q=N+1$ it uses $q$ derivatives into $H^2$ and $q+1$ into
$L^2$, both supplied by~$\mathsf E_{N+3}$ through
Corollary~\ref{cor:two-norms}. The derivative count is independent
of the constants in the comparison estimates.
\end{remark}
%============================================================================
\clearpage
\section*{Declarations}
\addcontentsline{toc}{section}{Declarations}
\begingroup\raggedright

\noindent\textbf{Funding.}
Ming Cheng is supported by the Natural Science Foundation of Jilin Province
(No.~20260102253JC) and the National Natural Science Foundation of China
(No.~12371191).
\par\noindent Zhiwu Lin is supported in part by the National Natural Science Foundation of China
(No.~12494544).
\par\noindent Yucong Wang was supported in part by the National Natural Science Foundation
of~China (No.~12501290), the Science and Technology Innovation Program of
Hunan Province (\mbox{No.~2026RC3168}), the Natural Science Foundation of Hunan
Province (No.~2025JJ60068), the Scientific Research Fund of the Hunan
Provincial Education Department (No.~25B0150), the 111 Project
(No.~D23017), and the Program for Science and Technology Innovative
Research Teams in Higher Educational Institutions of Hunan Province, China.

\par\endgroup

\smallskip
\noindent\textbf{Author contributions.}
The authors share responsibility for the mathematical analysis and the preparation of the manuscript.

\smallskip
\noindent\textbf{Competing interests.}
The authors declare no competing interests.

\smallskip
\noindent\textbf{Data availability.}
No datasets were generated or analyzed in this theoretical study.

\smallskip
\noindent\textbf{Use of generative AI.}
The authors used OpenAI Codex and ChatGPT to explore proof strategies,
develop and check mathematical derivations, edit the manuscript,
and check citations and cross-references.

\small
\phantomsection

\end{document}